\documentclass[11pt,reqno]{amsart}
\usepackage[letterpaper,margin=1in]{geometry}
\usepackage{graphicx}
\usepackage{amssymb,mathrsfs,enumitem,microtype}
\usepackage{hyperref}
\theoremstyle{plain}
\newtheorem{lemma}{Lemma}[section]
\newtheorem{main}[lemma]{Theorem}
\numberwithin{equation}{section}
\newtheorem{proposition}[lemma]{Proposition}
\newtheorem{theorem}[lemma]{Theorem}
\providecommand{\eps}{\varepsilon}
\providecommand{\abs}[1]{\left|#1\right|}
\providecommand{\norm}[1]{\left\|#1\right\|}

\newtheorem{maincor}{Corollary}[lemma]

\theoremstyle{definition}

\newtheorem{remark}{Remark}
\makeatletter
\renewcommand{\paragraph}{\vspace{0.1in}\@startsection{paragraph}{4}%
  \z@\z@{-\fontdimen2\font}{\normalfont\bfseries}}
\makeatother
\allowdisplaybreaks[2]

\title[]{From plasma echoes to nonlinear particle trapping and coherent waves near stable equilibria in Vlasov-Poisson}
\author[J. Bedrossian]{Jacob Bedrossian}
\address{Department of Mathematics, University of California, Los Angeles, CA 90095, USA}
\email{jacob@math.ucla.edu}
\thanks{The author was supported by National Science Foundation Award DMS-2510949. This work was supported in part by the OpenAI Researcher Access Program. The author would also like to thank the SAIR Foundation for providing additional AI inference via OpenMathOS API.}
\date{\today}
\begin{document}
\begin{abstract}
We construct solutions of the 1D electrostatic Vlasov–Poisson equation exhibiting plasma echoes that subsequently can lead to significant rearrangement of the velocity distribution and persistent particle trapping, starting from arbitrarily small perturbations of stable homogeneous equilibria in any fixed sufficiently high Sobolev regularity. 
One of the key new tools is a set of methods for `echo programming' that allows to approximately prescribe a variety of possible behaviors and then solve an inverse problem to reconstruct a small initial datum that will produce the prescription through a series of nonlinear resonances. 

First, we show that for perturbations of size $\varepsilon$ in arbitrarily high fixed Sobolev regularity the first electric mode can return to the maximum strength (in terms of scaling)
$\gtrsim \varepsilon$ at a time comparable to $\varepsilon^{-2}$ after a long quiet interval. 
Second, we construct echo cascades which significantly rearrange the spatial mean distribution into a Penrose unstable configuration and produce Sobolev norm inflation of the spatial mean itself. 

Finally, we give two examples of the formation of particle trapping (i.e. when electrons bounce in a local potential well rather than following ballistic transport) and coherent nonlinear dynamics from arbitrarily small Sobolev space initial perturbations. 
In one, increasingly many trapped particle populations travel in distinct velocity frames, producing long-lived periodic modulation of electric field power without a coherent traveling frame average. 
In the second example, the electric field approximately follows a prescribed time-periodic solution of a limiting kinetic equation for a diverging amount of time, while two counter-propagating populations remain trapped and execute a diverging number of bounces. The trapping also implies norm inflation of the first spatial derivative of the distribution function, since it rotates velocity filamentation into spatial oscillations. 
These examples demonstrate that arbitrarily small Sobolev perturbations can generate a variety of nonlinear dynamics far different from the predictions of linearized Landau damping.
 The proofs were obtained with Codex Astra 6.3. The lean 4 formalization of the results can be found here: \url{https://github.com/Jacob24876/VP-Echoes}

\end{abstract}
\maketitle
\setcounter{tocdepth}{1}
\tableofcontents
\section{Introduction and main results}\label{sec:intro}
\subsection{Landau damping vs nonlinear dynamics}
We consider the one-dimensional repulsive Vlasov--Poisson equation for a distribution $F(t,x,v)$ and an electric field $E(t,x)$ at time $t\ge0$, with position and velocity $(x,v)$ on
$\mathbb T\times\mathbb R$, $\mathbb T=\mathbb R/(2\pi\mathbb Z)$,
\begin{equation}\label{physical}
 F_t+vF_x+EF_v=0,\qquad E_x=\int_{\mathbb R}F\,dv-1,\qquad \bar E=0.
\end{equation}
Here $\bar E$ is the spatial mean of $E$ and $\bar F(t,v)$ denotes the average in $x$, with measure
$dx/(2\pi)$. Any $x$-independent distribution is an equilibrium. 
We study small perturbations of the Maxwellian $M_\Theta$ and the Lorentzian $P$ (sometimes called Cauchy or Poisson) equilibria
\begin{align}
 P=1/(\pi(1+v^2)), \quad M_\Theta=(2\pi\Theta)^{-1/2}\exp(-v^2/(2\Theta)). 
\end{align}
Note that because both equilibria are orbitally stable in a weighted energy class, $\sup_t \| E(t) \|_{L^2} \lesssim \eps$. 

The first question one is interested in asking is what happens for perturbations of the Maxwellian background (and indeed, it was first asked by Vlasov in the work that introduced the equations \cite{Vlasov-damping}). 
Phase-mixing/filamentation in velocity-space leading to the rapid decay of the electric field near Maxwellian backgrounds was first predicted in the linearized Vlasov-Poisson equations by Landau in 1946 \cite{Landau46}, hence the name \emph{Landau damping}. Malmberg and Wharton reported the first clear experimental measurement of this damping in electron plasma waves in 1964 \cite{MalmbergWharton64}. The phenomenon has since become a major pillar of our physical understanding of the kinetic dynamics of plasmas; see e.g. \cite{Ryutov99,Stix,BoydSanderson}. 

The predictions of Landau were somewhat contentious as it is unclear what the nonlinear Vlasov-Poisson equations actually do and it was not obvious at first what effect weak collisions was having. 
Let us briefly recall some of the works discussing this over the decades.
An early, but very relevant, objection was due to Backus \cite{backus1960linearized} who suggested the prediction that Landau damping should break down on time-scales like $\approx \eps^{-1}$ (where $\eps$ is the size of the data) due to filamentation enhancing the sensitivity of the distribution function to undergo large deformations even from weak electric fields.  
 On the other hand, Montgomery and Gorman argued that Landau damping should persist at the nonlinear level \cite{montgomery1961landau} with an all-order formal asymptotic expansion.  \emph{Plasma wave echoes} were identified early on as potential weakly nonlinear oscillations of Landau damping solutions. They were captured experimentally in \cite{experiment,gould}, which also served as definitive proof that the experimentally observed Landau damping was due to phase-space mixing rather than some irreversible effect.

Exact nonlinear traveling waves, called BGK waves, are known to exist arbitrarily close to Maxwellians in $H^s$ for $s < 3/2$ \cite{bgk,linzeng}, showing that the linear prediction of Landau damping does not necessarily persist even for short time in such low regularity; see also \cite{schamel1979theory,schamel,schamel2000hole}. 
In these waves, a population of trapped electrons bounce in a self-consistent potential trap following essentially a nonlinear pendulum. The early works of Dawson \cite{Dawson61} and O'Neil \cite{oneil} both suggested that the development of nonlinear electron trapping could lead to the eventual breakdown of linear Landau damping predictions.
In the 1990s, Isichenko \cite{Isichenko97} argued that weak trapping could still be consistent with long-time Landau damping, just much slower than the linear prediction. Subsequent numerical simulations of \cite{manfredi,brunetti} on the other hand supported the prediction that trapping would set in, and the distribution would form one or more phase-space vortices what would subsequently persist, possibly for all time. It has been suggested, in e.g. \cite{schamel2000hole}, that these kinds of `roll-ups' could be accessible from arbitrarily small perturbations that are initially behaving linearly. Another related set of numerical simulations are those of KEEN (Kinetic Electrostatic Electron Nonlinear) waves \cite{keen,keenresolution,dodinfisch} which are an observed class of long-lived, time-dependent traveling waves.

A major mathematical breakthrough came with the work of Mouhot and Villani \cite{MV} who showed that sufficiently smooth perturbations do in fact Landau damp consistent with linear predictions. Using a heuristic based on plasma echoes, they conjectured that Gevrey-3 was a potentially sharp regularity threshold. A simplified proof and Gevrey-$s$ for $s < 3$ was obtained in \cite{BMM} (see \cite{gnr,grenier2021generator} for further simplifications) and exactly Gevrey-$3$ was obtained recently in \cite{ionescu2024nonlinear}. We remark that the exact Gevrey class depends on the interaction potential; see for example \cite{BMM,faou2016landau}. Here we only consider electrostatic interactions. 

In Sobolev spaces $H^s$ with $s > 3/2$, Lin and Zeng \cite{linzeng} proved that there are no other invariant sets close to Maxwellian equilibria, and hence the solution cannot easily just get immediately trapped into a BGK wave or similar state. 
Using the methods of \cite{BMM} it is a straightforward exercise to prove that the linear prediction of Landau damping persists until at least $\approx \eps^{-1}$ for sufficiently high Sobolev regularity. See \cite{zil} for the analogue in Gevrey classes rougher than $3$.  
In \cite{echo}, the author constructed plasma echo solutions that provide significant departure from linear predictions after logarithmic corrections of this timescale. 
However, the echoes were still decaying, it was only finite time, and had limitations for repulsive potentials near Maxwellians. 
The recent work of Yue Luo produces solutions with an infinite number of successively smaller echo chains, providing an example of asymptotically decaying electric fields but diverging high regularity profile norms \footnote{We call norms built on iterating the commuting vector fields $(\nabla_x, \nabla_v + t\nabla_x)^m F$ `profile norms' or `gliding norms' (the latter is the terminology of \cite{MV}).} \cite{luo2026infinitely} as $t \to \infty$.   
The earlier work of \cite{echoGNR} produced infinite time asymptotically decaying echo chains even with large Sobolev regularity initial data. 

In this paper our main goal is to demonstrate that arbitrarily small perturbations in high regularity Sobolev spaces can lead to echoes that trigger secondary, fully nonlinear dynamics, at least on long (possibly finite) time windows.   
Our main theorems (see below for details) can be informally summarized as the following statements. $\forall \epsilon >0 $ and $s > 5$ for both Maxwellian and Lorentzian equilibria (each assertion allows its own choice of data for each sufficiently small $\varepsilon$):
\begin{itemize}
\item[(i)] $\exists$ data of size $\epsilon$ in $H^s$ such that at $t \approx \eps^{-2}$, $\abs{E(t,x)}_{L^2} \gtrsim \eps$ and on a preceding interval of length $\approx \eps^{-2}$ both the supremum and the integral of $\norm{E(t)}_{L^\infty} \lesssim \eps^2$; 
\item[(ii)] $\exists$ data of size $\eps$ in $H^s$ such that there is a time $t \gtrsim \eps^{-b}$ for some $b > 1$ such that nearby the electric field satisfies $\norm{E}_{L^\infty} \gtrsim \eps^{b}$, the spatial mean $\overline{F}$ is significantly rearranged $\norm{\overline{F} - M}_{L^1} \gtrsim \eps$, and that $\overline F(t,v)$ becomes Penrose unstable for each fixed $t$ on a time interval of length $\approx \eps^{-b}$. Moreover, both the spatial mean $\bar{F}$ and profile norms of $F-\bar{F}$ can become arbitrarily large (e.g. $\gtrsim_{s,\alpha} \eps^{-\delta(\alpha)}$) in $H^\alpha$ for \emph{any} $\alpha > 0$. 
\item[(iii)] $\exists$ data of size $\eps$ in $H^s$ and  an integer $n = n(\eps) \to \infty$ such that the solution forms $n$ distinct trapped-particle populations, each making $\approx n$ orbits around their local centers, with local centers each moving at different velocities. 
\item[(iv)] $\exists$ data of size $\eps$ in $H^s$ such that solutions approach and stay nearby prescribed time-periodic nonlinear standing waves of an effective kinetic equation with two counterpropagating populations of trapped particles for time-scales at least like $\gtrsim \epsilon^{-2}$ wherein trapped electrons make at least polylogarithmic-in-$\epsilon$ many orbits.  
\end{itemize}

We first give an account of the results, then we have further discussion of how they related to the previous literature on Vlasov-Poisson in physics and mathematics.

\subsection{Maximum strength plasma echoes}

Fix an integer $m\ge5$. By data of size $\varepsilon>0$ at
one of these backgrounds $M$ we mean smooth strictly positive
initial distributions satisfying, with $\langle v\rangle=(1+v^2)^{1/2}$,
\begin{equation}\label{budget}
 \bar F(0,v)=M(v),\qquad
 \sum_{i+j\le m}\|\partial_x^i\partial_v^j
 [\langle v\rangle^2(F(0)-M)]\|_2\le\varepsilon .
\end{equation}
The sum runs over nonnegative integers and the norm uses
$dx\,dv/(2\pi)$. We fix $m$ before reducing $\varepsilon$.
Unless indicated otherwise, $c,C$ denote positive constants
independent of $\varepsilon$ which may depend on $m$, the
background and fixed parameters of the construction.

Each assertion below allows its own choice of data for all sufficiently
small $\varepsilon$. We write $E_k(t)$ for the coefficient of $e^{ikx}$
in $E(t,x)$. The first mode can recover the full size of the initial
perturbation even after a long interval on which both the field and
its time integral are small.
\begin{main}[Maximum strength echoes]\label{A}
For either $M=P$ or $M_{1/2}$ one can choose data satisfying
\eqref{budget} for which the first electric mode returns to size
$|E_1(t_*)|\ge c\varepsilon$ at a time $t_*\asymp\varepsilon^{-2}$.
There is a preceding interval $I\subset[0,t_*]$ with
\[
 |I|\ge c\varepsilon^{-2},\qquad
 \sup_{t\in I}\|E(t)\|_\infty+\int_I\|E(t)\|_\infty\,dt
 \le C\varepsilon^2 .
\]
For the Lorentzian $P$ one can take $I$ starting at zero with
$E$ identically zero on $I$.
\end{main}

\begin{remark}
The above also holds for $M_1$. Moreover, we expect all of our theorems to hold at any fixed temperature.
\end{remark}

\begin{remark}
This theorem overcomes the various shortcomings in the author's previous work \cite{echo}.   
\end{remark}

\begin{remark}
Note that the linear Landau damping prediction is $\norm{E(t_\ast)}_{L^2_x} \lesssim_m \eps^{2m+1}$ and that the plasma echo here is `maximum strength' since orbital stability implies $\|E(t)\|_{L^2} \lesssim \epsilon$ for all time. 
\end{remark}

\begin{remark}
If you set the free transport profile $f := F(t,x+tv,v)$, then the charge density is $\hat{\rho}(t,k) = \hat{f}(t,k,kt)$, and hence this result necessarily implies the norm inflation $\sup_{t \geq 0} \norm{ \widehat{| \nabla |^s f}(t) }_{L^\infty} \gtrsim \eps^{1-2s}$ for any $s > 0$. 
\end{remark}

\subsection{Rearrangement and the frozen homogeneous problem}
The previous theorem is sufficient to clearly show that the linearized Landau damping picture is far from valid in finite regularity for sufficiently long times. The remaining theorems are to provide examples of more strongly nonlinear dynamics arising from arbitrarily small data.   

The zero spatial mode satisfies
$\partial_t\bar F=-\partial_v\overline{EF}$, where the bar here
averages the product in space. Hence, a small field can change the
mean at leading order when the velocity derivative is large.

For a large time $L$, a field of size $1/L$ acting for one unit of time can move a
filament of wavelength $1/L$ by a full wavelength. In the spatial
average this can hence produce significant velocity oscillations. 
The \emph{plasma dispersion function} of the first spatial mode obtained by freezing the $\bar{F}(t,v)$, at a complex growth rate $\zeta$, is
\begin{equation}\label{disp}
 D_t(\zeta)=1+\int\frac{\bar F(t,v)}{(\zeta+iv)^2}\,dv,\qquad
 \Re\zeta>0 .
\end{equation}
This defines the linear response of $\bar{F}(t,v)$ if $t$ were frozen, i.e. solving a new linear problem with background
$\bar F(t,\cdot)$ held fixed for all subsequent times.
The homogeneous stability criterion of Penrose \cite{penrose} shows that zero in the open right half-plane of $D_t$ gives an exponentially growing mode of this frozen problem. 

The next theorem shows that the echoes can subsequently drive a relatively large rearrangement of the spatial mean, enough so that it can become Penrose unstable and moreover, can have a huge $H^s$ norm.   

\begin{main}[Echo-driven rearrangement and frozen instability]\label{B}
Fix $b>1$ and set $L=\varepsilon^{-b}$. Each conclusion holds
for a suitable choice of data satisfying \eqref{budget}.
\begin{enumerate}[label=(\roman*)]
\item \textbf{Rearrangement.} For either $M=P$ or $M_1$ there are
constants $c,D>0$ such that
\[
 \|\bar F(L+D)-M\|_{L^1_v}\ge c\varepsilon,\qquad
 \sup_{|t-L|\le D}|E_1(t)|\ge c/L .
\]
\item \textbf{Frozen instability.} For $M=M_1$ there are constants
$c,\delta_{\rm t}>0$ such that on
$I=[(1+\delta_{\rm t}/2)L,(1+\delta_{\rm t})L]$ the dispersion
function $D_t$ in \eqref{disp} has a continuous branch of simple
zeros $\zeta(t)$ with
\[
 \inf_{t\in I}\Re\zeta(t)\ge c\,\frac{\log L}{L},
 \qquad \sup_{t\in I}|E_1(t)|=o(\varepsilon).
\]
\end{enumerate}
The constants may depend on $m,b$ and the background.
\end{main}

Free transport leaves the profile $f(t,z,v)=F(t,z+tv,v)-M(v)$
unchanged. 
Theorem \ref{A} creates fine scales in $f-\bar{F}$, however Theorem \ref{B} actually creates fine velocity scales in the mean
$f_0=\bar F-M$ though the nonlinear interaction of the plasma echoes and the filaments in $f-\bar{F}$. 
 The next theorem we also state on the second spatial harmonic
 $f_2(t,v)=\int_{\mathbb T}e^{-2iz}f(t,z,v)\,dz/(2\pi)$.

\begin{maincor}[Sobolev growth of the mean and profile]\label{cor:mean-growth}
For either background in Theorem~\ref{B}(i), the same data can be
chosen so that at $H=L+D$, for every fixed $s>0$,
\[
 \|f_k(H)\|_{H^s_v}\ge c_s\varepsilon L^s
 =c_s\varepsilon^{1-bs} ,\qquad k=0,2 .
\]
Yet for each fixed integer $j\ge0$, the solutions we construct in Theorem \ref{B} satisfy $\|\partial_x^j(F(H)-\bar F(H))\|_{L^2_{x,v}}\le C_j\varepsilon$.
For any $s,N>0$, taking $b>\max\{1,(N+1)/s\}$ makes both
harmonic norms exceed $\varepsilon^{-N}$ for all sufficiently
small $\varepsilon$, starting from $f_0(0)=0$ and $\|f_2(0)\|_{H^m_v}\le C\varepsilon$.
\end{maincor}
\begin{proof}
The terminal expansion \eqref{eq:gliding-harmonics} in
Section~\ref{sec:mean} gives, for $k=0,2$, a fixed smooth compactly
supported test $\chi_k$ with
\[
 \left|\int f_k(H,v)e^{-iLv}\chi_k(v)\,dv\right|\ge c\varepsilon .
\]
Rapid decay of $\widehat\chi_k$ gives
$\|e^{-iLv}\chi_k\|_{H^{-s}}\le C_sL^{-s}$. Apply duality and
project the mean-free profile onto its second harmonic.
The pure spatial estimate is proved in \eqref{eq:gliding-spatial}.
\end{proof}

We can also ask for a return of the actual field during an interval
of frozen instability. We compare two averages to rule out measuring
a single exceptional instant. The number of experiments is chosen
before the smallness threshold.
For a window starting at time $t_j$ with velocity scale $b_j>0$,
we use $u=b_j(t-t_j)$ as the clock.
The field is measured in units of $b_j^2$, so the ratio of the two
averages compares the strength of the return across different scales.
\begin{main}[Repeated field returns during frozen instability]\label{windows}
Fix $M=P$ or $M_1$ and a contrast $A>1$. There are constants
$c,\gamma>0$ and $d>2\ell>0$ with the following property.
For each integer $n\ge1$ one can fix $\kappa>0$ and $B_1,\ldots,B_n\ge1$
so that for all sufficiently small $\varepsilon$ there are data
satisfying \eqref{budget} and $n$ disjoint intervals
$I_j=[t_j,t_j+d/b_j]$, where $b_j=\kappa B_j\varepsilon$.

Throughout $I_j$ a continuous branch of simple zeros $\zeta_j(t)$
of $D_t$ satisfies $\Re\zeta_j(t)>\gamma b_j$. On the same interval
the rescaled field strength $Y_j(u)=b_j^{-2}\|E(t_j+u/b_j)\|_\infty$
satisfies
\[
 \frac1\ell\int_0^\ell Y_j(u)\,du<\frac cA,\qquad
 \frac1{d-2\ell}\int_{2\ell}^d Y_j(u)\,du>c .
\]
The smallness threshold may depend on $n$.
\end{main}
\begin{remark}
We do not deduce growth of a nonautonomous propagator from
their eigenvalues. In particular, the field return requires a different nonlinear argument.
\end{remark}

\begin{remark}
Theorem~\ref{windows} concerns field returns during frozen
instability. Its proof already uses the tools of
Section~\ref{sec:trapping-scale}, which prepare a narrow velocity
layer by the echo programming scheme and describe its subsequent screened evolution.
The later trapping theorems use those same tools to follow
trapped particle populations.
\end{remark}

\subsection{The trapping scale and the inner layer equation}\label{sec:trapping-scale}
The spontaneous formation of trapping has been observed many times in numerical simulations of Vlasov-Poisson \cite{manfredi,brunetti,carril}.
Our main goal is to prove that this phenomenon can occur from arbitrarily small Sobolev regular perturbations. 
For this we first have to identify the effective collective dynamics.

The field in Theorem~\ref{windows} is measured in units of
$b_j^2$ over times of order $1/b_j$. To see why these powers occur,
fix a small velocity width $a>0$. A force of size $a^2$ changes
a velocity of size $a$ by a comparable amount in time $1/a$,
the bounce time-scale of trapped particles \cite{oneil}.
Given a release time $t_b$, define the slow time $s$, velocity
$w$ and rescaled physical field $\mathcal U$ by
\begin{equation}\label{scales}
 s=a(t-t_b),\qquad w=v/a,\qquad \mathcal U(s,x)=a^{-2}E(t_b+s/a,x).
\end{equation}
We now consider a narrow \emph{layer} in velocity, that is, a signed perturbation of the distribution concentrated on the velocity scale \(v=O(a)\). 
The bulk plasma outside this velocity layer responds to the generated electric field and partially screens the layer’s charge.
For $P$ and $M_1$, this gives rise to a limiting equation for the inner layer dynamics: $g$ has potential $\phi$ and force $V=V[g]$ given by
\begin{equation}\label{screen}
 g_s+wg_x+Vg_w=0,\qquad
 (1-\partial_{xx})\phi=\int g\,dw,\qquad V=-\phi_x .
\end{equation}
Here, $g$ can be of mixed sign.  The unit coefficient in \eqref{screen} corresponds to $P$ and $M_1$; changing temperature or coupling would produce a different coefficient.
Section~\ref{sec:screen} proves the limiting statement and
specifies the class of layers attainable by an echo. 

Preparing a layer $aG(v/a)$ with fixed smooth compactly supported $G$ at time zero
would violate the Sobolev smallness criterion. 
Instead, we use our echo programming tools to construct arbitrarily small initial data which initially mixes and then later subsequently forms the desired layer at $t_b$, which we call the \emph{release time}. 
Theorem~\ref{thm:program} specifies which first-harmonic layers we can prepare and how their subsequent screened dynamics describes the physical field. 

Let us quickly introduce some terminology. 
A frame of slow speed $\nu$ has coordinate $x-\nu s-x_c$ for a
fixed phase $x_c$. Its physical speed is $a\nu$.
Below, a `population' means a fixed, measurable set of particle
labels transported by the characteristics $\dot x=v$, $\dot v=E(t,x)$.
Its phase-space area is measured with $dx\,dv/(2\pi)$. 
`Trapping' will mean that these same labels stay near the moving
well and wind around its center in the plane of relative position
and velocity. 

One of the crucial steps in the proofs of Theorems \ref{D} and \ref{E} is the construction of a time-periodic standing wave solution to \eqref{screen} of the form 
\begin{align}
g_{\ast}(s,x,w) = h \mathbf{1}_{v_-(s,x) < w < v_+(s,x)}, \quad  h < 0.     
\end{align}
The negative sign is consistent with the electron hole expectation. 
These solutions are usually called `waterbag' solutions; see e.g. \cite{DePackh62,waterbags}. 
The associated force $U_*=-\partial_x\phi$
has potential
\[
 \phi-\bar\phi=\alpha\cos x\cos s+O(\alpha^2)
 =\tfrac\alpha2\big(\cos(x-s)+\cos(x+s)\big)+O(\alpha^2)
\]
for a small fixed amplitude $\alpha>0$. The two principal wells travel at slow speeds $\pm1$. The separate nonresonance condition
on the boundary speeds is specified before
Theorem~\ref{thm:standing-detail}.
The $g_\ast$ are constructed below in Lemma~\ref{lem:standing-speed-family}.
We use the classical waterbag reduction \cite{DePackh62,waterbags} and bifurcate the resulting free-boundary equations at a resonance using Hamilton's Nash--Moser inverse function theorem \cite{hamilton}.
We prove that these solutions have two persistent trapped particle populations by applying Moser's invariant-curve theorem in its local twist-map form \cite{moser,FK} to an iterate of the Poincar\'e map.  Hence, these waves consist of two counter-propagating trapped populations of electrons.

\subsection{Trapping in many moving frames}

In the first trapping example, Theorem~\ref{D}, we construct initial data which eventually develops many small populations of trapped particles each moving at different speeds.
The construction is heuristically a ``multi-breather'' solution, boosting many small copies of smoothed time-periodic waterbag solutions to widely separated velocity frames where fast oscillations mean they only weakly interact. 
However, we really only prove this at the level of the electric field. 
The trickiest parts of the construction are (a) balancing the field power against incoherence to retain the approximately decoupled multi-breather structure for long time scales; and (b) show that one can use our echo programming tools to reach these configurations from arbitrarily small Sobolev data.

\begin{main}[Trapping in many moving frames]\label{D}
For $M=M_1$ there are constants $\kappa,\beta,c,c_E,C>0$ and
data satisfying \eqref{budget} with release time
$t_b\asymp\varepsilon^{-2}$ and width $a=\kappa\varepsilon$.
In the variables of \eqref{scales} there is a slow time interval
$I\subset(0,\infty)$ of length at least $\varepsilon^{-\beta}$
on which the following hold.

\emph{(i) Persistent oscillations.} Every interval $J\subset I$
of length $2\pi$ satisfies
\[
 \|\mathcal U\|_{L^2(J\times\mathbb T)}\le C,\quad
 |\{s\in J:|\mathcal U_3(s)|>2c_E\}|\ge c,\quad
 |\{s\in J:|\mathcal U_3(s)|<c_E\}|\ge c .
\]

\emph{(ii) Power and phase.} There is a fixed smooth real mean-zero
profile $H$ with $H_3\ne0$ such that for every fixed $k\ne0$,
uniformly over intervals $J'\subset I$ of length at most $2\pi$,
\begin{align}
 \int_{J'}|\mathcal U_k|^2\,ds&=\tfrac34|H_k|^2
                 \int_{J'}|1+e^{-iks}|^2\,ds+o(1),\label{power}\\
 \sup_{\nu\in\mathbb R}\left|\int_{J'}\mathcal U_k e^{ik\nu s}\,ds\right|
 &=o(1).\label{phase}
\end{align}

\emph{(iii) Occupied moving wells.} There are disjoint trapped
populations in distinct frames, and their number tends to infinity. Each
has phase-space area at least $cah$, where $h\asymp\varepsilon^{3\beta}$,
and $F\ge M_1(0)/2$ along its trajectories. Write $y$ for displacement
from the moving center and $p$ for relative velocity divided by $ah$.
On a tracking interval containing $I$ the same labels satisfy
$|y|<2$ and $c\le |(y,p)|\le C$. The advance of $\arg(y-ip)$
over that interval tends uniformly to infinity. That is, the populations orbit in phase-space within a fixed (translating) annuli and make an unbounded number of bounces as $\epsilon \to 0$. 
\end{main}

\begin{remark}
In simulations of nonlinear Landau damping, Carril et al.~\cite[Figs.~2--3]{carril} observed several pairs of phase-space
vortices moving at different speeds. Theorem~\ref{D} likewise
exhibits trapping in several frames. In our construction the
two speeds in each pair differ by the same amount. This allows
the pairs to produce a common beat in the mode power
\eqref{power} even as the integrated amplitude tends to zero
in every constant-speed frame \eqref{phase}. 
\end{remark}

\subsection{Trapping by coherent, time-periodic waves}
Theorem~\ref{D} detects persistent oscillations through averaged
Fourier power, which discards the common spatial phase of each
moving pair. Theorem~\ref{E} requires the rescaled field to follow
a single prescribed periodic force at the same positions and
times, so the construction must also control the wave's phase.
We use a fixed time-periodic waterbag as the reference wave and
prepare a smooth approximation to its distribution.

Theorem \ref{E} uses our inverse echo programming methods to engineer a nonlinear phase-space roll-up: pairs of rapidly moving echoes are chosen so that their linear effects average away, while resonant quadratic interactions generate a prescribed velocity shear \(w\mapsto w+S(x)\); this shear rearranges carefully encoded, velocity-separated incoming populations into the approximate waterbag. The associated potential wells then trap particles into rotating phase-space structures, which we prove that the Vlasov–Poisson solution tracks for an increasing number of periods.
This kind of `roll-up' into `electron-hole configurations' (note the sign of the waterbag solution) is commonly observed in various simulations of Vlasov-Poisson \cite{manfredi,brunetti,carril} and inviscid damping in fluid mechanics \cite{stuart,singlewave}.

For the two wells we use the moving coordinates
$y=x-\sigma s-\pi$ and $p=(w-\sigma)/\sqrt\alpha$, $\sigma=\pm1$.

\begin{main}[Long-time trapping by time-periodic waves]\label{E}
Fix the reference wave above and $0<\eta<1$. In each row below
there is a $\beta>0$ such that, with
$a=\varepsilon e^{-\Lambda^\eta}$ and $n=\lfloor\Lambda^\beta\rfloor$,
one can choose data satisfying \eqref{budget} at $M$ with release
time $T=t_b$ as indicated,
\[
\begin{array}{c|c|l}
 M&\Lambda&\text{release time}\\ \hline
 P&\log(1/\varepsilon)&\text{arbitrarily late}\\
 M_1&\log(1/\varepsilon)&\log T/\log(1/\varepsilon)\to\infty\\
 M_1&\log\log(1/\varepsilon)&T\asymp\varepsilon^{-2}
\end{array}
\]
such that the following holds: \\

\emph{(i) Field tracking.} On each slow period
$I_j=[2\pi j,2\pi(j+1)]$ with $n\le j<2n$,
\[
 \|\mathcal U-U_*\|_{L^2(I_j\times\mathbb T)}\le C_*/n .
\]
On fixed positive fractions of each such period $|E_1|$ exceeds
$\alpha a^2/3$ and falls below $\alpha a^2/8$, respectively.

\emph{(ii) Trapping in both wells.} For each $\sigma=\pm1$ a fixed
set of labels at release has physical area at least $ca\sqrt\alpha$.
Throughout $0\le s\le4\pi n$ its trajectories satisfy
\[
 F\ge M(0)/2,\qquad |y|<2,\qquad c\le\sqrt{y^2+p^2}\le C
\]
in the frame of sign $\sigma$ defined above. On every subinterval
of slow length $l$ the increment of the continuous angle $\arg(y-ip)$
lies in $[c\sqrt\alpha\,l-C,C\sqrt\alpha\,l+C]$.
\end{main}

\begin{remark}
Long-lived field oscillations accompanied by trapped particle
motion have been observed both in simulations of nonlinear Landau
damping \cite{manfredi,brunetti} and in simulations of kinetic
electrostatic electron nonlinear (KEEN) waves following a finite
drive \cite{keen,keenresolution}. Theorem~\ref{E} is in the same
general vein. Here we prescribe a periodic reference field before
choosing the initial data and follow the same particles in both
moving wells for $2n$ periods after release, without external forcing. We do not
identify the solutions with any particular family of waves
observed in simulations, although these do have the pair of counter-propagating populations of electrons that were observed in \cite{brunetti}. 
\end{remark}

Trapping involves the rolling up the distribution function in phase-space, hence, the fine velocity filamentation that forms during phase mixing gets rotated and one expects explosion of $x$-derivatives (which during linear Landau damping, remain uniformly bounded). 
In Corollary~\ref{cor:mean-growth} the echo produces rapid oscillations
in velocity while the pure spatial derivatives remain small. Trapping
can turn velocity oscillations into spatial ones.
The resulting growth persists under every change of coordinates
$x\mapsto x+\Phi(t,v)$, since such translations preserve the
$L^2_{x,v}$ norm of each spatial derivative.

\begin{maincor}[Spatial Sobolev growth during trapping]\label{cor:spatial-growth}
For the data of Theorems~\ref{D} and~\ref{E}, the first two spatial
derivatives are initially $O(\varepsilon)$ in $L^2_{x,v}$ by
\eqref{budget}. In each construction one can choose the data so that
at some time $t$ during the full particle tracking interval,
\[
 \|\partial_x^2(F(t)-\bar F(t))\|_{L^2_{x,v}}
 \gtrsim
 \begin{cases}
 (h/\varepsilon)^{1/2} & \text{in Theorem~\ref{D}},\\
 \varepsilon^{-1/2}\exp(-\tfrac52\Lambda^\eta)
     & \text{in Theorem~\ref{E}, for }T\asymp\varepsilon^{-2}.
 \end{cases}
\]
Both bounds diverge since $h\asymp\varepsilon^{3\beta}$ with
$3\beta<1$ in the first case and $\Lambda=\log\log(1/\varepsilon)$
in the second. For the other two release times
in Theorem~\ref{E}, even the first derivative satisfies
\[
 \|\partial_x(F(t)-\bar F(t))\|_{L^2_{x,v}}
 \gtrsim \varepsilon a^{3/2}T
 \begin{cases}
  1 & \text{for }P,\\
  (\log T)^{-m/2} & \text{for }M_1 .
 \end{cases}
\]
This bound tends to infinity as well. For $P$ it can be made
arbitrarily large at fixed sufficiently small $\varepsilon$.
\end{maincor}

The time in Theorem~\ref{D} need not lie in the shorter interval
$I$ used to measure the field. The proof in
Section~\ref{sec:spatial-growth} uses the rotations to find
velocity excursions and counts how many times a horizontal line
crosses the resulting filaments.

\subsection{Discussion}

\paragraph{Theorem \ref{D} vs Theorem \ref{C}} A phase portrait can show several islands of trapped particles without telling us whether their contributions to the electric field remain in phase. Theorems~\ref{D} and~\ref{E} separate these
two questions. Both follow the same particle labels through many
turns. Only in Theorem~\ref{E} do we prescribe the phase of the
collective field.

\paragraph{Roll-up and trapping.}
In a traveling BGK wave \cite{bgk} the particle Hamiltonian is
autonomous in the wave frame. Closed orbits there describe trapped
particles. The time it takes a resonant particle to turn in the
well also enters O'Neil's analysis of nonlinear damping \cite{oneil}.
For the relation between trapped orbits and electron holes see
Schamel \cite{schamel}. In our problem the negative height of the
waterbag shows a similar electron hole.
Theorems \ref{D} and \ref{E} prove the dynamical formation of electron holes and that the Vlasov-Poisson dynamics shadow them for a long time, as was observed in numerics \cite{manfredi,brunetti}. 
The roll-up is what causes the loss of spatial regularity in Corollary~\ref{cor:spatial-growth}.
Bauer and Schamel \cite{bauerschamel}
observed phase-space vortex formation in simulations of the two-stream
instability and a plasma diode. A related geometry occurs in
fluid critical layers, where closed streamlines form the cat's
eyes of Stuart \cite{stuart}. Balmforth, Morrison and Thiffeault
\cite{singlewave} explain how a common resonant Hamiltonian
description arises in these problems.

\paragraph{Field oscillations and particle motion.}
The simulations illustrate several ways in which a field can
continue to oscillate after trapping sets in. In the KEEN wave
simulations of Afeyan et al.~\cite{keen,keenresolution}, several
appreciable harmonics lock in phase; see 
\cite{dodinfisch} for a discussion. 
In a different setting, Brunetti, Califano and Pegoraro \cite{brunetti} interpreted the late field in a box containing one initial wavelength in terms of two
counter-propagating averaged BGK waves, whereas in a larger box they
observed a sideband instability. The waterbag solutions we use to prove Theorems \ref{D} and \ref{E} seem to most closely resemble these counter-propagating waves. 
We expect there to be large families of waves that are theoretically accessible from arbitrarily small perturbations of stable backgrounds. 

\paragraph{What about infinite time?}
Our theorems provide a number of examples of nonlinear dynamics, but we would generally expect that there are many other potential dynamical behaviors accessible from small data. 
However, our results do not resolve the question of what kinds of dynamics can happen as $t \to \infty$. 
Theorems \ref{D} and \ref{E} are consistent with the simulations of \cite{manfredi,brunetti}, and one does not really expect the solution to be able to Landau damp back to homogeneous equilibrium after being trapped near these traveling waves in general. 
I would generally conjecture that there exists solutions which remain permanently trapped and other solutions which do not (i.e. trap transiently). 
\section{Outline of the proof}\label{sec:outline}
A forward echo cascade proof starts with a small seed and computes the
successive resonances it excites. In the
\hyperref[sketch:B]{proof of Theorem~\ref*{B}} we use the last
impulse to rearrange the spatial average. 
This was also the approach in our previous work \cite{echo} and the corresponding work in fluids \cite{deng2023long}. 
For the
\hyperref[sketch:A]{revival in Theorem~\ref*{A}} we work backwards.
We select a late charge observation and choose a sequence of preliminary nonlinear echo pulses so that unwanted behavior cancels. We call this inverse problem
\emph{echo programming}. This is also used as a crucial step in the proofs of the returns Theorem \ref{windows} and the trapping Theorems \ref{D} and \ref{E}. 

A second design problem arises when we want to follow particles
after the echo. We must specify enough of the distribution at
release to determine its later nonlinear evolution.
Theorem~\ref{thm:program} gives a first answer for a single incoming
harmonic on a fixed slow time interval. A cubic velocity shear then
produces \hyperref[sketch:windows]{repeated returns in Theorem~\ref*{windows}}.
The \hyperref[sketch:D]{many populations of Theorem~\ref*{D}} require
control of a growing array of inputs, while the
\hyperref[sketch:E]{standing wave of Theorem~\ref*{E}} requires
several harmonics and another velocity shear. 

\subsection{Density Volterra equation}\label{sec:charge-observation}
Fix a background $M$ from Section~\ref{sec:intro} and use the free transport
coordinate $z=x-tv$. Write $f(t,z,v)=F(t,z+tv,v)-M(v)$.
Write $\rho=\int F\,dv-1$, the charge density. We take spatial coefficients with
$e^{-ikz}\,dz/(2\pi)$ in the profile and $e^{-ikx}\,dx/(2\pi)$
in physical space, and use
$\widehat f_k(t,\xi)=\int e^{-iv\xi}f_k(t,v)\,dv$.
A bar on a complex coefficient denotes conjugation.
For a spatial frequency $k\ne0$ the observation in the density is the restriction
$\rho_k(t)=\widehat f_k(t,kt)$. 
The charge density satisfies a Volterra equation (see e.g. \cite{BMM})
\[
\rho_k(t) = \widehat f_k(0,kt) + \int_0^t K_k(t-r) \rho_k(r)\,dr -\sum_{\ell\ne0}\int_0^t\frac{k(t-r)}{\ell}\rho_\ell(r)
       \widehat f_{k-\ell}(r,kt-\ell r)\,dr, \label{eq:Volt}
\]
where $K_k(t)$ is the linear response.  
The nonlinear term shows the geometrical structure of the plasma echoes, i.e, $\rho(t,k)$ can feel a strong feedback only from previous interactions where $kt \approx \ell r$ as long as $f$ remains regular. Moreover, it is clear that one could potentially see echo cascades of the form $k \mapsto k-1 \mapsto k-2 ...$. Counting the formal effect of these interactions is what prompted Mouhot and Villani to conjecture Gevrey-3 as the sharp regularity \cite{MV}; see especially the calculations in \cite{echo} which shows that all of such nonlinear interactions happen near the same velocity frequency in the distribution function (like the echoes in 2D Euler \cite{BM13,deng2023long}). 

\subsection{Programming the electric field}
We first explain how echo programming is used to prove
Theorem~\ref{A}, the maximum-strength echo revival.
The goal is to recover a first electric mode of size comparable
to the initial perturbation after a long quiet interval.
Let $\delta$ be a small fixed multiple of $\varepsilon$,
set $L=\delta^{-2}$, and put $T=2L-W$ with $W=3L^{1/10}$.

The goal is essentially an inverse problem: given a prescribed electric field you wish to observe at a later time in a suitably restricted class, can you construct the initial data that approximates that field?  
We first design a small trial field $E^{\rm pr}$ on $[0,T]$.
The transport under this field must accomplish two things. Its charge
through $T$ must match $\partial_xE^{\rm pr}$ to high accuracy, and
the distribution it leaves at $T$ must yield a first density mode of
size $\gtrsim\delta$ after free flight to $2L$. The first condition
allows us to remove the prescribed forcing after a delicate iteration. The second gives a target
for the true evolution after $T$.

We describe the construction for the Lorentzian $P$ first. The
\emph{pump} is the perturbation
$\delta(e^{ix}Q_+(v)+e^{-ix}Q_-(v))$ in the initial distribution,
where $Q_+(v)=(1+iv)^{-p}$ for a fixed sufficiently large integer $p$
and $Q_-=\overline{Q_+}$. On its own, the pump streams with zero charge
in the nonzero modes. 
The transform $\widehat Q_+$ is supported on
the negative half-line and vanishes at the sampled frequency $t\ge0$,
and the negative mode follows by conjugation.
This is the one-sided support mechanism of \cite[Lemma~1.2]{zil}.
Each mode nevertheless
develops significant velocity oscillations on the scale $L^{-1}$ by time $L$.

A \emph{pulse} is one localized contribution to the electric field,
with coefficient $L^{-1}b(u)$ in spatial mode $\ell\ne0$ at time
$cL+u$. with envelope $b$ rapidly decreasing (and we include the conjugate coefficient in mode $-\ell$ to make the field real).  For example, a pulse in mode two near $L$ acts against the negative pump
mode and feeds mode one of the electric field through the nonlinear Volterra equation. 

Two interactions with the same pulse can feed mode three, observed near
$4L/3$. 
The design problem is to cancel the combined contribution of all paths to earlier observations while retaining the one at $2L$.

\paragraph{The tree of pulse interactions.}
In \cite{echo}, we tracked one chain of pulses. However, for the purposes here, we need to treat many pulses and their subsequent nonlinear interactions. 
To see the tree, fix $E^{\rm pr}$ and follow just the part of the
distribution transported from one pump mode. In gliding coordinates
write this part as $\delta G$, with $G(0)=G_0=e^{ib_0z}Q_{b_0}(v)$
for $b_0=\pm1$ and $Q_{\pm1}=Q_\pm$. A pulse with label
$\lambda=(\ell,d_{\rm p})$, center $cL=(d_{\rm p}/\ell)L$ and
envelope $b_\lambda$ acts at time $r$ by the operator
\[
 B_\lambda(r)G
 =-\frac{b_\lambda(r-cL)}{L}\,e^{i\ell(z+rv)}
                 (\partial_v-r\partial_z)G .
\]
Here the envelope can include the time cutoff used in the prescribed
field. Integrating $\partial_tG=\sum_\lambda B_\lambda(t)G$ and
substituting the integral back into itself gives the first terms
\[
 \begin{aligned}
 G(t)={}&G_0+
    \sum_{\lambda_1}\int_0^t B_{\lambda_1}(r_1)G_0\,dr_1\\
 &+\sum_{\lambda_1,\lambda_2}\int_{0<r_1<r_2<t}
       B_{\lambda_2}(r_2)B_{\lambda_1}(r_1)G_0\,dr_1\,dr_2
   +\cdots .
 \end{aligned}
\]
A path is one choice of the ordered list $(\lambda_1,\ldots,\lambda_n)$.
Its term is the integral of
$B_{\lambda_n}(r_n)\cdots B_{\lambda_1}(r_1)G_0$ over
$0<r_1<\cdots<r_n<t$. Appending a pulse extends the path by one edge.

To see what an edge does, apply $B_\lambda(r)$ to a parent term
$e^{imz+i\eta v}h(v)$. The result is
\[
 -\frac{b_\lambda(r-cL)}{L}\,
  e^{i(m+\ell)z+i(\eta+\ell r)v}
  \bigl(h'(v)+i(\eta-rm)h(v)\bigr).
\]
The exponential shows the shift in the two frequencies. If the
parent's gliding velocity frequency is centered at $eL$, we label it
$(m,e)$, and the edge changes that label to
$(m+\ell,e+d_{\rm p})$. The bracket shows the change in amplitude.
At the $i$th interaction, write $\lambda_i=(\ell_i,d_i)$,
$r_i=c_iL+u_i$ and $c_i=d_i/\ell_i$. Keeping the part of
$\eta-r_i m$ of size $L$ gives the leading edge weight
\[
 -iH_i b_{\lambda_i}(u_i),\qquad
 H_i=\sum_{j<i}d_j-c_i\Bigl(b_0+\sum_{j<i}\ell_j\Bigr).
\]
The velocity derivative supplies the factor $L$ that cancels the
$L^{-1}$ in the pulse. The leading amplitude along a path is formed
by multiplying these edge weights under the ordered time integral.

Starting at $(b_0,0)$, the final label is
\[
 (k,d)=\Bigl(b_0+\sum_i\ell_i,\sum_i d_i\Bigr).
\]
The density samples frequency $kt$. The accumulated shift is
$\sum_i\ell_i r_i=dL+\sum_i\ell_i u_i$, so the leading density
integrand contains the pump transform
$\widehat Q_{b_0}(kt-dL-\sum_i\ell_i u_i)$.
For $k>0$ this puts the candidate echo near $dL/k$.
Distinct paths with the same final label contribute to the same
observation. From the negative pump root $(-1,0)$, a single
mode-four interaction at $L$ and two successive mode-two
interactions at $L$ both reach $(3,4)$ and feed the echo near
$4L/3$.

At the last interaction $H_n=d-kc_n$, so a pulse tied with the
observation contributes zero at leading order. Now consider a block
of pulses centered at the same time $cL$. Each pulse in the block
has $d_i=c\ell_i$, so its edge leaves the combination $e-cm$
unchanged, since
\[
 (e+d_i)-c(m+\ell_i)=e-cm.
\]
This combination is $H_i$ at every interaction in the block,
regardless of which pulse comes first. Write $H$ for this common
value. At fixed $(z,v)$, the sum of the leading multipliers of the
pulses in the block is
\[
 A(r)=-iH\sum_{\lambda=(\ell,d_{\rm p})}
             b_\lambda(r-cL)e^{i\ell(z+rv)},
\]
where the sum is over pulse labels in the block. Summing over
pulse choices at each of $n$ successive interactions gives the
symmetric product
$\prod_{j=1}^n A(r_j)$. If $J$ is the time interval for this block,
each of the $n!$ orderings contributes equally to the integral over
$J^n$. Thus
\[
 \int_{\substack{r_1<\cdots<r_n\\r_j\in J}}
       \prod_{j=1}^n A(r_j)\,dr_1\cdots dr_n
 =\frac{1}{n!}\left(\int_J A(r)\,dr\right)^n .
\]
Summing over the number of interactions gives the exponential series.
Section~\ref{sec:echo-time-ordering} develops
the ordered expansion in detail. In particular,
Proposition~\ref{prop:echo-grid-prescribed-expansion} justifies
the calculation even for distinct rational centers arbitrarily
close together.

\paragraph{Choosing the common-pulse phase.}
Place all leading pulses at $L$ and write their scaled field envelope as
\[
 \mathcal E_0(u,x):= \sum_i b_i(u)e^{i\ell_i x}.
\]
Thus the leading pulses contribute $L^{-1}\mathcal E_0(t-L,x)$
to the trial field before the time cutoff. A free trajectory
with velocity $v$ that passes through angle $y=z+Lv$ at time $L$
is at $y+uv$ at time $L+u$. We define the phase by integrating the
scaled field along this trajectory,
\[
 \begin{aligned}
 I(y,v)&:=\int_{\mathbb R}\mathcal E_0(u,y+uv)\,du 
       =\sum_i e^{i\ell_i y}\int_{\mathbb R}b_i(u)e^{i\ell_iuv}\,du .
 \end{aligned}
\]
The conjugate modes make $\mathcal E_0$, and hence $I$, real.
For the negative pump root, $H=1$, so the multiplier above is
$A(L+u)=-i\mathcal E_0(u,y+uv)$. Its integral over the uncut pulse
envelopes is $-iI(y,v)$. The ordered integral therefore gives
$Q_-e^{-iy}(-iI)^n/n!$ after summing the paths of length $n$.
Summing over $n$, the full leading output
in the angle $y$ is $Q_-e^{-iy}e^{-iI}$. The positive pump root
would give $d=k-1$ for $k>0$, placing its observation before the
pulses. For the negative root we have $d=k+1$, and mode $k>0$
is read near $(1+1/k)L$. In the proof of Theorem~\ref{A}, we use the
$k=1$ observation at $2L$ as the target after free flight from $T$.
An order-$\delta$ signal in this test gives an order-$\delta$
first electric mode for the true evolution at some
$t_*\in[T,2L]$, as shown in Section~\ref{sketch:A}.
We therefore want the coefficient of
$e^{2iy}$ in $e^{-iI}$ to survive and every higher positive
harmonic to vanish. Multiplication by $e^{-iy}$ shifts the second
harmonic to mode one, while higher harmonics would produce earlier
echoes.

Let $q(v)$ be the desired coefficient of $e^{2iy}$ in $e^{-iI}$, which for Theorem \ref{A} we take $q(v)=\theta e^{-v^2}$ with $0<\theta\ll1$. To keep $I$
real, start from $1+q(v)e^{2iy}$ and divide by its conjugate.
The reciprocal of the conjugate has a geometric series with
constant term one and all other modes negative even integers.
This gives the constraint: 
\begin{equation}\label{outline-phase}
 e^{-iI(y,v)}=\frac{1+q(v)e^{2iy}}{1+\overline{q(v)}e^{-2iy}} .
\end{equation}
The quotient has modulus one, and its logarithm continuous from
$q=0$ determines $I$. Fourier inversion in $v$ then gives the
leading pulse envelopes. The quotient's only strictly positive
harmonic is the second, with coefficient $q$. In particular the
paths feeding, e.g. $(3,4)$, must sum to zero. At the terminal observation
the remaining coefficient is $Q_-q$.

\paragraph{How a correction pulse changes the charge.}
The phase choice $I(y,v)$ cancels the order-$\delta$ charge before the desired echo. To make the electric field arise self-consistently from Vlasov-Poisson, we need corrections. 
The trial field itself is of size
$L^{-1}=\delta^2$, so at the next order we must match the
transported charge $\rho^{\rm pr}_k(t)$ to $ikE^{\rm pr}_k(t)$.
The background response enters at this order as well.

We organize the mismatch $\rho^{\rm pr}_k(t)-ikE^{\rm pr}_k(t)$
by the echo centers introduced above. An \emph{interior observation}
$(k,d)$ means the density in mode $k>0$ near the time $t=dL/k$,
with $0<d<2k$ so that the center lies strictly between $0$ and
$2L$. We match a whole profile in the offset $\xi=kt-dL$ around
each such center. The label $(1,2)$ is reserved for the terminal
free-flight test at $2L$, where we want the nonzero signal.

To change the charge profile at $(k,d)$, we can add a small
pulse earlier, at time $dL/(k+1)$ in mode $k+1$ (recall \eqref{eq:Volt}). Acting on the
negative first pump mode, this pulse gives exactly the label
$(k,d)$. The pulse envelope is the unknown we tune to cancel the
mismatch near that center.
Write $Y_{\ell,e}(v)=\int b(u)e^{i\ell uv}\,du$ for the velocity
symbol of a correction pulse centered at $(e/\ell)L$. To express
the charge profile $h(\xi)$ in the same variable $v$ as the pump
and the pulse symbol, take its inverse Fourier transform in the
offset $\xi=kt-dL$,
\[
 \widetilde h(v)=\frac{1}{2\pi}\int_{\mathbb R}
                       h(\xi)e^{i\xi v}\,d\xi .
\]
In this form the direct response to the pulse is the product
\[
 -iQ_-(v)\frac{d}{k+1}Y_{k+1,d}(v).
\]
For example, to correct mode two near $L/2$, we add a pulse in
mode three near $L/3$. Dividing by the multiplier in the direct
response gives an envelope for this one observation. The same
pulse can also combine with the leading pulses and change the
charge at other centers. The remaining problem is to choose all
the envelopes together so that their combined response cancels
the mismatch at every earlier echo center.

\paragraph{Choosing the correction pulses on the rational grid.}
The rational grid is the set of labels $(k,d)$ for observations
near $dL/k$. At a fixed order in $\delta$, the map from correction
pulse envelopes to the corresponding charge profiles consists of
the direct responses above and the interactions with the leading
pulses. The latter are small with $\theta$ and can only reach
observations after $L$. A correction at
$(\ell,e)$ together with leading pulses of total mode $j$
reaches $(k,d)=(b_0+\ell+j,e+j)$, since each leading pulse has
equal mode and frequency labels. Compensating for this extra
response by the direct rule calls for a pulse at $(k+1,d)$, whose
index difference is $(\ell-e)+b_0+1$. The condition $d>k$
puts that difference between $\ell-e$ and zero. Thus repeated
compensation stays within a bounded range of index differences.
Once we divide out the direct response at each center, each
successive correction is at most $O(\theta)$ times the preceding
one in the same weighted norm, so the corrections shrink
geometrically.
Lemma~\ref{lem:echo-grid-inverse} proves that the resulting Neumann
series converges in exponentially weighted norms and gives a
right inverse for the full array of profiles at $0<d<2k$.

At each new power of $\delta$, the new envelopes enter through
this same linear map, and the lower-order choices determine the
mismatch they must cancel. Repeating the grid solve gives a trial
field with a Poisson mismatch as small as any fixed power of
$\delta$ and preserves the leading terminal coefficient $Q_-q$.
This leaves a small mismatch as a function of time through $T$.

\subsection{Matching the full charge history}
To recover the unforced evolution, we need Poisson's equation
throughout $[0,T]$. The grid solve chose pulse envelopes to cancel
successive coefficients near the echo centers. Here the target is
the entire remaining charge mismatch as a function of time, and
the correction acts on the initial distribution. We require it to
preserve the initial spatial average at each velocity. Unlike the
final-state problem in \cite{waveop}, the observation constraint
is a history over a finite time interval.

\paragraph{The Lorentzian equilibrium.}
Keep the trial field $E^{\rm pr}$ from the grid solve fixed.
Choose a correction $h$ to the initial data whose transported charge
equals the prescribed Poisson charge minus the charge from the grid solve.
Let $(X_t,V_t)(x,v)$ denote the characteristic flow under
$E^{\rm pr}$ from the initial label $(x,v)$. The charge observed
from $h$ is
\[
 (\mathcal A h)_k(t)=\iint e^{-ikX_t}h(x,v)\,\frac{dx}{2\pi}\,dv .
\]
First consider zero field, where $X_t=x+tv$ and the observed
charge is $\widehat h_k(kt)$. Given a target history
$y=(y_k)_{k\ne0}$ on $[0,T]$, extend it smoothly in time to a
compactly supported history on $\mathbb R$. We use the same symbol
for the extension. The \emph{free lift} is the initial perturbation
whose free transport produces this history. Its Fourier
coefficients are given by
\[
 (\mathcal L_0y)_k(v)=\frac{|k|}{2\pi}
                \int_{\mathbb R}y_k(r)e^{ikrv}\,dr
 \quad(k\ne0),\qquad
 (\mathcal L_0y)_0=0 .
\]
Indeed, the spatial integral in the observation selects mode $k$.
In that mode the remaining phase is $e^{ik(r-t)v}$. In Fourier
inversion the integral of this phase in $v$ acts as
$2\pi\delta(r-t)/|k|$, where $\delta(r-t)$ is the Dirac mass
at $r=t$. The prefactors cancel, and the $r$ integral evaluates
the target at the observation time, giving $y_k(t)$.

Let $f=(f_\ell(r))_{\ell\ne0}$ be the unknown time profile we
feed into the lift to produce the target charge history $y$.
The \emph{lift along the prescribed characteristics} uses
the position $X_r(x,v)$ in place of the free-flight position
$x+rv$,
\[
 (\mathcal L f)(x,v)=\sum_{\ell\ne0}\frac{|\ell|}{2\pi}
             \int_{\mathbb R} f_\ell(r)e^{i\ell X_r(x,v)}\,dr .
\]
The lift integrates out $r$, so its output is a function of the
initial labels $(x,v)$. The correction is applied at time zero,
with the trial field held fixed. To see which charge this
candidate initial correction produces,
apply $\mathcal A$ at time $t$. The lift uses the position at $r$
and the observation uses the position at $t$, giving the joint
phase $\ell X_r-kX_t$. For $r\ne t$, change the initial
variables $(x,v)$ to the position $x_t=X_t(x,v)$ and the average
velocity $w=(X_r-X_t)/(r-t)$ between the two times. Then
\[
 e^{i\ell X_r-ikX_t}
   =e^{i(\ell-k)x_t}e^{i\ell(r-t)w}.
\]
In these variables the phase has the same form as in the free
calculation. The unit part of the change-of-variables Jacobian
gives the free Fourier inversion again, with the $x_t$ integral
selecting $\ell=k$ and the $w$ integral evaluating the history at
$r=t$. The nonconstant part of the Jacobian gives an error.

The initial correction is $h=(1-\Pi)\mathcal L f$, where
$\Pi\mathcal L f$ is the initial spatial average. Subtracting it
preserves the marginal at every velocity.
The equation to solve for the input history $f$ is therefore
$\mathcal A(1-\Pi)\mathcal L f=y$ on $[0,T]$. In
Lemma~\ref{lem:echo-chord-control}, smallness of
$T\int_0^T\|E^{\rm pr}(r)\|\,dr$ in a spatial analytic norm
controls both the Jacobian error and the effect of the projection
on the observed charge. Thus the map from the input history $f$
to its observed charge is the identity plus a small error, and
iteration gives the input that produces $y$ exactly.
The regularity needed for the lift is fixed by the initial Sobolev
budget. For example, already in the free lift a velocity derivative
of $e^{i\ell(x+rv)}$ brings down $i\ell r$, so derivatives of the
initial correction can grow with the length of the history. To
bound the correction through Sobolev order $\sigma$, the lift
estimate \eqref{eq:chord-control-cost} uses the residual and its
time derivatives through order $m=\sigma+4$, with a factor
$T^{m+1}$. The grid steps raise the order of smallness in $\delta$
of all these residual norms. If we make them $O(\delta^{N+1})$,
then, since $T\asymp\delta^{-2}$, the weighted Sobolev norm of
the correction is bounded by
\[
 C T^{m+1}\delta^{N+1}
 \lesssim \delta^{N+1-2(m+1)} .
\]
We choose $N$ large enough for this to be $o(\delta)$. Thus a
finite number of grid steps, chosen for the desired Sobolev order,
keeps the initial correction within the small-data budget while
it matches the charge history exactly.

\paragraph{Choosing the Gaussian pulse envelopes.}
For the Gaussian we still solve on the grid first, to make the
Poisson mismatch smaller than any prescribed algebraic power.
In the subsequent correction of the full charge history, we
adjust the trial field and the initial data together.
A Gaussian envelope precludes the same nonzero one-sided pump
by analyticity of its transform. We let $M_{1/2}(1+2\delta\cos x)$
evolve through an early interval of length $\tau=L^{1/10}$.
Here we use analytic damping and profile estimates
\cite{BMM,gnr}. The initial $k=1$ spatial Fourier coefficient
is $\delta M_{1/2}(v)$. After factoring out free flight in
the coordinate $z=x-tv$, the linearized profile tends to a
limiting profile whose $e^{iz}$ Fourier coefficient is $\delta Q(v)$,
where
\[
 Q(v)=\frac{3M_{1/2}(v)}{3+2ivA(v)},\qquad
 A(v)=\int_0^\infty e^{-r^2/4+irv}\,dr .
\]
The profile it describes supplies the pump for the
late echo, with coefficient $\delta\overline{Q(v)}$ in the negative first mode at linear order.
The function $Q$ is nonzero at zero but decays rapidly in the
tails, where dividing a charge error by $Q$ can require a large
correction. We introduce a cutoff so that $q$ in \eqref{outline-phase} is supported on a bounded set, 
where $Q$ is bounded away from zero. Outside that support the
leading phase vanishes. At a fixed frequency label $d$, let
$X_k$ denote the envelope symbol of the correction pulse in mode
$k$ centered at $dL/k$, and let $Y_k$ be the residual profile
we want the correction to match, in the normalization of
Lemma~\ref{lem:maxwellian-grid-switch}. Two pulses contribute to
this equation. The pulse in mode $k$ changes both the charge
produced by the homogeneous Gaussian background and the charge
required by Poisson's equation. The coefficient $B_k$ combines
these same-mode effects. The pulse in mode $k+1$ acts on the
negative first pump mode and feeds the same observation in mode
$k$, with a coefficient proportional to $\overline Q$. After
dividing by $B_k$, the equation is
\[
 X_k+r_kX_{k+1}=Y_k/B_k,\qquad
 r_k=-i\overline{Q}d/(\delta(k+1)B_k),\qquad
 |r_k|\asymp |Q|d/(\delta k^3).
\]
Where $|r_k|$ is small, we solve for $X_k$ in terms of $X_{k+1}$.
Where $|r_k|$ is large, we solve for $X_{k+1}$ in terms of $X_k$,
using the small reciprocal $1/r_k$. This change of direction
avoids dividing by the small pump coefficient in the tails
(Lemma~\ref{lem:maxwellian-grid-switch}).

\paragraph{Correcting the Gaussian charge history.}
Here we vary the trial field and the initial distribution together
to make the remaining mismatch small enough for comparison with
the unforced evolution. A correction that is small in a
polynomially weighted norm can still overwhelm the Gaussian
in its tails, so the initial correction must be very well localized in
velocity to preserve positivity. The field adjustment accounts
for the charge mismatch left by the localized lift. In turn,
changing the field changes the transported charge, and the
initial correction compensates for this response. For a particle
with initial position and velocity $(x_0,v_0)$, define its
gliding coordinates at time $\tau$ by
\[
 (z,v)=\Gamma_\tau(x_0,v_0)
 =\bigl(X_\tau(x_0,v_0)-\tau V_\tau(x_0,v_0),\,
        V_\tau(x_0,v_0)\bigr).
\]
The original velocity in these coordinates is
$W_0=\pi_v\circ\Gamma_\tau^{-1}$, where $\pi_v(x_0,v_0)=v_0$.
Thus $W_0(\Gamma_\tau(x_0,v_0))=v_0$. The correct marginal condition is
$\int h\psi(W_0)\,dz\,dv=0$ for every test function $\psi$.
For early inputs we take a derivative in the initial spatial
coordinate. For late inputs we pair a correction with the negative
of its pushforward by
$(z,v)\mapsto(R(z,v),v)$, where $W_0(R,v)=W_0(z,v)$.
Why is there a useful second point on the fiber? Up to an exponentially small tail, the first variation
of $W_0-v$ is $-2\delta\Re(e^{iz}K(v))$, where
$K=-iA/(3+2ivA)$. Reflection about an extremum preserves this
sinusoid. Dividing the difference of the two velocities by
$e^{iR}-e^{iz}$ removes the trivial solution even at the extrema.
The quantitative construction in Lemma~\ref{lem:maxwellian-reflected-chord}
gives $R_z=-1+O(\delta)$. To see the effect on the charge, consider
the free-flight phases of an input in mode $\ell$ at time $s$.
The direct term has phase $e^{i\ell(z+sv)}$. Observing it in mode
$\ell$ at time $t$ leaves the velocity phase $e^{i\ell(s-t)v}$,
which stops oscillating at the target time $t=s$. Reflection
reverses the spatial frequency while retaining the velocity
modulation. The reflected term therefore matches mode $-\ell$
and leaves the velocity phase $e^{i\ell(s+t)v}$ in this model.
For positive late $s$ and $t$, that phase remains oscillatory,
so the reflected term preserves the initial marginal as part of
the pair while contributing only a small error to the late charge
observation.

The two corrections affect the charge in different ways. Let
$d=(d_k(t))_{k\ne0}$ on $[0,T]$ specify the change to the trial
field, whose mode $k$ changes by $d_k/(ik)$. With the initial
distribution held fixed, $\mathcal R d$ is the first variation
of its transported charge in response to this force change. We
compute that response on the enlarged time interval used in
Lemma~\ref{lem:maxwellian-reflected-chord}, and write $\mathcal J$
for restriction from that interval to $[0,T]$.

For a history $f$ on the enlarged interval, $\mathcal H f$ is
the candidate correction to the initial distribution, expressed
in the gliding coordinates $(z,v)$. This is the lift built from
the spatial derivative for early inputs and the reflected pair
for late inputs, so it preserves the original velocity marginal.
It also uses a smoothed velocity cutoff
\[
 \chi(v)=\bigl(\gamma_\delta*\chi_0(\cdot/V)\bigr)(v),
 \qquad V=C_0\sqrt{\log L},
\]
where $\chi_0$ is smooth and even, equals one on $[-1,1]$ and
vanishes outside $[-2,2]$, and $\gamma_\delta$ is the centered
Gaussian density of standard deviation $\delta$. Thus $\chi$
retains velocities of size up to about $V$ and suppresses
velocities beyond about $2V$. The operator
$\mathcal A$ reads off the charge this correction produces under
the fixed trial field,
\[
 (\mathcal A h)_k(t)=\iint e^{-ikX_t(z,v)}
                       h(z,v)\,\frac{dz}{2\pi}\,dv,
 \qquad 0\le t\le T .
\]
Under free transport, a particle of velocity $v$ contributes
the time phase $e^{-ikvt}$ to the charge in mode $k$. Its temporal
frequency has magnitude $|kv|$, so the velocity cutoff becomes
the temporal multiplier $\chi(\omega/k)$, using evenness of
$\chi$. The comparison operator $\mathcal C$ extends the history
by zero, applies this multiplier in each mode $k$, and restricts
the result to $[0,T]$. It is a low-pass filter with transition
from about $|k|V$ to $2|k|V$ in temporal frequency.

Changing the field gives the charge response $\mathcal J\mathcal R d$.
Subtracting $\mathcal H\mathcal R d$ from the initial distribution
subtracts the observed charge $\mathcal A\mathcal H\mathcal R d$.
Although $\mathcal R$ has a bound of order $\delta^{-1}$,
the net response of these two changes is
\[
 (\mathcal J-\mathcal A\mathcal H)\mathcal R
 =(\mathcal J-\mathcal C)\mathcal R+(\mathcal C-\mathcal A\mathcal H)\mathcal R.
\]
The first term measures the part of the force response discarded
by the filter, which is $o(1)$ in operator norm as
$\delta\to0$ (equivalently $L=\delta^{-2}\to\infty$), with the
pulse size parameter $\theta$ fixed. The second term
measures how closely observing the lift reproduces the filtered
history. In the same limit, that error is $o(\delta)$ before composition with
$\mathcal R$, so it remains $o(1)$ after the $O(\delta^{-1})$
amplification.

\paragraph{Removing the remaining applied field.}
We compare the transport under the corrected trial field with the
unforced Vlasov--Poisson solution from the same initial data.
The error driving this comparison is the difference between the
trial field and the Poisson field of its own transported density.
For the Lorentzian this difference was set to zero, so the
prescribed transport already solves Vlasov--Poisson through $T$.
For the Gaussian a small difference remains, and we need to bound
how much it changes the solution over the long interval $[0,T]$.

Lemma~\ref{lem:maxwellian-chord-stability} treats the homogeneous
Maxwellian response using its bounded linear inverse. The remaining
response involves the $O(\delta)$ perturbation of the background.
A velocity kick at time $s$ changes the position sampled by the
charge at time $t$ by a factor proportional to $t-s$. In the
comparison estimate this gives a factor $C\delta(t-s)$. The time
weight $e^{-A\delta t}$ inserts the relative weight
$e^{-A\delta(t-s)}$ into this response, so
\[
 C\delta\sup_{r\ge0}r e^{-A\delta r}\lesssim A^{-1}.
\]
Taking $A$ large makes this contribution small enough to absorb.
Converting the resulting weighted bound back to the ordinary
field error through $T$ multiplies it by at most
$e^{A\delta T}\le e^{C\sqrt L}$, since $T\le2L$ and
$\delta=L^{-1/2}$.

A residual of any fixed algebraic order in $L^{-1}$ is too large
for this estimate. We therefore multiply the remaining density
mismatch by a bookkeeping parameter $\zeta$ and seek polynomial
corrections to the force and initial data,
\[
 u(\zeta)=\sum_{j=1}^N\zeta^j u_j,\qquad
 h(\zeta)=\sum_{j=1}^N\zeta^j h_j,\qquad
 N=\left\lfloor\sqrt{L/\log L}\right\rfloor .
\]
Degree $j$ means the coefficient of $\zeta^j$. At degree one
the coupled inverse acts on the original mismatch. At degree $j>1$
it acts on the mismatch generated by products of earlier corrections
whose degrees add up to $j$. For example, at degree three a
quadratic interaction can combine degrees one and two, and a cubic
interaction can combine three degree-one terms. The physical
correction corresponds to $\zeta=1$, since the factor $\zeta$
then restores the full original mismatch. To use the truncated
expansion there, we need an analytic remainder estimate.

Expanding each earlier correction recursively gives a tree with
$j$ leaves, each representing one copy of the original mismatch.
Each internal vertex combines at least two inputs, since the
linear response is handled by the coupled inverse. If there are
$b$ internal vertices then there are $j+b-1$ edges and at least
$2b$ edges, giving at most $2j-2$ in total. Thus the polynomial
costs of the interactions grow at most like $L^{Cj}$. We can
absorb this cost by making the original mismatch sufficiently
small at each leaf using the algebraic grid solve. Restricting
spatial frequencies to $|k|\le K_j=L^{50}j^4$ requires a separate
nonstationary phase estimate (Lemma~\ref{lem:maxwellian-correction-bands}).
At each degree restrict the input bands, cut off the lift in
the gliding velocity $v=\dot X_\tau$, and use these cut inputs at
higher degrees. The cutoff is inside the initial spatial derivative
for early inputs. The early change of velocity is bounded, so this
also bounds the support in the original velocity $W_0$ and allows
comparison with the positive Gaussian.
Proposition~\ref{prop:maxwellian-positive-preparation} supplies
this estimate. The coefficients are small enough that the
polynomial corrections remain small even for complex
$|\zeta|\le L$. The spatial frequency bounds control the
perturbed force on a narrow complex strip in position. The
characteristic integral equation then gives holomorphic
dependence on $\zeta$ on the disk, and the charge observations
in the retained modes are uniformly bounded there.
Cauchy's estimate bounds a Taylor coefficient of degree $j$
by a multiple of $L^{-j}$, so at $\zeta=1$ the sum beyond degree
$N$ is exponentially small in $N\log L$. The omitted spatial
modes are estimated separately. With the chosen $N$, the
resulting residual $\exp(-c\sqrt{L\log L})$ remains smaller than
any inverse power of $L$ after multiplication by $e^{C\sqrt L}$.

\subsubsection{Proof sketch for Theorem~\ref{A}}\label{sketch:A}
Now we briefly sketch how to complete the proof of Theorem \ref{A}. 
We stop prescribing the field just when the distinction between observing the charge and observing the distribution becomes useful.
At $T$ the charge is small, but the distribution still contains
the first harmonic selected by \eqref{outline-phase}. In the Lorentzian
case the chord inverse method corrects the earlier charge exactly. In the
Gaussian case we compensate the early motion by the reflected lift method
and make the residual small enough to remove the applied force.
Both corrections preserve the initial marginal and change the
terminal free observation by $o(\delta)$.

Let $R_{\rm free}$ be the modulus of the first density coefficient
after free flight from $T$ to $2L$. We have $R_{\rm free}\gtrsim\delta$.
Testing the true evolution against the freely transported first
harmonic, Lemma~\ref{lem:echo-short-restart} expresses the free
trace as $iE_1(2L)$ by Poisson's equation, plus the background's
linear response to $E_1$ along the flight and an $o(\delta)$
remainder. The response kernel is $u\widehat M(u)$, so its
$L^1$ norm bounds that contribution by a constant times the
maximum of $|E_1|$ on the flight interval. Thus
\[
 R_{\rm free}\le
 \left(1+\int_0^\infty u|\widehat M(u)|\,du\right)
 \sup_{T\le t\le2L}|E_1(t)|+o(\delta).
\]
Since $R_{\rm free}\gtrsim\delta$, this forces the maximum of
$|E_1|$ on $[T,2L]$ to be at least a constant times $\delta$,
giving the required $t_*$. The linear
evolution from the corrected data has no comparable signal there.
For $P$ the original wave gives zero charge and for $M_{1/2}$ the
initial cosine has already damped. In both cases the correction
contributes $o(\varepsilon)$ to the linear field. Section~\ref{sec:return}
proves this with an initially field-free interval. Section~\ref{sec:gauss}
proves the Gaussian bounds on the later interval $[\tau,T]$,
including the $O(\delta^2)$ bound on the total impulse.

\subsection{A forward cascade and the spatial average}
Theorem~\ref{B} asks for an order-$\varepsilon$ rearrangement of the
spatial average accompanied by a field return of size $L^{-1}$
and, for a separate choice of Maxwellian data, an unstable frozen
average while the first electric mode stays small.
We amplify a small seed through a forward echo cascade and use
the final field pulse to create fine velocity oscillations in
the spatial average, which in the Maxwellian instability
construction produce a growing root of the frozen dispersion relation. 

Fix $b>1$, let $L=\varepsilon^{-b}$ and
let $\beta$ be a small fixed multiple of $\varepsilon$. In the
Lorentzian construction the initial distribution is
\[
 F(0,x,v)=P(v)
  +2\beta\operatorname{Re}\!\bigl(e^{ix}Q(v)\bigr)
  +2a\operatorname{Re}\!\bigl(e^{irx+iLv}S(v)\bigr).
\]
Here $Q$ and $S$ are fixed velocity envelopes as in
\eqref{eq:ordered-echo-data}. The first perturbation is the pump
in modes $\pm1$. The second is the seed, of amplitude $a$, in
modes $\pm r$, with $r$ chosen independently of $\varepsilon$.
The factor $e^{iLv}$ shifts the velocity Fourier transform of
the positive seed mode to frequency $L$. Under free flight its
density in mode $r$ is $a\widehat S(rt-L)$, localized near $t=L/r$.
The field from this first seed observation interacts with the
negative first pump mode and feeds mode $r-1$ near $L/(r-1)$,
and so on.
Writing $B=\beta L$, each transfer gains a factor comparable to
$B$ at fixed frequencies. Indeed for reception in mode $k$ at
$t=L/k$ and emission in mode $k+1$ at $u=L/(k+1)$,
\[
 \frac{k(t-u)}{L(k+1)^2}=\frac1{(k+1)^3}.
\]
Here one denominator comes from Poisson and one from integration
in the emission variable $(k+1)u-L$. This descent is closely
related to the echo chains in \cite{echo}. Choosing the seed
amplitude $a$ comparable to $\theta/(LB^{r-1})$ costs
$O(\theta L^{m-1}B^{1-r})$ in the initial norm. Given $m$ we can
make this $o(\varepsilon)$
by increasing $r$, keeping the final impulse of size $\theta/L$
for a small fixed $\theta$.

\subsubsection{Proof sketch for Theorem~\ref{B}}\label{sketch:B}
The construction in \cite{echo} detects a late field by tracking
an approximate distribution in Sobolev norms. Here we sum the
ordered interactions directly in the density, which avoids
estimating velocity derivatives of filaments that do not
contribute to the density and gives the signed impulse of the
last field pulse that rearranges the spatial average.
For a fixed trial field we sum the density contributions of all
time-ordered sequences of a given length, then solve for the
self-consistent field by a fixed-point argument
(Proposition~\ref{prop:echo-ordered-density}).

The same last pulse gives both bounds in part~(i) of
Theorem~\ref{B}. For the field bound, choose a fixed $D$ large
enough that the signed integral of $E_1$ over $[L-D,L+D]$ has
a nonzero leading coefficient of size $\theta/L$, by
\eqref{eq:echo-terminal-pulse} for $P$ and the final pulse estimate
in Theorem~\ref{thm:unit-maxwellian-rearrangement} for $M_1$. The interval
has fixed length $2D$, so this gives
$\sup_{|t-L|\le D}|E_1(t)|\gtrsim\theta/L$.
For the rearrangement bound, follow the gliding coordinate
$x-tv$ backwards from $H=L+D$. Along a characteristic its
derivative is $-tE$, so the relevant integral is the
time-weighted impulse up to $H$. For the Lorentzian, its leading
approximation along free flight is $\int_0^H tE(t,y+tv)\,dt$,
where $y=x-Hv$, as in \eqref{eq:echo-terminal-map}. We choose $D$
so this impulse also has a nonzero leading first harmonic.
Because the last pulse occurs near $t=L$, the factor $t$
turns the field impulse of size $\theta/L$ into a displacement
of order $\theta$. Pairing with the conjugate low mode leaves
$-2\beta\theta\Re(e^{iLv}A(v))$ in the mean, with $A(0)\ne0$,
as computed in \eqref{eq:gliding-harmonics}.
A smooth cutoff near zero times $e^{-iLv}$ isolates this term. Fixing
$\theta$ small absorbs the $O(\beta\theta^2)$ error and gives
the order-$\varepsilon$ lower bound. Pairing the same displacement
with the positive first mode instead sends the oscillation into
the second harmonic of the gliding profile. The competing interaction
$3-1=2$ is smaller since the third pulse has two fewer amplification
steps. In both harmonics the test costs $O_s(L^{-s})$ in $H^{-s}$,
giving the factor $L^s$ in Corollary~\ref{cor:mean-growth}. For $M_1$
we first pull the seed back through the early flow as in
Proposition~\ref{prop:maxwellian-compensated-entrance}, since the
initial velocity change would otherwise cause a phase error of
order $B$.

For part~(ii) we choose different Gaussian data, reducing $\theta$
to $B^{-1+\nu}$ with $\nu>0$ small. This allows us to follow the
filament for a further time comparable to $L$. To see why the
smaller filament still affects the spectrum, recall that for an
integrable profile $q$ and $\Re\zeta>0$,
\[
 \int\frac{q(v)}{(\zeta+iv)^2}\,dv
   =\int_0^\infty u e^{-\zeta u}\widehat q(u)\,du .
\]
The modulation contributes near $u=L$. At
$\zeta=(\nu\log B+z)/L$ its factor $\beta\theta L e^{-\zeta L}$
is exactly $e^{-z}$. The limiting dispersion function has the
form $2-2\pi A_*e^{-z}$ with $A_*\ne0$. Uniform control on a
circle around a simple zero gives the continuous frozen root.
The smallness of the actual field follows separately by combining
an integral bound with a bound on its time derivative.
Section~\ref{sec:mean} gives both arguments.

\subsection{Releasing a narrow velocity layer}
The trapping constructions of Theorems~\ref{D} and~\ref{E} start
by programming the echo to form a signed perturbation concentrated
on a narrow velocity scale at a late release time. Here we explain
how to prescribe a first-harmonic layer and how its screened
evolution controls the field and particle paths after release.
This preparation also gives the starting point for the repeated
field returns of Theorem~\ref{windows}.

Use \eqref{scales} with $a$ a fixed multiple of $\varepsilon$.
In slow time $s=a(t-t_b)$, write the rescaled distribution as
\[
 a^{-1}F(t_b+s/a,x,aw)=M_a(w)+h(s,x,w)+f(s,x,w),
 \qquad M_a(w)=a^{-1}M(aw).
\]
Here $f$ is the signed layer prepared at release and carried
along the rescaled characteristics. The sum $M_a+h$ is the
background carried along those same characteristics, so $h$
measures the change in the background caused by the field.
In the model split of \eqref{eq:layer-limit-split}, the two
terms start at $f(0)=g_0$, the prepared layer profile, and
$h(0)=0$. With $\mathcal U$ the rescaled field, they satisfy
\[
 \begin{aligned}
 (\partial_s+w\partial_x+\mathcal U\partial_w)f&=0,\\
 (\partial_s+w\partial_x+\mathcal U\partial_w)h&=-\mathcal U M_a'(w),
 \qquad \partial_x\mathcal U=\int_{\mathbb R}(h+f)\,dw .
 \end{aligned}
\]
The background spans velocities of order $1/a$ in $w$, and
its induced charge $\int h\,dw$ survives in the limit as the
screening response. For $k\ne0$ its linear kernel at slow lag $u>0$
is $a^{-2}u\widehat M(ku/a)$. Its integral is $\chi/k^2$, where
$\chi=\int_0^\infty r\widehat M(r)\,dr$. The resulting static
multiplier is
\[
 \frac{1}{ik}\frac{1}{1+\chi/k^2}=\frac{-ik}{k^2+\chi}.
\]
At $\chi=1$ this is \eqref{screen}. Theorems~\ref{thm:cauchy-layer-limit}
and \ref{thm:maxwellian-layer-limit} justify this replacement on
the slow time scale. Near release, the response has only had time
to sample the kernel over $0<u<s$, so there is a short transient
before the full screening response builds up. The proofs also
bound the nonlinear term $-\mathcal U\partial_w h$, which describes
the field acting on the change it has already induced in the
background. Its contribution to the field tends to zero.
For $P$, the contribution of the bulk current $\int wh\,dw$
to the field-energy derivative cancels a term in the derivative
of a weighted bulk energy. For $M_1$, relative entropy provides the bulk estimate.

One accessible signed input is $2\Re(e^{ix}G(w))$ with $G$
Schwartz and $\widehat G$ supported in $(0,\infty)$. In the
Lorentzian construction, write $\beta Q_-(v)$ for the coefficient
of the negative first pump mode. As in \eqref{outline-phase}, the
coefficient $q(v)$ of $e^{2iy}$ in the phase factor multiplies
this pump mode, giving the output $\beta Q_-(v)q(v)$ in mode one.
To obtain a physical layer with coefficient $aG(v/a)$, choose
$a=\lambda_0\beta$ with $\lambda_0>0$ small and set 
\[
 q(v)=\frac{\lambda_0G(v/a)}{Q_-(v)},\qquad
 \beta Q_-(v)q(v)=aG(v/a), 
\]
(recall $q$ from the above section on echo programming). 
The division is well-defined since $Q_-$ has no real zeros.
After dividing by $a$ and writing $w=v/a$, the output coefficient
is $G(w)$, as in Theorem~\ref{thm:echo-incoming-layer}.
In the Gaussian construction, selecting the desired narrow layer
also leaves a broad oscillatory remainder at release.
In the exit formula \eqref{eq:narrow-grid-exit}, the $j$th harmonic
of the programmed phase factor multiplies the negative first pump
mode. In the rescaled distribution $F/a$ this gives a term of the form
\[
 e^{i(j-1)x}b_j(w)e^{i\xi_j w},\qquad
 \xi_j=a\big((2-j)L+3(j-1)\tau\big),
\]
with $L=\delta^{-2}$, $\tau=L^{1/10}$ and $a$ proportional to
$\delta$. For $j=2$ we cancel the residual frequency $3a\tau$
by the choice of symbol, leaving the intended mode-one profile
$G(w)$ to leading order. For $j\ne2$ the frequencies satisfy
$|\xi_j|\gtrsim a^{-1}$. These other terms can extend across the
pump's velocity scale $v=O(1)$, or $w=O(a^{-1})$. The programmed
layer is concentrated on $w=O(1)$.

To show that this broad remainder has little effect on the field
after release, we use cancellation in velocity. For a smooth
amplitude $b$ and nonzero frequency $\xi$ write
\[
 b(w)e^{i\xi w}=\partial_w\left(\frac{b(w)e^{i\xi w}}{i\xi}\right)
                    -\frac{b'(w)e^{i\xi w}}{i\xi}.
\]
The $L^1$ norm counts the absolute size of the oscillations, so
the remainder can have appreciable absolute mass. The factor
$1/\xi_j$ gives a gain of $a$ in the pointwise bounds instead.
Summing the identities over the unwanted harmonics and their
conjugates writes the remainder as $\partial_w p_0+q_0$, with
$|p_0|+|q_0|\lesssim a\langle aw\rangle^{-4}$.
In Theorem~\ref{thm:maxwellian-filament-release}, the field estimate
pulls the transported remainder back along the characteristics
and integrates the $\partial_w p_0$ term by parts in the initial
velocity. This cancellation is what allows the evolution from the
programmed narrow layer to approximate the rescaled electric field
on a fixed slow-time interval.

For the frozen instability in Theorem \ref{B} we will`' need a separate estimate of the dispersion test against the spatial average. At growth parameter
$az$, its kernel $(az+iv)^{-2}$ is of size $a^{-2}$ on the
velocity scale $v=O(a)$. A layer with height $a$ and width $a$
therefore contributes at order one. In fact, setting $v=aw$ gives
\[
 \int_{\mathbb R}\frac{a\bar g(v/a)}{(az+iv)^2}\,dv
 =\int_{\mathbb R}\frac{\bar g(w)}{(z+iw)^2}\,dw .
\]
Lemmas~\ref{lem:layer-penrose-transfer} and
\ref{lem:maxwellian-layer-dispersion} control the errors in this
test on compact contours in $\Re z>0$ for $P$ and $M_1$,
respectively. These errors include the displaced background
and, for $M_1$, the broad oscillatory remainder.

We can now state what the preparation achieves. In \eqref{scales}
write $T_\varepsilon=t_b$, $a_\varepsilon=a$ and
$\mathcal E_\varepsilon=\mathcal U$ to display the dependence on
the initial size.

\begin{theorem}[Programming a late kinetic evolution]\label{thm:program}
Fix an integer $m\ge5$, a slow time $S>0$ and a complex Schwartz
function $G$ on $\mathbb R$ with $\operatorname{supp}\widehat G
\subset(0,\infty)$. Let $(g,V)$ solve \eqref{screen} with
$g(0,x,w)=2\Re(e^{ix}G(w))$. For either $M=P$ or $M_1$ there is
a constant $\kappa>0$ such that for all sufficiently small
$\varepsilon$ one can choose data satisfying \eqref{budget} and a
release time $T_\varepsilon$ so that, with $a_\varepsilon=\kappa\varepsilon$,
\begin{equation}\label{eq:program}
 \|\mathcal E_\varepsilon-V\|_{L^1([0,S];L^\infty_x)}
 \longrightarrow0\qquad(\varepsilon\to0).
\end{equation}
Launch physical particles from $(x,a_\varepsilon w)$ at $T_\varepsilon$.
In coordinates $(x,v/a_\varepsilon)$ their paths converge to the
characteristics of \eqref{screen} starting from $(x,w)$ at $s=0$,
uniformly in all initial labels and $0\le s\le S$.
For $P$ one may prescribe any lower bound on $T_\varepsilon$.
For $M_1$ the construction gives $T_\varepsilon\asymp\varepsilon^{-2}$.
\end{theorem}
\begin{proof}
For $P$ apply Theorem~\ref{thm:echo-incoming-layer} with Sobolev
order $m$. At each fixed $\varepsilon$ the preparation length
can be increased until both the requested delay and the error
tolerance hold. For $M_1$ take temperature one in
Theorem~\ref{thm:maxwellian-echo-layer}. Its $L^2_sL^\infty_x$
error gives an upper bound $C_S\sqrt S\,a_\varepsilon^{1/5}$
in \eqref{eq:program}. Both theorems give the uniform path comparison.
\end{proof}

The convergence concerns fields and paths. Fine velocity oscillations
can persist in the distribution. Also, we fixed $G$ and $S$ before
taking the limit. For Theorem~\ref{windows} we can design any finite
sequence of returns first and then apply this result, together with
the dispersion estimates above. In Theorems~\ref{D} and~\ref{E}
the target and tracking time vary with $\varepsilon$, so the
dependence of the errors on both quantities becomes essential.

\subsection{A shear, an unstable average, and a field return}
To prove Theorem~\ref{windows}, we first build one time window in
which the field starts small and then returns, while the spatial
average has a growing frozen mode throughout the window. We use a
velocity shear because its $x$-dependent kick converts the prepared
first harmonic into a spatial mean and a second harmonic. We choose
the incoming velocity profile so that the new mean gives a positive
root of the frozen dispersion relation. This supplies the
instability required throughout the window, and the second harmonic
provides a separate charge test that forces the field to return.

Within the first harmonic allowed by Theorem~\ref{thm:program},
we combine two profiles on different velocity scales. The slow
component is $2\Re(e^{ix}P_0(w))$, with a fixed Schwartz envelope
$P_0$ whose velocity Fourier transform is supported at positive
frequencies. It lives at velocities $w$ of order one. For a
large velocity scale $B$, the fast component before imposing the
one-sided Fourier cutoff is
\[
 2B\lambda\,\Re\!\left(e^{ix+iD w/B}G(w/B)\right),
 \qquad D=B^{1/100}.
\]
Here $\lambda$ is the amplitude in the fast variables and $G$
is smooth with compact support away from zero. Thus the packet
lives at $|w|\asymp B$. The Fourier cutoff puts it in the
accessible class of Theorem~\ref{thm:program}, with a rapidly
decaying error in $D$. Under free flight the fast packet's first
density mode is proportional to $\widehat G(Bs-D)$, so it acts
near slow time $s=D/B$. The completed linear impulse is
proportional to $\int_{\mathbb R}\widehat G(t)\,dt=2\pi G(0)=0$.
The slow particles have velocities of order $B^{-1}$ in the
fast coordinates, so the leading kick is computed on particles
initially at rest there.

In this construction the coefficients of $\lambda$ and $\lambda^2$
in the net velocity change across the pulse vanish. The coefficient
of $\lambda^3$ produces a velocity shear.
As the fast velocity scale tends to infinity, the characteristic
map across the pulse converges locally uniformly to
\[
 (x,w)\longmapsto (x,w+K\sin x),
\]
where $K$ is prescribed and $w$ is the velocity on the layer scale
(Proposition~\ref{prop:layer-incoming-shear}). A single packet
can still produce a quadratic impulse. In
Lemma~\ref{lem:layer-cubic-shear} two rescaled copies shifted by
$\pm\pi/6$ cancel the third spatial harmonic while retaining the
first at cubic order. A third band, with freely chosen doubled
phase, cancels their quadratic second harmonic. The temporal
bands allow the cubic resonance $1+1-2=0$ within a copy but
exclude all mixed resonant triples.
For a fast velocity scale $B$ and packet strength $\lambda$ we
choose $B\lambda^3=K$. The initial slow profile
$2\Re(e^{ix}P_0(w))$ is constant along characteristics, so
evaluating it at the incoming velocity $w-K\sin x$ gives the
limiting profile
\[
 f(x,w)=2\Re\!\bigl(e^{ix}P_0(w-K\sin x)\bigr).
\]
Denote by $J_j(z)$ the $j$th Fourier coefficient of $e^{iz\sin x}$.
Then for $\eta>0$
\[
 \widehat{\bar f}(\eta)=J_1(K\eta)\widehat P_0(\eta),
 \qquad \widehat f_2(\eta)=-\widehat{\bar f}(\eta).
\]
Choose $\widehat P_0=-C J_1(K\eta)\chi_0(\eta)$ for a nonnegative
smooth cutoff supported where $J_1$ is nonzero. This makes
$\widehat{\bar f}=-C J_1(K\eta)^2\chi_0(\eta)$ for $\eta>0$.
The mode-one dispersion function obtained by linearizing
\eqref{screen} about the frozen mean $\bar f$ is
$2+\int_0^\infty u e^{-zu}\widehat{\bar f}(u)\,du$.
The constant $2$ comes from the screened field operator in
mode one. For large $C$ the function is negative at $z=0$
and increases to $2$ along the positive real axis, so it has
a simple positive zero and the frozen mean admits a growing
first mode (Proposition~\ref{prop:layer-shear-average}).

For the field return, let $s$ be the elapsed slow time after the
shear and ask what charge the displaced profile would produce
under free flight. Its second density mode is
\[
 \rho^{\rm free}_2(s)
 =\int_{\mathbb R}e^{-2isw}f_2(w)\,dw
 =\widehat f_2(2s)=-\widehat{\bar f}(2s).
\]
This is nonzero for some $s>0$, so we can choose a smooth time
test $\psi$ supported near such a time with
$\int\psi(s)\rho^{\rm free}_2(s)\,ds\ne0$. If the accumulated
field stayed too small, the slow particles would remain close
to free flight and their contribution to this time average would
stay nonzero. The fast packet contributes only a small error
after time averaging. The resulting nonzero charge test forces
a field return by the screened field equation, as shown in
Theorem~\ref{thm:echo-penrose-loss}.

To repeat this construction, we must keep each later packet from
changing the field averages and dispersion estimates on the earlier
windows. A packet at speed
comparable to $B\gg1$ may have mass of order $B^2$ in absolute
value. On earlier windows the dispersion kernel costs $B^{-2}$,
insufficient by itself. The undisturbed pairing vanishes by
spatial averaging. A bounded velocity change then costs $O(B^{-3})$
in the kernel, leaving $O(B^{-1})$.

\subsubsection{Proof sketch for Theorem~\ref{windows}}\label{sketch:windows}
Fix the contrast $A$. The screened initial data described above
are the sum of the slow first harmonic
$2\Re(e^{ix}P_0(w))$ and the fast first-harmonic packet with the
one-sided Fourier cutoff. The fast packet produces the shear,
and $P_0$ is chosen so that the sheared slow profile has a
frozen-unstable spatial mean and produces a nonzero second
density mode under free flight.

Measure slow time $s$ from the end of the shear and let $V$ be
the screened field. Lemma~\ref{lem:layer-exit-flat} makes
$\|V(0)\|_\infty$ arbitrarily small. The weighted time integral
of the second density mode described above forces
$I(s)=\int_0^s\|V(u)\|_\infty\,du$ to reach a fixed positive
threshold by a bounded time. Otherwise the slow particles would
remain close to free flight and produce a tested charge too large
for the assumed small field. Let $d$ be the first time $I$ reaches
the threshold. Choose $2\ell<d$ so that the field average on
$[0,\ell]$ is small and $I(2\ell)<I(d)/4$. The field average
on $[2\ell,d]$ then has a uniform positive lower bound.
Separately, for every $s\in[0,d]$ the dispersion function of the
instantaneous spatial mean stays bounded away from zero on a
fixed circle enclosing one unstable root.

We build the $n$ windows by adding rescaled copies of this
single-window incoming profile to the screened initial data,
at successively larger velocity scales and timed to act on
successive windows.
At each insertion we preserve two strict inequalities for the field
averages and a lower bound on each earlier dispersion circle.
Lemma~\ref{lem:screened-windows} proves the simultaneous estimates.
Only after fixing this finite family do we choose the physical
width $a=\kappa\varepsilon$. The release estimates of
Section~\ref{sec:screen} transfer the averages by integrated field
convergence and the simple roots by the separate contour estimates.
At scale $b_j=aB_j$ the interval has length $d/b_j$ and the
growth rate is multiplied by $b_j$. The field return comes from
the second harmonic test, independently of the frozen root.

\subsection{Periodic boundaries and occupied regions}
Next we turn to the goal of proving Theorems \ref{D} and \ref{E}. 
To sustain motion for longer we need a reference evolution.
A waterbag of height $h<0$ is constant between velocity graphs
$v_-(s,x)<v_+(s,x)$ and zero outside. Transport of its jumps
reduces \eqref{screen} to
\[
 \partial_s v_\pm+\partial_x(v_\pm^2/2+\phi)=0,\qquad
 (1-\partial_{xx})\phi=h(v_+-v_-).
\]
See \cite{waterbags} for the contour description of waterbags
in a related Vlasov problem. Here we require both graphs to
close after the same period. At flat speeds $\pm u$ the choice
$h=(1-u^2)/u$ produces resonance in $\cos x\cos s$.
The linearized equations leave the amplitude of the resonant mode
$e(x,s)=\cos x\cos s$ undetermined. We add a scalar equation that
fixes its coefficient in $\phi$ to $\alpha$, and a scalar unknown
$b$ that enters the evolution equations through the augmented
potential $\phi+b e$. The unknown $b$ lets us satisfy the equation
in the resonant direction. The resulting system
\eqref{eq:standing-bordered} has a tame local inverse by the
Nash--Moser argument in Lemma~\ref{lem:layer-standing-inverse}
\cite{hamilton}. We then adjust the waterbag height $h$ to
make $b=0$, obtaining the unforced wave in
Theorem~\ref{thm:layer-standing-waterbag}.

In either frame $y=x\mp s-\pi$ put $p=(w\mp1)/\sqrt\alpha$.
The averaged Hamiltonian on time $\sqrt\alpha\,s$ is
$p^2/2-\cos y/2$. A single period has vanishing twist in the
limit. Iterating for order $\alpha^{-1/2}$ periods gives a map
with nondegenerate twist on a small annulus. Invariant curves
\cite{moser,FK} and the intermediate iterates give sets occupied
by the same labels for all times in Theorem~\ref{C}.

\begin{figure}[!tb]
\centering
\includegraphics[width=\linewidth]{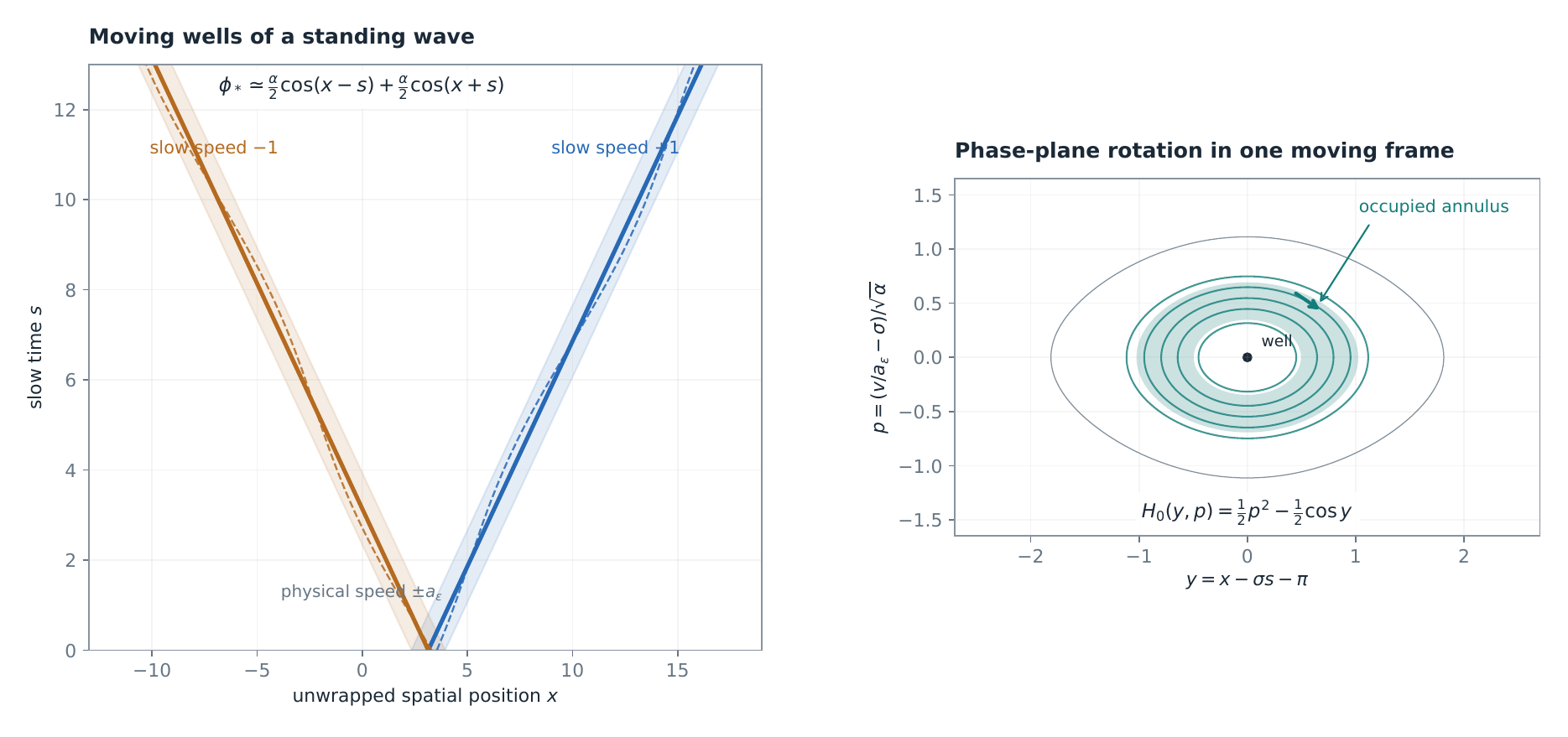}
\caption{Leading geometry of the standing wave in Theorem~\ref{E}.
The two wells move at physical speeds $\sigma a$, $\sigma=\pm1$.
In coordinates $y=x-\sigma s-\pi$ and $p=(v/a-\sigma)/\sqrt\alpha$
the curves at right are levels of the averaged pendulum Hamiltonian.
The time-dependent problem requires a fixed set of labels of
physical area at least $ca\sqrt\alpha$ to keep winding in each well. Image is AI generated.}
\label{fig:trapping-geometry}
\end{figure}

Figure~\ref{fig:trapping-geometry} shows the annulus in the moving
frame. Its size in the physical velocity variable is $a\sqrt\alpha$
for Theorem~\ref{E}. The scaled copies used in Theorem~\ref{D}
have velocity scale $ah$ instead, with $h$ the array width there.

There are three different ways of relaxing the idealized waterbag solutions.
Theorem~\ref{smooth} smooths the jumps and compares a true signed
solution with a periodic approximation for a finite time.
Theorem~\ref{direct} inserts a thin layer directly in the positive
plasma at a cost in derivatives. Theorem~\ref{cells} instead
creates a breathing population by an echo under \eqref{budget}.
The fourth field harmonic distinguishes the contracted and expanded states.
The number of cycles is fixed before choosing the data. For Theorems~\ref{D} and~\ref{E},
we must quantify how accurately the echo must prepare the incoming profiles
as the trapping time grows, while staying within the Sobolev budget.

\subsection{Interference of many separated populations}
For Theorem~\ref{D}, let $g_*(\tau,x,w)$ be the periodic signed
waterbag of Theorem~\ref{thm:layer-standing-waterbag}. Its force
in the screened equation is
\[
 U(\tau,x)=-\partial_x(1-\partial_{xx})^{-1}
                    \int_{\mathbb R}g_*(\tau,x,w)\,dw,
 \qquad H(x)=U(0,x).
\]
Thus $U$ is the time-dependent reference force and $H$ is its
profile at phase zero. Lemma~\ref{lem:standing-elementary-sampling}
builds a smooth one-sided first-harmonic input whose screened
evolution, after a delay $0<d<1$, approximates the reference
waterbag on bounded velocity sets and tracks its force and
particle paths. Echo programming prepares translated and rescaled
copies of this input.

We place the copies in pairs of speeds $rD_0$ and $rD_0+1$,
with spacing $D_0=h^{-60}$ between pairs. The index set $\mathcal A$
and phases $\gamma_r$ are chosen in Lemma~\ref{lem:keen-cubic-array}.
Each copy has velocity width of order $h$ in the layer variable,
internal time $\tau=hs-d$, and a force of order $h^2$, so we need
order $h^{-4}$ copies. Formula~\eqref{pairs} approximates the
rescaled physical field $\mathcal U$ by the sum of the shifted
copies of $U$ on the last $n$ of $2n$ internal periods. On the
shorter observation interval near phase zero, the same formula
uses $H(x) = U(0,x)$ in place of $U$.
The phases $\gamma_r$ enter both the preparation and the field
measurement. The incoming first harmonics add with factors
$e^{i\gamma_r}$, which we choose to keep the Fourier $L^1$ norm
of their sum small. The squared field,
averaged over the relative phases of the pairs, retains each
pair's squared amplitude by orthogonality. For
$A_j(\theta)=\sum_{r\in\mathcal A}e^{ij\gamma_r-ir\theta}$,
Lemma~\ref{lem:keen-cubic-array} gives
\[
 h\|A_1\|_{L^1(d\theta/(2\pi))}=o(1),\qquad
 h^4\#\mathcal A\longrightarrow 3/4.
\]
Let $P_h(w)$ be the first-harmonic coefficient of the incoming
array, and let $G$ be the smooth sample used for one copy.
The velocity Fourier transform of the array is
\[
 \widehat P_h(\xi)=h^2\widehat G(h\xi)(1+e^{-i\xi})A_1(D_0\xi).
\]
The factor $1+e^{-i\xi}$ comes from the two members of each pair,
whose speeds differ by one. The array spacing makes $|A_1(D_0\xi)|$
vary rapidly compared with the envelope $|\widehat G(h\xi)|$.
Averaging it over its periods gives the leading bound
$2h\|\widehat G\|_{L^1_\xi}\|A_1\|_{L^1(d\theta/(2\pi))}$,
with a small error estimated in Theorem~\ref{thm:array-detail}.
Thus the first bound keeps $\|\widehat P_h\|_{L^1_\xi}$ small,
as required to program the array from small initial data.
The bound on $A_1$ comes from writing it as a sum of products
with one Rudin--Shapiro factor and two Dirichlet factors (a signed
sum of $M$ exponentials bounded by $\sqrt{2M}$, and two copies of the all-ones sum
$D_M(\theta)=\sum_{j=0}^{M-1}e^{-ij\theta}$ at rescaled angles)
in \eqref{eq:keen-cubic-first}.
The second bound gives the diagonal contribution to the power.
For mode three the phases are cubed. The expansion
\eqref{eq:keen-cubic-third} of $h^2A_3$ has a leading product of
three normalized Rudin--Shapiro factors with unit $L^2$ norm
and a uniform pointwise bound. This product has order-one size
on a set of positive measure, and the remaining Dirichlet terms
are small away from their peaks. With $\mu$ denoting normalized
angular measure, \eqref{eq:keen-cubic-output} gives
\[
 \mu\{\theta:1/4\le h^2|A_3(\theta)|\le4\}\ge1/16.
\]
Thus a fixed fraction of the power remains visible away from
the narrow peaks. On each interval where the pair factor
$|1+e^{-3is}|$ exceeds one, the argument $3D_0s$ traverses many
full circles. This transfers the lower bound to a set of positive
duration independently of the array size.

This computation presupposes that each copy survives the forces
of the others (note they are separated in velocity but not in $x$). A bounded spatial primitive integrated along a
rapid relative trajectory gains an inverse speed. We use this
gain between distant pairs and retain the two members of each
pair together. Their interference gives \eqref{power}. For
\eqref{phase}, integration of the model in any frame of speed $\nu$ gives a
bound proportional, for fixed $k\ne0$, to
\[
 h^2\sum_{r\in\mathcal A}\sum_{p=0,1}
 (1+|\nu-rD_0-p|)^{-1}=O(h^2\log(2/h)).
\]
For the actual field add $o(1)$ by Cauchy--Schwarz on $J'$
using the short-interval $L^2_{s,x}$ approximation in Theorem~\ref{thm:array-detail}.
This estimate needs its own proof since $ds=d\tau/h$ amplifies
the squared error when changing from the full $\tau$-period norm.
We choose a phase where the spatial sample error is $O(n^{-1/2})$
by averaging on $[2\pi n,2\pi n+1/n]$. Continuity provides a
neighborhood of width $\Delta\tau>0$ at fixed $n$.
Its length $\Delta\tau/h$ in $s$ diverges as $h$ decreases.
Estimate \eqref{diagonal} on intervals of length $2\pi$ in $s$
then gives the separate short comparison.
\subsubsection{Proof sketch for Theorem~\ref{D}}\label{sketch:D}
We first fix the number $2n$ of internal periods.
Theorem~\ref{thm:program} gives the class of one-sided
first-harmonic layers that we can prepare by echo programming.
Within that class, Lemma~\ref{lem:standing-elementary-sampling}
gives a single smooth incoming layer $2\Re(e^{ix}G(w))$ for use
in every frame. After the delay
$d$, its screened evolution tracks the reference wave and the
trajectories in its invariant annulus about $x=\pi$ in the
stationary frame. We translate and dilate this same layer into
each moving frame, giving the combined first-harmonic
coefficient $P_h(w)$ above.

The phase choice in Lemma~\ref{lem:keen-cubic-array} makes
$h\int_0^{2\pi}|A_1(\theta)|\,d\theta/(2\pi)=o(1)$. For the
fixed sample $G$, the transform formula for $\widehat P_h$
then gives the bound needed for release,
\[
 \|\widehat P_h\|_{L^1_\xi}
 =\int_{\mathbb R}|\widehat P_h(\xi)|\,d\xi=o(1)
 \qquad (h\to0).
\]
The other norms cost only powers of $h^{-1}$ with exponents
independent of $n$, as quantified in Theorem~\ref{thm:array-detail}.
Thus one choice of $\beta>0$ in $h\asymp\varepsilon^{3\beta}$
suffices for physical
release. The trajectory comparison from Theorem~\ref{thm:program} preserves rotation on each
copy of the annulus. Its physical area acquires the factor $ah$,
and the release preimages have velocities tending to zero, giving
the lower bound on $F$ by transport.

On the observation interval $I$, distinct pairs separate in
the squared field integral, while the two members of each pair
retain their common interference factor. This gives \eqref{power}
alongside \eqref{phase}. The high and low sets for the third mode
also rule out every translate of a single profile, since translation
preserves its Fourier moduli. Finally, we increase $n$ only as
$\varepsilon$ becomes small enough for all these comparisons and
for $\Delta\tau/h\ge\varepsilon^{-\beta}$. This is why the polynomial
count concerns the field oscillations. Section~\ref{sec:arrays}
gives the construction and the choice of thresholds.



\subsection{Approximating one standing wave}
Theorem~\ref{D} requires controlling the interactions between
many copies. Its field comparison uses averaged Fourier power,
which loses the common phase of each pair. Theorem~\ref{E}
prescribes one reference force $U_*(s,x)$ in advance. Tracking
this force means making $\|\mathcal U-U_*\|_{L^2_{s,x}}=O(1/n)$
on each of the last $n$ periods, with the two fields
evaluated at the same positions and times. Keeping the same
particles trapped in both wells throughout all $2n$ periods
also requires controlling the error in the accumulated force up
to every intermediate time.

We aim to start the tracking interval with a distribution close
to the reference waterbag near both wells. The slow part of the
incoming layer starts as a first harmonic $2\Re(e^{ix}P_0(w))$,
with just one velocity envelope $P_0$ for the whole circle.
To reproduce the $x$-dependence of the reference wave, we divide
the circle into short intervals with centers $x_j$. The velocity
profile at $x_j$ approximates the reference profile throughout
that interval, so refining the mesh improves the approximation.
We put these profiles at separated velocity offsets in $P_0$.
A shear $(x,w)\mapsto(x,w+S(x))$ shifts all of these profiles
at once. In the interval centered at $x_j$, it shifts by $-c_j$,
bringing the profile sampled at $x_j$ into the velocity range of
the reference wave. Each profile sampled at another center $x_l$
is still present, at the residual velocity offset $c_l-c_j$.
The offsets are widely separated, so these other profiles pass
quickly through the reference wave's frame. The proof bounds
their accumulated effect on the field and the trapped particles.

As in Theorem~\ref{windows}, we program fast packets whose
self-consistent field kicks the slow particles. The cubic
interaction there gives a sine shear. Here we need to set several
Fourier coefficients of $S(x)$ independently, so we use quadratic
interactions between selected pairs of incoming harmonics. For an
integer $K\ge1$ the incoming layer takes the form
\[
 g_0(x,w)=2\Re\sum_{k=1}^K e^{ikx}G_k(w),\qquad
 \widehat G_k(\xi)=0\quad(\xi\le0),
\]
where the $G_k$ are Schwartz functions. For $P$ we use Theorem~\ref{thm:cauchy-multiple-release}.
For $M_1$ we use Proposition~\ref{prop:maxwellian-multiple-release}
at the inverse square wait and Proposition~\ref{prop:maxwellian-quiet-grid}
at the longer wait. The latter permits small leakage to negative
velocity frequencies when cutting off the data. Each result has
its own smallness conditions on the incoming coefficients.

\paragraph{Producing the prescribed shear.}
The release theorems give us control of the incoming harmonics.
We now choose the harmonics of the fast packet so that its
self-consistent field gives the slow particles the desired net
velocity kick $S(x)$. The sampling construction below specifies
the required shift on each spatial interval. We choose the
velocity offsets to give a mean-zero shift, then smooth it and
approximate it by a trigonometric polynomial.

To produce the $k$th coefficient of that polynomial, use two
incoming spatial modes $p,q$ with $p+q=k$. Along fast free flights
at velocities $v_1,v_2$, their quadratic product has phase
$kx-(pv_1+qv_2)t$. Each linear oscillation has temporal
frequency away from zero and integrates to zero over the pulse.
In the product, frequencies with $pv_1=-qv_2$ give a
zero-frequency contribution in time and leave a net kick in
spatial mode $k$. Theorem~\ref{thm:cauchy-quadratic-shear} shows
that its multiplier is nonzero after including the first-order
motion of the particles.

For a shear of degree $D$ and $1\le k\le D$, we choose
$p=3D$ and $q=k-3D$ and place the corresponding pair in a
temporal band about $pv_1=-qv_2=3D+k$. Separating these bands
prevents unintended pairs from contributing to the completed
quadratic kick, so the two amplitudes in each pair can be chosen
to produce the desired coefficient of $S$. At fast velocity
scale $B$, choosing packet strength $B^{-1/2}$ makes the
quadratic kick of size $B^{-1}$ in the fast variables, which
gives the prescribed shift $S(x)$ on the layer scale.

\paragraph{Reconstructing the reference profile from spatial slices.}
The sample is the smooth profile
$f_0(x,w)=2\Re(e^{ix}P_0(w-S(x)))$ that we want immediately
after the shear. Its purpose is to approximate the initial
reference waterbag $g_*(0,x,w)$ in $L^1$ on the velocity region
containing both trapped populations
(Proposition~\ref{prop:standing-polynomial-sampling}).
The incoming envelope $P_0$ must have positive velocity
Fourier support, so we take the positive-frequency part of
$g_*(0,x,\cdot)$ with smooth cutoffs at low and high frequencies
and call it $p_+(x,w)$. The high-frequency cutoff smooths the
jumps, and the low-frequency cutoff leaves a gap at frequency
zero. The real part doubled, $2\Re p_+$, approximates the real
waterbag on the region of interest.

In the interval centered at $x_j$, the target slice is
$p_+(x_j,w)$. We store it in $P_0$ at velocity offset $c_j$,
with a factor $e^{-ix_j}$ to cancel the incoming spatial phase
$e^{ix}$ at $x=x_j$. The shear must subtract $c_j$ in this
interval to bring the slice back. This gives the following
choice before smoothing the shear,
\[
 P_0(w)=\sum_l e^{-ix_l}p_+(x_l,w-c_l),\qquad
 S(x)=-c_j\quad\hbox{in interval }j .
\]
Indeed, for $x$ in interval $j$ the term $l=j$ in
$e^{ix}P_0(w-S(x))$ is $e^{i(x-x_j)}p_+(x_j,w)$. On a fine
mesh, $e^{i(x-x_j)}$ is close to one and the slice at $x_j$
approximates the slice at $x$. The terms with $l\ne j$ remain
at the large velocity offsets $c_l-c_j$. The full profile retains
zero velocity integral, and the approximation to the one-sign
waterbag is on the bounded velocity region. We control the
field and impulse from the displaced terms up to every intermediate
time to keep the labels inside the wells. The bound
\eqref{eq:standing-sampled-impulses} and
Lemma~\ref{lem:sampled-wave-transfer} control this loss over
all the periods, including the first $n$ in Theorem~\ref{E}.

\subsubsection{Proof sketch for Theorem~\ref{E}}\label{sketch:E}
Fix the exact periodic waterbag $g_*$ from Section~\ref{sec:edges},
including its amplitude $\alpha$, phase and two trapped regions.
Its force $U_*$ is the reference for the whole comparison. The
smooth profile $f_0$ produced by sampling and applying the
quadratic shear is the approximation to $g_*(0)$.

The tracking interval of $2n$ periods sets the sampling accuracy
needed for our estimates. In Proposition~\ref{prop:standing-polynomial-sampling},
we choose velocity Fourier cutoffs at $n^{-100}$ and $n^{100}$
and a spatial mesh with a sufficiently large fixed power of $n$
cells. The resulting post-shear profile satisfies
\[
 \|f_0-g_*(0)\|_{L^1(|w|\le n^5)}\le n^{-20}.
\]
The proposition gives two estimates from this preparation, an
$O(n^{-1})$ field error on each of the last $n$ periods and an
$O(n^{-15})$ impulse error along the tracked paths up to every
time in the full $2n$ periods
(\eqref{eq:standing-sampled-fields} and
\eqref{eq:standing-sampled-impulses}). On each of the last $n$
periods the field error is small compared with the fixed wave
amplitude $\alpha$. In mode one we compare the rescaled field modulus with
$\alpha|\cos s|/2+O_N(\alpha^2)$. Removing a set of times of
measure $O((n\alpha)^{-2})$ leaves the required high and low
fractions. For the particle comparison, let $X(s)$ be a
trajectory in the sampled force $V$, and write
$I(s)=\int_0^s(V-U_*)(u,X(u))\,du$ for the accumulated force
error along that trajectory. On a fixed-length block starting at time $b$,
the impulse error from $b$ to an intermediate time $s$ is
$I(s)-I(b)$, with both integrals taken along the same trajectory.
Each is $O(n^{-15})$, so the impulse error is $O(n^{-15})$
throughout the block. Integrating the characteristic equations
and using the Lipschitz bound on $U_*$ gives a position and
velocity error of the same order relative to the reference
trajectory launched from the same position and velocity at time $b$
(Lemma~\ref{lem:sampled-wave-transfer}). At each period return we discard
labels near the boundary of the reference region. The
$O(n^{-15})$ path error on a fixed block leads to total area loss
$O_\alpha(n^{-14})$ over $2n$ periods, which is small compared
with the fixed reference area in each well. This leaves the same
positive-area sets rotating throughout in both frames.

The accuracy thus improves as $\varepsilon$ decreases through
$n=\lfloor\Lambda^\beta\rfloor$, with $\Lambda$ as in
Theorem~\ref{E}. Increasing $n$ also increases the frequencies
and velocity offsets needed to build the sample. The packet scale
$B=\exp(n^A)$, with $A>0$ fixed, leaves the errors from the
physical preparation below the sampling tolerances. The choice
$\beta A<\eta$ and $a=\varepsilon e^{-\Lambda^\eta}$ gives
$B^p=o(\varepsilon/a)$ for every fixed $p>0$, so fixed powers
of the packet scale fit within the initial Sobolev budget.
For $P$ we can increase the waiting time after fixing the sample. For $M_1$
the longer wait pays for frequency localization. At the inverse
square wait the comparison instead requires
$(1+4\pi n)e^{C\Lambda^\eta}=o(\log(1/\varepsilon))$ for fixed
$C$, which explains the double logarithm. Section~\ref{sec:single}
proves the three release estimates and the common field and
particle conclusions.
\section{Nonlinear echoes and prescribed density}\label{sec:return}
We prove the Cauchy assertion of Theorem~\ref{A}. The large quantity
we arrange is a Fourier coefficient of the distribution at the end of
the preparation, tested after a further free flight. If we imposed
a small field up to and including that observation, Poisson's equation
would prevent us from seeing the echo. Instead we stop prescribing
the field before the observation and estimate the remaining evolution
directly.

\subsection{The observation to be prescribed}
For a field prescribed up to $T$, denote the position characteristic
by $X_t(x,v)$. A mode of the observed density is the pairing of
$F(0)$ with $e^{-ikX_t}$. At zero field this is the restriction of the
Fourier transform of the data to $(k,kt)$. For a general field,
\[
 \frac{d}{dt}(X_t-t\dot X_t)=-t E(t,X_t).
\]
Thus the quantity which displaces a gliding coordinate is a
\emph{time-weighted} impulse. We arrange that the charge observed by
these pairings is $ikE_k$ up to $T$, whereas the pairing with
$e^{-i(X_T+W\dot X_T)}$ is large. We take
$\delta$ a small fixed multiple of $\varepsilon$,
$L=\delta^{-2}$, $\tau=L^{1/10}$, $W=3\tau$ and $T=2L-W$.

\subsection{Free transport and a second harmonic}

For $P$ take the initial perturbation
$\delta(e^{ix}Q_++e^{-ix}Q_-)$ with
$Q_+=(1+iv)^{-p}$, $Q_-=\overline{Q_+}$ and $p\ge8$.
The Laplace representation of $Q_+$ is a superposition of
$e^{-iuv}$ with weight $u^{p-1}e^{-u}/(p-1)!$ on $u>0$.
This gives an exact field-free solution by free transport, as in
\cite[Lemma~1.2]{zil}. In fact
$\widehat Q_+(\xi)=2\pi(-\xi)^{p-1}e^\xi{\bf1}_{\xi<0}/(p-1)!$,
so $\widehat Q_+(t)=0$ for $t\ge0$ and the opposite mode vanishes
by conjugation. Consider the first variation under a prescribed
force with second coefficient $L^{-1}f(s-L)$, with $f$ smooth
and supported in a fixed compact interval. The part of mode one
coming from the negative first mode of the pump is
\[
 -\frac{\delta}{L}\int_0^t f(s-L)
 \int e^{-i(t-s)v}\partial_v(e^{isv}Q_-(v))\,dv\,ds
 =-i\delta\int_0^t\frac{t-s}{L}f(s-L)\widehat Q_-(t-2s)\,ds .
\]
At $t=2L+\tau'$ with $\tau'$ fixed, division by $\delta$ gives in
the limit $-i\int f(u)\widehat Q_-(\tau'-2u)\,du$. The factor
$t-s$ recovered the entire inverse power of $L$ in the force.

This calculation locates the return but cannot predict its size.
Every additional velocity derivative can recover another factor $L$.
Even the same pulse acting repeatedly can produce charge at earlier
times. We shall have to choose the phase accumulated across the pulse
so that these contributions cancel after summation.

\subsection{The physical evolution and its linear response}
Weighted Sobolev embedding in \eqref{budget} supplies the initial
bounds on the first derivatives used below. We include uniqueness
since we will identify a prescribed transport with the unforced
solution on part of the time interval.
\begin{lemma}[Physical solution class on finite intervals]
\label{lem:deterministic-classical-flow}
On the normalized $2\pi$ circle times the line let $F_0\ge0$
be $C^1$ of mass one with
$\sup\langle v\rangle^2(|F_0|+|\nabla F_0|)<\infty$.
For every finite $T>0$ there is a unique jointly $C^1$ solution
through $T$ of
\[
 F_t+vF_x+EF_v=0,\qquad E_x=\int F\,dv-1,\quad
 \langle E\rangle_x=0,\qquad F(0)=F_0
\]
in the class $0\le F\le C_T\langle v\rangle^{-2}$ with $E,E_x$
continuous. The same envelope holds for $|\nabla_{x,v}F|$
with a data- and time-dependent constant. Strict positivity
propagates. Smooth data rapidly decreasing with all derivatives
give smooth solutions with the same rapid decay on finite intervals.
\begin{proof}
Transport by a continuous trial field of supremum at most $4\pi$
and spatial Lipschitz constant at most $K$. The flow preserves
area by smooth approximation and has velocity displacement at
most $4\pi T$. Hence the transported density is bounded by
$\int\sup_{x,|u-v|\le4\pi T}F_0(x,u)\,dv$, finite by hypothesis.
Its mean-zero Poisson primitive has supremum at most $4\pi$ by
mass and Lipschitz constant below $K$ for $K$ larger than one
plus this density bound. In the uniform norm on a time step
of length $l$, backward characteristics from a common endpoint
differ by at most $l e^{(1+K)l}$ times the field difference.
Integrating the resulting difference of data against the
analogous local supremum of the gradient and taking the primitive
gives contraction for small $l$. The fixed field has continuous
spatial derivative by dominated convergence. Differentiating
the flow costs at most $e^{(1+K)T}$, so both weighted bounds
persist, and the step length can be chosen uniformly up to $T$.
Any competing solution is transported by its field, hence obeys
the same mass and Lipschitz bounds and agrees step by step.
Transport preserves positivity. For rapid data iterate spatial
differentiation of Poisson and the flow, gaining one field
derivative at each step. The transport equation then recovers
time derivatives, with polynomial velocity factors absorbed
by rapid decay.
\end{proof}
\end{lemma}

\begin{lemma}[Linearized evolution for the revival data]
\label{lem:revival-linear-solution}
On the normalized $2\pi$ circle times the line take
$M=1/(\pi(1+v^2))$ or $\pi^{-1/2}e^{-v^2}$ and real
$f_0$ of zero total mass with $\langle v\rangle^2 f_0\in H^5$.
On every finite $[0,T]$ there is a unique $C^1$ solution of
\[
 f_t+vf_x+E M'=0,\quad E_x=\int f\,dv,\quad
 \langle E\rangle_x=0,\quad f(0)=f_0
\]
with $\langle v\rangle^2(|f|+|f_x|+|f_v|)$ bounded.
For $k\ne0$ the normalized spatial coefficients satisfy
\[
 ikE_k(t)=\int e^{-iktv}f_{0,k}(v)\,dv-
 \int_0^t (t-s)\widehat M(k(t-s))ikE_k(s)\,ds,
 \qquad \widehat M(\xi)=\int e^{-i\xi v}M(v)\,dv .
\]
\begin{proof}
Insert
$f=f_0(x-tv,v)-M'(v)\int_0^t E(s,x-(t-s)v)\,ds$
into the mean-zero primitive of the velocity integral.
The density has zero mean. On continuous mean-zero fields the
linear part is bounded at time $t$ by
$C\|M'\|_1\int_0^t\|E(s)\|_\infty ds$, so successive iterates
converge by the factorial bound and give uniqueness. Dominated
convergence gives continuous $E_x$ and differentiation of the
formula gives the weighted spatial and velocity bounds by Sobolev
embedding. For $E_t$ differentiate the density after separating
the free term. Its derivative is integrable in velocity by
Cauchy--Schwarz with $v/\langle v\rangle^2\in L^2$ and spatial
Sobolev embedding on $f_{0,x}$, and the forced part uses
$vM'\in L^1$. This also gives continuity up to the endpoints.
Fourier projection and integration by parts on $M'$ give the
displayed identity.
\end{proof}
\end{lemma}

Write $g(t,z,v)=F(t,z+tv,v)-M(v)$, so $\rho_k(t)=\widehat g_k(t,kt)$
for $k\ne0$. Substitution into \eqref{physical} gives
\[
 \partial_t g=-E(t,z+tv)\big[M'+(\partial_v-t\partial_z)g\big].
\]
After integration at fixed Fourier label and evaluation at $(k,kt)$,
\begin{equation}\label{response}
 \begin{aligned}
 \rho_k(t)+\int_0^t K_k(t-s)\rho_k(s)\,ds
 &=\widehat g_k(0,kt)\\
 &\quad-\sum_{\ell\ne0}\int_0^t \frac{k(t-s)}{\ell}
 \rho_\ell(s)\widehat g_{k-\ell}(s,kt-\ell s)\,ds ,
 \end{aligned}
\end{equation}
where $K_k(u)=u\widehat M(ku)$ for $u\ge0$. In fact the derivative
on the input gives $i(kt-\ell s-(k-\ell)s)=ik(t-s)$ and Poisson
division gives $1/(i\ell)$. This identity, initially for smooth
decaying perturbations, also follows by velocity cutoff for the
weighted data considered here. At $s=kt/\ell$ the velocity argument
is zero no matter how large $t$ is. For $\ell=k+1$ a low mode
of $g$ can thus relay charge to the next lower frequency.

For $P$, the Laplace transform of $K_k$ is $(z+|k|)^{-2}$.
Inverting $1+\mathcal L K_k$ subtracts convolution by
$e^{-|k|u}\sin u$. For $M_\Theta$ one has
$K_k(u)=u e^{-\Theta k^2u^2/2}$ and
$\|K_k\|_1=1/(\Theta k^2)$. In particular the geometric series
argument for $|k|\ge2$ fails at mode one for both temperatures.
Propositions~\ref{prop:maxwellian-prepared-pump}
and \ref{prop:maxwellian-unit-resolvent} prove the two low frequency
bounds by exclusion of zeros in a strip. At zero Laplace frequency
the gain is $\Theta k^2/(1+\Theta k^2)$. We will use this number
for pulse integrals and its short-memory limit for slow fields.

\subsection{Time ordering of resonant interactions}\label{sec:echo-time-ordering}
For the moment the electric field is prescribed. We index its
harmonics so that the velocity frequencies produced by free flight
add as integers in units of $L$.
Write a pulse at $c_i L$ in mode $\ell_i$ as
$L^{-1}f_i(t-c_iL)$, $c_i=d_i/\ell_i$ with signed integer labels,
and let $A_i(v)=\int f_i(u)e^{i\ell_iuv}\,du$.
Starting from mode $b=\pm1$, the resulting mode and observation
time are $k=b+\sum\ell_i$ and $Ld/k$, $d=\sum d_i$. For $k>0$
the leading factor from the $i$th velocity derivative, after taking
out $-iL$, is
\[
 H_i=d-kc_i-\sum_{j>i}\ell_j(c_j-c_i)
     =-bc_i-\sum_{j<i}\ell_j(c_i-c_j).
\]
The first expression follows by propagating the terminal frequency
backwards through all later multiplications. Its last occurrence is
zero if $c_r=d/k$. Hence only
$c_1\le\cdots\le c_r<d/k$ contributes at leading order.
Within a block of $m$ equal centers the factors $H_i$ are independent
of the internal order. Summing ordered integrals tiles the product
domain, with divisor $m!$ when summing over all ordered labels.
Proposition~\ref{prop:echo-grid-prescribed-expansion} controls the
finite widths, near coincidences and boundary terms in this calculation.

\begin{proposition}[Prescribed transport on the rational echo grid]
\label{prop:echo-grid-prescribed-expansion}
Use $\widehat q(w)=\int_{\mathbb R}q(v)e^{-iwv}\,dv$ and spatial
Fourier coefficients relative to $dx/(2\pi)$. Fix $D\in\mathbb N$,
$a>0$, $0<\lambda<a$, an integer $p\ge4$, and $C>0$. Put
$P(v)=1/(\pi(1+v^2))$, $Q_+(v)=(1+iv)^{-p}$,
$Q_-=\overline{Q_+}$, $\delta=L^{-1/2}$, and $\alpha=1/10$.
The positive field labels obey
\begin{equation}\label{eq:grid-labels}
 \ell,d\in\mathbb N_{\ge1},\qquad d<2\ell,\qquad |d-\ell|\le D.
\end{equation}
Include their negative partners $(-\ell,-d)$, put $c_{\ell,d}=d/\ell$,
and let $f_{\ell,d}(z,u)$ be holomorphic for $|z|<z_0$, with
$f_{-\ell,-d}(z,u)=\overline{f_{\ell,d}(\bar z,u)}$. Assume that,
for every $A,B\ge0$ and every $z_1<z_0$,
\begin{equation}\label{eq:grid-schwartz-assumption}
 \sup_{|z|\le z_1}\sum_{\ell,d}e^{a|\ell|}
 \sup_u\langle u\rangle^A|\partial_u^Bf_{\ell,d}(z,u)|<\infty.
\end{equation}
Writing $f(z)=\sum_{j\ge0}z^jf^{[j]}$, require that $f^{[0]}$
vanish except for $d=\ell\in2\mathbb Z\setminus\{0\}$ and that
\begin{equation}\label{eq:grid-base-smallness}
 \sum_{\ell,d}e^{a|\ell|}\|f^{[0]}_{\ell,d}\|_{L^1_u}
 \le\eta .
\end{equation}
Here $\eta>0$ is sufficiently small depending on $a,\lambda,p$;
the higher seminorms in \eqref{eq:grid-schwartz-assumption}
need only be finite. A polynomial in $z$ is allowed.
Choose $0\le\chi\le1$ in $C_c^\infty((-1,1))$ equal to one on
$[-1/2,1/2]$. Prescribe the real field
\begin{equation}\label{eq:grid-prescribed-field}
 E_\ell(t)=L^{-1}\sum_d f_{\ell,d}(\delta,t-c_{\ell,d}L)
                  \chi((t-c_{\ell,d}L)/L^\alpha).
\end{equation}
Let $F_t+vF_x+E F_v=0$ with
$F(0,x,v)=P(v)+\delta\sum_{b=\pm1}e^{ibx}Q_b(v)$, and write
$\rho_k(t)=\int F_k(t,v)\,dv$.

There are profiles $h^{[n]}_{k,d}\in\mathcal S(\mathbb R)$,
$n,k,d\ge1$, independent of $L$, with
\begin{equation}\label{eq:grid-profile-norm}
 h^{[n]}_{k,d}=0\quad\hbox{unless}\quad
 d\le2k,\quad |d-k|\le1+nD,\qquad
 \sum_{k,d}e^{\lambda k}
  \sup_x\langle x\rangle^A|\partial_x^Bh^{[n]}_{k,d}(x)|<\infty
\end{equation}
for all fixed $n,A,B$. For every $M,m\ge0$ there is a finite
$N=N(M,m)$ such that, for all sufficiently large $L$,
\begin{equation}\label{eq:grid-density-expansion}
 \sup_{0\le t\le2L+C}\sum_{k\ge1}e^{\lambda k}
 \max_{0\le j\le m}\left|\partial_t^j\left[
 \rho_k(t)-\sum_{n=1}^{N}\delta^n
       \sum_{d\ge1}h^{[n]}_{k,d}(kt-dL)\right]\right|
 \le C_{M,m}L^{-M}.
\end{equation}
The constant may depend on the fixed data and their finitely many
seminorms, but not on $L$. Equivalently, for each fixed truncation
$N$ the remainder is $O(\delta^{N+1})$ in the same norm.
Moreover $\rho_0=1$ and
$\rho_{-k}=\overline{\rho_k}$. The part generated from $P$ starts
at $n=2$. In particular \eqref{eq:grid-density-expansion} holds both
on $[0,2L-3L^\alpha]$ and through $2L+O(1)$, where the prescribed
field has already vanished. No bound on the number of base kicks
is imposed in any coefficient.

Set all profiles with $d>2k$ identically zero by convention.
The following symbol and variation formulas apply only to
$1\le d\le2k$.
For a word with initial mode $b=\pm1$, field labels
$(\ell_i,d_i)$, and
\begin{equation}\label{eq:grid-word-centers}
\begin{gathered}
 c_1\le\cdots\le c_r<c_*:=d/k,\quad
 k=b+\sum_i\ell_i>0,\quad 0<d=\sum_i d_i\le2k,\\
 H_i=d-kc_i-\sum_{j>i}\ell_j(c_j-c_i),
\end{gathered}
\end{equation}
put $A_i(v)=\int f^{[0]}_{\ell_i,d_i}(u)e^{i\ell_iuv}\,du$.
Sum over all such tuples, allowing arbitrary order within each
equal-center block, and divide a block of size $m_c$ by $m_c!$.
The resulting word symbols add to the inverse Fourier transform
of $h^{[1]}_{k,d}$:
\begin{equation}\label{eq:grid-leading-symbol}
 \int_{\mathbb R}h^{[1]}_{k,d}(x)e^{ixv}\,\frac{dx}{2\pi}
 =\sum_{b,\,\mathrm{words}}
   \frac{Q_b(v)\prod_{i=1}^r(-iH_iA_i(v))}
        {\prod_c m_c!}.
\end{equation}
Only nonempty words occur. In this formula all centers equal one,
all field labels are even, $H_i=-b$, and $d=k-b$; the strict
causality condition in \eqref{eq:grid-word-centers} is essential.
At degree $j+1$, $j\ge1$, coefficients depend only on
$f^{[0]},\ldots,f^{[j]}$. For $1\le d\le2k$ the change
from setting $f^{[j]}=0$ to its given value is linear in
$f^{[j]}$ and equals the strictly causal sum \eqref{eq:grid-leading-symbol}
with one insertion replaced by $f^{[j]}$ in every possible position,
now using the actual centers in \eqref{eq:grid-word-centers}.
\begin{proof}
The label conditions imply $\gamma\le c_{\ell,d}\le2-\gamma$
for a $\gamma>0$ depending only on $D$. Thus all field pulses lie
strictly inside $(0,2L-L^\alpha)$ for large $L$, and are also
inside $[L/c,2L-L^\alpha]$ for any sufficiently large fixed $c$.
The free nonzero density of the pump is zero for $t\ge0$ because
\begin{equation}\label{eq:grid-free-fourier}
 \widehat Q_+(w)=\frac{2\pi}{\Gamma(p)}
       (-w)^{p-1}e^w\mathbf1_{w<0},\qquad
 \widehat Q_-(w)=\widehat Q_+(-w).
\end{equation}
Prescribed smooth real fields have a global characteristic flow;
their integrated spatial derivatives are $O(L^{-1})$, and their
time-weighted integrals are $O(\eta)+O(\delta)$.

In $z=x-tv$ each insertion on mode $m$ acts by
$-E_\ell(s)e^{i\ell sv}(\partial_v-ims)$. For an ordered list
$0<s_1<\cdots<s_r<t$, read the density frequency $kt$ backwards.
At $s_i$ the outgoing spatial mode is $k-\sum_{j>i}\ell_j$.
Removing the later modulations gives the field factor
$-iE_{\ell_i}(s_i)U_i$, where
\[
 U_i=kt-\sum_{j>i}\ell_j s_j
       -\Big(k-\sum_{j>i}\ell_j\Big)s_i .
\]
The current modulation cancels in this difference since it shifts
frequency by $\ell_i s_i$ and spatial mode by $\ell_i$.
For initial mode
$(b,q_b)=(0,P),(1,Q_+),(-1,Q_-)$ set
$k=b+\sum_i\ell_i$, $d=\sum_i d_i$, $x=kt-dL$ and
$s_i=c_iL+u_i$. The exact factors are
\begin{equation}\label{eq:grid-scaled-brackets}
 w=x-\sum_i\ell_i u_i,\qquad
 L^{-1}U_i=H_i+L^{-1}V_i,\qquad
 V_i=x-ku_i-\sum_{j>i}\ell_j(u_j-u_i).
\end{equation}
Multiply $\widehat q_b(w)$ by
$\prod_i[-if_{\ell_i,d_i}(\delta,u_i)
\chi(u_i/L^\alpha)(H_i+L^{-1}V_i)]$ and integrate over the
original ordered-time domain. Include the scalar $\delta$ for
$b=\pm1$. This gives every coefficient below, including its sign.

We give the uniformity details needed before expanding these
factors. Choose an intermediate spatial radius strictly between
$\lambda$ and $a$. If $N_-:=\sum_{\ell_i<0}|\ell_i|$ and
$0\le s_1\le\cdots\le s_r\le t\le2L+C$, the forward and
backward forms of the brackets give
\begin{equation}\label{eq:grid-ordered-majorant}
 |U_i|/L\le C(1+N_-+|w|),\qquad
 e^{\lambda|k|}\le e^{\lambda|b|}
       \prod_i e^{\lambda|\ell_i|}e^{-2\lambda N_-}
 \quad (k>0).
\end{equation}
Retain a positive amount of spatial radius for label moments.
The exponential decay of \eqref{eq:grid-free-fourier}, or
$\widehat P(w)=e^{-|w|}$, and $e^{-2\lambda N_-}$ absorb the
$r$ brackets at cost $C^{r+1}r!$. Symmetrizing the absolute field
envelope on the ordered time simplex supplies $1/r!$.
Consequently the ordered series converges geometrically, after
shrinking a fixed parameter disk $|z|\le z_1$ so that the
integrated profile norm is small. Its order-$r$ tail is bounded
by $Cq^r$, $q<1$, uniformly in $L$ on this disk.

The same conclusion with a polynomial factor in $r$ holds for
any fixed number of time derivatives. Before the pulses start
there is no integral. Else $t\ge\gamma L/2$ and one can set
$s_i=t y_i$ on a fixed simplex. Then $w=t(k-\sum\ell_i y_i)$,
so the sign of $w$ stays fixed. Derivatives of $\widehat q_b(w)$
cost at most a fixed polynomial in $|w|$ times $e^{-|w|}$ up to
a constant, by differentiating along
this ray. At $w=0$ it is constant on the ray. Each $U_i$ is
linear in $t$ along the ray. Differentiating $t^{2r}$ from the
brackets and the volume costs at most polynomial factors in $r$,
and differentiating a pulse costs only its offset derivatives
and bounded factors $y_i$. On reverting to $s_i$, sum over all
placements of the differentiated insertions for symmetry. Only a fixed
number of factors need higher seminorms, so the geometric rate
can be retained with any fixed small enlargement. Label moments
use a further fraction of the radius margin.
The zero-kick terms were already evaluated explicitly.
This also proves equality with the physical density: the
characteristic map is holomorphic in an auxiliary multiplier of
the field on a disk of radius greater than one. Indeed the backward
position integral equation contracts in a fixed complex tube of
radius below $a/2$ around the real free path since the integrated
strip bounds of $E,E_x$ times $2L+C$ are small. Initial velocity
then stays within $O(1/L)$ of real velocity. The initial profiles
are analytic there with integrable majorants. Differentiating
transport at zero multiplier and dividing by the Taylor factorial
gives the ordered integrals of \eqref{eq:grid-scaled-brackets}
by successive time integration. Thus, for a prescribed error
power, one may first discard $r>K\log L$ and
$\sum_i|\ell_i|>K\log L$. Increasing $K$ pays every fixed
polynomial loss and leaves an error $O(L^{-M})$ in the norms
of \eqref{eq:grid-density-expansion}.

For the remaining words unequal rational centers are separated
by at least $(K\log L)^{-2}$. Their order is therefore exact on
the support of the cutoffs. The same observation applies to the
comparison of $c_r$ with $c_*=d/k$. A word with $c_r>c_*$ has
no pulse: on its time domain its Fourier mismatch is bounded
below by $cL/(\log L)^2$, up to $O(L^\alpha\log L)$.
Its Fourier factor and all fixed derivatives are negligible.
If $c_r<c_*$, the limiting integration domain is
\begin{equation}\label{eq:grid-tie-domain}
 \mathcal D(x)=\{u_i<u_j\text{ whenever }i<j, c_i=c_j\}.
\end{equation}
If $c_r=c_*$, add $u_r\le x/k$. This last restriction is
retained, including in higher coefficients: pulses centered at observation must
not be replaced by a noncausal full-space integral. Replacing
the actual domain by these domains changes the result only in
off-resonant regions or in profile tails. In detail, with cutoffs
still present, comparison of the observation time with a distinct
last center matters only when $|x|\gtrsim L/(\log L)^2$.
There all Fourier factors decay exponentially in $|x|$, since
$\sum|\ell_i u_i|\le K L^\alpha\log L$. Differentiation there
can use direct differentiation of the smooth Fourier tail and
translation of all insertions with the observation, at a cost bounded
by $\exp(O((\log L)^2))$ even by crude absolute bounds.
In particular if $d>2k$, integrality gives
$dL-kt\ge L-kC$ throughout the observation window. Thus
$|w|\ge L-kC-KL^\alpha\log L\ge L/2$ for these retained words,
since $k\le1+K\log L$. The exponential tail absorbs the same
differentiation and summation costs to every algebraic order.
For $d\le0$ the preceding $c_r>c_*$ estimate applies.

Discard words with $d\notin[1,2k]$ or $c_r>c_*$ before forming
profiles. For the remaining ordered centers expand each
$f(\delta)$ in powers of $\delta$, and each bracket in
\eqref{eq:grid-scaled-brackets} in powers of $L^{-1}=\delta^2$.
Integrate every resulting term over \eqref{eq:grid-tie-domain},
with the endpoint restriction just described, using
$\widehat q_b(x-\sum_i\ell_i u_i)$.
Collect terms of total power $n$, including the pump's initial
power one, into $h^{[n]}_{k,d}$. Sum over all word lengths.
These rules are independent of $L$.

To justify this last infinite sum, fix the total positive degree
and the number of $V$ factors. Only finitely many insertions can then
be nonbase or marked $V$ insertions. All remaining insertions have
$c_i=1$, $d_i=\ell_i$ even. At every such unmarked base insertion,
\begin{equation}\label{eq:grid-base-cancellation}
 H_i=-b+\sum_{j<i}(d_j-\ell_j),
\end{equation}
so its size is bounded by one plus $D$ times the number of
positive-degree insertions, independently of the number and sizes of
the base labels. The finitely many other brackets and marked
factors cost only fixed powers of the total label and offset
moments. Sorting the base times among the finitely many marked
times gives factorial denominators: if $R$ base insertions are split
among $s$ intervals, their reciprocal factorials sum to $s^R/R!$.
Thus their absolute sum is bounded by an exponential series,
with a fixed polynomial in $R$ for the marked factors. This
proves convergence for every fixed coefficient and in every
Schwartz seminorm, with a common reduced spatial radius.
Here is a differentiation argument that also covers an observation
boundary. Translate $x$ by $h$ and each offset $u_i$ by
$c_i h/d$. This preserves every tie and the last restriction
since $c_*/d=1/k$. It fixes $w$ exactly since $\sum\ell_i c_i=d$,
with all shift speeds bounded by two.
Thus derivatives fall only on polynomial factors and smooth
profiles. Use $|x|\le |w|+\sum|\ell_i u_i|$ for moments. The
marked-insertion bounds still apply and removal of the offset cutoffs
in each fixed coefficient costs $O(L^{-M})$ for any $M$ by
reserving additional Schwartz moments on a cutoff tail.

These estimates also justify the remainders, rather than merely
formal coefficient extraction. Taylor's theorem on the fixed
$z$ disk first truncates the positive degree with error
$O(L^{-M})$, choosing the degree after $M,m$ and the polynomial
loss in the differentiated majorant. On the logarithmically
truncated words expand the bracket product to a sufficiently high
fixed power of $L^{-1}$. In the remainder keep that many marked
$V_i/L$ factors and leave the other factors either unexpanded
or at $H_i$ by the integral Taylor formula. On $|x|\le L^{1/2}$
with the cutoffs present, every $|V_i|/L=o(1)$ uniformly.
Thus the unmarked base factors still have a fixed bound, and
the preceding factorial argument and the same translations handle
all fixed moments and derivatives. For $|x|> L^{1/2}$ use the
exponential Fourier tail as above. The omitted coefficient
tails in word length and label size obey the same estimates.
This proves \eqref{eq:grid-density-expansion}. Taking more terms
than any requested fixed $N$ and bounding the extra profiles
proves the equivalent fixed-order estimate, using a slightly larger
intermediate radius for powers of $k$ from time derivatives.

The defect identity $d-k=-b+\sum_i(d_i-\ell_i)$ gives
$|d-k|\le1+nD$ since only positive-degree insertions contribute
defect. The other restriction in \eqref{eq:grid-profile-norm}
comes from the observation window cutoff. For $b=0$,
$H_1=0$ identically, so every surviving term contains at least
one $L^{-1}$ factor. Conservation of mass gives $\rho_0=1$
exactly. Finally, at degree one only base pump words remain.
Their equal-center brackets all equal $-b$; summing the
permutations within that block symmetrizes its simplex into
$1/r!$ times full space. Fourier inversion then gives
\eqref{eq:grid-leading-symbol}. This argument also explains why
the displayed product formula is restricted to strictly later
output centers. At order $j+1$ a marked $f^{[j]}$ can occur
only once and only on a pump word with all brackets at leading
order. If $c_r=c_*$ then $H_r=0$. Otherwise each tied group can
be symmetrized separately since its brackets do not depend on
the order within the group. This gives the asserted linear term.
\end{proof}
\end{proposition}

\subsection{A real phase with a single positive harmonic in its exponential}
Our constraint is on charge strictly before $2L$. For an interaction
at $L$, the positive output $k$ from the negative pump is observed at
$(1+1/k)L$. Thus all $k\ge2$ must disappear, while $k=1$ must
survive. The same requirement on the force itself would be ineffective
because products of its harmonics would refill the excluded modes.
Take all leading centers equal to one. Then $H_i=-b$ and
$d=k-b$, so the only possible input is $b=-1$. In the angle $y$
at the pulse write $I=\sum_j A_{j,j}e^{ijy}$. The factorials sum
the nonconstant output to the corresponding coefficients of
$Q_-e^{-iI}$. Choose the real phase by
\[
 e^{-iI}=\frac{1+q e^{2iy}}{1+\bar q e^{-2iy}},
 \qquad q=\theta e^{-v^2},\quad 0<\theta\ll1 .
\]
The logarithm converges absolutely. The only strictly positive
harmonic on the right is two, with coefficient $q$. This selects
$(k,d)=(1,2)$ at the terminal boundary and kills every earlier
leading output.

Indeed the denominator is the conjugate of the numerator, so
the logarithm chosen continuously from $q=0$ gives a real $I$.
Expanding the reciprocal gives frequencies $-2j$, $j\ge0$.
After multiplication the only positive frequency is $2$.
The initial factor $e^{-iy}$ changes it into the desired first mode.

\subsection{Inverting the remaining charge response}
For instance the observation $(k,d)=(2,1)$ is corrected by a
variation at $(3,1)$, before the common pulse. For $(2,3)$ the
diagonal variation is at $(3,3)$ and we must also account for
interactions at the common pulse. Both outputs are strictly earlier
than $2L$. The useful ordering concerns $k-d$, since the individual
spatial frequencies need not stay bounded.
At the next order one must match the prescribed field itself.
Inserting one varied pulse at $(k+1,d)$ with no other factors gives
$-iQ_-d/(k+1)$ times its amplitude. Terms containing base pulses
have $d>k$, so the coefficients with $d\le k$ can be solved first.
The marked factor formula \eqref{eq:echo-grid-marked} sums the
other insertions, and Lemma~\ref{lem:echo-grid-inverse} gives the
inverse with a loss of strip width and polynomial velocity weights.
At order $\delta^{j+1}$ the unknown order-$j$ pulse occurs just once
in the leading expression. Iterating the same inverse a fixed number
of times therefore pays any prescribed finite derivative cost.
To see why this inversion can be repeated, put $q_0=\ell-e$
for a signed varied label $(\ell,e)$, and write $j$ for the sum of
the base labels. After the diagonal inverse the target defect is
$(k+1)-d=q_0+b+1$. For a late observation ($d>k$) we have $q_0+b<0$, hence it lies
between $q_0$ and zero. Thus iteration does not enlarge the strip
of defects, even with conjugate inputs. On this strip the marked
coefficient is bounded by $C(2+|j|)$ times a Fourier coefficient of
$e^{-icI}-1$ with bounded $c$. Its exponential weighted sum is
$O(\theta)$ by the logarithm series. The factors $(k+1)/d\le1$
and $Q_b/Q_-$ for $d>k$ are bounded. This gives a convergent
Neumann series. A fixed number of velocity derivatives can fall on
only that many factors, so their additional cost is polynomial in
the iteration index.

\begin{lemma}[Inverting the pump response on the grid before the terminal pulse]
\label{lem:echo-grid-inverse}
Let $p\ge1$ be an integer, $Q_+(v)=(1+iv)^{-p}$,
$Q_-=\overline{Q_+}$, and use the integer index sets
\[
 \mathcal O=\{(k,d): k\ge1,\ 0<d<2k\},\qquad
 \mathcal I=\{(k+1,d):(k,d)\in\mathcal O\}.
\]
For inputs $A_{\ell,e}(v)$ on $\mathcal I\cup\{(2,2)\}$ include the coefficients
$A_{-\ell,-e}=\overline{A_{\ell,e}}$, taking all other entries zero.
The normalization for an electric pulse $L^{-1}f_{\ell,e}(u)$ at
$t=eL/\ell+u$ is $A_{\ell,e}(v)=\int f_{\ell,e}(u)e^{i\ell uv}\,du$.
For an output density profile $h$ in $x=kt-dL$ the normalization
is $\int h(x)e^{ixv}\,dx/(2\pi)$.

Define the pump coefficients $\mathcal P_{k,d}$ on $\mathcal O$
by summing over $b=\pm1$ and lists of one or more signed inputs
with $k=b+\sum_i\ell_i$, $d=\sum_i e_i$ and
$\tau_1\le\cdots\le\tau_s\le d/k$, $\tau_i=e_i/\ell_i$.
The summand is
\begin{equation}\label{eq:echo-grid-product}
 Q_b\frac{\prod_{i=1}^s(-\mathrm i H_i A_{\ell_i,e_i})}
              {\prod_{\tau} n_\tau!},
 \qquad H_i=-b\tau_i-\sum_{j<i}\ell_j(\tau_i-\tau_j),
\end{equation}
where $n_\tau$ counts entries at the same time and the sum includes
all distinct orders within ties. Only the constant and linear terms
at the following array are needed. For $a(v)=\theta e^{-v^2}$,
$\theta$ real, set
\begin{equation}\label{eq:echo-grid-base}
 A^0_{2j,2j}=i(-1)^{j+1}a^j/j\quad (j\ge1),
 \qquad A^0_{\ell,e}=0\quad\text{at all other positive indices}.
\end{equation}
For $0<r'<r$, integer $M\ge0$ and sufficiently small $|\theta|$
depending only on $M,p,r$, $\mathcal P(A^0)=0$ on $\mathcal O$.
If the terminal indices $d=2k$ are also evaluated, only $(1,2)$
can be nonzero, with value $Q_- a$.

Keep $(2,2)$ fixed, so that variations $U$ are supported on
$\mathcal I$ and their conjugates. Write $\mathcal L U$ for the coefficient linear in real $z$ in
$\mathcal P(A^0+zU)$. For nonnegative integers $m,J$ use the norm
on the relevant positive index set
\[
 \|G\|_{r,m,J}=\sum_{k,d}e^{rk}\sum_{j=0}^J
   \sup_{v\in\mathbb R}\langle v\rangle^m|\partial_v^jG_{k,d}(v)| .
\]
For every $C^J$ output $G$ supported on $|k-d|\le M$ with
$\|G\|_{r,m+p,J}<\infty$, there exists a $C^J$ input $U$ supported
on $|\ell-e|\le M+1$ satisfying on \emph{all} of $\mathcal O$
\begin{equation}\label{eq:echo-grid-estimate}
 \mathcal L U=G,\qquad
 \|U\|_{r',m,J}\le C_{M,p,r,r',m,J}\|G\|_{r,m+p,J}.
\end{equation}
The same real-linear choice works for all $m,J$.
\begin{proof}
Set $I(y,v)=\sum_j A^0_{j,j}(v)e^{ijy}$, including negative indices.
The logarithm series gives
\[
 e^{-iI}=\frac{1+a e^{2iy}}{1+\bar a e^{-2iy}} .
\]
All base kicks have time one. A nonzero contribution requires
$d/k>1$, since $H_s=d-k\tau_s$ vanishes at equality. Then $b=-1$
and $k=d-1$. The required positive Fourier coefficient of $e^{-iI}$
at $d$ vanishes except at $d=2$, proving both base assertions.

Label a single varied input by $(\ell,e)$, possibly signed, and set
$\tau=e/\ell$, $q=\ell-e$. With total base frequency $j$,
\begin{equation}\label{eq:echo-grid-shift}
 k=\ell+b+j,\qquad d=e+j,\qquad k-d=q+b .
\end{equation}
The term without base entries must have $e>0$, $\ell>0$, $b=-1$
by strict time ordering at the output. This gives the diagonal map
\[
 (\mathcal D U)_{k,d}=-i Q_- \frac{d}{k+1} U_{k+1,d}.
\]
Every term with base entries requires $d/k>1$. Thus all equations
with $d\le k$ determine the early inputs $\ell-e\ge1$ by
$U_{k+1,d}=i(k+1)G_{k,d}/(d Q_-)$. This costs at most the loss
from $r$ to $r'$ and $p$ powers of $\langle v\rangle$, by polynomial
differentiation. These early inputs have $1\le\ell-e\le M+1$.

Consider now terms with at least one base entry. After removing the
factor $Q_b U_{\ell,e}$ their combined coefficient at $j$ is
\begin{equation}\label{eq:echo-grid-marked}
 (-i H)\,[e^{-i c I}-1]_j,\qquad
 (H,c)=
 \begin{cases}
 (-b\tau,-b-q),&\tau<1,\\
 (-b,-b),&\tau=1,\\
 (-b\tau-j(\tau-1),-b),&\tau>1 .
 \end{cases}
\end{equation}
Here brackets denote the spatial Fourier coefficient, and one keeps
only $d/k>\max(1,\tau)$. Indeed when $\tau<1$ every base bracket
includes $-\ell(1-\tau)$. When $\tau>1$ the varied bracket includes
all the base kicks. For $\tau=1$, marking one of the tied entries
cancels one factor in the factorial, also when labels coincide.
These computations follow directly from \eqref{eq:echo-grid-product}.

Apply $\mathcal D^{-1}$ to the late outputs $d>k$ and denote by
$T$ the resulting contribution of \eqref{eq:echo-grid-marked}, extended
by zero in the early input modes. Its target index is $(k+1,d)$,
of defect $q+b+1\le0$. A signed source with $q>0$ cannot contribute
since $q+b<0$ is required. For $q\le0$ the target defect lies
between $q$ and zero. Consequently $T$ preserves $|\ell-e|\le M+1$
even with conjugation. The same support property holds for
$\mathcal D^{-1}G$. This also accounts for output indices outside the
support of $G$.

For the norm estimate on this strip, $|c|\le M+2$,
$|H|\le 2+|j|$, $(k+1)/d\le1$ for $d>k$, and
$Q_b/Q_-$ has bounded derivatives of each fixed order. For any
fixed integer $h\ge0$,
\[
 \sum_j e^{r|j|}(2+|j|)\sup_v
   |\partial_v^h [e^{-ic I}-1]_j|
 \le C_{M,r,h}|\theta|.
\]
Indeed the series for $I$ has this bound by
\eqref{eq:echo-grid-base}, using for instance
$|\theta|e^{2r}<1/2$. The weight is submultiplicative, so expanding
the exponential gives the bound, with at most a polynomial in the
number of factors for the derivatives. This proves the absolute
convergence needed for the constant and linear terms. For fixed
source, $b,j$ give at most one output, and
$e^{r'(k+1-|\ell|)}\le e^{r(2+|j|)}$.
It follows by summation, counting both source signs, that
\[
 \|TU\|_{r',m,0}\le C_{M,p,r}|\theta|\,\|U\|_{r',m,0}.
\]
The same estimate holds with a constant depending also on $h$
if $h$ derivatives fall on the operator coefficients. Take the
undifferentiated bound below $1/2$. Then
$U=\sum_{n\ge0}(-T)^n\mathcal D^{-1}G$ solves the equations.
For $J$ derivatives there are at most $C_J(1+n)^J$ distributions
of the derivatives, counting multiplicities, and at least $n-J$
undifferentiated operators when $n\ge J$. Hence the same series
converges in the claimed norm and proves \eqref{eq:echo-grid-estimate}.
\end{proof}
\end{lemma}

\subsection{An exact correction at fixed initial average}
The expansion only gives a small error. To eliminate it, keep the
force fixed, so that observation is linear in the initial distribution.
For free transport a smooth time signal $y_k$ extended to the line
has the lift
\[
 h_k(v)=\frac{|k|}{2\pi}\int y_k(s)e^{iksv}\,ds,\qquad k\ne0.
\]
Taking $\widehat h_k(kt)$ recovers $y_k(t)$ exactly. The factor
$|k|$ cancels the Jacobian of the restriction to the line $\xi=kt$.
Set $h_0=0$ to preserve the marginal at each velocity.

In a force field we replace $x+sv$ by $X_s$. We must now project
off the initial spatial mean after lifting. Also, observation at
$t$ and lifting at $s$ involve two different positions. The change
of variable to the chord velocity $(X_s-X_t)/(s-t)$ recovers the
same Fourier inversion. Its Jacobian error and the cost of the
projection must be small even as $s$ approaches $t$. The relevant
small parameter is $T\int\|E\|\,dt$ in a spatial analytic norm.
We arrange its smallness by fixing $\theta$ first.
\begin{lemma}[Correcting the density of a prescribed weak force with mean-zero data]
\label{lem:echo-chord-control}
Use normalized spatial measure on the $2\pi$ torus. Fix $\lambda>0$,
an integer $m\ge5$, $T\ge2$, and a real smooth force $E$ compactly
supported in time in $(0,T)$. Write $X_t(x,v)$ for the lifted
position from initial $(x,v)$ under $\ddot X=E(t,X)$, and $A h$
for the nonzero spatial modes of the density of the pushforward
of $h(x,v)$ by this flow. Assume
\begin{equation}\label{eq:chord-control-small}
 T\sum_j e^{4\lambda |j|}\int|\partial_t^a E_j(t)|\,dt
 \le \eta_a,\qquad a\ge0,
\end{equation}
where $\eta_0$ is sufficiently small depending only on $\lambda$
and the other bounds are finite. Let $g_{-k}=\overline{g_k}$,
$k\ne0$, be smooth on $[0,T]$ with
$G_a=\sum_{k\ne0} e^{\lambda |k|}\sup_{[0,T]}|\partial_t^a g_k|$
finite for all $a$. Then $Ah=g$ on this interval for some real
smooth $h$ of zero initial spatial mean at every velocity, with
\begin{equation}\label{eq:chord-control-cost}
 \sup_{x,v}\langle v\rangle^{4}
 \sum_{i+j\le m-4}|\partial_x^i\partial_v^j h|
 \le C T^{m+1}\sum_{a=0}^m G_a .
\end{equation}
Here $C$ depends only on $\lambda,m,\eta_0,\ldots,\eta_m$.
For fixed inputs the same $h$ is Schwartz in velocity uniformly
in space, including every mixed spatial and velocity derivative.
It suffices that $g$ extend smoothly to $[-1,T+1]$ with the same
bounds up to fixed factors, as will be used below.
\begin{proof}
Take a smooth cutoff $\chi$ supported in $(-1,T+1)$ and one on
$[0,T]$, with $0\le\chi\le1$ and derivatives bounded independently
of $T$. Extend $g$ to this larger interval. To see the claimed
generality, one can use the smooth extension theorem of Seeley~\cite{seeley}
on each endpoint with an interior cutoff at distance one. In its
reflection formula $\sum_j a_j f(-2^j t)$ for the exterior half-line
the coefficients have $\sum |a_j|2^{ja}<\infty$ for every $a$,
and $\sum a_j(-2^j)^a=1$. Equivalently take the Lagrange weights
at $1$ for the nodes $-2^j$, $j\ge0$, by passing to the limit
from finite lists. The factors for indices below $j$ give a bound
$C^j2^{-j(j+1)/2}$ and those above are uniformly bounded in product,
which justifies the moment identities by polynomial interpolation.

For smooth $f$ supported on the enlarged interval use the lift
\begin{equation}\label{eq:chord-adjoint}
 U f(x,v)=\sum_{\ell\ne0}\frac{|\ell|}{2\pi}
 \int f_\ell(s)e^{i\ell X_s(x,v)}\,ds,\qquad
 \Pi h(v)=\int h(x,v)\,\frac{dx}{2\pi}.
\end{equation}
The norm $|f|_a$ below is the norm defining $G_a$ on the extended
interval. For free motion $AU=1$ and $\Pi U=0$ by Fourier inversion.
We prove that $R=A(1-\Pi)U-1$ satisfies
\begin{equation}\label{eq:chord-tame}
 |R f|_a\le C_\lambda\eta_0 |f|_a+
 C_a\sum_{j<a}|f|_j
\end{equation}
on the enlarged interval, with constants of the indicated dependence
and the first independent of $a$.

Here and below expansions in spatial Fourier series of the force
can be integrated as series of plane waves in the velocity variable,
with absolute majorants before integration in velocity. We give the
bounds in detail. For $AU$ at output $k\ne0$ and time $t$, change
initial variables by volume preservation to $y=X_t$, $V=\dot X_t$,
then to $y,w=(X_s-X_t)/(s-t)$ for $s\ne t$. The path on the chord is
\[
 X_r=y+(r-t)w+Z_r,\qquad
 Z_r=\int_{[t,s]}G_{t,s}(r,u)E(u,y+(u-t)w+Z_u)\,du ,
\]
where $[t,s]$ denotes the unoriented interval and $G$ is the
Dirichlet Green kernel for the second derivative. Its absolute value
is bounded by $T+2$ and its endpoint derivative in $r$ by one.
Smallness in \eqref{eq:chord-control-small} gives contraction for
$Z$, and $V=w+\partial_r Z_t$ has derivative in $w$ within
$C_\lambda\eta_0$ of one. Thus the change is global.
The Jacobian correction $\partial_w\partial_r Z_t$ is a sum over
force labels $j_i$ and integration times $u_i$ between $t,s$,
with phases
\[
 \exp\left(i\sum_i j_i(y+(u_i-t)w)\right).
\]
Indeed expand the integral equation using
$e^{ij Z}=\sum_{p\ge0}(ij Z)^p/p!$.
For $r$ force factors, each rooted ordered tree has child counts
$p_i$ summing to $r-1$ and coefficient bounded by
\[
 (T+2)^r\left(\sum_i |j_i|\right)
 \prod_i \frac{|j_i|^{p_i}}{p_i!}|E_{j_i}(u_i)|.
\]
The root derivative removes one Green factor and differentiation
in $w$ costs at most $(T+2)\sum |j_i|$. There are at most $4^r$
tree shapes by the parenthesis encoding. With weight
$e^{2\lambda\sum |j_i|}$ the integrated absolute majorant at
order $r$ is at most $(C_\lambda\eta_0)^r$, using
$x^p/p!\le \lambda^{-p}e^{\lambda x}$ and the remaining exponential
margin for the sum. This proves convergence and supplies bounds
independent of $s,t$ even when the times are integrated after
taking the supremum of the kernel factors.

Spatial integration imposes $k=\ell+\sum j_i$. Integration in $w$
gives $2\pi$ times a delta at
\begin{equation}\label{eq:chord-delta}
 \ell(s-t)+\sum j_i(u_i-t)=0 .
\end{equation}
At fixed $u_i$ integration in $s$ cancels exactly the $|\ell|$
in \eqref{eq:chord-adjoint}. Equivalently use a smooth velocity
cutoff $\psi(w/N)$ equal to one near zero, whose Fourier transform
is an approximate identity with bounded $L^1$ norm; this gives
the same bound without requiring pointwise delta evaluation at
an ordering boundary. The constant Jacobian part gives $f_k(t)$.
For derivatives translate $s,u_i$ simultaneously with $t$ before
differentiation. All kernel factors, order restrictions and phases
in \eqref{eq:chord-delta} are invariant. Only $f$ and force factors
are differentiated. Terms with a derivative of the force have at
most a polynomial in $r$ for fixed $a$ in the majorant, replacing
at most $a$ small bounds by the corresponding $\eta_j$.
The estimate for the top derivative uses just the undifferentiated
majorant. Since $e^{\lambda|k|}\le e^{\lambda|\ell|+\lambda\sum|j_i|}$,
this proves \eqref{eq:chord-tame} for $AU-1$.

To justify the chord cutoff, first cut off the absolutely convergent
lift integral in initial velocity at $\psi(v/N)$. The difference
from the chord cutoff tends to zero in the integrated formula:
$|w-v|=O(1)$ and $|\partial_s w|\le \|E\|_\infty$ at fixed initial
point, so the cutoff difference and its $s$ derivative are $O(1/N)$
on $|v|\asymp N$. Integrate once in $s$ against $e^{i\ell sv}$,
using $|\dot X_s-v|=O(1)$, to gain another inverse power of $N$.
The differentiated estimates above pass distributionally to the
limit, with bounds for every order giving smooth representatives.

For $A\Pi U$ use two independent initial positions $x,x'$ at the
same velocity $v$ and expand both factors
$e^{-ikX_t(x,v)}$ and $e^{i\ell X_s(x',v)}$. Now the displacements
use the forward integral with kernel $(r-u){\bf1}_{u<r}$ starting
at $-\infty$, valid also for negative times because $E=0$ there.
For a factor with exterior label $q$ the extra root costs
$|q|^p/p!$ for $p$ children. The preceding majorant with this
additional root, using $|q|^p/p!\le (2/\lambda)^p e^{\lambda |q|/2}$,
bounds the sum of absolute kernels with $r$ force factors by
$e^{\lambda |q|/2}(C_\lambda\eta_0)^r$ with weight
$e^{2\lambda\sum|j_i|}$. Each independent spatial average requires
$\sum j_i=-q$, hence $r\ge1$ and leaves exponential decay
$e^{-3\lambda |q|/2}$ in the unweighted bound. The velocity phase
is $\ell s-kt+\sum j_i u_i$, invariant under simultaneous
translation because the two label sums add to $k-\ell$.
The initial velocity cutoff therefore gives the same cancellation
of $|\ell|$ and the same derivative estimates. Summing over $k,\ell$
proves \eqref{eq:chord-tame} for the projection term as well.

Solve $f=\chi(g-Rf)$ by iteration from zero. The bound at order
zero contracts, and at each higher order the differentiated
iteration for successive differences is summable by induction
using \eqref{eq:chord-tame}. This gives $|f|_a\le C_a\sum_{j\le a}G_j$.
Take $h=(1-\Pi)Uf$. It is real by symmetry and has the desired
density and mean.

Finally derivatives of $X_s-x-sv$ up to any fixed order in
$x,v/T$ in the sense of the operators $\partial_x,T^{-1}\partial_v$
are bounded uniformly, by differentiating the forward equation
and absorbing its linear term via \eqref{eq:chord-control-small}.
For velocity decay, to avoid losses from high time derivatives of the
trajectory, expand the forward displacement as
above with exterior label $\ell$. The phase is
$\ell x+\ell sv+\sum j_i(x+u_i v)$.
Simultaneous translation of $s,u_i$ differentiates it by
$i(\ell+\sum j_i)v$. For terms with
$|\ell+\sum j_i|\ge1$ this pays four powers of $v$ by integration
by parts, with derivatives on the force and $f$ only. The terms
with zero sum are exactly removed by $1-\Pi$.
Spatial and velocity derivatives cost at most
$(T+2)^{m-4}(1+|\ell|+\sum |j_i|)^{m-4}$, absorbed using the
exponential margins, and translating those polynomial factors
costs no more. The $s$ integration costs $T+2$. This proves
\eqref{eq:chord-control-cost}. For fixed $T$ and any desired
derivative orders repeat the translation integration by parts
an arbitrary number $b$ of times on the same projected series.
There are no boundary terms since the order restrictions are
translation invariant and the time factors are compactly supported.
At tree order $r$ the extra placements cost at most $C_b(1+r)^b$,
with at most $b$ force factors using higher seminorms. The other
factors retain geometric summability, and the exponential label
margin pays for every fixed derivative polynomial. This bounds
each derivative times $v^b$ without any uniformity in $b$ or $T$.
For the unprojected lift used in justifying
the cutoff, absolute convergence in $v$ also follows by integrating
twice against $e^{i\ell sv}$ since $\dot X_s-v$ and $\ddot X_s$
are bounded. The latter argument is for fixed $T$.
\end{proof}
\end{lemma}

\subsection{Stopping the prescription and observing the echo}
The free trace tests a future position, whereas the true field
acts throughout the final interval. We bound the difference by
keeping the linear response to the background and expanding only
the error. The Cauchy law has infinite kinetic energy, so the
uniform field estimate used in this argument requires a separate
relative functional.
\begin{lemma}[A short self-consistent restart preserves the scale of a free return]
\label{lem:echo-short-restart}
On the normalized $2\pi$ circle times the velocity line, let
$B=P=1/(\pi(1+v^2))$ or $B=\mu=\pi^{-1/2}e^{-v^2}$.
Consider a classical solution on $[T,t_f]$, $t_f=T+W$, $W\ge1$, of
\[
 F_t+vF_x+EF_v=0,\qquad E_x=\int F\,dv-1,\qquad \langle E\rangle_x=0 .
\]
Write $h=F(T)-B$, $H=\|h\|_1<\infty$, $M=\sup_{[T,t_f]}\|E\|_\infty$,
$E_1=\langle e^{-ix}E\rangle_x$ and
$\widehat B(u)=\int e^{-iuv}B(v)\,dv$. Then
\begin{equation}\label{eq:restart-free-trace}
\begin{aligned}
 \iint e^{-ix-iWv}h\,\frac{dx}{2\pi}\,dv
 &=iE_1(t_f)+i\int_0^W u\widehat B(u)E_1(t_f-u)\,du+\mathcal R,\\
 |\mathcal R|&\le MHW^2/2+M^2\|B'\|_1W^3/6 .
\end{aligned}
\end{equation}
Suppose $0<\delta\to0$, $\delta W^4=o(1)$, $H\le C\delta$ and
\begin{equation}\label{eq:short-restart-input}
 \left|\iint e^{-ix-iWv}h\,\frac{dx}{2\pi}\,dv\right|\ge c\delta,\qquad c>0 .
\end{equation}
Then $M\ge c'\delta$ for sufficiently small $\delta$, with $c'>0$
depending only on $c,C$. For each fixed $C_2$, if $M\le C_2\delta$
then $\sup_{[T,t_f]}|E_1|$ is at least $c\delta/3$ for $P$ and
$c\delta/4$ for $\mu$ for sufficiently small $\delta$.
\begin{proof}
The material derivative of $g=F-B$ is $-EB'$. Volume preservation
gives $\|g(T+r)\|_1\le H+rM\|B'\|_1$ for $0\le r\le W$.
Test the full equation at time $s$ against
$\psi=e^{-ix-i(t_f-s)v}$. The free streaming derivative vanishes,
and the force term in the derivative of the pairing is
$-i(t_f-s)\iint\psi EF\,dx\,dv/(2\pi)$. A smooth velocity cutoff
at radius $R$ adds at most $CM\|F(s)\|_1/R$, which vanishes
after time integration as $R\to\infty$ by the preceding bound.
The final pairing is $iE_1(t_f)$ by Poisson. Integrate backwards,
split $F=B+g$ and set $u=t_f-s$. The background gives the integral
in \eqref{eq:restart-free-trace}, while the remainder costs at most
$\int_0^W Mu[H+(W-u)M\|B'\|_1]\,du$, as claimed.

The integrals over $u>0$ of $u e^{-u}$ and $u e^{-u^2/4}$ are
one and two. Under $M\le C_2\delta$ the remainder is $o(\delta)$,
so \eqref{eq:short-restart-input} gives the two mode bounds.
For the unconditional assertion take $C_2=1$ or use $M>\delta$.
\end{proof}
\end{lemma}

\begin{proposition}[Uniform field control for the infinite-energy Cauchy equilibrium]
\label{prop:cauchy-field-energy}
On the normalized $2\pi$ torus let $P=1/(\pi(1+v^2))$,
$F_t+vF_x+EF_v=0$, $E_x=\int F\,dv-1$, $\int E\,dx=0$.
Suppose a classical solution starts from $P+h$ with
$\|\langle v\rangle^2 h\|_{H^2_{x,v}}\le\varepsilon$ sufficiently
small and total mass one. Throughout its lifespan,
\begin{equation}\label{eq:cauchy-renormalized-energy}
 \int \Phi(F/P)\,\frac{dx}{2\pi}\,dv+\pi\|E\|_2^2
 =\int \Phi(1+h/P)\,\frac{dx}{2\pi}\,dv+\pi\|E(0)\|_2^2
 \le C\varepsilon^2,\qquad \Phi(r)=r-1-\log r .
\end{equation}
In particular $\|E\|_\infty\le C\varepsilon$ with an absolute constant.
\begin{proof}
Sobolev embedding gives $|h/P|\le1/2$. Taylor's theorem and
Cauchy--Schwarz in velocity followed by the mean-zero Poisson
bound give the initial estimate. On any compact time interval
velocity displacement is bounded by some $M$. Hence $r=F/P$
is bounded above and away from zero there by characteristics.
Also $r-1$ is continuous in time in $L^2_{x,v}$. Indeed with
initial labels $(X_0,V_0)$ write
\[
 r-1=\frac{P(V_0)}{P(v)}(h/P)(X_0,V_0)+\frac{P(V_0)}{P(v)}-1 .
\]
The ratio is bounded and the last term is $O_M(\langle v\rangle^{-1})$.
Use volume preservation and approximation by compactly supported
continuous functions for the first term. Thus
$j=\int v(F-P)\,dv$ exists in $C_t L^2_x$ by $vP\in L^2_v$.
Subtract the equation for the fixed $P$ and integrate with a
smooth expanding velocity cutoff to obtain
$\partial_t\int(F-P)\,dv=-\partial_x j$ in distributions,
since the force term is a velocity derivative of $EF$ with
integrable tails. Consequently $E_t=-j+\int j\,dx/(2\pi)$.

Direct differentiation gives
\[
 (\partial_t+v\partial_x+E\partial_v)\Phi(r)
 =2\pi v E(F-P).
\]
Integrate with the same cutoff, then let it expand. The right
side is absolutely integrable on compact time intervals and the
cutoff derivative costs its supremum times the uniformly finite
integral of $\Phi(r)$ there. This proves
\eqref{eq:cauchy-renormalized-energy} without subtracting infinite
kinetic energies. Finally $|r-1|\le C(\sqrt{\Phi(r)}+\Phi(r))$
for $r>0$ by Taylor expansion and the limits at zero and infinity.
Multiplying by $P\in L^2\cap L^\infty$ and integrating gives
$\|F-P\|_1\le C\varepsilon$. The mean-zero primitive of its
velocity integral has the asserted supremum bound.
\end{proof}
\end{proposition}

We can now choose the order of the pulse expansion. It must pay
for differentiating the lifted correction in the initial norm as
well as leave a pointwise margin relative to the Cauchy tail.
\begin{theorem}[A self-consistent late field comparable to the initial smooth perturbation]
\label{thm:echo-programmed-revival}
Use normalized spatial measure on $\mathbb R/(2\pi\mathbb Z)$
and the repulsive system
\[
 F_t+vF_x+EF_v=0,\qquad E_x=\int_{\mathbb R}F\,dv-1,\qquad
 \int E\,dx=0,\qquad P(v)=1/(\pi(1+v^2)).
\]
For each integer $\sigma\ge5$ there are $c,C>0$ such that for
all sufficiently small $\varepsilon>0$ there are smooth positive
data of spatial average exactly $P$ with
$\|\langle v\rangle^2(F(0)-P)\|_{H^\sigma}\le\varepsilon$
and a classical solution through a time
$c\varepsilon^{-2}\le t_*\le C\varepsilon^{-2}$ with
\begin{equation}\label{eq:programmed-revival-target}
 |E_1(t_*)|\ge c\varepsilon .
\end{equation}
The field of the constructed solution vanishes on an initial
interval of length at least $c\varepsilon^{-2}$.
For the same perturbation the mode-one field linearized at $P$
is $o(\varepsilon)$ uniformly on $[0,\infty)$.
Constants may depend on $\sigma$.
\begin{proof}
Put $L=\delta^{-2}$ with $\delta>0$ a sufficiently small fixed
multiple of $\varepsilon$, $W_0=L^{1/10}$, $T=2L-3W_0$.
Use $Q_+=(1+iv)^{-p}$ with a fixed integer $p\ge8$,
$Q_-=\overline{Q_+}$ and preliminary data
\[
 F^0=P+\delta(e^{ix}Q_++e^{-ix}Q_-).
\]
We first prescribe a field on $(0,T)$ so that the density
of these data transported by the prescribed field satisfies
Poisson's equation up to an arbitrarily high algebraic order,
while its future free trace at $2L$ is large. All choices of
orders and spatial radii precede the final choice of $\delta$.

\emph{Matching the coefficients.}
Fix $m=\sigma+4$ and an integer $N>2(m+1)+4$.
Use the pulses of Proposition \ref{prop:echo-grid-prescribed-expansion},
with coefficients polynomial through degree $N-1$ in $\delta$,
and time offsets $s=t-eL/\ell$. Write
\[
 E_\ell(t)=L^{-1}\sum_e\chi(s/W_0)
       \sum_{j=0}^{N-1}\delta^j f^{[j]}_{\ell,e}(s),\qquad
 A^{[j]}_{\ell,e}(v)=\int f^{[j]}_{\ell,e}(s)e^{i\ell sv}\,ds .
\]
Here $0\le\chi\le1$ is a fixed smooth cutoff equal to one for
$|s/W_0|\le1/2$ and supported in $|s/W_0|<1$.
The positive labels have $0<e<2\ell$ and bounded $|\ell-e|$,
and negative labels give conjugates. The base array $A^{[0]}$
is \eqref{eq:echo-grid-base} for a small fixed $\theta>0$.
Recover time profiles by inverse Fourier transform, with factor
$|\ell|/(2\pi)$, throughout the construction. A finite loss in
exponential radius absorbs any fixed polynomial in $|\ell|$.

Denote the nonzero density modes of the preliminary transport
by $\rho^0$. Expand $\rho^0_k-ik E_k$ in offsets $x'=kt-dL$
for $k>0$ through order $N$. The order $\delta$ coefficient
in the convention $\int h(x')e^{ix'v}\,dx'/(2\pi)$ is
$\mathcal P(A^{[0]})$ from Lemma \ref{lem:echo-grid-inverse}.
Indeed the homogeneous part and the prescribed field start at
$\delta^2$, and the final pump bracket at a tied output vanishes
at leading order. The order $\delta$ terms vanish on
$0<d<2k$ and the terminal coefficient at $(1,2)$ is
$\theta Q_- e^{-v^2}$.

At order $\delta^{j+1}$ for $1\le j<N$ on these same interior
indices, the coefficient has the form
\begin{equation}\label{eq:programmed-triangular}
 \mathcal L A^{[j]}+G^{[j]}.
\end{equation}
In fact an occurrence of degree $j$ at this order is possible
only once, in the leading pump expression, with all other
inputs of degree zero. This gives precisely its real derivative.
All coefficients in $G^{[j]}$ are determined by previous choices,
are Schwartz in $v$ with exponential summability in $k$, and
have bounded $|k-d|$ by the expansion proposition. This includes
the subtraction of the field, whose coefficient in the offset
coordinate is $ik f^{[j-1]}_{k,d}(x'/k)$ before transformation.
Removal of the cutoff in these profiles costs a rapidly small
error by the Schwartz bounds.

Apply \eqref{eq:echo-grid-estimate} to $-G^{[j]}$, only varying
the indices in $\mathcal I$. This cancels \eqref{eq:programmed-triangular}
on the whole interior. To make the choice of $\theta$ unambiguous,
bound the defect widths in advance. Starting with zero, a common
bound $D_j$ for preceding arrays can be replaced by
$2+(N+1)D_j$ at the next step, by summing the at most $N$ nonbase
defects, the initial spatial label of size at most one, and the
unit shift in the inverse. Use finitely many strictly decreasing
positive exponential radii, for example subdividing $[1,4]$
into $4N+10$ equal steps and spending one step for each Fourier
conversion, expansion and inversion. Take $\theta$ sufficiently
small for all these applications, including the smallness in
\eqref{eq:chord-control-small} at some $0<4\lambda<1$.
Only the base requires smallness independent of $\delta$.
All other arrays are fixed before reducing $\delta$.

\emph{From the expansion to exact data.}
The bounded defects and the strict inequalities $0<e<2\ell$
put the field centers a fixed fraction of $L$ away from both
endpoints $0,2L$. Thus $E$ has compact support inside $(0,T)$,
vanishes through a fixed multiple of $L$, and satisfies
\eqref{eq:chord-control-small} with $T$ as here and constants
uniform in $\delta$, by integration of the pulse derivatives.
In particular $T\int\|E\|_\infty=O(1)$.
The terminal coefficients centered at $2L$ are rapidly small on
$[0,T]$. Apply \eqref{eq:grid-density-expansion} at a radius
$\lambda'>\lambda$ below the final available radius, using
$\sum_{k\ge1}e^{-(\lambda'-\lambda)k}<\infty$ to place the time
supremum inside the mode sum. The expansion and cancellations yield
\begin{equation}\label{eq:programmed-residual}
 \sum_{k\ne0}e^{\lambda |k|}
 \sup_{[0,T]}|\partial_t^a(ikE_k-\rho^0_k)|
 \le C_a\delta^{N+1}\quad(0\le a\le m).
\end{equation}
The higher seminorms are finite for each $L$.
At $2L$ with the prescribed field continued by zero, the first mode
of the density satisfies
\begin{equation}\label{eq:programmed-free-target}
 \rho^0_1(2L)=\delta\theta\int_{\mathbb R}Q_-(v)e^{-v^2}\,dv
                  +O(\delta^2).
\end{equation}
The integral is positive by the representation
$Q_-=\int_0^\infty u^{p-1}e^{-u}e^{iuv}\,du/(p-1)!$
and the positive Gaussian transform.

Apply Lemma \ref{lem:echo-chord-control} to the discrepancy
$g_k=ikE_k-\rho^0_k$. It produces a real smooth correction $h$
of zero initial spatial mean with
\[
 \sup_{x,v}\langle v\rangle^4
 \sum_{i+j\le\sigma}|\partial_x^i\partial_v^j h|
 \le C T^{m+1}\delta^{N+1}=o(\delta).
\]
Consequently $F^0+h$ is positive with spatial mean $P$,
and the required weighted Sobolev budget holds by choosing the
constant in $\delta/\varepsilon$ sufficiently small. Transport
by the prescribed field now solves Poisson's equation exactly
through $T$, since transport for fixed field is linear in the
data and total mass is one. This solution is classical by the
smooth flow and integrable tails.

For comparison the linearized density in mode one is driven by
the free trace of the initial perturbation. The pump contributes
zero since $\widehat Q_+(t)=0$ on $t\ge0$ by its Laplace
representation, and the correction contributes at most $\|h\|_1$.
Integrating the linear transport equation against the free mode
gives convolution feedback $-u e^{-u}$ for positive lags $u$,
using $\widehat P(u)=e^{-|u|}$. The inverse is identity plus
convolution by $-e^{-u}\sin u$ by Laplace transformation.
This proves the uniform linear comparison.

\emph{Final interval.}
Volume preservation shows that the change in
\eqref{eq:programmed-free-target} is at most $\|h\|_1=o(\delta)$.
At $T$ the distribution differs from $P$ in $L^1$ by $O(\delta)$:
the initial perturbation keeps its norm under transport and the
background suffers a velocity shift $O(1/T)$ with integrable
local supremum of $|P'|$. Continue by the self-consistent system
up to $2L$. Lemma~\ref{lem:deterministic-classical-flow} applies
since $P$, the pump and the Schwartz correction all have the required
weighted first derivatives. Uniqueness identifies this continuation
with the evolution of the corrected data.

Proposition \ref{prop:cauchy-field-energy} bounds the true field
by $O(\delta)$ throughout. Apply Lemma \ref{lem:echo-short-restart}
with $W=3W_0$, so $\delta W^4=o(1)$. Its hypothesis
\eqref{eq:short-restart-input} is exactly the terminal free trace
just proved. This yields \eqref{eq:programmed-revival-target}
at some $t_*\in[T,2L]$.

As a check on the scale separation, the first omitted density
order costs $\delta^{N+1-2(m+1)}$ after the correction, with
exponent at least six. Also $\delta W^4=81L^{-1/10}$ on the
restart. Thus both error estimates hold with the base $\theta$
fixed, which is essential for the coefficient in
\eqref{eq:programmed-free-target} to remain a fixed multiple of
$\delta$.
\end{proof}
\end{theorem}

\begin{proof}[Conclusion of Theorem~\ref{A} for $P$]
Take $\delta=c_m\varepsilon$ with $c_m$ small enough for the
weighted norm of the fixed pump and its smaller correction.
Theorem~\ref{thm:echo-programmed-revival} gives the initial field-free
interval and a maximum on $[2L-3L^{1/10},2L]$ of size at least
$c\delta$. The uniform linear estimate there includes the correction
to the initial datum. Since $L=\delta^{-2}$ these are precisely
the stated scales.
\end{proof}
\section{Maxwellian echoes and self-consistent realization}\label{sec:gauss}
There are two difficulties with using the preceding proof for
$M_{1/2}$. A nonzero one-sided coefficient bounded by a Gaussian
would have an entire Fourier transform vanishing on a half-line.
Moreover an error small in every fixed polynomial weight need
not be small relative to the Gaussian at large velocity.
We start instead with $M_{1/2}(1+2\delta\cos x)$. Its early
field damps, but an $O(\delta)$ change of velocity before a flight
of length $L=\delta^{-2}$ produces an $O(\delta^{-1})$ change of
phase. We must keep the scattering coordinates of the early motion.

Removing the applied force will cost $\exp(C\delta L)=\exp(C\sqrt L)$.
We first reduce the charge error to an arbitrarily chosen power of
$1/L$, then increase the order of a second correction with $L$ to
obtain $\exp(-c\sqrt{L\log L})$. The extra logarithm permits the
comparison constant to be fixed independently of the order.

\subsection{The profile left by the early field}
We use the same $\tau,T,W$ as in Section~\ref{sec:return}. First
compute the coefficient of $\delta$ in the scattered profile. Then
control the nonlinear solution up to $\tau$ with enough spatial
regularity to evaluate its later oscillatory integrals. The notation
$\mu$ in this calculation means $M_{1/2}$. For the cosine datum
we need the causal resolvent and the explicit scattering formula
below. The additional estimates for a neighborhood in $H^8$
describe how a product of screened profiles retains mass near
zero velocity. The cosine corresponds to $V=1$, outside that
neighborhood, and we compute its response directly. Indeed, writing
$A(v)=\int_0^\infty e^{-u^2/4+iuv}\,du$, the causal equation
below gives the density transform $A/(3+2ivA)$ in mode one.
The scattering formula therefore gives
$\mu+i\mu'A/(3+2ivA)=3\mu/(3+2ivA)$ by $\mu'=-2v\mu$.
The oscillator quotient estimate for the other profiles is
independent of this calculation.
\begin{proposition}[Forward linear Maxwellian pump and nonvanishing screened envelopes]
\label{prop:maxwellian-prepared-pump}
Let $\mu(v)=\pi^{-1/2}e^{-v^2}$, use normalized measure on
$\mathbb T=\mathbb R/(2\pi\mathbb Z)$, and set
$\widehat Q(\eta)=\int_{\mathbb R}Q(v)e^{-i\eta v}\,dv$.
For an integer $k\geq1$ and complex $V\in H^8(\mathbb R)$ put $Q=\mu V$.
Consider exactly the homogeneous-Maxwellian linearization
\begin{equation}\label{eq:maxwellian-linear-pump}
 \partial_t f_k+ikvf_k-\frac{i}{k}\rho_k\mu'=0,
 \qquad \rho_k=\int_{\mathbb R}f_k\,dv,\qquad f_k(0)=Q,
 \qquad q_k(t,v)=e^{iktv}f_k(t,v).
\end{equation}
There is a unique causal solution and a forward scattering profile
\begin{equation}\label{eq:maxwellian-pump-scattering}
 Q_{\infty,k}(v)=Q(v)+\frac{i}{k}\mu'(v)
       \int_0^\infty\rho_k(s)e^{iksv}\,ds,
 \qquad Q_{\infty,k}(0)=Q(0).
\end{equation}
For fixed $k$ the map $V\mapsto Q_{\infty,k}$ is bounded linear
from $H^8$ to $H^7$, and
\begin{align}
 \int_0^\infty(1+s)^7|\rho_k(s)|\,ds
   +\|Q_{\infty,k}\|_{H^7}&\leq C_k\|V\|_{H^8},
       \label{eq:maxwellian-pump-regularity}\\
 |Q_{\infty,k}(v)|+|Q_{\infty,k}'(v)|
   &\leq C_k\|V\|_{H^8}(1+v^2)\mu(v),\nonumber\\
 \|q_k(t)-Q_{\infty,k}\|_{H^1}
  +\|v(q_k(t)-Q_{\infty,k})\|_2
   &\leq C_k\|V\|_{H^8}(1+t)^{-6}.\nonumber
\end{align}
These statements concern a linear pump, not the nonlinear background.

Define the exact Maxwellian screening factors on real velocities by
\begin{equation}\label{eq:maxwellian-screening-factors}
 d_m(v)=\left(1+\frac1{m^2}\int_0^\infty
              s e^{-s^2/4}e^{isv}\,ds\right)^{-1},\qquad m\geq1.
\end{equation}
There are absolute $c,C>0$ such that, for every $1\leq k\leq n$,
\begin{equation}\label{eq:maxwellian-screening-product}
 D_{k,n}=\prod_{m=k}^n d_m,
 \qquad c\leq |D_{k,n}(v)|\leq C,
 \qquad |D_{k,n}'(v)|\leq C\quad(v\in\mathbb R).
\end{equation}
In particular $d_m(0)=(1+2/m^2)^{-1}$.

Let $\psi_0(v)=\pi^{-1/4}e^{-v^2/2}$ and now use the pump mode $k=1$.
There exist fixed $\delta,a,\nu,c_0,C_0>0$ such that all complex
$V$ with $\|V-\psi_0\|_{H^8}\leq\delta$ satisfy
\begin{equation}\label{eq:maxwellian-pump-core}
 \operatorname{Re}Q_{\infty,1}(v)\geq a\qquad (|v|\leq\nu).
\end{equation}
Uniformly over this neighborhood, all integers $1\leq k<n$, and
$r=n-k$, the screened envelopes
\begin{equation}\label{eq:maxwellian-prepared-envelope}
 B_{k,n}(v)=\mu(v)\overline{Q_{\infty,1}(v)}^{\,r}D_{k,n}(v)
\end{equation}
obey
\begin{equation}\label{eq:maxwellian-envelope-estimates}
 \|B_{k,n}\|_2\geq c_0a^r,\qquad
 \|B_{k,n}'\|_2+\|vB_{k,n}\|_2
       \leq C_0(r+1)\|B_{k,n}\|_2.
\end{equation}
Consequently the oscillator quotient of
$h(v)=e^{-i\eta v}B_{k,n}(v)$ is at most
$C_0(1+\eta^2+r^2)$, where the quotient means
$(\|h'\|_2^2+\|vh\|_2^2+\|h\|_2^2)/(2\|h\|_2^2)$.
No assertion here identifies this envelope with the full tangent response
or bounds the errors of a growing-chain expansion.
\begin{proof}
Variation of constants in \eqref{eq:maxwellian-linear-pump} gives
\begin{equation}\label{eq:maxwellian-volterra-kernel}
 \rho_k=H_k+L_k*\rho_k,\qquad
 H_k(t)=\widehat Q(kt),\qquad L_k(t)=-t e^{-k^2t^2/4}
 \quad(t\geq0).
\end{equation}
Indeed $\widehat{\mu'}(\eta)=i\eta e^{-\eta^2/4}$; in particular
the sign of $L_k$ is negative for the repulsive normalization here.
We first justify the exponentially integrable causal resolvent $R_k$.
Write
\[
 \mathcal D_k(z)=1-\widetilde L_k(z)
      =1+\int_0^\infty t e^{-k^2t^2/4}e^{-zt}\,dt.
\]
For $\operatorname{Re}z>0$, setting $u=iz/k$ yields
$\mathcal D_k(z)=1-k^{-2}\int\mu'(v)/(v-u)\,dv$.
Write $u=\alpha+i\beta$ with $\beta>0$.
If $\alpha\ne0$, pairing $v$ and $-v$ shows that
$\int\mu'(v)/((v-\alpha)^2+\beta^2)\,dv$ has the opposite sign
to $\alpha$: for $v>0$ its paired integrand is
\[
 -2v\mu(v)\left(\frac1{(v-\alpha)^2+\beta^2}
                  -\frac1{(v+\alpha)^2+\beta^2}\right).
\]
Thus $\operatorname{Im}\mathcal D_k(z)\ne0$.
If $\alpha=0$, its real part is
$1+2k^{-2}\int v^2\mu(v)/(v^2+\beta^2)\,dv>1$.
On the boundary, direct Gaussian integration gives
\begin{equation}\label{eq:maxwellian-boundary-imaginary}
 \operatorname{Im}\mathcal D_k(-ikv)
       =\frac{2\sqrt\pi}{k^2}v e^{-v^2},\qquad
 \mathcal D_k(0)=1+2/k^2.
\end{equation}
Hence $\mathcal D_k$ has no zeros in the closed right half-plane.

For completeness, this zero exclusion gives the required time bound,
not just a formal inverse. Integration by parts twice in its defining
Laplace integral shows
$\widetilde L_k(z)=O_k((1+|z|)^{-2})$ uniformly on every fixed vertical
strip, and also as $|z|\to\infty$ in the right half-plane.
Compactness and analyticity therefore give $\gamma_k>0$ such that
$\mathcal D_k$ is zero-free on $\operatorname{Re}z\geq-\gamma_k$.
The transform $\widetilde R_k=\widetilde L_k/\mathcal D_k$ is integrable
on that vertical line and is $O_k((1+|\operatorname{Im}z|)^{-2})$ there.
Start on a sufficiently far right line, where the convergent Volterra
Neumann series identifies this inverse, and shift its inversion contour
to $-\gamma_k$. The horizontal integrals vanish by the stated decay.
This proves $|R_k(t)|\leq C_ke^{-\gamma_kt}$ for $t\geq0$ and
$\rho_k=H_k+R_k*H_k$; local Volterra uniqueness gives uniqueness globally.

Multiplication by $\mu$ is bounded on $H^8$.
Cauchy--Schwarz and Plancherel give
$\int_0^\infty(1+t)^7|H_k(t)|dt\leq C_k\|Q\|_{H^8}$.
Use $(1+s+t)^7\leq(1+s)^7(1+t)^7$ and Young's $L^1$ convolution
inequality for the zero-extended functions to obtain
\eqref{eq:maxwellian-pump-regularity}'s density estimate.
Differentiating the integral in \eqref{eq:maxwellian-pump-scattering}
up to seven times now proves its $H^7$ bound. The initial value and
first derivative of $V$ are bounded by $C\|V\|_{H^8}$, so the Gaussian
pointwise envelope follows from the explicit formulas for $\mu',\mu''$.
The same calculation for the integral from $t$ to infinity, using
$(1+s)\leq(1+t)^{-6}(1+s)^7$ when $s\geq t$, proves the tail bound.
Since $\mu'(0)=0$, \eqref{eq:maxwellian-pump-scattering} also proves the
central value exactly, without any sign assumption on $\rho_k$.

The boundary denominator in \eqref{eq:maxwellian-screening-factors} is
$\mathcal D_m(-imv)$, which is nonzero by
\eqref{eq:maxwellian-boundary-imaginary}.
It tends to one at infinity, and it and its derivative are bounded.
Thus $d_1,d_1^{-1},d_1'$ are bounded. For $m\geq2$, the integral and
its $v$ derivative have absolute values at most $2$ and $2\sqrt\pi$,
respectively. Consequently
\[
 |d_m-1|+|d_m'/d_m|\leq C/m^2,\qquad
 (1+2/m^2)^{-1}\leq |d_m|\leq(1-2/m^2)^{-1}.
\]
Summing the logarithms and logarithmic derivatives proves
\eqref{eq:maxwellian-screening-product} uniformly in both endpoints.
Also $1+\int_0^\infty R_m(s)e^{imsv}ds=d_m(v)$, so these are the
actual diagonal response multipliers, rather than chosen positive factors.

For $\|V-\psi_0\|_{H^8}\leq\delta$, point evaluation gives
$\operatorname{Re}Q_{\infty,1}(0)=\mu(0)\operatorname{Re}V(0)
\geq\mu(0)\psi_0(0)/2$ after choosing $\delta>0$.
The uniform derivative bound then gives fixed $a,\nu>0$ in
\eqref{eq:maxwellian-pump-core}. Together with
\eqref{eq:maxwellian-screening-product}, integration over $[-\nu,\nu]$
proves the first assertion of \eqref{eq:maxwellian-envelope-estimates}.

Here are relative derivative bounds that do not require a nonvanishing
pump everywhere. Write $Q_\infty=Q_{\infty,1}$ and
$F_r=\mu\overline{Q_\infty}^{\,r}$, so
$\|F_r\|_2\geq c a^r$ and $\|F_r\|_2\asymp\|B_{k,n}\|_2$.
The Gaussian envelope gives a fixed $R$ such that
$|Q_\infty(v)|\leq a/2$ on $|v|>R$. Splitting at $R$ yields
\[
 \|vF_r\|_2\leq R\|F_r\|_2+(a/2)^r\|v\mu\|_2
       \leq C\|F_r\|_2.
\]
On $\{|Q_\infty|\geq a/2\}$,
$\mu|Q_\infty|^{r-1}|Q_\infty'|
\leq(2/a)\|Q_\infty'\|_\infty |F_r|$.
On the complement its $L^2$ norm is at most
$(a/2)^{r-1}\|\mu Q_\infty'\|_2\leq C\|F_r\|_2$.
Since $\mu'=-2v\mu$, the product rule proves
$\|F_r'\|_2\leq C(r+1)\|F_r\|_2$.
The uniformly bounded multiplier and its derivative in
\eqref{eq:maxwellian-screening-product} now prove the second assertion
of \eqref{eq:maxwellian-envelope-estimates}. Modulation contributes
$|\eta|\|B_{k,n}\|_2$ to the derivative and proves the oscillator bound.
\end{proof}
\end{proposition}

\begin{proposition}[Self-consistent preparation at a shrinking isotropic radius]
\label{prop:shrinking-radius-low-pump}
On the normalized circle times the line take repulsive Vlasov--Poisson,
$\mu=\pi^{-1/2}e^{-v^2}$, and initial distribution $\mu+u h$,
where $h$ has zero spatial average, and $u$ is an amplitude.
Here signed real data and complex data are allowed, without
a positivity requirement.
Write $A(k,\eta)=(1+k^2+\eta^2)^{1/2}$. For a gliding profile $g$
use the norms
\[
 H_n(g,\lambda)^2=\sum_{k\in\mathbb Z}\sum_{j=0}^4
 \int A(k,\eta)^{2n}e^{2\lambda A(k,\eta)}
       |\partial_\eta^j\widehat g_k(\eta)|^2\,d\eta .
\]
Let $T\ge2$, $0<r\le r_0$, $a=r/\log(1+T)$,
$\lambda(t)=2r-a\log(1+t)$, and suppose $H_{48}(h,3r)\le B$,
$B\ge1$. For absolute $c,r_0>0$, if $|u| B\le ca$ then on
$0\le t\le T$ there exists a classical solution whose gliding profile
$g(t,z,v)=F(t,z+tv,v)-\mu(v)$ satisfies
\begin{equation}\label{eq:shrinking-radius-low-pump}
 H_{24}(g,\lambda(t))+(1+t)^{-2}H_{48}(g,\lambda(t))
 +\sup_{k\ne0}A(k,kt)^{48} e^{\lambda(t)A(k,kt)}|\rho_k(t)|
 \le C B|u|.
\end{equation}
Here $\rho_k=ikE_k$ and $E_0=0$. For real or complex data uniqueness
is asserted in the class with
\[
 \sup_{0\le t\le T}\left(H_{24}(g(t),r)+
 \sup_{k\ne0}A(k,kt)^{48}e^{rA(k,kt)}|\rho_k(t)|\right)<\infty .
\]
For real data the real solution is also unique among real
$C^1$ solutions with continuous $E,E_x$ and an integrable
velocity envelope on the slab.
Uniformly on this interval the constructed profile and its first ten derivatives are $O(B|u|)$
with velocity weight $\langle\Re v\rangle^4$ on
$|\Im z|,|\Im v|\le r/8$. Moreover
\[
 \int_0^T (1+t)^{12}\sum_{k\ne0}\langle k\rangle^{12}
       |E_k(t)|e^{r|k|(1+t)/4}\,dt\le C B|u|.
\]
These bounds hold also for complex amplitudes. On $|u|\le ca/(2B)$
the remainder after degree $N$ of the physical Taylor series at zero
is bounded in the three norms of \eqref{eq:shrinking-radius-low-pump}
by $C B|u|(C_1 B|u|/a)^N$ for $B|u|/a$ sufficiently small.
\begin{proof}
We adapt the separate profile and charge estimates of
Grenier--Nguyen--Rodnianski \cite[Section~4]{gnr}.
We keep an upper profile norm that can grow quadratically and spend a
logarithmic amount of radius over the finite time interval.
Below $A_p=A(k,\eta)$ for $p=(k,\eta)$, $Q=|u|B$, and norms of
profiles use the current radius. Bootstrap the charge term on the
left of \eqref{eq:shrinking-radius-low-pump} by $M Q$ for a large
absolute $M$. With $b=(m,mt)$ and $m\ne0$ define
\[
 D_n(t)=\sup_{m\ne0} A_b^n e^{\lambda A_b}|\rho_m(t)|.
\]
Then $D_n\le C M Q(1+t)^{-(48-n)}$ for $0\le n\le48$.

The gliding profile equation in Fourier variables is
\[
 \partial_t\widehat g_k(\eta)=
 -E_k(t)\widehat{\mu'}(\eta-kt)
 -i\sum_{m\ne0} E_m(t)(\eta-kt)\widehat g_{k-m}(\eta-mt).
\]
For $n=24,48$ differentiate the squared $H_n$ norm with respect to
time. The radius contributes $-2a(1+t)^{-1}$ times the squared
norm with one extra half derivative, denoted by $H_{n+1/2}^2$.
The linear Maxwellian source costs $C D_n H_n$, using the Gaussian
decay of its first four Fourier derivatives, $A_p\le A_b+|\eta-kt|$
when $m=k$, and $\sum_{m\ne0}|m|^{-2}<\infty$.

For the nonlinear term put $q=p-b$. On $A_b\le A_q/2$ one has
$A_p\asymp A_q$. The velocity multiplier and its first derivative
cost at most $C(1+t)A_q\le C(1+t)\sqrt{A_p A_q}$ since
$\eta-kt=(\eta-mt)-(k-m)t$. Submultiplicativity of the exponential,
Cauchy--Schwarz under translation of the profile and summation in
$m$ bound this contribution by
\[
 C(1+t)\sum_{m\ne0}|E_m|e^{\lambda A_b}\, H_{n+1/2}^2
 \le C M Q(1+t)^{-2} H_{n+1/2}^2 .
\]
Here three powers of $A_b$ suffice for time decay and the spatial
sum, apart from the additional Poisson factor $1/|m|$.
On $A_b>A_q/2$, $A_p^n\le 3^n A_b^n$. Put the weighted field
$A_b^n e^{\lambda A_b}|E_m|$ in $\ell^2_m$ at cost $C D_n$.
Put the translated profile with multiplier $A_q e^{\lambda A_q}$
in $\ell^1_{k-m}L^2_{\eta-mt}$ at cost $C H_{24}$ by
Cauchy--Schwarz in its spatial index. The triangle inequality in
$L^2_\eta$ for each output mode followed by discrete Young bounds
the source norm by $C(1+t)D_n H_{24}$. This includes differentiating
the multiplier in $\eta$.
Thus if $CMQ<a$, absorption gives
\[
 \frac{d}{dt}H_n\le C D_n[1+(1+t)H_{24}].
\]
Integrate first at $n=24$ by Gronwall, using the time decay of
$D_{24}$, then at $n=48$. This gives
$H_{24}\le C M Q$ and $H_{48}\le C M Q(1+t)^2$, with absolute
constants if $M Q$ is small. Both bounds give pointwise Fourier
envelopes of the same exponential and polynomial orders: the
one-dimensional $H^1_\eta$ estimate applies to the weighted
transform, whose weight has uniformly bounded logarithmic derivative.

For the charge, integrate the profile equation at $\eta=kt$ and
invert the diagonal kernel \eqref{eq:maxwellian-volterra-kernel}
with index $|k|$. For $|k|=1$ the proof of Proposition
\ref{prop:maxwellian-prepared-pump} gives a causal inverse measure
with a finite exponential moment. For $|k|\ge2$ the absolute kernel
in rescaled delay $y=|k|(t-s)$ is $|k|^{-2}y e^{-y^2/4}\,dy$.
Choose a common tilt $\gamma>0$ small enough for the first mode and
for $\int_0^\infty y e^{-y^2/4+\gamma y}\,dy<3$, possible since
the integral is two at zero tilt. The tilted convolution series
then has ratio at most $3/4$, giving a uniform exponential moment.
This bounds the inverse on the $D_{48}$ supremum independently of
$T,r$; the ratio of output to input weights is at most
$C\langle k(t-s)\rangle^{48}e^{2r|k|(t-s)}$ by monotonicity of
$\lambda$. Choose $r_0$ below the common exponential tilt.
The initial free source costs $C Q$ by the pointwise envelope.
In the nonlinear source now set $p=(k,kt)$, $b=(m,ms)$ and
$q=p-b$. The radius pays its entire delay multiplier:
\begin{equation}\label{eq:true-pump-delay-radius}
 |k|(t-s)e^{-(\lambda(s)-\lambda(t))A_p}\le C/a,
 \qquad
 \lambda(s)-\lambda(t)\ge a(t-s)/(1+t),\quad
 A_p\ge |k|(1+t)/\sqrt2 .
\end{equation}
On $A_b\le A_q$ put the full polynomial weight on the profile.
Its bound $C M Q(1+s)^2$ is integrable against the remaining
$\sum_m |E_m(s)| e^{\lambda(s)A_b}\le C M Q(1+s)^{-5}$.
On $A_b>A_q$ put the full polynomial weight on the field. The
remaining profile bound is $C M Q A_q^{-24}$ and
\[
 \sum_{m\ne0}\frac1{|m|}\int_0^t A(k-m,kt-ms)^{-24}\,ds
 \le C\sum_{m\ne0}|m|^{-2}\le C .
\]
These two regions, submultiplicativity, and
\eqref{eq:true-pump-delay-radius} give the improved charge bound
$C Q+C(M Q)^2/a$. Choose $M$ first, then $c$ small enough to
improve the bootstrap strictly.

One justification of continuation and amplitude dependence is to
multiply only the nonlinear Fourier forcing by a smooth cutoff
$\chi((k,\eta)/P)$, equal to one near zero, with absolute value at most
one, and truncate the initial datum by the same cutoff. The
Maxwellian term is unchanged, so the diagonal inversion is exact.
In the charge source the cutoff is evaluated at $(k,kt)$; its
first four derivatives in the profile estimate are uniformly
bounded for $P\ge1$. For fixed $P$ only finitely many spatial
modes occur, the nonlinear output is velocity-frequency bounded,
and the remaining linear output is a translate of a Gaussian
derivative. Local Picard iteration in the finite sum of velocity
$H^4_\eta$ spaces gives analytic dependence and continuation under
the preceding bounds. The smooth cutoffs have a uniform initial
norm bound, absorbed in the constants. The uniform estimates on
each closed amplitude disk strictly inside $|u|<ca/B$ give local
compactness in the physical variables by Fourier inversion and
the evolution equation, including the velocity decay needed to
pass to the charge. For real data use real symmetric cutoffs.
Any competing real solution in the stated class is transported
by its field. Both fields and their spatial derivatives are
bounded on the compact spacetime cylinder. The backward feet
therefore differ by at most $C_T\int_0^t\|E_1-E_2\|_\infty ds$.
The initial gradient has an integrable envelope even after
bounded shifts, by Fourier inversion with four frequency
derivatives. Integrating the transported difference and taking
the mean-zero primitive gives uniqueness by Gronwall.

To obtain a single
holomorphic limit, test against compactly supported smooth
functions at each time (with real initial profile when using real
characteristics). Montel compactness and uniqueness on the real
interval identify the continuation throughout the disk for real
$h$. For complex $h$ the same uniqueness of analytic continuation
follows directly from the Taylor recursion: its linear diagonal
equation uniquely determines every coefficient from lower orders,
and the cutoff recursions converge distributionally at each fixed
order by compactness on smaller disks. More explicitly, select a
common subsequence on a countable dense set of amplitude values and
test functions, using the bounds and Cauchy's estimate for
equicontinuity on smaller disks; the resulting holomorphic limit
solves the equation there, so all its Taylor coefficients obey the
uncut recursion. The norm estimates pass by weak lower
semicontinuity. Cauchy's formula for each of the three bounded,
linearly weighted quantities in \eqref{eq:shrinking-radius-low-pump}
on a circle of radius comparable to $a/B$ gives the stated
remainder by summing the resulting geometric series.

For uniqueness at a fixed real or complex amplitude, let $d$ be the
difference of two gliding profiles and put
$X_s(d)=\sup_p A_p^2 e^{sA_p}|\widehat d(p)|$.
The Fourier equation holds also for competitors by testing
in gliding variables and using their weighted bounds for
inversion and the density trace.
Both profiles are uniformly bounded in $X_r$ by the
$H^1_\eta$ estimate above. Subtract the Fourier equations
starting at a time $t_0$ of agreement. For $0<s<s'\le r$,
\[
 X_s(d(t))\le \frac{C_T}{s'-s}
       \int_{t_0}^t X_{s'}(d(\theta))\,d\theta .
\]
Indeed the field difference at $m\ne0$ is the profile difference
at $(m,m\theta)$ divided by $im$. With $b=(m,m\theta)$ and $q=p-b$,
$A_p^2\le 2A_b^2 A_q^2$ and the multiplier costs
$(1+T)A_q$. To see summability, use the stronger uniform
pointwise $A^{24}e^{rA}$ bound for the undifferenced profile
(including the Gaussian background). When the difference is
in the field, the remaining $A_q^{-21}$ is summable over $m$
uniformly in $k$. When it is in the profile, the charge
bound leaves the summable factor $A_b^{-46}/|m|$. Use
$A_q e^{-(s'-s)A_q}\le 1/(s'-s)$.
The constant may depend on both class bounds. Iterating $j$
times between $r/2$ and $r$ in equal steps costs at most
$(2C_T j(t-t_0)/r)^j/j!$ times the uniform $X_r$ bound.
This tends to zero on a fixed short interval, and repetition
covers the slab.

Fourier inversion on the smaller strips gives the asserted
derivatives and velocity weight, by integrating by parts up to four
times in $\eta$. The field moment follows by direct integration of
$A(k,kt)^{-48}/|k|$.
\end{proof}
\end{proposition}

\subsection{A first late echo with an auxiliary force}
A useful intermediate problem allows a small applied force.
It separates the size of the terminal trace from the accuracy with
which the earlier charge can be matched. Relative entropy controls
the field in the last free evolution.
\begin{proposition}[Relative entropy and the Maxwellian field in $L^2$]
\label{prop:maxwellian-field-energy}
Let $\mu(v)=\pi^{-d/2}e^{-|v|^2}$ on $\mathbb T^d\times\mathbb R^d$,
with normalized spatial measure and repulsive unit-coupling Vlasov--Poisson.
Assume a nonnegative classical solution $F$ on $[0,T]$ conserves mass,
$\int F\log F$, and total energy
$\frac12\int |v|^2F+\frac12\|E\|_2^2$, with all these integrals finite.
Suppose $F(0)=\mu(1+\varepsilon W)$, $|\varepsilon W|\leq1/2$, and $W$
has zero spatial mean at each velocity. Then for every $t\in[0,T]$,
\begin{equation}\label{eq:entropy-field-stability}
 \|E(t)\|_2^2\leq
 \varepsilon^2\int\mu W^2+\|E(0)\|_2^2
 \leq2\varepsilon^2\int\mu W^2.
\end{equation}
This provides no bound for spatial derivatives of $E$ or for existence time.
\begin{proof}
The nonnegative relative entropy
$\mathcal H(F\mid\mu)=\int[F\log(F/\mu)-F+\mu]$ satisfies
$\mathcal H(F(t)\mid\mu)+\|E(t)\|_2^2
=\mathcal H(F(0)\mid\mu)+\|E(0)\|_2^2$ by the stated conservation laws
and $-\log\mu=|v|^2+(d/2)\log\pi$.
For $|a|\leq1/2$, Taylor's formula and
$[(1+a)\log(1+a)-a]''=1/(1+a)\leq2$ give
$0\leq(1+a)\log(1+a)-a\leq a^2$.
Finally the mean-zero Poisson multiplier has norm at most one from $L^2$
density to $L^2$ field on this torus, and
$|\int\mu W\,dv|^2\leq\int\mu W^2\,dv$ since $\int\mu=1$.
These observations prove \eqref{eq:entropy-field-stability}.
\end{proof}
\end{proposition}

\begin{proposition}[A Maxwellian revival with forcing below fourth order]
\label{prop:maxwellian-assisted-revival}
On the normalized $2\pi$ circle times the velocity line let
$\mu=\pi^{-1/2}e^{-v^2}$. For every integer $\sigma\ge5$ set
$F_0=\mu(1+2\delta\cos x)$ with $\delta=c_\sigma\varepsilon$,
$c_\sigma>0$ fixed small enough for
$\|\langle v\rangle^2(F_0-\mu)\|_{H^\sigma}\le\varepsilon$.
Put $L=\delta^{-2}$, $W=3L^{1/10}$, $T=2L-W$.
There exist real mean-zero external fields $D$ piecewise smooth
in time and smooth in space, vanishing outside
$[L^{1/10},T]$, such that
\[
 \int_0^{2L}\|D(t)\|_\infty\,dt+
 \sup_{t\le2L}\|D(t)\|_\infty=o(\delta^4).
\]
For the positive solution of
$F_t+vF_x+(E+D)F_v=0$, $E_x=\int F\,dv-1$, $\langle E\rangle_x=0$,
one has for some fixed $c>0$
\[
 \int_{L^{1/10}}^T\|E\|_\infty\,dt=O(\delta^2),
 \qquad \sup_{T\le t\le2L}|E_1(t)|\ge c\delta .
\]
The linearized field from the same initial data without assistance
is $o(\delta)$ on the final interval. The early field may be of
order $\delta$. The external field is chosen with knowledge of
the data. The proposition does not assert a self-consistent
preparation without assistance.
\begin{proof}
First evolve exactly until $\tau=L^{1/10}$. We record the
gliding data in $z=x-\tau v$ as
\[
 \mu+\sum_{j=1}^6\delta^j\sum_{|b|\le j}e^{ibz}Q_{j,b}(v)
 +O_{L^1}((\delta\log L)^7)+O_{L^1}(e^{-c_1\tau}).
\]
Indeed use Proposition \ref{prop:shrinking-radius-low-pump} at
fixed small radius, applied to the fixed analytic datum through
$\tau$. Its Taylor bound gives the first error. Each fixed
coefficient has spatial support $|b|\le j$ by the equation and
its field decays exponentially, by Cauchy on the amplitude disk
of radius $c/\log(2+t)$ and the charge estimate at time $t$.
The gliding equation differentiates the coefficient in time
into sums of lower profiles or $\mu$ differentiated by
$\partial_v-t\partial_z$ and multiplied by those fields at
$z+tv$. By induction each fixed coefficient converges exponentially
on a sufficiently small fixed complex strip with Gaussian decay
in real velocity, using smaller strips for derivatives and for
$e^{ibtv}$. This proves the second error and defines $Q_{j,b}$
as the limits. For $j=1$ only $b=\pm1$ occur, for $j=2$ only
$b=0,\pm2$.

In particular $Q_{1,+1}=Q$, $Q_{1,-1}=\bar Q$ with
\begin{equation}\label{eq:assisted-maxwellian-symbol}
 Q(v)=\frac{3\mu(v)}{3+2iv A(v)},\qquad
 A(v)=\int_0^\infty e^{-s^2/4}e^{isv}\,ds .
\end{equation}
Indeed the free density is $e^{-s^2/4}$, and the causal convolution
equation of Proposition \ref{prop:maxwellian-prepared-pump} gives
its screened transform $A/(3+2ivA)$ by integration by parts.
The gliding correction is $i\mu'$ times this transform, giving
\eqref{eq:assisted-maxwellian-symbol} directly (no Sobolev
hypothesis on the ratio of the datum to $\mu$ is needed here).
The same resolvent gives exponential linear decay. The denominator
and its inverse have bounded derivatives of all orders on the
real axis by \eqref{eq:maxwellian-screening-factors} and the
dielectric bounds there.

On $[\tau,T]$ prescribe the total field ${E^{\rm pr}}$ from
\eqref{eq:grid-prescribed-field} with profiles polynomial in
$\delta$ through degree three, to be chosen below. Use the base
\eqref{eq:echo-grid-base} with $a(v)=\theta e^{-M v^2}$ for fixed $M\ge4$ and
sufficiently small $\theta>0$. Use bounded defects $|\ell-e|$
and exponentially summable Schwartz seminorms, spending finitely
many strict spatial radius margins as in the grid estimates.
All pulse supports are strictly inside $(\tau,T)$ for large $L$.
Extend ${E^{\rm pr}}$ by zero up to $2L$ for the free test only.

Here are details of the expansion used for this prescription.
Discarding the two gliding errors costs $o(\delta^4)$ even in
time-integrated field, since the primitive kernel is bounded,
transport preserves $L^1$ and the interval costs $2L$.
For the polynomial profiles one may start the prescribed
transport at zero with those gliding data, since ${E^{\rm pr}}$ vanishes
before $\tau$. Apply the proof of Proposition
\ref{prop:echo-grid-prescribed-expansion} through degree six
on $[\tau,2L]$. The following changes suffice.
The free nonzero modes cost $O(e^{-c_2\tau})$ by the analytic
strips. In \eqref{eq:grid-scaled-brackets} each initial coefficient
has $|b|\le6$ and Fourier decay $C e^{-c_2|w|}$, also for all
fixed derivatives. Thus the bracket bound in
\eqref{eq:grid-ordered-majorant} changes only by a fixed constant,
and the same exponential majorant pays the ordered factorial.
In \eqref{eq:grid-base-cancellation} replace the bound one on
$|b|$ by six. The rational separation, tie domain
\eqref{eq:grid-tie-domain} including its observation boundary,
and fixed-degree Schwartz estimates then apply unchanged.
The remainder $O(\delta^7)$ in spatially summed supremum costs
$O(\delta^5)$ after time integration. Every fixed coefficient
costs only a constant in both norms, since its pulses have
summable Schwartz bounds in $kt-dL$ with $k\ge1$.
Terminal contributions are rapidly small through $T$.
The same estimates apply after subtracting $\partial_x {E^{\rm pr}}$.

Write $\mathcal L_Q$ for the derivative in Lemma
\ref{lem:echo-grid-inverse} with $Q,\bar Q$ in place of its
two pump coefficients. The base calculation is unchanged since
it uses only the logarithm identity there. At degree one all
interior coefficients vanish. The terminal coefficient $(1,2)$ has symbol
$\bar Q a$. We now compute the entire degree-two discrepancy
before adding degree-one pulse variations.

The initial second-order modes contribute nothing in the interior.
Indeed on base entries a nonempty word from $b=0$ has first
leading bracket zero, and for $b=2$ the output is too early.
For $b=-2$ one must have $k=d-2$ and $d>4$ for an interior
output. But $e^{-2iI}=(1+a e^{2iy})^2/(1+\bar a e^{-2iy})^2$
has no frequency above four. No subleading bracket on the
first-order pump enters until degree three. On the homogeneous
Maxwellian all base brackets have vanishing leading part, so
only the unary linear response enters at degree two. Consequently
the discrepancy is supported at $(k,k)$ for positive even $k$.
In the time variable $u=t-L$ it is
\[
 -ik\left[f^{[0]}_{k,k}(u)+
 \int_0^\infty r e^{-k^2r^2/4}f^{[0]}_{k,k}(u-r)\,dr\right],
\]
by the free Maxwellian response to the prescribed force.
Its symbol in $x'=ku$ is therefore $-ik^2 A^0_{k,k}/(2\pi d_k(v))$
with $d_k$ from \eqref{eq:maxwellian-screening-factors}.
In particular division by $\bar Q$ still gives exponentially
summable Schwartz seminorms, since each base symbol contains
at least $e^{-4v^2}$.

For clarity, the grid inverse applies to any right side whose
quotient by $\bar Q$ has these seminorms and bounded defect.
Indeed its diagonal divides by $\bar Q$ and the remaining
coefficients in \eqref{eq:echo-grid-marked} after diagonal
inversion involve only $1,Q/\bar Q$ with bounded derivatives.
The defect argument and the small Neumann series in that proof
are unchanged, including differentiation of the series.
The new base Gaussian obeys the same smallness estimates.
Choose the degree-one variations by this inverse to cancel
degree two. Their defect is at most one. Degree three now has
the form $\mathcal L_Q A^{[2]}+G$, where $G$ is fixed with
exponentially summable Schwartz seminorms and bounded defect
by the expansion. Indeed a degree-two variation can occur
only on the leading pump at this order, and all unmarked
base labels have zero defect. The finitely many defect widths
are bounded before choosing $\theta$, for instance by ten
through this step.

In fact $G/\bar Q$ is still Schwartz with a reduced spatial
radius. We verify this before proceeding to fourth order.
All fixed early coefficients $Q_{j,b}/\mu$ and their derivatives
grow at most polynomially on the real line. This follows by
the same induction as for the cut data, since differentiation
of $\mu$ costs only a polynomial after division and the field
coefficients are exponentially integrable with every time moment.
Also $e^{2v^2}A^{[1]}$ has the summable Schwartz bounds by the
degree-two formula and the inverse series, which commutes with
multiplication by a common real scalar function of $v$.

For positive initial degree, words with only leading brackets
have no observation boundary since the last bracket vanishes
at a tie. Their symbols factor into the initial profile and
pulse factors by summing equal-center permutations as in
\eqref{eq:grid-leading-symbol}, also for higher initial modes.
This gives the assertion after division for these nonempty
words. The only remaining positive initial degree contribution
at degree three has initial $b=\pm1$ and one subleading bracket
on base entries. The output cannot tie since $d=k-b$.
In the inverse transform substitute $x=w+\sum_i\ell_i u_i$.
The marked polynomial leaves a derivative of order at most one
on $Q_b$ and offset moments of order at most one on the ordered
base product. After division the first factor has polynomial
bounds. The second is Schwartz because simultaneous translation
of all offsets preserves their order and the phase frequency
in this translation is $dv$ with integer $d\ge1$. Repeated
integration by parts along this direction gives all powers of
decay. For any fixed number of differentiations or moments the
resulting polynomial in word length and label sizes is summable
by the ordered factorial and spatial radius margin of the grid
expansion, using the common absolute envelope for the unmarked
insertions. This also proves the derivative bounds after division.

On the homogeneous input the first bracket must be subleading,
so there is precisely one degree-one pulse and otherwise base
insertions. If a base insertion comes first then the second leading bracket
is zero since the first label has zero defect. If the varied insertion
comes first and base insertions follow, let its signed defect be
$q=\ell-e$. The output defect is $q$, so strict causality after
the base insertions requires $q<0$. The varied insertion must have center
at most one, hence with $q<0$ its label is negative. In this
case the nonempty later base product has strictly positive total
frequency $k-\ell$ and its leading factors are bounded by
$|q|\le1$. Since the first subleading bracket is $w$, the symbol
is a multiple of $\mu'$ times the varied factor and the base
product (the varied center is strictly earlier). Division is
again harmless. The unary term together with the field subtraction
is the same dielectric multiplier as at degree two applied to
$A^{[1]}$, hence also admits division. This exhausts the terms.

Invert $-G$ exactly for $A^{[2]}$. At degree four the discrepancy
is then $\mathcal L_Q A^{[3]}+G_4$ by the same degree count.
The defect width is bounded in advance since there are at most
three positive-degree insertions, each with previously bounded defect,
and initial degree at most four. Choose the fixed base smallness
also for this final width. Write $G=G_4$ in the next paragraph.

For any fixed $\eta>0$ approximate $G$ by cutting its symbols
off smoothly at large $|v|$. The discarded part has norm below
$\eta$ after inverse Fourier transformation in both summed
$L^\infty$ and summed $L^1$ of the offsets, by the summable
Schwartz bounds (two integrable derivatives suffice).
The retained part divided by $\bar Q$ is Schwartz with the
same spatial summability. Invert its negative for $A^{[3]}$.
All higher coefficients are now fixed for this $\eta$.
Consequently on $[\tau,T]$ the Poisson primitive of the
discrepancy has summed time integral and supremum bounded by
$C\eta\delta^4+o_\eta(\delta^4)$, with $C$ independent of $\eta$.
The prescribed force itself costs $O(\delta^2)$ in time integral
with leading constant independent of $\eta$. The free density
trace in mode one at $2L$ is
$\delta\int\bar Q(v)a(v)\,dv+o_\eta(\delta)$.
Its leading constant is nonzero since the real part of
$3+2ivA$ need not be used globally if the base Gaussian is
concentrated near zero. More explicitly, throughout the proof
choose $a=\theta e^{-M v^2}$ with a fixed $M\ge4$ sufficiently
large that this integral has positive real part by continuity
and $Q(0)>0$, then choose $\theta$. All preceding Gaussian bounds
hold for that choice.

Set $D={E^{\rm pr}}-E$ on $[\tau,T]$ using the actual Poisson field of the
prescribed transport, and zero elsewhere. Take $\eta\downarrow0$
by a diagonal choice of successively smaller $\delta$ thresholds,
retaining the preceding uniform leading constants. The data at
$T$ differ from $\mu$ by $O(\delta)$ in $L^1$ by velocity
displacement and transport of the initial perturbation. The
relative entropy plus field energy identity of Proposition
\ref{prop:maxwellian-field-energy} gains the work term
$2\int v D F\,dx\,dv$ with normalized spatial measure.
The second moment stays bounded since the square root of
total energy grows by at most $C\|D\|_\infty$.
Thus the relative entropy stays $O(\delta^2)$ through $2L$.
Pinsker's inequality and the bounded primitive give
$\|E\|_\infty=O(\delta)$ there. Classical continuation follows
from bounded acceleration and the resulting velocity envelope.
Apply \eqref{eq:restart-free-trace} of Lemma~\ref{lem:echo-short-restart}
to the unforced last interval with $B=\mu$. Since
$\delta W^4=o(1)$, the free trace is at most
$3\sup_{[T,2L]}|E_1|+o(\delta)$ in modulus, proving the claim.
\end{proof}
\end{proposition}

\subsection{Changing the direction of inversion in the tails}
One important change to the pulse inversion is already necessary
before the initial correction. The scattered coefficient
$Q=3M_{1/2}/(3+2iv\int_0^\infty e^{-s^2/4+isv}\,ds)$
is nonzero at $v=0$ and small in the tails. Choose $q$ supported
near zero to retain $\Re\int\bar Q q>0$. On this compact set the
preceding division works. Away from the support, keep the dielectric
term $B_k$ of Lemma~\ref{lem:maxwellian-grid-switch}. At fixed $d$
the scalar recurrence reads
\[
 X_k+r_k X_{k+1}=Y_k/B_k,\qquad
 r_k=\frac{-i\bar Q d}{\delta(k+1)B_k},\qquad
 |r_k|\asymp\frac{|Q|d}{\delta k^3}.
\]
One can solve towards smaller $k$ where this ratio is small and
towards larger $k$ where its reciprocal is small. The transition
estimate \eqref{eq:switch-grid} allows a small power loss in $X$
but gains nearly a power of $\delta$ in $\bar Q X$. Thus
\eqref{eq:algebraic-revival-free-trace} survives correction of
the interior coefficients without dividing a general error by a Gaussian.

\begin{lemma}[Switching direction on the Maxwellian pulse grid]
\label{lem:maxwellian-grid-switch}
Put $\mu=\pi^{-1/2}e^{-v^2}$ and $Q=3\mu/(3+2iv\int_0^\infty
e^{-s^2/4+isv}\,ds)$. On integers $k\ge1$, $0<d<2k$, write
$Y=O_r(h)$ if for every integer $m\ge0$
\[
 \sum_{k,d}e^{rk}\max_{j\le m}\sup_v
 \langle v\rangle^m|\partial_v^jY_{k,d}(v)|\le C_m h .
\]
Include conjugate negative indices. Let $\mathcal L_Q$ be the real
derivative of \eqref{eq:echo-grid-product} with $Q_+=Q,Q_-=\bar Q$
at \eqref{eq:echo-grid-base} with $a=\theta a_0$, $a_0$ fixed real
smooth compactly supported. Explicitly the positive base entries are
$A^0_{2j,2j}=i(-1)^{j+1}(\theta a_0)^j/j$ for $j\ge1$, zero
elsewhere, with conjugates on opposite signed pairs.
Allow variations on all the above indices.
Put
\[
 B_k=-\frac{ik^2}{2\pi}\left(1+\int_0^\infty
 s e^{-k^2s^2/4+iksv}\,ds\right).
\]
Given $r>0$, $N>1$, $0<\eta<1/4$, there is $R>r$ such that for
all sufficiently small fixed $|\theta|$ and $0<\delta\ll1$,
any family $Y=O_R(1)$ admits $X$ with
\begin{equation}\label{eq:switch-grid}
 X=O_r(\delta^{-\eta}),\quad \bar Q X=O_r(\delta^{1-\eta}),
 \qquad (B+\delta^{-1}\mathcal L_Q)X-Y=O_r(\delta^{1-\eta}).
\end{equation}
For sources vanishing on a fixed neighborhood of
$\operatorname{supp}a_0$ the last bound can be $O_r(\delta^N)$.
Constants may depend on the fixed choices and source bounds.
\begin{proof}
Split by a smooth real partition in velocity, with the compact
piece one near the support. On that piece solve
$\mathcal L_Q X=\delta Y$ with the input restriction of
Lemma \ref{lem:echo-grid-inverse}. Its proof works without a
defect bound. Indeed in \eqref{eq:echo-grid-marked} the only
unbounded $c$ occurs for $\tau<1$. For a late output
$q+b<0$ then requires $\ell<0$, hence the base frequency
$j=k-\ell-b\ge|\ell|$, and $|c|\le1+|\ell|$.
At fixed strip width $s$ the logarithm $I$ and its fixed
velocity derivatives are $O_s(|\theta|)$ for small $\theta$.
Contour displacement bounds the coefficient of $e^{-icI}-1$
and its order $h$ derivative by
\[
 C_{s,h}|\theta|(1+|c|)^{h+1}
 e^{C_s|\theta||c|-s|j|}.
\]
Take $s>2r+8$. This pays the spatial weight ratio and the
polynomial factors in the marked formula. For $\tau\ge1$ use
$|c|=1$, $|H|\le2+|j|$. The diagonal inverse costs $(k+1)/d$
on early observations, absorbed by a radius margin, and at most one on
late observations apart from division by $\bar Q$.
Only late observations receive marked off-diagonal terms. Their normalized
operator thus has norm $O(|\theta|)$ at derivative zero and
bounded differentiated operators of each order, since the ratios
$Q_b/\bar Q$ have bounded derivatives. The Neumann series and its
derivatives converge as there, with no increase of velocity support.
Division on this compact costs a constant. Thus $X=O_{r+1}(\delta)$
and the omitted $BX$ is $O_r(\delta)$.

Where $I=0$ a single insertion contributes only for $b=-1$.
At fixed $d$, starting at $k_*=\lfloor d/2\rfloor+1$, solve
\[
 X_k+r_k X_{k+1}=Y_k/B_k,\quad
 r_k=\frac{-i\bar Q d}{\delta(k+1)B_k},\quad
 c(K/k)^3\le |r_k|\le C(K/k)^3,\quad
 K=(|Q|d/\delta)^{1/3}.
\]
Here $|B_k|\asymp k^2$ by the Maxwellian resolvent bounds of
Proposition \ref{prop:maxwellian-prepared-pump}. Derivatives of
each factor divided by that factor have uniform polynomial growth
in $v$ by \eqref{eq:assisted-maxwellian-symbol} and rescaling.

Put $M=\log(1/\delta)$. Retain sources at $j\le M$ only,
increasing $R$ to make the rest $O_r(\delta^{N+2})$.
Split each retained source by a smooth partition in $K/(A M)$
into $K\le2AM$ and $K\ge AM$, with $A$ fixed below.
For the first piece set $X_j=Y_j/B_j$ and recurse downward
$X_i=-r_i X_{i+1}$ to $k_*$, setting other entries zero.
The maximum product from $j$ down is at most
\[
 \prod_{i=1}^j(1+C(2AM/i)^3)
 \le (C' A M/j)^{3j}\qquad(A\ge1).
\]
After multiplication by $e^{-(R-r)j}$ this is at most
$e^{\eta M/3}$ by maximizing over positive real $j$, for $R$
sufficiently large. Moreover $|Q|\le C\delta (AM)^3$ here.

For the second piece put $X_{j+1}=Y_j/(B_j r_j)$ and recurse
$X_{i+1}=-X_i/r_i$ through $i=P-1$, $P=\lceil D M\rceil$,
setting other entries zero. Choose $D>2$ with $2(D-1)>N+4$,
then $A$ so large that $|1/r_i|\le e^{-r-3}$ throughout.
The sole error $B_P X_P$ is $O_r(\delta^{N+1})$ after summation.
For the weighted estimate retain $|\bar Q/r_j|\le C\delta j^3$.
In both recursions fixed derivatives of products or cutoffs
cost only fixed polynomials in $M,\langle v\rangle$ by the
factor bounds above, using the undifferentiated products without
the cutoffs as majorants on their supports. Extra velocity powers
use higher source seminorms, and all polynomial losses in $M$
fit the reserved exponent margins. Choose the radius after
$A,D$ independently of derivative order. Summing proves
\eqref{eq:switch-grid}.
\end{proof}
\end{lemma}

We apply the inverse repeatedly. At this stage the desired
power of $L^{-1}$ is fixed before $L$ increases. The estimate on
$\bar Q X$ is what keeps the terminal coefficient from changing
at leading order.
\begin{proposition}[Maxwellian revival with assistance of any fixed algebraic order]
\label{prop:maxwellian-algebraic-revival}
On the normalized $2\pi$ circle times the line take
$\mu=\pi^{-1/2}e^{-v^2}$, $F_0=\mu(1+2\delta\cos x)$,
$\delta=c_\sigma\varepsilon$, $L=\delta^{-2}$, $\tau=L^{1/10}$,
$T=2L-3\tau$. For each integer $\sigma\ge5$ choose $c_\sigma>0$
small enough for $\|\langle v\rangle^2(F_0-\mu)\|_{H^\sigma}
\le\varepsilon$. For each fixed integer $P\ge5$, for all sufficiently
small $\varepsilon$, there is a real mean-zero piecewise smooth
external force $D$ supported in $[\tau,T]$ with
\[
 \sup_t\|D(t)\|_\infty+\int\|D(t)\|_\infty\,dt\le C_P\delta^P .
\]
The classical positive solution (piecewise classical at force switches)
of $F_t+vF_x+(E+D)F_v=0$, $E_x=\int F\,dv-1$, $\langle E\rangle=0$,
satisfies
\[
 \sup_{[\tau,T]}\|E\|_\infty+\int_\tau^T\|E\|_\infty\,dt
 \le C_P\delta^2,\qquad
 \sup_{[T,2L]}|E_1|\ge c_P\delta .
\]
The initial mean is exactly $\mu$, $|E_1(0)|=\delta$ and the
same-data unforced linear field is exponentially small on $[T,2L]$.
Constants including $c_P>0$ may depend on $P,\sigma$.

For the same choice of ${E^{\rm pr}}=E+D$ through $T$, denote the transport
of $F_0$ under ${E^{\rm pr}}$ by $F^{E^{\rm pr}}$. There is a fixed smooth nonnegative
compactly supported bump $a_{\rm base}$, independent of $\delta$,
such that, writing $Q(v)=3\mu(v)/(3+2iv\int_0^\infty e^{-s^2/4+isv}\,ds)$,
the free mode-one density from $T$ to $2L$ satisfies
\begin{equation}\label{eq:algebraic-revival-free-trace}
 \iint e^{-ix-i(2L-T)v}F^{E^{\rm pr}}(T,x,v)\,\frac{dx}{2\pi}\,dv
 =\delta\int\bar Q a_{\rm base}\,dv+O_{P,\sigma}(\delta^2),
 \qquad \Re\int\bar Q a_{\rm base}\,dv>0 .
\end{equation}
\begin{proof}
Use the early evolution and symbols of Proposition
\ref{prop:maxwellian-assisted-revival}, taking the early Taylor
expansion through $J=P+6$ instead of six. Proposition
\ref{prop:shrinking-radius-low-pump} and the same finite induction
give error $O((\delta\log L)^{J+1}+e^{-c\tau})$ in gliding $L^1$.
Each positive-degree coefficient $Q_{j,b}$, $|b|\le j$, is
analytic on a fixed strip with Gaussian decay and $Q_{j,b}/\mu$
has polynomially bounded derivatives on the real line.
The error costs at most its norm times $C(1+L)$ in the two
field norms by volume preservation and the bounded primitive.

Use \eqref{eq:grid-prescribed-field} with symbols $A$ as in
Lemma \ref{lem:maxwellian-grid-switch}, multiplying the individual
pulses by the additional restriction $|\ell|\le\log^2 L$.
Choose $a_0\ge0$ smooth nonzero supported sufficiently near zero
that $\Re\int\bar Q a_0>0$. Use the base $A^0$ of that lemma.
All radii below are finite, chosen before fixing $\theta>0$
sufficiently small. We work with the interior discrepancy
(density minus spatial derivative of prescribed field) in the
symbol convention of \eqref{eq:grid-leading-symbol}.

We specify the estimates for using the grid expansion with
$\delta$-dependent arrays and no defect bound. For $A=A^0+Z$,
$Z=O_R(\delta)$, take the words of \eqref{eq:grid-scaled-brackets}
with initial degree $j$ (zero for $\mu$), $h$ subleading brackets
and $n$ insertions of $Z$, keeping $j+2h+n\le J$. The scalar outside
the word is $\delta^{j+2h}$. The remaining maps are multilinear
in the $n$ entries with output bounded in every $O_r$ seminorm
by products of finitely many input seminorms for $R>r+2$,
for sufficiently small $\theta$. This also holds for terminal
indices $d=2k$.

Indeed in \eqref{eq:grid-base-cancellation} the bound on a base
bracket is now $J+\sum_{\rm varied}|\ell_i|$. Summing the
unmarked base insertions by the ordered factorial as in Proposition
\ref{prop:echo-grid-prescribed-expansion} costs at most
\[
 C\exp\left(C_{r,J}\theta
 (J+\textstyle\sum_{\rm varied}|\ell_i|)\right).
\]
Here one uses a common absolute time envelope summed with spatial
weight for the base insertions, of integral $O_{r,J}(\theta)$ by
Fourier inversion of $a^m/m$. Fixed moments and derivatives
single out finitely many insertions and introduce polynomial factors
in length and labels. Equivalently expand each power of the
sum of offsets and sum over placements, retaining the ordered
factorial on all remaining base insertions by symmetrization within
each original block. The exponential rate can thus be chosen
independently of derivative order. The translation following
\eqref{eq:grid-base-cancellation} handles observation boundaries
unchanged. A radius margin absorbs these costs and Fourier
conversion. The physical remainder on $[\tau,2L]$ in summed
density supremum is $O(\delta^{J+1})$ up to rapidly small errors.
For detail, first bound the exact series by
\eqref{eq:grid-ordered-majorant}, with $|b|\le J$ and the fixed
strip decay in $w$. This bound uses only $0<s_i<t\le2L$.
Discard lengths and total absolute labels above $C_J'\log L$
at any required power by geometric summability. All retained
centers are separated from the endpoints zero and two by at
least $1/(C_J'\log L)$ and distinct centers by at least
$(C_J'\log L)^{-2}$, so the domain replacements in
\eqref{eq:grid-tie-domain} apply. The expansion remainder follows
also by inserting a complex parameter $z$ in place of the explicit
$\delta$ in $Z=\delta(Z/\delta)$, initial powers and $\delta^2 V_i$.
On the retained cutoff domain $|V_i|\le C L^{1/10}\log L+|w|$.
To avoid a growing Taylor constant, first truncate the number
of varied insertions by the exact ordered majorant with an auxiliary
multiplier on $Z/\delta$ of small fixed radius. For at most $J$
varied insertions, on the circle $|z|=L^{-1/8}$ the added bracket
cost is at most $C+|w|L^{-1/4}$. The base factorial bound just
proved absorbs this with an additional
$\exp(C_{r,J}\theta |w|L^{-1/4})$ paid by strip decay.
Taylor truncation at $2J+6$ on this circle therefore suffices
since $\delta L^{1/8}=\delta^{3/4}$. The intermediate fixed
degrees obey the preceding seminorm bounds with $J$ enlarged,
so can be dropped at cost $O(\delta^{J+1})$. Free nonzero modes
are exponentially small after $\tau$. These arguments also
justify deleting the spatial cutoff in the coefficient maps.

Call the resulting finite-degree interior map $G(A)$, including
the field subtraction. Initially choose
$A_*=A^0+\delta A^{[1]}+\delta^2 A^{[2]}$ as in the cancellation
through degree three of Proposition \ref{prop:maxwellian-assisted-revival}.
This gives $G(A_*)=O_R(\delta^4)$ for any preassigned finite $R$.
Indeed the logarithm and squared logarithm identities are pointwise
in $a$, the degree-two source is now compactly supported and so
is $A^{[1]}$. In the cubic division argument the ordered base
product still has Schwartz decay by simultaneous translation,
and every unary term involving $A^{[1]}$ has compact support.
No Gaussian decay of a tied product is needed.

Suppose $G(A)=O_R(\delta^p)$, $p\ge4$, and $A-A^0=O_R(\delta)$.
Use \eqref{eq:switch-grid} on $-\delta^{-p}G(A)$ with
$\eta=1/8$ and put $V=\delta^{p-2}X$. In an intermediate radius
we have $V=O(\delta^{p-2-\eta})$ and
$\bar Q V=O(\delta^{p-1-\eta})$. We claim in a smaller radius
\[
 G(A+V)-G(A)=(\delta\mathcal L_Q+\delta^2 B)V
                  +O_r(\delta^{p+1-2\eta}).
\]
Terms with at least two $V$ cost $O_r(\delta^{2p-3-2\eta})$
since the homogeneous input requires a subleading first bracket.
For one $V$, terms of remaining degree at least three are harmless.
Degree one is exactly the displayed pump derivative. At degree
two, all positive initial degrees have only leading brackets,
hence factor pointwise by \eqref{eq:grid-leading-symbol}, since
a final tie vanishes. They gain one power from $Q_{j,b}V$,
using the polynomial bounds on $Q_{j,b}/\bar Q$.
For the homogeneous input the first bracket is $w/L$.
The unary term with subtraction gives $B$ by the causal integral.
With further insertions, a base first forces the next leading bracket
to vanish. A varied first insertion must be strictly before the bases
for the same reason, and observation must be strictly later.
Thus transforming $w\widehat\mu(w)$ gives a multiple of $\mu'$
times $V$ and the base factors, again gaining one power.
These pointwise estimates have the same summability as above
by the base factorial, also for conjugates since $Q/\bar Q$
has bounded derivatives. This proves the claim.

Consequently the new error is $O_r(\delta^{p+1/2})$.
Iterate to $p\ge P+1$, selecting radii backwards from a positive
final radius, allowing the finite losses of the lemma and the
word estimates at each step. This requires only finitely many
smallness conditions on $\theta$ independent of $\delta$.
The integrated and supremum costs of each retained coefficient are
bounded by its Schwartz seminorms since $dt=dx/k$ in offset
coordinates. Terminal contributions are rapidly small through $T$.
The force has both costs $O(\delta^2)$ and the mode-one free
trace at $2L$ is $\delta\int\bar Q a+O(\delta^2)$, giving
\eqref{eq:algebraic-revival-free-trace} with $a_{\rm base}=a=\theta a_0$.

Take $D$ equal to the prescribed force minus the actual Poisson
field on $[\tau,T]$ and zero elsewhere. The entropy and work
estimate of Proposition \ref{prop:maxwellian-assisted-revival}
gives $\|E\|_\infty=O(\delta)$ through $2L$ and the data at $T$
are $O(\delta)$ from $\mu$ in $L^1$ by velocity displacement.
Apply Lemma~\ref{lem:echo-short-restart} with $B=\mu$ and
$W=3\tau$ on the unforced last interval. Since $\delta W^4=o(1)$,
\eqref{eq:restart-free-trace} bounds the free trace by
$3\sup_{[T,2L]}|E_1|+o(\delta)$.
This proves the result, with the linear estimate unchanged.
\end{proof}
\end{proposition}

\subsection{Analytic control of the early change of coordinates}
Ultimately we have to remove the auxiliary force. The comparison
loses a factor of order $\exp(C\sqrt L)$, which exceeds every
fixed power of $L$. Before increasing the order we need quantitative
control of the inverse flow in complex spatial strips. We give
the calculation also for $M_1$, used in Section~\ref{sec:mean}.
The unit-temperature resolvent below replaces the one for
$M_{1/2}$ only in that case.
\begin{proposition}[Unit-temperature causal screening]
\label{prop:maxwellian-unit-resolvent}
Let $\mu(v)=(2\pi)^{-1/2}e^{-v^2/2}$ and
$L_m(u)=-u e^{-m^2u^2/2}$ for $u\geq0$, $m\in\mathbb Z\setminus\{0\}$.
The causal inverse of $I-L_m*$ is $I+\mathcal R_m*$.
There is $a>0$ such that for every integer $j\geq0$,
\begin{equation}\label{eq:unit-resolvent-moments}
 \sup_{m\ne0}\int_0^\infty e^{a|m|u}(1+|m|u)^j
                   |\mathcal R_m(u)|\,du<\infty.
\end{equation}
The constants depend only on $j$. For real $v$ put
\begin{equation}\label{eq:unit-dielectric}
 d_m(v)=1+\int_0^\infty\mathcal R_m(u)e^{i|m|uv}\,du
 =\left(1+|m|^{-2}\int_0^\infty s e^{-s^2/2}e^{isv}\,ds\right)^{-1}.
\end{equation}
For all $1\leq k\leq n$, the products $D_{k,n}=\prod_{m=k}^n d_m$
satisfy $c\leq|D_{k,n}|\leq C$ on $\mathbb R$; their derivatives
of each fixed order are bounded uniformly in $k,n$. They extend
holomorphically to one fixed strip $|\operatorname{Im}v|<a_1$, where
the products and their inverses are uniformly bounded. In particular
$d_m(0)=(1+m^{-2})^{-1}$.
\begin{proof}
Write $\ell(s)=-s e^{-s^2/2}$. Under $s=|m|u$, the convolution
kernel is $|m|^{-2}\ell(s)$. For $|m|\geq2$, choose $a>0$ so small
that $\int e^{2as}|\ell(s)|ds<2$. Its weighted convolution Neumann
series then has norm at most $\sum_{q\geq1}(2/m^2)^q\leq1$.
The inequality $(1+s)^j e^{as}\leq C_{a,j}e^{2as}$ gives
\eqref{eq:unit-resolvent-moments} for these modes.

For $m=1$ the denominator is
$\mathcal D(z)=1+\int_0^\infty s e^{-s^2/2}e^{-zs}ds$.
For $\operatorname{Re}z>0$ put $w=iz=\alpha+i b$, $b>0$.
Gaussian Fourier inversion, or integration of the Laplace kernel,
gives $\mathcal D(z)=1-\int\mu'(v)/(v-w)dv$.
If $\alpha\ne0$, pairing $v$ and $-v$ shows that
$\int\mu'(v)/((v-\alpha)^2+b^2)dv$ has sign $-\alpha$.
Thus the imaginary part of $\mathcal D$ is nonzero. If $\alpha=0$,
its real part is $1+\int v^2\mu(v)/(v^2+b^2)dv>1$.
On the boundary
\[
 \operatorname{Im}\mathcal D(-iv)=\sqrt{\pi/2}\,v e^{-v^2/2},
 \qquad \mathcal D(0)=2.
\]
The first identity follows by differentiating the Gaussian cosine
transform. Consequently there are no zeros in the closed right
half-plane. Twice integrating by parts gives
$\mathcal D(z)-1=O((1+|z|)^{-2})$, uniformly on each fixed vertical
strip and at infinity in the right half-plane. Compactness gives a
zero-free half-plane $\operatorname{Re}z\geq-2a$ for some $a>0$.
The transform $\widetilde L_1/\mathcal D$ is integrable on the line
$\operatorname{Re}z=-2a$. Inverting first on a far right line, where
the Volterra Neumann series converges, then shifting the contour,
proves $|\mathcal R_1(u)|\leq Ce^{-2au}$. The horizontal contour
integrals vanish by the same quadratic decay. This proves the
remaining moment bound and identifies the causal inverse by local
Volterra uniqueness.

Taking the transform of the resolvent identity proves
\eqref{eq:unit-dielectric}. The zero-free half-plane just proved
gives a strip for $d_1$; its denominator tends to one at large real
part of $v$, uniformly in any smaller strip. Both it and its inverse
are therefore bounded there. For $m\geq2$, the Gaussian integral
and all its fixed-order derivatives are bounded on a sufficiently
small strip, and its absolute value is less than two. Hence
$|d_m-1|\leq C/m^2$ there, with denominators uniformly separated
from zero. The convergent sum $\sum_{m\geq2}m^{-2}$ proves the
product and inverse bounds; Cauchy's estimate on a smaller strip
proves all stated derivative bounds. Evaluating the integral at
zero gives the last formula.
\end{proof}
\end{proposition}

\begin{proposition}[Scattering of a finite Fourier--Hermite perturbation]
\label{prop:finite-analytic-pump}
Use normalized spatial measure on $\mathbb T=\mathbb R/(2\pi\mathbb Z)$,
put $\mu(v)=\pi^{-1/2}e^{-v^2}$, and use repulsive Vlasov--Poisson
coupling one. Fix integers $L\geq1$, $J\geq0$. Let $\mathcal V_{L,J}$
be the finite-dimensional real span of
$\psi_j(v)\cos(kx),\psi_j(v)\sin(kx)$ with $1\leq k\leq L$,
$0\leq j\leq J$, where $\psi_j$ are normalized Hermite functions.
Set $V_*(x,v)=2\psi_0(v)\cos x$ and
\begin{equation}\label{eq:finite-analytic-pump-ball}
 \mathcal B_\delta=\{V\in\mathcal V_{L,J}:\|V-V_*\|_{L^2_{x,v}}
                                                    <\delta\}.
\end{equation}
For $\lambda>0$ write
\[
 \|q\|_{\mathcal A_\lambda}^2
 =\sum_{k\in\mathbb Z}\int_{\mathbb R}
 e^{2\lambda\sqrt{1+k^2+\eta^2}}|\widehat q_k(\eta)|^2\,d\eta,
 \quad
 \widehat q_k(\eta)=\int q(x,v)e^{-ikx-i\eta v}\,\frac{dx\,dv}{2\pi}.
\]
There are $\delta,\varepsilon_0,\lambda,\gamma,a,\nu,C>0$, depending
only on $L,J,\mu$, with the following properties, uniformly for
$V\in\mathcal B_\delta$ and $0<\varepsilon<\varepsilon_0$.
The positive initial data $F_\varepsilon(0)=\mu(1+\varepsilon V)$
have a global classical nonlinear solution. Its transported perturbation
$g_\varepsilon(t,z,v)=F_\varepsilon(t,z+tv,v)-\mu(v)$ has a scattering
profile $g_{\varepsilon,\infty}$ such that
\begin{align}
 \sup_{t\geq0}\|g_\varepsilon(t)\|_{\mathcal A_\lambda}
       +\|g_{\varepsilon,\infty}\|_{\mathcal A_\lambda}
       &\leq C\varepsilon,
       \label{eq:finite-pump-uniform-profile}\\
 \|g_\varepsilon(t)-g_{\varepsilon,\infty}\|_{\mathcal A_\lambda}
       &\leq C\varepsilon e^{-\gamma t},
       \label{eq:finite-pump-scattering}\\
 \|E[F_\varepsilon](t)\|_{C^r_x}
       &\leq C_r\varepsilon e^{-\gamma t}\qquad(r=0,1,2,\ldots).
       \label{eq:finite-pump-field-decay}
\end{align}
Here $E$ is the mean-zero field with
$\partial_xE=\int(F_\varepsilon-\mu)\,dv$. The same $\gamma>0$
works for every fixed $r$, with $C_r$ permitted to depend on $r$.
The actual nonlinear scattering profile has the fixed velocity core
\begin{equation}\label{eq:finite-pump-nonlinear-core}
 \operatorname{Re}\big(\varepsilon^{-1}
              (g_{\varepsilon,\infty})_1(v)\big)\geq a
                       \qquad(|v|\leq\nu).
\end{equation}
No generated spatial mode or homogeneous component is discarded.

Let $(X(t;z,v),U(t;z,v))$ be the actual characteristics starting at
$(z,v)$, and set $G_t(z,v)=(X(t;z,v)-tU(t;z,v),U(t;z,v))$.
There is a volume-preserving $C^\infty$ diffeomorphism $G_\infty$ of
$\mathbb T\times\mathbb R$ such that, on periodic lifts, for every
fixed nonnegative integer $r$,
\begin{align}
 \sup_{t\geq0}\|G_t-\operatorname{id}\|_{C^r}
       +\|G_\infty-\operatorname{id}\|_{C^r}&\leq C_r\varepsilon,
       \label{eq:finite-pump-flow-small}\\
 \|G_t-G_\infty\|_{C^r}
       +\|G_t^{-1}-G_\infty^{-1}\|_{C^r}
       &\leq C_r\varepsilon e^{-\gamma t/2}.
       \label{eq:finite-pump-flow-tail}
\end{align}
All differences are periodic in the spatial variable.

\begin{proof}
We apply Bedrossian--Masmoudi--Mouhot,
\url{https://arxiv.org/abs/1311.2870}, Theorem 1, with $d=1$, repulsive potential
$\widehat W(k)=k^{-2}$ for $k\ne0$, and analytic exponent $s=1$.
Here its interaction exponent is $\gamma_{\rm BMM}=1$; it is distinct
from the decay rate $\gamma$ in this proposition. We check the
stability and regularity hypotheses rather than importing a damping
theorem for a merely Sobolev pump.

The Maxwellian stability denominator is
\[
 D_k(\zeta)=1+\int_0^\infty t e^{-k^2t^2/4}e^{-\zeta t}\,dt.
\]
Proposition \ref{prop:maxwellian-prepared-pump} proves that $D_1$
is bounded away from zero in a strip
$\operatorname{Re}\zeta\geq-\gamma_1$, for some $\gamma_1>0$:
the zero exclusion on the closed right half-plane, decay to one
at infinity and compactness give a nonzero-width strip and a
uniform gap. For $|k|\geq2$ and
$\operatorname{Re}\zeta\geq-\bar\lambda|k|$,
\[
 |D_k(\zeta)-1|
 \leq k^{-2}\int_0^\infty y e^{-y^2/4}e^{\bar\lambda y}\,dy
 \leq\tfrac34
\]
after choosing a fixed sufficiently small $\bar\lambda>0$; the
integral is two at $\bar\lambda=0$. Also take
$\bar\lambda<\gamma_1$. The negative modes have the same denominator.
With $\zeta=-\overline\xi|k|$, these inequalities give precisely the
uniform dielectric gap in the paper's condition \textbf{(L)},
Definition 1.1. The remaining condition,
analytic velocity moments of $\mu$, holds for every fixed moment
order because its Fourier transform is Gaussian. Take that order
at least two.

Choose fixed $0<\lambda'<\lambda_0<\bar\lambda$. Every element of
$\mu\mathcal V_{L,J}$ is a finite spatial Fourier polynomial whose
velocity coefficients are polynomial times Gaussian. Its analytic
norm and the analytic norms of its fixed velocity moments are
bounded uniformly on the coefficient ball. Thus the smallness
parameter in the cited theorem is $C_{L,J,\delta}\varepsilon$,
and its threshold holds uniformly after reducing $\varepsilon_0$.
The perturbation has zero total mass since it has no initial
spatial zero mode. Positivity follows from the uniform bound on
$\|V\|_\infty$, and is preserved by characteristics.

The cited theorem gives global classical evolution, analytic
scattering and exponential density decay. Its estimates, using a
fixed smaller radius if necessary, give
\eqref{eq:finite-pump-scattering} and the field estimate
\eqref{eq:finite-pump-field-decay}. Indeed its density norm contains
$e^{\lambda'\sqrt{1+k^2+k^2t^2}}$; division by $k$ and summation
over $k\ne0$ controls every fixed spatial derivative. Its decay
exponent $(\lambda_0-\lambda')/2$ is independent of that derivative
order. At $t=0$ the scattering estimate bounds the limiting
profile by the initial norm plus $C\varepsilon$, giving
\eqref{eq:finite-pump-uniform-profile}. Analytic Fourier
Cauchy--Schwarz also bounds every fixed $C^r_{z,v}$ norm by
$C_{r,\lambda}\|\cdot\|_{\mathcal A_\lambda}$.

The pump core follows directly from the actual equation, without a
linear approximation to the nonlinear trajectory. Write
$\mathcal E(t,z,v)=E[F_\varepsilon](t,z+tv)$ and
$D_t=\partial_v-t\partial_z$. Then
\begin{equation}\label{eq:finite-pump-profile-equation}
 \partial_t g_\varepsilon
      =-\mathcal E(t,z,v)\big(\mu'(v)+D_tg_\varepsilon\big).
\end{equation}
At $v=0$ the term with $\mu'$ vanishes identically. Integrating the
first spatial Fourier coefficient and using the preceding bounds
therefore gives
\[
 |(g_{\varepsilon,\infty})_1(0)
                    -\varepsilon\mu(0)V_1(0)|
 \leq C\varepsilon^2\int_0^\infty(1+t)e^{-\gamma t}\,dt
 \leq C\varepsilon^2.
\]
The integral is justified by absolute convergence and analytic
scattering. Point evaluation on the finite-dimensional coefficient
space is bounded. Consequently, choosing $\delta$ small gives
$\operatorname{Re}\mu(0)V_1(0)\geq\mu(0)\psi_0(0)/2$ uniformly
on the ball. The bound
$\|\partial_vg_{\varepsilon,\infty}\|_\infty\leq C\varepsilon$
now supplies fixed $a,\nu>0$ in
\eqref{eq:finite-pump-nonlinear-core}, after reducing
$\varepsilon_0$ once more.

In gliding variables the characteristic vector field is
\[
 B(t,Z,U)=(-t,1)E[F_\varepsilon](t,Z+tU).
\]
For every fixed $r$, its derivatives through order $r$ satisfy
\[
 \|B(t)\|_{C^r}\leq C_r\varepsilon(1+t)^{r+1}e^{-\gamma t}.
\]
This bound is integrable. The first variational equation and
Gronwall give $\|DG_t-I\|_\infty\leq C\varepsilon$ uniformly
in time; induction in the higher variational equations gives
\eqref{eq:finite-pump-flow-small}. The zeroth-order estimate is
the integral equation itself. Integrating these equations from
$t$ to infinity gives a $C^r$ limit with tail bounded by
$C_r\varepsilon e^{-\gamma t/2}$. The uniformly small first
derivative perturbation and bounded displacement make the limiting
map globally invertible on the periodic cylinder; the inverse
function estimates and the chain rule give the inverse tail in
\eqref{eq:finite-pump-flow-tail}. Each $G_t$ is the physical
Hamiltonian flow followed by a volume-preserving shear, so its
Jacobian determinant is one, as is that of its $C^1$ limit.
\end{proof}
\end{proposition}

\begin{proposition}[Finite-time enlargement of the spatial analytic radius]
\label{prop:finite-time-spatial-radius}
Use the real finite-dimensional background family of Proposition
\ref{prop:finite-analytic-pump}, with fixed maximal initial spatial
frequency $L$, on normalized $\mathbb T$ with
$\mu(v)=\pi^{-1/2}e^{-v^2}$ and repulsive coupling one, and write
$g(t,z,v)=F_\varepsilon(t,z+tv,v)-\mu(v)$. Use
$\widehat f_j(\xi)=\int f(z,v)e^{-ijz-i\xi v}\,dz\,dv/(2\pi)$.
For $s\geq0$ and $\lambda>0$ define the Fourier norm
\begin{equation}\label{eq:finite-radius-norm}
 \|f\|_{s,\lambda}
 =\sum_{j\in\mathbb Z}e^{(s+\lambda)|j|}
       \sup_{\xi\in\mathbb R}e^{\lambda|\xi|}
                                      |\widehat f_j(\xi)|.
\end{equation}
There are fixed $\lambda_*,c,C>0$, depending only on the prepared
family, such that, for $\tau\geq0$, $s\geq0$, and
\begin{equation}\label{eq:finite-radius-smallness}
 A=\varepsilon e^{Ls},\qquad A(1+\tau)^2\leq c,
\end{equation}
the actual solution satisfies
\begin{equation}\label{eq:finite-radius-profile}
 \sup_{0\leq t\leq\tau}\|g(t)\|_{s,\lambda_*}\leq CA.
\end{equation}
After reducing $\lambda_*$, the maps $G_t$ and $G_t^{-1}$ have
holomorphic extensions to
$|\operatorname{Im}z|<s+\lambda_*$,
$|\operatorname{Im}v|<\lambda_*$, on which
\begin{equation}\label{eq:finite-radius-flow}
 \|G_t-\operatorname{id}\|_{C^m}
       +\|G_t^{-1}-\operatorname{id}\|_{C^m}\leq C_m A
       \qquad(0\leq t\leq\tau)
\end{equation}
for every fixed $m$. The norms are supremum norms on these complex
strips, on periodic lifts. Constants do not depend on $s,\tau$ or
$\varepsilon$. This is a finite-time assertion with the explicit
smallness condition \eqref{eq:finite-radius-smallness}; no global
complexified damping theorem is assumed.
\begin{proof}
We sum the series by allowing the analytic radius to decrease.

First let $S(t,u)$, $t\geq u\geq0$, be the homogeneous Maxwellian
linear propagator in gliding variables. For a sufficiently small fixed
$\lambda_0>0$, its diagonal density resolvents obey
\begin{equation}\label{eq:finite-radius-resolvent}
 \sup_{j\ne0}\int_0^\infty
           e^{\lambda_0|j|v}|R_j(v)|\,dv\leq C.
\end{equation}
For $|j|=1$ this follows from the exponential resolvent proved in
Proposition \ref{prop:maxwellian-prepared-pump}. For $|j|\geq2$,
the weighted $L^1$ norm of
$-v e^{-j^2v^2/4}$ is
$j^{-2}\int_0^\infty y e^{-y^2/4+\lambda_0 y}dy<3/4$
when $\lambda_0$ is sufficiently small. The weighted Neumann series
then proves \eqref{eq:finite-radius-resolvent} for all these modes.

For initial profile $f$ at time $u$, the density driver is
$\widehat f_j(jt)$ for $t\geq u$. If
$a_j=\sup_\xi e^{\lambda|\xi|}|\widehat f_j(\xi)|$, the causal
resolvent and \eqref{eq:finite-radius-resolvent} give
$|\rho_j(t)|\leq C a_j e^{-\lambda|j|t}$, for every
$0<\lambda\leq\lambda_0$. The profile correction is
\[
 -\frac1j\int_u^t(\xi-jv)e^{-(\xi-jv)^2/4}\rho_j(v)\,dv.
\]
The inequality $|\xi|\leq|\xi-jv|+|j|v$ and the substitution
$y=\xi-jv$ bound its weighted supremum by
$C a_j/j^2$. The zero mode is unchanged. Therefore
\begin{equation}\label{eq:finite-radius-linear}
 \|S(t,u)f\|_{s,\lambda}\leq C_0\|f\|_{s,\lambda}
 \qquad(0<\lambda\leq\lambda_0)
\end{equation}
uniformly in $s,t,u$. In particular the bound is valid for the
inhomogeneous intervals occurring in Duhamel's formula.

Write the quadratic profile term as $B_t(f,h)$, where
\[
 \widehat{B_t(f,h)}_j(\xi)
 =-\sum_{l\ne0}\frac{\widehat f_l(lt)}{l}
                    (\xi-jt)\widehat h_{j-l}(\xi-lt).
\]
Spatial submultiplicativity, $|\xi|\leq|lt|+|\xi-lt|$, and
$|\xi-jt|\leq|\xi-lt|+t|j-l|$ give
\begin{equation}\label{eq:finite-radius-bilinear}
 \|B_t(f,h)\|_{s,\lambda'}
 \leq\frac{C_1(1+t)}{\lambda-\lambda'}
                 \|f\|_{s,\lambda}\|h\|_{s,\lambda}
       \quad(0<\lambda'<\lambda\leq\lambda_0).
\end{equation}
Indeed the last derivative factor is absorbed by
$e^{-(\lambda-\lambda')(|j-l|+|\xi-lt|)}$; the other exponential
factors have modulus at most one and $1/|l|\leq1$.

Let $f=g(0)$ and $a=\|f\|_{s,\lambda_0}\leq C_2 A$, the last
inequality following from the finite spatial support and Gaussian
velocity coefficients. Define $g_1(t)=S(t,0)f$ and, for $m\geq2$,
\begin{equation}\label{eq:finite-radius-series}
 g_m(t)=\sum_{p+q=m}\int_0^t
             S(t,u)B_u(g_p(u),g_q(u))\,du.
\end{equation}
Put $U(t)=t+t^2/2$. We claim that for every
$0<\lambda<\lambda_0$, with $r=\lambda_0-\lambda$,
\begin{equation}\label{eq:finite-radius-coefficients}
 \|g_m(t)\|_{s,\lambda}
 \leq c_m a^m U(t)^{m-1}r^{-(m-1)},
 \qquad c_1=C_0,\quad
 c_m=2eC_0C_1\sum_{p+q=m}c_pc_q.
\end{equation}
For the induction step evaluate both input factors at
$\lambda'=\lambda+r/m$. Their radius deficits are
$r(1-1/m)$, and \eqref{eq:finite-radius-bilinear} loses $m/r$.
The exponents of their radius deficits add to $m-2$. Integration
uses $dU=(1+u)du$ and
$\int_0^t U(u)^{m-2}dU(u)=U(t)^{m-1}/(m-1)$.
The remaining numerical factor is
\[
 \frac{m}{m-1}(1-1/m)^{-(m-2)}\leq2e.
\]
This proves \eqref{eq:finite-radius-coefficients}, including $m=2$.
The recurrence is a Catalan recurrence: $c_m\leq C_3^m$ for a
fixed $C_3$. Thus $\sum_mg_m$ converges in every fixed smaller
radius, uniformly on $[0,\tau]$, if $C_3aU(\tau)/r<1/2$.
At $\lambda=\lambda_0/2$ it is bounded by $Ca$ under
\eqref{eq:finite-radius-smallness}. Bilinear continuity into a
further smaller radius permits passage to Duhamel's equation.
The same iterated radius estimates give local uniqueness: iterating
the difference equation $m$ times loses at most $(m/r)^m$, whereas
its ordered time integral contributes $U(t)^m/m!$; on a short
interval the resulting bound tends to zero. Continue uniqueness
on finitely many such intervals. More precisely, uniqueness is applied
to the Fourier mild integral equation in a common smaller fixed base
radius ($s=0$), where both the constructed series and the Fourier
profile of the actual prepared solution belong to the normed class.
To check the latter inclusion, on this fixed finite interval bounded
velocity shifts and the initial Gaussian envelope give
$\sup_{t,j,\xi}|\partial_\xi\widehat g_j(t,\xi)|\le M_\tau$
by the absolute first velocity moment. Increase $M_\tau$ to
dominate one and the Fourier supremum as well. A value of modulus
$a>0$ persists with modulus at least $a/2$ within distance
$a/(2M_\tau)\le1$ in frequency. Integrating on that interval
in \eqref{eq:finite-pump-uniform-profile} at its radius $\lambda_A$
gives
\[
 a^3 e^{2\lambda_A\sqrt{1+j^2+\xi^2}}\le C_\tau .
\]
Since $\sqrt{1+j^2+\xi^2}\ge (|j|+|\xi|)/\sqrt2$, taking a sufficiently
small fixed base radius leaves exponential summability in $j$ in
\eqref{eq:finite-radius-norm}. Only uniqueness uses this possibly
time-dependent bound. The series gives the uniform estimate
\eqref{eq:finite-radius-profile}, initially at a fixed fraction of
$\lambda_0$.

For clarity the flow estimate does not use a real transport energy
identity for a complex field. With a fixed smaller radius
$\lambda_1>0$, \eqref{eq:finite-radius-profile} implies
\[
 |\rho_j(t)|\leq CA
       e^{-(s+\lambda_1)|j|-\lambda_1|j|t}.
\]
Spatial Fourier summation therefore gives, for every fixed $m$,
\[
 \sup_{|\operatorname{Im}x|<s+\lambda_1/2+\lambda_1t/2}
        |\partial_x^mE(t,x)|\leq C_m A e^{-c_1t}.
\]
The gliding vector field $(-t,1)E(t,z+tv)$ is holomorphic on
$|\operatorname{Im}z|<s+\lambda_1/2$,
$|\operatorname{Im}v|<\lambda_1/2$, with integrable supremum
bound $CA(1+t)e^{-c_1t}$. Starting on fixed narrower strips,
the complex characteristic integral equation moves points by at
most $CA$ and remains in this domain when $c$ is small enough.
Cauchy estimates with fixed strip margins give all fixed derivative
bounds. Since $DG_t-I=O(A)$, the inverse equation is a contraction
on a fixed small complex ball at each point of a still smaller
strip; periodicity and uniqueness patch these local inverses.
Their derivative bounds follow by the chain rule. All strip
reductions are fixed absolute margins independent of $s$. This
proves \eqref{eq:finite-radius-flow} after the advertised reduction
of $\lambda_*$.
\end{proof}
\end{proposition}

\subsection{Reflection on the initial velocity fibers}
We return to $\mu=M_{1/2}$. Write $(z,v)=(X_\tau-\tau\dot
X_\tau,\dot X_\tau)$ for the coordinates after the early motion.
Zero spatial average at fixed $v$ here would constrain the wrong
marginal.
Let $W_0(z,v)$ be the initial velocity in these coordinates.
A correction $h$ must integrate to zero against \emph{every}
$\psi(W_0)$, since the change of coordinates preserves area.
For late observations pair a trial density $q$ with its negative
pushforward under $(z,v)\mapsto(R(z,v),v)$ where
$W_0(R,v)=W_0(z,v)$. Indeed the integral of the difference against
$\psi(W_0)$ is then identically zero. To find the second point,
write the first variation of $W_0$ as
$-\delta(e^{iz}K+e^{-iz}\bar K)$ about $v$. Dividing the difference
by $-\delta K(e^{iR}-e^{iz})$ leaves
$1-(\bar K/K)e^{-i(R+z)}+O(\delta)$. The division extends through
the diagonal. The weighted remainder estimate and
$|K|\asymp\langle v\rangle^{-1}$ in
Lemma~\ref{lem:maxwellian-reflected-chord} give $R_z=-1+O(\delta)$.
This sign reverses the spatial phase of the reflected input while
leaving the velocity phase in place. For the early observations
one uses a derivative in the initial spatial coordinate instead.

In the notation of \eqref{eq:reflected-R}--\eqref{eq:reflected-H},
let $\mathcal R$ denote the force-to-charge response, $A$ observation,
$\mathcal H$ the lift and $C$ the low frequency filter.
The large term $\mathcal R d$ costs $O(\delta^{-1})$.
Removing $A\mathcal H\mathcal R d$ leaves a small operator since
\[
 \|(\mathrm{Id}-C)\mathcal R\|=o(1),\qquad
 \|(C-A\mathcal H)\mathcal R\|\le o(\delta)O(\delta^{-1}).
\]
Here the identity includes restriction to the observation interval.
More explicitly, if $y$ is the desired charge correction, solve
$d=y+\mathcal R d-A\mathcal H f$ with
$f=\widetilde y+\mathcal R d$, where the tilde extends by zero.
The unknowns give a force $d_k/(ik)$ and initial change
$-\mathcal H f$ in the transported coordinates.
\begin{lemma}[A reflected chord lift through the early Maxwellian field]
\label{lem:maxwellian-reflected-chord}
Use the prescribed total force ${E^{\rm pr}}$ through $T$ in the construction
of Proposition \ref{prop:maxwellian-algebraic-revival}, zero outside
$[0,T]$, with $\theta$ sufficiently small, $\delta=L^{-1/2}$,
$\tau=L^{1/10}$, $T=2L-3\tau$. Require its late spatial Fourier
bounds there at any sufficiently large fixed radius, chosen before
$\theta$. Write $(z,v)=(X_\tau-\tau\dot X_\tau,\dot X_\tau)$,
$X_t=X_t(z,v)$ for its lifted positions, $G$ for the initial
$\pi^{-1/2}e^{-v^2}(1+2\delta\cos x)$ transported to these coordinates.
Put $B=\kappa\sqrt L$ with $\kappa>0$ sufficiently small fixed, $I=[-B,T+B]$, $J=[0,T]$ and
\[
 |f|_r=\sum_{k\ne0}e^{r|k|}|k|\int|f_k(t)|\,dt,\qquad 0\le r\le 2 .
\]
Use the indicated time domain in each norm. Denote observation
of nonconstant density modes by
$(Ah)_k(t)=\int e^{-ikX_t}h(z,v)\,dz\,dv/(2\pi)$.
For $d$ on $J$, let $Rd$ on $I$ be the first variation of
the density with fixed initial datum for a force variation of
modes $d_\ell/(i\ell)$ supported in $J$, zero response before zero.

Let $V=C_0\sqrt{\log L}$ with $C_0$ sufficiently large fixed,
$\chi(v)=(\gamma_\delta*\chi_0(\cdot/V))(v)$ where $\gamma_\delta$ is the centered Gaussian density of standard deviation $\delta$ and $\chi_0$ a real even smooth cutoff equal to one
on $[-1,1]$, supported in $[-2,2]$ after rescaling the argument
to unit scale. Let $C$ act from $I$ to $J$ by convolving in time
with multiplier $\chi(\omega/k)$, extending by zero. Write $D$
for restriction minus $C$. There is a linear lift $Hf$ of data
on $I$ incorporating the smoothed multiplier $\chi$.
For a smooth gliding velocity cutoff $0\le\psi\le1$, equal to one on
$|v|\le2V+1$ and supported on $|v|\le3V$, define $H_\psi f$ by
replacing $\chi$ by $\psi\chi$ in the same elementary inputs,
inside the initial spatial derivative when $s\le4B$.
Both lifts have zero spatial average in initial coordinates at
every initial velocity. With no additional compact cutoff the
operator estimates are
\begin{align}
 |Rd|_r&\le C_1\delta^{-1}|d|_r,\qquad
 |DRd|_r\le o(1)|d|_r,\label{eq:reflected-R}\\
 |AHf-Cf|_{r,J}&\le o(\delta)|f|_{r,I}.\label{eq:reflected-H}
\end{align}
For the compactly supported lift we use the separate estimate
\begin{equation}\label{eq:reflected-compact-tail}
 \|H_\psi f-Hf\|_{L^1_{z,v}}
 \le C(1+\|\psi'\|_\infty)e^{-cL}|f|_{r,I}.
\end{equation}
No weighted observation estimate for $H_\psi$ is asserted.
All little-oh bounds are uniform in $r$. The lift is real on
real inputs. It is obtained from an array $p$ on $I$ with
$|p|_r\le 2|f|_r$ by integrating elementary inputs of weight
$|\ell|p_\ell(s)\,ds/(2\pi)$. Each input is a bounded amplitude
times $e^{i\ell X_s(z,v)}$, possibly also a reflected term
with phase $X_s(M(z,v),v)$ for $s>4B$, where $M_z=-1+o(1)$,
$M_v=O(1)$. Apart from factors $\chi,\chi'$ the amplitudes and
$M+z$ (modulo a constant multiple of $2\pi$) are uniformly
analytic in $z$ on a fixed strip and in $v$ on a strip of width
$c/L$ over $|v|\le 2V+1$.
The analytic amplitude bounds concern $H$ before insertion of $\psi$.
Constants are independent of the accuracy order for fixed bounds
on the prescribed force as below. The choice of $\theta$ and the
large-$L$ threshold in the force construction may depend on that order.
\begin{proof}
We give details of the operator bounds since integration over a
long time after a force of order $\delta$ is important here.
Use normalized spatial measure. In any required fixed spatial
strip (with fixed margins), the early force has
$\int_0^\tau(1+u)^3\|{E^{\rm pr}}(u)\|\,du=O(\delta)$, and the late force
has $\int_\tau^T\|{E^{\rm pr}}(u)\|\,du\le C\theta/L$.
Here the strip norm is the sum of exponentially weighted absolute
coefficients. For the early estimate use the fixed Taylor terms and the
gliding remainder of Proposition~\ref{prop:shrinking-radius-low-pump},
increasing the order to absorb the three time moments.
On fixed smaller strips in $z,v$, $G-\mu$ and its first derivatives
are bounded by $C\delta e^{-(\Re v)^2/2}$, $\mu=\pi^{-1/2}e^{-v^2}$.
Indeed for the early flow the field modes have bounds
$C\delta e^{-(a+c u)|j|}$ by the same series, with arbitrary
fixed $a$ and some $c>0$. The gliding map and inverse are
$O(\delta)$ from identity there. On real velocities, the
displacements $Y_t=X_t-z-tv$ have spatial strip norms
$O(\delta(1+B)+\theta)$ on $I$, and $\partial_tY_t=O(\delta)$,
by the integral equation based at $\tau$. These bounds persist
on $|\Im v|\le c'/L$. Also $\partial_vY_t=O(\delta(1+|t|))$
before $\tau$ and $O(\theta(1+t))$ afterwards, by differentiation.
The late force is zero up to at least $L/(3\log^2 L)$ by the
label cutoff.

\emph{The involution.}
Write $W(z,v)$ for initial velocity. On fixed strips
\[
 W=v-\delta(e^{iz}K(v)+e^{-iz}K^*(v))+O(\delta^2),
 \qquad K=-i A_0/(3+2iv A_0),\quad
 A_0=\int_0^\infty e^{-u^2/4+iuv}\,du ,
\]
where star denotes reflected conjugation. Indeed the first variation of the forward velocity in mode
one is $-i\int_0^\tau \rho_1(u)e^{iuv}\,du$, where $\rho_1$
is the linear density for the initial coefficient $\mu$.
Extending the integral to infinity costs an exponentially small
tail. By \eqref{eq:maxwellian-volterra-kernel} the half-line
transform of $\rho_1$ is $A_0/(3+2iv A_0)$, since integration by
parts gives $\int_0^\infty u e^{-u^2/4+iuv}\,du=2+2iv A_0$.
Inversion of the flow changes the sign of this first variation.
The real part of $A_0$ on
the line is $\sqrt\pi e^{-v^2}$ and integration by parts gives
$|K|\asymp\langle v\rangle^{-1}$ on a smaller strip.
For the global construction use the algebra of spatial Fourier
series with velocity Fourier measures, norm the sum of their
total variations weighted by $e^{a|j|+c|\xi|}$ for any needed
fixed $a$ and small $c>0$. We claim that
\[
 \|(1+iv)[W-v+\delta(e^{iz}K+e^{-iz}K^*)]\|\le C\delta^2 .
\]
Indeed the early position and velocity displacements from
$z+uv,v$ have norm $O(\delta)$ by backward iteration, since
the free modulation costs $e^{c|j|u}$ and the force has the
early exponential bound with strip margins. In the velocity
integral subtract the linear force evaluated on the free path,
extending that linear integral to infinity. After extracting
$e^{ij(z+uv)}$, the difference amplitudes have integrated
weighted norm $O(\delta^2)$, also after one time derivative,
with the endpoint jump at $\tau$ exponentially small.
For detail, the nonlinear field remainder and its derivative
have integrated bounds of this order by the early Taylor
expansion: the fixed terms of degree at least two decay
exponentially with the spatial and time weights, and the
amplitude Cauchy estimate on the shrinking disk gives the same
integrable bound with a polynomial time loss. For the derivative
use the current by the continuity equation: on the amplitude
disk one can equivalently use the finite-time series with radius
$c_1/(1+u)^2$ and gliding Fourier bound
$C e^{-a'|j|-\lambda|\xi|}$ for the perturbation. On that
disk the complex gliding flow and its inverse stay in smaller
fixed strips since the field has the corresponding decay
$C c_1(1+u)^{-2}e^{-(a'+\lambda s)|j|}$ at times $s\le u$
by the linear-in-radius series bound. Composition with the
analytic initial Gaussian then bounds the current by shifting
the velocity contour, giving the same exponential decay with
smaller radii and a fixed polynomial loss after Cauchy extraction.
Here we use the proof of Proposition \ref{prop:finite-time-spatial-radius}
with the resolvent of Proposition~\ref{prop:maxwellian-prepared-pump}. Its initial input estimate
in \eqref{eq:finite-radius-norm} holds directly for the single
Gaussian cosine by Gaussian Fourier decay. The iteration is valid since
$\delta(1+\tau)^2=o(1)$. More explicitly, write ${E^{\rm pr}}^{(1)}$
for the linear coefficient and $R_j={E^{\rm pr}}_j-\delta {E^{\rm pr}}^{(1)}_j$
on the early interval. The velocity shift of the contour in the
gliding current integral can be taken of fixed size in the
direction giving decay of $e^{-ijuv}$. The factor $v$ is
integrable against the displaced Gaussian. Since for $j\ne0$
$\partial_u {E^{\rm pr}}_j$ is minus the physical current coefficient,
both Taylor remainders obey, with $a_1>a+3$, $c_1'>2c$,
\[
 |R_j(u)|+|R'_j(u)|\le C\delta^2(1+u)^4
 e^{-(a_1+c_1'u)|j|}.
\]
Indeed the squared inverse amplitude radius at time $u$ is
$O((1+u)^4)$, and the strip constants are chosen before $\delta$.
If $Y_u=X_u-z-uv$, the extracted difference amplitude on
$[0,\tau]$ is
$R_j e^{ijY_u}+\delta {E^{\rm pr}}^{(1)}_j(e^{ijY_u}-1)$.
In the algebra its norm plus that of its derivative is bounded
by the same right hand side times $C(1+|j|)e^{C\delta |j|}$,
since $\|Y_u\|+\|\partial_u Y_u\|\le C\delta$ there.
Including the extracted phase costs $e^{(a+cu)|j|}$.
These bounds sum and integrate, as does the omitted linear tail
from $\tau$ with cost $O(\delta e^{-c\tau})$.
Integration by parts against $e^{ijuv}$ now supplies the factor
$v$ in the claim, including both endpoints.

The functions $1/((1+iv)K)$ and $K^*/K$ belong to the velocity
algebra, since each has a common limit at both infinities and
$O(1/\langle v\rangle)$ remainder on a strip, giving exponential
Fourier integrability by contour shift and Cauchy--Schwarz.
Divide the level equation $W(y,v)=W(z,v)$ by
$-\delta K(e^{iy}-e^{iz})$, using analytic division also on
the diagonal. Its leading part is
$1-(K^*/K)e^{-i(y+z)}$. Write $y=-z+\phi(v)+b(z,v)$ with
$e^{i\phi}=K^*/K$ and a continuous real phase, bounded with
bounded derivatives by the expansion at infinity.
After this substitution the error and its first $b$ derivative
on a fixed small algebra ball are $O(\delta)$. Indeed a divided
monomial of frequency $j$ gives $|j|$ Laurent monomials, and
powers of $K^*/K$ and its inverse cost at most $C^{|j|}$,
paid by taking a larger initial spatial radius. The remaining
equation is $1-e^{-ib}+O(\delta)=0$. Contraction gives
$\|b\|=O(\delta)$ and the same for $b_z$ at a smaller radius.
Realness follows by uniqueness near the real reflected root
(the original divided difference after conjugation has the
same zeros on the real parameter line). Thus $M=y$ is an
orientation reversing circle diffeomorphism with $W(M,v)=W(z,v)$
for every real velocity. In particular no extension of a
velocity-local reflection is needed.

\emph{A chord integration bound.}
We detail one common estimate for the kernels below. Fix $s,t\in I$
and put $y=X_t$, $w=(X_s-X_t)/(s-t)$. Use the limiting velocity
at equality. In Fourier expansions in $y,w$ allow phases
\[
 e^{i j(y+(u-t)w)},\qquad e^{ib(y-tw)+i\xi w}.
\]
The first comes with an integrated force at $u$, the second
with an ordinary gliding symbol. Absolute majorants below are
taken before integrating the $u$'s, uniformly in $t,s$ including
all domain restrictions. Weight spatial labels by $e^{a|j|}$
or $e^{a|b|}$ with a fixed $a>4$. For a factor
$e^{-ikX_t+i\ell X_s}$ the spatial integral enforces
$k=\ell+b+\sum j$ and the velocity integral gives $2\pi$ times
a delta at
\[
 \ell s+\xi+\sum j u-kt=0 .
\]
Consequently integration against $|k|dt$ costs just a constant
times the integrated majorant, including for ordinary continuous
Fourier measures. This is the output-time version of
\eqref{eq:chord-delta}. For rigor one may cut off $w$ by a
smooth expanding cutoff, use its uniformly integrable approximate
identity and pass to the limit distributionally. For the constant
amplitude the free diagonal is exactly Fourier inversion. For
the other terms with atomic measures the same bound in total
variation suffices, and after integration in $s$ against a
density it gives absolute continuity by the nonzero coefficient
$\ell$ of $s$. The cutoff can equally be imposed in gliding
velocity by the cutoff comparison in Lemma \ref{lem:echo-chord-control}
(first for smooth compactly supported time inputs, then by density).

Here are the required uniform majorants. On the chord use the
Dirichlet Green formula of that lemma. Every Green factor is
bounded by $u+B$ for an early force and $3L$ otherwise.
The derivative in $w$ of the endpoint velocity correction also
has this bound per insertion: the root endpoint derivative
times $|u-t|$ is at most the distance to the nearer endpoint,
and for an internal derivative the differentiated displacement
at $u$ is bounded by $C|u-t|$ by the same integral equation
using $|G(u,r)||r-t|\le |u-t|\,|r-s|$ and the bound
$|G(u,r)||r-t|/|u-t|\le\min(|r-t|,|r-s|)$.
Thus the Jacobian differs from one by $O(\delta B+\theta)$.
For clarity, the latter minimum follows from the explicit
product of the two endpoint distances divided by $|s-t|$.
For the gliding coordinates extend the path to $\tau$ if needed.
If $\tau$ is outside, start at the nearer endpoint $p$.
The endpoint derivative kernel there is at most one and
$|p-\tau|$ times it is bounded by $C(u+B+\tau)$ for early
insertions and $3L$ for late ones (when $p>\tau$, $u\ge p$).
The extension Green factors have the same bounds. If $\tau$
is inside use the chord directly. It follows that
$z-(y-tw)$ has majorant $O(\delta(B+\tau)+\theta)$ and
$v-w$ has majorant $O(\delta)$.
The same position estimates hold between $\tau$ and either
endpoint and for extension a further $B$ beyond $t$, with
the following qualification: when extending from the later
endpoint only the extra distance $B$ is needed.
The variational factors $X_{s,z},X_{s,v}/(1+|s|)$ evaluated
on these paths are bounded by a constant: for forward evolution
from $\tau$ use $\int_\tau^T 3L\|{E^{\rm pr}}_x\|\ll1$, for backward
evolution use $\int_0^\tau (B+\tau)(1+u)\|{E^{\rm pr}}_x\|\ll1$.

All these integral estimates hold for absolute series. Expand
each displaced force by its exponential series, as in the
chord proof, with a fixed extra strip for $|j|^p/p!$.
Equivalently iterate the integral equation in the algebra of
these majorants, where multiplication convolves the lists of
integration variables and adds their labels. The displayed
small integrated bounds give contraction in a small ball.
Analytic gliding amplitudes with integrable strip majorants
may be substituted by Taylor expansion in the two corrections:
Cauchy bounds on smaller strips also bound the Fourier $L^1$
norms of Taylor coefficients geometrically, by using two extra
real velocity derivatives. Explicitly the absolute Fourier coefficient at $(b,\xi)$ of the Taylor coefficient of total order $n$ is bounded by $C^{n+1}e^{-a|b|}/(1+\xi^2)$, uniformly before time integration, by spatial contour shift and two integrations by parts. The same applies to smooth amplitudes
with such derivative bounds only to finite order if no Taylor
substitution is made.

\emph{Cutoff and response.}
For substitution replace $\chi$ temporarily by its Fourier
integral restricted to $|h|\le B$, with time translation $h/k$
and kernel $V\widehat\chi_0(Vh)e^{-\delta^2 h^2/2}/(2\pi)$, using a smooth truncation
one for $|h|\le B/2$. The discarded multiplier is rapidly small
in all Schwartz seminorms. Its use on the observation side
costs a rapidly small error by the uncut operator bounds.
In substitutions of the retained integral the extra exponential
cost is at most $e^{C\delta B}$. In particular for
$(1-\chi)G_z,(1-\chi)G_v$ the resulting gliding Taylor
majorants are $O(L^{-10})$ for large $C_0$.
To see this without assuming an analytic cutoff, Taylor expand
the truncated multiplier to fixed order, say 30, in $v-w$.
The remainder costs $O(\delta^{30})$ by the Fourier moments.
Each retained coefficient times the Taylor coefficients of $G$
has Fourier $L^1$ bound $O(L^{-11})$ times their geometric
bounds by Gaussian decay outside $V$ and two velocity derivatives.
The discarded Fourier tail can be restored even in the chord
majorant since $e^{C\delta |h|-\delta^2h^2/2}$ is bounded and
the remaining Fourier kernel has rapidly small tail. The smoothed
cutoff and its fixed derivatives agree with the constant one
to exponential accuracy on $|v|<V/2$, sufficient for the same
Gaussian estimate.

For $Rd$, an insertion at $s\le t$ contributes the chord integral
with amplitude, up to sign,
\[
 (X_{s,z}G_v-X_{s,v}G_z)d_\ell(s)/(i\ell).
\]
This is differentiation in physical velocity at $s$ by area
preservation. Its majorant apart from $d_\ell/(i\ell)$ is
$O(1+\delta L)$. The chord bound proves the first estimate.
In a convolution of the observation, replacing
$X_{t+h/k}$ by $X_t+(h/k)v$ costs $O(\delta |h|)$ in the
exponential majorant by the velocity bound, including extension
beyond the endpoint. Thus this commutation costs
$O(\delta/V)$ times the uncut bound. The remaining high frequency
part uses the preceding Gaussian tail estimate.

For the moving boundary there is an extra integral where $s$
lies between $t$ and $t+h/k$. At fixed $s$ work in physical
coordinates there and integrate the velocity derivative by parts.
The factor is bounded by $C|h|$ since
$|\partial_{\dot X_s}X_{t+h/k}|\le C|h/k|$ on this short segment.
After removal of the free phase the spatial coefficient costs
$C|h|e^{-3|k-\ell|}$: the displacement times $|k|$ is
$O(\delta |h|)$ in a fixed spatial strip, and the physical
distribution has uniformly integrable bounds there. The latter
follows by backward evolution to $\tau$ with velocity shift
$O(\theta/L)$ for late times, or directly from the early gliding
bounds for early times. The same estimates hold on the short
extension. Integration in $|k|dt$ costs another $|h|$.
This gives $O(V^{-2})$ and proves \eqref{eq:reflected-R}.

\emph{Enforcing the mean.}
For $s\le4B$ use the uncut input
$(i\ell)^{-1}\partial_{x_0}e^{i\ell X_s}$ at fixed initial
velocity. Its amplitude differs from one by $O(\delta B)$
in chord majorants by the early variational equation.
For $s>4B$ use
\[
 e^{i\ell X_s(z,v)}+M_z(z,v)e^{i\ell X_s(M(z,v),v)} .
\]
For $H$ multiply the late pair by $\chi(v)$ and for $H_\psi$
by $\psi(v)\chi(v)$. Since $W(M(z,v),v)=W(z,v)$, changing $z$
to $M(z,v)$ cancels the two terms against every test of $W$:
the signed derivative $M_z$ is negative. For the early input use
\[
 (i\ell)^{-1}\partial_{x_0}\!\left[m(v)e^{i\ell X_s}\right],
 \qquad m=\chi\ \text{or}\ \psi\chi ,
\]
at fixed initial velocity. Its mean vanishes by periodicity.
Volume preservation gives the mean assertion for the late pair
in initial coordinates, pointwise by continuity of the spatial
average and absolute summability of the input weights.
For $m=\chi$ the extra amplitude
$\chi'(\partial_{x_0}v)/(i\ell)$ costs $O(\delta/V)$.

We record details for the reflected integral. In gliding
coordinates expand $Y_s,Y_t$ directly around free motion.
Each force phase has the form $j(z+uv)$ or $j(M+uv)$.
The sum of absolute coefficients weighted by $e^{a\sum|j|}$
in the two exterior exponentials is at most
$\exp(C_a(\theta+\delta B)(|k|+|\ell|))$, with the constant
term removed by subtracting one for nonempty lists.
Put $D_*=|k|+|\ell|$, $J_*=\sum |j|$. For fixed force
labels the spatial frequency still needed from the reflection
coefficients is $k+\ell$ up to an integer of modulus at most
$J_*$. The coefficients are products of $M_z$ and
$e^{im(\phi+b)}$, $|m|\le|\ell|+J_*$. At spatial radius $a$
their unweighted velocity Fourier variation is bounded by
\[
 C(1+|m|)^2 e^{C_a\delta |m|},
\]
since $e^{im\phi}$ minus its limiting constant has $H^1$
norm $O(1+|m|)$ on the line, by telescoping and differentiation.
With the exponential velocity weight the bound is instead
$C e^{C'|m|+C_a\delta |m|}$ by the algebra estimate above.
In either case integration in $|k|dt$ uses the delta with
slope $-k$, now at $\ell s-kt+\sum j u+\xi=0$.

If $J_*\ge D_*/20$ or $|k+\ell|\ge D_*/4$, the first
bound and the spare spatial radii pay the weight ratio and
all polynomials, choosing the fixed radii large and then
$\kappa,\theta$ small. Nonempty force lists gain
$O(\theta+\kappa)$ by subtracting the constant in the
exterior exponentials. For empty lists with large mismatch
the spatial coefficient vanishes at $b=0$, giving $O(\delta)$
by subtraction. Otherwise the signs are opposite and the
sizes comparable. Since $s>4B$, $t\ge-B$ and the integration
times are at most $\max(s,t,\tau)$, one has
\[
 |\ell s-kt+\sum j u|\ge c_2 (|\ell|s+|k|\max(t,0))
 \ge c_3 B D_* .
\]
The second bound now gains $e^{-c c_3 B D_*}$ on the required
tail, paying even the exponential exterior factors. These
estimates sum in the output for each input. They give
$O(\theta+\kappa)+o(1)$ for the reflected operator.

For the short displacement error with $|h|\le B$, the inserted
exponential minus one has majorant $O(\delta |h|)$ with the
same spatial weights, by the velocity displacement estimate.
The additional frequency $h$ and force times up to
$\max(t,\tau)+B$ preserve small-list separation (decrease
$1/20$ if needed, using $|\ell|s\ge4B|\ell|$ and $t\ge-B$).
This gives $O(\delta/V)$ after convolution. For the discarded
Fourier tail of the input cutoff, where $|h|>B/2$, split the
small-list case at $|h|=c_3 B D_*/2$. Below this threshold use
the same exponential velocity estimate with half the gain.
Above it use the first bound and retain
$e^{-c_4\delta^2 B^2 D_*^2}=e^{-c_4\kappa^2 D_*^2}$ from the
Gaussian smoothing. This pays for every exponential in $D_*$
with a fixed constant. In all cases the remaining cutoff kernel
tail costs arbitrarily high inverse powers of $L$.
Consequently the observation on $I$ with multiplier $m=1$
is identity plus an operator of norm below $1/2$. Invert this
operator by a Neumann series to obtain $p$ from $f$.
Keep this same $p$ for both lifts. With $m=\chi$ the short
displacement and derivative estimates give
$|AHf-Cf|_{r,J}\le C(\delta/V)|p|_{r,I}$, proving
\eqref{eq:reflected-H}. Finally, on $|v|>2V+1$ the Gaussian
convolution samples a tail at distance at least one from the
support of $\chi_0(\cdot/V)$. Hence $\chi$ and $\chi'$ there
have $L^1$ norms $O(e^{-cL})$ since $\delta^{-2}=L$.
Using the bounded amplitudes, $|e^{i\ell X_s}|=1$ on real
labels and the product rule for $(\psi-1)\chi$ gives
\eqref{eq:reflected-compact-tail} after summation.
\end{proof}
\end{lemma}

\subsection{Increasing the order while preserving positivity}
The reflected pair preserves the marginal. Positivity requires a cutoff
in the gliding velocity $v=\dot X_\tau$. At each degree we restrict
the input frequencies before cutting off the lift. Early inputs
are differentiated after including the cutoff. Reflection leaves
$v$ unchanged for the late inputs. The bounded early velocity shift
then controls the support in initial velocity. The frequency bounds
below include the effect of the cut inputs at subsequent degrees.
\begin{lemma}[Spatial bandwidth of successive corrections]
\label{lem:maxwellian-correction-bands}
Use ${E^{\rm pr}},I,J,G,X_t$ and the elementary inputs of
Lemma \ref{lem:maxwellian-reflected-chord}, including the exact
mean cutoff. Choose that last cutoff of Gevrey order two, by
rescaling a fixed cutoff in $v/V$ equal to one through $5/2$
and zero from $3$ onwards, and take $\theta$ sufficiently small.
Write
\[
 N=\lfloor\sqrt{L/\log L}\rfloor,\qquad K_i=L^{50}i^4 .
\]
Consider the nonconstant density on $J$ for transport by ${E^{\rm pr}}$
plus variable forces, with initial data $G$ in the fixed gliding
coordinates plus variable elementary inputs. In each multilinear
Taylor term of order $m\ge2$ take one Fourier mode per force
insertion, at most one elementary input, and assign positive
integer degrees $i_a$ to these factors, $\sum i_a=n\le N$.
Require their spatial labels $j_a$ to obey $|j_a|\le K_{i_a}$.
Use ordered integration of the force times, with elementary
input time in $I$. Before time integration and after removing
the scalar input coefficients, the absolute value at output $k$
is bounded by
\[
 L^{C m}\quad (1\le |k|\le L^{60}),\qquad
 e^{-L}\quad(K_n-L< |k|\le L^{60})
\]
for some fixed $C$, uniformly in the degrees. Forces here have
unit Fourier coefficient and the elementary inputs have the
amplitudes of that lemma without their scalar weights.
\begin{proof}
Use the fixed canonical coordinates $(z,v)$ transported by the
unperturbed flow. An insertion at $s$ acts on an observable by
a first order operator with coefficients
$e^{ijX_s}$ times signed first derivatives of $X_s$, by
conjugating physical velocity differentiation by an area-preserving
map. Duhamel iteration on $e^{-ikX_t}$ therefore leaves phase
\[
 \Phi=-k X_t+\sum_a j_a P_a,\qquad
 P_a=X_{s_a}\quad\hbox{or}\quad X_{s_a}(M(z,v),v).
\]
Only the elementary input can be reflected and only that input
can have time outside $[0,t]$. Multiply the differentiated
observable by the elementary amplitude or $G$ and integrate
in $z,v$. All phases are real and analytic in a complex
neighborhood of size $c/L$ on the support, and bounded there
after subtraction of their real affine parts locally, with
first derivatives $O(L)$ for each $P_a,X_t$. The amplitude,
apart from the final Gevrey cutoff and its first derivative,
has analytic bound $L^{C m}$ on a neighborhood of half that
size. Indeed after removing each phase a derivative costs
$O(mL)$ by dividing the strip among the insertions, or
$O(mL^{61})$ on accumulated phases. The Gaussian convolution
and its derivative cost at most $CL$ there. For $G$ retain
integrable Gaussian decay. This proves the first bound.

We show that for the second range
\begin{equation}\label{eq:band-gradient}
 |\nabla_{z,v}\Phi|\ge c |k|/n .
\end{equation}
By conjugation let $k>0$. Put $i=\max i_a$, $j$ its label,
$S=L^{50}(n-i)^4$ an upper bound on all remaining absolute
labels summed. If $i\le 0.98n$ then
$\sum|j_a|\le L^{50}i^3 n\le 0.98^3 K_n$,
and spatial differentiation suffices since
$X_{r,z}=1+O(\theta+\kappa)+o(1)$ and $M_z=-1+o(1)$.
Otherwise $S/k\le 2(1-i/n)^4$ and
$k-|j|\ge c k(n-i)/n$. We may assume $|j|\ge0.9k$
and that its spatial sign agrees with the observation, by
the same test. A dominant reflected input thus has $j<0$
and $s>4B$. Its velocity derivative
$X_{s,v}(M,v)+X_{s,z}(M,v)M_v$ is at least $s/2$.
Since $X_{t,v}=t+O(\theta t+\delta(1+t))$ and the remaining
times are in $[0,t]$, the velocity derivative of the phase
has size at least $c k(s+t)$.

For a dominant direct input at $s$, use
$D=\partial_z+q\partial_v$ at the point in question with
\[
 q=-\frac{X_{s,z}-X_{t,z}}{X_{s,v}-X_{t,v}}
\]
and $q=0$ at equality. Then $DX_s=DX_t$. The denominator has
modulus at least $|t-s|/2$ since $\partial_rX_{r,v}=1+
O(\delta+\theta)$ by the variational equation. Also
$|\partial_r X_{r,z}|\le C\theta/L$ after $\tau$, and
$\le C\delta e^{-c r}$ on $[0,\tau]$ by integration backwards
from $\tau$, with bound $C\delta$ at negative times.
Thus for $s\ge0$
\[
 |q|\le C\delta/(1+\max(s,t))+C\theta/L
\]
by averaging the exponential on the interval. For negative
$s$ one still has $|q|(1+t)\le C(\delta(1+B)+\theta)$.
Consequently $DX_t\ge 3/4$, and all other force insertions have
$|DX_{s_a}|\le2$. If the elementary input is among those
remaining, $s\in[0,t]$, and we may suppose
$|\Phi_v|\le k/n$. Thus its signed contribution $j_a P_{a,v}$
has modulus at most $C k(1+t)$ by the other terms, and also
at most $CL|j_a|$. Using the former for the early part of
the bound on $q$ and the latter for the late part gives
\[
 |j_a DP_a|\le C|j_a|+C\delta k .
\]
Here the coefficient of $|j_a|$ can be taken below four by
smallness of $\theta$. The remaining terms therefore cannot
cancel $(j-k)DX_t$, since $\delta n=o(1)$ and
$4S\ll k(n-i)/n$. This proves \eqref{eq:band-gradient}.

For quantitative integration by parts, divide $\Phi$ by $k$.
The normalized gradient is bounded by $CL$ and its first
derivatives by $CL^2$ on smaller strips. The vector
$\nabla(\Phi/k)/(\nabla(\Phi/k)\cdot\nabla(\Phi/k))$
is analytic of size at most $CL^3$ on complex balls of radius
$L^{-7}$ about real support points by \eqref{eq:band-gradient}.
Apply its divergence adjoint $p=\lfloor L\rfloor$ times, paying
$k^{-p}$. Each analytic differentiation costs at most $CL^8$
by strip subdivision. Keep the Gevrey factor outside these
analytic differentiations, branching by the product rule when
a derivative hits it. Its derivatives through $p+1$ cost
$C^{p+2}((p+1)!)^2$ by the cutoff choice (one may form the
transition by integrating a normalized product of
$e^{-1/x}$ and $e^{-1/(1-x)}$ on $(0,1)$, using Cauchy on
discs of radius a small multiple of distance to the endpoints).
This gives a bound $L^{Cm}(L^{18}/k)^p$ after integration,
absorbing the support length or Gaussian integral. Periodicity
and velocity decay remove boundary terms. This is below $e^{-L}$.
\end{proof}
\end{lemma}

The order of the expansion now grows with $L$. For a defect
$O(L^{-D_0})$ the linear solve costs at most $L^2$, and a term
with $j$ insertions costs at most $L^{Cj}$ times the product of
the input norms, with $C$ independent of $D_0$. In a degree-$r$
tree there are $r$ leaves and at most $2r-2$ edges, since all
internal vertices have at least two children. The number of
ordered trees is at most exponential in $r$ (encode a depth-first
walk by its up and down steps). Taking $D_0$ large thus leaves
arbitrary fixed inverse powers of $L$ per degree. At order
$\lfloor\sqrt{L/\log L}\rfloor$ this is the required exponential
scale. The analytic remainder and discarded spatial frequencies
are controlled separately in the proof of
\eqref{eq:positive-preparation}. The resulting integrated defect is
$\exp(-c\sqrt{L\log L})$ or smaller.
\begin{proposition}[Exponentially accurate positive preparation with exact Maxwellian mean]
\label{prop:maxwellian-positive-preparation}
For every fixed integer $a\ge 100$, take the prescribed total
force ${E^{\rm pr}}$ from Proposition \ref{prop:maxwellian-algebraic-revival}
at sufficiently high fixed order, with the strip widths and
smallness in Lemma \ref{lem:maxwellian-reflected-chord}.
Write $\delta=L^{-1/2}$, $T=2L-3L^{1/10}$,
$\mu=\pi^{-1/2}e^{-v^2}$ and $F_0=\mu(1+2\delta\cos x)$.
There are real smooth data $F_0+h>0$ on the normalized $2\pi$
circle times the line with $\langle h\rangle_x=0$ at every
velocity, and a real spatially smooth mean-zero force perturbation
$u$ on $[0,T]$ such that
\[
 \|\langle v\rangle^4h\|_{C^a}+\int_0^T\|u(t)\|_{C^a}\,dt
 \le L^{-a}.
\]
If $G'$ is the transport of these data by ${E^{\rm pr}}+u$ and
$\mathcal E$ takes the mean-zero Poisson primitive of the density,
then for some fixed $c>0$
\begin{equation}\label{eq:positive-preparation}
 \int_0^T\sum_{k\ne0}|({E^{\rm pr}}+u-\mathcal E G')_k|\,dt
 \le \exp(-c\sqrt{L\log L}).
\end{equation}
Constants and large-$L$ thresholds may depend on $a$.
\begin{proof}
Use the operators and norms of Lemma \ref{lem:maxwellian-reflected-chord}.
First solve the linear equation on $J$
\[
 d=y+Rd-AHf,\qquad f=\widetilde y+Rd\quad\hbox{on } I
\]
where tilde denotes zero extension, and restriction is implicit
in the first equality. The map on $d$ has linear part
$DR+(C-AH)R$ of norm $o(1)$ and constant part bounded by
$C_2|y|_r$. Thus $|d|_r+|p|_r\le C_3\delta^{-1}|y|_r$
at both $r=0,1$, with $p$ the input coefficients for $Hf$.
The solutions agree by uniqueness. Here $d$ is a density and
the actual force correction has modes $d_j/(ij)$.
The initial correction is $-Hf$ pulled back to initial coordinates.
If $y$ is supported on $|k|\le K_i-L$, with $K_i$ from
Lemma \ref{lem:maxwellian-correction-bands}, discard $|j|>K_i$
in both $d,p$ at cost $C_3\delta^{-1}e^{-L}|y|_0$ in their
unweighted norms. The resulting linear residual in integrated
absolute field sum is $O(e^{-c_1 L})|y|_0$ by the operator
bounds (the elementary observation before inversion has the
same bounded norm by the lift proof). Impose the final Gevrey
cutoff there, including inside the early derivative. Its error
in this field norm has the same estimate: the omitted amplitudes
have integrable Gaussian envelopes of size $O(e^{-c_1 L})$,
preserved up to bounded velocity shifts, and Cauchy--Schwarz
with $\sum k^{-2}$ bounds the absolute field sum by the density
$L^2$ norm. All further nonlinear terms use the cut inputs.

Use a formal scalar $w$ multiplying the original density defect
$y_1=\int G_{\rm phys}\,dv-1-\partial_x {E^{\rm pr}}$ on $J$, where
$G_{\rm phys}$ denotes the uncorrected transport.
This bookkeeping does not multiply any variations.
For every required fixed $D_0$ we may arrange $|y_1|_1\le L^{-D_0}$.
Indeed the algebraic estimate controls each mode after Poisson
division. At a fixed larger radius the density is uniformly
bounded by the spatial strip argument for the physical distribution
in the reflected chord proof, taking the original strips sufficiently
wide. Split at a sufficiently large multiple of $\log L$ and
then choose the algebraic accuracy. The revival constant may
depend on this choice.

Construct coefficients through $N=\lfloor\sqrt{L/\log L}\rfloor$.
At degree $i$ apply the preceding linear solution to the portion
of $y_i$ on $|k|\le K_i-L$. For $i\ge2$, $y_i$ is the sum of
nonlinear density terms of total degree $i$ in earlier coefficients,
keeping only $|k|\le L^{60}$. Use the resulting polynomial
perturbations $u(w),h(w)$ of force and data. If $b_i$ is the sum
of the unweighted norms of $p_i,d_i$ after truncation, the
bandwidth lemma and ordered integration give, for a fixed $C_4$,
\[
 b_1\le L^{2-D_0},\qquad
 b_i\le\sum_{m=2}^i L^{C_4m}
       \sum_{i_1+\cdots+i_m=i,\ i_j\ge1} b_{i_1}\cdots b_{i_m}.
\]
Indeed the time volume at observation, output weights and
number of output modes cost only fixed powers of $L$, and
the insertion integrals are bounded by products of the input
norms. Enlarge $C_4$ to include these costs and the linear solve.
No constant exponent here depends on $D_0$, since the bounds
on the background used by the bandwidth lemma require only
fixed strips and fixed integrated smallness for large $L$.
An ordered tree with $i$ leaves has at most $2i-2$ edges and
there are at most $C^i$ such trees by parenthesis encoding.
Thus $b_i\le L^{-D_1 i}$ for any preassigned $D_1$ by taking
$D_0$ sufficiently large. In particular all source norms are
bounded. By the second bound of the bandwidth lemma, omission
of $K_i-L<|k|\le L^{60}$ costs $O(e^{-L/2})$ in integrated
field sum per degree (for degree one use the radius bound).
The linear residuals through degree $N$ therefore sum to
$O(e^{-c_2L})$ at $w=1$.

We justify the finite Taylor calculation. For $|w|\le L$,
choosing $D_1$ sufficiently large, the integrated spatial
$C^a$ norm of $u(w)$ and weighted $C^a$ norm of $h(w)$ are
below $L^{-a-200}$. Indeed $K_N\le L^{52}$, all fixed derivatives
of the elementary inputs cost fixed powers of $L$ by their
analytic bounds and the cutoff construction, and the initial
gliding change has bounded fixed derivatives. The data corrections
vanish outside $|v_0|\le 3V+1$ in initial velocity, so increasing
$D_1$ also ensures $|h(1)|\le\mu/4$ there. Each coefficient
has the exact required mean. Force modes are integrable in time.
On the complex spatial strip of width $L^{-55}$ the same
smallness holds for the force by the band restriction.
For real initial points the perturbed position differs from
the reference position by $O(L^{-150})$ throughout the disk:
in the complex position integral equation use the bound on
${E^{\rm pr}}_x$ with kernel divided by $1+t$ and integrated coefficient
$(1+s)\|{E^{\rm pr}}_x(s)\|$ small, and continue inside the strip. This
also gives holomorphic dependence by Picard iteration.
For $|k|\le L^{60}$ the density integral against the position
exponential is thus bounded uniformly on the disk. Its Taylor
terms are the ordered ones by differentiating transport at
zero, or by successive variation of the observable. At $w=1$
the bookkeeping constant is correct, and the tail summed over
these modes and integrated in time costs $O(L^{62-N})$ by
Cauchy's estimate.

Finally for $|k|>L^{60}$ at $w=1$ use the gliding integral
and displace $z$ alone by $-i\,\mathrm{sign}(k)L^{-57}$.
For real $v$ the reference positions have $X_{t,z}$ within
$1/4$ of one in that strip and the preceding perturbation
bound still holds there (the reference imaginary positions
stay within $2L^{-57}$). Thus the observation gains
$e^{-|k|L^{-57}/2}$. The input integral remains bounded:
all elementary spatial phases have imaginary part $O(L^{-57})$
by the same strip estimates and the reflection bounds, and
their labels are at most $L^{52}$. The final cutoff only depends
on real gliding velocity. The force tail itself is exponentially
small by the reference spatial radius and the finite band.
Combining the bounds proves \eqref{eq:positive-preparation}.
\end{proof}
\end{proposition}

\subsection{Removal of the applied force}
The screened comparison in
Lemma~\ref{lem:maxwellian-chord-stability} uses $e^{-A\delta t}$
with fixed large $A$. To see the exponent, separate the homogeneous
response at the insertion velocity from the $O(\delta)$ perturbation.
In the latter term integrate the derivative onto the observation
phase. Poisson division cancels its spatial frequency, and the
position variation supplies $t-s$. The chord integral is then
bounded at cost $C\delta\sup_{r\ge0}r e^{-A\delta r}\le C/A$.
The homogeneous term retains its causal resolvent. The error from
its chord Jacobian costs $O(\delta+1/(LA\delta))$. Thus one can
absorb both errors, first fixing $A$ and then increasing $L$.
Removing the weight costs at most
$\exp(2A\sqrt L)$, leaving an error smaller than any inverse power.

\begin{lemma}[Screened comparison at the inverse amplitude rate]
\label{lem:maxwellian-chord-stability}
Use ${E^{\rm pr}},T,L,\delta,G$ of Lemma \ref{lem:maxwellian-reflected-chord}.
Let ${E^{\rm pr}}'={E^{\rm pr}}+u$ be real of zero mean and $G'$ the transport by ${E^{\rm pr}}'$
of smooth positive probability data differing from
$\mu(1+2\delta\cos x)$, $\mu=\pi^{-1/2}e^{-v^2}$, by at most
$L^{-100}$ in $\|\langle v\rangle^4\cdot\|_{C^2}$.
Assume $\int_0^T\|u\|_{C^2}\le L^{-100}$.
Write $\mathcal E$ for the mean-zero Poisson primitive of
the velocity integral with constant mode removed. If
\[
 \int_0^T\sum_{k\ne0}|({E^{\rm pr}}'-\mathcal E G')_k|\,dt
 \le e^{-b_L\sqrt L},\qquad b_L\to\infty ,
\]
then the classical repulsive solution $F$ with these same data
and field $E=\mathcal E F$ satisfies
\[
 \int_0^T\|E-{E^{\rm pr}}'\|_\infty\,dt+
 \sup_{[0,T]}(\|F-G'\|_1+\|E-\mathcal E G'\|_\infty)
 \le e^{-b_L\sqrt L/2}.
\]
It suffices for the force perturbation to be integrable in time.
\begin{proof}
For field modes use the norm
$\sum_{k\ne0}\int_0^T e^{-\alpha t}|d_k(t)|dt$ with
$\alpha=A\delta$, $A$ a large fixed constant. First linearize
transport at ${E^{\rm pr}}$ with the original data. We claim the map from a
force to the induced field is the diagonal causal convolution with
$-r e^{-k^2r^2/4}$ plus an operator of norm
$C/A+o(1)$. Its diagonal Volterra inverse (identity minus
convolution inverted) is bounded independently of $A,L$ by
Proposition \ref{prop:maxwellian-prepared-pump}, since the
finitely many low resolvents are integrable and the others
are bounded by the geometric series.

At insertion time $s$ split the physical distribution as
$\mu(V_s)+(G(z,v)-\mu(V_s))$, $V_s=\dot X_s$.
For the second part integrate the velocity derivative by parts
in physical coordinates at $s$. The factor $ik$ cancels Poisson
division and leaves, up to sign, $\partial_{V_s}X_t$ at fixed
$X_s$. Divided by $t-s$ this has bounded chord majorant in the
proof of Lemma \ref{lem:maxwellian-reflected-chord}: iterate
the forward variational equation with kernel
$(t-u)(u-s)/(t-s)\le\min(u-s,t-u)$, and use the same bound
on subintervals. The distribution difference has majorant
$C\delta$ since $V_s-v$ has that bound and $G-\mu$ has the
Gaussian strip bound there. For $0\le s\le t$ all early
Green factors cost at most $u$ on the chord. Thus the output
integration of that lemma, using
$(t-s)e^{-\alpha(t-s)}\le1/\alpha$, gives $C\delta/\alpha$.

For $\mu'(V_s)$ keep the Poisson divisor and replace $V_s$
by the chord velocity, at cost $O(\delta)$ by the same calculus.
The constant Jacobian gives the stated convolution by Fourier
transformation. The Jacobian correction costs
$C(\delta+\theta(t-s)/L)$ by retaining the chord length for
late Green factors in its series. Thus the weighted error costs
$O(\delta+1/(L\alpha))$. These integrations use only $dt$
instead of $|k|dt$ and the input is the force itself.
This proves the claim also on every shorter interval.

Here are details allowing small nonanalytic perturbations of
the paths. Uniformly on subintervals the ${E^{\rm pr}}$ flow and inverse
have first derivative bounded by $CL$ and second by $CL^4$.
For forward positions use the variational equation divided by
$1+t-s$ with small integrated kernel $(1+u)\|{E^{\rm pr}}_x(u)\|$.
For the inverse use determinant one for the first derivative,
and for either direction integrate the second variation by
the first propagator against ${E^{\rm pr}}_{xx}$ times two first variations.
These estimates hold for ${E^{\rm pr}}'$ as well. Comparing flows by
variation of constants, their positions differ by at most
$CL^{-99}$ and first derivatives by $CL^{-94}$ (differentiate
the integral of the unperturbed propagator applied to $u$).
The same bounds hold backwards. Velocity displacements are
bounded. Thus the physical distributions and first derivatives
differ by $O(L^{-90})\langle v\rangle^{-4}$ and the first two
derivatives individually are $O(L^5)\langle v\rangle^{-4}$,
with the weight here stated in physical velocity.

For an insertion $d(s)$ the induced field coefficient is an
integral against $e^{-ikX_t}/(ik)$ of $-d(s)\partial_v G_s$
in physical coordinates at $s$, and likewise for ${E^{\rm pr}}'$.
Up to $|k|\le L^{24}$ the preceding differences cost
$O(L^{-80})\|d(s)\|_\infty$ per mode. Above this threshold
Cauchy--Schwarz and Parseval cost
$CL^{-12}L^5\|d(s)\|_\infty$ in the sum: the transported
source has density bounded by its integrable velocity envelope.
Even integrating over $T$ gives $o(1)$ in operator norm.

Finally put $d=E-{E^{\rm pr}}'$. Bootstrap its unweighted integrated
absolute Fourier sum below $L^{-100}$. The field difference
from $\mathcal E G'$ is pointwise small by comparing the
true trajectories with the ${E^{\rm pr}}'$ flow, using $d$ as the applied
error along actual paths. This gives phase displacement
$O(L^{-99})$ both ways and pointwise distribution difference
$O(L^{-98})\langle v\rangle^{-4}$. In particular
$\|\partial_x(E-\mathcal E G')\|_\infty=O(L^{-98})$.
For control of first derivatives one also needs the derivative
of the prescribed defect. Its time integral is $o(L^{-80})$:
the spatial second derivative of ${E^{\rm pr}}'-\mathcal E G'$ has
integral $O(L^7)$ by the bounds above, so apply the elementary
supremum interpolation inequality and Cauchy--Schwarz in time.
Consequently $\int\|d_x\|_\infty=o(L^{-80})$.
The differentiated flow comparison now gives
$|\partial_v(F-G')|\le L^{-65}\langle v\rangle^{-4}$.
Transport the difference by ${E^{\rm pr}}'$ with source $-d\partial_v F$.
Replacing $F$ there by $G'$ costs $o(1)$ in the weighted
operator estimate, by the same Parseval bound over all modes.
Absorbing after the diagonal inverse gives weighted norm
$O(e^{-b_L\sqrt L})$. Removing the weight costs at most
$e^{2A\sqrt L}$, closing the bootstrap by continuity.
The position comparison with this improved error gives the
conclusion. Classical continuation on finite intervals follows
from bounded acceleration by mass and the velocity envelope.
\end{proof}
\end{lemma}

It remains to pass the free trace to the true solution and
use the short restart. The linear comparison has to be recomputed
from the corrected initial data, even though the correction was
chosen by a nonlinear procedure.
\begin{theorem}[Unforced programmed revival at a fixed Maxwellian average]
\label{thm:maxwellian-unforced-revival}
On $\mathbb T=\mathbb R/(2\pi\mathbb Z)$ with normalized spatial
measure and velocity line let $\mu=\pi^{-1/2}e^{-v^2}$.
For every integer $\sigma\ge5$ there exist $c,C,c_\sigma>0$
such that for every sufficiently small $\varepsilon>0$ there
are smooth strictly positive data $F_{\rm in}$ satisfying
\[
 \langle F_{\rm in}\rangle_x=\mu,\qquad
 \|\langle v\rangle^2(F_{\rm in}-\mu)\|_{H^\sigma}\le\varepsilon .
\]
Set $\delta=c_\sigma\varepsilon$, $L=\delta^{-2}$,
$\tau=L^{1/10}$, $T=2L-3\tau$. The classical solution of
\[
 F_t+vF_x+EF_v=0,\qquad E_x=\int F\,dv-1,\qquad
 \langle E\rangle_x=0
\]
exists through $2L$ and has
\begin{align}
 |E_1(0)|&=\delta+o(\delta),&
 \int_0^\tau\|E(t)\|_\infty\,dt&\le C\delta,\\
 \sup_{\tau\le t\le T}\|E(t)\|_\infty+
 \int_\tau^T\|E(t)\|_\infty\,dt&\le C\delta^2,&
 \sup_{T\le t\le2L}|E_1(t)|&\ge c\varepsilon .
\end{align}
The field linearized at $\mu$ from the same perturbation is
$o(\varepsilon)$ in spatial supremum uniformly on $[T,2L]$.
Here $E_1$ is the coefficient of $e^{ix}$. In particular a
revival time is comparable to $\varepsilon^{-2}$.
\begin{proof}
Choose $a\ge 100+\sigma$ in Proposition
\ref{prop:maxwellian-positive-preparation} and take its corrected
data, with $c_\sigma$ small enough to leave half the norm budget
for the correction. The weighted $C^a$ estimate implies the
required weighted Sobolev bound by integration. For the linear
problem the cosine datum gives exponential decay by Proposition
\ref{prop:maxwellian-algebraic-revival}. The correction has
summed free density supremum $O(L^{-a})$ by two spatial
derivatives and the velocity weight. The integrable resolvents
of Proposition \ref{prop:maxwellian-prepared-pump}, uniformly
bounded by the geometric series at large modes, preserve this
bound. The initial field estimate follows directly by Poisson.

Use only the self-consistent solution from these data.
Lemma \ref{lem:maxwellian-chord-stability} applies by
\eqref{eq:positive-preparation} with $b_L=c\sqrt{\log L}$.
Through $T$ the solution is therefore exponentially close
in $L^1$ to the corrected prescribed transport. That transport
differs from the original prescribed transport of Proposition
\ref{prop:maxwellian-algebraic-revival} by $O(L^{-80})$ in
$L^1$ uniformly through $T$, by the flow bounds in the
comparison proof. The bounded Poisson primitive transfers these
estimates to field supremum. The early field integral follows
from the early strip estimate in Lemma
\ref{lem:maxwellian-reflected-chord}, and the intervening
bounds follow from the prescribed construction.

At $T$ the actual distribution is thus $O(\delta)$ from $\mu$
in $L^1$. The free trace \eqref{eq:algebraic-revival-free-trace}
of Proposition~\ref{prop:maxwellian-algebraic-revival} transfers
to these data with $O(L^{-80})$ error since the test has modulus one.

The initial relative entropy and field energy of
Proposition~\ref{prop:maxwellian-field-energy} are $O(\delta^2)$.
Indeed the cosine datum $b=\mu(1+2\delta\cos x)$ has this bound
by Taylor expansion and the field estimate above. For
$\Phi(z)=z\log(z/\mu)-z+\mu$, if $-b<h\le0$, convex interpolation
between $0$ and $b$ gives
$\Phi(b+h)-\Phi(b)\le |h|\mu/b\le2|h|$.
For $h>0$ integrate $\Phi'(z)=\log(z/\mu)\le C(1+v^2)$ up to
the uniformly bounded $b+h$. Thus the entropy increase is at most
$C\iint\langle v\rangle^2|h|\,dx\,dv=O(L^{-a})$ by the
weight-four correction bound.
Conservation and Pinsker give $\|E\|_\infty=O(\delta)$
through $2L$, with classical continuation by the bounded
acceleration and velocity envelope. Apply
\eqref{eq:restart-free-trace} of Lemma~\ref{lem:echo-short-restart}
with $B=\mu$, $W=3\tau$. As $\delta W^4=o(1)$, the free trace
has modulus at most $3\sup_{[T,2L]}|E_1|+o(\delta)$.
The positive real part of its leading pairing proves the assertion.
\end{proof}
\end{theorem}

\begin{proof}[Conclusion of Theorem~\ref{A} for $M_{1/2}$]
With $\delta=c_m\varepsilon$ as before,
Theorem~\ref{thm:maxwellian-unforced-revival} supplies positive data
with the exact marginal. Use $[\tau,T]$ for the quiet interval.
Its length is $2L-4L^{1/10}$, and both bounds there are
$O(L^{-1})$. On $[T,2L]$ the linear transient from the cosine and
the response to the initial correction are together $o(\varepsilon)$.
The free trace bounds the maximum of the nonlinear mode from below
by a fixed multiple of $\delta$, since
$1+\int_0^\infty u\widehat M_{1/2}(u)\,du=3$ and the restart
error is $o(\delta)$. Take a maximizer on this interval.
\end{proof}
\section{Echo-driven rearrangement of the velocity distribution}\label{sec:mean}
We now measure the distribution itself. The large factor we need
is $\varepsilon L$, so a finite sequence of resonances suffices
once $L=\varepsilon^{-b}$ with $b>1$ fixed. The final field may be
much smaller than in Theorem~\ref{A}. What matters is its signed
integral against a rapidly varying filament.
\subsection{The final impulse}
Put $\beta=c_0\varepsilon$, $B=\beta L$ and choose a fixed integer
$r\ge3$ with $(b-1)(r-1)>b(m-1)+1$.
For $H=L+D$, start a seed at spatial frequency $r$ with velocity modulation
$e^{iLv}$ and amplitude $\theta/(H(KB)^{r-1})$, $K$ large and
$\theta$ small. Even after $m$ derivatives the cost is
$O(\varepsilon^{(b-1)(r-1)-b(m-1)})=o(\varepsilon)$.
The large factor $B$ is recovered at each successive interaction
with the negative first mode of the background perturbation.
For example in the Gaussian case use $u=kt-L$, $y=(k+1)s-L$.
After division by $B$ the transfer factor is
$-k(t-s)/(L(k+1)^2)$, tending to $-(k+1)^{-3}$. Thus the limiting
pulse at level $k$ is the causal screened response to
$-(k+1)^{-3}\widehat{\overline Q}*p_{k+1}$,
where $Q$ is the limiting pump coefficient. Its integral is nonzero
since $Q(0)$, the top integral and the zero-frequency screening
multipliers are nonzero. The finite chain approximation, including
the other pulses, follows from Proposition~\ref{prop:echo-ordered-density}
and Theorems~\ref{thm:echo-mean-rearrangement}
and \ref{thm:unit-maxwellian-rearrangement}. In the Gaussian case
\eqref{eq:compensated-entrance} places the seed in the transported
coordinates before this calculation.

\subsection{Summing the density before the final impulse}
Estimating the velocity derivatives of the whole distribution would
charge us for filaments which never contribute to a density. We
instead propagate each observation frequency backwards, keeping a
larger weight on high spatial modes early in the flight.
\begin{proposition}[Summing ordered transport directly on the density up to the last resonance]
\label{prop:echo-ordered-density}
Consider $F_t+vF_x+EF_v=0$, $E_x=\int F\,dv-1$, $\int E\,dx=0$
on the normalized $2\pi$ torus. Put $P=1/(\pi(1+v^2))$ and take
Schwartz $Q,S$ with $Q(0),S(0)>0$ and smooth compact Fourier
supports in $(-2,-1)$ and $(-1,1)$ respectively, using
$\widehat f(w)=\int f(v)e^{-iwv}\,dv$. Fix integer $n\ge3$ and
$D>0$. Set $H=L+D$, $0<\beta\le1$, $B=\beta L\to\infty$,
$\beta\to0$, $R=KB$. Use data
\begin{equation}\label{eq:ordered-echo-data}
 P+\beta(e^{ix}Q+e^{-ix}\overline Q)
 +a(e^{inx+iLv}S+e^{-inx-iLv}\overline S),\qquad
 a=\frac{\theta}{H R^{n-1}} .
\end{equation}
For sufficiently large fixed $K$ depending on $Q$, sufficiently
small $|\theta|$ depending on $K,Q,S,n,D$ and all sufficiently
large $L$ along this regime, the nonnegative classical solution
through $H$ has nonzero density modes $\rho$ satisfying
\begin{equation}\label{eq:ordered-echo-bound}
 \|\rho\|_X\le C|\theta|/H,\qquad
 \|\rho-\rho^{\rm lin}\|_X\le C\theta^2/H,\qquad
 \|g\|_X=\sum_{k\ne0}\int_0^H e^{|k|}R^{|k|(1-t/H)}|g_k(t)|\,dt .
\end{equation}
Here $\rho^{\rm lin}$ is the density linear in the seed including
$a$, linearized about the field-free streaming pump. Constants are
uniform in $L,\beta,\theta$.
\begin{proof}
For prescribed conjugate-symmetric $g\in X$ take $E_\ell=g_\ell/(i\ell)$.
Compute the density of transport by this prescribed field, without
expanding the input $g$. For initial modes $(b,h,f)$ equal to
$(0,0,P)$, $(1,0,Q)$, $(n,1,S)$ and the conjugate partners
$(-b,-h,\overline f)$, strip off the scalar amplitudes $1,\beta,a$.
At order $r$ integrate over $0<s_1<\cdots<s_r<t$ and sum over
$\ell_i\ne0$, $k=b+\sum_i\ell_i\ne0$. In $z=x-tv$ a field insertion
acts on mode $m$ by $-E_\ell(s)e^{i\ell sv}(\partial_v-ims)$.
The difference of velocity frequency and $ms_i$ is invariant under
the shift $(m,\eta)\mapsto(m+\ell_i,\eta+\ell_i s_i)$.
Working back from the density frequency $kt$, the derivative at
$s_i$ thus contributes $iU_i$, where we subtract
$(k-\sum_{j>i}\ell_j)s_i$ from $kt-\sum_{j>i}\ell_j s_j$.
Removing all modulations, including the initial velocity modulation, gives
the integrand
\begin{equation}\label{eq:ordered-echo-brackets}
 \widehat f(w)\prod_{i=1}^r\frac{-g_{\ell_i}(s_i)}{\ell_i}U_i,\quad
 w=kt-hL-\sum_i\ell_i s_i,\qquad
 U_i=k(t-s_i)-\sum_{j>i}\ell_j(s_j-s_i).
\end{equation}
We justify summation below. By reflection take $k>0$, put
$N=\sum_{\ell_i<0}|\ell_i|$, $J=\sum_{\ell_i<0}|\ell_i|(1-s_i/H)$.
The quotient of output weight by all input weights is exactly
\begin{equation}\label{eq:ordered-echo-ratio}
 e^{b-2N}R^{b-hL/H-w/H-2J}.
\end{equation}
For $b=-1$ the power of $R$ is at most $-1$ on the support.
For $b=1$ one has $w<0$ and
\[
 w\ge (1-N)t+\sum_{\ell_i<0}|\ell_i|s_i .
\]
This forces $N\ge1$ and $J\ge1-w/H$, again giving a power at
most $-1$. For either seed the factor involving $R$ is at most
$C R^{n-1}$ since $(1+D)\log R/H=o(1)$.
For $P$ it is at most $e^{|w|/4}$ for large $L$.

The backward expression for $U_i$ gives
$U_i\ge (b-N)(t-s_i)$ by bounding the positive later indices
by their total $k-b+N$. The forward expression
\[
 U_i=w+hL-bs_i-\sum_{j<i}\ell_j(s_i-s_j)
\]
bounds it above by $|w|+(1+n+N)H$. In particular absolute
brackets cost at most $|w|+(1+n+N)H$, independently of the large
positive labels. For $P$ the first bracket is just $w$.
For fixed inputs change $t$ to $w$ with Jacobian $1/k\le1$
and enlarge the integral after applying these bounds.
The factor $e^{-2N}$ and Fourier decay absorb all powers of
$1+n+N+|w|$ at a cost $C^{r+1}r!$, by $x^r\le r!e^x$
(using a fixed rescaling of $x$ and leaving integrable decay).
After these bounds, summing the input labels and integrating the
ordered times gives $\|g\|_X^r/r!$ by symmetry.
Thus with $z=H\|g\|_X$, each order $r\ge1$ costs in $X$ at most
\begin{equation}\label{eq:ordered-echo-series}
 \frac{C^{r+1}}H z^r
 \begin{cases}
  1 & (P),\\
  \beta H/R & (\text{pump}),\\
  |\theta| & (\text{seed}).
 \end{cases}
\end{equation}
For the pump the constant is independent of $n,S,D$ for $L>D$,
using $|b|=1$. The free seed costs $C|\theta|/H$ by the same
weight computation, and the free pump has zero density. Differences
on a ball obey the differentiated majorant with enlarged $C$,
by placing the difference in each insertion and using the common
absolute envelope of both inputs in the others.

For completeness, on $z$ sufficiently small the series is the
physical prescribed-field density. Multiply the field by a complex
parameter $\zeta$, $|\zeta|\le2$. The backward position based at
real $(x,v,t)$ solves
\[
 X_s=x-(t-s)v+\zeta\int_s^t(r-s)E(r,X_r)\,dr .
\]
On the ball of uniform distance $1/2$ from the free path this is
a contraction into itself since the integrals of the strip suprema
of $E,E_x$ are at most $C\|g\|_X$ on $|\operatorname{Im}x|\le1/2$.
The resulting initial velocity differs from $v$ by at most
$C\|g\|_X$. The transported data are holomorphic in $\zeta$ with
an integrable velocity majorant, by the rational poles of $P$ and
the compact Fourier supports (the modulation costs at most
$e^{CL\|g\|_X}$). Taylor coefficients follow by differentiating
transport at zero and iterating free transport, giving
\eqref{eq:ordered-echo-brackets}. This argument holds for
time-integrable fields by the integral equation, or by smooth
time approximation in $X$. Scalar Taylor convergence for each
mode and absolute convergence in $X$ identify the two densities.

The linear $P$ term is convolution by $-u e^{-|k|u}$ on $u>0$.
Moving it left gives inverse identity plus convolution by
$-e^{-|k|u}\sin u$, bounded by two in $X$ since the weight decreases.
The linear pump term after inversion costs at most $C_Q/K$ in
operator norm, so invert it too by a geometric series. The remaining
map on $H\|g\|_X\le C_0|\theta|$ has constant term
$\rho^{\rm lin}$, the dressed free seed, and remainder bounded in
scaled norm by $C(z^2+|\theta|z)$ with Lipschitz constant
$C(C_0+1)|\theta|$. Choose $C_0$ large then $|\theta|$ small.
Contraction gives \eqref{eq:ordered-echo-bound}. The transported
density is continuous in time with continuous spatial derivatives
by the characteristic formula and velocity domination (for each
fixed $H$), hence the fixed field has a continuous representative
and the flow gives a classical solution. Mass is preserved and
positivity follows from the bounded ratios of the envelopes to $P$
and small amplitudes.
\end{proof}
\end{proposition}

\subsection{The response about a streaming wave}
The homogeneous polarization acts on each mode separately. Linearizing
about the freely streaming perturbation adds a coupling of neighboring
modes. One-sided Fourier support determines which of these terms
can reach the observation line. In \eqref{response} the term with
$\ell=k-1$ contains $\widehat Q(kt-(k-1)s)$, which vanishes
for $k\ge2$ and $0\le s\le t$ because $Q$ has negative frequency
support. For $k=1$ that term is absent. This triangularity is
a property of the observed density. The transported distribution
away from $\xi=kt$ has no such restriction.
\begin{proposition}[Poisson equilibrium and the reaction Volterra operator]
\label{prop:poisson-reaction-volterra}
On $\mathbb T=\mathbb R/(2\pi\mathbb Z)$ with normalized spatial measure let
$P(v)=1/[\pi(1+v^2)]$. Fix repulsive coupling $\lambda>0$ and set
$E_k=-i\lambda\rho_k/k$ for $k\ne0$, $E_0=0$, where
$\rho=\int(F-P)\,dv$. Assume $F$ is a classical solution of
$\partial_tF+v\partial_xF+E\partial_vF=0$ on $[0,T]$, with sufficient
integrability and differentiability to justify the Fourier formulas below
(for example $F-P$ is continuous in time in $W^{3,1}(\mathbb T\times\mathbb R)$,
with integrable $v(F-P)$ and vanishing velocity boundary terms). Put
$f(t,z,v)=(F-P)(t,z+tv,v)$ and
\[
 \widehat h(k,\eta)=\int_{\mathbb T}\int_{\mathbb R}
 h(z,v)e^{-ikz-i\eta v}\,dv\,\frac{dz}{2\pi}.
\]
For $k\ne0$ one has $\rho_k(t)=\widehat f(t,k,kt)$ and
\begin{align}
 \rho_k(t)&=H_k(t)+(L_k*\rho_k)(t)+\mathcal N_k[\rho,f](t),
 \quad H_k(t)=\widehat f(0,k,kt),\label{eq:poisson-density-volterra}\\
 L_k(u)&=-\lambda u e^{-|k|u},\qquad u\geq0,\label{eq:poisson-linear-kernel}\\
 \mathcal N_k[\rho,f](t)&=-\lambda\sum_{\ell\ne0}\int_0^t
 \frac{k(t-s)}{\ell}\rho_\ell(s)\widehat f(s,k-\ell,kt-\ell s)\,ds.
 \label{eq:poisson-nonlinear-kernel}
\end{align}
Writing $\mathcal S=(I-L*)^{-1}$, its diagonal kernels are
\begin{equation}\label{eq:poisson-sine-resolvent}
 (\mathcal S H)_k=H_k+R_k*H_k,\qquad
 R_k(u)=-\sqrt\lambda e^{-|k|u}\sin(\sqrt\lambda u).
\end{equation}
On $\mathcal H_T=\ell^2(\mathbb Z\setminus\{0\};L^2(0,T))$,
\begin{equation}\label{eq:poisson-resolvent-bounds}
 \|\mathcal S\|\leq1+\sqrt\lambda,\qquad
 \|\mathcal S^{-1}\|\leq1+\lambda,
\end{equation}
uniformly in $T$. On a block $|k|\geq N$ these bounds improve respectively
to $1+\sqrt\lambda/N$ and $1+\lambda/N^2$.

To specify a reaction piece, fix a smooth $0\leq\chi\leq1$ on $[0,\infty)$,
equal to one on $[0,1/16]$ and zero on $[1/8,\infty)$. Set
$\langle a,b\rangle=(1+a^2+b^2)^{1/2}$ and
\begin{equation}\label{eq:reaction-cutoff}
 c_{k\ell}(t,s)=\chi\left(\frac{\langle k-\ell,kt-\ell s\rangle}
 {\langle\ell,\ell s\rangle}\right).
\end{equation}
The reaction term is \eqref{eq:poisson-nonlinear-kernel} with this factor
inserted; the complementary factor $1-c_{k\ell}$ gives an exact remainder.
Here high and low refer to phase-space frequencies of the transport profile,
not just spatial Fourier indices. This particular smooth cut is a convention,
not an assertion that the complement has already been estimated.
\begin{proof}
The profile equation is
$\partial_tf=-E(t,z+tv)[P'(v)+(\partial_v-t\partial_z)f]$.
Fourier transformation of the second product gives
$-\lambda\sum_{\ell\ne0}(\eta-kt)\rho_\ell(t)
\widehat f(t,k-\ell,\eta-\ell t)/\ell$.
Integrating at the fixed final frequency $\eta=kt$ gives
\eqref{eq:poisson-nonlinear-kernel}; the derivative at integration time $s$
contributes $k(t-s)$, not zero. The Fourier transform
$\widehat P(\eta)=e^{-|\eta|}$ yields \eqref{eq:poisson-linear-kernel}.
The Laplace transform of $L_k$ is $-\lambda/(z+|k|)^2$, so
\[
 \frac{\widetilde L_k}{1-\widetilde L_k}
 =-\frac{\lambda}{(z+|k|)^2+\lambda}
 =\widetilde R_k(z).
\]
The poles have real part $-|k|$. Alternatively $R_k$ solves
$R_k''+2|k|R_k'+(|k|^2+\lambda)R_k=0$ with
$R_k(0)=0$, $R_k'(0)=-\lambda$. Young's inequality, with
$\|R_k\|_1\leq\sqrt\lambda/|k|$ and
$\|L_k\|_1=\lambda/|k|^2$, proves \eqref{eq:poisson-resolvent-bounds}.

This is the explicit Poisson-profile calculation used in Bedrossian,
\emph{Nonlinear echoes and Landau damping with insufficient regularity},
\url{https://arxiv.org/abs/1605.06841}, Section 3, Lemma 3.1
with constants computed here for unit mass and coupling $\lambda$. The reaction extraction follows
the second-iterate model in its Section 2.
\end{proof}
\end{proposition}

\begin{proposition}[An exact field-free Poisson pump and triangular full tangent density]
\label{prop:one-sided-poisson-tangent}
Let $P(v)=1/[\pi(1+v^2)]$ on the normalized torus
$\mathbb T=\mathbb R/(2\pi\mathbb Z)$, with repulsive coupling one.
Use $\widehat Q(\eta)=\int Q(v)e^{-i\eta v}\,dv$.
Fix a nonzero $Q\in\mathcal S(\mathbb R)$ with
$\widehat Q\in C_c^\infty((-2,-1))$, and set
\begin{equation}\label{eq:one-sided-pump}
 U(z,v)=e^{iz}Q(v)+e^{-iz}\overline{Q(v)},\qquad
 F_b(t,x,v)=P(v)+\varepsilon U(x-tv,v).
\end{equation}
For sufficiently small $\varepsilon>0$, depending only on $Q$,
$F_b$ is a nonnegative global classical solution of Vlasov--Poisson
and $E[F_b]=0$. Its perturbation has zero spatial average at every $v$.

Put $D_t=\partial_v-t\partial_z$ and
$\mathcal E_t[h]=\sum_{j\ne0}(-i/j)\widehat h(t,j,jt)e^{ij(z+tv)}$.
The full tangent profile $w$ about $F_b$ solves
\begin{equation}\label{eq:one-sided-full-tangent}
 \partial_tw=-\mathcal E_t[w](P'+\varepsilon D_tU).
\end{equation}
For real Schwartz initial data supported in the two spatial sectors
$\pm n$, $n\geq2$, write $\rho_m(t)=\widehat w(t,m,mt)$ and
$H_m(t)=\widehat w(0,m,mt)$. Then, for every $m\geq1$,
\begin{align}
 \rho_m&=H_m+L_m*\rho_m+A_{m,m+1}\rho_{m+1},
       &L_m(u)&=-u e^{-mu},\label{eq:one-sided-density}\\
 (A_{m,m+1}z)(t)
 &=-\varepsilon\frac m{m+1}\int_0^t(t-s)
       \widehat{\overline Q}(mt-(m+1)s)z(s)\,ds.
       \label{eq:one-sided-descending}
\end{align}
In particular $\rho_m=0$ for $m>n$, the negative densities are the
complex conjugates, and $\rho_0=0$. These are statements for the full
tangent equation, with neither a reaction cutoff nor a spatial
truncation. They do not assert that the whole profile stays in $|m|\leq n$.

\begin{proof}
The positive pump density is $\varepsilon\widehat Q(t)=0$ for $t\geq0$;
the negative density is its conjugate. Hence free streaming solves the
full equation. Since $\sup_v|Q(v)|/P(v)<\infty$, choosing
$2\varepsilon\sup_v|Q|/P\leq1/2$ gives $F_b\geq P/2$.
Linearization has no transport term $\mathcal E_t[U]D_tw$ because that
field is zero, yielding \eqref{eq:one-sided-full-tangent}.

Linearizing the exact Volterra formula in Proposition
\ref{prop:poisson-reaction-volterra} gives the diagonal term in
\eqref{eq:one-sided-density} and the two pump couplings. For an upward
edge $\ell=m-1\geq1$, the pump factor is
$\widehat Q(mt-(m-1)s)$. But $0\leq s\leq t$ implies
$mt-(m-1)s\geq t\geq0$, so this factor vanishes identically.
The remaining edge has pump $\overline Q$ and is exactly
\eqref{eq:one-sided-descending}. At $m=1$, the other possible index is
$\ell=0$, whose field is zero. There is no coupling between positive
and negative densities. The mean density is conserved and initially zero.

One may solve the finite downward density system on $1\leq m\leq n$,
with zero densities above it, then reconstruct $w$ from
\eqref{eq:one-sided-full-tangent}. The profile forced by these fields
has spatial support in $|m|\leq n+1$. Its density in sectors $\pm(n+1)$
is zero by the same upward-edge support calculation. Thus reconstruction
is consistent and supplies a full tangent solution. On each finite
time interval uniqueness follows from the usual weighted smooth
transport estimate for this linear equation, whose coefficients are
smooth with bounded derivatives there. This proves the full-system
density assertion without an assumption on an infinite triangular tail.

The field-free preparation adapts the Fourier-support idea in Zillinger,
\url{https://arxiv.org/abs/2307.14271v1}, Lemma 1.2; the triangular tangent consequence is derived
here, not imported from that source. This is specific to the chosen
deterministic pump and is not a robust neighborhood assertion.
\end{proof}
\end{proposition}

\subsection{The Cauchy impulse and the Gaussian change of coordinates}
We first isolate the last resonance with the one-sided Cauchy
perturbation. The Gaussian analogue will require a change in the
initial high frequency perturbation before this calculation applies.
\begin{theorem}[A late echo rearranges a fixed fraction of the smooth perturbation]
\label{thm:echo-mean-rearrangement}
On the normalized $2\pi$ torus with $P(v)=1/(\pi(1+v^2))$,
consider repulsive $F_t+vF_x+EF_v=0$, $E_x=\int F\,dv-1$,
$\int E\,dx=0$. For every integer $\sigma\ge5$ and every fixed
$b>1$ there are $c,D>0$ such that for all sufficiently small
$\varepsilon>0$, writing $L=\varepsilon^{-b}$, there are smooth
strictly positive data of spatial average exactly $P$ with
$\|\langle v\rangle^2(F(0)-P)\|_{H^\sigma}\le\varepsilon$
whose classical solution through $H=L+D$ satisfies
\begin{equation}\label{eq:echo-mean-rearrangement}
 \left\|\int_{\mathbb T} F(H,x,\cdot)\,\frac{dx}{2\pi}-P\right\|_{L^1_v}
 \ge c\varepsilon,\qquad
 \sup_{|t-L|\le D}|E_1(t)|\ge c/L .
\end{equation}
Here $E_1$ is the coefficient of $e^{ix}$ and constants may depend
on $\sigma,b$. In particular the free transport profile differs
from its initial value by at least $c\varepsilon$ in $L^1_{x,v}$.
\begin{proof}
Fix $Q,S$ as in Proposition \ref{prop:echo-ordered-density}.
Choose $\beta=c_0\varepsilon$ with $c_0$ small for the pump norm,
and $n$ fixed so large that
$(b-1)(n-1)>b(\sigma-1)+1$. Then the weighted seed cost in
\eqref{eq:ordered-echo-data} is $O(aL^\sigma)=o(\varepsilon)$.
The perturbation has no spatially constant component. Sobolev
embedding gives $|F(0)-P|\le C_\sigma\varepsilon\langle v\rangle^{-2}
\le P/2$ for sufficiently small $\varepsilon$.

We need only the charge linear in the seed, since the nonlinear
error is already controlled by \eqref{eq:ordered-echo-bound}.
Use Proposition~\ref{prop:one-sided-poisson-tangent} with pump
amplitude $\beta$. For $1\le k\le n$ put
\[
 p_{k,L}(u)=\frac{\rho^{\rm lin}_k((L+u)/k)}{aB^{n-k}},
 \qquad u\ge-L ,
\]
extending by zero to the left and solving the linear problem for
all positive times. In the variable $u$, inversion of the diagonal
term in \eqref{eq:one-sided-density} is convolution by
\[
 R_k=\delta_0-{\bf1}_{u>0}\,k^{-1}e^{-u}\sin(u/k)\,du .
\]
Here $\delta_0$ is the unit point mass. Thus $p_{n,L}=R_n*\widehat S$
for $L>1$. At lower levels use $y=(k+1)s-L$ in
\eqref{eq:one-sided-descending}. Before convolution by $R_k$
the source is
\[
 -\int_{\mathbb R}{\bf1}_{0\le (L+y)/(k+1)\le (L+u)/k}
 \frac{1+((k+1)u-ky)/L}{(k+1)^3}
 \widehat{\overline Q}(u-y)p_{k+1,L}(y)\,dy .
\]
The indicator tends pointwise to one. The factor preceding
$\widehat{\overline Q}$ is bounded by $C_n(1+|u|+|y|)$.
Since $1<u-y<2$ on the support of the kernel, this operator
maps $L^1(\langle y\rangle^{j+1}dy)$ boundedly into
$L^1(\langle u\rangle^jdu)$ uniformly in $L$, for each integer
$j\ge0$. Convolution by $R_k$ preserves each of these spaces.
Subtracting the limiting input first and then using dominated
convergence proves by downward induction convergence in every
such norm to
\[
 p_n=R_n*\widehat S,\qquad
 p_k=-(k+1)^{-3}R_k*\widehat{\overline Q}*p_{k+1}.
\]
Each $R_k$ has mass $k^2/(1+k^2)$, and the two Fourier kernels
have integrals $2\pi S(0)$ and $2\pi\overline{Q(0)}$ respectively.
Thus $p=p_1$ has nonzero integral. Choose $D$ large so
$\int_{-D}^D p$ and $\int_{-\infty}^D p$ are both nonzero.
Returning to \eqref{eq:ordered-echo-bound} gives, with $u=t-L$,
\begin{equation}\label{eq:echo-terminal-pulse}
 H\rho_1(L+u)=\theta K^{1-n} p(u)+O_{L^1_u}(\theta^2)+o_{L^1_u}(\theta)
 \quad (-L\le u\le D).
\end{equation}
Indeed $Ha B^{n-1}=\theta K^{1-n}$, and the little-oh is as
$L\to\infty$ at fixed $\theta>0$. Integrating on $[-D,D]$ and
using $iE_1=\rho_1$ proves the field claim for sufficiently small
fixed $\theta$.

At the final time use $y=x-Hv$. The backward characteristics
satisfy $V_0=v+O(\theta/H)$ and
\begin{equation}\label{eq:echo-terminal-map}
 X_0=y+I(y,v)+O(\theta^2),\qquad
 I(y,v)=\int_0^H sE(s,y+sv)\,ds .
\end{equation}
Indeed \eqref{eq:ordered-echo-bound} gives
$H\int_0^H(\|E\|_\infty+\|E_x\|_\infty)\,ds\le C\theta$.
Thus the trajectory differs from the free one in position by
$O(\theta)$ and substitution into the exact backward integral
for $X_0$ gives \eqref{eq:echo-terminal-map}. All errors are uniform.
The first spatial coefficient of $I$ is
\[
 I_1(v)=-i\theta K^{1-n}e^{iLv}M(v)+O(\theta^2)+o(\theta),
 \qquad M(v)=\int_{-\infty}^D p(u)e^{iuv}\,du ,
\]
uniformly by \eqref{eq:echo-terminal-pulse} and dominated convergence
for the factor $(L+u)/H$.

In the spatial mean, replacing $P(V_0)$ by $P(v)$ costs
$O(\theta/H)$ in $L^1_v$ by integrability of the local supremum
of $|P'|$. The same replacement in $Q$ costs $O(\beta\theta/H)$
including its amplitude. The seed costs $O(a)$ by volume preservation.
Expand $e^{\pm iX_0}$ through the term linear in $I$. Averaging
the negative pump selects $-i\overline Q I_1$ and the positive
one gives its conjugate. Hence the mean minus $P$ equals
\[
 -2\beta\theta K^{1-n}\operatorname{Re}
       (e^{iLv}\overline Q M)
 +O_{L^1_v}(\beta\theta^2)+o_{L^1_v}(\beta\theta).
\]
Here $H\beta\to\infty$ and $a=o(\beta\theta)$.
Test against $e^{-iLv}$ times a fixed smooth compactly supported
function bounded by one with nonzero pairing against $\overline Q M$,
possible since $Q(0)M(0)\ne0$. The conjugate term vanishes after
normalization by Riemann--Lebesgue. Choose $\theta$ sufficiently
small after $K,n,D$ and then take $\varepsilon$ sufficiently small.
This proves \eqref{eq:echo-mean-rearrangement}. Spatial averaging
commutes with passage to the free transport profile.
\end{proof}
\end{theorem}

For $M_1$ the error in replacing the early velocity by its
unperturbed value would be multiplied by $L$. We therefore pull the
oscillation back through the early flow, controlling the extra modes
above the highest intended spatial frequency.
\begin{proposition}[Compensating the early Maxwellian field]
\label{prop:maxwellian-compensated-entrance}
On the normalized $2\pi$ torus take $F_t+vF_x+EF_v=0$,
$E_x=\int F\,dv-1$, $\int E\,dx=0$, and
$\mu=(2\pi)^{-1/2}e^{-v^2/2}$. Fix $b>1$, integer $n\ge3$,
$L=\varepsilon^{-b}$, $\beta=c_0\varepsilon$ with fixed $c_0>0$,
$B=\beta L$, $\tau=\log^2 L$, and $0<a\le L^{-2}$.
For small $\varepsilon$ there are smooth positive data
$\mu+2\beta\mu\cos x+h$ with $h$ of zero spatial mean at each
velocity and $\|\langle v\rangle^2 h\|_{H^j}\le C_j aL^j$
for every fixed integer $j\ge0$. At time $\tau$ the classical
solution in $z=x-\tau v$ equals
\begin{equation}\label{eq:compensated-entrance}
 \mu+\beta q(z,v)+a(e^{iLv}f(z,v)+\mathrm{c.c.})+d(z,v).
\end{equation}
Write $|u|_s=\sum_m e^{4|m|}\sup_{|\Im v|<s}
 e^{(\Re v)^2/4}|u_m(v)|$ for spatial coefficients holomorphic
on that strip. There are fixed $s,c,C>0$ with
\[
 |q|_s+|f|_s\le C,\quad |d|_{s/\tau}\le C e^{-c L/\tau},
 \qquad |P_{>n} f|_s\le C e^{-c B^{3/5}} .
\]
$P$ denotes spatial Fourier projection onto the modes strictly above the indicated index. In the fixed norm
$f_n\to e^{-3v^2}$ and $q\to e^{iz}Q(v)+\mathrm{c.c.}$
with $Q(0)=\mu(0)$. Constants may depend on the fixed parameters.
\begin{proof}
First evolve just $\mu+2\beta\mu\cos x$. The series proof of
Proposition \ref{prop:finite-time-spatial-radius} applies with
fixed spatial radius 40. Indeed the linear density resolvent is now
Proposition \ref{prop:maxwellian-unit-resolvent}, and the profile
correction has $e^{-y^2/2}$ in place of $e^{-y^2/4}$,
so the same $C/m^2$ integral bound holds. The bilinear estimate
and Catalan induction are unchanged. Thus for some fixed $\lambda>0$
the sum over $m$ of $\sup_\eta e^{40|m|+\lambda|\eta|}
|\widehat g_m(\eta)|$ for the background profile minus $\mu$
is $O(\beta)$ and deleting the linear term leaves
$O(\beta^2(1+\tau)^2)$. Use $\widehat u(\eta)=\int u(v)e^{-i\eta v}dv$.
The convergent series gives a classical solution directly by Fourier
inversion. Indeed the exponential Fourier estimate permits the
transport equation in gliding variables to be inverted termwise
on smaller strips. Uniqueness along the constructed real characteristics
then gives Gaussian decay, so Fourier uniqueness identifies the
continuous Fourier representative and hence its density traces.

Write $G_t=(X_t-tU_t,U_t)$ for this background flow from zero.
The field coefficients are bounded by
$C\beta e^{-(40+\lambda t)|m|}$. On strips of spatial width
30 and sufficiently small fixed velocity width, $G_t$ and its
inverse differ from identity by $O(\beta)$ including fixed derivatives
on smaller strips, by integration of $(-t,1)E(t,z+tv)$.
Composing the initial data with $G_t^{-1}$ gives Gaussian bounds
with any exponent below $1/2$ and the first variation with error
$O(\beta^2(1+\tau)^2)$ by the field remainder and Taylor expansion.
This proves the limit for $q$ since the linear field decays
exponentially and its profile correction contains $\mu'(v)$.

Set $A=(\partial_x G_\tau^1)\circ G_\tau^{-1}$ and
$C_*=\beta^{-1}(\partial_x U_\tau)\circ G_\tau^{-1}$.
On spatial strips of width 15 and small fixed velocity width,
\begin{equation}\label{eq:compensated-kick}
 A=1+O(\beta),\qquad
 C_*=e^{iz}K(v)+e^{-iz}K^*(v)+o(1)/\langle\Re v\rangle ,
\end{equation}
where star denotes reflected conjugation and
$K(v)=\int_0^\infty r(t)e^{itv}dt$, with $r$ the mode-one
linear density for initial coefficient $\mu$. Here we differentiate the force in space, so the factor $i$ cancels the Poisson factor $-i$ from the integrated force in Section~\ref{sec:gauss}.
Indeed the differentiated forward force integral before composition
integrates $e^{im(x+tv)}$ times
$\beta^{-1}\rho_m(t)e^{im(X_t-x-tv)}\partial_x X_t$.
The difference of these amplitudes from their linear versions,
and its time derivative, are $o(1)e^{-(20+\lambda' t)|m|}$
for some $\lambda'>0$. For the density derivative use
$\dot\rho_m=-im\int vF_m\,dv$ and shift the gliding profile
contour using the preceding Gaussian first variation. For the
trajectory factors use $X_t-x-tv=O(\beta(1+t))$ and
$U_t-v=O(\beta)$ also after spatial differentiation.
One integration by parts for $|\Re v|\ge1$ gives the weight,
including the omitted linear tail. Composition preserves it by
Cauchy's estimate. The transform $K$ is the half-line transform
of $e^{-t^2/2}$ times the dielectric factor of Proposition
\ref{prop:maxwellian-unit-resolvent}. The numerator has positive
real part on the real axis and equals $-1/(iv)+O(v^{-2})$
at infinity on a strip by integration by parts. Thus $|K|\asymp
\langle\Re v\rangle^{-1}$ and $|K^*/K|\le2$ on a thinner strip.

For a primitive $p$ put
\[
 h=a(iB)^{-1}\partial_x[(e^{iLv}p)\circ G_\tau]+\mathrm{c.c.}
\]
Its passive envelope is $(C_*+D)p$ where
$D=A\partial_z/(iB)+C_*\partial_v/(iL)$.
Start with $p_0=e^{i(n-1)z}e^{-3v^2}/K$.
On inputs supported in $m\ge n$, $P_{>n} C_*$ (multiplication
then projection) has an inverse $J$ costing $C\langle\Re v\rangle$
in spatial Wiener radii from 5 to 9.
Indeed shift down once and divide by $K$. The leading operator
is identity plus $K^*/K$ times a twice backward truncated shift
of norm $\le e^{-10}$, with uniformly small remainder by
\eqref{eq:compensated-kick}. Neumann inversion preserves holomorphy
and gives the same bounds with velocity suprema inside the sum
by the summable coefficient majorants on the larger strip.
Take $p_1=-JP_{>n}(C_*+D)p_0$ and iteratively
$p_{j+1}=-JP_{>n}Dp_j$ through $j+1=M=\lfloor B^{3/5}\rfloor$.
The first correction is $o(1)$ at radius 9 with Gaussian weight
$e^{2(\Re v)^2}$ on a smaller fixed strip. Divide the available
losses of spatial radius $9-5$, half the velocity width and Gaussian
exponent $2-1$ equally among $M$ steps. Cauchy differentiation costs
$O(M)$ (on displaced discs spend half a step of exponent),
and the inverse costs $O(\sqrt M)$. Each step therefore costs
$O(M^{3/2}/B)=o(1)$. For $p=\sum_{j=0}^M p_j$ only
$P_{>n}Dp_M$ survives above $n$, giving the tail and limit.
The primitive and its derivatives have Gaussian exponent strictly
above $1/2$ on smaller strips. Thus $|h|\le Ca\mu$ and the claimed
Sobolev bounds follow since $\partial_x U_\tau=O(\beta)$.
Periodicity gives the exact mean.

Iterate Poisson transport starting with the background field, using
the full initial data. Use physical strips of width
$u(t)=159/32-t/(16\tau)$ and put $\nu=1/(64\tau)$.
Thus $39/8<157/32=u(\tau)\le u(t)\le159/32<5$.
Write $\delta_j(t)$ for the supremum difference of iterate $j$
from the background. Assume $\delta_j\le e^{-c_1 L/\tau}$ for
small fixed $c_1$. Backtracking from this strip and
$|\Im v|\le\nu$ stays inside the earlier strips. Free streaming
spends $\nu(t-s)$, leaving $3(t-s)/(64\tau)$, which dominates
the force displacement $O(\beta(t-s)^2)$ since $\beta\tau^2=o(1)$.
At the initial foot the velocity differs from $v$ by $O(\beta\tau)$.
Composing with $G_\tau$ adds $O(\beta)$ in both coordinates,
so the primitive is evaluated strictly inside radius $5$ and
its fixed velocity strip, with room for differentiation.
Shift the two seed density integrals to $\Im v=\pm\nu$ respectively.
The imaginary part of the composed $U_\tau$ has the chosen sign
and magnitude at least $\nu/2$. Hence Gaussian domination gives
a combined bound $Ca e^{-L/(128\tau)}$. The feet differ from
background feet by at most
$C(1+\tau)\int_0^t\delta_j(s)ds$ by the integral equation
and $O(\beta)$ background Lipschitz bound. The mean-zero primitive
is bounded on each strip by horizontal integration. Thus
\[
 \delta_{j+1}(t)\le C a e^{-L/(128\tau)}
          +C(1+\tau)\int_0^t\delta_j(s)ds .
\]
Iteration from zero costs at most $e^{C(1+\tau)\tau}$, so any
fixed $0<c_1<1/128$ works since $\tau^2=o(L/\tau)$.
On the real domain the iterates converge by the Volterra difference
estimate with finite data-dependent constant, using uniform spatial
Lipschitz bounds from the strips and integrable initial derivative
majorants. Holomorphic bounds pass to the limit by normal families.
At the end of the early evolution restrict the physical field to $|\Im x|<39/8$.
Take $|\Im z|<19/4$, $|\Im v|<s/\tau$ with $0<s<1/64$ also
below the fixed velocity widths. Then $x=z+\tau v$ lies inside
that physical strip. Pulling back the full datum by the background flow gives the
passive expression in \eqref{eq:compensated-entrance} without $d$.
The foot comparison still holds and differentiating the initial
data costs at most a polynomial in $L$ times $e^{2sL/\tau}$ with
Gaussian decay, since the imaginary part of the composed final
velocity is at most $s/\tau+O(\beta\tau)$. Choosing $2s<c_1$
and reducing $c$ absorbs the polynomial cost. A spatial contour
shift to $|\Im z|=9/2$ leaves the summable margin $1/2$ over
the weight in the claimed bound for $d$.
\end{proof}
\end{proposition}

\begin{theorem}[Late rearrangement at unit temperature with exact Gaussian average]
\label{thm:unit-maxwellian-rearrangement}
On the normalized $2\pi$ torus consider $F_t+vF_x+EF_v=0$,
$E_x=\int F\,dv-1$, $\int E\,dx=0$ and
$\mu=(2\pi)^{-1/2}e^{-v^2/2}$. For each integer $\sigma\ge5$
and fixed $b>1$ there are $c,D>0$ such that for every sufficiently
small $\varepsilon>0$ there are smooth positive data of spatial
average exactly $\mu$, with
$\|\langle v\rangle^2(F(0)-\mu)\|_{H^\sigma}\le\varepsilon$,
whose classical solution through $H=L+D$, $L=\varepsilon^{-b}$,
satisfies
\begin{equation}\label{eq:unit-mean-result}
 \|\langle F(H)\rangle_x-\mu\|_{L^1_v}\ge c\varepsilon,\qquad
 \sup_{|t-L|\le D}|E_1(t)|\ge c/L .
\end{equation}
Constants may depend on $b,\sigma$.
\begin{proof}
Use Proposition \ref{prop:maxwellian-compensated-entrance} with
$c_0$ small for the initial norm, $(b-1)(n-1)>b(\sigma-1)+1$,
$R=KB$, $a=\theta/(H R^{n-1})$, $K$ large fixed and $\theta>0$
small fixed. Then $aL^\sigma=o(\varepsilon)$.
Modify the ordered transport proof of Proposition
\ref{prop:echo-ordered-density} on $[\tau,H]$. Denote by $X$
the sum over nonzero $k$ of time $L^1$ norms weighted by
$e^{|k|}W(|k|(1-t/H))$, where
\[
 W(x)=\exp\left(\int_0^x\log^+\frac R{(1+y)^2}\,dy\right),
 \qquad 1\le W\le e^{2\sqrt R}.
\]
The function $\log W$ is nondecreasing and concave, hence $W$ is submultiplicative.

Use \eqref{eq:ordered-echo-brackets} with initial spatial label $j$
in place of $b$, velocity modulation $hL$, $h=0,\pm1$, and times after $\tau$.
The profile at the end of the early evolution is already in gliding variables. Reflect to
$k>0$. Write $x=k(1-t/H)$,
$Y=\sum_i|\ell_i|(1-s_i/H)$ and retain $J,N$ from
\eqref{eq:ordered-echo-ratio}. Since $k=j+\sum_i\ell_i$, we have
\[
 w=jt-hL+\sum_i\ell_i(t-s_i)\ge jt-hL-tJ,
\]
where $t-s_i\le t(1-s_i/H)$ for $s_i\le t\le H$. Hence
\begin{equation}\label{eq:unit-carrier-weight}
 x-Y=j-hL/H-w/H-2J,\qquad J\ge j-(hL+w)/t .
\end{equation}
The spatial exponential quotient is $e^{j-2N}$.
The remaining weight quotient is bounded by $W(x)/W(Y)$.

For $q_j$, $j\ne0$, one has $Y\ge x+1-3|w|/t$,
using the second inequality for positive $j$ and $J\ge0$ otherwise.
Thus the quotient is at most
\[
 (2+k)^2 R^{-1} e^{3|w|\log R/\tau}
\]
by integrating the slope through $x+1$. At positive order $r$,
$dt=dw/k$ and one retained field denominator
$1/\max_i|\ell_i|$ absorb $(2+k)^2$ at cost $C r(1+|j|)$:
if $k>2|j|$ use $\max|\ell_i|\ge k/(2r)$ and otherwise use
$1/\max|\ell_i|\le1$. At zero order the nonzero $q_j$ traces
are exponentially small in $\tau$ even after weighting,
since $w=kt$, $W(x)\le R^k$. For $\mu$ and $q_0$ the quotient
is at most $e^{|w|\log R/H}$ and the first bracket is $w$.

For $h=1$, $j\le n$ the quotient is at most
$C R^{n-1}e^{|w|\log R/H}$, saving another $R$ if $j<n$.
For $h=-1$, $j\le0$ the same crude bound with $R$ in place
of $R^{n-1}$ suffices. For $h=-1$, $j>0$,
\eqref{eq:unit-carrier-weight} gives
\[
 x-Y\le -j+L/H-2L/t+(2/t-1/H)w\le -j+2|w|/t .
\]
The $h=1$, $j>n$ tail and $d$ use the
absolute ceiling $e^{2\sqrt R}$. Their sizes after weighting
are smaller than every inverse power of $L$.

Each envelope Fourier transform is bounded by its strip majorant
times $C e^{-s|w|/2}$, replacing $s$ by $s/\tau$ for $d$.
The brackets are bounded by $CH(1+|j|+N+|w|/H)$ by the forward
and backward formulas of Proposition \ref{prop:echo-ordered-density}.
Thus $e^{-2N}$, spare spatial decay and half the remaining Fourier
decay absorb powers at cost $C^{r+1}r!$, uniformly even for $d$
since $\tau/H\le1$. The remaining $w$ integral costs at most
$C\tau$ for $d$ and $C$ otherwise. Ordered integration of the
common absolute input majorant pays $1/r!$. Consequently at
$z=H\|g\|_X$ order $r\ge1$ costs in the scaled norm at most
\[
 C^{r+1}z^r
 \begin{cases}
 1 & \mu,\\
 \beta & \beta q_0,\\
 \beta H/R & \beta q_{j\ne0},\\
 \theta & \text{seed},\\
 o(1)&d .
 \end{cases}
\]
The constants for $q$ are independent of $K$, and the estimates
apply to differences by multilinearity. Free terms cost $O(\theta)+o(1)$.
These series are physical densities by the complex parameter
characteristic argument of Proposition \ref{prop:echo-ordered-density}:
at entrance the velocity displacement is $O(z/H)$ and the gliding
position displacement $O(z)$, within even the thinner strip of $d$,
and the velocity modulation costs $e^{O(z)}$.

Invert the linear $\mu$ term by Proposition
\ref{prop:maxwellian-unit-resolvent} since the weights decrease in
time. The linear $q$ term then costs $O(1/K)+o(1)$.
Choose $K$ large. The remaining positive orders have norm
$O(z^2+(\theta+o(1))z)$ and Lipschitz bound $O(z+\theta+o(1))$
on balls of scaled radius $z$. Hence for small fixed $\theta$
and large $L$ contraction gives the classical solution as in
Proposition \ref{prop:echo-ordered-density}, with
$H\|\rho\|_X\le C\theta$. In scaled norm the error is
$O(\theta^2)+o(1)$ if we keep only the free $j=n,h=1$ seed and
its reflection, the linear Maxwellian, and the adjacent descent
from $k+1$ to $k>0$ against $\beta\overline Q$ and its reflection.
Indeed all lower seed modes save a power of $R$, the envelope
limits hold in the estimated norms, and the positive pump for
$k>0$ at order one requires $\ell=k-1>0$, so $w\ge t\ge\tau$
makes it negligible.

Define limiting pulses in $u=kt-L$ by extending the reduced density
by zero outside its interval and dividing by $a B^{n-k}$.
At the upper rung take the causal screened $\widehat S(u)$,
$S=e^{-3v^2}$, and recursively screen
\[
 -\frac1{(k+1)^3}\int_{\mathbb R}
       \widehat{\overline Q}(u-y)p_{k+1}(y)\,dy
\]
to obtain $p_k$. Screening means convolution by
$\delta_0+k^{-1}\mathcal R_k(\cdot/k)$ with the causal
resolvent of Proposition \ref{prop:maxwellian-unit-resolvent}.
Indeed the exact coefficient before screening is
$-k(t-s)/(L(k+1)^2)$ after substituting $y=(k+1)s-L$.
It is bounded on the time domain and tends to $-1/(k+1)^3$
for fixed offsets, with ordering automatic in the limit.
Dominated convergence and uniform convolution bounds give
$L^1$ convergence inductively, restricting the last pulse to
$u\le D$ by causality. Every integral $\int p_k$ is nonzero
by the zero-frequency screening factors, $S(0)$ and $Q(0)$.
Choose $D$ large with $\int_{-D}^D p_1$ and
$\int_{-\infty}^D p_1$ nonzero. Thus
\[
 H\rho_1(L+u)=\theta K^{1-n}p_1(u)+O_{L^1}(\theta^2)+o_{L^1}(1)
 \qquad(\tau-L\le u\le D).
\]
Integration gives the field assertion for sufficiently small $\theta$.

Apply the terminal map calculation of Theorem
\ref{thm:echo-mean-rearrangement} with lower endpoint $\tau$.
Indeed the gliding coordinate at the end of the early evolution is exactly
$x-Hv+\int_\tau^H sE(s,X_s)ds$, and the free path substitution
costs $O(\theta^2)$ since $H\int_\tau^H\|E\|_{C^1}\le C\theta$.
The velocity change costs $O(\theta/H)$ in the mean of $\mu$.
The seed and $d$ cost $o(\beta)$ by volume preservation, and
replacing $q$ by its limit costs $o(\beta)$. Taylor expansion
and spatial averaging therefore give
\[
 \langle F(H)\rangle_x-\mu=
 -2\beta\theta K^{1-n}\Re\left(e^{iLv}\overline Q(v)
 \int_{-\infty}^D p_1(u)e^{iuv}du\right)
 +O_{L^1}(\beta\theta^2)+o_{L^1}(\beta).
\]
Pair with $e^{-iLv}$ times a compact smooth test near zero
with nonzero leading pairing. The opposite velocity modulation vanishes by
Riemann--Lebesgue, proving \eqref{eq:unit-mean-result} after
fixing $\theta$ small and then $\varepsilon$ small.
\end{proof}
\end{theorem}

\begin{proof}[Conclusion of Theorem~\ref{B}(i)]
Choose $D$ large so that both the integral over $[-D,D]$ and
that up to $D$ of the last pulse are nonzero. The first gives the
field bound by averaging. For the second, integrate the gliding
coordinate backwards from $H$ to $s_0=0$ for $P$ or to
$s_0=\log^2 L$ for $M_1$. In the latter case the early field
has already entered the gliding profile at $s_0$. The displacement
$\int_{s_0}^H s E(s,X_s)\,ds$ costs $O(\theta)$, and replacing the path by
free motion costs $O(\theta^2)$ by the integrated $C^1$ bound in
the cited theorems.

To keep track of both harmonics in Corollary~\ref{cor:mean-growth},
write $z=x-Hv$, $f(H,z,v)=F(H,z+Hv,v)-M(v)$ and
\[
 I(z,v)=\int_{s_0}^H t E(t,z+tv)\,dt,\qquad
 P_D(v)=K^{1-n}\int_{-\infty}^D p_1(u)e^{iuv}\,du .
\]
Here $p_1$ is the limiting final pulse for the chosen background.
In particular $P_D(0)Q(0)\ne0$. As in \eqref{eq:echo-terminal-map},
the gliding position at $s_0$ is $z+I+O(\theta^2)$ and the velocity
is $v+O(\theta/H)$. Before taking spatial coefficients we thus have
\[
 f(H,z,v)=\beta(e^{iz}Q+e^{-iz}\overline Q)
 +i\beta I(e^{iz}Q-e^{-iz}\overline Q)
 +O_{L^1_{z,v}}(\beta\theta^2)+o_{L^1_{z,v}}(\beta).
\]
Indeed the velocity shift of the background costs $O(\theta/H)=o(\beta)$
by integrability of the local supremum of $|M'|$. The seed costs
$O(a)$ by preservation of volume. For $M_1$ the same argument
discards $d$ in \eqref{eq:compensated-entrance} and replaces $q$
by its limit with $o(\beta)$ error including the prefactor.

The final pulse estimate and $iE_1=\rho_1$ give, uniformly in $v$,
$I_1=-i\theta e^{iLv}P_D+O(\theta^2)+o(1)$.
The second harmonic also sees $I_3$ through the negative pump.
In both constructions the reduced third density pulse has time
$L^1$ norm $O(aB^{n-3})$ by the bounded $L^1$ norms of the
normalized pulses in $u=3t-L$. The discarded density costs
$O(\theta^2)+o(1)$ after multiplication by $H$, by
\eqref{eq:ordered-echo-bound} for $P$ and the scaled error estimate
in the proof of Theorem~\ref{thm:unit-maxwellian-rearrangement}
for $M_1$. Hence
\[
 \|I_3\|_\infty\le \tfrac H3\int_{s_0}^H|\rho_3(t)|\,dt
 \lesssim \theta B^{-2}+\theta^2+o(1).
\]
The linear term in mode two is $i\beta(QI_1-\overline Q I_3)$.
Using $I_{-1}=\overline{I_1}$ in the mean gives
\begin{equation}\label{eq:gliding-harmonics}
 \begin{aligned}
 f_0(H,v)&=-2\beta\theta\Re(e^{iLv}\overline Q P_D)+r_0(v),\\
 f_2(H,v)&=\beta\theta e^{iLv}Q P_D+r_2(v),\\
 \|r_0\|_1+\|r_2\|_1&\le C\beta\theta^2+o(\beta).
 \end{aligned}
\end{equation}
For each mode choose a smooth cutoff near zero with nonzero
pairing against its positive-frequency envelope. Testing against
this cutoff times $e^{-iLv}$ removes the conjugate oscillation in
the mean by the Riemann--Lebesgue lemma. Fixing $\theta$ small
and then taking $\varepsilon$ small gives both pairings of size
at least $c\beta$, in particular the claimed $L^1$ bound.
\end{proof}

\paragraph{Pure spatial derivatives.}
The exponential spatial weights in the two density estimates give
$H\int_{s_0}^H\|E(t)\|_{C_x^j}\,dt\le C_j\theta$ for each fixed $j$.
Write $Z=X_{s_0}-s_0V_{s_0}$ and $V=V_{s_0}$ for the backward
gliding position and velocity. Differentiating the backward position
integral with kernel $t-r$ for $r\le t\le H$ gives bounded spatial
derivatives of $X_r$ of every positive fixed order. Indeed the term
linear in the highest derivative is bounded by Gronwall with
coefficient $H\|E_x(t)\|_\infty$, and the lower derivatives are
bounded inductively. The velocity and gliding integrals then give
$\|Z-z\|_{C_z^j}+H\|V-v\|_{C_z^j}\le C_j\theta$ uniformly in $v$.
Consequently
\begin{equation}\label{eq:gliding-spatial}
 \|\partial_z^j f(H)\|_{L^2_{z,v}}
 \le C_j(H^{-1}+\beta+a)\le C_j'\varepsilon .
\end{equation}
Indeed $M(V)-M(v)$ costs $O_j(H^{-1})$ by the decay of the
background derivatives. The derivatives of the pump and seed
envelopes have integrable square majorants by
\eqref{eq:ordered-echo-data} and \eqref{eq:compensated-entrance}.
Each spatial derivative of the phase $LV$ costs $O_j(L/H)$,
and the exponentially small Gaussian remainder absorbs the
fixed powers of $\log^2 L$ from its velocity derivatives.
Removing the spatial mean is an orthogonal projection in $L^2$,
and the translation $x=z+Hv$ preserves this norm.

\subsection{A growing frozen mode with little field}
To continue past the impulse, reduce its size. Denote the time fraction $\delta_{\rm t}$ of Theorem~\ref{B}(ii) by $\delta$. Choose
$0<\nu<\min(1,1/(b-1))/8$, $\delta<\nu/4$ positive,
$H=(1+\delta)L$ and $\theta=B^{-1+\nu}$.
Theorem~\ref{thm:unit-maxwellian-frozen-growth} controls the
extra time by a factor $(KB)^\delta$. Uniformly on the interval
in Theorem~\ref{B}(ii) the oscillatory term now has envelope $A_\varepsilon$
with uniform strip decay and $A_\varepsilon(0)\to A_*\ne0$,
and the remainder after retaining the smooth mean correction
$\beta q_0$ is $o(L^{-1})$ in supremum norm.
At $\zeta=(\nu\log B+z)/L$ this remainder costs
$o(L^{-1})\pi/\Re\zeta=o(1)$. For any integrable $f$,
\[
 \int f(v)(\zeta+iv)^{-2}dv=\int_0^\infty s e^{-\zeta s}\widehat f(s)\,ds .
\]
The smooth correction costs $O(\beta)$. The Gaussian contributes
one in the limit. Only the velocity modulation centered at positive frequency $L$
survives, and $\beta\theta L e^{-\zeta L}=e^{-z}$. Hence
$D_t(\zeta)\to 2-2\pi A_*e^{-z}$ locally uniformly in $z$.
A small circle around a simple zero gives a unique continuous
simple root by Rouch\'e's theorem. Now $\log B\sim(1-1/b)\log L$.
The field estimate is independent of this argument. Its first mode
has derivative $O(\beta)$ and absolute time integral after entrance
$O(\theta(KB)^\delta/H)$ by the same theorem. Averaging over a
one-sided interval of length $(\theta(KB)^\delta/(H\beta))^{1/2}$
gives the required small field.

\begin{theorem}[Divergent cumulative frozen growth on one Maxwellian echo interval]
\label{thm:unit-maxwellian-frozen-growth}
On the normalized $2\pi$ torus use $F_t+vF_x+EF_v=0$,
$E_x=\int F\,dv-1$, $\int E\,dx=0$ and $\mu=(2\pi)^{-1/2}e^{-v^2/2}$.
For every integer $\sigma\ge5$ and fixed $b>1$, there are
$c,\delta>0$ depending only on these choices such that for all
sufficiently small $\varepsilon>0$, $L=\varepsilon^{-b}$,
there exist smooth positive data of spatial average exactly $\mu$
and $\|\langle v\rangle^2(F(0)-\mu)\|_{H^\sigma}\le\varepsilon$
whose classical solution through $(1+\delta)L$ satisfies the following.
Throughout $I=[(1+\delta/2)L,(1+\delta)L]$ the frozen spatial
mean admits a simple mode-one dispersion root $\zeta(t)$ continuous
in time, with
\[
 \Re\zeta(t)\ge c\log L/L,\qquad
 \int_I\Re\zeta(t)\,dt\ge c\delta(\log L)/2 .
\]
Moreover $\sup_I|E_1|=o(\varepsilon)$. This concerns frozen
equilibria and makes no assertion of a field return.
\begin{proof}
Use the construction of Theorem \ref{thm:unit-maxwellian-rearrangement}
with the same $n,\beta,B,R,\tau,K$, now taking
\[
 H=(1+\delta)L,\quad \theta=B^{-1+\nu},\quad
 a=\theta/(H R^{n-1}),\qquad
 0<\nu<\tfrac18\min(1,1/(b-1)),\quad 0<\delta<\nu/4 .
\]
The data budget still holds. Write $Z=\theta R^\delta$.
In the scaled density estimates of that theorem the positive
velocity modulation costs an extra $R^{1-L/H}\le R^\delta$ since
$x-Y\le j-L/H+|w|/H$. The negative velocity modulation with $j\le0$
costs at most $R$ apart from Fourier decay, and for $j>0$
the estimate follows from $L/H-2L/t\le0$. All other bounds
are unchanged, with the free pump, upper tail and $d$ smaller
than every inverse power of $L$. Consequently contraction on the
scaled ball of radius $C Z$ gives $H\|\rho\|_X=O(Z)$.
Keeping only the free upper seed $f_n$, the Maxwellian and
adjacent descent against $q_{-1}$, with reflections, costs in
scaled norm
\[
 O\big(Z^2+Z/R+\beta(1+\tau)^2 Z\big)+O(L^{-10})=o(B^{-1}).
\]
Indeed the lower seed modes save $R$, and the linear background
remainder follows from the first variation bound in the proof of
Proposition \ref{prop:maxwellian-compensated-entrance}, including
the exponentially decaying linear tail. We retain the actual
$f_n$ and $q_{-1}$ so no rate of convergence of $f_n$ is required.

Use the pulse recursion of Theorem \ref{thm:unit-maxwellian-rearrangement}
with these actual envelopes in place of $S,\overline Q$ and denote
the last full-line pulse by $p^\varepsilon$. Uniformly,
\[
 H\rho_1(L+u)=\theta K^{1-n}p^\varepsilon(u)
                       +o_{L^1}(B^{-1}),\qquad \tau-L\le u\le H-L .
\]
Indeed the full-line pulses have uniformly bounded exponential
moments of some positive order by the envelope strips and
Proposition \ref{prop:maxwellian-unit-resolvent}. On
$|u|+|y|\le c_n L$ with $c_n$ sufficiently small depending also
on $\delta$, the time restrictions are automatic and the coefficient
error is $O((|u|+|y|)/L)$. Outside this region the convolution
tails are exponentially small. Induction in unweighted $L^1$,
using bounded exact coefficients and screened convolution, thus
costs $O(\theta/L)=o(B^{-1})$ in scaled units.

For $t\in I$ put $M_t=\langle F(t)\rangle_x$.
The terminal map calculation in Theorem
\ref{thm:unit-maxwellian-rearrangement}, now in supremum norm,
gives uniformly
\begin{align*}
 M_t(v)&=\mu(v)+\beta q_0(v)
       -\beta\theta(e^{iLv}A_\varepsilon(v)+\mathrm{c.c.})
       +o_{L^\infty}(L^{-1}),\\
 A_\varepsilon(v)&=(L/H)K^{1-n}q_{-1}(v)
            \int_{\mathbb R}p^\varepsilon(u)e^{iuv}du .
\end{align*}
Indeed the velocity displacement is $O(Z/H)$ and the gliding
position error after the linear term is $O(Z^2)$. The seed
and $d$ cost $o(L^{-1})$ pointwise. The higher background modes
in the linear term cost $O(\beta^2(1+\tau)^2 Z)$, and replacing
the time weight $s/H$ by $L/H$ costs $O(\beta\theta/L)$
using the pulse moment. The observation interval includes the
whole pulse up to exponentially small tails. The envelopes
$A_\varepsilon$ are uniformly bounded with Gaussian decay on a
fixed strip and $A_\varepsilon(0)\to A_*\ne0$ by the nonzero
pulse integrals and entrance limits.

For $\Re\zeta>0$ the dispersion function is
$1+\int M_t(v)(\zeta+iv)^{-2}dv$ by substituting
$-M_t'/(\zeta+iv)$ for the mode with unit field and integrating
by parts. Take $\zeta=(\nu\log B+z)/L$ for bounded complex $z$.
The pointwise error contributes $o(1)$ since the absolute kernel
has integral $\pi/\Re\zeta$. The smooth $\beta q_0$ term costs
$O(\beta)$ by its Fourier decay and the Laplace kernel
$s e^{-\zeta s}$, $s>0$. The Maxwellian contributes one in the
limit by the same formula. The negative velocity modulation is exponentially
small, while the positive one gives
\[
 -\beta\theta e^{-\zeta L}
 \int_{-L}^\infty (L+y)e^{-\zeta y}\widehat A_\varepsilon(y)dy
 =-2\pi A_* e^{-z}+o(1)
\]
by uniform exponential Fourier decay. Hence the dispersion function
converges uniformly on compact sets to $2-2\pi A_*e^{-z}$.
A small circle about any of its simple zeros gives a unique simple
root by Rouch\'e, continuous in $t$ by uniqueness and continuity.
Since $\log B/\log L\to1-1/b$, this proves the growth claims.
The initial Gaussian is stable by Proposition
\ref{prop:maxwellian-unit-resolvent}.

Finally the first density derivative is bounded by $C\beta$ by
the continuity equation. Indeed the first absolute velocity moment
of $F-\mu$ is $O(\beta)$ by the entrance estimates and
the displacement $O(Z/H)$. Its mode-one time integral in absolute
value is $O(Z/H)$ after entrance. Averaging on an interval
of length $\sqrt{Z/(\beta H)}$ inside $[\tau,H]$
therefore gives $\sup_I |E_1|=O(\sqrt{\beta Z/H})=o(\varepsilon)$.
\end{proof}
\end{theorem}

Applying Theorem~\ref{thm:unit-maxwellian-frozen-growth} with
these choices proves Theorem~\ref{B}(ii). The simple zero persists
on a whole interval even though the first mode there is small.
\section{The screened limit and accessible incoming layers}\label{sec:screen}
The next construction uses the field after release, when a velocity
change comparable to the entire width of the layer is possible.
We first prescribe the layer, then determine which layers the echo
can supply. We use $\mathcal U$ for the rescaled physical field and
$V$ for the limiting force in \eqref{screen}. In the estimates below
$U$ denotes the field acting on the characteristics of the system
under consideration.

\subsection{Polarization on the trapping scale}
Write $s=a(t-t_b)$, $w=v/a$, $U=a^{-2}E$. Near the release time
$t_b$ split $F/a=P_a+h+f$, $P_a=M(aw)/a$, with $f$ transported
and $h$ the change of the bulk. The scaled transport operator
$\mathcal L=\partial_s+w\partial_x+U\partial_w$ satisfies
$\mathcal L h=w b_a U$, $b_a=-P_a'/w$.
For $P$ we have $b_a=2a/(\pi(1+a^2w^2)^2)$ of integral one.
In the derivative of
$\frac12(\int h^2/b_a+\|U\|_2^2)$ the term $\int Uwh$
cancels exactly with the bulk current. The remaining terms are
$-\int Uwf+\frac12\int Uh^2\partial_w(b_a^{-1})$.
Since $|b_a'/b_a|\le Ca$, the finite-time estimate
\eqref{eq:layer-limit-uniform} gives $\|h\|_2=O(\sqrt a)$.
One cannot integrate this estimate over all velocities.

Instead the linear response kernel in mode $k\ne0$ is
$a^{-2}u e^{-|k|u/a}$ for $u>0$. Its inverse response subtracts
convolution by $a^{-1}e^{-|k|u/a}\sin(u/a)$, of integral
$1/(1+k^2)$. The nonlinear remainder
$-\int_0^s u\widehat{(Uh)}_k(s-u,ku)\,du$ costs $O_S(\sqrt a)$
in $L^2_sH^{1/2}_x$ by velocity Plancherel at fixed emission
time. Thus the unscreened multiplier $1/(ik)$ becomes
$-ik/(1+k^2)$. This gives \eqref{screen}.

\begin{theorem}[Nonlinear screened dynamics on the trapping time scale]
\label{thm:cauchy-layer-limit}
On the normalized $2\pi$ torus set $P(v)=1/(\pi(1+v^2))$.
Let $g_0(x,w)$ be real, smooth, rapidly decreasing with all derivatives
in $w$ uniformly in $x$ (also for spatial derivatives), with zero total
integral. Use initial data $P(v)+a g_0(x,v/a)$ for the repulsive
equations $F_t+vF_x+EF_v=0$, $E_x=\int F\,dv-1$, $\int E\,dx=0$,
where $a>0$ tends to zero. Put
$\mathcal E^a(\tau,x)=a^{-2}E(\tau/a,x)$.
For every fixed $S<\infty$,
\begin{equation}\label{eq:layer-limit-field}
 \|\mathcal E^a-\mathcal E\|_{L^1([0,S];L^\infty_x)}=o(1),
 \qquad \|\mathcal E^a\|_{L^\infty([0,S]\times\mathbb T)}\le C_{g_0,S},
\end{equation}
where the limiting signed distribution solves
\begin{equation}\label{eq:layer-limit-system}
 g_\tau+w g_x+\mathcal E g_w=0,\quad g(0)=g_0,\qquad
 (1-\partial_{xx})\phi=\int g\,dw,\qquad
 \mathcal E=-\partial_x\phi .
\end{equation}
Positions and velocities divided by $a$ in the velocity component
only, evaluated at $t=\tau/a$ from $(x_0,aw_0)$, converge uniformly
for $0\le\tau\le S$ to the characteristics of
\eqref{eq:layer-limit-system} from $(x_0,w_0)$.
No smallness of $g_0$ is needed. These are data at the entrance
to the layer, with no initial high Sobolev bound asserted.
\begin{proof}
In $(\tau,x,w)=(at,x,v/a)$ write
\[
 a^{-1}F(\tau/a,x,aw)=P_a(w)+h+f,\qquad
 P_a=a^{-1}P(aw),\qquad
 b_a=-P_a'/w=\frac{2a}{\pi(1+a^2w^2)^2}.
\]
Then $\int b_a\,dw=1$, $\|b_a\|_\infty\le C a$,
$|\partial_w\log b_a|\le C a$. With $D=\partial_\tau+
w\partial_x+\mathcal E^a\partial_w$ one has
\begin{equation}\label{eq:layer-limit-split}
 Df=0,\quad f(0)=g_0,\qquad Dh=w b_a\mathcal E^a,\quad h(0)=0,
 \qquad \partial_x\mathcal E^a=\int(h+f)\,dw .
\end{equation}
For each fixed small $a$ the initial total distribution is positive.
Classical evolution exists on finite intervals by the elementary
one-dimensional characteristic argument: mass and the mean-zero
primitive bound the physical force, bounded velocity displacement
preserves integrable velocity envelopes for the density, and the
resulting Lipschitz force propagates first derivatives. Local
existence follows by contraction of the field iteration on short
intervals using the integrable envelope of the initial gradient.
For the signed limiting system, the bounded first derivative of the
periodic Green function and conservation of $\|g\|_1$ bound the
force. Bounded displacement propagates the rapid velocity tails,
and $\mathcal E_x=\int g\,dw-\phi$ bounds its derivative. The same
iteration and continuation apply.

\emph{Uniform polarization energy.}
Set
\[
 Y^2=\int h^2/b_a\,dw\,dx/(2\pi)+\|\mathcal E^a\|_2^2 .
\]
At fixed $a$ on compact time intervals $h=O_a(\langle w\rangle^{-3})$
by the bounded velocity shift of $P_a$. Hence $\int w(h+f)\,dw$
is absolutely convergent, and the time derivative of $\mathcal E^a$
is minus this current plus its spatial average. One can integrate
with velocity cutoffs and pass to the limit in all the following
identities. The source of $h$ cancels its current, giving
\[
 \tfrac12(Y^2)'=
 -\int \mathcal E^a w f\,dw\,dx/(2\pi)
 +\tfrac12\int \mathcal E^a h^2\partial_w(b_a^{-1})\,dw\,dx/(2\pi).
\]
Cauchy--Schwarz gives $\|\int |h|dw\|_{L^2_x}\le Y$.
Thus $\|\mathcal E^a\|_\infty\le C(Y+\|g_0\|_1)$ by Poisson,
and transport gives
$\int |w f|\le C_{g_0}(1+\int_0^\tau\|\mathcal E^a\|_\infty)$.
For $Z=1+Y^2+(\int_0^\tau\|\mathcal E^a\|_\infty)^2$ this implies
$Z'\le C_{g_0}(Z+a Z^{3/2})$. Bootstrap $a\sqrt Z\le1$
and use Gronwall on $[0,S]$, then take $a$ sufficiently small.
In particular
\begin{equation}\label{eq:layer-limit-uniform}
 \sup_{\tau\le S}\left(
 \|\mathcal E^a\|_{H^1_x}+a^{-1/2}\|h\|_{L^2_{x,w}}\right)\le C_{g_0,S}.
\end{equation}
Indeed $f$ now has a uniform integrable pointwise envelope in $w$.

\emph{Screening.}
For $k\ne0$ let $B_k(f)=(ik)^{-1}\int f_k\,dw$, and denote by
$\widehat{\ }$ the velocity transform with phase $e^{-i\xi w}$.
Integrate the free equation for $h$ with sources
$-\mathcal E^a P_a'-\partial_w(\mathcal E^a h)$. This gives
\begin{align*}
 \mathcal E_k^a&=B_k(f)-K_{a,k}*\mathcal E_k^a+R_k,\qquad
 K_{a,k}(u)=a^{-2}u e^{-|k|u/a},\\
 R_k(\tau)&=-\int_0^\tau u\widehat{(\mathcal E^a h)}_k(\tau-u,ku)\,du ,
\end{align*}
where all convolutions are causal. By Minkowski at fixed emission
time and velocity Plancherel with Jacobian $1/|k|$,
\[
 \|R\|_{L^2_\tau H^{1/2}_x}
 \le C S\int_0^S\|\mathcal E^a h\|_2\,d\tau
 \le C_{g_0,S}\sqrt a .
\]
The inverse of $1+K_{a,k}*$ is identity minus convolution by
$J_{a,k}=a^{-1}e^{-|k|u/a}\sin(u/a)$ by Laplace transformation.
Its norm on $L^2_\tau L^2_x$ is at most two. The mass of $J_{a,k}$
is $(1+k^2)^{-1}$, and
$\int_0^\infty u|J_{a,k}|du\le C a/k^2$.
The continuity equation for $f$ bounds $\partial_\tau B(f)$
in $L^\infty_\tau L^2_x$ by the uniform velocity envelope with
one moment. Therefore
\[
 \Big\|\mathcal E^a-\mathcal B(f)\Big\|_{L^2_\tau L^2_x}
 \le C_{g_0,S}\sqrt a,\qquad
 \mathcal B(f)_k=\frac{-ik}{1+k^2}\int f_k\,dw .
\]
Indeed the time difference in the convolution is bounded in
$L^2_x$ by $C u$ and $|J_{a,k}|\le a^{-1}e^{-u/a}$,
while the omitted past costs $C e^{-\tau/a}$.
Set all primitive zero modes to zero. Interpolating with the
uniform $H^1_x$ bound gives $o(1)$ in $L^1_\tau L^\infty_x$.

Finally $D(f-g)=-(\mathcal E^a-\mathcal E)g_w$, and
$\|\mathcal B(f-g)\|_\infty\le C\|f-g\|_1$ by the bounded
Green kernel derivative. Integrate along characteristics and
apply Gronwall since $\sup_{\tau\le S}\|g_w\|_1<\infty$.
This proves \eqref{eq:layer-limit-field}. Comparing characteristic
equations using the Lipschitz limiting field proves the flow claim.
\end{proof}
\end{theorem}

\subsection{The Gaussian bulk and a broad oscillatory residue}
Theorem~\ref{thm:cauchy-layer-limit} proves convergence in
$L^1_sL^\infty_x$ for the indicated fixed layer. For $M_\Theta$
the constant in the elliptic operator is $\Theta^{-1}$.
Theorem~\ref{thm:maxwellian-filament-release} allows an additional
$\partial_w p+q$ with $|p|+|q|\lesssim a\langle aw\rangle^{-4}$
and $|\partial_w p|\lesssim\langle aw\rangle^{-4}$, and gives
$O_S(a^{1/5})$ field error in $L^2_sL^\infty_x$. This distinction
allows a broad oscillatory residue of nonvanishing absolute mass.

\begin{theorem}[Maxwellian trapping limit and a velocity-resolved release test]
\label{thm:maxwellian-layer-limit}
Let $\Theta=1$ or $1/2$, $M(v)=(2\pi\Theta)^{-1/2}
e^{-v^2/(2\Theta)}$ on the normalized $2\pi$ circle times the
line and let $a\downarrow0$. In the unforced repulsive equations
$F_t+vF_x+EF_v=0$, $E_x=\int F\,dv-1$, $\langle E\rangle=0$,
suppose the smooth positive probability data at release take the form
\[
 F(0,x,v)=M(v)+a f_a(x,v/a).
\]
Assume $|f_a(x,w)|\le C\langle w\rangle^{-5}$, each datum has
integrable local velocity envelopes for first derivatives, and
$f_a\rightharpoonup g_0$ against continuous compactly supported
tests, with $g_0$ smooth real Schwartz. Then for any fixed $S>0$
\[
 U_a(s,x)=a^{-2}E(s/a,x),\qquad
 \sup_{s\le S}\|U_a(s)\|_{H^1_x}\le C_S,\qquad
 \int_0^S\|U_a-U\|_\infty\,ds=o(1),
\]
where the signed limiting evolution is
\begin{equation}\label{eq:maxwellian-layer-evolution}
 g_s+wg_x+Ug_w=0,\qquad
 U=-\partial_x(\Theta^{-1}-\partial_{xx})^{-1}\int g\,dw,
 \qquad g(0)=g_0.
\end{equation}
The scaled trajectories $(X,V/a)$ from every $(x,aw)$ converge
uniformly on this slab to the corresponding limiting trajectories,
uniformly in the labels. No uniform derivative bound on $f_a$ is
required. The hypothesis concerns the distribution at release,
without small high Sobolev norms.
\begin{proof}
Split $F(s/a,x,aw)/a=P_a+h+f$ with $P_a=M(aw)/a$,
$f$ the transport of $f_a$ and $P_a+h=:p$ the transport of $P_a$
by the full scaled flow. Existence and continuation on finite
intervals follow as in Theorem \ref{thm:cauchy-layer-limit}
by bounded acceleration and velocity envelopes. The limiting
kernel has bounded first derivative for its potential, giving
the same continuation argument for the signed system. The mass
of $g_0$ is zero by the tail bound.

The Gaussian logarithmic derivative is unbounded. Instead of
differentiating a quadratic polarization norm use
\[
 Y^2=\frac{2\Theta}{a^2}\int
 \left[p\log(p/P_a)-p+P_a\right]\,dx\,dw
 +\|U_a\|_2^2 ,
\]
with normalized spatial measure. Transport conserves $\int p\log p$.
The nonconstant part of $-\log P_a$ is $a^2w^2/(2\Theta)$.
Using the current equation for the mean-zero field therefore gives
\[
 \tfrac12(Y^2)'=-\int U_a w f\,dx\,dw .
\]
For fixed $a$ all integrals are justified by bounded displacement,
Gaussian tails of $p$ and the assumed envelope of $f$.
The scalar entropy dominates $(p-P_a)^2/(2(p+P_a))$, by
integrating the second derivative on the segment between the two
values. Since $\int(p+P_a)=2/a^2$, Cauchy--Schwarz gives
$\|h\|_1\le C Y$. Thus $\|U_a\|_\infty\le C(1+Y)$ by Poisson,
and $\int |wf|\le C(1+\int_0^s\|U_a\|_\infty)$ by transport.
Gronwall on $1+Y^2+(\int_0^s\|U_a\|_\infty)^2$ gives a uniform
bound. The velocity shift is now bounded independently of $a$.
Consequently $\sup_x\int(p+P_a)dw\le C_S a^{-2}$ and
$\sup(p+P_a)\le C/a$. The same scalar inequality yields
\[
 \left\|\int|h|dw\right\|_{L^2_x}\le C_S,\qquad
 \|h\|_{L^2_{x,w}}\le C_S\sqrt a.
\]
The transported $f$ retains a uniform fifth-power envelope.
This proves the asserted field bound.

The free density trace of the $h$ equation as in
Theorem \ref{thm:cauchy-layer-limit} gives for $k\ne0$
\[
 (1+K_{a,k}*)U_{a,k}=(ik)^{-1}\int f_k\,dw+R_k,\qquad
 K_{a,k}(u)=a^{-2}u e^{-\Theta k^2u^2/(2a^2)},
\]
\[
 R_k(s)=-\int_0^s u\widehat{(U_a h)}_k(s-u,ku)\,du.
\]
Minkowski and velocity Plancherel give
$\|R\|_{L^2_s H^{1/2}_x}\le C_S\sqrt a$.
The inverse is identity plus convolution with
$a^{-1}\mathcal R_k(u/a)$ where $\mathcal R_k$ is the physical
resolvent from Proposition \ref{prop:maxwellian-unit-resolvent}
or the proof of Proposition \ref{prop:maxwellian-prepared-pump}.
Its absolute zeroth and first moments before scaling are bounded
uniformly (for large modes directly by the Gaussian geometric
series). Its signed mass including the identity is
$(1+1/(\Theta k^2))^{-1}$ by evaluation at zero.
For $B_k=(ik)^{-1}\int f_k\,dw$ the continuity equation bounds
$\partial_s B$ in $L^\infty_s L^2_x$ uniformly. Extending $B$
by zero off the slab, translation by $u$ costs at most
$C_S\sqrt u$ in $L^2_{s,x}$. More precisely on each mode this
cost is bounded by $C_S\sqrt u\|B_k\|_{H^1(0,S)}$, so summing
squares after applying the modewise moment bounds gives
\[
 \|U_a-\mathcal B_\Theta f\|_{L^2_{s,x}}\le C_S\sqrt a,\qquad
 \mathcal B_\Theta f=-\partial_x(\Theta^{-1}-\partial_{xx})^{-1}
 \int f\,dw .
\]
Uniform spatial $H^1$ bounds give $o(1)$ in $L^1_s L^\infty_x$
by interpolation.

Transport $f_a-g_0$ passively by the limiting flow. The resulting
screened field tends to zero in $L^1_sL^\infty_x$. Indeed at each
time the position marginals tend weakly to zero by continuity of
the flow and tightness. Their densities are uniformly bounded
by velocity displacement, so their mean-zero primitive tends
uniformly to zero by approximation of interval indicators and
equicontinuity. Screening preserves this convergence by the
bounded potential kernel, and dominated convergence applies.
Compare actual and limiting paths on the same initial labels.
If the maximal position difference is $D(s)$, the two pushforwards
of $f_a$ have arc masses differing by at most $C_S D(s)$ by the
uniform position density of the limiting transport of $|f_a|$.
Their screened fields thus differ by at most $C_S D(s)$ as well.
The limiting field is Lipschitz, so integration of the path equations
and Gronwall prove both claims.
\end{proof}
\end{theorem}

\begin{theorem}[Trapping dynamics through a broad filamented Maxwellian release]
\label{thm:maxwellian-filament-release}
On the normalized $2\pi$ circle times the velocity line take
$M(v)=(2\pi\Theta)^{-1/2}e^{-v^2/(2\Theta)}$ with
$\Theta=1$ or $1/2$. Let $a\downarrow0$. Suppose the smooth
positive probability data for repulsive Vlasov--Poisson
$F_t+vF_x+EF_v=0$, $E_x=\int F\,dv-1$, $\langle E\rangle=0$
at release satisfy
\begin{equation}\label{eq:filament-release-data}
 a^{-1}F(0,x,aw)=P(w)+g_0(x,w)+r_0(x,w)+q_0(x,w),\qquad
 P(w)=a^{-1}M(aw).
\end{equation}
Here $g_0$ is fixed smooth real Schwartz of total mass zero and
$r_0=\partial_w p_0$, with
\[
 |r_0|\le C\langle aw\rangle^{-4},\qquad
 |p_0|+|q_0|\le Ca\langle aw\rangle^{-4}.
\]
The profiles are smooth with integrable local velocity envelopes for
first derivatives for each $a$. There is no uniform derivative
assumption. For every fixed $S<\infty$, writing $U(s)=a^{-2}E(s/a)$
and $V$ for the field of \eqref{eq:maxwellian-layer-evolution}
from $g_0$, one has
\[
 \|U-V\|_{L^2([0,S];L^\infty_x)}\le C_S a^{1/5}.
\]
In particular trajectories in $(x,v/a)$ converge uniformly on
the slab, including uniformly in initial labels. Constants may
depend on $C,S,g_0$. In physical variables a residual of the
form $a A(x,v)e^{iLv}$ plus conjugate is allowed for $L\gtrsim a^{-2}$
and $|A|+|\partial_v A|\lesssim\langle v\rangle^{-4}$.
\begin{proof}
All transport below uses $D=\partial_s+w\partial_x+U\partial_w$.
Write $f,r,q$ for the transports of $g_0,r_0,q_0$, and $P+h$
for that of $P$. Classical continuation for each $a$ follows from
mass and velocity envelopes as in Theorem \ref{thm:maxwellian-layer-limit}.
Denote the scaled flow from zero by $Z=(X,W)$.
Bootstrap on prefixes
\begin{equation}\label{eq:filament-flow-bootstrap}
 \|U-V\|_{L^2_s L^\infty_x}\le1,\qquad
 \sup\|\nabla Z\|\le K
\end{equation}
for a fixed large $K$. Velocity shifts are bounded independently
of $K$. Thus the envelopes on $r,q$ persist up to fixed factors,
$f$ has a uniform rapidly decreasing envelope and $h$ has a bound
$C_S\langle aw\rangle^{-4}$ by bounded displacement and $P'=M'(aw)$.
Constants below are independent of $K$ unless subscripted.

\emph{Time integrals of the field derivative on trajectories.}
For every trajectory $(Y,z)$ we show
\begin{equation}\label{eq:filament-signed-derivative}
 \sup_{t\le S}\left|\int_0^t U_x(s,Y(s))\,ds\right|
 \le C_S(1+a K\log(2/a))
\end{equation}
on the prefix. The $f,q$ densities are bounded. For $h,r$ split
with an even smooth cutoff $\chi(w-z)$ zero below distance one
and one above two. The near parts are bounded in density.
Let $J$ be the bounded mean-zero periodic primitive with derivative
the normalized point mass at zero minus one. Put $m(y)=\chi(y)/y$.
For $l=h,r$, differentiate
\[
 I_l(s)=\int J(x-Y)m(w-z)l(s,x,w)\,dx\,dw .
\]
Spatial integration is normalized throughout. The derivative of $J$
gives the far density at $Y$ minus its spatial average. The
remaining terms integrate $Jm'(U-U(Y))l$ and $Jm Dl$.
The first costs $C_S\|U\|_\infty$ since $m'$ is integrable.
Now $Dr=0$, $Dh=-UP'$, and
$\sup_z|\int m(w-z)M'(aw)dw|\le C$: on $|w-z|\le1/a$
subtract $M'(az)$ by oddness and use the bounded second derivative,
and outside use $|m|\le a$. Thus the source costs the same.
These identities follow also by regularizing $J$. Each of $h,r$
has zero total mass, so subtraction of the spatial average of
the far part costs only the bounded near part.

For $r$ change variables back to initial labels and integrate
$\partial_w p_0$ by parts. The $m'$ term costs $C_S a K$.
The derivative of $J$ costs at most $C_S a K\log(2/a)$ by
changing back to current coordinates, using volume preservation,
the shifted envelope, and
$\sup_z\int |m(w-z)|\langle aw\rangle^{-4}dw\lesssim\log(2/a)$.
The bound holds uniformly for mollifications. For $h$ we will use
$|I_h|\le C\|h\|_2$ by $m\in L^2$. We first establish
$\sup\|h\|_2\le C_S$ using only the field bootstrap.

\emph{An averaging estimate.}
On any subinterval $I=[s_0,s_1]$ of the prefix suppose
\[
 (\partial_s+w\partial_x)b=F+\partial_w G+P'(w)^2 y(s,x)
\]
with $y$ of zero spatial mean. Then, on nonzero modes,
\begin{equation}\label{eq:filament-averaging}
 \left\|\Pi\int b\,dw\right\|_{L^2_I H^{1/4}_x}
 \le C_S\big(\|b(s_0)\|_2+\|b\|_{L^2_I L^2}
 +\|F\|_{L^2_I L^2}+\|G\|_{L^2_I L^2}+\|y\|_{L^2_I L^2_x}\big).
\end{equation}
Here $\Pi$ removes the spatial average. For each $k\ne0$ add
$\lambda b$ to both sides with $\lambda=|k|^{1/2}$ and use
damped free transport. The initial term costs $C|k|^{-1/2}$
by Plancherel at frequency $ku$. For an ordinary source the
time convolution trace costs $C(|k|\lambda)^{-1/2}$ by
Cauchy--Schwarz in lag $u$ with weight $e^{-\lambda u}$,
then integrating in observation time and changing $ku$ to
frequency. The derivative source has the additional factor
$|k|u$ costing $C|k|/\lambda$ after halving the damping.
The last kernel has absolute time integral at most $C/|k|$
by scaling the Fourier transform of $M'^2$. These estimates
give \eqref{eq:filament-averaging} after square summation.

Apply this to $b=P'h$, with $y=-U$, $G=-UP'h$,
$F=UP''h$. The energy identity
$\frac12\partial_s\|h\|_2^2=-\int U\int P'h\,dw\,dx$
and \eqref{eq:filament-averaging} on a prefix bound
$\sup\|h\|_2^2$ by $C_S(1+\sup\|h\|_2)$ using the first
bootstrap alone. This completes \eqref{eq:filament-signed-derivative}.
For $a$ small depending on $K$ its right side is bounded independently
of $K$. In the variational equation $X''_\xi=U_x(s,X)X_\xi$
put $A(s)=\int_0^s U_x(u,X(u))du$ and use the variables
$X_\xi,X'_\xi-A X_\xi$. Their first-order system has coefficients
bounded by $C(1+|A|^2)$. Gronwall improves the second bootstrap
strictly upon fixing $K$ large and then $a$ small.

\emph{Averaging the broad population.}
Push the vector $(0,p_0)$ forward by $Z$, multiplying by its
Jacobian matrix, to obtain $(B_1,B_2)$ in current coordinates.
Volume preservation gives $r=\partial_x B_1+\partial_w B_2$
by testing, while $DB_1=B_2$. Both components cost $O_K(\sqrt a)$
in $L^\infty_s L^2_{x,w}$ by the primitive bound. Write
$\mathcal P$ for mean-zero spatial primitive after projection.
Thus $D_r=\mathcal P\int r\,dw=\Pi\int B_1\,dw$ has
$L^2_s H^{1/4}_x$ norm $O_K(\sqrt a)$ by
\eqref{eq:filament-averaging} with $F=B_2,G=-UB_1$.
The same estimate holds for $D_q=\mathcal P\int q\,dw$
by applying it to $q$ itself. Their spatial derivatives cost
$C_S/a$ in supremum by the envelopes. Using
$H^{1/4}\subset L^4$ in one dimension and
$\|D\|_\infty\lesssim\|D\|_4^{4/5}\|D_x\|_\infty^{1/5}$
for mean-zero periodic functions gives
\begin{equation}\label{eq:filament-broad-output}
 \|D_r\|_{L^2_s L^\infty_x}+\|D_q\|_{L^2_s L^\infty_x}
 \le C_K a^{1/5}.
\end{equation}

\emph{Screened comparison.}
Let $\phi$ be the limiting potential, $V=-\phi_x$, and put
$h_*=P'(w)\phi/w$, $d=h-h_*$, $y=U-V$.
Then $\int h_*dw=-\Theta^{-1}\phi$ and
\[
 Dd=-P'y+e,\qquad e=-(P'/w)\phi_s-U\partial_w(P'/w)\phi,
 \qquad \|e\|_{L^2_s L^2}+\sup_s\|h_*\|_2\le C_S\sqrt a .
\]
Indeed $P'/w=-aM(aw)/\Theta$. On every prefix,
\begin{equation}\label{eq:filament-energy}
 \sup_{u\le t}\|d(u)\|_2\le C_S(\sqrt a+\|y\|_{L^2([0,t];L^2_x)}).
\end{equation}
To see this repeat the preceding energy argument with $P'd$,
adding $P'e$ to the ordinary source and $\int de$ to the
energy derivative. With $Z_*=\sup_{u\le t}\|d(u)\|_2$ and
$Y=\|y\|_{L^2([0,t];L^2_x)}$ it gives
$Z_*^2\le C_S(a+Y(\sqrt a+Y+Z_*)+\sqrt a Z_*)$.

Poisson now reads $y=D_r+D_q+\mathcal P\int(f-g+d)dw$.
The contribution of $f-g$ in spatial supremum is bounded by
$C_S\int_0^s\|y\|_{L^2_x}du$ by transporting the difference with
source $-yg_w$. Free transport in the $d$ equation gives
\[
 (1+K_{a,k}*)y_k=(D_r+D_q+\mathcal P\int(f-g)dw)_k+R_k ,
 \qquad K_{a,k}(u)=a^{-2}u e^{-\Theta k^2u^2/(2a^2)},\quad k\ne0 .
\]
The initial $d$ and ordinary source $e$ after taking the field
trace cost $C_S\sqrt a$ in $L^2_s H^1_x$ by Plancherel and
Minkowski. The remaining source $-\partial_w(Ud)$ costs at most
$C_S\int_0^t\|U\|_\infty\|d\|_2ds$ in $L^2([0,t];H^{1/2}_x)$
by the trace estimate of Theorem \ref{thm:maxwellian-layer-limit}.
Thus $R$ in that norm costs at most
$C_S(\sqrt a+(\int_0^t\|d\|_2^2ds)^{1/2})$.
The modewise inverse is bounded on these spaces as in the cited
theorem. Using the $L^2_s L^2_x$ broad bounds before interpolation,
\eqref{eq:filament-energy} and Gronwall on $Y(t)^2$ yield
$Y(S)\le C_K\sqrt a$ on the prefix. In particular
$\|R\|_{L^2_s H^{1/2}_x}\le C_K\sqrt a$.

Finally the inverse also preserves $L^2_s L^\infty_x$ uniformly:
the resolvent kernels after scaling have summable absolute time
norms over nonzero modes, by the geometric series at large modes.
For the inverse applied to $R$ retain $|k|\le N=\lceil a^{-4}\rceil$
at cost $C_K\sqrt{a\log(2/a)}$ by Fourier Cauchy--Schwarz.
Its high part is the high part of $y$ minus the corresponding
inverse of the other sources. Each has $L^2_sL^\infty_x$ norm
at most $C_S N^{-1/2}/a$ by spatial Cauchy--Schwarz, since
$y$ and those sources have $L^2_sH^1_x$ norm at most $C_S/a$
by Poisson and the velocity envelopes, and the inverse is
bounded on this space. Together with \eqref{eq:filament-broad-output}
this proves the assertion and improves the first bootstrap, hence
closes by continuity. The limiting Lipschitz field transfers the
estimate to paths by Gronwall. For the example take the primitive
$A(x,aw)e^{iLaw}/(iLa)$ and assign the amplitude derivative to $q_0$.
\end{proof}
\end{theorem}

\subsection{Which signed inputs can we reach?}
Fix a Schwartz $G$ with $\operatorname{supp}\widehat G\subset(0,\infty)$.
For
\[
 g_0(x,w)=2\Re(e^{ix}G(w))
\]
Theorems~\ref{thm:echo-incoming-layer} and
\ref{thm:maxwellian-echo-layer} realize the screened evolution
by data \eqref{budget} with $a=\kappa\varepsilon$ for some
$\kappa>0$ depending on the design and $m$. On each fixed
$[0,S]$ the rescaled fields converge in $L^1_sL^\infty_x$ for
$P$ and in $L^2_sL^\infty_x$ for $M_1$. The corresponding paths
converge uniformly from common scaled labels. The design is fixed
before taking $\varepsilon$ small. We have no such general
assertion for arbitrary signed initial conditions.

The positive frequency support here refers to the
incoming coefficient in $w$. The original field-free coefficient
$Q_+$ in Section~\ref{sec:return} had negative support. It is the
conjugate mode that interacts with the positive second harmonic.
\begin{theorem}[A one-sided incoming trapping layer from smooth mean-zero perturbations]
\label{thm:echo-incoming-layer}
Fix an integer $\sigma\ge5$ and a complex Schwartz function $G$ on
$\mathbb R$ with $\widehat G(\eta)=\int G(w)e^{-i\eta w}\,dw=0$
for $\eta\le0$. Let $(g,\mathcal E)$ solve
\eqref{eq:layer-limit-system} from
$g_0=e^{ix}G(w)+e^{-ix}\overline{G(w)}$ on the normalized
$2\pi$ torus. Consider repulsive $F_t+vF_x+EF_v=0$,
$E_x=\int F\,dv-1$, $\int E\,dx=0$, $P=1/(\pi(1+v^2))$.
There is $\kappa>0$ depending only on $\sigma,G$ such that for
each fixed $S>0$ and all sufficiently small $\varepsilon>0$
there exist smooth positive data of spatial average $P$ with
$\|\langle v\rangle^2(F(0)-P)\|_{H^\sigma}\le\varepsilon$
and times $T_\varepsilon\to\infty$ for which, with $a=\kappa\varepsilon$,
\begin{equation}\label{eq:echo-incoming-limit}
 \int_0^S\|a^{-2}E(T_\varepsilon+\tau/a)-\mathcal E(\tau)\|_\infty
 \,d\tau\longrightarrow0 .
\end{equation}
The resulting solution $(F,E)$ is smooth through
$T_\varepsilon+S/a$ and $F$ stays strictly positive.
The field vanishes for an initial fixed fraction of $T_\varepsilon$.
In particular, particles starting at $(x,aw)$ at $T_\varepsilon$
follow the limiting trajectories from $(x,w)$ with $o(1)$ errors
in position and in velocity divided by $a$, uniformly through $S$.
There is no upper bound asserted for the preparation time, and
the limit concerns fields and trajectories, not strong convergence
of the filamented distribution.
\begin{proof}
\emph{Parameters and phase.}
Choose $p=8$, $Q_\pm=(1\pm iv)^{-p}$ and
$\beta=c_\sigma\varepsilon$ with the pump
$\beta(e^{ix}Q_++e^{-ix}Q_-)$ costing at most half the norm budget.
Take $a=\lambda_0\beta$ with a small fixed $\lambda_0>0$ and put
\begin{equation}\label{eq:incoming-symbol}
 A(v)=\lambda_0 G(v/a)/Q_-(v).
\end{equation}
We now hold $\varepsilon$ fixed and let $L\to\infty$, writing
$z=L^{-1/2}$ and $T=2L$. Use the field pulses
\eqref{eq:grid-prescribed-field} with parameter $z$ and time transforms
$A_{\ell,d}(v)=\int f_{\ell,d}(u)e^{i\ell uv}du$.
Use the base \eqref{eq:echo-grid-base} with $A$ in place of the
Gaussian symbol there, including conjugates. The base is small
uniformly in $\varepsilon$: $\|A\|_\infty+\|\widehat A\|_1\le
C_G\lambda_0$, since $Q_-^{-1}$ is polynomial and $a\le1$.
Fourier convolution therefore gives the required exponentially
weighted small sum of the $L^1$ norms of the base time profiles,
using $\|f_{\ell,d}\|_1=\|\widehat A_{\ell,d}\|_1/(2\pi)$.
All higher weighted Schwartz bounds are finite for fixed
$\varepsilon$ at any prescribed fixed spatial radius if $\lambda_0$
is small enough: in differentiating powers of $A$, a fixed
number of factors absorbs the derivatives and weights at cost
polynomial in the power times a constant allowed to depend on $a$.

\emph{The terminal rows.}
We spell out the extension of Lemma \ref{lem:echo-grid-inverse}
needed here. Include $d=2k$ in the output set and use variations
at $(k+1,d)$ for this entire enlarged set, including $(2,2)$.
All these input centers are strictly before $2$.
For $I(y,v)$ the real base phase, the logarithm identity is
\[
 e^{-iI(y,v)}=\frac{1+A(v)e^{2iy}}{1+\overline{A(v)}e^{-2iy}} .
\]
Thus the leading pump output vanishes except for $(1,2)$,
where it equals $Q_- A$. The diagonal inverse still divides by
$-iQ_-d/(k+1)$. This accounts for all words with the variation
alone, including the early rows $d\le k$. Now take a varied signed
label $(\ell,e)$ of defect $q=\ell-e$ accompanied by at least one
base entry. If the base frequencies sum to $j$ (possibly zero),
the output is $k=\ell+b+j$, $d=e+j$,
$b=\pm1$. Such terms require $d/k>1$ and $d/k>e/\ell$,
because the final bracket otherwise vanishes or is excluded.
After diagonal inversion the new defect $q+b+1$ lies between
$q$ and zero for every such term, since $q+b<0$.
This includes the new terminal rows. The marked coefficient
\eqref{eq:echo-grid-marked} is unchanged, since it uses only the
ordering with respect to time one. On a fixed finite defect strip,
its sum after inversion costs at most $C\|A\|_\infty$ in the
exponentially weighted norm \eqref{eq:echo-grid-estimate} with
no velocity derivatives: expand the logarithm and the exponential
in the spatial Fourier algebra with the extra factor $2+|j|$.
The bounded multiplier $Q_b/Q_-$ preserves the estimate.
For derivatives the terms differentiating a coefficient have
finite constants at fixed $a$, and the same undifferentiated
contraction controls the highest derivative. The Neumann argument
of the lemma therefore gives the same inverse on the enlarged
set with arbitrary fixed Schwartz orders and a small radius loss.
In particular $\lambda_0$ need not depend on derivative bounds
of the narrow symbol.

\emph{Prescribing the density through release.}
Start the prescribed flow with
$F^0=P+\beta(e^{ix}Q_++e^{-ix}Q_-)$. Use the expansion of
Proposition \ref{prop:echo-grid-prescribed-expansion} separately
on the background and pump, replacing the pump prefactor $z$ by
$\beta$. This separation follows directly from the word formula
\eqref{eq:grid-scaled-brackets}: the initial labels $b=0$ and
$b=\pm1$ have separate absolutely convergent majorants, and
the factor $z$ for the latter is outside the integral. Thus for
the pump take one extra order before dividing by $z$.
The background and the field subtraction $-ikE_k$ start at $z^2$.
The sole zeroth order density in positive modes is in $k=1$,
with profile in $x'=t-2L$ given by
\begin{equation}\label{eq:incoming-invisible}
 \int e^{-ix'v}\beta Q_- A\,dv=a^2\widehat G(ax').
\end{equation}
It vanishes throughout $[0,T]$, including all derivatives there.

Fix $m=\sigma+4$ and $N>2(m+1)+2$. Successively for $j=1,\ldots,N$
cancel the entire order $z^j$ discrepancy $\rho^0_k-ikE_k$
for $0<d\le2k$. The newest time profiles enter only by the
marked leading pump operator multiplied by $\beta$, by
\eqref{eq:grid-leading-symbol} and its marked version.
The remaining profiles are Schwartz and exponentially summable,
with finite defect width. Use the enlarged inverse on their
negative divided by $\beta$. The field subtraction uses the
earlier order $j-2$ and its time cutoff may be removed with a
rapidly small error. These steps are finite: starting with width
zero one may replace a previous bound $D$ by $2+(N+2)D$ at
each step by the defect sum and the diagonal shift. Reserve
finitely many decreasing radii between four and one, spending
a positive margin for each expansion, inversion and Fourier
conversion. Choose $\lambda_0$ small for all these widths and
radii before fixing $\varepsilon$. The higher coefficients,
including losses of $1/\beta$, need only be finite, since their
positive powers of $z$ can subsequently be made arbitrarily small.
This yields $O_\varepsilon(z^{N+1})$ residual on $[0,T]$ in
the norms $G_j$, $0\le j\le m$, of Lemma \ref{lem:echo-chord-control},
using a smaller radius to put the time supremum inside the sum.
Higher time seminorms are finite as well. The finite width puts
all force centers a fixed fraction of $L$ from zero and $2L$.
The bounds \eqref{eq:chord-control-small} follow by integrating
the pulse profiles, with the zeroth bound small by our base choice.
Apply the lemma to $ikE_k-\rho^0_k$. The mean-zero correction
is $O_\varepsilon(L^{m+1}z^{N+1})=o_L(1)$ with four velocity
weights and $\sigma$ derivatives. Taking $L$ large gives positivity,
the remaining Sobolev budget and the exact prescribed field through
$T$ by linearity of prescribed transport. Here and below $o_L(1)$
is at fixed $\varepsilon$.

\emph{The full state at release.}
Trace $(x,v)$ at $2L$ backwards. Uniformly in $(x,v)$,
\[
 V_0=v+O_\varepsilon(L^{-1}),\qquad
 X_0=x-2Lv+I(x-Lv,v)+o_L(1).
\]
Indeed the force integral is $O_\varepsilon(1/L)$, and all
positive-order terms cost $o_L(1)$ in the position integral
$\int_0^{2L}sE(s,X_s)\,ds$. Within the base window of radius
$L^{1/10}$ around $L$ the position differs from the free backward
path by $O_\varepsilon(L^{1/10}/L)+o_L(1)$ since only later forces
enter. Replacing the position there is valid by the integrated
spatial derivative bounds. Replacing $s/L$ by one and removing
the cutoff now gives the claimed phase by the transform convention.

The correction is negligible in $L^1$ by volume preservation.
The initial envelopes admit integrable local derivative bounds,
so replacing $V_0$ by $v$ costs $o_L(1)$ in $L^1$.
In the negative pump $e^{-ix+2iLv}e^{-iI(x-Lv,v)}$ only the
harmonic two of the phase factor survives weakly, by the
Riemann--Lebesgue lemma and the absolutely summable logarithmic
construction. Its coefficient is $A$; the positive pump gives
the conjugate. Thus the probability measures at release converge
weakly as $L\to\infty$ to the density
\begin{equation}\label{eq:incoming-coarse}
 P(v)+a\left(e^{ix}G(v/a)+e^{-ix}\overline{G(v/a)}\right).
\end{equation}

\emph{Continuation.}
For fixed $\varepsilon$ continue the true solutions for $S/a$
physical time units. On this fixed interval the characteristic
existence argument of Theorem \ref{thm:cauchy-layer-limit} applies.
Uniformly in $L$ the released densities are bounded by
$C_\varepsilon\langle v\rangle^{-2}$ by the bounded velocity
shift. Subsequent bounded displacement gives uniform spatial
density bounds and hence uniformly Lipschitz fields in space.
The fields are also equicontinuous in time. Restricting velocities
initially to $|v|\le R$ bounds the displacement over a time
increment $h$ by $(R+C_{\varepsilon,S})|h|$, so the change in
mass of each spatial interval is bounded by the density bound
times the lengths swept out at its endpoints plus $O_\varepsilon(1/R)$
for the omitted tail. Take mean-zero primitives. Every uniform
subsequential field limit therefore transports \eqref{eq:incoming-coarse}
by convergence of flows on compact sets and tightness. It solves
Poisson's equation by weak convergence and equals the unique
classical field for \eqref{eq:incoming-coarse}: any such Lipschitz
flow with smooth initial density gives a continuous spatial density
by dominated convergence, hence a $C^1$ spatial field and classical
transport. Uniqueness follows from the local characteristic
contraction. Thus convergence is uniform for fixed $\varepsilon$.

\emph{Smoothness across release.}
Fix all preparation parameters. Positivity propagates by transport.
To prove time smoothness despite the Cauchy tail, take any compact
interval $J\Subset(0,\infty)$ and rescale from physical time zero:
\begin{equation}\label{eq:incoming-physical-dilation}
 f_r(s,x,w)=rF(rs,x,w/r),\qquad V_r(s,x)=r^2E(rs,x),
 \qquad r\in J,\quad 0\le s\le1 .
\end{equation}
Classical continuation is available through $\max J$. Substitution
gives transport with velocity $w$ and force $V_r$, with
$\partial_xV_r=\int f_r\,dw-r^2$ and zero mean force.
Every mixed $r,x,w$ derivative of the initial family is bounded
in the norm $\|u\|_*=\sup_{J,x,w}\langle w\rangle^2|u|$.
Indeed dilation differentiates the rational profiles by powers
of $v\partial_v$, preserving their decay, and the correction is
Schwartz by Lemma \ref{lem:echo-chord-control}.

Here are details justifying parameter differentiation. Start with
$V^0=0$, transport the initial family by $V^j$ to get $f^{j+1}$,
and take the mean-zero Poisson primitive to get $V^{j+1}$.
Each iterate has mass $r^2$ and is positive, so all forces are
uniformly bounded. Bounded velocity shifts propagate the weighted
supremum, hence bound $V_x^j$ uniformly. The differentiated transport
equations now bound $f_x^{j+1},f_w^{j+1}$ in the same norm by
Gronwall, uniformly in $j$. Differences of successive transports
have source $-(V^j-V^{j-1})f_w^j$, and the primitive maps the
weighted norm to the uniform norm. Thus successive differences
are bounded by a constant times the time integral of the preceding
difference, giving factorial convergence to the unique solution.

For $n\ge1$ let $M_n^j(s)$ sum the weighted norms of all order
$n$ derivatives of $f^j$ in $r,x,w$. Induct on $n$, retaining
the first spatial and velocity bounds just proved. Every order
$n$ force derivative is bounded by $C_n(1+M_n^j)$ by the primitive,
including differentiation of $r^2$. In the transport commutator
the top force derivative multiplies only $f_w^{j+1}$. One force
derivative multiplying an order $n$ distribution derivative is
already bounded for $n\ge2$ by induction, and the streaming
commutator preserves order. Consequently for $j\ge1$,
\[
 M_n^{j+1}(s)\le C_n+C_n\int_0^s
 (M_n^j(u)+M_n^{j+1}(u))\,du .
\]
The first iterate is free. Taking finite running maxima over
iterates and applying Gronwall gives uniform bounds at each order.
All constants here may depend on $J$ and the fixed data.
On compact velocity sets the equation also bounds one $s$ derivative
of each such derivative. Compactness and the weighted tails therefore
pass all $r,x,w$ derivatives to the limit and through the density
integral. By \eqref{eq:incoming-physical-dilation} at $s=1$,
$E(r,x)=r^{-2}V_r(1,x)$ is smooth, and so is $F$ by characteristics.
The initial force-free interval covers time zero.

Choose $L$ so large that the field error on this last interval is
at most $a^3$ and $L\ge a^{-2}$. Theorem \ref{thm:cauchy-layer-limit}
now gives \eqref{eq:echo-incoming-limit} as $\varepsilon\to0$.
Comparison with the limiting Lipschitz force proves the trajectory
assertion. The construction may depend on $S$.
\end{proof}
\end{theorem}

\subsection{Selecting a narrow band in the Gaussian echo}
For the Gaussian take $\delta=c_m\varepsilon$, $a=\lambda\delta$,
$L=\delta^{-2}$ and $\tau=L^{1/10}$. Let $C_j(v/\delta)$ denote
the Fourier coefficients of the phase factor in
\eqref{eq:narrow-grid-exit}. At release a contribution from the
negative pump has phase
\[
 (j-1)x+\big((2-j)L+3(j-1)\tau\big)v .
\]
For $j=2$ choose $C_2(y)=A(y)e^{-3i\tau\delta y}$, with
$A(y)=\lambda G(y/\lambda)/\overline{Q(0)}$. The residual delay
disappears. The surviving coefficient in $F/a$ is $G(w)$ up to
$O(a\langle aw\rangle^{-4})$ from replacing $Q(aw)$ by $Q(0)$.
For $j\ne2$ the frequency $\xi_j=a((2-j)L+3(j-1)\tau)$ has
magnitude at least $c_\lambda(1+|j|)/a$ for large $L$. Write
\[
 b_j(w)e^{i\xi_j w}=\partial_w\left(\frac{b_j(w)e^{i\xi_j w}}{i\xi_j}\right)
 -\frac{b'_j(w)e^{i\xi_j w}}{i\xi_j}.
\]
The geometric series bounds the amplitudes and one derivative by
$C_\lambda e^{-c|j|}\langle aw\rangle^{-4}$. Summing gives precisely
the primitive and small remainder required for the filament estimate.

\begin{proposition}[A narrow Maxwellian grid with prescribed incoming trace]
\label{prop:maxwellian-narrow-grid}
Let $M$ be the centered normalized Gaussian of temperature
$\Theta=1$ or $1/2$, on the normalized $2\pi$ circle times the
line. Put $\delta=L^{-1/2}$, $\tau=L^{1/10}$, $T=2L-3\tau$.
Let $G$ be complex Schwartz with $\widehat G(\xi)=\int e^{-iw\xi}G(w)dw$
supported in $(0,\infty)$. Fix an arbitrarily large exponent $P$
and a spatial radius $R>0$. For sufficiently small fixed
$\lambda>0$ and all sufficiently large $L$, prescribe the exact
repulsive Vlasov--Poisson field of $M(1+2\delta\cos x)$ until $\tau$
and then a real mean-zero force ${E^{\rm pr}}$, zero before $L/C$ on the
late interval. Write $F^{E^{\rm pr}}$ for transport of those data by the
concatenated force. For any preassigned small $\theta>0$ one may
take $\lambda$ sufficiently small that
\[
 L\int_\tau^T\sum_j e^{R|j|}|{E^{\rm pr}}_j|\,dt\le\theta,\qquad
 \int_\tau^T\sum_{k\ne0}e^{R|k|}|k|
 \left|\int F^{E^{\rm pr}}_k(t,v)\,dv-ik{E^{\rm pr}}_k(t)\right|dt\le L^{-P}.
\]
With $a=\lambda\delta$ the distribution at $T$ satisfies
\eqref{eq:narrow-grid-exit} below, where $Q$ is the linear
scattering coefficient of mode one of the cosine datum,
$Q(0)=M(0)$. Define
\[
 A(y)=\lambda G(y/\lambda)/\overline{Q(0)},\qquad
 e^{-iI(x,y)}=\frac{1+A(y)e^{2ix}}{1+\overline{A(y)}e^{-2ix}}
\]
with the real small branch. Uniformly in $x,v$,
\begin{equation}\label{eq:narrow-grid-exit}
 F^{E^{\rm pr}}(T,x,v)=M(v)+2\delta\Re\left[
 e^{-ix+2iLv}\overline{Q(v)} e^{-iI(x-Lv,v/\delta)}
 \right]_{x\ \mathrm{replaced\ by}\ x+3\tau v}
 +O(\delta^2\langle v\rangle^{-4}).
\end{equation}
In the construction one can instead use
$A(y)e^{-3i\tau\delta y}$ in $I$ and in the base array,
with the same estimates. The latter choice is used for release at $T$.
\begin{proof}
We adapt the ordered grid of Proposition
\ref{prop:maxwellian-algebraic-revival} with offset variable
$\delta(t-cL)$, retaining the terminal equations. Use the
early expansion there through any fixed degree $J$.
For clarity, the amplitude series proof of Proposition
\ref{prop:finite-time-spatial-radius} applies to the Gaussian
cosine at either temperature by its initial Fourier bound,
using the unit-temperature substitution in the proof of
Proposition \ref{prop:maxwellian-compensated-entrance}. The only
screening input is the exponentially integrable diagonal inverse
of Proposition \ref{prop:maxwellian-unit-resolvent} or
\ref{prop:maxwellian-prepared-pump}. At time $t\le\tau$ the
amplitude disk $c/(1+t)^2$ gives exponential spatial and velocity
strips of fixed widths, with spatial width arbitrarily large
fixed. In gliding coordinates the flow differs from identity
by $O(|\delta|)$ there by integrating the exponentially decaying
field. Composition gives Gaussian bounds with any smaller decay
exponent. The Taylor coefficients of the field at fixed order
are exponentially decreasing in time by Cauchy on this disk,
with a polynomial time factor absorbed by reducing the exponent.
Thus, as in the cited early expansion, at $\tau$ the gliding data are
\[
 M+\sum_{j=1}^J\delta^j\sum_{|b|\le j}e^{ibz}Q_{j,b}(v)
 +O((C\delta(1+\tau)^2)^{J+1}+e^{-c\tau})
\]
in smaller fixed strips with a Gaussian velocity bound.
Here the coefficients are their infinite-time limits, obtained
by integrating the gliding equation at fixed degree, and
$Q_{1,1}=Q$, $Q_{1,-1}=\bar Q$ with no other first-order term.
The force correction to the linear profile contains $M'$, hence
$Q(0)=M(0)$. At fixed order two and above the coefficients are
bounded independently of $\tau$ by their exponential convergence.
In particular the error after the linear profile alone is $O(\delta^2)$.
The remainder after large $J$ costs arbitrarily little even after
integration in time and summation with the stated radius, since
the late backward flow in gliding coordinates moves by a small
constant in space and $O(1/L)$ in velocity on an enlarged spatial
strip, by the integrated force bound with a radius margin.

\emph{Scaled word estimates.}
Use positive labels $(\ell,e)$ with $0<e<2\ell$ and bounded
$|\ell-e|$, and their conjugates. The late force is
\[
 {E^{\rm pr}}_\ell(t)=\delta^3\sum_e f_{\ell,e}(u)
       \chi(u/L^{1/10}),\quad u=\delta(t-eL/\ell),\qquad
 A_{\ell,e}(y)=\int f_{\ell,e}(u)e^{i\ell uy}du ,
\]
with the smooth cutoff of \eqref{eq:grid-prescribed-field}.
Take symbols uniformly Schwartz in $y$ summed with exponential
spatial weights, allowing fixed radius losses as in
\eqref{eq:echo-grid-estimate}. Use degree-zero entries
$i(-1)^{j+1}A(y)^j/j$ at $(2j,2j)$ and their conjugates,
and variations of size $O(\delta)$ in these seminorms.
The optional modulation has uniformly bounded seminorms since
$\delta\tau=o(1)$. The weighted integral of the base profiles
is $O(\lambda)$: Fourier $L^1$ of $G(y/\lambda)$ is invariant
under dilation and modulation and the Fourier algebra bounds
the powers by a geometric series. This smallness suffices
independently of the higher seminorms. Bounded defects put the
supports a fixed fraction of $L$ from both endpoints.

For each nonempty word with output $k>0$, $d=\sum e_i$,
put $X=\delta(kt-dL)$ and $w=(X-\sum\ell_i u_i)/\delta$.
In \eqref{eq:grid-scaled-brackets} the bracket after division
by $L$ is now
\[
 H_i+\delta V_i,\qquad V_i=X-ku_i-\sum_{j>i}\ell_j(u_j-u_i).
\]
The time Jacobian leaves exactly these normalized brackets.
Use the tie domains \eqref{eq:grid-tie-domain}, with the last
restriction $u_r\le X/k$ at a coincident observation. Normalize each density
profile by writing it as $\delta h(X)$ with symbol
$\int h(X)e^{iXy}dX/(2\pi)$. In particular the Fourier factor in
$h$ is $\delta^{-1}\widehat Q_{j,b}(w)$, using $M$ at degree zero.
The field subtraction in this convention costs $\delta^2$.
For $M$ the first bracket is exactly $\delta^2 w$,
so the entire homogeneous contribution starts at order two.

We detail uniformity in this scaling. For each fixed number of
nonbase insertions and marked $\delta V_i$ factors, the normalized
profiles are uniformly Schwartz in $X$, after extracting the
explicit powers. Indeed translate all offsets by $c_i X/d$,
$c_i=e_i/\ell_i$. The domain then does not depend on $X$,
and neither does $w$, since $\sum\ell_i c_i=d$. This handles
derivatives even at a boundary at coincidence. For moments use
$|X|\le\delta|w|+\sum|\ell_i u_i|$. After differentiation bound
one offset integral by changing to $w$ at cost
$\delta/|\ell_i|$, canceling the normalization, and use a
supremum for that insertion. Other insertions use their integrable
envelopes. All $w$ moments are integrable by exponential decay.
The loss of ordering at the selected insertion is harmless:
the remaining base insertions split into a bounded number of ordered
blocks with common envelope, giving the factorial sum as in
\eqref{eq:grid-base-cancellation}. Unmarked base brackets are
bounded by $|b|$ plus the sum of the finitely many nonbase
defects. Polynomial factors in label sum and length are absorbed
by fixed spatial margins and the factorial. This proves the
seminorm bounds also for multilinear differences.

For precision on truncation, on the actual time domains discard
lengths and total absolute labels above $C_N\log L$ to accuracy
$O(L^{-N})$ in density supremum at a reduced radius. This follows
from \eqref{eq:grid-ordered-majorant} with $|b|\le J$ in the
constant, since the ordered absolute profile integrals are
unchanged by rescaling. The complex backward-flow justification
of that series uses just the integrated force bound and the early
analytic strips. Distinct centers are now separated by at least
$(C_N\log L)^{-2}$, much larger than $L^{-2/5}$ in center units.
The domain replacements therefore cost arbitrarily small powers
by the Fourier mismatch exactly as in the grid proof, and the
free terms are exponentially small after $\tau$. Terms with more
than a fixed number of variations are bounded by the same ordered
majorant with an auxiliary small multiplier on the variations
divided by $\delta$. To truncate marked brackets at any fixed
accuracy, on the retained domain
$|V_i|\le \delta |w|+C L^{1/10}\log L$.
Replace their explicit $\delta$ by a complex parameter of radius
$L^{-1/5}$. The base factorial sum costs at most a fixed constant
times $\exp(C_J L^{-1/5}\delta |w|)$, absorbed by Fourier decay
(the finitely many varied insertions cost only polynomials).
Taylor truncation thus gains a factor $L^{-3/10}$ per order.
In retained homogeneous words first extract $\delta^2w$.
The preceding uniform fixed-degree seminorm bounds allow removal
of the cutoffs, by reserving additional moments, and dropping
higher fixed degrees. In particular to estimate the integrated
error to any prescribed power one may take all these truncations
sufficiently far first, paying even the crude factor $2L$ on
supremum remainders. Each retained normalized profile costs only
its $L^1_X$ norm divided by $k$ in time integral.

\emph{Inversion including the terminal rows.}
In the finite expansion the leading map is $\delta\mathcal P_0$
of \eqref{eq:grid-word-centers}--\eqref{eq:grid-leading-symbol}
with the pump values replaced by $Q(0),\bar Q(0)$. Indeed at
unmarked first degree the last bracket kills a coincidence with the observation,
and Fourier transformation gives $Q_b(\delta y)$ times the
product of the symbols. Replacing this by $Q_b(0)$ costs
$O(\delta)$ in every Schwartz seminorm on the product by the
mean value theorem and an extra moment. This error estimate also
holds for variations. All other contributions are at least
quadratic by the bracket and initial powers.

On $0<d\le2k$ the base output is zero except at $(1,2)$,
where the symbol is $\overline{Q(0)}A$. This is the logarithm
identity of Theorem \ref{thm:echo-incoming-layer}. The derivative
on these rows has a right inverse with a small spatial radius
loss for each fixed defect width. Indeed use the varied labels
$(k+1,d)$ including $(2,2)$. The diagonal is
$-i\overline{Q(0)}d/(k+1)$ and all marked terms with base entries
require $d/k>1$ and $d/k>e/\ell$. Thus for signed source defect
$q=\ell-e$ the target defect after inversion is $q+b+1$
between $q$ and zero. Formula \eqref{eq:echo-grid-marked} and
the Neumann series of Lemma \ref{lem:echo-grid-inverse} apply
as in that theorem, with constant pump ratios. The undifferentiated
bound needs only small $\|A\|_\infty$ and derivatives fall on
fixed smooth coefficients. This avoids division by a decaying
Gaussian on the scaled line.

If the error relative to the indicated leading target is
$O(\delta^p)$ in the symbol norms, $p\ge2$, add the negative
right inverse of that error divided by $\delta$. The change
apart from its leading derivative costs
$O(\delta^2\delta^{p-1}+\delta(\delta^{p-1})^2)$ by the
multilinear bounds above. This argument can use the exact
$\delta$-dependent truncated maps. The new residual is
$O(\delta^{p+1})$. Defects stay bounded through finitely many
steps since each retained word has bounded initial mode and
boundedly many varied entries, with base defects zero. Choose
all truncation orders first, then bound the defect widths
recursively by summing the varied widths and initial label bound
and adding one for inversion. Reserve finitely many radii above
$R+2$ and choose $\lambda$ small after those choices.
The leading target is invisible up to $T$: its density is
proportional to $\widehat G(\lambda X)$, or with the optional
modulation to $\widehat G(\lambda(X+3\tau\delta))$, and
$X\le-3\tau\delta$ in mode one. This proves the required
integrated bound.

\emph{Exit.}
Trace backwards at $T$ from $(x,v)$, writing $x'=x+3\tau v$.
The gliding velocity at $\tau$ is $v+O(\delta^2)$ and the
gliding position is
$x'-2Lv+I(x'-Lv,v/\delta)+O(\delta)$.
Indeed all variations cost $O(\delta)$ in the time-weighted
force integral. At a base insertion of offset $u$ the backward path
differs from free by $O(\delta(1+|u|))$ by integrating the
later base forces with their first offset moments and the
variations with the full horizon. Replacing the position in
the base force and replacing $t/L$ by one then cost $O(\delta)$
by the same moments with one label weight. Fourier inversion
gives the displayed phase. Substitution in the early gliding
expansion proves \eqref{eq:narrow-grid-exit}.
\end{proof}
\end{proposition}

\begin{theorem}[Maxwellian incoming trapping layers from small smooth echoes]
\label{thm:maxwellian-echo-layer}
On the normalized $2\pi$ circle times the velocity line fix
$\Theta=1$ or $1/2$, $M=(2\pi\Theta)^{-1/2}e^{-v^2/(2\Theta)}$,
an integer $\sigma\ge5$ and a complex Schwartz function $G$
with $\widehat G(\xi)=\int e^{-iw\xi}G(w)\,dw$ supported in
$(0,\infty)$. There exist fixed $c_\sigma,\lambda>0$ such
that for all sufficiently small $\varepsilon>0$ the unforced
repulsive equations
\[
 F_t+vF_x+EF_v=0,\qquad E_x=\int F\,dv-1,\qquad \langle E\rangle=0
\]
have smooth positive data with
$\langle F(0)\rangle_x=M$ and
$\|\langle v\rangle^2(F(0)-M)\|_{H^\sigma}\le\varepsilon$.
Put $\delta=c_\sigma\varepsilon$, $L=\delta^{-2}$,
$\tau=L^{1/10}$, $T=2L-3\tau$, $a=\lambda\delta$.
The classical solution has
\[
 |E_1(0)|=\delta+o(\delta),\qquad
 \int_\tau^T\|E(t)\|_\infty dt\le C\delta^2,\qquad
 \left\|a^{-2}E(T+s/a)-V(s)\right\|_{L^2([0,S];L^\infty_x)}
 \le C_S a^{1/5}
\]
for every fixed $S>0$, where
\[
 g_s+wg_x+Vg_w=0,\qquad
 V=-\partial_x(\Theta^{-1}-\partial_{xx})^{-1}\int g\,dw,\qquad
 g(0,x,w)=2\Re(e^{ix}G(w)).
\]
The positions and velocities divided by $a$ in the velocity
component only, launched at $T$ from $(x,aw)$, converge uniformly
in the labels and $s\in[0,S]$ to the corresponding screened paths.
Constants may depend on the fixed profile, temperature and regularity.
\begin{proof}
Use the modulated option of Proposition \ref{prop:maxwellian-narrow-grid}.
We explain the application of the Maxwellian correction argument
since the time profiles and, at unit temperature, the early
linearization differ from the revival construction.

\emph{Preparation estimates.}
Fix a correction order $m\ge100+\sigma$. In the proofs of
Lemma \ref{lem:maxwellian-reflected-chord}, Lemma
\ref{lem:maxwellian-correction-bands} and Proposition
\ref{prop:maxwellian-positive-preparation}, the late prescribed
force enters through an arbitrarily large fixed spatial strip,
$L$ times the integrated strip norm sufficiently small and
absence up to $L/(3\log^2 L)$ after the early field has ended.
These follow from the narrow grid (the finitely many defect
widths are fixed before $L$). In detail the bounds on the
late gliding displacement in the reflected lift use
$\int_\tau^T(1+t)\|{E^{\rm pr}}(t)\|_{\rm strip}dt\le3\theta$.
The velocity displacement and $\partial_t\partial_z X_t$
after $\tau$ cost $C\theta/L$ by integration from $\tau$.
The chord expansions use Green kernels bounded by $3L$
on late insertions and their endpoint derivatives bounded by one.
These are integrated against the same strip majorant, with
no time derivative on a late insertion. The spatial bandwidth
argument uses these displacement and first variation bounds
on subintervals, including the small complex velocity strip
of width $c/L$. Its phase bound follows by the same analytic
integral equation there since the free spatial shift is at most
$3c$. Thus time widths of order $\sqrt L$ in the pulse profiles
do not consume a power in those estimates.

For completeness the early strip bounds and the reflection at
unit temperature can be obtained as follows. Write
\[
 A_0(v)=\int_0^\infty e^{-\Theta u^2/2+iuv}du,\quad
 D_0(v)=1+\Theta^{-1}(1+iv A_0(v)),\quad K(v)=-i A_0(v)/D_0(v).
\]
These are the free cosine transform, its dielectric denominator
and the integrated force coefficient, by integration by parts
and the diagonal resolvent. The denominator and inverse are
bounded on a small strip by Propositions
\ref{prop:maxwellian-unit-resolvent} and
\ref{prop:maxwellian-prepared-pump}. The positive real part of
$A_0$ on the real axis and its uniform asymptotic $i/v+O(v^{-2})$
there and on smaller strips give $|K|\asymp\langle\Re v\rangle^{-1}$
on a strip. With star denoting reflected conjugation, the initial
velocity in early gliding coordinates obeys
\[
 W=v-\delta(e^{iz}K+e^{-iz}K^*)+\mathcal R,\qquad
 \|(1+iv)\mathcal R\|\le C\delta^2
\]
in the exponential Fourier measure norm of the reflected lemma.
Indeed the early series used in Proposition
\ref{prop:maxwellian-narrow-grid} gives for the nonlinear field
remainder and its first time derivative
$C\delta^2(1+t)^4e^{-(r+ct)|j|}$ in mode $j\ne0$,
with $r$ fixed arbitrarily large. For the derivative use the
current on the same disk by shifting velocity in the Gaussian
gliding integral as in \eqref{eq:compensated-kick}.
Subtract the free linear integrand in the backward velocity
integral. After extracting $e^{ij(z+tv)}$ its amplitude and
one time derivative have integrated norm $O(\delta^2)$ by the
early displacement bounds; integration by parts in that exponential
pays the factor $v$, including the exponentially small linear tail.
This is the weighted remainder used in the involution construction.
The analytic phase of $K^*/K$ has the same bounds there by the
nonvanishing strip and the asymptotics (the ratio tends to one
at both ends). The early gliding Gaussian and its derivatives
have strip bounds with $e^{-c'(\Re v)^2}$ for fixed $c'>0$.
Enlarging the constant in the velocity cutoff $C_0\sqrt{\log L}$
pays every fixed Gaussian tail loss in the lift. Its independent
Gaussian smoothing still has width $\delta$.

Consequently the estimates \eqref{eq:reflected-R} and
\eqref{eq:reflected-H} hold by that proof, including the exact
mean projection and the reflected Fourier tail estimate.
In particular the correction to the prescribed density has norm
at most $C\delta^{-1}$ times the discrepancy in the linear
solve of Proposition \ref{prop:maxwellian-positive-preparation}.
The nonlinear corrections use its same bands $L^{50}i^4$
and polynomial multilinear bounds, with constants in the
powers of $L$ independent of the grid accuracy. Choose the
initial discrepancy power $P$ sufficiently large for $m$ in
that proof, then the required fixed radii and smallness and
finally $\lambda$. The narrow-grid estimate directly gives
the required integrated density norm with one label weight.
The ordered-tree sum through $\lfloor\sqrt{L/\log L}\rfloor$
and the last velocity cutoff of that proposition thus give
exactly mean-free initial correction $h$ and force correction $u$
with
\[
 \|\langle v\rangle^4h\|_{C^m}+
 \int_0^T\|u\|_{C^m}dt\le L^{-m},\qquad |h|\le M/4
\]
and integrated absolute field defect $\le e^{-c\sqrt{L\log L}}$.
For the positivity step the minimum of $M$ on the correction
support $|v|\le3C_0\sqrt{\log L}+1$ is still bounded below by
a fixed inverse power. Take $c_\sigma$ small enough for the
cosine to cost half the norm budget. The corrected data then
have all required initial properties.

\emph{True release.}
Lemma \ref{lem:maxwellian-chord-stability} applies by its proof
with these same bounds. Specifically the diagonal kernel becomes
$-u e^{-\Theta k^2u^2/2}$ with uniformly integrable inverse
correction by the cited resolvents. The nonconstant gliding
input and the velocity shift have the same $O(\delta)$ majorants,
so at exponential time weight $A\delta$ their operator cost
is $C/A$ by the chord estimate. The Jacobian error costs
$C(\delta+\theta/(LA\delta))$. The small nonanalytic perturbations
are covered by the unchanged $C^2$ bounds above. Hence the defect
beats the $e^{2A\sqrt L}$ comparison cost.

We use also the pointwise conclusion of the flow comparison in
that proof. For the corrected prescribed and true fields the
integrated difference is exponentially small, and the integral
of $u$ is at most $L^{-m}$. The backward flow of the original
prescribed field has derivative at most $CL$ on subintervals
by its weighted first variation bound and determinant one.
Variation of constants along the true paths therefore gives
backward endpoint difference $O(L^{1-m})$ plus an exponentially
small term. Velocity displacements are bounded, so at $T$
the true distribution differs from $F^{E^{\rm pr}}$ by
$O(L^{-90}\langle v\rangle^{-4})$ including the initial correction.
This proves also the intervening integral estimate.

Expand the phase in \eqref{eq:narrow-grid-exit} into coefficients
$C_j(y)$ of $e^{ijx}$, using the modulated $A$ there.
Then $C_2(y)=A(y)e^{-3i\tau\delta y}$ with $A$ unmodulated.
The other coefficients, after subtracting the constant one
from $C_0$, are uniformly Schwartz with exponential summability
in $j$ by the geometric series, including one derivative.
In the negative pump term the $j$th phase gives
\[
 e^{i(j-1)x+i[(2-j)L+3(j-1)\tau]v}\bar Q(v) C_j(v/\delta).
\]
At $j=2$ this yields precisely $e^{ix}G(w)$ in $F/a$,
$w=v/a$, up to $O(a\langle aw\rangle^{-4})$ by the mean
value theorem on $\bar Q(aw)$ and rapid decay of $G$.
For $j\ne2$ the frequency in $w$ has magnitude
$\ge c_\lambda (1+|j|)/a$. The amplitudes in $F/a$ and their
first $w$ derivatives are bounded by
$C_\lambda e^{-c|j|}\langle aw\rangle^{-4}$.
Divide each such term by $i$ times its signed frequency to
form $p_0$. The derivative falling on the amplitude instead
costs $O(a\langle aw\rangle^{-4})$ after summation. Add the
conjugates and put this error and the exit remainder divided
by $a$ into $q_0$. This verifies \eqref{eq:filament-release-data}
and all its bounds. Theorem \ref{thm:maxwellian-filament-release}
now proves the conclusions.
\end{proof}
\end{theorem}

\subsection{Transfer of the dispersion test}
Convergence of fields along trajectories does not by itself give
convergence of the dispersion functions. The pole approaches the
velocity axis in physical units. Writing $\zeta=az$ gives, for
a perturbation $a g(x,v/a)$, the exact cancellation
\[
 \int\frac{a\bar g(v/a)}{(az+iv)^2}\,dv
 =\int\frac{\bar g(w)}{(z+iw)^2}\,dw .
\]
The following estimates treat the displaced bulk and, for the
Gaussian, the broad remainder on compact contours in $\Re z>0$.
\begin{lemma}[Reading the physical frozen dispersion function through the layer]
\label{lem:layer-penrose-transfer}
Use Theorem \ref{thm:echo-incoming-layer} on $[0,S]$. Write
$\bar F(t,v)$ and $\bar g(\tau,w)$ for spatial averages, $a=\kappa
\varepsilon$. For any compact set $Q\subset\{\operatorname{Re}z>0\}$
one may choose the preparation time in that theorem so that,
uniformly on $[0,S]\times Q$,
\begin{equation}\label{eq:layer-penrose-transfer}
 1+\int\frac{\bar F(T_\varepsilon+\tau/a,v)}{(az+iv)^2}\,dv
 =2+\int\frac{\bar g(\tau,w)}{(z+iw)^2}\,dw+o(1).
\end{equation}
A zero on the left means an exponentially growing first spatial
harmonic for the physical homogeneous equilibrium obtained by
freezing the average at that time, with exponent $az$.
\begin{proof}
For a homogeneous state $M$, the linearized distribution for
unit field and phase $e^{\zeta t+ix}$ is $-M'/(\zeta+iv)$.
Poisson and integration by parts give $1+\int M/(\zeta+iv)^2=0$.
All required velocity derivatives are integrable for the smooth
solutions here, by the finite-time characteristic bounds.

First keep $\varepsilon$ fixed. The weak release convergence to
\eqref{eq:incoming-coarse} in the proof of Theorem
\ref{thm:echo-incoming-layer} and convergence of the corresponding
flows on compact sets give convergence against
$(az+iv)^{-2}$ uniformly in $\tau,z$. Indeed the tests composed
with the limiting flow form a compact family on each compact
set of labels, and the initial tails are uniformly tight with
bounded tests at fixed $a$. Choose the preparation length large
enough for error below $a$ as well as the field tolerance there.
This step uses the construction and does not infer distribution
convergence from field convergence.

For the coarse evolution insert \eqref{eq:layer-limit-split} and
the decomposition preceding it. The Cauchy term is
$(1+az)^{-2}$ by the Laplace representation and
$\widehat P(t)=e^{-|t|}$. Changing variables $v=aw$ in the other
two terms cancels the two powers of $a$ in the denominator.
The polarization $h$ contributes $O_Q(\sqrt a)$ by
\eqref{eq:layer-limit-uniform} and Cauchy--Schwarz.
The transported $f$ converges to $g$ in $L^\infty_\tau L^1$
by the last transport comparison in the proof of Theorem
\ref{thm:cauchy-layer-limit}. This proves \eqref{eq:layer-penrose-transfer}.
\end{proof}
\end{lemma}

\begin{lemma}[Quantitative dispersion transfer through a filamented Maxwellian layer]
\label{lem:maxwellian-layer-dispersion}
Let $F$ solve the unforced repulsive system on the normalized
$2\pi$ circle times the velocity line, with release at time $T$
satisfying \eqref{eq:filament-release-data} and all hypotheses
of Theorem \ref{thm:maxwellian-filament-release} at temperature
$\Theta\in\{1,1/2\}$. Let $g$ solve
\[
 g_s+wg_x+Vg_w=0,\qquad
 V=-\partial_x(\Theta^{-1}-\partial_{xx})^{-1}\int g\,dw,\qquad
 g(0)=g_0 .
\]
Write bars for spatial averages. For each fixed $S<\infty$,
compact $Q\subset\{\Re z>0\}$ and integer $m\ge0$,
\begin{equation}\label{eq:maxwellian-layer-dispersion}
 \sup_{\substack{0\le s\le S\\z\in Q}}
 \left|\partial_z^m\left[
 1+\int\frac{\bar F(T+s/a,v)}{(az+iv)^2}\,dv
 -\left(1+\Theta^{-1}+\int\frac{\bar g(s,w)}{(z+iw)^2}\,dw\right)
 \right]\right|\le C_{S,Q,m}\sqrt a .
\end{equation}
The constant also depends on the fixed data bounds.
In particular this holds for the same data and release time as
the construction of Theorem \ref{thm:maxwellian-echo-layer}.
\begin{proof}
First take $m=0$. By the Laplace representation the contribution
of the unperturbed physical Maxwellian is
$\int_0^\infty u e^{-azu-\Theta u^2/2}\,du=\Theta^{-1}+O_Q(a)$.
In the remaining terms set $v=aw$ and use the decomposition
$F/a=P+h+f+r+q$ in the proof of Theorem
\ref{thm:maxwellian-filament-release}. The test on the last four
terms is $K_z(w)=(z+iw)^{-2}$. Both $K_z$ and its velocity
derivative are bounded by $C_Q\langle w\rangle^{-2}$.
The proof of that theorem gives, with $U,V$ the scaled and
limiting fields and $Z_s=(X_s,W_s)$ the scaled flow from release,
\[
 \|U-V\|_{L^2_s L^2_x}+\sup_s\|h(s)\|_2\le C_S\sqrt a,\qquad
 \sup_s\|\nabla Z_s\|_\infty+\sup_s\|W_s-w\|_\infty\le C_S .
\]
Indeed the first estimate uses the broad field bounds before
spatial interpolation, followed by \eqref{eq:filament-energy}
and the bound for $h_*$. Thus $h$ costs $O_Q(\sqrt a)$ by
Cauchy--Schwarz. Transport of $f-g$ with source $-(U-V)g_w$
gives $\sup_s\|f-g\|_1\le C_S\sqrt a$ since
$\int|g_w|dw$ is uniformly bounded. The transported $q$ is
$O_S(a)$ pointwise, sufficient by integrability of the test.

For $r$ use the primitive at release, not its absolute mass.
With normalized spatial integration, volume preservation yields
\[
 \int r(s,x,w)K_z(w)\,dx\,dw
 =-\int p_0(x,w)K_z'(W_s(x,w))\partial_w W_s(x,w)\,dx\,dw .
\]
The boundary term vanishes by the velocity envelopes. The right
side costs $O_{S,Q}(a)$ by bounded displacement and the uniform
flow derivative bound. This proves the estimate, and Cauchy's
formula on a slightly enlarged compact set gives every fixed
derivative. The exit decomposition in the proof of Theorem
\ref{thm:maxwellian-echo-layer} verifies precisely these hypotheses.
\end{proof}
\end{lemma}
\section{Loss of frozen stability and repeated field returns}\label{sec:returns}
We work first in \eqref{screen}. A velocity shear converts one
spatial harmonic into both a mean and a second harmonic. These
terms will serve different purposes. The mean changes the dispersion
relation, and the second harmonic gives a test for a field return.
\subsection{Measuring a return independently}
For a one-sided input sent through a sine impulse consider
$f=2\Re(e^{ix}P_0(w-K\sin x))$, $\widehat P_0$ supported in
positive frequencies. With $J_j$ the coefficients of $e^{iz\sin x}$,
for $\eta>0$ we have
$\widehat f_k(\eta)=J_{1-k}(K\eta)\widehat P_0(\eta)$.
In particular $\widehat f_2=-\widehat{\bar f}$ there. Choose
$\widehat P_0=-C J_1(K\eta)\chi(\eta)$ with $\chi$ nonnegative
and supported where $J_1$ does not vanish. The screened dispersion
function $2+\int_0^\infty u e^{-zu}\widehat{\bar f}(u)\,du$
has a simple positive zero for $C$ large by strict monotonicity.
Independently the free charge in mode two is
$-\widehat{\bar f}(2s)$ and pairs nontrivially with a test in
positive time.

Lemmas~\ref{lem:layer-cubic-shear}--\ref{lem:layer-exit-flat}
and Theorem~\ref{thm:echo-penrose-loss} justify this experiment
with a self-consistent impulse. The auxiliary packet is itself a
first harmonic. After cancellation of the linear and quadratic
completed impulses, the cubic term gives a sine kick of size
$B\lambda^3=K$ at velocity scale $B$. Taking the real cube
root $\lambda=(K/B)^{1/3}$ and truncating at fast times
$\pm D$, $D=B^{1/100}$, the velocity remainder after rescaling
costs $O(B^{-1/3}D^7)=o(1)$ on bounded labels. The local exit profile alone gives no control on
the field generated by the departing packet. If the subsequent absolute impulse
stays below $\eta_0$ up to fixed time $S$, the slow positions differ
from free positions by at most $S\eta_0$. For speeds $\gtrsim B$
write $e^{-2iX}=(-2i\dot X)^{-1}\partial_s e^{-2iX}$.
Two integrations on the test and one derivative of the reciprocal
speed cost $O(B^{-2}(1+\eta_0))$ per fast label.
In \eqref{eq:layer-exit-profile} the first fast term has
height $O(B|\lambda|)$ on a velocity interval of length $O(B)$.
Hence the total absolute mass of the fast terms is
$O(B^2|\lambda|)=O(B^{5/3})$, and their tested contribution is
$O(B^{-1/3})$. The remainder can be made $O(B^{-2})$ in $L^1$. Thus arbitrarily small impulse
contradicts the nonzero test, even while the dispersion contour
remains separated from zero.

\subsection{Producing a sine impulse from a first harmonic}
A fast packet must first pass the particles we want to displace.
The completed impulse can vanish even when the transient field
is large. We compute the first surviving contribution and then
control the evolution across the pulse.
\begin{lemma}[A cubic first harmonic from velocity-gapped packets]
\label{lem:layer-cubic-shear}
On the normalized circle use $B=-\partial_x(1-\partial_{xx})^{-1}
\int dw$. There exists a complex $G\in C_c^\infty(\mathbb R\setminus\{0\})$
with the following property. Define
$f_1=2\operatorname{Re}(e^{i(x-tw)}G(w))$, $E_j=Bf_j$ and for $j=2,3$
\[
 (\partial_t+w\partial_x)f_j=-\sum_{l=1}^{j-1} E_l\partial_w f_{j-l},
\]
with zero incoming free profiles at minus infinity. For a particle
initially at rest at $x$ define $q_1''=E_1$, $q_2''=E_2+E_1' q_1$
with zero incoming displacement and velocity, where field primes
denote spatial derivatives and all fields are evaluated at $(t,x)$.
Then
\[
 q_1'(+\infty)=q_2'(+\infty)=0,\qquad
 \int_{\mathbb R}(E_3+E_2' q_1+E_1' q_2+E_1''q_1^2/2)\,dt=\sin x .
\]
Here primes on displacements denote time derivatives.
\begin{proof}
Each gliding profile $f_j(t,x+tw,w)$ is uniformly smooth on fixed
compact velocity support off zero, and every field is Schwartz
in time. Indeed free traces decay by velocity integration by parts,
and at each successive order the gliding source is rapidly decreasing
with all derivatives since differentiation costs only time powers.
The same trace bound holds after multiplication by any fixed
smooth velocity weight in nonzero spatial modes.

First take real even $G$, write $H=\widehat G$ with negative
Fourier sign and let $J''=H$ with $J$ Schwartz (the velocity gap).
Use $a=-i/2$, $c=-2i/5$. The positive first field coefficient
at order one is $aH$. At order two the positive second density
coefficient and field coefficient are
\[
 D(t)=-\int_0^\infty b H(t-b)H(t+b)\,db,\qquad cD(t).
\]
Indeed free Duhamel at terminal velocity frequency zero inserts
$-2ib aH(t-b)$ and samples $H(t+b)$. The quadratic velocity
is $-(3/10)\sin(2x)\int (J')^2$ by
$\int HJ=-\int(J')^2$ and $\int D=\tfrac14\int(J')^2$,
the latter by setting $r=t-b,z=t+b$ and integrating twice.
The linear velocity vanishes.

We show that the first Fourier coefficient of the cubic velocity
is nonzero. Take
\[
 H(t)=A(t/R)(\cos t+\cos 2t)
\]
where $A$ is nonnegative even Schwartz with compactly supported
smooth Fourier transform and $A(0)>0$ (square a real even
band-limited Schwartz function). For large $R$ the inverse transform
has the required gap. Put $I=\int JD$. Then
\[
 R^{-3}I\longrightarrow \tfrac1{16}
 \int_{b>0} b A(t-b)A(t+b)A(t)\,db\,dt>0.
\]
Indeed in $J$ replace each carrier $\cos(nt)$ by
$-\cos(nt)/n^2$ with $O(R^{-1})$ error in the scaled Schwartz
envelopes by the smooth multiplier $-1/w^2$ on these bands.
After dilation only the two equal unit frequencies paired with
the opposite double frequency survive by oscillatory integration.

Write $f_{j,k}$ for the spatial coefficients and $C_1=\int f_{3,1}dw$.
Integrate the third transport equation divided by $iw$ in time
and velocity. The temporal boundary terms vanish by the trace
bound, and integration by parts gives
\[
 \int C_1 dt=i\iint w^{-2}
 [cD f_{1,-1}+\bar a H f_{2,2}+aH f_{2,0}]\,dw\,dt
 =i(-c-4\bar a)I+O(R)=\tfrac85 I+O(R).
\]
For detail, the first weighted trace is $-J$. In the other two
terms integrate $J''$ twice by parts. For $k=0,2$,
\[
 \partial_t^2 f_{2,k}=-k^2w^2 f_{2,k}
 +(\partial_t-ikw)S_k,\qquad S_k=-(E_1\partial_w f_1)_k .
\]
The first term supplies $-4I$ for $k=2$. Move the time
derivative off $S_k$ and integrate its velocity derivative by
parts onto the weight. All resulting weighted first-order traces
are bounded uniformly by the uniform $L^1$ bound on $G$, and
$J,J',H$ have bounded envelopes on scale $R$, giving $O(R)$.

In the orbit correction $E_2' q_1$ contributes $2ic\bar a I$.
The contribution of $E_1' q_2$ is $-i\bar a c I+O(R)$ by
integrating $H=J''$ twice onto $q_2$ (its mean is zero).
Products involving only $H,J$ cost $O(R)$. Thus the first
coefficient is
\[
 (8a/5+ic\bar a)I+O(R)=-3iI/5+O(R).
\]
Reflection makes the velocity odd, with only modes one and three.

To isolate mode one, superpose copies with time signals
$d^{5/3} H(dt)$ for $d=1,100$, spatially translated by
$\pi/6,-\pi/6$ respectively. Their cubic velocities before
translation coincide. Indeed the scaling $f(t,x,w)\mapsto
d f(dt,x,w/d)$ multiplies the field by $d^2$ and velocity by
$d$, and the extra amplitude factor $d^{-1/3}$ enters cubically.
Their third harmonics cancel and their first harmonics add.
Cancel the sum of their quadratic second coefficients by adding
a translated real multiple of $A(10000t/R)\cos(10000t)$,
using the nonzero quadratic formula and arbitrary doubled phase.

Here is why the separate impulse calculations add. Take $R$
so large that the positive frequency bands around
$1,2,100,200,10000$ have widths below $1/100$.
No pair from distinct copies sums to zero with either sign,
and no triple sums to zero except within one of the first two
copies. All integrated coefficients obey this frequency rule.
For clarity, the first-order signals, including velocity-weighted
traces and $J$, retain their bands. Second-order density terms
are integrals of products of two first signals at shifted times
as in the formula for $D$, also for complex inputs using conjugates.
Their temporal Fourier supports lie in the pair sums by truncating
the delay and passing to the limit in tempered distributions
(the two opposite shifts give rapid decay in the delay).
For the integrated third density at either positive mode divide
by $ikw$ as above and move two time derivatives from the
first field onto the second distribution. This leaves only
products of second density and first signals or three first
signals, just as in the displayed calculation. The orbit terms
reduce likewise by moving two derivatives onto $q_2$.
This proves the rule including the absence of a mixed constant
quadratic impulse. Finally rescale the combined input by a real
cube root to normalize the first sine coefficient.
\end{proof}
\end{lemma}

\begin{proposition}[A self-consistent sine kick at the incoming edge]
\label{prop:layer-incoming-shear}
Let $P_0(x,v)=2\operatorname{Re}(e^{ix}P(v))$ with $P$ Schwartz
and $\widehat P=0$ on $(-\infty,0]$, and fix $K\in\mathbb R$.
For $B\to\infty$, $D=B^{1/100}$, there exist additional one-sided
Schwartz first harmonics $p_B$ such that on the normalized
$2\pi$ circle times the line the signed solution of
\[
 g_\tau+v g_x+E g_v=0,\qquad
 E=-\partial_x(1-\partial_{xx})^{-1}\int g\,dv,\qquad
 g(0)=P_0+p_B
\]
has characteristic map at time $2D/B$ given by
\[
 (x,v)\longmapsto(x,v+K\sin x)+o(1)
\]
locally uniformly. At that time the distribution converges locally
uniformly to $P_0(x,v-K\sin x)$. The same trajectory limit holds
in the iterated sense for smooth positive Cauchy-background data
of Theorem \ref{thm:echo-incoming-layer}, first sending $\varepsilon$
to zero at fixed $B$ with velocity divided by $a=\kappa_B\varepsilon$,
elapsed physical time $2D/(Ba)$ and initial time $T_\varepsilon$.
No field convergence after the kick is claimed.
\begin{proof}
Use $t=B\tau-D,w=v/B$, dividing distribution by $B$ and field
by $B^2$. Write $\lambda=(K/B)^{1/3}$ with real cube root.
In these variables add at $-D$ the first harmonic with coefficient
$\lambda e^{iDw}G(w)$ from Lemma \ref{lem:layer-cubic-shear},
cutting its velocity transform by $\chi(\eta/D)$ with $\chi$
smooth, zero through $1/4$ and one from $1/2$ onward.
Undo the scaling to define $p_B$. The cutoff error before undoing
scaling is $O_N(D^{-N})$ in every fixed Schwartz seminorm by
rapid decay of the shifted transform on the discarded region.

Use $f^a=\sum_{j=1}^3\lambda^j f_j$ from the lemma on $[-D,D]$.
The true solution differs initially in $L^1$ by
$O_N(D^{-N})+O(B^{-2})$, by rapid past decay of the higher
gliding profiles and the slow component mass scaling. With
$\mu=B^{-1/3}$ the approximate velocity derivative has $L^1$
norm $O(\mu D)$ and the transport defect has $L^1$ norm
$O(\mu^4 D)$ by the uniform gliding bounds. Transport the
difference by the true flow and use the bounded screened kernel.
Gronwall with exponent $O(\mu D^2)$ gives uniform field error
$O(B^{-2}+\mu^4 D^2)$ taking $N$ large. The resulting position
and velocity errors against the approximate flow are respectively
$O(D^2)$ and $O(D)$ times this bound by the twice-integrated
trajectory equation, absorbing $O(\mu D^2)$ since the approximate
field has spatial derivative $O(\mu)$. Both are $o(B^{-1})$.

For bounded original velocity the free displacement in fast
coordinates is $O(D/B)$. Relative to the orbit from rest it
changes the velocity increment by $O(\mu D^2/B)$ by the same
absorption. On the rest orbit expand position through cubic order
with coefficients $q_1,q_2$ and the double primitive of the cubic
integrand of the lemma. Truncating the past at $-D$ costs
$O_N(D^{-N})$ by Schwartz decay. On this interval the coefficients
are bounded by $C D^{2j}$ at order $j$, by induction.
Taylor's formula through order three in the acceleration thus
leaves $O(\mu^4 D^6)$ uniformly, hence $O(\mu^4 D^7)=o(B^{-1})$
in velocity after the same absorption. The omitted future
coefficient integrals decay faster than every power of $D$.
The lemma now gives velocity increment $\lambda^3\sin x+o(B^{-1})$
and position change $o(1)$, proving the forward assertion.

The inverse flows converge locally uniformly as well. For each
compact set of terminal labels, choose a bounded velocity cylinder
whose limiting shear image contains it in its interior.
Uniform convergence on the closed cylinder gives the same inclusion
for large $B$ by degree (homotope along short displacements on the
boundary), and uniform continuity of the inverse shear gives
convergence. The uncut fast datum vanishes there initially by the
gap, and the cutoff error remains negligible after scaling back.
Transport proves the distribution assertion. The physical claim
follows from the trajectory conclusion of Theorem
\ref{thm:echo-incoming-layer} for each fixed design.
\end{proof}
\end{proposition}

\subsection{The post-pulse average and the return of charge}
The zero of the dispersion relation persists under a small change
of the average. To bound the field from below, assume instead that
the accumulated impulse stays small. Then the free second harmonic
test remains nonzero, which contradicts the assumed field bound.
\begin{proposition}[An unstable average and its compulsory second harmonic]
\label{prop:layer-shear-average}
Fix $K\ne0$ and any $L>0$. There is a one-sided slow component
$P$ as in Proposition \ref{prop:layer-incoming-shear} for which
the spatial average $m$ of the limiting kicked profile
$f(x,v)=2\operatorname{Re}(e^{ix}P(v-K\sin x))$ is real,
even, Schwartz, with every velocity moment zero. As a homogeneous
signed equilibrium of $g_t+vg_x+E g_v=0$ with
$E=-\partial_x(1-\partial_{xx})^{-1}\int g\,dv$ on the normalized
$2\pi$ circle times the line, it has zero
Hamiltonian and a smooth growing mode of rate $\gamma>L$ with
nonzero first field harmonic. For the field $E^{\rm fr}$ extracted
from $f(x-tv,v)$ let $E^{\rm fr}_{[2]}$ denote the sum of the
two modes $\pm2$. Then
\[
 \int_0^\infty t\|\partial_x E^{\rm fr}_{[2]}(t)\|_\infty dt
 =-\frac25\int_0^\infty\eta\widehat m(\eta)\,d\eta>\frac45.
\]
This concerns the free evolution of the limiting slow component.
It does not assert convergence to $m$ in the self-consistent system.
\begin{proof}
Let $J_n(z)$ be the $n$th Fourier coefficient of $e^{iz\sin x}$.
For $\eta>0$ the negative incoming mode vanishes in velocity
Fourier variables, so
\[
 \widehat f_k(\eta)=J_{1-k}(K\eta)\widehat P(\eta),\qquad
 \widehat f_2(\eta)=-\widehat m(\eta).
\]
Here reflection and translation by $\pi$ give real coefficients
and $J_{-1}=-J_1$. Choose $\widehat P=-C J_1(K\eta)\chi(\eta)$
with $\chi$ nonnegative nonzero smooth compactly supported inside
a positive interval where $J_1(K\eta)\ne0$, possible since
$J_1'(0)=1/2$. The mean transform is thus real nonpositive and
even by reality, vanishing near zero. Fourier differentiation
gives the moments and zero field gives the energy claim.

For a potential $e^{\gamma t+ix}$ the linearized equation
requires distribution coefficient $i m'(v)/(\gamma+iv)$.
The screened equation asks for
\[
 2=\int\frac{i m'(v)}{\gamma+iv}\,dv
 =-\int_0^\infty\eta e^{-\gamma\eta}\widehat m(\eta)\,d\eta
\]
by Laplace integration. Choose $C>0$ large enough that the
right side exceeds two at $L$. Continuity and decay give the
claimed root, and taking real parts gives a real growing mode.
Finally the free second density coefficient is
$-\widehat m(2t)$, giving field $-(4/5)\widehat m(2t)\sin(2x)$.
Changing variables proves the displayed identity and the strict
inequality follows from the dispersion relation at the positive root.
\end{proof}
\end{proposition}

\begin{lemma}[Flat moments and arbitrary order at the cubic kick exit]
\label{lem:layer-exit-flat}
In the construction of Proposition \ref{prop:layer-incoming-shear}
write $b_B$ for the full exit state, $u_B$ for its passively carried
slow component and $p(x,v)=P_0(x,v-K\sin x)$. Write $O(B^{-\infty})$
for bounds by every fixed inverse power as $B\to\infty$, with
constants allowed to depend on the input and the orders.
Then $u_B=p+O(B^{-1/5})$ in each Schwartz seminorm and
\[
 \int v^n u_B(x,v)\,dv=O(B^{-\infty})\quad\text{in every } C^k_x
 \quad(n\ge0).
\]
With $D=B^{1/100}$, $\lambda=(K/B)^{1/3}$, in any fixed
Schwartz seminorm and to any accuracy $O(B^{-M})$, for all
sufficiently large fixed $J$ one has
\begin{equation}\label{eq:layer-exit-profile}
 b_B-u_B=\sum_{j=1}^J B\lambda^j
 A_{j,D}(x-Dv/B,v/B)+O(B^{-M}).
\end{equation}
The $A_{j,D}$ are uniformly smooth for each fixed $j$, supported
in a fixed compact velocity set off zero, with spatial frequencies
$|k|\le j$. The first profile has zero spatial average.
\begin{proof}
Work first on $[-D,D]$ in the fast variables $(t,x,w)$ of
Proposition \ref{prop:layer-incoming-shear}. Continue the zero
incoming Duhamel recursion from Lemma \ref{lem:layer-cubic-shear}
to $J$, calling the sum $f^a$. Indeed, at each fixed order
the earlier fields decay rapidly with all derivatives by velocity
integration by parts, so the new gliding source does too, even
after polynomial time factors. Integration gives the asserted
gliding profiles $A_{j,t}$ and the higher ones decay rapidly at
minus infinity. With $\mu=B^{-1/3}$, the defect is
$O_J(\mu^{J+1}D)$ in $L^1$, and the field $V$ of $f^a$ has
every fixed spatial derivative $O_J(\mu)$.

Transport the slow component in fast coordinates $B^{-1}P_0(x,Bw)$ by $V$,
calling the result $a$. For fixed initial $w_0$, the position
map $x_0\mapsto X_t$ is a diffeomorphism with derivative
$1+O_J(\mu D^2)$. In rescaled time $(t+D)/D$ and velocity
$y=Dw$ the acceleration has bounded spatial derivatives
$O_J(D^2\mu)$. Consequently the flow and the inverse in the
position variable have bounded positive-order derivatives in
$x_0,y_0$ of every fixed order on this fixed slab.
Writing $Y_t=D W_t$ for rescaled final velocity, the transported
moment of order $n$ equals
\[
 B^{-2}D^{-n}\int
 \left.\frac{Y_t^n P_0(x_0,v_0)}
 {\partial_{x_0}X_t}\right|_{X_t=x,\ y_0=Dv_0/B}dv_0 .
\]
Split the two spatial exponentials in $P_0$ off their velocity
factors. The multipliers of $P(v_0),\overline{P(v_0)}$ have
all fixed derivatives in $x,y_0$ bounded by $C\langle y_0\rangle^n$.
Expand at $y_0=0$ to arbitrary order. All polynomial terms vanish
by flatness of $\widehat P$ at zero, leaving arbitrary powers of
$D/B$ by Schwartz decay. In particular the slow component field is
$O(B^{-\infty})$ throughout this approximate evolution.

The combined approximation $a+f^a$ has velocity derivative
of $L^1$ norm $O_J(\mu D+B^{-1}+DB^{-2})$ by the flow bound.
Its integrated defect for the full equation is
$O_J(D^2\mu^{J+1})+O(B^{-\infty})$.
The initial cutoff and omitted past terms are rapidly small.
Transporting the error by the true field and using the bounded
screened kernel gives this same error bound in $L^1$ by Gronwall
with bounded exponent. The true slow component separately differs
from $a$ by at most this order by the same transport estimate.

For clarity, upgrading to any fixed seminorm loses at most a
fixed polynomial in $B$ independent of $J$. The true weighted
suprema with any fixed velocity weight are $O(\mu)$ by bounded
mass $O(\mu)$ and displacement $O(D\mu)$ in $w$.
Thus in $(x,y)$ the force gradient is $O(D^2\mu)$ by the
elliptic equation. First derivatives of transported data have
polynomial bounds by the first variation equation. At order
$m\ge2$, the $m$th spatial derivative of the force uses at most
$m-1$ distribution derivatives by the same equation, giving
polynomial bounds inductively by the linear flow variation
equations. This applies also to the separately transported
components, with polynomial costs for the change of variables.
For the approximate profiles the corresponding bounds follow
directly from free shifts and the flow of $V$. Interpolate the
$L^1$ error with these bounds (first insert weights by splitting
the velocity tail, then use local Sobolev interpolation).
Taking $J$ sufficiently large proves \eqref{eq:layer-exit-profile}
and transfers the moment assertions after rescaling.

Finally in original coordinates the approximate exit map on
$(x_0,v_0)$ is the sine shear plus
$O_J(B^{-1/5}\langle v_0\rangle)$ with the same bounds for
every fixed positive derivative. Here are details of the rates.
For $v_0=0$ the cubic Taylor remainder in velocity is
$O_J(B\mu^4D^7)$ as in Proposition \ref{prop:layer-incoming-shear}:
in the fixed rescaled slab the force polynomial and its
derivatives of parameter order $i=1,\ldots,4$ cost $O_J(D^2)$
for $|\lambda'|\le|\lambda|$, so the fourth flow derivative
costs $O_J(D^8)$, also after any fixed spatial differentiations
by the variation equations. Convert back by $B/D$.
Position errors are $O_J(\mu D^2)$. For varying $v_0$ the
correction to free flow in $(x,y)$ is $O_J(\mu D^2)$ with
all derivatives, by integrating the force. Each $v_0$ derivative
gains $D/B$. These bounds give the claimed rates.
Final and initial velocity brackets are uniformly comparable
by the velocity estimate. The inverse map has polynomially bounded
positive-order derivatives by area preservation and the forward bounds.
Composing the inverse with the shear comparison therefore costs
only polynomial velocity weights, absorbed by Schwartz decay.
Interpolation as above transfers the slow component conclusion.
\end{proof}
\end{lemma}

\begin{theorem}[Loss of frozen Penrose stability and a subsequent field return]
\label{thm:echo-penrose-loss}
Fix an integer $\sigma\ge5$ and $L>0$. There exist $c,S>0$
such that for every $0<\delta<c/10$ there exist
$\kappa,\ell>0$ such that for all sufficiently small
$\varepsilon>0$ the smooth positive repulsive Vlasov--Poisson
solutions of Theorem \ref{thm:echo-incoming-layer} can be chosen
with initial average $P(v)=1/(\pi(1+v^2))$,
$\|\langle v\rangle^2(F(0)-P)\|_{H^\sigma}\le\varepsilon$,
and the following properties. Put $a=\kappa\varepsilon$.
There is a late time $T_*\to\infty$ and $2\ell<H\le S$ such that
for every $s\in[0,H]$ the frozen homogeneous physical average
at $T_*+s/a$ admits a first-harmonic growing mode with real
part of its exponent greater than $La$. For
$Y(s)=a^{-2}\|E(T_*+s/a)\|_\infty$,
\begin{equation}\label{eq:echo-penrose-return}
 \ell^{-1}\int_0^\ell Y(s)\,ds<\delta,\qquad
 \int_{2\ell}^{H}Y(s)\,ds>c,\qquad
 \sup_{2\ell\le s\le H}Y(s)>c .
\end{equation}
In particular the homogeneous average changes from spectrally
stable to unstable. The field return is an observation of the
actual evolution. Its attribution to the frozen growing mode
and exponential amplification along that evolution are open.
\begin{proof}
Choose a fixed nonzero kick and slow component as in Proposition
\ref{prop:layer-shear-average} with root $\gamma>L$.
For the kicked slow component $p$ and its mean $m$ put
\[
 D_m(z)=2+\int m(v)(z+iv)^{-2}\,dv .
\]
The root is simple by the strictly negative nonzero transform
on part of the positive axis and the Laplace formula there.
Choose a small closed disk $Q$ centered at $\gamma$ in
$\operatorname{Re}z>L$ containing no other zeros, and write
$d=\min_{\partial Q}|D_m|>0$.

Restart the exact screened solution at the end of the kick as
in Lemma \ref{lem:layer-exit-flat}. Denote its field by $E_B$
and $I(t)=\int_0^t\|E_B(s)\|_\infty ds$. While $I(t)\le1$
the fast terms in \eqref{eq:layer-exit-profile} have speeds at
least $c_0 B$, hence contribute $O_Q(B^{-1/3})$ to the dispersion
integral by their $O(B^{5/3})$ absolute mass. A remainder of
$L^1$ size $O(B^{-2})$ stays that small. The slow component term
differs from the initial integral of $m$ by
$O_Q(B^{-1/5}+I(t))$, using the bounded Lipschitz velocity
test on the true flow. Thus there is a fixed $\eta_0>0$ such
that throughout $I(t)\le\eta_0$ the screened dispersion function
differs from $D_m$ by at most $d/3$ on the circle for large $B$.

We show the impulse must reach a fixed positive threshold.
Choose $S$ and a smooth test $\chi$ compactly supported in $(0,S)$
so that the free slow component field coefficient at mode two has
nonzero integral against $\chi$. This is possible since its
density coefficient is $-\widehat m(2t)$.
If $I(S)\le\eta\le\min(1,\eta_0)$, the actual slow component positions
differ from free positions by at most $S\eta$. The corresponding
field coefficient integrated against $\chi$ therefore differs
from the free slow component value by $O_{S,\chi,p}(\eta+B^{-1/5})$
by the Lipschitz exponential test. For a fast trajectory $X,V$,
integrate $e^{-2iX}=(-2iV)^{-1}\partial_t e^{-2iX}$ against
$\chi$, twice on the term with a differentiated test and once
on the term differentiating the reciprocal speed. The result
is $O_\chi(B^{-2}(1+\eta))$ per label since
$\int|V'|\le\eta$. Thus the fast field contributes
$O_\chi(B^{-1/3})$. Yet the total tested coefficient is bounded
by $\|\chi\|_\infty\eta$. Choosing $\eta>0$ sufficiently small,
then $B$ sufficiently large, gives a contradiction.
Take $H\le S$ the first time $I(H)=\eta$.

Fix $c=\eta/(4(1+S))$. For the requested $\delta$ choose $B$
large enough that $\|E_B(0)\|_\infty<\delta/4$ by
Lemma \ref{lem:layer-exit-flat}: use the slow component moment of
order zero, integrate the nonconstant fast modes by parts
against $e^{-imDw}$, and drop the spatial mean.
By continuity choose $0<2\ell<H$ with
$\sup_{[0,2\ell]}\|E_B\|_\infty<\delta/2$ and $I(2\ell)<\eta/4$.
All these choices precede $\varepsilon$.

Apply Lemma \ref{lem:layer-penrose-transfer} through slow time
$2D/B+S$ with the full one-sided input and put
$T_*=T_\varepsilon+2D/(Ba)$. Rouch\'e's theorem on $\partial Q$
gives the physical growing root at every indicated time.
At physical time zero the dispersion function for mode $k\ne0$
is $1+(\zeta+|k|)^{-2}$ in the right half-plane, so has no
growing root. The integrated field convergence
\eqref{eq:echo-incoming-limit} gives \eqref{eq:echo-penrose-return}
by the preceding strict margins and $H\le S$.
\end{proof}
\end{theorem}

\subsection{Inserting a faster population}
Fix the preceding experiment, including its kick scale.
We now reuse $B$ for a new dilation of that fixed experiment.
After a compact frequency truncation within the strict observational
margins, localize the incoming pulse in velocity by Lemma~\ref{lem:layer-pulse-localization}
and translate in velocity to obtain a Gevrey-$3/2$ coefficient $G$
compactly supported away from zero. The uncut model for a faster
input is $B e^{ix+iTv}G(v/B)$ and its conjugate. To preserve
one-sided support we actually take the mode-one velocity transform
\[
 B^2\chi(\xi)\widehat G(B(\xi-T)),
\]
where $\chi$ is Gevrey-$3/2$, compactly supported in $(0,\infty)$
and one near $T$. The discarded part is exponentially small in
$L^1_v$ by the tail estimate of Proposition~\ref{prop:layer-packet-gluing}.
Use $\gamma=3/5$ for the insertion. The following linear estimate
allows any $1/2<\gamma<1$. Before $T-D/B$ weight the
response by $\exp((B(T-t))^\gamma)$.
In the free kernel set $d=B(T-t)$, $r=B(T-s)$, $b=r-d$.
For $k=\ell+1$ the phase is $\ell b-d=kb-r$.
The same estimate therefore bounds both a row and a column.
Near resonance with $a=d$ or $r$ and $j=\ell$ or $k$ respectively,
$b\asymp a/|j|$. The time factor $b$, the Jacobian $1/|j|$,
and the weight ratio give
\[
 C a|j|^{-2}\exp(-c a^\gamma/|j|)\lesssim D^{1-2\gamma}.
\]
Away from resonance integrate the rapid Fourier decay.
Lemma~\ref{lem:layer-packet-kernel} changes the velocity variable to
the chord speed, cancelling the derivative of the position map.
The bounded kernel error then costs $O(B^{-\gamma})$ by the
weight ratio. Proposition~\ref{prop:layer-packet-gluing} and
Lemma~\ref{lem:layer-dispersion-insertion} turn this small response
into simultaneous preservation of the earlier strict inequalities.
There is a separate point about \eqref{disp}. The new distribution
has absolute mass $O(B^2)$. The test $(z+iv)^{-2}$ at
$|v|\gtrsim B$ is only $O(B^{-2})$. Its initial pairing vanishes
by spatial averaging. On the earlier windows velocities change by
$O(1)$, so the change of the test is $O(B^{-3})$ and the integral
is $O(B^{-1})$. At the new window use $Bz$ instead. Under $v=Bw$
and $g_B=B g_{\rm fast}$ the two powers of $B$ in measure and
density then cancel the denominator exactly.

\begin{lemma}[Linear response of a fast incoming packet before its arrival]
\label{lem:layer-packet-kernel}
Fix $T>0$, $1/2<\gamma<1$, and a real smooth field $U$ on
$[0,T]\times\mathbb T$ of zero spatial mean with $U(0,\cdot)=0$,
where $\mathbb T$ is the normalized $2\pi$ torus. Let
$G\in C^\infty_c(\mathbb R\setminus\{0\};\mathbb C)$ and
$D_U=\partial_t+v\partial_x+U\partial_v$. For $B\ge1$ let
\[
 D_U f=0,\qquad f(0,x,v)=2B\operatorname{Re}
      \left(e^{ix+iTv}G(v/B)\right).
\]
For a smooth mean-zero field $h$ define $K h$ by
\[
 D_U z=-h\,\partial_v f,\qquad z(0)=0,\qquad
 K h=-\partial_x(1-\partial_{xx})^{-1}\int z\,dv .
\]
There are $C,B_0$ depending only on $U,T,G,\gamma$ such that
for $B\ge B_0$, $1\le D<BT$, $I=[0,T-D/B]$, and
$W(t)=\exp((B(T-t))^\gamma)$,
\begin{equation}\label{eq:layer-packet-response}
 \|W K h\|_{L^2(I\times\mathbb T)}
 \le C\left(D^{1-2\gamma}+B^{-\gamma}\right)
       \|W h\|_{L^2(I\times\mathbb T)} .
\end{equation}
The same bound holds on every initial subinterval of $I$.
\begin{proof}
Write $(X_r,V_r)$ for the lifted trajectory of $U$ ending at
$(x,v)$ at time $t$. Let $\delta=t-s>0$ and let $J(t,s)$ be the
derivative of the final position with respect to velocity at $s$
with position at $s$ fixed. Volume preservation gives
$J(t,s)=-\partial_v X_s$ by inverting the two by two derivative
matrix. Integration by parts in velocity at $s$ against a test
function of position at $t$ gives
\begin{equation}\label{eq:layer-packet-chord-kernel}
 K h(t)=\partial_{xx}(1-\partial_{xx})^{-1}
 \int_0^t\int_{\mathbb R} f(t,x,v)J(t,s)h(s,X_s)\,dv\,ds .
\end{equation}
Indeed the derivative hits only the transported test function,
giving its spatial derivative times $J(t,s)$. The outer multiplier
has norm at most one on spatial $L^2$.

\emph{Comparison with free chords.}
Choose $0<c<C_0$ with $\operatorname{supp} G\subset
\{2c<|v|<C_0/2\}$. For $cB\le|v|\le C_0B$, all $|V_r|$
are comparable with $B$ by bounded acceleration. Uniformly on
this region,
\begin{equation}\label{eq:layer-packet-fast-flow}
 V_r=V_0+O(B^{-1}),\qquad X_r=X_0+r V_0+O(B^{-2}).
\end{equation}
For any fixed smooth mean-zero $A$ with mean-zero spatial
primitive $P$ use
\[
 A(r,X_r)=V_r^{-1}\left(\frac{d}{dr}P(r,X_r)-P_r(r,X_r)\right).
\]
Thus its integral against any uniformly bounded $C^1$ time
amplitude is $O(B^{-1})$ on every subinterval. This proves the
velocity estimate with $A=U$. For position integrate $U$ against
$r-\tau$ on $0\le\tau\le r$. The boundary terms vanish since
$P(0,\cdot)=0$ and the amplitude vanishes at $r$.
The differentiated reciprocal velocity costs $O(B^{-2})$,
and the terms with $P$ or its partial time derivative gain
another $B^{-1}$ by the same mean-zero estimate applied with
amplitudes $1/V_\tau$ and $(r-\tau)/V_\tau$ of $C^1$ norm
$O(B^{-1})$.

Also $J(t,s)=\delta(1+O(B^{-1}))$. Indeed
$y(r)=\partial_v X_r$ has $y(t)=0$, $y'(t)=1$,
$y''=U_x(r,X_r)y$, so $y,y'$ are uniformly bounded.
Integrating $U_x y$ as above gives $y'=1+O(B^{-1})$.
Consequently the change $u=(x-X_s)/\delta$ is increasing on
each of the two velocity intervals and $J(t,s)\,dv=\delta\,du$.
Their images are disjoint since $u=v+O(B^{-1})$, and together
cover the support of $G(u/B)$. They also account for the entire
transported support since $V_0=v+O(1)$ globally.

By \eqref{eq:layer-packet-fast-flow},
$u=V_0+O(B^{-2}/\delta)$ and
\[
 X_0+TV_0=x+(T-t)u+O\left(B^{-2}(1+(T-t)/\delta)\right).
\]
Hence in the new variables the difference between $f(t,x,v)$
and $2B\operatorname{Re}(e^{ix+i(T-t)u}G(u/B))$ is bounded by
\[
 C B^{-1}\left(1+(T-t)/\delta+1/(B\delta)\right)
\]
on a set contained in $|u|\le 2C_0B$, extending by zero
off the images. Translation by $-\delta u$ preserves spatial
$L^2$. Multiplication by $\delta$ and integration in $u$ thus
bound the difference from the free kernel at $(t,s)$ in
$L^2_x\to L^2_x$ norm by $C(\delta+T-t+B^{-1})\le C'$.
Since $W(t)/W(s)\le \exp(-\gamma T^{\gamma-1} B^\gamma\delta)$,
Young's inequality bounds this part by the $B^{-\gamma}$
term in \eqref{eq:layer-packet-response}.

\emph{Free response.}
Use $d=B(T-t)$, $r=B(T-s)$, $b=r-d$.
The positive spatial harmonic couples input $\ell$ to
$k=\ell+1$ with velocity integral
$B^2\widehat G(\ell b-d)$, for the transform with phase
$-i\eta v$. The negative harmonic is its reflection and conjugate.
Thus after including $\delta\,ds$, for either sign
$m=\pm1$, $k=\ell+m$, the weighted absolute kernel against $dr$
is bounded by
\[
 C_N b\,e^{d^\gamma-r^\gamma}
       \langle\ell b-md\rangle^{-N},\qquad
 D\le d\le r\le BT,\quad k\ell\ne0 .
\]
The common change of scale in input and output leaves the
$L^2$ operator norm unchanged.

For a row integral take $a=d$, $n=\ell$.
For a column take $a=r$, $n=k$, using $\ell b-md=kb-mr$.
In each case integrate in $b\ge0$. When $b\le a$ the exponential
is at most $\exp(-c_\gamma b/a^{1-\gamma})$ by concavity.
When $b>a$ only a row is possible and the exponential is
at most $\exp(-c_\gamma b^\gamma)$, giving a rapidly small tail.
On $b\le a$, $|n b-ma|\ge a/2$, the integral is
$O_N(a^{2-N})$. On the complement $b$ lies between
$a/(2|n|)$ and $3a/(2|n|)$. Integrating the decaying factor
in $nb-ma$ therefore costs at most
\[
 C\frac{a}{|n|^2}\exp(-c_\gamma a^\gamma/|n|)
 \le C_\gamma a^{1-2\gamma}.
\]
Taking $N=4$, the row and column integrals, including the two
possible spatial shifts, are $O(D^{1-2\gamma})$. Schur's test
proves \eqref{eq:layer-packet-response}. Causality gives the
subinterval assertion by zero extension.
\end{proof}
\end{lemma}

\begin{lemma}[Localizing a large one-sided pulse in velocity]
\label{lem:layer-pulse-localization}
Consider \eqref{eq:layer-limit-system} from
$2\operatorname{Re}(e^{ix}G(w))$, $\widehat G\in C_c^\infty(0,\infty)$,
and write $g$ for this solution on $[0,L]$, $L>0$.
There are compact Gevrey $3/2$ coefficients $G_R$ and smooth
solutions $p_R$ on $(-\infty,L]$ of bounded velocity support
(for each $R$), such that
\[
 \sup_{[0,L]}\|p_R-g\|_1\longrightarrow0,\qquad
 \|p_R(t)-P_R(t)\|_{C^1}+\|\mathcal B p_R(t)\|_{C^1_x}
 \le C_R e^{-c_R |t|^{5/8}}\quad(t\le-1),
\]
where $P_R=2\operatorname{Re}(e^{i(x-tw)}G_R(w))$,
$\mathcal B=-\partial_x(1-\partial_{xx})^{-1}\int dw$.
The incoming coefficient may be complex. After translating
velocity by a constant and position by that constant times $t$,
each approximant can be placed entirely off zero in incoming velocity.
\begin{proof}
Take $G_R=\chi(w/R)G$ for $R\ge1$ and a compact Gevrey
$3/2$ cutoff equal to one near zero. These functions are uniformly
Schwartz and $\|\partial_w^jG_R\|_1\le C^{j+1}(j!)^{3/2}$
by compact frequency support of $G$ (use two integrations by
parts to bound its differentiated $L^1$ norms). Thus
$|\widehat G_R(t)|\le C e^{-c|t|^{2/3}}$. On negative times
the free field tends to zero also in the weighted norm
$L^2_{t,x}(W^2)$, $W=e^{|t|^{5/8}}$, by dominated convergence.

Start at $-M$ with $P_R(-M)$, and write $e=p-P_R$, $h=\mathcal B p$.
On $[-M,-D]$, $D$ large fixed, bootstrap $\|Wh\|_2\le1$
and $\int\|h\|_\infty\le1$ on initial subintervals. Constants
in this argument are uniform in $R,M$. Bounded displacement gives
a fixed Schwartz envelope for $p$ and hence a Lipschitz field.
Interpolation $\|h\|_\infty\le C\|h\|_2^{2/3}$ and H\"older give
\[
 \int_{-M}^t(1+|s|)^j\|h(s)\|_\infty ds
 \le C_j e^{-c|t|^{5/8}}\|Wh\|_2^{2/3}.
\]
Transporting $e$ by $h$ with source $-h\partial_wP_R$ thus gives
the same bound (with a changed constant) for
$\|\langle w\rangle^4 e(t)\|_\infty$. Using free transport
instead gives $h=\mathcal B P_R$ plus responses to
$-\partial_w(hP_R)$ and $-\partial_w(he)$.
For the first response the free Schur calculation in
Lemma \ref{lem:layer-packet-kernel} gives norm $C D^{-1/4}$
on the weighted space: its two shifts have absolute kernels
bounded by $C_n b\,e^{d^{5/8}-r^{5/8}}
\langle\ell b\mp d\rangle^{-n}$, $r=-s,d=-t,b=r-d$,
input $\ell$ and output $\ell\pm1$ nonzero. That calculation
uses only uniform Schwartz decay of the transform and no
velocity gap. For the second response integration by parts
gives operator kernel bounded by
$C(t-s)e^{-c|s|^{5/8}}$ by velocity integration and spatial
translation. Its weighted row and column integrals are small
since $W(t)\le W(s)$. Increasing $D$ closes both bootstraps with
\[
 \|Wh\|_2\le2\|W\mathcal B P_R\|_{L^2(t\le-D)} .
\]

For completeness these estimates give smooth incoming limits.
The elliptic equation and the bound on $e$ give exponential
decay of $h_x$ as well as $h$ on the past slab.
In gliding coordinates $(x-tw,w)$ the transport vector field
is $(-t,1)h(t,x+tw)$. Its first derivatives are integrable
uniformly with polynomial time weights. The gliding solution
therefore has bounded first derivatives with any fixed velocity
weight and differs from its initial profile in $C^1$ by an
exponentially small tail, by the flow and first variation equations.
Inductively a gliding difference bound through order $j$ gives
the same decay for $\partial_x^{j+1}h$ by the elliptic equation
and the free trace, hence the gliding bound at order $j+1$
by flow differentiation. Polynomial factors are absorbed by
reducing the exponent constant. On $[-D,L]$ ordinary continuation
uses the bounded absolute mass and velocity envelopes as in
Theorem \ref{thm:cauchy-layer-limit}. Compactness on finite
slabs as $M\to\infty$ gives the claimed solutions, with support
bounded by the initial support plus total impulse.
At $-D$ their $L^1$ difference from the uncut free wave tends
to zero as $R\to\infty$ by the bootstrap estimate. The latter
wave solves the equation through time zero by one-sidedness.
On the fixed remaining slab transport the difference by the
approximating field and use $\|\mathcal B e\|_\infty\le C\|e\|_1$
and the integrable velocity derivative of the reference in
Gronwall. Galilean translation preserves the equation and the
past estimates.
 
Cutting off velocity introduces a precursor, whose weighted
response stays small on the remote past even for large data.
\end{proof}
\end{lemma}

\begin{lemma}[Precursor of a transported fast packet]
\label{lem:layer-packet-transport}
Let $U$ be a real smooth spatially mean-zero field on $[0,T]\times
\mathbb T$, flat at zero, with
$\|\partial_t^j U\|_\infty\le C^{j+1}(j!)^{3/2}$.
Let $G$ be compactly supported off zero with the same Gevrey
bounds in its argument. Transport from $t=0$ the datum
$B e^{ix+iTv}G(v/B)$ by $\partial_t+v\partial_x+U\partial_v$
to obtain $f$, $B\ge1$. Uniformly for $0\le t\le T$,
$d=B(T-t)$, one has
\[
 B^{-2}\left\|\int f\,dv\right\|_\infty\le C' e^{-c d^{2/3}},
 \qquad
 B^{-1}f(t,x,Bw)=e^{ix+idw}G(w)+O(B^{-1}).
\]
Constants depend only on the indicated fixed inputs.
\begin{proof}
Remove $B e^{ix+idw}$ and write the amplitude as
$\sum_{n=0}^M B^{-n}a_n(t,x,w)$. The operator on it is
$Bw\partial_x+L+B^{-1}U\partial_w$ with
$L=\partial_t+i(T-t)U$. Set $a_{-1}=0$, $a_0=G$,
and write brackets for spatial averaging. Recursively put
\[
 a_{n+1}^\perp=-w^{-1}\partial_x^{-1}
 (L a_n+U\partial_w a_{n-1}),\qquad
 \partial_t\langle a_{n+1}\rangle
 =-\langle i(T-t)U a_{n+1}^\perp+U\partial_w a_n^\perp\rangle
\]
with zero initial mean and mean-zero primitive. Each primitive
has zero-mean input by the preceding mean equation, and all
positive orders are flat initially. Supports stay inside that of $G$.

Here are details of the factorial bound. For $s=3/2$ use
$\|\partial_t^j\partial_w^h a_n\|_\infty
\le A R^n L_0^{j+h}((n+j+h)!)^s$.
Products with fixed Gevrey coefficients cost a fixed factor for
large $L_0$, since at total differentiation order $m=j+h$
the terms with $r$ derivatives on the coefficient cost at most
$C(C/L_0)^r\binom mr^{1-s}$ relative to the bound.
This includes $1/w$ on the support. The primitive is bounded
in supremum norm and time integration costs at most $1+T$
by differentiating at the upper endpoint. Each displayed
recursion therefore costs at most $C(1+L_0)/R$ relative to
the next order, computing the perpendicular part first and
then its mean. Choose $R$ large and start with $A$ large enough.

Take $M=\lfloor c_0 B^{2/3}\rfloor$ for small fixed $c_0$.
The two uncancelled orders beginning at $B^{-M}$ are
$O(e^{-c B^{2/3}})$ by the bound and $n!\le n^n$.
Transport of the error preserves its sup norm up to the integrated
residual, on a uniformly bounded $w$ support. The positive orders
sum to $O(B^{-1})$. By $(n+h)!\le 2^{n+h}n!h!$, decreasing
$c_0$ if necessary, the truncated amplitude has uniform
$w$ derivative bounds $C_1^{h+1}(h!)^s$. Integrating by parts
$\lfloor c_2 d^{2/3}\rfloor$ times against $e^{idw}$ gives
the density bound, absorbing the transport error since $d\le BT$.
\end{proof}
\end{lemma}

\subsection{Protecting earlier observations}
Small displacements on the old velocity range must hold up to the
new observation. We compare the two evolutions in the old frame
and in the dilated variables of the new packet, preserving both
the impulse bound and the strict margin on each dispersion contour.
\begin{proposition}[Insertion of a faster screened pulse]
\label{prop:layer-packet-gluing}
Use the signed equation $D_U g=0$, $D_U=\partial_t+v\partial_x+
U\partial_v$, $U=\mathcal B g=-\partial_x(1-\partial_{xx})^{-1}
\int g\,dv$ on the normalized circle. Let an old smooth solution
with Schwartz data have $U$ flat at zero and
$\|\partial_t^j U\|_\infty\le C^{j+1}(j!)^{3/2}$ through $T>0$.
Take a real even Gevrey $3/2$ function $G$ compactly supported
off zero. Suppose a smooth solution $p$ on $(-\infty,L]$, $L>0$,
has bounded velocity support and for some $\nu>3/5$ satisfies
\begin{equation}\label{eq:layer-glue-past}
 \|p(\tau)-2\operatorname{Re}(e^{i(x-\tau w)}G(w))\|_{C^1}
 +\|\mathcal B p(\tau)\|_{C^1}\le C e^{-c|\tau|^\nu}
 \quad(\tau\le-1).
\end{equation}
Add to the old data $2\operatorname{Re}(e^{ix}G_B(v))$, where
$\widehat G_B(\eta)=B^2\chi(\eta)\widehat G(B(\eta-T))$
and $\chi$ is a real Gevrey $3/2$ cutoff compactly supported
in $(0,\infty)$, one near $T$. As $B\to\infty$, the new fields
converge uniformly to $U$ on every
$[0,T']$, $T'<T$. In variables $\tau=B(t-T),\, w=v/B$,
the new field divided by $B^2$ converges locally uniformly
through $L$ to $\mathcal B p$. Each trajectory with fixed
initial data converges on these compact fast intervals in $(x,w)$
to the orbit under $\mathcal B p$ incoming at rest at the old
position at $T$. Up to $T-D/B$ the position differs from the
old trajectory by at most $C e^{-D^{3/5}/2}$ for all sufficiently
large $D$ and then sufficiently large $B$.
All conclusions concern fixed old data and pulse.
\begin{proof}
In fast variables divide distributions by $B$ so the equation
is unchanged. Denote the old rescaled distribution by $a$, its
field by $V$, the uncut added distribution passively transported
by $V$ by $f$, and the new solution by $b$. Write $h=\mathcal B b-V$,
$e=b-a-f$. At $\tau=-BT$ the cutoff error in
$\|\langle w\rangle^4 e\|_\infty$ is $O(e^{-cB^{2/3}})$,
by Fourier inversion after four derivatives, since the Fourier
transform of each $w^jG$ has this decay by repeated integration
by parts. All constants below may depend on the fixed inputs.
For $d=-\tau\ge D\ge1$ set $W=e^{d^{3/5}}$. We claim
\begin{equation}\label{eq:layer-glue-weight}
 \|Wh\|_{L^2_{\tau,x}([-BT,-D])}\le1
\end{equation}
for sufficiently large $D$, then all large $B$.

Bootstrap this bound on an initial subinterval. Scaled absolute
mass is bounded by transport, hence $h$ is uniformly bounded
by the bounded screened kernel. To control velocity tails also
bootstrap $\int\|h\|_\infty\,d\tau\le1$. The old impulse
is $O(B^{-1})$. Thus $b,a,f$ are uniformly bounded by
$C\langle w\rangle^{-4}$, and $h_x$ is uniformly bounded
by the elliptic equation. Consequently
$\|h\|_\infty\le C\|h\|_2^{2/3}$ by spatial interpolation
and zero mean. H\"older in time improves the impulse bootstrap
and gives for every fixed $j$
\[
 \int_{-BT}^{-d}(1+|s|)^j\|h(s)\|_\infty\,ds
 \le C_j e^{-d^{3/5}/2}.
\]
Backward flow comparison with $V$, whose spatial derivative
is $O(B^{-2})$, costs at most $C(1+|\tau-s|)$ for a velocity
impulse at $s$ over the length $BT$, by the integral equation.
The initial packet has velocity derivative of size $O(B)$,
so for this comparison restart at the observation of the
forcing: $D_{V+h}e=-h\partial_w(a+f)$.
Here $\|\langle w\rangle^4\partial_w a\|_\infty\le C$
and $\|\langle w\rangle^4\partial_w f\|_\infty\le C(1+d)$.
Indeed in original variables along the backward flow from $(t,x,v)$
the phase is $X_0+TV_0=x+(T-t)v+
\int_0^t(s-T)U(s,X_s)\,ds$. Its $v$ derivative differs from
$T-t$ by $O(B^{-1})$ on the fast support, by the periodic
primitive integration in Lemma \ref{lem:layer-packet-kernel}
applied to $U_x$ with bounded $C^1$ amplitude $(s-T)\partial_v X_s$.
Thus
$\|\langle w\rangle^4 e\|_\infty\le C e^{-d^{3/5}/2}$.

Now use $D_V e=-h\partial_w(a+f+e)$ and apply $\mathcal B$.
The free initial error transported by $V$ is negligible in
weighted $L^2$, and $\mathcal B f$ is small there as $D$ grows
by Lemma \ref{lem:layer-packet-transport}. The linear $f$
term has norm at most $C(D^{-1/5}+B^{-3/5})$ times the
bootstrap norm by \eqref{eq:layer-packet-response}, unchanged
by the common rescaling of input and output. The linear $a$
term in original variables has bounded $L^2_x$ kernel by
transport of $h\partial_v g$ with two velocity weights and
Cauchy--Schwarz, so costs $O(B^{-3/5})$ by the weight ratio.
For the $e$ term use \eqref{eq:layer-packet-chord-kernel}
with $e(s,X_s,W_s)$ in place of the transported packet
($W_s$ here denotes backward velocity). The Jacobian factor
is bounded by $C(\tau-s)$ by the same flow estimate. Weighted
Cauchy--Schwarz in $w$ and volume preservation bound its
spatial operator norm by
$C(\tau-s)\|\langle w\rangle^4 e(s)\|_\infty$.
Since the weight ratio is at most one, the row and column
integrals tend to zero as $D$ grows. These estimates strictly
improve \eqref{eq:layer-glue-weight}, proving it by continuity.
Indeed $h=\mathcal B(f+e)$ is pointwise exponentially small
in $d^{3/5}$ by the passive density and weighted supremum
error estimates. This absorbs $B^2$ away from $T$.

On every fixed fast interval $[-D,L]$ the absolute mass bound
gives bounded velocity shifts, hence uniform density and spatial
Lipschitz bounds. The continuity equation and bounded first
absolute velocity moment give uniform time Lipschitz bounds
on fields by the screened multiplier. Extract a locally uniform
limit $H$ by diagonal compactness. The limiting distribution
$b_*$ is the transport by $H$ from the free incoming packet
at minus infinity. Indeed at $-d$ the old part has vanishing
sup norm, the passive part converges uniformly to the free
packet by Lemma \ref{lem:layer-packet-transport}, and the
error is bounded by $C e^{-d^{3/5}/2}$. Transport this assertion
on a fixed compact interval from $-d$ by convergence of the
flows, then let $d$ grow. The free launches transported by $H$
are uniformly Cauchy by the bound on
$\int_{-\infty}^{-d}(1+|s|)\|H(s)\|_\infty ds$ and free
transport Duhamel along the true flow. Uniform velocity tails
give $H=\mathcal B b_*$. The limit has bounded velocity support
and $\|e^{|\tau|^{3/5}}H\|_{L^2_{\tau,x}(\tau<-D)}\le1$.

For clarity we prove uniqueness in this past class. Write
$z=b_*-p$, $u=H-\mathcal B p$, $P$ for the free incoming
packet. Transport by $H$ gives
$\|z(\tau)\|_{L^2_{x,w}}\le C\int_{-\infty}^\tau
(1+|s|)\|u(s)\|_2\,ds$ by \eqref{eq:layer-glue-past}.
Use free transport instead with sources
$-\partial_w(uP+u(p-P)+H z)$.
The first field response is the free part of
\eqref{eq:layer-packet-response}, with norm $O(D^{-1/5})$
on the past half-line by its free Schur proof.
The second has small norm by \eqref{eq:layer-glue-past} and
the preceding chord bound. The last is bounded at $\tau$ by
$C\int_{-\infty}^\tau(\tau-s)\|H(s)\|_\infty\|z(s)\|_2\,ds$
using bounded velocity support. Substituting the bound for $z$
gives a kernel at $r\le\tau$ bounded by
$C(1+|r|)\int_r^\tau(\tau-s)\|H(s)\|_\infty ds$.
With the weight ratio this has small row and column integrals:
for $|r|\le2|\tau|$ use the exponential impulse tail,
otherwise use $W(\tau)/W(r)\le e^{-c|r|^{3/5}}$.
Thus $u=0$ far in the past, then everywhere by ordinary
finite-time uniqueness (or the same transport comparison).
Every subsequence therefore has the stated limit.

Finally at $-d$ the scaled particle differs from the old one
by $O(e^{-d^{3/5}/2})$ in both coordinates by the impulse
comparison. For fixed $d$ the old state tends to $(X(T),0)$.
Any limiting trajectory consequently has these incoming data
with exponentially small past error, determining it uniquely
by the integrable first moment of $\|(\mathcal B p)_x\|_\infty$
and the twice integrated particle equation.
\end{proof}
\end{proposition}

\begin{lemma}[Joint time and space Gevrey regularity of an incoming layer]
\label{lem:layer-time-gevrey}
Let $0<a<b<\infty$, and let $H\in C_c^\infty(\mathbb R;\mathbb C)$
be supported in $[a,b]$. Assume that there are $M,L<\infty$ such that
\[
 \|H^{(n)}\|_\infty\le M L^n(n!)^{3/2}\qquad(n\ge0).
\]
Set $G(w)=(2\pi)^{-1}\int H(\eta)e^{i\eta w}\,d\eta$.
On the normalized $2\pi$ torus let $(g,U)$ be the classical signed
screened solution with
\begin{equation}\label{eq:layer-gevrey-system}
 g_t+w g_x+U g_w=0,\qquad
 U=-\partial_x(1-\partial_{xx})^{-1}\int_{\mathbb R}g\,dw,
 \qquad g(0,x,w)=e^{ix}G(w)+e^{-ix}\overline{G(w)}.
\end{equation}
Then, for every $T<\infty$, there are $C_T,A_T<\infty$, depending
only on $T,H$, such that
\begin{equation}\label{eq:layer-time-gevrey-bound}
 \sup_{[0,T]\times\mathbb T}|\partial_t^n\partial_x^m U|
 \le C_T A_T^{n+m}\big((n+m)!\big)^{3/2}
 \qquad(n,m\ge0).
\end{equation}
Thus $U$ is jointly Gevrey of order $3/2$, with derivatives at the
endpoints interpreted by continuous one-sided extension. In fact
$U=0$ on $[0,a]\times\mathbb T$; extending $U$ to be zero for $t<0$
is smooth and obeys the same local Gevrey conclusion across $t=0$.
No smallness of $H$ and no exponential moment of $G$ are assumed.
\begin{proof}
The inverse Fourier transform is Schwartz, so the classical signed
solution exists on every finite slab by the characteristic argument
for \eqref{eq:layer-limit-system} in Theorem
\ref{thm:cauchy-layer-limit}. The bounded screened
force and its spatial derivative propagate polynomial velocity
envelopes. In particular all finite derivatives below exist, and
differentiation under the velocity integral is legitimate. We give
the parameter estimate that avoids estimating high time derivatives
by imposing exponential velocity moments.

Fix a compact interval $J\Subset(0,\infty)$. For $r\in J$ put
\begin{equation}\label{eq:layer-gevrey-dilation}
 f_r(s,x,w)=r g(rs,x,w/r),\qquad V_r(s,x)=r^2 U(rs,x),
 \qquad 0\le s\le1.
\end{equation}
Direct substitution shows that $(f_r,V_r)$ solves
\eqref{eq:layer-gevrey-system}, with $s$ in place of $t$ and initial
positive spatial coefficient $rG(w/r)$. Its velocity Fourier
transform is $r^2H(r\eta)$; the negative spatial coefficient is its
physical conjugate. This also verifies the factor $r^2$ in the field.

Write $D=(\partial_r,\partial_x,\partial_w)$ and use the ordered
derivative norm
\[
 M_N(s)=\sum_{i_1,\ldots,i_N\in\{r,x,w\}}
 \sup_{r\in J,x,w}\langle w\rangle^2
       |D_{i_1}\cdots D_{i_N}f_r(s,x,w)|
 \quad(N\ge1).
\]
At $N=0$ use the corresponding supremum without a derivative.
For each $N$, this norm is finite uniformly on the slab. The family
is smooth in $r$: differentiating its transport equation gives a
linear characteristic equation at each successive order, whose
highest field derivative is a bounded linear velocity integral of
that same unknown. Lower derivatives are already known, and
Gronwall gives existence and bounds at the next order.

There are constants $K,B\ge1$ such that
\begin{equation}\label{eq:layer-gevrey-data}
 M_N(0)\le K B^{N-1}W_N\quad(N\ge1),\qquad
 W_N=\frac{(N!)^{3/2}}{(N+1)^2}.
\end{equation}
Indeed Fourier inversion bounds a velocity-weighted supremum by
the $L^1_\eta$ norms of the Fourier expression and its first two
$\eta$ derivatives. Differentiating $r^2H(r\eta)$ $n$ times in $r$
and $j$ times in $w$ uses derivatives of $H$ of order at most $n+2$,
and powers of $\eta$ on a fixed compact interval, uniformly for
$r\in J$. Derivatives of $e^{\pm ix}$ cost one. Leibniz factors,
the polynomial loss from $(n+2)!$, and the $3^N$ ordered terms are
absorbed by $B^N$; enlarging $K,B$ gives \eqref{eq:layer-gevrey-data}.

Here are the characteristic majorant details. If
$\mathcal K=-\partial_x(1-\partial_{xx})^{-1}$, its periodic kernel
is bounded and integrable. Commuting $r,x$ derivatives through it
and integrating $\langle w\rangle^{-2}$ shows that its ordered
derivative norms satisfy
\[
 \|D^j V\|_\infty\le C M_j \qquad(j\ge0),
\]
where derivatives containing $\partial_w$ on the left are zero.
Along real characteristics, differentiating the velocity weight
costs at most $C\|V\|_\infty$. The commutator with $w\partial_x$
costs at most $N M_N$. Leibniz' rule for $V\partial_w f$ therefore
gives the upper differential inequality
\begin{equation}\label{eq:layer-gevrey-majorant}
 D^+ M_N\le C_0(1+N)M_N
       +C_0\sum_{j=1}^N \binom NjM_jM_{N-j+1}.
\end{equation}
Equivalently this follows by integrating each differentiated
equation along characteristics before taking suprema; no
differentiability of a supremum is required. Constants are uniform
in $r,s,N$.

The quantities $M_0,M_1$ have finite bounds independent of $N$.
For completeness, bounded velocity displacement propagates the
initial weighted supremum; the identity
$V_x=\int f\,dw-(1-\partial_{xx})^{-1}\int f\,dw$ bounds $V_x$.
The $(x,w)$ differentiated characteristic equations are consequently
linear with bounded coefficients. Once $f_w$ is bounded, the
$r$-differentiated equation
\[
 (\partial_s+w\partial_x+V\partial_w)f_r^{[1]}
       =-V_r^{[1]}f_w
\]
has a linear Gronwall bound, since
$\|V_r^{[1]}\|_\infty\le C\|\langle w\rangle^2f_r^{[1]}\|_\infty$.
Here the bracket $[1]$ means parameter differentiation, avoiding
confusion with the family subscript. Enlarge $K$ in
\eqref{eq:layer-gevrey-data} so that $M_1(s)\le K W_1$ on the slab.

The elementary factorial convolution inequality
\begin{equation}\label{eq:layer-gevrey-convolution}
 \sum_{j=1}^N\binom NjW_jW_{N-j+1}
        \le C_* N W_N \qquad(N\ge2)
\end{equation}
has an absolute constant. Indeed $j!(N-j+1)!\le N!$ for
$1\le j\le N$, so cancellation of factorials gives
\[
 \frac{\binom NjW_jW_{N-j+1}}{W_N}
 \le \frac{(N-j+1)(N+1)^2}{(j+1)^2(N-j+2)^2}.
\]
For $j\le N/2$ this is at most $C N/(j+1)^2$; for $j>N/2$
it is at most $C/(N-j+2)$. Summing gives
$C N+C\log(N+1)\le C_*N$.

Induction on $N$, using \eqref{eq:layer-gevrey-majorant}, now gives
\begin{equation}\label{eq:layer-gevrey-propagation}
 M_N(s)\le K\{B e^{cs}\}^{N-1}W_N\qquad(0\le s\le1).
\end{equation}
To check this without a circular majorant, treat the $j=1,N$
terms in \eqref{eq:layer-gevrey-majorant} as linear terms in $M_N$.
For the other terms use the induction hypotheses. Their powers of
$B e^{cs}$ add to $(j-1)+(N-j)=N-1$, exactly the exponent on
the proposed bound, and \eqref{eq:layer-gevrey-convolution} bounds
their sum by $C_0 C_*K^2 N\{Be^{cs}\}^{N-1}W_N$.
Choosing $c$ larger than a fixed multiple of
$C_0(1+K+C_*K)$ makes the proposed bound a supersolution for every
$N\ge2$, since $N/(N-1)\le2$. Scalar comparison proves
\eqref{eq:layer-gevrey-propagation}. This argument needs only the
finite low-derivative bounds, not analyticity of the nonlinear
solution map.

At $s=1$, \eqref{eq:layer-gevrey-dilation} reads
$U(r,x)=r^{-2}V_r(1,x)$. The field estimate and
\eqref{eq:layer-gevrey-propagation}, followed by Leibniz' rule for
the analytic function $r^{-2}$ on $J$, give
\eqref{eq:layer-time-gevrey-bound} for $t\in J$.

Finally the free solution has density
$e^{ix}H(t)+e^{-ix}\overline{H(t)}$, which vanishes on $[0,a]$.
It is therefore the self-consistent solution there by classical
uniqueness. Apply the preceding bounds with an interval $J$
containing $[a/2,T]$ when this interval is nonempty; combine them
with the identically zero field on $[0,a/2]$. This proves the
claimed bound including $t=0$ and the stated flat extension.
\end{proof}
\end{lemma}

\begin{lemma}[Inserting a fast dispersion history without erasing earlier ones]
\label{lem:layer-dispersion-insertion}
For a screened state $f$ define
\[
 \mathcal D_f(t,z)=2+\int\bar f(t,v)(z+iv)^{-2}\,dv,\qquad
 \operatorname{Re}z>0,
\]
where the bar is spatial averaging. Let $g$ start from a single
real spatial harmonic of frequency one with positive-mode velocity
transform complex Gevrey $3/2$ compactly supported in $(0,\infty)$.
Let $p$ satisfy the pulse assumptions of Proposition
\ref{prop:layer-packet-gluing}, allowing a complex coefficient
$G$ compactly supported off zero of Gevrey class $3/2$.
For $0<T'<T$ the insertion there gives solutions $g_B$ from
the same class of data as $g$, with
\[
 \begin{aligned}
 \mathcal D_{g_B}(t,z)&\longrightarrow\mathcal D_g(t,z)
 &&(0\le t\le T'),\\
 \mathcal D_{g_B}(T+\tau/B,Bz)&\longrightarrow\mathcal D_p(\tau,z)
 &&(0\le\tau\le L)
 \end{aligned}
\]
uniformly on the indicated intervals and compact subsets of the
open right half-plane.
\begin{proof}
Lemma \ref{lem:layer-time-gevrey} supplies the old-field estimates.
The proof of Proposition \ref{prop:layer-packet-gluing} applies
without the even reality restriction on $G$: the two input modes
are conjugates in physical velocity, the precursor calculation is
complex linear and the two free Schur bounds use only the decay of
the transform and its reflected conjugate. The remaining transport,
compactness and past uniqueness estimates use absolute norms of
the real sum. No fixed central trajectory is needed. The new
transform $B^2\chi(\eta)\widehat G(B(\eta-T))$ has the asserted
regularity by compact velocity support and the Gevrey cutoff.

On the early slab the old data transported by the new field
contribute the old dispersion integral up to $o(1)$ by uniform
field convergence, flow comparison with the Lipschitz old
field and integrability. The discarded cutoff tail is $o(1)$
in original $L^1$ by the exponential estimate of the gluing
proof. The uncut additional packet has mass in absolute value
$O(B^2)$ and $|v|\ge cB$ initially. Velocities change by
$O(1)$ there. On these labels the test changes by $O(B^{-3})$
by the mean value theorem, and its initial integral vanishes
exactly by spatial averaging. This proves the first convergence.

On the fast slab write $b(\tau,x,w)=B^{-1}g_B(T+\tau/B,x,Bw)$.
The compactness and uniqueness argument in the proof of
Proposition \ref{prop:layer-packet-gluing} identifies the transported
limit of $b$ as $p$. More explicitly at $-d$ the old part has
absolute mass $O(B^{-2})$, the passive packet tends in $L^1$
to its free incoming profile for fixed $d$, and the transported
error has $L^1$ norm at most $C e^{-d^{3/5}/2}$.
Transport from $-d$ by the new fast field converges on compact
labels uniformly through $L$ to transport by the field of $p$,
using its spatial Lipschitz bound on this fixed interval.
The free incoming profile at $-d$ differs from $p(-d)$ by
$o_d(1)$ in $L^1$ by bounded support and the past hypothesis.
Taking $B$ large first and then $d$ large gives the asserted
weak test uniformly, since the tests have common bounds and
Lipschitz constants. The velocity substitution gives
$\mathcal D_{g_B}(T+\tau/B,Bz)=\mathcal D_b(\tau,z)$ exactly.
\end{proof}
\end{lemma}

\subsection{A finite sequence of windows}
Choose the contrast first. The constants in a single experiment
will be reused at every dilation. The number of dilations is fixed
before the physical size is sent to zero.
\begin{lemma}[Repeated screened returns with simultaneous dispersion margins]
\label{lem:screened-windows}
For each $A>1$ there exist $d>2\ell>0$, $c>0$ and a closed disk
$Q\subset\{\Re z>1\}$ with the following property. For each integer
$n\ge1$ there are $S>0$, $B_j\ge1$, ordered disjoint intervals
$J_j=[s_j,s_j+d/B_j]\subset[0,S]$ for $1\le j\le n$, and a complex
Schwartz function $G$ with $\widehat G(\xi)=\int e^{-iw\xi}G(w)\,dw$
compactly supported in $(0,\infty)$ of Gevrey class $3/2$.
On the normalized $2\pi$ circle times the line the smooth signed solution
\[
 g_s+wg_x+Vg_w=0,\quad V=-\partial_x(1-\partial_{xx})^{-1}\int g\,dw,
 \qquad g(0)=2\Re(e^{ix}G(w))
\]
has, for $Y_j^g(u)=B_j^{-2}\|V(s_j+u/B_j)\|_\infty$,
\begin{equation}\label{eq:screened-window-means}
 \ell^{-1}\int_0^\ell Y_j^g\,du<c/A,\qquad
 (d-2\ell)^{-1}\int_{2\ell}^d Y_j^g\,du>c .
\end{equation}
At every $s\in J_j$, the function
$\mathcal D_g(s,z)=2+\int\langle g(s,\cdot,w)\rangle_x(z+iw)^{-2}\,dw$
has exactly one zero counted with multiplicity inside $B_jQ$.
Its modulus on $B_j\partial Q$ has a positive lower bound uniform
in $j,s$ for this fixed design.
\begin{proof}
Use the screened construction in the proof of Theorem
\ref{thm:echo-penrose-loss} with $L=1$. It gives a fixed
positive impulse $\eta$ reached by time at most $S_0$ after
restart, independent of the small requested initial field.
Set $c=\eta/(4(1+S_0))$ and request an initial field smaller
than $c/(4A)$, decreasing the tolerance further if necessary.
Let $s_0$ be kick exit measured from the initial datum and $d$
the elapsed time after exit until first hitting $\eta$.
Choose $0<2\ell<d$ as there, keeping the impulse through
$2\ell$ below $\eta/4$.
The screened profile on this window has the two stated
inequalities with strict margins since its last integral is
at least $3\eta/4$. On the window the screened dispersion
function has exactly one zero counted with multiplicity in
a fixed disk in $\operatorname{Re}z>1$ and a uniform positive
boundary margin by the proof of that theorem.

We may take the input transform smooth compactly supported
inside $(0,\infty)$. Indeed the cut fast coefficient used
there is Schwartz and vanishes near zero in frequency; at
fixed kick parameters cut off the remaining high frequencies
smoothly. Convergence in Schwartz norms gives uniform $L^1$
convergence of solutions through the fixed window by transporting
the difference against the new field, with the reference velocity
derivative in $L^1$ and the bounded field kernel. Field and
dispersion margins thus persist. Now apply Lemma
\ref{lem:layer-pulse-localization} through the end $L_0=s_0+d$ of
the window, retaining the margins at a fixed sufficiently large
cutoff. Translate by a fixed speed $W$ large enough to put
the incoming support off zero. The translated state is
$p(t,x-Wt,v-W)$ in terms of the untranslated state $p$.
The field norm is unchanged and the disk translates by $-iW$.
Fix this one pulse, its window $[s_0,s_0+d]$ and translated
disk $Q$.

Start with zero screened data. At each step choose $T_j>0$
strictly beyond all earlier windows.
Lemma \ref{lem:layer-dispersion-insertion} inserts the fixed pulse
at sufficiently large scale $B_j$. On the new window
$T_j+[s_0,s_0+d]/B_j$ the disk is $B_j Q$ and the field is
read after division by $B_j^2$. The fast field convergence in
Proposition \ref{prop:layer-packet-gluing} and the second
dispersion convergence preserve the strict tests and the root
count by Rouch\'e's theorem. On each earlier window both
unscaled tests persist by the early convergences, again using
the positive boundary minima. Only finitely many margins
must be preserved at each step. All transforms remain admissible
for the next insertion: by Lemma~\ref{lem:layer-dispersion-insertion}
the new positive-mode transform is a compact Gevrey cutoff
inside $(0,\infty)$ times the translated, dilated transform
of a compactly supported velocity coefficient, hence Gevrey
$3/2$. The complex version there preserves reality by conjugate
pairing. Put $s_j=T_j+s_0/B_j$. Take $S$ beyond the last window.

The boundary minimum is positive by compactness and the finite
number of windows.
\end{proof}
\end{lemma}

\begin{theorem}[Arbitrarily large cumulative frozen growth with repeated field returns]
\label{thm:echo-cumulative-penrose}
Fix an integer $\sigma\ge5$ and a desired return ratio $A>1$.
There exist $d>2\ell>0$, $c,\gamma>0$ such that for every
integer $n\ge1$ there are fixed $S,\kappa>0$ and $B_j\ge1$
for $1\le j\le n$, such that for all sufficiently small
$\varepsilon>0$ the smooth positive solutions of
Theorem \ref{thm:echo-incoming-layer} may be chosen with
initial average $P=1/(\pi(1+v^2))$ and
$\|\langle v\rangle^2(F(0)-P)\|_{H^\sigma}\le\varepsilon$
as follows. Write $a=\kappa\varepsilon$, $b_j=aB_j$.
In a late interval of length $S/a$ there are ordered disjoint
windows $I_j=[t_j,t_j+d/b_j]$ on each of which the frozen
physical spatial average has a simple first-mode dispersion
root $\zeta_j(t)$ varying continuously with
$\operatorname{Re}\zeta_j(t)>\gamma b_j$. Moreover for
$Y_j(s)=b_j^{-2}\|E(t_j+s/b_j)\|_\infty$,
\[
 \ell^{-1}\int_0^\ell Y_j(s)\,ds<c/A,\qquad
 (d-2\ell)^{-1}\int_{2\ell}^d Y_j(s)\,ds>c .
\]
Consequently
\[
 \sum_{j=1}^n\int_{I_j}\operatorname{Re}\zeta_j(t)\,dt
 >n\gamma d .
\]
There is no spectral assertion in the gaps or amplification
assertion for one perturbation across the windows.
\begin{proof}
Use Lemma~\ref{lem:screened-windows} and fix its design before
taking $\varepsilon$ small. For Theorem~\ref{thm:echo-incoming-layer}
choose one preparation time $T_\varepsilon$ large enough both for
\eqref{eq:echo-incoming-limit} on $[0,S]$ and for the dispersion
tolerance of Lemma~\ref{lem:layer-penrose-transfer} on the finite
union of the circles $B_j\partial Q$. Put
$t_j=T_\varepsilon+s_j/a$. Changing variables $s=s_j+u/B_j$
bounds $\|Y_j-Y_j^g\|_{L^1(0,d)}$ by $B_j^{-1}$ times the
global integrated field error, so \eqref{eq:screened-window-means}
persists. By \eqref{eq:layer-penrose-transfer} and Rouch\'e's
theorem the physical function has exactly one zero counted with
multiplicity inside $aB_jQ$. It is simple and continuous by
uniqueness and the uniform boundary gap. Thus $\gamma=1$ works,
and integration gives the sum.
\end{proof}
\end{theorem}

\begin{theorem}[Repeated Maxwellian field returns during frozen Penrose instability]
\label{thm:maxwellian-cumulative-penrose}
Fix integer $\sigma\ge5$ and $A>1$. There exist $d>2\ell>0$
and $c,\gamma>0$ independent of the requested number of windows.
For each integer $n\ge1$ there are fixed $S,\kappa,c_\sigma>0$,
$B_j\ge1$ and $s_j\ge0$ ($1\le j\le n$) such that for all
sufficiently small $\varepsilon>0$ the unforced repulsive system
on the normalized $2\pi$ circle times the velocity line
\[
 F_t+vF_x+EF_v=0,\quad E_x=\int F\,dv-1,\quad \langle E\rangle_x=0
\]
has smooth positive data with
$\bar F(0,v)=M(v)=(2\pi)^{-1/2}e^{-v^2/2}$ and
$\|\langle v\rangle^2(F(0)-M)\|_{H^\sigma}\le\varepsilon$,
where bars denote spatial averages. Put $a=\kappa\varepsilon$,
$L=(c_\sigma\varepsilon)^{-2}$, $T=2L-3L^{1/10}$,
$b_j=aB_j$, $t_j=T+s_j/a$.
The intervals $I_j=[t_j,t_j+d/b_j]$ are ordered and disjoint
in $[T,T+S/a]$. On each interval the frozen first-mode function
\[
 D(t,\zeta)=1+\int\bar F(t,v)(\zeta+iv)^{-2}\,dv
\]
has a continuous simple zero $\zeta_j(t)$ with
$\Re\zeta_j(t)>\gamma b_j$. For
$Y_j(u)=b_j^{-2}\|E(t_j+u/b_j)\|_\infty$ we have
\begin{equation}\label{eq:maxwellian-repeat-fields}
 \ell^{-1}\int_0^\ell Y_j\,du<c/A,\qquad
 (d-2\ell)^{-1}\int_{2\ell}^d Y_j\,du>c .
\end{equation}
Consequently $\sum_j\int_{I_j}\Re\zeta_j(t)dt>n\gamma d$.
The field linearized at $M$ with the same initial perturbation
is $o(\varepsilon^2)$ in spatial supremum throughout $[T,T+S/a]$.
No common growing perturbation of the time-dependent solution
or spectral assertion between these intervals is claimed.
\begin{proof}
Choose $d,\ell,c,Q$ by Lemma~\ref{lem:screened-windows}, then
fix its $G,S,B_j,s_j$ for the requested $n$. Write $g,V$ for
the resulting screened solution and field. At $\Theta=1$ the
constant $1+\Theta^{-1}$ in \eqref{eq:maxwellian-layer-dispersion}
is exactly the constant two in $\mathcal D_g$. Its boundary
minimum and the margins in \eqref{eq:screened-window-means}
are positive for the fixed design.

Apply Theorem \ref{thm:maxwellian-echo-layer} at unit temperature
to this fixed $G$. In each local field test the integrated
absolute error is at most
\[
 B_j^{-1}\sqrt S\,
 \|a^{-2}E(T+s/a)-V(s)\|_{L^2_sL^\infty_x}
 =O_{n,A,\sigma}(a^{1/5}).
\]
This proves the two strict physical inequalities for small
$\varepsilon$. On the same solution Lemma
\ref{lem:maxwellian-layer-dispersion} gives uniform error
$O_{n,A,\sigma}(\sqrt a)$ between $D(T+s/a,az)$ and
$\mathcal D_g(s,z)$ on the finite union of the circles.
Rouch\'e gives exactly one root in $aB_j Q$ counting multiplicity
throughout the corresponding interval. Continuity follows by
uniqueness and the uniform boundary gap. In fact if $z_j(s)$
is the screened root in $B_j Q$, then
\[
 \sup_{t\in I_j}|\zeta_j(t)-a z_j(a(t-T))|
 \le C_{n,A,\sigma}a^{3/2}.
\]
Indeed the reciprocal of $\mathcal D_g(s,z)/(z-z_j(s))$
is uniformly bounded on the disk by the boundary minimum and
the maximum principle. This proves the rate bound with $\gamma=1$
and integration gives the sum. For a frozen average the unit
field eigenfunction is $-\partial_v\bar F/(\zeta+iv)$ by
linearization and integration by parts. Initially no such
right-half-plane root exists by Proposition
\ref{prop:maxwellian-unit-resolvent}.

Finally the construction in Theorem \ref{thm:maxwellian-echo-layer}
adds only a weighted $C^m$ correction of size $L^{-m}$,
$m\ge100+\sigma$, to $M(1+2c_\sigma\varepsilon\cos x)$.
Two spatial derivatives and the velocity weight give summed
free density supremum $O(L^{-m})$ for the correction. The
unit-temperature resolvent preserves this bound and gives
exponential decay for the Gaussian cosine by convolution with
its free Gaussian trace. This proves the linear assertion.
\end{proof}
\end{theorem}

\begin{proof}[Conclusion of Theorem~\ref{windows}]
Stop the single experiment when the absolute impulse
reaches a fixed small $\eta$ at time $d\le S_0$. The preceding
test gives a common $S_0$. With $c=\eta/(4(1+S_0))$ start below
$c/(4A)$ and choose $2\ell<d$ so the initial average on $[0,\ell]$
is below $c/A$ and the impulse through $2\ell$ is less than $\eta/4$.
The final average exceeds $c$ with room to spare. Localize as above within these margins and translate the
resulting compact packet off zero velocity, translating the dispersion disk vertically
and preserving the field norm. Reuse this fixed experiment after
the preceding windows at successively larger scales as in the finite design of Lemma~\ref{lem:screened-windows}.
Fix $n$ before the release scale $a=\kappa\varepsilon$.
Theorems~\ref{thm:echo-incoming-layer} and
\ref{thm:maxwellian-echo-layer} realize the input. The dispersion
comparisons in Lemmas~\ref{lem:layer-penrose-transfer}
and \ref{lem:maxwellian-layer-dispersion} preserve the root count
on the finitely many scaled circles by their positive margins.
The integrated field comparison preserves both strict averages,
as detailed in Theorems~\ref{thm:echo-cumulative-penrose}
and \ref{thm:maxwellian-cumulative-penrose}. Time dilation divides
each width by $a$ and multiplies each root by $a$. Thus the
integrated real parts sum to more than $n\gamma d$.
\end{proof}
\section{Periodic standing waves and smooth metastability}\label{sec:edges}
A waterbag of constant signed height is transported as long as its
two boundaries move with the characteristic flow. To construct a
standing wave we have to close both boundaries after the same time
period. We work entirely in \eqref{screen}, with period $2\pi$ in
$s$. The small wave amplitude denoted by $\epsilon$ in the edge
estimates is $\alpha$ in Theorem~\ref{C}.
For a $2\pi$-periodic potential in space and time let
$e=\cos x\cos s$, $\alpha=\langle\phi e\rangle/\langle e^2\rangle$
with normalized averages in both variables.
A waterbag has constant height $h$ between two graphs $v_-(s,x)$
and $v_+(s,x)$ and vanishes outside. For a frame of speed $k$,
center $x_*$ and velocity width $\lambda>0$, write
$y=x-ks-x_*$ on a lift, $p=(w-k)/\lambda$.
We say a population rotates on a time interval if the same labels
satisfy throughout, for some fixed $K\ge1$,
\begin{equation}\label{rot}
 |y|<1,\qquad K^{-1}\le |(y,p)|\le K,\qquad
 K^{-1}\lambda l-K\le\Delta\arg(y-ip)\le K\lambda l+K
\end{equation}
on every subinterval of length $l$, with continuous argument.
Use $dx\,dw$ area for these signed populations.

\begin{main}[Periodic waterbags]\label{C}
For all small $\alpha>0$, \eqref{screen} has periodic
distributional solutions $g=h{\bf1}_{v_-<w<v_+}$ with $h<0$,
smooth edges of period $2\pi$ and
$\phi=\alpha e+O(\alpha^2)$ in joint $C^1$ modulo a constant.
Both frames $(\pm1,\pi,\sqrt\alpha)$ have time-$2\pi$ invariant
sets of area at least $\lambda/K$ satisfying \eqref{rot} for all time
with $g=h$.
\end{main}

The negative constant $h$ measures a deficit relative to the bulk.
The jump across the two boundaries permits an exact periodic solution.
When the jumps are smoothed we compare the true motion with a periodic
approximation over a long finite interval.
\begin{main}[Smooth metastability]\label{smooth}
Fix $1<\sigma<2$ and an even Gevrey-$\sigma$ probability
density compactly supported in $(-1,1)$. Choose a sufficiently large
integer $N$ and then a sufficiently small fixed $\alpha>0$ on the
branch of speed $1+(N+(\sqrt5-1)/2)^{-1}$ at zero amplitude.
For every sufficiently small width $\delta>0$ there are smooth
signed solutions within $C e^{-cD}$ in distribution and force
supremum norms of a smooth periodic preparation for
$|s|\le\exp(c_*\sqrt D)$, $D=\delta^{-1/(2\sigma)}$.
Here $\delta$ denotes only the smoothing width. Write $r$ for
a random parameter with the specified density and $V_i(s,x,r)$
for the perturbed graphs indexed by signs $i=\pm1$. The preparation is $h_\delta\mathbb E_r{\bf1}_{V_-<w<V_+}$
with $h_\delta=h+O(\delta^2)$,
$V_i=v_i+O(\delta)$ and $i\partial_r V_i\asymp\delta$ for
$i=\pm1$, $|r|\le1$. Its force differs from the sharp force by
$O(\delta^2)$. In both moving frames $(\pm1,\pi,\sqrt\alpha)$ and also $(0,0,\alpha)$,
$(0,\pi,\alpha)$ there are populations of area at least $\lambda/K$
satisfying \eqref{rot} with $g=h_\delta$ on this window. Write $V^{\rm true}$ for the force of the smooth solution. Whenever
both times belong to the window, for $j\in\mathbb Z$,
\[
 |V^{\rm true}_1(2\pi j)|\ge\alpha/4,\qquad
 |V^{\rm true}_1(2\pi j+\pi/2)|\le K\alpha |V^{\rm true}_1(2\pi j)|.
\]
The geometric and contrast
constant $K$ is uniform in amplitude and width at fixed branch and
law. Tracking constants and width thresholds may depend on amplitude,
and data on the horizon.
\end{main}

\subsection{Finding both edges}
Differentiating the two jumps gives
$\partial_s v_i+\partial_x(v_i^2/2+\phi)=0$,
$\phi=h(1-\partial_{xx})^{-1}(v_+-v_-)$.
In particular each edge has constant spatial mean.
Fix rotation speeds $\pm c$ by writing
$v_i(s,X_i)=(\partial_s+ic\partial_a)X_i$, $X_i=a+u_i$,
where $i=\pm1$ is a sign. For the flat state the response of the
potential at frequency $(k,j)$ to a total potential has multiplier
\[
 \frac{2h c k^2}{(1+k^2)(j^2-c^2 k^2)} .
\]
Thus $h_0=(1-c^2)/c$ gives a resonance at $(1,1)$.
On the even potential space the four reflected modes give one
direction $e$. Prescribe its coefficient and add $b e$ to the
driving potential. These two scalar operations remove the kernel
and the missing range direction.

Here is why this finite-dimensional count continues to apply to
the moving boundaries. With $J_i=\partial_aX_i$ and
$z_i=J_i\delta v_i(s,X_i)$, variation at fixed rotation gives
\[
 (\partial_s+ic\partial_a)(\delta u_i/J_i)=z_i/J_i^2 .
\]
The right hand side must have zero average. This fixes the missing
constant when inverting transport. For $c=1+d$ on the branch of
Theorem~\ref{smooth}, the inverse transport followed by $\partial_a^{-1}$ on
high frequencies above $K_0$ has norm at most
$C(1+1/(K_0^2d))$. Indeed away from the nearest integer zero for
$|k|d$ the quadratic irrational bound gives
$|k|\operatorname{dist}(kc,\mathbb Z)\gtrsim1$, and at zero the
product is $k^2d$. The two derivatives moved to the potential
cost $O(|h|)$ by elliptic inversion. Taking $K_0$ large and then
$d$ small gives contraction at high frequencies. In the remaining
finite block the only possible resonances as $d\to0$ have
$|j|=|k|$, with multiplier $2/(1+k^2)$. The border resolves
precisely the exceptional mode. Lemma~\ref{lem:layer-standing-inverse}
proves the tame estimates, including transfer of derivatives
between the distinct edge speeds, required by Nash--Moser.
The resulting $b$ vanishes at $\alpha=0$ and
$\partial_\alpha b(0,h)=h_0/h-1$. Solving $b/\alpha=0$ for
$h$ therefore removes the extra potential. Theorem~\ref{thm:layer-standing-waterbag}
also computes the higher harmonics \eqref{eq:standing-harmonics}.

\begin{lemma}[Tame inversion for two screened edges with fixed rotation numbers]
\label{lem:layer-standing-inverse}
On the $2\pi$ spacetime torus put $\alpha=(\sqrt5-1)/2$,
$d=(N+\alpha)^{-1}$, $c=1+d$, $h_0=(1-c^2)/c$ for any sufficiently
large integer $N$. Write $G=(1-\partial_{xx})^{-1}$,
$e=\cos x\cos t$, $[p]=\langle p e\rangle/\langle e^2\rangle$
with spacetime averages. For $\sigma=\pm1$ put
$D_\sigma=\partial_t+\sigma c\partial_a$, $X_\sigma=a+u_\sigma(t,a)$,
$v_\sigma(t,X_\sigma)=D_\sigma X_\sigma$.
Use smooth real periodic displacements odd under simultaneous reversal
of both variables, with $u_-(t,a)=-u_+(t,-a)$.
Put $\phi=hG(v_+-v_-)$.
Near $(u,b,h)=(0,0,h_0)$ the map
\begin{equation}\label{eq:standing-bordered}
 (u,b,h)\longmapsto
 \left((\partial_t v_\sigma+\partial_x(v_\sigma^2/2+\phi+b e))_{\sigma=\pm1},
 [\phi],h\right)
\end{equation}
has a smooth tame local inverse for the $C^\infty$ grading. Here $b,h$
are real and the first output has the same symmetries as $u$.
Neighborhoods and estimates may depend on $N$.
\begin{proof}
Use Hamilton's Nash--Moser inverse theorem \cite[Part III, Theorem~1.1.1]{hamilton} (smooth tame map with
smoothly tame family of two-sided differential inverses throughout
a neighborhood). The spaces are tame by finite symmetry projections,
and the map is smooth tame by composition and inversion of torus
diffeomorphisms. Use equivalent Sobolev gradings.
Hold $h$ fixed in the differential, subtracting its known variation.
Write $i,j$ for real signs, $J_i=X_{i,a}$, $q_i=\delta v_i$,
$z_i=J_i q_i(t,X_i)$. Then $q_i,z_i$ are even under joint reversal
with the same signed exchange under spatial reflection. Differentiation gives
\[
 D_i(\delta u_i/J_i)=z_i/J_i^2.
\]
Thus the exact range condition is $\langle z_i/J_i^2\rangle=0$,
with unique odd primitive. Indeed $D_i^{-1}$ off constants loses at
most one derivative. For $k\ne0$ let $m$ be nearest to $|k|d$.
If $m=0$, $|k|\operatorname{dist}(kc,\mathbb Z)=k^2d$.
Otherwise $|k|d\ge m/2$ and
$||k|-Nm-m\alpha|\ge C/m$ by the nonzero integer norm in
$\mathbb Q(\sqrt5)$ (for error below one the conjugate is $O(m)$).
This gives an absolute lower bound in the second case.

For residual variation $f_i$ and amplitude variation $l$, solve
\begin{equation}\label{eq:standing-linear}
 D_i z_i+\partial_a((p+\beta e)(t,X_i))=J_i f_i(t,X_i),
 \qquad p=hG(q_+-q_-),\quad [p]=l,\quad \beta=\delta b .
\end{equation}
This is the pullback of the linear conservation law for $q_i$.
Right sides have zero total mean by oddness. Apply $D_i^{-1}$ on
nonconstants and use the range condition for the constant row
(one independent scalar). This gives a bounded system on $L^2$ pairs
with the indicated symmetries and one scalar, for smooth data.
Indeed put $M_i=D_i^{-1}\partial_a^{-1}$, zero on spatial means,
so the potential term becomes $M_i\partial_{aa}(p\circ X_i)$,
with time unchanged in compositions. The inner operator has norm
$\le C|h|$ from $z$ to $L^2$ for $u$ small in $C^2$, by the chain
rule and the spatial multipliers of $G$.

Let $Q$ project to $\max(|k|,|n|)>K$ in space and time, with $K$
fixed large. Then $\|QM_i\|_{2\to2}\le C(1+1/(K^2d))$:
for $|k|\ge K/3$ use the arithmetic above, and otherwise $|n|>K$
is nonresonant. Hence the high block is identity plus an operator
of norm below $1/4$, choosing $K$ first, $N$ large and $|h|\le3d$.
At the flat point the two frequency blocks decouple.
For a homogeneous solution on the low block spatial means vanish,
and for $k\ne0$ the Fourier equations give
\[
 q_{i,kn}=-\frac{k}{n+ick}(p+\beta e)_{kn},\qquad
 p_{kn}=\frac{2h_0 c k^2}{(1+k^2)(n^2-c^2 k^2)}(p+\beta e)_{kn}.
\]
The multiplier equals one only at $|k|=|n|=1$ on this block:
as $d\to0$ the only candidates have $|n|=|k|$, giving $2/(1+k^2)$.
There $p$ is a multiple of $e$ by both reflections, so the border
fixes it and forces $\beta=0$. This square finite block is invertible.
Low rows vary continuously in operator norm, since moving the
pullbacks to smooth test functions by change of variables gives
continuous $L^2$ kernels (use the unexpanded $D_i^{-1}\partial_a$
on each fixed output mode). High rows on finite inputs are continuous
as well. The Schur complement stays invertible for fixed $N$ on a
small neighborhood. Thus $\|z\|_2+|\beta|\le C_N(\|f\|_{H^1}+|l|)$,
where the left norm is Lebesgue $L^2$.

Write $|\,\cdot\,|_s$ for $H^s$, $A=|f|_1+|l|$. We prove inductively
\begin{equation}\label{eq:standing-tame}
 |z|_s\le C_{s,N}(|f|_{s+1}+|l|+(1+|u|_{s+6})A),\qquad s\ge1.
\end{equation}
Call this right side the order $s$ budget, allowing constant changes.
Keep $|u|_{10}$ bounded on the same neighborhood.
Using only $z$ through $s-1$, \eqref{eq:standing-linear} controls
$D_i z_i$ in $H^{s-1}$ within this budget. Hence the spatial mean
of $z_i$ and $Z_i=\partial_a^{-1}z_i$ are controlled in $H^s$,
since $\partial_t Z_i=\partial_a^{-1}D_i z_i-ic\partial_a Z_i$.
Likewise $Gq_i$ and $\partial_xGq_i$ are controlled in $H^s$: use
$q_{i,t}=f_i-\partial_x(v_i q_i+p+\beta e)$ for the time derivative
and bounded spatial multipliers for the space derivative.

Explicitly the bookkeeping here and below uses the product bound at
order $r\ge2$ by $C_r(|b|_r|y|_2+|b|_2|y|_r)$ for $by$ and the
composition bound $C_r(|y|_r+|u|_r|y|_3)$ for $y\circ X$ at $r\ge3$,
also for inverse maps. Through order three use bounded coefficient
derivatives and the chain rule directly starting at $L^2$.
Thus $|z|_3$ costs $C_N(|f|_4+|l|)$. At higher orders the high
coefficient terms cost at most $C_{s,N}(1+|u|_{s+3})(|f|_4+|l|)$,
absorbed by interpolation between $10,s+6$ for $u$ and $1,s+1$
for $f$ when $s+3>10$. The three extra coefficient derivatives cover
two derivatives of $X$ and a further differentiation of coefficients.
The same bounds apply to the intermediate primitives above at low
order three by their derivative gain.

Expand
\[
 \partial_{aa}(p\circ X_i)=J_{i,a}p_x\circ X_i+
 J_i^2(p-h(q_+-q_-))\circ X_i .
\]
Only the $q$ terms need attention. For $j\ne i$ put
$F=X_j^{-1}\circ X_i$, $B=D_iF-jc=(v_i-v_j)\circ X_i/(J_j\circ F)$,
bounded away from zero. With $b_1=J_i^2/(J_j\circ F)$,
\[
 b_1 z_j\circ F=D_i((b_1/B)Z_j\circ F)
 -D_i(b_1/B) Z_j\circ F-(b_1/B)(D_j Z_j)\circ F
 +b_1\langle z_j\rangle_a .
\]
Here $D_jZ_j$ is the spatial primitive of $J_j f_j\circ X_j$
minus the spatially mean-free part of $(p+\beta e)\circ X_j$,
both controlled in $H^s$. Since $M_iD_i=\partial_a^{-1}$, the
entire cross term after $M_i$ is controlled in $H^s$. These identities
hold distributionally by change of variables.

It remains to invert $I-ihQM_i J_i$ on $Qz_i$, where $i$ denotes
the sign and $J_i$ acts by multiplication. Low input is controlled
by finite projection. The perturbation has $L^2$ norm below $1/2$
by the same choice of $K,N$. Commute derivatives of order $s$
through the multiplier and absorb the undifferentiated coefficient
term in $L^2$. The commutator costs for $s\ge4$ at most
$C_s(|J_i|_s|z|_2+|J_i|_3|z|_{s-1})$ by the differentiated product
rule and Sobolev interpolation, and for smaller orders bounded
coefficient derivatives times $|z|_{s-1}$. To justify regularity
use a first difference quotient on the equation differentiated
$s-1$ times. The leading translated coefficient has the same
supremum bound and the remaining products obey the same estimates
using averages of translated derivatives. Weak compactness gives
\eqref{eq:standing-tame} without order-dependent smallness.

The odd primitive recovering $\delta u$ costs one more derivative
and is tame. Continuity of the inverse family follows by applying
the estimates to differences with the old solution fixed. The inverse
difference identity then gives the derivative $-L^{-1}(\delta L)L^{-1}$
for the differential $L$ of \eqref{eq:standing-bordered}, and iteration
gives tame derivatives of each order. Hamilton's theorem applies.

The coefficient interpolation in the induction uses
$(s-7)/(s-4)+3/s\le1$ for $s>7$, so the loss in
\eqref{eq:standing-tame} stays fixed even after estimating the
opposite edge.
\end{proof}
\end{lemma}

\begin{theorem}[Exact standing screened waterbags with occupied resonances]
\label{thm:layer-standing-waterbag}
Fix any finite $M\ge3$. For sufficiently large fixed integer $N$
depending on $M$, put $d=(N+(\sqrt5-1)/2)^{-1}$, $c=1+d$,
$h_0=(1-c^2)/c$. On the $2\pi$ circle there is a smooth branch
of real heights $h=h_0+O(\epsilon)$ and smooth edges
$v_\pm=\pm c+O(\epsilon)$, $2\pi$ periodic in time, such that
\[
 g=h{\bf1}_{v_-<w<v_+},\qquad
 \phi=(1-\partial_{xx})^{-1}\int_{\mathbb R}g\,dw,\qquad U=-\phi_x,
 \qquad g_t+w g_x+U g_w=0
\]
distributionally for all time. For every sufficiently small
$\epsilon>0$, modulo spatial constants,
$\phi=\epsilon\cos x\cos t+O(\epsilon^2)$, even in each variable,
with errors in every fixed $C^r$ for fixed $N$.
For $1\le m\le M$, the normalized spatial Fourier coefficients satisfy
\begin{equation}\label{eq:standing-harmonics}
 \widehat U_m(t)=-\mathrm{i}m\epsilon^m d^{2-2m}
 \left(C_m\cos(mt)+O_M(d)+O_N(\epsilon)\right),\qquad C_m>0 ,
\end{equation}
where $\mathrm{i}^2=-1$ and $C_m$ is independent of $N$.
Each modulus drops by at least half from time zero
to $\pi/(2m)$, and the first drops by a fraction tending to one
as $\epsilon\to0$. The field cannot be an arbitrary translation
of one waveform. Both phase speeds $\pm1$ are strictly inside the bag.
\begin{proof}
Use \eqref{eq:standing-bordered} of Lemma~\ref{lem:layer-standing-inverse}
with outputs $(0,\epsilon,h)$. The resulting scalar $b(\epsilon,h)$
vanishes at $\epsilon=0$ for all nearby $h$. Linearizing gives
$\partial_\epsilon b(0,h)=h_0/h-1$ since the potential response
on $e$ is $h/h_0$ times the total potential there. Thus $b/\epsilon$
extends smoothly with nonzero $h$ derivative at $(0,h_0)$. Solve
$b=0$ by the scalar implicit function theorem. The two Burgers
equations are exactly the jump conditions by differentiating the
Heaviside functions. The velocity integral is $h(v_+-v_-)$ and the
symmetries give the claimed parity. The first edge coefficients are
\begin{equation}\label{eq:standing-first}
 a_i=-\frac{ic\cos x\cos t+\sin x\sin t}{c^2-1},
 \qquad i=\pm1
\end{equation}
with $i$ a real sign. These solve the linear equations with
potential $e$ and have zero mean as derivatives $D_i\delta u_i$.

Use Taylor coefficients and modes $\exp(\mathrm{i}(kx+nt))$.
At order $m$ the edges have $|k|,|n|\le m$ by induction on products
in the Burgers equations, using the flat inverse off the fundamental
and constants. For $k=m\ge2$ only top spatial coefficients of lower
orders can enter the quadratic term, and variations of $h$ cannot enter.
Writing $V_i(m,n)$ for this edge coefficient, one has
\[
 (n/m+ic)V_i(m,n)+\frac{h_0}{1+m^2}(V_+(m,n)-V_-(m,n))
 =-\frac12\sum_{r=1}^{m-1}\sum_l V_i(r,l)V_i(m-r,n-l).
\]
For $n=-m$ the plus diagonal before coupling is $d$, the minus
diagonal is $-1-c$. For $|n|<m$ both stay separated from zero
as $d\to0$. Thus by induction
\[
 V_+(m,-m)=d^{1-2m}(A_m+O_M(d)),\quad
 A_1=-1/4,\qquad
 A_m=-\frac{\sum_{r=1}^{m-1}A_r A_{m-r}}
 {2(1-2/(1+m^2))}<0\quad(m\ge2).
\]
Indeed the right sides are $O_M(d^{2-2m})$ and eliminating the
minus row gives plus divisor $d(1-2/(1+m^2))+O_M(d^2)$.
The minus coefficient and both interior coefficients are
$O_M(d^{2-2m})$, with the reflected conclusion for $n=m$ by
symmetry. The base case follows from \eqref{eq:standing-first}.
Multiplication by $h_0/(1+m^2)$ gives
\eqref{eq:standing-harmonics} with $C_m=-4A_m/(1+m^2)$.
For $m=1$ the leading coefficient is exactly $\cos t/2$.
Taylor remainders are taken only after fixing $N$.
\end{proof}
\end{theorem}

\subsection{Where the particles are}
In a moving frame the averaged Hamiltonian on time $\sqrt\alpha s$
is $p^2/2-\cos y/2$. In a fixed frame the first average vanishes.
Writing $\phi=\alpha e+\alpha^2R_\alpha$ up to constants, squaring
the first edge variation \eqref{eq:standing-first} in the averaged
flux gives
$\langle R_0\rangle_s=\cos(2x)/(4(3c^2+2))$ modulo constants.
The momentum substitution $w=\alpha(p+\sin x\sin s)$ adds the
average $\sin^2x/4$. Thus on time $\alpha s$ the Hamiltonian is
\[
 p^2/2-\frac{3c^2}{8(3c^2+2)}\cos(2y)
\]
up to a constant. For a potential $-D\cos(ky)$ the quartic term is
$-Dk^4y^4/24$. In oscillator coordinates
$y=\sqrt{2I/(k\sqrt D)}\sin\theta$, its angular mean is
$-k^2 I^2/16$. Removing the oscillatory quartic by a periodic
primitive gives frequency $k\sqrt D-k^2 I/8+O(I^2)$.
Both wells therefore have nonzero twist on small annuli.
A single period gives vanishing twist in the limit. Instead iterate
the period map a number of times nearest to $1/(2\pi\lambda)$.
Averaging now gives convergence to the time-one pendulum map.
The invariant curves in Theorem~\ref{thm:layer-standing-trapping}
bound an annulus for this iterate. Taking its images over one
iteration cycle restores invariance under the original map, with
the intermediate-time bounds retaining the margins. The area
factor is $\lambda$ from $dw=\lambda\,dp$ at fixed position.
The fixed-frame shear preserves comparable radii and changes
argument by a bounded amount since $|\sin x|\le |y|$.

\begin{theorem}[Indefinite rotation inside a periodic screened waterbag]
\label{thm:layer-standing-trapping}
For the $2\pi$-periodic signed waterbag of
Theorem~\ref{thm:layer-standing-waterbag}, fix $N$ as there and take
$\epsilon>0$ sufficiently small. In each of the following frames
there is a set at time zero of $dx\,dw$ area at least $C^{-1}\lambda$
invariant under the time-$2\pi$ particle map. Its trajectories satisfy
$\dot x=w$, $\dot w=-\phi_x$, $g=h<0$ for all real time and, on lifts,
\[
 \begin{array}{c|c|c|c}
 s&x_*&\lambda&(y,p)\\ \hline
 \pm1&\pi&\sqrt\epsilon&(x-st-\pi,(w-s)/\lambda)\\
 0&0,\pi&\epsilon&(x-x_*,w/\lambda-\sin x\sin t)
 \end{array}
\]
with $|y|<1$, $C^{-1}\le |(y,p)|\le C$. The continuous argument
of $(y,-p)$ advances by between $C^{-1}\lambda T-C$ and
$C\lambda T+C$ on every interval of length $T\ge0$.
The same bounds with adjusted constants hold using $(w-s)/\lambda$
in place of $p$. Constants may depend on $N$ but not on time
or $\epsilon$. Thus rotating populations occupy positive area in
the source distribution itself.

If the period and velocity scale are free, the same solutions admit
peak force $1+O_N(\epsilon)$ and traveling trapped area bounded below
independently of $\epsilon$, at period $2\pi\sqrt\epsilon$ and bag
width $(2c+O_N(\epsilon))/\sqrt\epsilon$.
\begin{proof}
Discard spatial constants and write
$\phi=\epsilon\cos x\cos t+\epsilon^2 R_\epsilon$.
First determine the time average of $R_0$. Write $b_i$ for the
second Taylor coefficient of the edges and use bars for time means.
Averaging the Burgers equations gives, modulo constants,
$ic\bar b_i=-\bar R_0-\overline{a_i^2}/2$ for signs $i=\pm1$.
By \eqref{eq:standing-first} the last squared term including its
factor $1/2$ has cosine coefficient $1/(8(c^2-1))$ at frequency two
and no other nonconstant mode. The height variation times the first
edge variation averages to zero. Hence
\[
 (-\partial_{xx}-1+2/c^2)\bar R_0=\cos(2x)/(4c^2),
 \qquad \bar R_0=\cos(2x)/(4(3c^2+2))
\]
on nonconstant modes, where the multiplier is strictly positive.

Use slow time $\tau=\lambda t$. For $s=\pm1$ the scaled Hamiltonian
is $p^2/2+\cos(x)\cos t+\epsilon R_\epsilon(x,t)$ with
$x=y+st+\pi$. Its limiting fast average is $H=p^2/2-\cos y/2$.
For $s=0$ the generating function $xP-\epsilon\cos x\sin t$
gives $w=P+\epsilon\sin x\sin t$ and cancels the leading potential.
Setting $P=\epsilon p$ gives in slow time
$(p+\sin x\sin t)^2/2+R_\epsilon(x,t)$, with limiting average
\[
 H=p^2/2-B\cos(2y),\qquad B=3c^2/(8(3c^2+2))>0 .
\]
The scaled equations in each case are Hamiltonian by direct
substitution, with periodic fast coefficients and $O(\lambda)$
errors from their limiting fast systems in every fixed smooth norm.

On compact small libration annuli the flow through any slow time
in $[0,1]$ is $O(\lambda)$ close in every fixed $C^r$ of initial
points to that of $H$. Indeed subtract the average of the limiting
vector field, take its bounded periodic fast primitive, and integrate
along the path by parts, gaining $\lambda$ in the time integral.
Apply Gronwall, also to the finite variational systems through order
$r$ (their bounds follow successively on the compact interval).
A slightly larger neighborhood justifies the compact restriction by
continuation. With $q=\lfloor1/(2\pi\lambda)\rfloor$, the $q$th
iterate of the period map in scaled coordinates therefore tends
smoothly to the time-one map of $H$.

For $H=p^2/2-D\cos(ky)$, $D>0$, $k=1,2$, the small action expansion
is $-D+k\sqrt D I-k^2 I^2/16+O(I^3)$:
in oscillator coordinates of frequency $k\sqrt D$ average
$-Dk^4 y^4/24$ with $y=\sqrt{2I/(k\sqrt D)}\sin\theta$,
removing the zero-mean quartic by its periodic angular primitive
divided by the frequency. Thus the time-one map has nonzero twist.
Choose two separated small positive action intervals within $|y|<1$
with a fixed gap. We use the following local form of the invariant curve theorem
\cite{moser,FK}. For a smooth integrable annulus map
$(\theta,I)\mapsto(\theta+\omega(I),I)$ with $|\omega'|$ bounded
below, fix an interior action with Diophantine rotation number
$\omega(I)/(2\pi)$. Smooth embeddings sufficiently close in the
smooth topology on a neighborhood of that circle, with the
intersection property for essential simple curves there, have
a nearby invariant graph of that rotation number. In the normal
form of \cite[author version, Theorem~8 and Section~9.3]{FK},
the twist permits adjustment of the action to remove the angular
counterterm, and intersection rules out a nonzero transverse
translation. We apply this statement on each of the two intervals
to the iterate for sufficiently small $\lambda$. Indeed one can fix an interior Diophantine rotation
in each twist interval, the maps converge on larger annuli, and
the intersection property holds because each simple essential
curve bounds a disk about the center in the plane and its image
encloses equal area and still contains the center by closeness.
The graphs can be taken arbitrarily close to the chosen circles.

The region between the two graphs is invariant under the iterate
by preservation of the bounded interiors, and has scaled area
bounded below. Throughout each intervening block the averaging
estimate keeps it in a fixed slightly larger compact libration
annulus avoiding the origin. The autonomous angular speed of
$(y,-p)$ there is $(p^2+Dky\sin(ky))/(p^2+y^2)$, bounded above
and strictly below away from zero. Uniform path closeness controls
the lifted angle difference by $O(\lambda)$ over a block, so each
full block contributes between fixed positive constants. Summing
over blocks in both time directions and bounding partial blocks
proves the angle estimate. Take the union of the first $q$ period
images of the region to obtain period invariance, with the same
bounds by shifting time. The shear in the stationary frame has
bounded inverse and bounded angular displacement by continuous
interpolation since $|\sin x|\le |y|$. Scaling restores area factor
$\lambda$ and the fixed gap $c-1>0$ keeps all sets strictly inside
the bag for small $\epsilon$.

Indeed for any $L>0$ the rescaling
$g_L(t,x,w)=L g(Lt,x,w/L)$ multiplies the density and force by
$L^2$ at time $Lt$, as required by the transport equation, and
multiplies phase area by $L$. Take $L=\epsilon^{-1/2}$ and use
$U=\epsilon\sin x\cos t+O_N(\epsilon^2)$.
\end{proof}
\end{theorem}

The invariant annuli for the two moving frames together with
the periodic edges prove Theorem~\ref{C}. We next consider whether
smoothing can retain the same population over many periods.
\subsection{Keeping a smooth transition}
First construct a periodic approximation by expanding each edge
in the width. The first variation in the straight coordinates is
$i r/J_i$ for sign $i$, so evenness of the smoothing law cancels
its average. At higher orders separate the average over $r$ from
its centered part as in Proposition~\ref{prop:layer-standing-preparation}.
For a truncation at $P_1$ the directional inverse of
Lemma~\ref{lem:layer-standing-directional} spends a radius of
order $1/P_1$ per step. The resulting coefficient bound in
Theorem~\ref{thm:layer-standing-window} is
$C^j(CP_1^{2\sigma})^{j-1}$. Take $P_1=\lfloor c_1D\rfloor$
so $C^2\delta P_1^{2\sigma}<1/2$. This leaves a graph
residual exponentially small in $D$.

\begin{lemma}[Polynomial time control of standing edges]
\label{lem:layer-standing-evolution}
Fix integers $L\ge2$, $s\ge0$, then $N$ sufficiently large depending
on $L$ and the harmonic count in Theorem~\ref{thm:layer-standing-waterbag}.
For its edges $v_i$, signs $i=\pm1$, height $h$ and
$G=(1-\partial_{xx})^{-1}$ put
\[
 (Aq)_i=-\partial_x(v_i q_i+hG(q_+-q_-)).
\]
On pairs of zero spatial means the evolution $S(t,b)$ of $q_t=Aq$
on the circle satisfies
\[
 \|S(t,b)\|_{H^s\to H^s}\le C(1+|t-b|)^2,\qquad |t-b|\le\epsilon^{-L}
\]
for sufficiently small positive $\epsilon$, uniformly in $b$.
On the symplectic orthogonal of the translation tangents modulo
those tangents the bound is $C$. Constants may depend on $s,L,N$
and the branch. On unrestricted pairs the period map has a
nontrivial Jordan chain at one.
\begin{proof}
The conserved skew pairing of mean-free solutions is
$\omega(q,r)=\sum_i i\int q_i\partial_x^{-1}r_i\,dx$
with mean-free primitive, since the signed diagonal times the
flux matrix is self-adjoint. The solutions $T=(v_x,v_t)/\epsilon$
(two columns) have zero means and pair to zero since
$\sum_i i\int v_i^2$ is constant by the flux equations and
self-adjointness of $G$. At zero amplitude they are independent
in the real four-dimensional first harmonic $P$ by
\eqref{eq:standing-first}, at every time. Use $P$ also for the
projection and $Q=1-P$ on mean-free pairs.

Write $Cq=\omega(T,q)$ componentwise. Choose $B$ the minimum norm
right inverse of $C|_P$ in the constant metric given by the signed
diagonal times the flat flux matrix (positive for large $N$).
Use coordinates
\[
 q=Ta+B b_0+(I-BC)z,\qquad b_0=Cq,\quad z\in QH^s.
\]
Indeed $PT$ and $B$ are complementary at zero and hence nearby.
Extract $a$ from $Pq$ along $B$, then $z=Q(q-Ta)$. Since $AT=T_t$,
\[
 b_0'=0,\qquad z'=Dz+F b_0,\qquad a'=H z+K b_0 .
\]
The coefficients other than $D$ are bounded and $D=QAQ$ plus
smooth kernel terms, since extracting $a'$ only tests against smooth
functions. At zero $D$ is just the flat restriction. All coefficients
are smooth periodic in time and smooth in amplitude. Each Taylor
order has finite space and time Fourier support (finite shifts for
differential operators), bounded independently of large $N$.
Indeed the branch has this property by the Taylor recursion in
Theorem~\ref{thm:layer-standing-waterbag}. The flat flow on $P$
is isometric for the chosen metric and preserves $\omega$, so
the flat columns of $B$ and $T$ move by that same flow and the
Gram matrices inverted at order zero are constant.

The reduced evolution respects reflection $Rq_i(x)=-q_{-i}(-x)$
and joint reversal $q(t,x)\mapsto q(-t,-x)$ by the branch symmetries
and the intrinsic complement above (the tangent span is preserved,
the pairing changes at most by a sign and the metric is invariant).
Complexify and in each $R$ parity use just positive indices $k\ge2$,
extending to negative by reflection. Write $D=-\mathrm{i}\mathcal A$.
The time Fourier coefficients of $\mathcal A$ are real by composing
joint reversal with complex conjugation, acting on these coordinates
as $z(t)\mapsto\overline{z(-t)}$. Diagonalize the flat frequency
matrix by real eigenvectors analytic in $1/k$ near zero, differing
from the coordinate vectors by $O(k^{-2})$ by the flat flux formula.
Its frequencies are
\[
 \nu_{k,\pm}=\pm\Omega_k,\qquad
 \Omega_k=k\sqrt{c^2+2(1-c^2)/(1+k^2)} .
\]
Conjugate also by $\langle k\rangle^s$ and retain the notation.

Construct $W=I+\sum_{j=1}^{L-1}\epsilon^j W_j(t)$ so
$W_t+\mathrm{i}(\mathcal A^* W-W\mathcal A)$ vanishes through
order $L-1$. At order $j$ the known term divided by $\mathrm{i}$
has real Fourier coefficients and is skew-adjoint at each time.
Thus its time mean on every diagonal entry vanishes. Divide its
negative elsewhere by $n+\nu_{k,\sigma}-\nu_{l,\rho}$ for time
frequency $n$, setting the exceptional diagonal to zero.
This preserves real coefficients and self-adjointness.
For bounded shifts and $n$ the other divisors are separated from
zero for sufficiently large fixed $N$. Indeed
$\Omega_k=k+d f(k)+O(d^2 k)$ with
$f(k)=k(1-2/(1+k^2))$ positive with derivative
bounded below by one on $[2,\infty)$. For differences the remainder
is $O(d^2|k-l|)$ by differentiating the expansion in real $k$.
For sums only bounded indices can resonate. Shift and time bounds
through the required order are fixed before choosing $N$, since
division does not enlarge support.

Along each fixed shift all entries have convergent Laurent expansions
at infinity in $1/k$. At positive Taylor orders the same-sign part of
$\mathcal A$ has leading term $k$ times scalar convolution by the
real velocity coefficient in each sign, self-adjoint at leading order.
The opposite-sign part is $O(k^{-1})$ by the eigenvector estimate
and screening. Reflection only affects finitely many entries here.
Inductively the same-sign entries of $W_j$ are $O(1)$ and opposite
ones $O(k^{-1})$. Indeed the order-one terms in the same-sign
defect cancel since the leading scalar convolutions commute at
each time, leaving order zero by the expansions. Opposite-sign
products cost at most order zero and their divisor grows linearly.

For the full Taylor remainder divided by $\epsilon^L$, the same
bounded defect estimate holds. On shifts $|m|\le k/2$ the weight
ratio differs from one by $O_s(|m|/k)$ and eigenvector corrections
cost $O(k^{-2})$. Thus modulo bounded matrices the remainder in
$\mathcal A$ is scalar per sign, $k$ times convolution by a real
function. Larger shifts including reflected terms are bounded by
row and column summation using arbitrary smooth decay against
polynomial weights. Each $W_j$ is finite scalar convolution per
sign plus an order minus one matrix of finite bandwidth. Commuting
$k$ past a finite shift costs its shift size, and boundary errors
from truncating convolution at $k=2$ are bounded by smooth decay.
This gives a uniformly positive energy with derivative at most
$C\epsilon^L$ times the energy in absolute value for $z'=Dz$.
Integrate in either direction and then integrate the two triangular
couplings. Smooth-data calculations extend by density by ordinary
smooth transport with bounded lower order terms.

Finally the Galilean family $v_i(t,x-ut)+u$ gives the solution
$\mathbf 1-t v_x$ on unrestricted pairs, proving the Jordan assertion.
Removing translation solutions and their conserved pairings leaves
simple frequencies in each parity, so reversibility cancels diagonal
energy defects without an unbounded change of transport variables.
\end{proof}
\end{lemma}

\begin{theorem}[Kinetic smoothing through polynomially many standing periods]
\label{thm:layer-standing-smoothing}
Fix $L,N$ as in Lemma~\ref{lem:layer-standing-evolution},
integer $s\ge3$, and the standing solution there. Use a probability
average $\mathbb E$ over smooth initial graph pairs
$v_i(0,x)+r_i(0,x,\xi)$ with compact parameter space, and take
\[
 g(0)=h\,\mathbb E{\bf1}_{v_-+r_-<w<v_++r_+}.
\]
No reflection is required. Suppose the supremum over parameters
of the initial $H^s_x$ errors is at most $\delta$, and
$\|\mathbb E r(0)\|_{H^{s-1}}\le\eta\le\delta$.
For small $\epsilon>0$, $1\le T\le\epsilon^{-L}$ put
\[
 D=\delta+T^4\eta,\qquad E=T^3(\eta+D^2).
\]
If $T^4 D$ is sufficiently small, the exact screened transport
solution with $U=-\partial_x G\int g\,dw$ on $[-T,T]$ retains
this representation with moving graphs $v_i+r_i$ and satisfies
\[
 \sup_{\xi,t}\|r(t)\|_{H^s}\le C D,\qquad
 \sup_t(\|\mathbb E r(t)\|_{H^{s-1}}+
 \|U(t)-U_{\rm bag}(t)\|_{H^s})\le C E .
\]
Constants depend only on the fixed indices and branch.
The phase space $L^1$ error is $O(D)$. Smooth initial distributions
remain smooth. Each graph mean is conserved, hence also total mass.
For smooth data the momentum, kinetic plus screened potential energy
and transport Casimirs are conserved, without requiring equality
to the reference values.

In particular convolution in velocity with a centered smooth compact
probability kernel of radius $\delta$ has $\eta=0$ (allow fixed norm
factors). Joint spatial and velocity convolution with a centered
smooth compact kernel has $\eta=O(\epsilon\delta^2)$.
For either, $T=\epsilon^{-L}$ is admissible with
$\delta\le c_0\epsilon^{4L}$ for sufficiently small fixed $c_0$.

Every modulus drop of the reference persists up to additive $O(E)$
at every repeated pair of sample times. In each frame of
Theorem~\ref{thm:layer-standing-trapping}, if $TE/\lambda$ is
sufficiently small, a set of initial area $\gtrsim\lambda$ with
$g=h$ satisfies its confinement and angle bounds throughout
$[-T,T]$ with adjusted constants. In particular the convolution
example at the indicated full horizon has diverging rotation counts
in all four islands, and repeated nonrigid first harmonic modulation.
\begin{proof}
Evolve every graph by forced Burgers with the common screened field.
Their jump equations give the kinetic equation by superposition.
Local smooth existence up to loss of a uniform slope or boundedness
follows by characteristic iteration: given graphs compute the force,
solve forced characteristics and invert their spatial maps, initially
identity. On a short interval bounded slopes persist by the Riccati
equation with bounded force derivative, and differences in supremum
norm contract by the time factor since $\partial_xG$ is bounded on
continuous functions. Higher spatial derivatives propagate successively
by differentiating transport, as the field gains one derivative.
Parameter regularity follows from the common smooth flow.
Until the bootstrap below closes, work with separated graph families.

Write $m=\mathbb E r$, $R=\sup_{\xi,|t|\le T}\|r\|_{H^s}$, using
shortened intervals during continuation. Then
\[
 m_t=A m-\partial_x\mathbb E(r^2/2)
\]
componentwise. Subtract its conserved spatial means, treating $A$
on those constants as an $O(\eta)$ source. Duhamel and
Lemma~\ref{lem:layer-standing-evolution} give
$\sup\|m\|_{H^{s-1}}\le CT^3(\eta+R^2)$. This also bounds the
force error in $H^s$. To regain the derivative use the exact
straightening $X_i=a+u_i$, $J_i=X_{i,a}$ of
Lemma~\ref{lem:layer-standing-inverse}. With $z_i=J_i r_i(t,X_i)$,
\[
 (\partial_t+ic\partial_a)z_i+
 \partial_a(z_i^2/(2J_i^2))=J_i(U-U_{\rm bag})(t,X_i)
\]
where $i$ in the speed is a real sign. Norms are uniformly
equivalent. Differentiating through $s$ and integrating the top
transport term by parts costs $C\|z_i\|_{H^s}^2$ in the norm
derivative by the product rule and $H^s\subset C^1$. Consequently
$R\le C(D+T^4 R^2)$, closing by continuity and preserving separation.
The phase space bound follows by integrating strip widths.
Smoothness follows by transport and conservation follows by
integration by parts (the energy is
$\int w^2g/2+\int (\int g\,dw)G(\int g\,dw)/2$ with the respective
phase and space measures). Convolution averages translated graphs,
so Taylor expansion and centering give the claimed errors.

For trapping use the two bounding invariant curves for the long
iterate in the proof of Theorem~\ref{thm:layer-standing-trapping}.
In scaled coordinates their lengths are uniformly bounded: in the
smooth twist theorem there one takes the invariant embeddings
close in $C^1$ on fixed compact action intervals. The region between
them has area bounded below. Over one block of length
$2\pi\lfloor1/(2\pi\lambda)\rfloor$ the perturbed trajectories
starting there differ from the reference by $O(E/\lambda^2)$
in scaled coordinates, in either direction. Indeed the additional
acceleration in slow time is bounded by this quantity, also after
the stationary shear, and the reference scaled vector field is
uniformly Lipschitz there. If $T$ is shorter than a block use
$O(TE/\lambda)$ instead. Thus each full block loses at most
$O(E/\lambda^2)$ scaled area to escape, by the boundary tube
bound and area preservation of the reference map. Pull back these
losses by the actual area-preserving maps for both time directions.
The total loss is $O(TE/\lambda)$, leaving positive scaled area.
Throughout surviving blocks and final partial blocks path closeness
preserves the compact annulus bounds and positive full-block angle
increments of the reference proof (partial increments stay bounded).
At time zero the fixed edge gap ensures full occupation, propagated
by transport. Rescaling restores the area factor $\lambda$.
Finally Fourier sampling costs $O(E)$ by the field estimate.
\end{proof}
\end{theorem}

\begin{proposition}[Periodic preparations flat in transition width]
\label{prop:layer-standing-preparation}
Fix $N$ and then sufficiently small $\epsilon>0$ in
Theorem~\ref{thm:layer-standing-waterbag}. For $\delta>0$ small
there are smooth negative-height transition profiles
\[
 g^a=h_\delta\int_{-1}^1
 {\bf1}_{V_-(t,x,r)<w<V_+(t,x,r)}\rho(r)\,dr,
 \quad \phi^a=G\int g^a\,dw,\quad G=(1-\partial_{xx})^{-1},
\]
periodic in both variables, with any fixed even smooth probability
density supported inside $(-1,1)$. The graphs are smooth through
$\delta=0$, respect the standing reflections, and
$i\partial_r V_i\asymp\delta$ for signs $i=\pm1$.
Here $V_i=v_i+O(\delta)$, $h_\delta=h+O(\delta^2)$,
$\phi^a=\phi+O(\delta^2)$ in every fixed smooth norm.
The residual $g^a_t+w g^a_x-\phi^a_x g^a_w$ is $O(\delta^m)$
in every fixed $C^k$ for every $m$.

For the exact self-consistent solution starting at $g^a(0)$, on
$|t|\le A\log(1/\delta)$ for every fixed $A>0$, force and distribution
differ from this periodic preparation by $O(\delta^m)$ in supremum
norm for every $m$. Constants and thresholds may depend on all
fixed parameters including $\epsilon,A,k,m,\rho$. Thus a single
family works for times growing faster than $\log(1/\delta)$ by
diagonal selection. The repeated first modulus drop and occupied
rotation bounds in all frames of
Theorem~\ref{thm:layer-standing-trapping} persist on these windows
with adjusted constants.

Conversely, suppose a smooth periodic solution has an open family
of full periodic level graphs $w=V(t,x,r)$ with nonvanishing
velocity derivative of the distribution there, parameterized by
the level or its negative so $V_r>0$. Then the time-period maps
on those graphs are smoothly conjugate to rotations with strictly
increasing rotation numbers on a continuous lift. At each rational
$p/q$ in this interval the entire corresponding graph consists of
$q$-periodic points of the particle map.
\begin{proof}
Use the displacements and symmetries of
Lemma~\ref{lem:layer-standing-inverse} separately at each $r$,
replacing $D_i$ by $D_i+i\delta r\partial_a$ and using the
averaged potential above. Solve the Burgers residual equations
and $[\phi^a]=\epsilon$ to every Taylor order in $\delta$.
At each positive order the unknown displacement and height
coefficients enter by the differential at zero width. All lower
order sources are smooth polynomials in $r$ with the required
symmetries. The $\rho$-mean equation is precisely the bordered
differential with height free and border variation prescribed zero.
Indeed first allow the border output of the inverse to vary, then
choose the height variation to cancel it, since
$\partial_h b=\epsilon(-1/h_0+O_N(\epsilon))\ne0$
by the scalar calculation of Theorem~\ref{thm:layer-standing-waterbag}.

In the centered equation the unknown field drops out. For a
centered displacement correction $u'$ and induced velocity correction
$q$ (holding speeds fixed), solve for a given centered residual $f$
\[
 D_i z=J_i f_i(t,X_i),\qquad
 D_i(u'_i/J_i)=z/J_i^2,\qquad z=J_i q_i(t,X_i)
\]
with $X_i,J_i$ at zero width. Joint oddness gives the first
compatibility, the constant in $z$ enforces the second, and the
odd primitive is unique by the Diophantine estimate of
Lemma~\ref{lem:layer-standing-inverse}. These operations preserve
centering and signed reflection. At first order the mean source
vanishes. For the total velocity variation including speed change,
$D_i z=0$ and $D_i(u'_i/J_i)=z/J_i^2-i r$,
so $z=i r/\langle J_i^{-2}\rangle$ with spacetime average.
This proves the strict monotonicity to leading order.

Realize these jets by smooth Borel extension, cutting each term
of order $j$ off near zero so its joint norms through $j-1$
are below $2^{-j}$. Then graph residuals are flat by Taylor's
theorem. Integrating the jump equations gives smooth residuals
flat in every norm since inversion in $r$ costs only finitely
many inverse powers of $\delta$ per derivative and the density
vanishes near the endpoints.

Evolve the same initial graphs exactly by common forced Burgers.
On a bootstrap of graph errors at most one in $H^3_x$ uniformly
in $r$, their supremal norm $Y$ in this space satisfies the integral
estimate from $Y(0)=0$ with rate $CY+C_m\delta^m$ for every $m$.
Indeed subtract the graph equations, transport the error by the
exact velocity, use uniform smooth bounds of the approximate graphs
in the remaining product and the bounded screened operator on
the averaged error. The ordinary differentiated transport estimate
has constants independent of width. Characteristic continuation
as in Theorem~\ref{thm:layer-standing-smoothing} applies.
Gronwall on the stated intervals costs only a fixed inverse power,
so $Y$ stays flat. The distribution error is $O(Y/\delta)$ by
monotonicity of the approximate graphs. The exact field is thus
$O(\delta^2)$ from the bag and the return-area argument of
Theorem~\ref{thm:layer-standing-smoothing} applies. Choose thresholds
decreasing to zero for successive integer $A$, enforcing errors
below $\delta^A$ relative to the preparation and the trapping
conditions at each threshold.

For the converse, implicit differentiation of transported levels
gives Burgers graphs. Thus $a=V_r>0$ solves
$a_t+(Va)_x=0$. Put $m=\langle a\rangle_x$, constant in time,
and choose a lift $Y$ with $Y_x=a/m$, $Y(t,0,r)=0$.
Then $Y_t+VY_x=b(t,r)$ is independent of $x$, and $Y$ is periodic
in time. Its time-zero coordinate conjugates the map to translation
by $\int_0^{2\pi} b\,dt$. To see strict twist differentiate this
transport equation in $r$ and average against $a/m$ in spacetime.
The material derivative of the periodic $Y_r$ integrates to zero,
so $\langle b_r\rangle_t=\langle a^3/m^2\rangle_{x,t}>0$.
This proves the rational return assertion. In particular having
only isolated periodic orbits at even one required rational rotation
would exclude such a strip.
A profile constant in all gaps of a nowhere dense set of passing
velocities cannot vary smoothly there, since its velocity derivative
vanishes on a dense set. The Taylor argument avoids rational speeds
only at finite orders and gives no exact foliation.
\end{proof}
\end{proposition}

\subsection{Directional estimates and the truncation order}
Only the direction in which the edges are perturbed needs to be
iterated to high order. Accounting separately for the derivative
in that direction keeps the width expansion useful up to order
$\delta^{-1/(2\sigma)}$.
\begin{lemma}[Directional regularity of the standing inverse]
\label{lem:layer-standing-directional}
Fix $1<\sigma<2$. For sufficiently large $N$ and then sufficiently
small amplitude depending on $\sigma,N$, the displacements and edges
of Theorem~\ref{thm:layer-standing-waterbag} are Gevrey of order
$\sigma$ in spacetime (Fourier decay $O(e^{-\gamma |\xi|^{1/\sigma}})$
for some $\gamma>0$).
Use the charts $X_i$ and signs of Lemma~\ref{lem:layer-standing-inverse},
$j=-i$, and for $\xi=(n,k)$ set
\[
 m=|n|+c|k|,\qquad l_i=|n+jck|,\qquad
 |y|_r=\max_i\|\langle m\rangle^3 e^{r l_i^{1/\sigma}}
 \widehat{y\circ X_i}\|_{\ell^2}.
\]
For a vector take the maximum over all four pairs of component and chart.
In particular on a small divisor $n+ick$ the weight in chart $i$
uses $l_i=|n-ick|$, large on that divisor. For $0<r'<r\le r_0$ small, at a fixed
positive branch amplitude the linearized Burgers equations with
right side $\partial_x F$, zero amplitude variation, free height
variation $H$ and zero border variation have a symmetric solution
with velocity variation $q$ satisfying
\begin{equation}\label{eq:standing-directional}
 |q|_{r'}+|H|\le C(r-r')^{-2\sigma}|F|_r .
\end{equation}
Here $F$ is smooth with the required reflections, and $C,r_0$
may depend on the fixed branch and $\sigma$. One may instead fix
height and allow border variation, or omit field, border and
amplitude constraints entirely.
\begin{proof}
We give the weighted estimate first, including an analytic variant
for constructing the branch. Choose $\theta<1$ very close to one,
fixed below. In chart $i$ call $l_i\ge\theta m$ strong, assigning
the origin to both strong sets. Use exponent $\beta=1/\sigma$,
or $\beta=1$ for analytic iterates. In estimates initially cap
$l_i^\beta$ at any common level. These weights are submultiplicative
after exponentiation. In particular products are bounded by the
ordinary $H^3$ algebra proof on absolute Fourier coefficients.
Assume chart displacements small in an isotropic exponentially
weighted Fourier $\ell^1$ norm with twelve polynomial powers,
at radius $R$, weight $e^{R m^\beta}$, $0<R\le1$.
In the analytic case take $r\le(1-\eta)R$ with any fixed small
$\eta>0$, in the Gevrey case take $r$ sufficiently small relative
to the available decay. Smallness may depend on $\theta,\eta$.

Here are details of the coordinate estimates used below.
For analytic charts the transition maps $X_j^{-1}X_i$ (composition
at equal time) have small displacement through ten derivatives on
the strip $|\Im t|<(1-\eta/4)R$, $|\Im a|<c(1-\eta/4)R$.
Indeed real displacements extend with imaginary increments bounded
by the small first derivative times the strip size, so inversion
by contraction stays inside the original strip. The same applies
with one chart the identity. For Gevrey charts, truncating at
$m\le D$ gives analytic charts with the same small bounds on
strips of radius $(R/2)D^{\beta-1}$, with real errors through
ten derivatives $O(e^{-R D^\beta/3})$ also for transitions by
implicit differentiation.

The weak part of $y\circ X_i$ is bounded in its weighted norm by
$C$ times the strong norm in chart $j$ plus $C\|y\|_{H^3}$.
To verify this, partition nonzero frequencies into shells
$[b^u,b^{u+1})$ in $m$ for $b>1$ sufficiently close to one.
For output $\xi$ weak and input $\zeta$ with
$m(\xi-\zeta)\le \kappa(m(\xi)+m(\zeta))$,
$\kappa$ sufficiently small, $l_j(\zeta)=m(\zeta)$ since the
two components of $\xi$ have the same signs as required for
$l_j=m$ and both have sizes $\gtrsim(1-\theta)m$ in scaled units.
Thus one may use whole neighboring shell pairs restricted to
$l_j=m$ on input, choosing their range to include all such pairs
and still have $\sup l_i(\xi)\le\inf m(\zeta)$ on each pair.
Their unweighted $L^2$ norms are bounded by change of variables,
and bounded overlap proves the claim there.
On the remaining pairs, writing $D=m(\xi)+m(\zeta)$, the transition
matrix is bounded by
\[
 C(1+D)^{-8}\exp(-(1-\eta/2)R\,m(\xi-\zeta)
                      +C\|\nabla(X_j^{-1}X_i-a)\|_{\infty,\mathrm{strip}} R D)
\]
in the analytic case. Shift the integration contour opposite to
the signs of the output minus input frequencies and integrate by
parts eight times along the largest scaled difference component
using the full phase, whose derivative has modulus $\gtrsim\kappa D$.
All higher phase derivatives through nine are $O(D)$.
Here $l_j(\xi)=m(\xi)$, so even with caps the weight ratio
costs at most $e^{r m(\xi-\zeta)}$ by the triangle inequality.
Thus these pairs cost an arbitrarily small multiple of the full
weighted norm plus a fixed low frequency remainder by summing the
polynomial tail, taking chart size sufficiently small compared
with $\eta\kappa$. Include this small multiple in the weak
estimate above. In the Gevrey case the truncation argument above at
$D$ gives $C(1+D)^{-8}e^{-\gamma D^\beta}$ on all separated
pairs, sufficient for small $r$. Thus summation proves the claim
with constants independent of caps. In the analytic construction
below we will use the resulting fixed loss of radius.

In chart $i$ put $Z_b=J_i q_b\circ X_i$ for either sign $b$,
$P=(p+\beta_0 e)\circ X_i$ with border variation $\beta_0$ and
$p=hG(q_+-q_-)$, initially with height fixed. The equations read
\[
 (\partial_t+bc\partial_a)Z_b+
 \partial_a(L_b Z_b+P)=J_i f_b\circ X_i,\quad
 L_b=(v_b-v_i)\circ X_i/J_i-(b-i)c .
\]
$L_i=0$ and $L_j$ is small in the weighted algebra by the chart
bounds (for analytic charts use the transition estimate on the
slightly larger strip and eight bounded derivatives).
The pulled back $G$ gains two spatial derivatives in this norm:
factor it into inverses of $1\pm\partial_x$, solving
$(1\pm\partial_a)y=J_i g+(1-J_i)y$ for input $g$ and
differentiating once more for the second gain by the product
rule. This works also with caps.

On the strong high modes $m>K$, divide the $i$ equation by its
transport multiplier. The field term costs at most
$C|h|(1+1/(K^2d))$ times the total weighted norm of $q$ by
the multiplier estimate for $M_i$ in Lemma~\ref{lem:layer-standing-inverse}.
For $j$ the divisor is at least $\theta m$, so this row costs
$C_\theta(\|L_j\|+|h|)$ times that norm. Passing from $Z_b$ to
$q_b\circ X_i$ adds only a small multiple by $J_i-1$.
The weak estimate and low modes now allow absorption, first
choosing $K$ large, then $N$ large and chart size small.
Constants in the weak estimate multiplying strong norms are
uniform here (in the Gevrey case put all separated terms into
the unweighted remainder). Unweighted terms and the scalar border
are controlled by the smooth inverse, using its fixed low norms
uniformly for the analytic iterates. More precisely for the
$H^3$ bound use $H^4$ of $f$, or for $f=\partial_x F$ use
$H^5$ of $F$ which costs $C r^{-2/\beta}$ by the uncapped
weak estimate applied to $F$ and the strong weights. For the
latter application polynomial weights of order five require only
the same transfer proof with the unweighted input of order three
on separated pairs in the Gevrey case by exponential decay.
Equivalently the strong estimates on $F$ give its physical
$H^5$ by applying the weak bound at a slightly smaller radius
and the coordinate argument below. On strong modes the source
costs at most two powers of $m$ on $F\circ X_i$ by
$J_i f\circ X_i=\partial_a(F\circ X_i)$, hence
$C(r-r')^{-2/\beta}$. Let the caps increase to infinity.
Freeing the height uses the fixed smooth response to a unit
height variation, with nonzero border derivative as in
Theorem~\ref{thm:layer-standing-waterbag}. The uncoupled inverse
uses the same range condition and direct division.

For isotropic recovery in physical coordinates, on each output
choose the chart $i$ for which $l_i(\xi)=m(\xi)$ and transfer
from it. For any fixed $\eta>0$ the output radius
$(1-\eta)r'$ works: on sufficiently narrow neighboring shells
with close directions the input covers the weight, using a finite
angular partition and the same $L^2$ argument. On separated pairs
use the preceding weight ratio with $i$ in place of $j$ (in the
Gevrey case decrease the upper radius as needed). In particular
this recovery uses only the input norm, independently of any
equations. It also gives the unweighted source bound claimed above
by applying it directly at radius $r$.

We detail the analytic iteration to justify the coefficient
hypotheses. Solve \eqref{eq:standing-bordered} at fixed $h$ near
$h_0$ with outputs $(0,\epsilon,h)$, starting at zero displacement
and border. Write $\|\,\cdot\,\|_R$ for isotropic analytic
Fourier $\ell^1$ with twelve polynomial powers as above (include
scalars by absolute value). Choose $a<1$ close enough to one and
$1<b<2$ so $b^{\sigma-1}a>1$. At displacement norm small on $R$,
measure the residual by its supremum on the physical strip of
radius $(1-\eta)R$ and the scalar error, calling the sum $E$.
A Newton correction has norm at $aR$ at most $CR^{-P}E$,
and the new error at most $CR^{-P}E^2$ for fixed finite $P$,
provided $CR^{-P}E$ is sufficiently small. Here $\eta$ can
be chosen arbitrarily small relative to $1-a$.

Indeed transform the analytic residual into both charts, estimating
Fourier norms by shifting contours, then use the strong-row proof
with $J_i f\circ X_i$ directly (division costs one power of $m$).
Recover physical $q$ as above, pull back to each chart, and solve
$D_i(\delta u_i/J_i)=Z_i/J_i^2$ by division off constants.
Each operation may spend $O(\eta)R$ in radius: compositions and
inversions by the strip observation, Fourier summation and fixed
derivatives by $\sum_\xi(1+m)^p e^{-\eta Rm}\le C_p R^{-p-2}$.
Take the correction estimate also at $(1+a)R/2$ by choosing
$\eta$ smaller. For the quadratic estimate differentiate the
original map twice along this correction: the inverse coordinate
$Y$ obeys $\dot Y=-(\dot u/J)\circ Y$, so only products of
bounded inverse Jacobians, fixed derivatives, and two correction
factors occur. The screened multiplier is bounded after Fourier
summation. These estimates hold on the required smaller strip
since all intermediate charts remain small. The smooth inverse
used for the linear solve is available throughout: its open
neighborhood requires finitely many real derivatives, which can
be kept small by summing corrections with additional fixed
powers of $R^{-1}$.

Take $R=a^n$ at step $n$. For sufficiently small initial error
induction gives $E_n\le e^{-A b^n}$ with $A$ large, since
$(2-b)Ab^n$ dominates all linear losses in $n$. Corrections
converge in every smooth norm, to the local inverse by uniqueness.
Their Fourier bounds sum to Gevrey order $\sigma$: if
$b^n<m^{1/\sigma}$ then $a^n m\ge m^{1/\sigma}$, and otherwise
use the error factor. The same argument applies to the velocities
and chart transitions by strip composition and differencing.
Take the height on the standing branch. All required Gevrey
coefficient norms are small after decreasing amplitude and radius,
by the summable correction bounds. The height response used above
has Gevrey source by these same estimates.
\end{proof}
\end{lemma}

\begin{theorem}[Fixed-amplitude smooth windows with a choice of initial phase-space data]
\label{thm:layer-standing-window}
Fix $1<\sigma<2$, then $N$ sufficiently large and $\epsilon>0$
sufficiently small as in Lemma~\ref{lem:layer-standing-directional}
and Proposition~\ref{prop:layer-standing-preparation}. Let
$\rho$ be any even smooth probability density supported compactly
in $(-1,1)$ and write $\mathbb E$ for its average.
For small $\delta>0$ put $D=\delta^{-1/(2\sigma)}$.
There are smooth periodic preparations
\[
 g^a=h_\delta\mathbb E{\bf1}_{V_-<w<V_+},\quad
 h_\delta=h+O(\delta^2),\quad V_i=v_i+O(\delta),\quad
 i\partial_r V_i\asymp\delta,\qquad -1\le r\le1 ,
\]
with force $O(\delta^2)$ from the standing force, and graph and
kinetic residuals $O(e^{-\gamma D})$ in any fixed smooth norm.
There exist exact smooth solutions of the same signed screened
kinetic equation with the same average representation and height,
whose graphs are within $e^{-\gamma' D}$ in $C_r H^3_x$ of $V$
throughout
\begin{equation}\label{eq:standing-long-window}
 |t|\le T=c_* D^2 .
\end{equation}
Here $C_r$ means continuous dependence with supremum norm.
Initial graphs are chosen for this window. For unchanged initial
graphs $V(0)$ one can instead take $T=c_* D$.
All constants may depend on the fixed parameters. In particular
the distribution errors in supremum norm are exponentially small
after decreasing $\gamma'$. The repeated first modulus drop and
the occupied area, confinement and angle bounds of
Theorem~\ref{thm:layer-standing-smoothing} hold with adjusted
constants in all four frames.
\begin{proof}
Use Eulerian velocity jets. At first order prescribe
$q_i(t,X_i,r)=i r/J_i$ for real signs $i$, with zero height
variation. This solves the centered homogeneous linear equation.
At every subsequent order apply \eqref{eq:standing-directional}
to the mean and its uncoupled version to the centered part,
with zero amplitude variation for the total field. In detail
the known flux is the quadratic velocity product divided by two
plus the lower height times screened mean-width products,
summed over positive ordered splits. The latter products also
supply the known amplitude error, removed by a fixed unit
amplitude response (the same bordered solve with free height).
It has finite directional norm on a smaller fixed radius by
the proof of Lemma~\ref{lem:layer-standing-directional}.
The graph means need not be prescribed. The sources have the
required symmetries and the solutions are polynomials of degree
at most the order in $r$.

For truncation at $P=\lfloor c_1 D\rfloor$ spend equal radii
$r_0/(2P)$ per order. In the supremum over parameters the norms
of the coefficients including height are bounded by
$C^j(CP^{2\sigma})^{j-1}$ at order $j$: the algebra bound and
screened multiplier estimate of the directional proof give the
binary convolution recursion with factor $CP^{2\sigma}$, whose
tree counts are at most $4^j$. The same estimate truncated anew
at $j$ bounds that coefficient with $j$ replacing $P$, since
the inverse choices are fixed. Thus after multiplication by
$\delta^j$ the tail from order two is $O(\delta^2)$ and the
uncancelled products of order above $P$ are exponentially small
for $c_1$ small. Indeed one may reserve any fixed number of
powers of $\delta$ at polynomial cost in $j$ and still sum a
geometric series. Fixed derivatives cost polynomial factors in
$j$ by the polynomial Markov inequality in the parameter and
fixed radius recovery in spacetime. Inverting the monotone
parameter costs only powers of $\delta^{-1}$ as in
Proposition~\ref{prop:layer-standing-preparation}. Its ordinary
graph Gronwall proof gives the unchanged-data assertion.

For the longer window write graph errors as $z_i=J_i q_i(t,X_i,r)$.
Their equations are
\begin{equation}\label{eq:standing-window-error}
 z_t=L(t)z+F(t)z+f-\partial_a(z^2/(2J^2)),\qquad
 (Lz)_i=-\partial_a((ic+(V_i-v_i)\circ X_i/J_i)z_i),
\end{equation}
where $F_i z=-h_\delta\partial_a((G\mathbb E(q_+-q_-))\circ X_i)$
and $f$ is minus the pulled back graph residual times $J$.
Write $B_s=C_rH^s_a$, $\mathcal H_s=L^2(\rho\,dr;H^s_a)$,
$s=2,3$. The passive propagator on either space has norm at
most $e^{C\delta |t-b|}$ by differentiated transport in the
standard sum-of-squares norm. $F:\mathcal H_s\to B_{s+1}$ is
uniformly bounded. Over a period starting at time zero let
$M=U+K$ denote the full linear map, $U$ passive. Duhamel gives
$\|K\|_{\mathcal H_s\to B_{s+1}}\le C$ and
$\|\partial_r K\|_{\mathcal H_s\to B_s}\le C\delta$,
by differentiating only the outgoing passive propagator since
$F$ is independent of the output parameter. Thus $K$ is compact
on $\mathcal H_s$ by interpolation in $r$ and Fourier truncation.

In fact $M^*M\le(1+C\delta)I+S$ on $\mathcal H_s$ with
$S$ self-adjoint of uniformly bounded trace norm.
Write $P=\partial_x^{-1}$ off constants, zero on constants.
The physical linear equations are
\[
 q_{i,t}=-\partial_x(V_i q_i)+h_\delta\sum_j jP\mathbb E q_j
                    +\text{a remainder gaining three derivatives},
\]
since $-\partial_xG-P$ gains three. A term gaining two spatial
derivatives and factoring through a parameter average with
parameter-independent output is trace class here by summability
of the singular values of $H^{s+2}\hookrightarrow H^s$.
This persists after fixed chart changes. Put
\[
 (Tq)_i=q_i+b_i P^2\mathbb E q_j,\qquad
 j=-i,\qquad b_i=-h_\delta j/(v_i-v_j).
\]
$T-I$ and $T_t$ have bounded trace norm and $T$ is invertible
by small height and smooth proximity to constants. In the
equation for $Tq$ with the original transport, the commutator
adds $(v_i-v_j)b_iP\mathbb E q_j$ modulo trace class and an
operator of norm $O(\delta)$. Indeed replace $V$ by $v$ in
the commutator at cost $O(\delta)$ by the one spare derivative,
and use $[P,v]$ gaining two derivatives by differentiating the
primitive (mean corrections are smooth finite rank).
All products of the bounded force with $T-I$ are trace class.
Thus only the diagonal force remains to leading order.

In straight coordinates for $Tq$ this force is
$h_\delta i J_i\partial_a^{-1}\mathbb E z_i$ modulo trace class,
where here $z$ denotes the transformed unknown. This follows
by differentiating the primitive up to a smooth multiple of
the mean and a constant functional. It is skew-adjoint modulo
trace class in the spatial Sobolev metric: commuting $J_i$
past the primitive gains two derivatives, and conjugating
by the Fourier multiplier for $H^s$ changes the order minus
one operator by one gaining two derivatives in $L^2$.
Indeed at shift $l$ and input $k\ne0$ the ratio of Sobolev
multipliers minus one is bounded by
$C_s\langle l\rangle^{s+1}/|k|$ by the mean value theorem
for $|l|\le |k|/2$ and polynomial comparison otherwise.
Sum against smooth Fourier decay. The parameter average is
an orthogonal projection. The passive symmetric form is bounded
above by $C\delta I$. Integrating the energy derivative along
the uniformly bounded period evolution gives the assertion,
since bounded left and right multiplication preserve trace
norm. Returning from $T$ changes endpoint metrics by trace
class only.

We prove a simultaneous resolvent bound. For $\delta\ll a\ll1$
there is $\tau\in[3a,4a]$ such that on $|\zeta|=e^\tau$
\begin{equation}\label{eq:standing-resolvent}
 \|(\zeta-M)^{-1}\|\le \exp(C a^{-1})
\end{equation}
on all four spaces. On each Hilbert space write
$e^{-a}M=B(I+P_0)$ by clipping singular values above one,
so $\|B\|\le1$, $P_0\ge0$ has finite rank and trace
$O(1)$. Indeed the essential norm is below one after scaling,
and summing the preceding inequality over expanding right singular
vectors bounds the sum of squared singular values minus one per
vector by the trace norm of $S$.
For $|z|<1$ set on the finite range of $P_0$
\[
 A=P_0^{1/2}(I-zB)^{-1}P_0^{1/2},\quad
 H=(I+P_0)^{-1/2}A(I+P_0)^{-1/2},\quad
 W=(I-H)(I+H)^{-1}.
\]
$H$ is accretive by contraction, so $W$ is contractive and
$w=\det W$ has modulus at most one, with
$w(0)=\det(I+2P_0)^{-1}$. The finite matrix for inversion of
$I-ze^{-a}M$ is
$I-P_0^{1/2}(I-zB)^{-1}zB P_0^{1/2}=I+P_0-A$.
Its inverse costs at most $1/|w|$ by the singular values of $W$.
Substituting back costs only another $C(1-|z|)^{-2}$ factor.

For the product of the two determinants Jensen bounds the number
of zeros in $|z|\le e^{-a}$ by $Ca^{-1}$.
Remove them with unit disk Blaschke factors. The remaining
negative log modulus is nonnegative harmonic inside that circle,
bounded at zero by $C$, hence by $Ca^{-1}$
on radii $e^{-3a}$ to $e^{-2a}$ by Harnack. Each removed factor
costs bounded average negative log of its minimum modulus on
those circles: for zero modulus $u$ the minimum at radius $v$
is $|v-u|/(1-uv)$, and $\log(1+6a/|v-u|)$ has bounded average.
Choose a common radius $v=e^{a-\tau}$ and put $z=e^a/\zeta$.
This proves \eqref{eq:standing-resolvent} on Hilbert spaces.
On $B_s$ use the passive resolvent and
$R_M=R_U+R_U K R_M$ with $R$ denoting resolvents.
In particular $R_M-R_U:B_2\to B_3$ has the same exponential
bound, enlarging $C$.

Take the interval from $-2\pi n$ to $2\pi n$, rounding $T$
upwards, and write $u$ for time elapsed from its left end.
Use norms weighted by $e^{-\tau u/(2\pi)}$.
For the linear forced equation choose zero inner spectral
component initially and zero outer component finally.
The solution operator from bounded continuous $B_2$ sources
to $B_2$, including its initial value in $B_3$, has weighted
norm at most
\[
 Q=C(1+T)\exp(Ca^{-1}).
\]
Indeed sample each period, adding the within-period forced
increment. Propagate each increment forward on the inner space
and backward with negative sign on the outer. The powers
$M^k$ on the inner space for $k\ge0$ and $-M^{-k}$ on the outer
for $k\ge1$ are contour integrals of $\zeta^k R_M$ and
$\zeta^{-k} R_M$ respectively around the splitting circle
with factor $1/(2\pi\mathrm{i})$. In the second integral the
passive contribution vanishes by expansion at infinity, giving
the initial derivative gain. Bounded partial-period propagation
gives the assertion between samples.

For detail on nonlinear closure, guess $z$ in a weighted $B_3$
ball of radius $b=e^{-\gamma D/2}$. Compute the preceding linear
solution $y$ with source $f-\partial_a(z^2/(2J^2))$.
Output $Z$ by solving
\[
 Z_t=LZ-(z/J^2)\partial_a Z+Fy+f
       - (z^2/2)\partial_a(J^{-2}),\qquad Z(0\text{ elapsed})=y(0\text{ elapsed}).
\]
Put $E=e^{\tau(2n)}$. If $Eb\ll a$, the differentiated passive
energy growth rate is $C(\delta+Eb)<\tau/(2\pi)$, so the
weighted output norm is at most
$C(1+T)Q(e^{-\gamma D}+Eb^2)$ (decrease $\gamma$ initially
to absorb residual constants). Differences in weighted $B_2$
obey a contraction bound with factor $C(1+T)QEb$:
use the same resolvent proof at $s=1$ as well, including its
determinant in the common product, for the difference of $y$
in $B_1$ with initial value in $B_2$. The extra transport
difference multiplies $\partial_a Z$ bounded in $B_2$.
Choose $a=A/D$ with $A$ large, then $c_*$ small so
$Q,E\le e^{\gamma D/16}$. Iteration converges in continuous
$B_2$, retaining the uniform pointwise $H^3$ bound by weak
compactness. The sources converge in continuous $B_1$ by the product bound,
so the $s=1$ split operator identifies the limit of $y$ including
its initial value. Passing to both equations distributionally
gives $Z=y$ by passive uniqueness, hence
\eqref{eq:standing-window-error}.

For the final smoothing use the outer projection twice:
its range gains one further derivative by the same resolvent
identity on $B_3$ (include $s=4$ in the common choice).
The limiting initial value belongs to that range on $B_2$ by
closedness, hence lies in $B_4$. Smooth approximations therefore
converge in $B_3$ at the left. The limiting solution propagates
$B_4$ on this finite interval by the differentiated transport
estimate with growth controlled by the bounded $H^2$ norms
and fixed smooth coefficients, using local existence and
uniqueness in $B_2$. Subtraction now gives continuous dependence
in $B_3$ and continuation for the smooth approximants, with
arbitrarily small additional error. No uniform size of this last
mollification is required. Even if graphs cross within one family,
the smooth kinetic density follows by transporting smooth initial
data: to ensure monotonicity at the left note that the outer
projection gains a parameter derivative into $B_2$ on $B_3$
by the passive resolvent series (differentiating a passive
iterate costs $C\delta k e^{C\delta k}$ from $H^3$ to $H^2$)
and the bounds on $K$. Its cost is at most $Q$ after enlarging
constants, so the initial correction has derivative $o(\delta)$.
Use smooth approximation preserving this strict inequality.

The distribution estimate follows from the preparation's slope.
Since $T\delta^2\to0$, the return-area proof of
Theorem~\ref{thm:layer-standing-smoothing} applies to the exact
force, with full occupation at time zero.
The two endpoint conditions compensate expanding directions while
a determinant bound controls the cost of retaining all slowly
growing modes, including translations and edge spread.
\end{proof}
\end{theorem}

\subsection{Response near periodic frequencies}
A residual of size $e^{-\gamma D}$ would be lost under an ordinary
$e^{CT}$ comparison on the requested time interval. The correction
in Theorem~\ref{thm:layer-standing-exponential} first solves for
the response to a narrow band of temporal frequencies.
Lemma~\ref{lem:layer-standing-response} and
Proposition~\ref{prop:layer-standing-collective} control the passive
and collective inverses. With $P=\lceil T\rceil$, the cost per
order in Lemma~\ref{lem:layer-standing-packets} is bounded by
$\exp(C(1+\log P)(1+\log P+\log(1/\delta)))$ up to fixed factors.
For $\log T=c_*\sqrt D$ take $c_*$ small so that a factor
$e^{-\gamma D/2}$ remains per order. Truncation at $P$ and the
temporal cutoff leave a defect bounded by $e^{-P\log P/2}$.
Now $CTe^{CT}$ times this defect is $o(e^{-\gamma D})$.
Monotonicity in the smoothing parameter converts edge errors
to density errors at cost $O(1/\delta)$. The same theorem gives
the surviving populations and the two phase measurements in Theorem~\ref{smooth}.

\begin{lemma}[Passing response near the periodic frequency]
\label{lem:layer-standing-response}
Use the periodic preparations and parameter density of
Theorem~\ref{thm:layer-standing-window}, with the density fixed
before taking $N$ sufficiently large. Put $D=\delta^{-1/(2\sigma)}$.
There are periodic circle coordinates $x=X_{i,r}(t,a)$ with
$J=X_{i,r,a}>0$ and speeds $\omega_i(r)$ such that
\[
 (\partial_t+\omega_i\partial_a)X_{i,r}
   = V_i(t,X_{i,r},r)+O(e^{-\gamma D}),\quad
 \omega_i=ic+O(\delta),\qquad i\omega_i'\asymp\delta .
\]
The charts differ from the standing charts by $O(\delta)$
including fixed derivatives in the parameter. For complex
$\zeta$ with $\Re\zeta>0$, $|\Im\zeta|\le b\sqrt\delta$,
define the straight transport response to a periodic potential
$p$ by
\[
 Z_i=-(\partial_t+\omega_i\partial_a+\zeta)^{-1}
          \partial_a(p\circ X_{i,r}),\qquad
 q_i\circ X_{i,r}=Z_i/J .
\]
If $Z_i$ is restricted to $|k|>K$ in straight space frequency
before returning to physical coordinates, then for $K$ large
\[
 \|h_\delta G\mathbb E(q_+-q_-)\|_{L^2_tH^2_x}
 \le C_\rho |h_\delta|(1+1/(dK^2))\|p\|_{L^2_tH^2_x},
 \qquad d=c-1.
\]
Here $b>0$ can be fixed small, $\delta$ is sufficiently small
after fixing the branch, and $C_\rho$ is independent of large
$N$, width and $\Re\zeta$. Thus these high modes alone give
a contraction choosing $K$ then $N$ large. This is a response
for the straight speeds, with the displayed chart defect omitted.

Passive transport along $V_i$ has bounded density propagators in
any fixed $H^s_x$ on $|t|\le e^{b_0 D}$ for $b_0$ sufficiently
small. If an exact solution with the initial occupation of
Theorem~\ref{thm:layer-standing-window} tracks the prepared
force in supremum norm within $e^{-\gamma' D}$ on such a window,
then for $b_0<\gamma'$ the occupied rotation conclusions there
hold throughout it.
\begin{proof}
Put $A=i\partial_r V_i/\delta$. It is positive with
$A\circ X_i=1/X_{i,a}+O(\delta)$ by the first jet, and solves
$A_t+(V_i A)_x=O(e^{-\gamma D})$ in every fixed smooth norm,
decreasing $\gamma$ as needed. Normalize by its spatial mean
and take a degree-one primitive $Y$ of the normalized density.
Then $Y_t+V_iY_x$ is spatially constant up to the same error.
Choose the time-dependent additive constant by subtracting the
periodic primitive of its spatial mean minus the spacetime
mean $\omega_i$. At zero width this recovers $X_i^{-1}$ after
a constant translation. Invert to obtain the asserted charts.
Differentiating in $r$ and integrating against $Y_x$ gives
$\omega_i'=\langle (\partial_r V_i)Y_x^2\rangle+O(e^{-\gamma D})$
by integration by parts in spacetime. Hence
$\omega_i'=i\delta(\langle X_{i,a}^{-2}\rangle+O(\delta))$
and $\omega_i''=O(\delta^2)$ by the jet expansion.
For a branch-dependent $M\ge1$ the chart parameter derivatives
through any fixed spatial order are bounded by $M\delta$.
All low chart norms without this parameter factor are bounded absolutely by
taking amplitude small and width smaller. The passive statement
follows by pulling back densities, since the remaining velocity
has exponentially small derivatives apart from the constant
speed. For trapping apply the twist argument of
Theorem~\ref{thm:layer-standing-trapping} directly to the periodic
prepared force: at fixed sufficiently small amplitude its long
iterate is still in the open smallness range of that argument by
smooth convergence and area preservation. Rebuild both bounding
curves there. The return-area argument now loses only
$O(e^{(b_0-\gamma')D}/\lambda)$ in scaled area, since the
reference is the preparation itself.

For the response test against a physical $L^2$ function $g$,
changing variables to cancel $J$. For
$K<|k|<\kappa/\sqrt\delta$ the arithmetic of
Lemma~\ref{lem:layer-standing-inverse} gives
\[
 |k|\,|n+k\omega_i+\Im\zeta|\gtrsim\min(1,d k^2).
\]
Indeed for the nearest integer to $|k|d$ nonzero the perturbation
costs $O(\kappa^2+b\kappa)$, otherwise it is absorbed by
$dk^2$ for small width. Thus direct Cauchy--Schwarz with two
spatial derivatives on $p$ proves the claimed bound there.

On a dyadic shell $L\le |k|<2L$ above this cutoff, denote by
$F,G_1$ the arrays of Fourier coefficients in $(t,a)$ of
$\partial_{aa}(p\circ X_{i,r})$ and $g\circ X_{i,r}$ restricted
to the shell. Their $L^2_r\ell^2$ norms are bounded by
$C\|p\|_{L^2_tH^2_x},C\|g\|_2$ respectively, and their first
parameter derivatives cost an additional factor $C(1+ML\delta)$.
Indeed differentiation of a pullback is
$(\partial_r X_{i,r}/J)\partial_a$ on the pullback. Commute
through the two derivatives, writing the top term in divergence
form before projection, so no input frequency cutoff is required.

Each pairing integral has a prefactor of modulus $1/(k^2\delta)$
and is a Cauchy integral of $\rho F_{nk}\overline{G_{1,nk}}$
in the coordinate $u=(\omega_i(r)-ic)/\delta$, with a real
shift and nonzero imaginary part. For each scalar pair the
absolute value after removing this prefactor is bounded by
\[
 C_\rho \|\widehat F_{nk}\|_{L^1(\mathbb R)}
          \|\widehat G_{1,nk}\|_{L^1(\mathbb R)}
\]
where hats now mean Fourier transform in $u$ after a smooth
interior cutoff equal to one on the density support. Indeed
the transformed density including the Jacobian has bounded
Fourier $L^1$ norm by uniform $C^1$ bounds and compact support,
and the shifted Cauchy kernel has bounded Fourier transform
by its half-line exponential integral. Splitting Fourier space
at $1+ML\delta$ and using Cauchy--Schwarz gives for the first
array the $\ell^2$ norm of these $L^1$ norms at most
$C_\rho(1+ML\delta)^{1/2}\|p\|_{L^2_tH^2_x}$, and likewise for
the second. Thus the shell costs $C_\rho(1+ML\delta)/(L^2\delta)$
times the product of input norms. Sum geometrically starting at
$\kappa/\sqrt\delta$ and apply the screened multiplier. The sum is
$O_\rho(\kappa^{-2}+M\sqrt\delta/\kappa)$, so the threshold
on width absorbs the branch dependence.
This calculation uses cancellation in the velocity integral,
which is lost by taking the absolute value of the divisor first.

The frequency restriction in this proof is significant: already at zero width
the unshifted arithmetic estimate cannot be uniform under arbitrary
imaginary shifts, since a shift can cancel any chosen divisor.
Nor does high-mode contraction invert the finite collective
resonances at translation frequency. The graph defect in the
transport coefficient would also cost a derivative if treated
as a bounded source in this estimate.
\end{proof}
\end{lemma}

\begin{proposition}[Collective inverse on a shrinking Floquet interval]
\label{prop:layer-standing-collective}
For the charts, speeds, parameter ordering and straight response
of Lemma~\ref{lem:layer-standing-response} let
$\mathcal R(\zeta)p=h_\delta G\mathbb E(q_+-q_-)$ include all
modes. Take $N$ sufficiently large, amplitude sufficiently small,
then width sufficiently small. For every integer $P\ge1$ and
$0<a\le\sqrt\delta/P$ there is a common $\tau\in[a,2a]$ satisfying
\[
 \max_{1\le n\le P}\sup_{|\eta|\le b\sqrt\delta}
 \|(I-\mathcal R(n\tau+\mathrm{i}\eta))^{-1}\|_{L^2_t H^2_x\to L^2_t H^2_x}
 \le C(P/a)^4
\]
with fixed $b>0$ and branch-dependent $C$ independent of $P,a,\delta$.
The maximum runs over integers. This includes the
translation frequencies but concerns the linear straight model
only.
\begin{proof}
Write $E_s$ for the norm $\|(1-\partial_{xx})p\|_{H^s_{t,x}}$.
We give details on uniform differentiation for
$0<\Re\zeta\le 2\sqrt\delta$, $|\Im\zeta|\le b\sqrt\delta$.
The part $H$ of the response with $\max(|n|,|k|)>K$ in the
straight coordinates has norm below $1/4$ on $E_s$ for integer
$0\le s\le 12$, choosing $K$, then $N$ large as in the lemma.
For $1\le j\le4$ its $j$th complex derivative is bounded
$E_{s+j}\to E_s$ for $s+j\le12$ with branch-dependent constants.

Indeed in the pairing of the lemma the test now has norm
$H^{-s}$, the twice spatially differentiated pullback has
$H^{s+j}$ regularity, and chart composition acts boundedly
at all these orders by duality and differentiation. On
$|n|>4|k|$ the multiplier after the two spatial derivatives
is $O_j(1/(|k||n|^{1+j}))$ for $k\ne0$, with zero output
at $k=0$. Below the spatial cutoff $\kappa/\sqrt\delta$
on the remaining cone, each differentiation costs at most
$C_N |k|$ by the same arithmetic estimate. For $j=0$ use
$|k|>K/4$ there, as needed for smallness.

On the remaining dyadic shells of the lemma the paired arrays
are now restricted to $|n|\le4|k|$, so their undifferentiated
norms cost factors $C L^{-s-j}$ and $C L^s$ respectively.
A parameter derivative costs an additional $C(1+ML\delta)$
as before, also for the negative order by writing the transport
derivative in divergence form before projection and bounding
multiplication on $H^{-s}$. For up to five parameter derivatives
the corresponding factors are bounded by $C_{\rm br}(1+L\delta)^l$
at derivative order $l$: the chart has $r$ derivatives of order
$l$ bounded by $C_{\rm br}\delta^l$ by the polynomial jets
(the density primitive uses $\partial_r V/\delta$), implicit
differentiation and the exponentially small truncation tail.
Iterate the transport differentiation, putting all spatial
derivatives outside products by the product rule. The same
bounds hold in the normalized speed coordinate since its inverse
has bounded derivatives. For $j=0$ use the lemma's first derivative
estimate with $M$ retained, and choose amplitude small enough to
bound the finitely many chart composition norms independently of
large $N$.

Each complex differentiation contributes $(|k|\delta)^{-1}$
and one derivative of the Cauchy kernel, which can be transferred
onto the product in the speed variable by integration by parts.
The Fourier $L^1$ estimate used in the lemma therefore costs
at most an additional $C_{\rm br}(1+L\delta)^j$ beyond the
undifferentiated product bound, by applying it to each differentiated
factor. The shell bound for $j>0$ becomes
\[
 C_{\rm br}\frac{1+L\delta}{L^2\delta}
 \left(\frac{1+L\delta}{L^2\delta}\right)^j
\]
after the input regularity gain. This is summable uniformly
as claimed. In fact the constants after summation stay bounded
at fixed $N$ as amplitude decreases, with the width threshold
taken afterwards. In the parameter estimates retain
$C(1+ML\delta)^l$ instead of $C_{\rm br}(1+L\delta)^l$,
enlarging the branch constant $M$ for the finitely many
derivatives. Every term differentiating a chart contains at
least one parameter factor $\delta$, and derivatives of the
normalized speed inverse are bounded uniformly since the speed
divided by $\delta$ after centering converges smoothly to a
linear function with slope bounded away from zero. Thus the
shell majorant is $C((L^2\delta)^{-1}+M/L)^{j+1}$, whose
sum is bounded uniformly once $M\sqrt\delta\le1$.
All formulas may first be differentiated on smooth
inputs with positive real part, then extended by the bounds. On $\Re\zeta\ge\gamma>0$ the
multiplier after two input derivatives has derivative bound
$j!/(|k|\gamma^{j+1})$ for $k\ne0$, giving local operator
holomorphy as well.

Separate out the finite low response $L_0$ of the flat bag
at zero width and zero amplitude, retaining $\zeta$.
The actual low part minus $L_0$ is small on these spaces,
including four derivatives with no loss, because the finitely
many denominators are separated for fixed $N$ and the input
functionals and output vectors at each parameter converge
smoothly to the flat ones. Thus $B=\mathcal R-L_0$ has norm
below $1/2$. On any fixed smooth input the derivatives through
four of $B$ converge in each needed lower norm to the flat
high derivatives at $\zeta=0$ as amplitude and width vanish
in the stated order. To see this, keep a finite set of modes
and bound the tail by the preceding shell and multiplier
estimates with one extra derivative on the input, gaining the
inverse cutoff. For this convergence the finitely many
branch-dependent bounds on scaled chart derivatives can be
kept uniform in the tail as width decreases: terms from
differentiating the pullbacks on the upper shells cost
$C_{\rm br} L\delta$ per transport factor, which after
division by $L^2\delta$ costs $C_{\rm br}/L$.
More directly, the entire upper shell sum on a smooth input
is $O_{\rm br}(\sqrt\delta)$ with one extra derivative, so
it disappears before amplitude decreases. On lower shells
the constants are uniform at fixed $N$ by smooth convergence.
These arguments also apply at any finite higher input order
needed for a fixed trigonometric polynomial.

Let $\Pi$ project onto the flat low modes. The finite determinant
\[
 f(\zeta)=\det_{\Pi E_0}
 (I-\Pi(I-B)^{-1}L_0)
\]
controls the full inverse by $C/|f|$ via substitution and
the finite adjugate bound, since $L_0=L_0\Pi$. Its derivatives
through four tend uniformly on the shrinking rectangle to
those of the flat determinant at zero. Indeed differentiate
the inverse by the product rule, losing at most four total
orders. Undifferentiated inverses are uniformly bounded on
each scale. For convergence on the finitely many low inputs,
subtract the flat formulas from right to left, using the
resolvent identity for undifferentiated inverses. Each flat
intermediate vector has finite support because the flat
operators are diagonal, so the smooth-input convergence above
suffices.

At flatness each factor for $k\ne0$ is
\[
 1-\frac{2 h_0 c k^2}
 {(1+k^2)((n-\mathrm{i}\zeta)^2-c^2 k^2)} .
\]
Exactly the four $|n|=|k|=1$ factors have simple zeros at
zero by the flat calculation of Lemma~\ref{lem:layer-standing-inverse}.
Thus for the nonzero flat fourth derivative $A$ one has
$|f^{(4)}-A|\le |A|/2$ on the rectangle. Use $4P+1$ equally
spaced candidates for $\tau$ in $[a,2a]$. For each fixed $n$
between one and $P$ the lines $\Re\zeta=n\tau$ stay in the
rectangle over the band since $2Pa\le2\sqrt\delta$.
If five choices had points there with $|f|<c_0(a/P)^4$,
the fourth divided difference at these points would be $O(c_0)$
by separation of real parts by at least $a/(4P)$.
Yet this difference is the simplex integral of $f^{(4)}$ at
convex combinations of the points (iterate the fundamental theorem
of calculus along segments), of modulus at least $|A|/(2\cdot4!)$.
Thus for small fixed $c_0$ at most four choices fail per $n$.
One candidate survives all $P$ tests, giving the asserted inverse
bound by the adjugate estimate. Taking $P=1$ gives the single line.
\end{proof}
\end{proposition}

We now superpose nearby temporal frequencies. Each order must
be controlled before restricting to the desired time interval,
since truncation in time broadens the frequency support.
\begin{lemma}[Nonlinear response to a narrow band of exponential inputs]
\label{lem:layer-standing-packets}
Assume the setting of Proposition~\ref{prop:layer-standing-collective}
with a fixed compactly supported Gevrey density in $(-1,1)$.
Write $W_i(t,X_{i,r},r)=(\partial_t+\omega_i\partial_a)X_{i,r}$
for the exactly straight velocity. Let $P\ge2$ be an integer,
$0<a\le\sqrt\delta/P$, $B=C P/(a\delta)$, and
$|\eta_j|\le b\sqrt\delta/P$. There is a common $\tau\in[a,2a]$
such that the following recursion on periodic profiles is solvable
for all lists of these frequencies of length $n\le P$.
Use physical space, $z=n\tau+\mathrm{i}\sum_{j=1}^n\eta_j$,
$Q_n$ the graph correction, $p_n=h_\delta G\mathbb E(Q_{n,+}-Q_{n,-})$,
and put
\begin{equation}\label{eq:standing-packet}
 (\partial_t+z)Q_n+\partial_x(W Q_n+p_n)
 ={\bf1}_{n=1}f-\partial_x\left(
 A Q_{n-1}+\tfrac12\sum_{j=1}^{n-1}Q_j Q_{n-j}\right),
 \qquad Q_0=0 .
\end{equation}
Products are componentwise. Use consecutive sublists in order,
dropping the first frequency for $A Q_{n-1}$.
Suppose periodic smooth $f,A$ satisfy
$\|(f,A)\|_{C^l}\le R C_0^{l+1}(l!)^{s_0}$ for every $l$,
with fixed $s_0,C_0$. Then for constants depending only on the fixed branch, density and Gevrey parameters,
uniform in $\delta,a,P,n$
\[
 \sup_{t,r}(\|Q_n\|_{C^4_x}+\|\partial_r Q_n\|_{C^0_x})\le
 R^n B^{C n(1+\log P)} .
\]
The solutions can be chosen conjugate under simultaneous frequency
negation and conjugation of the data.
\begin{proof}
Use the common $\tau$ of Proposition~\ref{prop:layer-standing-collective}.
Since $|\sum_{j=1}^n\eta_j|\le b\sqrt\delta$ for $n\le P$,
the field inverse costs at most $C(P/a)^4$ for every list.

Here are the derivative bounds used below. The periodic preparations
of Theorem~\ref{thm:layer-standing-window} have uniform Gevrey
bounds of some fixed finite order in all variables, also for the
graph residual after division by $e^{-\gamma D}$ with $\gamma$
decreased. Indeed spatial and time differentiation costs
$C^{l+1}(l!)^\sigma$ by the fixed directional radius recovery,
and $l$ parameter derivatives cost at most $j^{2l}$ on degree
$j$ by Markov. Summing with geometric decay costs at most
$C^{l+1}(2l)!$, retaining half the geometric exponent on the
residual tail. The normalized graph derivative, charts, speeds
and $W$ have the same type of bounds, and $V-W$ has them with
the exponential prefactor by the primitive construction of
Lemma~\ref{lem:layer-standing-response}. Here one uses closure
of Gevrey classes of order at least one under products,
composition and nonsingular implicit inversion, with uniform
bounds for uniformly bounded jets and uniformly bounded inverse
Jacobians. To recall the majorant argument, divide normalized
Taylor coefficients of degree $l$ by $(l!)^{s-1}$ at order
$s$. Composition is dominated by ordinary absolute series
composition since $k!\prod d_j!\le(\sum d_j)!$ for $k$
positive degrees. For inversion isolate the linear part and
majorize the remaining recursion by the convergent scalar
implicit series $y=C x+C\sum_{k\ge2}(C y)^k$.
The fixed Gevrey order can be enlarged throughout.

Let $Y_u(t,x,r)$ be the position at $t-u$ from $(t,x)$
along $W_i$, $u\ge0$. It is the composition of the inverse
current chart, translation by $-u\omega_i$, and the earlier
chart. Its $x$ derivative is bounded above and below.
Since $i\partial_r W_i\gtrsim\delta$, variation of constants
gives $|\partial_rY_u|\gtrsim\delta u$. In particular
\[
 L_u=\partial_x+b_u\partial_r,\qquad
 b_u=(1-\partial_xY_u)/\partial_rY_u,\qquad L_uY_u=1 .
\]
For all lags at most $U$ the derivatives in $x,r$ through
order $l\le 20P+20$ of $Y_{u,x}$, its reciprocal, periodic
smooth Gevrey coefficients (including $f/R,A/R$) evaluated on these paths, and $b_u$
are bounded by
\begin{equation}\label{eq:standing-path-cost}
 [C P(1+U)/\delta]^{C(l+1)} .
\end{equation}
For $b_u$ at small lag divide numerator and denominator by $u$
using one time-lag derivative. The chart formula and the
majorant argument then give the bound, including by continuity
at zero. Derivatives of positive order of $Y_u$ obey the same
bound. For fixed derivatives purely in $x$ the chart formula
does not cost any lag.

Write $S_z$ for the passive density inverse, given by integration
of $e^{-zu}Y_{u,x}$ times the source at $(t-u,Y_u,r)$ over
$u\ge0$. It is periodic in the two base variables. For a prescribed
free graph $F$ the coupled solution has
\[
 Q=F-S_z\partial_x p,\qquad
 (I-\mathcal R(z))p=h_\delta G\mathbb E(F_+-F_-).
\]
For $m\le 4P+8$ write $|p|_m=\sup_t\|p\|_{C^m_x}$ and
$g=\mathbb E(F_+-F_-)$. Then
\begin{equation}\label{eq:standing-field-tame}
 |p|_m\le\sum_{l=0}^{(m-2)_+} B^{C(1+m-l)} |g|_l .
\end{equation}
First the field inverse gives $L^2_t H^2_x$. The passive
integral of $p_x$ is bounded in supremum by $C a^{-1}$ times
this norm by periodicity and spatial embedding. The screened
equation thus gives $|p|_2$ by the bounded convolution kernels
for $G,\partial_xG$ and $\partial_{xx}G=G-I$.
For higher orders differentiate the averaged integral $m-2$
times. Each output derivative inside the parameter integral
can be applied as $L_u$ plus the multiplication correction
$\partial_r b_u$ by integration by parts including the density
in the integrand. When it hits the argument of $p_x$ it gives
exactly one ordinary derivative with coefficient one. If $l$
derivatives reach $p_x$, the others cost
$B^{C(1+m-2-l)}$ after integration: every other hit
differentiates a coefficient or introduces one, with at most
$C P$ choices per hit, and selecting their positions costs
at most $m^{m-2-l}$. Use \eqref{eq:standing-path-cost} and
$\int_0^\infty e^{-au}(1+u)^k\,du\le
2a^{-1}(1+2k/a)^k$. Thus $|p|_{l+1}$ occurs with exponent
at most $C(m-l-1)$. Induction gives
\eqref{eq:standing-field-tame}, absorbing the number of paths
of a given total decrease into the constant. These differentiations
are justified first by ordinary spatial bootstrapping from the
two-derivative gain, with no quantitative requirement. Continuity
in time follows from the passive integral and the equation.

We detail why repeated nonlinear substitution does not spend
a factor exponential in the derivative order at each vertex.
Expand the recursion as ordered trees. At a coupled solve use
either its free term $F=S_z(\text{right side})$ or
$-S_z\partial_x p$, leaving the field estimate
\eqref{eq:standing-field-tame} on its own free term. Group
each connected piece of free passive integrations up to its
next field inputs. Within such a piece the sign and parameter
are unchanged. Its ends are fields $p_x$ or copies of $f$,
with unary factors $A$ allowed. There are $O(n)$ vertices total:
a unary factor spends one input, a binary vertex splits the
remaining inputs, and a field choice at a solve is followed by
the free term at that same solve. The number of shapes including
sign choices is at most $C^n$.

For precision fix all lags in a piece. An end at cumulative lag
$u$ is evaluated at $Y_u$ by the flow property. Passive Jacobians
on individual edges are ratios of cumulative Jacobians.
Expand the internal flux derivatives by the product rule, one
per unary or binary vertex, before applying any requested output
derivatives. A local spatial derivative at cumulative lag $v$
is $Y_{v,x}^{-1}\partial_x$ on the descendant expression in
root coordinates. Thus each internal derivative either hits
a coefficient or increases one end derivative, with polynomially
many choices and factors bounded by \eqref{eq:standing-path-cost}.
It does not differentiate ancestors. In particular these costs
are charged once per internal derivative.

In a piece averaged for \eqref{eq:standing-field-tame} select
the field end with largest input count, if any, and use $L_u$
for its cumulative lag on all requested output derivatives.
A derivative reaching that end has coefficient exactly one,
also when earlier derivatives have already hit it. Call all
other hits paid. With no field end, or at the outer unaveraged
piece, use ordinary derivatives and charge all hits. This includes
the option of one ordinary parameter derivative at the outer
piece, where any field it reaches is parameter independent
except through the argument $Y_u$.
For a piece of $v$ vertices and $h$ paid hits the sum of absolute
coefficient costs, including choices of positions, is at most
$[CP(1+U)/\delta]^{C(v+h)}$ times the product of the requested
field norms and one $R$ per data factor. Indeed only paid
hits and internal derivatives introduce new coefficient factors
or differentiate existing ones. Their total number plus the
sum of derivative orders on these factors is $O(v+h)$.
Each choice has at most $CP$ terms, and the positions of paid
hits have at most $(4P+8)^h$ choices. The compactly supported
density is differentiated only inside its own piece.
Here $U$ may be taken as the sum of all lags in the piece.
Integrating costs at most $B^{C(v+h)}$ by retaining half of
each exponential and maximizing the polynomial against
$e^{-aU/2}$.

Finally count derivative requests individually. At most four
start at the root, and each internal flux or field input creates
at most one new request. A request can be passed to only one
child, spent on a coefficient, or removed in
\eqref{eq:standing-field-tame}. Thus the sum of decreases $m-l$
there is $O(n+4)$, and no order exceeds $4P+8$.
Every paid passage to another field below an averaged piece
at least halves the input count, since the largest end was
selected. Hence there are $O((n+4)(1+\log P))$ paid hits
over the whole tree. The sums over $l$ cost at most
$(4P+9)^{O(n)}$. Combining the bounds proves the assertion.
Real coefficients and uniqueness of the passive and field
inverses give the conjugation property.
\end{proof}
\end{lemma}

\begin{theorem}[Stretched-exponential kinetic standing windows]
\label{thm:layer-standing-exponential}
Fix $1<\sigma<2$ and an even compactly supported Gevrey-$\sigma$ probability
density in $(-1,1)$. Take $N$ sufficiently large, then
$\epsilon>0$ sufficiently small and fixed on the standing branch.
For all sufficiently small positive widths $\delta$ put
\[
 D=\delta^{-1/(2\sigma)},\qquad T=\exp(c_*\sqrt D).
\]
For suitable $c_*,c_0>0$ independent of width, the signed
screened equation on the $2\pi$ circle
\[
 g_t+w g_x-\phi_x g_w=0,\qquad
 \phi=(1-\partial_{xx})^{-1}\int_{\mathbb R}g\,dw
\]
has smooth solutions on $[-T,T]$ of the form
$g=h_\delta\mathbb E{\bf1}_{U_-<w<U_+}$ where $h_\delta=h+O(\delta^2)$,
the parameter law is the fixed density, and
\[
 \sup_{|t|\le T,r}\|U_i(t,\cdot,r)-V_i(t,\cdot,r)\|_{H^3_x}
 \le e^{-c_0 D}.
\]
Here $V_i$ are the periodic preparations of
Theorem~\ref{thm:layer-standing-window}, with
$V_i-v_i=O(\delta)$, $i\partial_r V_i\asymp\delta$.
Initial data are chosen for this horizon. The distribution
and force track their periodic preparations in supremum norm
to $O(e^{-c_0D/2})$. The repeated first force modulus drops
and occupied rotation conclusions of
Theorem~\ref{thm:layer-standing-smoothing} hold throughout the
window, with adjusted constants in all four frames.
Write $U=-\phi_x$ for the actual force.
More precisely the prepared force differs from the bag force
by $O(\delta^2)$ in every fixed smooth norm. For every integer
$j$ with both times in the window,
\[
 |\widehat U_1(2\pi j)|\ge\epsilon/4,\qquad
 |\widehat U_1(2\pi j+\pi/2)|\le K\epsilon|\widehat U_1(2\pi j)|.
\]
In the coordinates of Theorem~\ref{thm:layer-standing-trapping}
each frame has an initial set of area at least $\lambda/K$,
with $g=h_\delta$, $|y|<1$, $1/K\le|(y,p)|\le K$ and
argument advance of $(y,-p)$ between $\lambda l/K-K$ and
$K\lambda l+K$ on every subinterval of length $l$.
Here $K$ is independent of amplitude and width. The width
threshold and tracking and lifetime constants may depend on
all fixed parameters including amplitude.
\begin{proof}
Use the velocity $W$ of Lemma~\ref{lem:layer-standing-packets}.
In \eqref{eq:standing-packet} put $A=V-W$ and let $f$ be minus
the Burgers residual of $V$ with its own screened field.
By the Gevrey estimates there we can take $R=e^{-\gamma D}$
for fixed $\gamma>0$. The true graph correction obeys the
equation with transport $W$, linear screened feedback, source
$f$, and additional flux $A Q+Q^2/2$.

Put $P=\lceil T\rceil$, $a=b\sqrt\delta/P^2$ with $0<b<1$
as small as required in the lemma, and take its simultaneous
$\tau$. We first multiply both data $f,A$ by the scalar
\[
 \chi(t)=e^{\tau t}\sum_{|k|\le P} d_k e^{\mathrm{i}ka t}.
\]
Choose the sum to be the Taylor polynomial through degree $P$
of $\exp(-(\tau/a)\arcsin y)$ at zero evaluated at $y=\sin(at)$.
The sum of absolute coefficients in $y$ is at most $e^\pi$
since the arcsine series has nonnegative coefficients summing
to $\pi/2$ and $\tau/a\le2$. The sine has Fourier coefficient
sum in absolute value one, so $\sum|d_k|\le e^\pi$. On the
window $|at|\le 1/P$, hence
\[
 \sup|\chi-1|\le C P^{-P}
\]
by the tail bound and the real inverse identity for arcsine.

Define the order $n$ correction by summing the solutions of
\eqref{eq:standing-packet} for all ordered lists
$\eta_j=k_j a$, $|k_j|\le P$, multiplied by
\[
 \exp((n\tau+\mathrm{i}\textstyle\sum_j\eta_j)t)\prod_j d_{k_j}.
\]
The sum is real by conjugation. The time derivative restores
the shift $z$, and summing over consecutive sublists exactly
multiplies lower order terms. Thus the sum $Q$ through $P$
solves the modified equation up to terms of order above $P$.
Each order in the lemma's norm is bounded throughout by
\[
 \left(e^{\pi+2aT}R B^{C(1+\log P)}\right)^n
 \le e^{-\gamma n D/2},
\]
since $\log B=O(1+\log P+\log(1/\delta))$ and
$\log P=c_*\sqrt D+o(1)$, choosing $c_*$ sufficiently small.
The omitted products, including the linear flux with the last
order, are consequently $O(e^{-\gamma PD/3})$ in graph
residual $H^3_x$ after the flux derivative. Replacing $\chi$
by one costs $O(P^{-P})$ in that norm. Therefore $V+Q$ has
true residual at most $e^{-P\log(P)/2}$ for small width.

At time zero take these smooth graphs as exact initial data.
They are strictly monotone by the parameter derivative bound,
so give smooth kinetic data. Spatial smoothness of the finite
responses follows by the passive and screened bootstrap of
Lemma~\ref{lem:layer-standing-packets}, with parameter smoothness
by differentiation of the passive integral at positive real
part. The equation recovers time derivatives. The graph
comparison of Proposition~\ref{prop:layer-standing-preparation}
applies in both directions with uniform rate because the
approximate graphs are uniformly bounded in $C^4_x$. Starting
at zero error, its cost $C T e^{CT}$ times the residual is
$o(e^{-\gamma D})$. Continuation follows from the same slope
bootstrap. The jump equations and superposition give the
self-consistent kinetic equation, with smoothness by transport.
The preparation slope gives the distribution estimate and the
screened force follows directly by averaging. Finally apply
Lemma~\ref{lem:layer-standing-response} with its invariant
curves for the prepared potential, since $T e^{-c_0D/2}\to0$.
To see uniformity, fix separated action intervals strictly inside
$|y|<1$ in each limiting pendulum of
Theorem~\ref{thm:layer-standing-trapping}. Choose a single
small perturbation tolerance for the two invariant embeddings
in $C^1$, the intervening block paths and their positive angular
increments, keeping a fixed margin to $|y|=1$ and the origin.
Averaging uses less than half this tolerance for all sufficiently
small amplitudes. At each such fixed amplitude the block time and
rescaling are fixed, so smooth convergence of the preparation
uses the remaining tolerance for small width. Thus scaled area,
boundary length bounds and angle constants are uniform.
The escape estimate of Theorem~\ref{thm:layer-standing-smoothing}
with force error $O_\epsilon(e^{-c_0D/2})$ loses
$O_\epsilon(T e^{-c_0D/2}/\lambda)$ scaled area, less than
half the lower bound after further shrinking the width. The
edge gap gives full initial occupation. Finally the preparation
estimate of Theorem~\ref{thm:layer-standing-window} and tracking
make the total force error from the bag at most $\epsilon^2$
by the same order of choices. The bag modulus is
$\epsilon|\cos t|/2+O_N(\epsilon^2)$, giving both samples.
\end{proof}
\end{theorem}

This proves Theorem~\ref{smooth}. The next application keeps
the sharp wave and varies the speed. We need a comparison that
depends on how much material has been displaced, even when the
boundary is no longer a graph.
\subsection{Speed selection and stability of the transported region}
We vary the rotation speed to exclude near resonances of the linearized evolution. The measure on continued fractions below estimates how much of the family survives these exclusions. It does not randomize the initial plasma. The admissible speeds form the compact subset in
Theorem~\ref{thm:standing-edge-reducibility} of
$c=1+(N+[0;a_1,a_2,\ldots])^{-1}$, $a_j\in\{1,2\}$, of
probability at least one half for the measure of
Lemma~\ref{lem:standing-speed-family}. The linear edge evolution
grows at most quadratically. In material coordinates the resulting
kinetic error for initial $L^1$ discrepancy $\Delta$ is
$O(S^5\Delta)$ if $S^{11}\Delta$ is small, even when the transported
boundary folds. To see how folds are handled, let $B$ be the strip transported
by the perturbed field and $F=\mathcal V[B]-U_*$ its force
difference, with $\mathcal V$ the field map in \eqref{screen}.
Introduce graphs $q_i$ starting at zero and solving
$\partial_s q_i+\partial_x(v_iq_i)=F$. If every material edge
point lies within vertical distance $E$ of $v_i+q_i$, the strip
and the strip between the new graphs can differ only inside the
two bands of width $2E$. This follows by joining any point outside
a band vertically to the corresponding end of the cylinder.
The number of intersections inside a band is irrelevant.
Thus the force differs from the linear graph response by $O(E)$.
Quadratic growth of the linear evolution gives
$\|q\|_2\lesssim S^3E$. Integration along a straightened edge
gives $\|q\|_\infty\lesssim S^4E$ and
$\|q_x\|_\infty\lesssim S^5E$ by \eqref{eq:standing-material-graphs}.
The remaining transport term is a product of a displacement and
a slope. Its integral is bounded by $CS^{10}E^2$. The force from
the initial discrepancy costs $CS\Delta$ in impulse by the
bounded kernel. Hence $E\le CS\Delta+CS^{10}E^2$, closing for
$S^{11}\Delta$ small and giving the stated $S^5\Delta$ error.
This is the argument of Theorem~\ref{thm:standing-material-stability}
with the all-time linear estimate used in \eqref{eq:standing-fixed-wave}.

\begin{lemma}[Standing bags over a compact set of edge speeds]
\label{lem:standing-speed-family}
Fix a sufficiently large integer $N$. Put
\[
 K=\{c=1+(N+\theta)^{-1}:\ \theta=[0;a_1,a_2,\ldots],
                 \quad a_j\in\{1,2\}\}.
\]
There is a probability measure $\mu$ supported on $K$ with
$\mu(I)\le C_N |I|^\lambda$ for every real interval $I$,
where $\lambda>0$ is absolute. Uniformly on $K$,
$\operatorname{dist}(kc,\mathbb Z)\ge c_N/|k|$ for $k\ne0$.

Use normalized $2\pi$ circles for position and time and
$G=(1-\partial_{xx})^{-1}$. For $c\in K$ and all sufficiently
small real $\alpha$ there are smooth real periodic graphs
$v_\sigma$, $\sigma=\pm1$, and $h<0$ satisfying
\[
 \partial_t v_\sigma+\partial_x(v_\sigma^2/2+\phi)=0,\quad
 \phi=hG(v_+-v_-),\quad
 v_\sigma(t,X_\sigma)=(\partial_t+\sigma c\partial_a)X_\sigma ,
\]
where $X_\sigma=a+u_\sigma(t,a)$ are orientation preserving,
$u_\sigma$ odd under joint reversal and
$u_-(t,a)=-u_+(t,-a)$. Thus $h{\bf1}_{v_-<w<v_+}$ is a
standing solution of signed screened transport with force
$-\phi_x$. In every fixed smooth norm,
\[
 h=(1-c^2)/c+O_N(\alpha^2),\quad
 \phi-\langle\phi\rangle_x=\alpha\cos x\cos t+O_N(\alpha^2),
 \quad u_\sigma=O_N(\alpha),
\]
\[
 v_\sigma=\sigma c-
 \alpha\,\frac{\sigma c\cos x\cos t+\sin x\sin t}{c^2-1}
 +O_N(\alpha^2).
\]
The functions are smooth in amplitude, with each fixed
derivative Lipschitz in $c$ in every fixed smooth norm.
All displayed remainders satisfy their stated orders also
in the Lipschitz norm over $K$.
\begin{proof}
Give the digits independent equal probabilities. The maps
$x\mapsto1/(j+x)$ for $j=1,2$ preserve $[1/3,1]$ and send
it to disjoint intervals with a positive gap. Their derivatives
have magnitude at least $1/9$. Level $l$ cylinders are therefore
separated by at least $c_N9^{-l}$ after the last fractional
linear change. Each has probability $2^{-l}$, yielding the
claim with $\lambda=\log 2/\log 9$. Bounded partial quotients
give $\operatorname{dist}(m\theta,\mathbb Z)\ge1/(4m)$ for
$m\ge1$ by the elementary convergent bound and best approximation.
In fact if $m$ is the nearest integer to $k/(N+\theta)$ for
$k>0$, then for $m\ge1$
\[
 k\,\operatorname{dist}(kc,\mathbb Z)
 =\frac{k}{N+\theta}|k-Nm-m\theta|\ge1/8.
\]
For $m=0$ the left side is $k^2/(N+\theta)$.

We describe the uniform parameter extension of the proof of
Lemma~\ref{lem:layer-standing-inverse}. Use its bordered map
\eqref{eq:standing-bordered} on continuous sections over $K$,
centering the height at $h_0(c)=(1-c^2)/c$.
The norms are the suprema over $K$ of each Sobolev norm.
These are tame spaces for Hamilton's inverse theorem as used
there: take dyadic Fourier blocks with radii $e^j$ as a
retraction into exponentially graded sequences with Banach
base $C(K,L^2)$. Reconstruction projects to the same blocks
and sums. The sum of the $e^{sj}$ weighted suprema is controlled
by the supremum of the order $s+1$ norm and controls the
order $s$ norm. The symmetry projections and scalar sections
are tame summands. All nonlinear operations are fiberwise with
the same tame bounds by taking suprema.

In the differential inverse the high block estimate uses
only the two arithmetic bounds just proved, giving the same
contraction uniformly by choosing the cutoff first and then
$N$. On the finite block the limit as $c\downarrow1$ used
in the bordered proof is uniform, and the only resonant
entries are the bordered fundamental ones. For fixed $N$ the
finite flat inverses are uniformly bounded by compactness.
Continuity of the low rows and of the high block on finite
inputs is uniform near the flat family by the same smooth
test bounds. Thus the Schur complement stays invertible on
a common neighborhood. The proof of \eqref{eq:standing-tame}
uses only these bounds, separation of the two speeds and
the primitive estimate with one derivative loss, all uniform.
The inverse takes continuous sections to continuous sections:
subtract the two differential equations and apply the uniform
estimate to the difference with the old smooth solution fixed.
The inverse difference identity gives the same tame derivatives
on sections. This verifies the hypotheses of the same Hamilton
theorem on the section spaces.

For precision about parameter regularity, first solve with
prescribed height $h_0(c)+p$, scalar $p$ small, amplitude
$\alpha$ and zero residuals. Denote all unknowns by $z_c$.
At fixed $(\alpha,p)$ Taylor expansion of the bordered map
at $z_c$ and its differential inverse give, for each sufficiently
large fixed $s$ and some finite $r$,
\[
 \|z_{c'}-z_c\|_s\le C_s\bigl(|c'-c|+
                         \|z_{c'}-z_c\|_{s+r}^2\bigr).
\]
Indeed the forward map uses $c$ only in smooth differential
expressions, and the inverse estimate at a uniformly smooth
point loses finitely many derivatives. The quadratic remainder
uses the second differential on a bounded higher-norm set.
Uniform bounds through $s+4r$ make the square at most
$C_s\|z_{c'}-z_c\|_s^{3/2}$ by interpolation. Uniform
continuity on compact smaller parameter rectangles permits
absorption for close pairs. For the derivatives in $\alpha,p$
differentiate the bordered equation, then subtract at two
speeds and apply the same inverse estimate. Induction gives
Lipschitz estimates since the other terms contain only smooth
forward differentials and lower jets.

The scalar output $b$ divided by $\alpha$ extends by integration
of its amplitude derivative, and its value at zero is
$h_0/(h_0+p)-1$ by the fundamental calculation of
Theorem~\ref{thm:layer-standing-waterbag}. The scalar implicit
function theorem gives a uniform root $p$, Lipschitz with all
amplitude derivatives by the lower derivative bound in $p$.
The quadratic products of first harmonics have no fundamental
component, so $b_{\alpha\alpha}(0,h_0)=0$ at fixed height
and the implicit root has zero first amplitude derivative.
Hence $p=O_N(\alpha^2)$. The first-order calculation
\eqref{eq:standing-first} applies unchanged. Taylor's formula
in amplitude gives the asserted Lipschitz remainders.
\end{proof}
\end{lemma}

\begin{lemma}[Straight coordinates on the standing edge quotient]
\label{lem:standing-edge-coordinates}
Use the family of Lemma~\ref{lem:standing-speed-family} at
$0<\alpha\ll_N1$. On pairs with each spatial mean zero put
\[
 q_{\sigma,t}=-\partial_x(v_\sigma q_\sigma+
                  hG(q_+-q_-))=:(Aq)_\sigma.
\]
For every fixed positive integer $s$ and sufficiently small
$\alpha$ depending on $s,N$, there are periodic coordinates
bounded with bounded inverses on complex $L^2$ uniformly in
$t,c,\alpha$, also preserving $H^1$, giving
\[
 b'=0,\quad \mathrm i z'= (\nu+P(t))z+F(t)b,\quad
 a'=H(t)z+D(t)b ,
\]
where $a,b\in\mathbb C^2$, $F,H,D$ are uniformly bounded,
and the homogeneous middle system is a direct sum of two
systems on $\ell^2(\mathcal I)$, $\mathcal I=\{k\in\mathbb Z:|k|\ge2\}$.
In each system
\[
 \nu_k=k\sqrt{c^2+2(1-c^2)/(1+k^2)}.
\]
With time basis $e^{\mathrm i nt}$, the Fourier entries of
$P$ are real, and with $\|f\|_*=\sup_K|f|+\operatorname{Lip}_K f$,
\begin{equation}\label{eq:standing-edge-matrix}
 |P|_s:=\sum_{n,m\in\mathbb Z}(1+|n|+|m|)^s
 \sup_{k,k+m\in\mathcal I}(1+|k|)\|P_{k+m,k}(n)\|_*
 \le C_{s,N}\alpha .
\end{equation}
\begin{proof}
Use the first-harmonic splitting in the proof of
Lemma~\ref{lem:layer-standing-evolution}. We give details of
its applicability without any time restriction. With
$\omega(q,r)=\sum_\sigma\sigma\int q_\sigma\partial_x^{-1}r_\sigma$,
the columns $T=(v_x,v_t)/\alpha$ are isotropic solutions by
conservation of $\sum_\sigma\sigma\int v_\sigma^2$ and
the skew pairing is conserved by symmetry of the signed flux.
Write $Cq=\omega(T,q)$, let $Q$ select $\mathcal I$ and
choose $B$ the minimum Euclidean norm right inverse of $C$
on the first harmonics. The leading formulas for the two
columns give independent first harmonics at every time
(the cosine and sine coefficients can be separated by
edge sum and difference). The range of $B$ complements the
first-harmonic projection of $T$ by isotropy at $\alpha=0$
and continuity. Thus
\[
 q=Ta+Bb+(1-BC)y,\qquad b=Cq,\quad y=Q(q-Ta)
\]
is uniformly invertible, with $a$ extracted from the first
harmonics along $B$. Differentiation gives $b'=0$, no $a$
on any right side since $T'=AT$, and only bounded terms
in $a'$ since the tests are smooth. In the $y$ equation
the homogeneous generator is $QAQ$ plus smooth kernels
vanishing at $\alpha=0$ since the flat operator preserves
each frequency. All kernels are $O_N(\alpha)$ including
speed Lipschitz bounds in any fixed smooth norm by the
amplitude expansion. The homogeneous $y$ equation respects
reflection $Ry_\sigma(t,x)=-y_{-\sigma}(t,-x)$ and reversal
$\mathcal Jy_\sigma(t,x)=\overline{y_\sigma(-t,-x)}$:
each preserves the tangent span and the chosen complement
by isometry and preservation of the real pairing up to sign.

We detail a finite smoothing step before changing the two
spatial coordinates separately. Work with the operator
$\partial_t-QAQ$ including the smooth correction on its
left. First substitute $y=V y_1$ with $V(k)$ the eigenvector
matrix of
\[
 k\begin{pmatrix}c+d&-d\\d&-c-d\end{pmatrix},\qquad
 d=(1-c^2)/(c(1+k^2)).
\]
Its columns for $\nu_k,-\nu_k$ have diagonal entries one
and both off-diagonal entries $d/(c+d+\nu_k/k)$.
This real even multiplier commutes with the symmetries,
is $I+O(k^{-2})$, and has a convergent expansion at infinity.
The principal part remains
$\partial_t+Q\operatorname{diag}\partial_x(v_\sigma\,\cdot)Q$.
The rest has order at most $-1$, exactly the diagonal
multiplier with entries $\mathrm i\sigma(\nu_k-ck)$ at
zero amplitude. Indeed the commutator of the varying transport
with $V-I$ has order at most $-1$.

Here and below an expansion through order $-r+1$ uses terms
$Q f(t,x)\partial_x^{-j}Q$, $1\le j<r$, with a remainder
bounded $H^l\to H^{l+r}$ for every needed finite range of
integer $l$, including negative orders. We take
$r=10(s+10)$, retaining time derivatives through $s+6$
and Lipschitz bounds in speed. These rules follow by expanding
the constant multipliers at infinity and commuting primitives
past coefficients by
\[
 \partial_x^{-1}f=f\partial_x^{-1}
 -\partial_x^{-1} f_x\partial_x^{-1}
 \quad\text{modulo smooth kernels}.
\]
Indeed the omitted mean projections and intermediate $1-Q$
give smooth kernels by testing against finitely many smooth
modes. Iteration to any fixed depth leaves products gaining
the stated number of derivatives by Sobolev multiplication.
For products with a first derivative expand one order further.
All bounds hold for differences from flat values with an
extra factor $\alpha$ by Lemma~\ref{lem:standing-speed-family}.

Successively for $j=1,\ldots,r-1$, if $f_{\sigma\rho}$
is the remaining off-diagonal coefficient at order $-j$,
substitute the old variable equal to
$(I+Q b\partial_x^{-j-1}Q)$ times the new, with zero diagonal
and $b_{\sigma\rho}=-f_{\sigma\rho}/(v_\sigma-v_\rho)$.
The commutator with the transport contributes exactly
$(v_\sigma-v_\rho)b_{\sigma\rho}$ at this order. The time
derivative contributes at lower order. The gap is uniform
and the corrections are $O_N(\alpha)$ in fixed norms.
Inverses are bounded by Neumann series on the finite Sobolev
range needed (enlarge it first to include intermediate
orders), and truncating the series after $r+2$ terms leaves
the exact inverse times a product gaining more than $r+1$
derivatives. Differentiated inverse bounds follow by the
inverse identity. The corrections can be averaged under
$R,\mathcal J$ since the cancellation equation is invariant
(the entire time operator changes sign under reversal).
Thus only diagonal inverse powers and an order $-r$
remainder remain beyond the principal part.

Now apply $Q L Q$ to the unknown, where
$L_\sigma f=J_\sigma f\circ X_\sigma$, $J_\sigma=\partial_a X_\sigma$.
Its inverse on the range equals $Q L^{-1}Q$ modulo smooth
kernels of size $O_N(\alpha)$: products in either order
differ from identity by the leakage through $1-Q$, smooth
and small by change of variables on the finitely many tests.
Invert these errors by a series, or finite dimensional
inversion. The transformed principal operator is
$\partial_t+\operatorname{diag}\sigma c\partial_a$ modulo
such kernels by the density transport identity. For the
remaining diagonal terms multiplication composes with $X_\sigma$
and
\[
 L_\sigma\partial_x^{-1} L_\sigma^{-1}
 =J_\sigma\partial_a^{-1}\quad\text{modulo smooth kernels},
\]
since differentiating the pulled back primitive gives
$f-J_\sigma\langle f\rangle$, with its integration constant
fixed by a smooth weighted mean. Both symmetries persist by
the identities for $X_\sigma$.

For clarity, subtract the transformed operator at $\alpha=0$.
The local inverse powers now have coefficients $O_N(\alpha)$
in each required smooth Lipschitz norm. The transformed
remainder difference, through $s+5$ time derivatives, is
$O_N(\alpha)$ from $H^{-s-5}$ to $H^{s+5}$ also in speed
Lipschitz norm. Indeed differentiating either composition
costs at most one spatial derivative per differentiation,
including a speed difference by interpolation between the
two maps. For the flat remainder conjugated by moving maps
subtract its old value by integrating along $a+\xi u_\sigma$,
$0\le\xi\le1$, costing one further derivative and gaining
$\alpha$. These losses fit in $r$. Finite kernel errors
satisfy the same bounds. This argument does not require
operator norm continuity of translations on $L^2$.

In each reflection parity retain the plus edge at all signed
indices, the minus edge being its signed reflection. Only
the smoothing terms can connect opposite edges. Their entries
are bounded by $C_{s,N}\alpha\langle n\rangle^{-s-5}
\langle k\rangle^{-s-5}\langle k+m\rangle^{-s-5}$
even after reflection. Each local term gains $1/|k|$
and has rapid decay in $n,m$ by smoothness. This gives
\eqref{eq:standing-edge-matrix} after multiplying the evolution
by $\mathrm i$. Reversal now acts by complex conjugation of
each coordinate at $-t$, hence the Fourier entries are real.
\end{proof}
\end{lemma}

We first derive the material estimate conditional on a polynomial
bound for the linear evolution. We then establish the required
bound on a common set of speeds.
\begin{theorem}[Kinetic stability of a standing bag with folding material boundaries]
\label{thm:standing-material-stability}
On the normalized $2\pi$ circle put $G=(1-\partial_{xx})^{-1}$,
$\mathcal V[f]=-\partial_xG\int f\,dw$. Take the standing solution
$g_*=h{\bf1}_{v_-<w<v_+}$, $U_*=\mathcal V[g_*]$ of
Theorem~\ref{thm:layer-standing-waterbag} with small amplitude
$\alpha>0$ (the $\epsilon$ of that theorem). Fix an integer $L\ge2$, then $N$ sufficiently large
as in Lemma~\ref{lem:layer-standing-evolution} at order zero.
For $1\le T\le\alpha^{-L}$ let $B$ transport $g_*(0)$ by a
common smooth kinetic flow $x'=w$, $w'=\mathcal V[B]+R$ on
$[0,T]$ with bounded acceleration. Denote by $\Gamma_i(t)$
the images of the initial boundary circles, $i=\pm1$.
Use the periodic straightening maps
$X_i(t,a)$ with $(\partial_t+ic\partial_a)X_i=v_i(t,X_i)$
and $J_i=\partial_a X_i>0$, where $i$ is a real sign.
Write $j_i(t,x)=J_i(t,X_i^{-1}(t,x))$.
Define
\[
 \eta=\max_i\sup_{(x,w)\ {\rm from}\ \Gamma_i(0)}
 \sup_{t\le T}\left|\int_0^t j_i(s,x(s))R(s,x(s))\,ds\right|.
\]
There are constants $c_0,C>0$ depending on the fixed branch
and $L$, uniform in small $\alpha$, such that $T^{10}\eta\le c_0$
implies
\begin{equation}\label{eq:standing-material-distance}
 \sup_{t\le T}\left(\|B-g_*\|_1+
 \|\mathcal V[B]-U_*\|_{W^{1,\infty}}+
 \max_i\sup_{\Gamma_i(t)}|w-v_i(t,x)|\right)\le CT^4\eta .
\end{equation}
An unweighted uniform bound on the same prefix impulses suffices
with an extra factor $CT$ if the boundary speeds are bounded.
No derivative of $R$ appears.

In particular let $g$ be the solution of
$g_t+wg_x+\mathcal V[g]g_w=0$ from arbitrary real smooth Schwartz
data with $\mu=\|g(0)-g_*(0)\|_1$. If $T^{11}\mu\le c_0$
then
\begin{equation}\label{eq:standing-material-kinetic}
 \sup_{|t|\le T}
 (\|g(t)-g_*(t)\|_1+\|\mathcal V[g](t)-U_*(t)\|_\infty)
 \le CT^5\mu .
\end{equation}
The error need not have a sign, moment bound, or prescribed
spatial regularity norm. The result controls a fixed phase of
the wave and therefore also the distance to its translates.
The time cap in $\alpha$ is separate from smallness in $\mu$.
\begin{proof}
The charts and their inverses have uniform smooth bounds by
Lemma~\ref{lem:layer-standing-inverse} and the standing branch
construction. Put $F=\mathcal V[B]-U_*$. Solve the linear
transport equations
\[
 \partial_t q_i+\partial_x(v_i q_i)=F,\qquad q_i(0)=0 .
\]
These are auxiliary graphs. They omit $R$ and need not coincide
with material boundaries. Through the current time write $Q$
for the supremum of $|q_i|$, $P$ for that of $|\partial_x q_i|$,
and $E$ for the supremum on the corresponding boundaries of
$|w-v_i-q_i|$. Work while $Q+E$ is smaller than a fixed fraction
of the uniform edge gap.

The difference of $B$ from the height-$h$ strip between $v_i+q_i$
is supported in the two bands $|w-v_i-q_i|\le E$. Indeed the
material circles separate the two ends of the cylinder and
the transported strip is precisely the region between them.
Each graph band separates its two complementary ends, and every
point above or below the band can be joined to the corresponding
end without meeting that material circle. This uses no bound
on how often the circle crosses a vertical line. Thus
\[
 \|F\|_{W^{1,\infty}}\le C(Q+E),\qquad
 \|F+h\partial_xG(q_+-q_-)\|_\infty\le CE.
\]
Here one uses boundedness of the screened force kernel and
$\partial_{xx}G=G-I$. The second quantity is mean free, as
are the $q_i$. Applying Lemma~\ref{lem:layer-standing-evolution}
to the coupled equation gives $\sup_t\|q(t)\|_2\le CT^3 E$.
Since $\partial_xG$ maps $L^2$ to $L^\infty$, this gives
$\|F\|_\infty\le CT^3 E$. In the straight coordinates
$(\partial_t+ic\partial_a)(J_i q_i(t,X_i))=J_i F(t,X_i)$.
Integration and one spatial differentiation yield
\begin{equation}\label{eq:standing-material-graphs}
 Q\le CT^4 E,\qquad P\le CT(Q+E).
\end{equation}
All these operations are valid for Lipschitz $F$ in space:
the transported strip has bounded measurable spatial density,
and spatial derivatives
of the auxiliary graphs may be taken weakly.

For a boundary trajectory write $u=w-v_i(t,x)$.
The edge equation and the chart give
\[
 \dot u=F+R-v_{i,x}u,\qquad
 (\partial_t+v_i\partial_x)j_i=v_{i,x}j_i.
\]
Consequently along this trajectory
\[
 \frac{d}{dt}\{j_i(u-q_i)\}
 =j_i R+(\partial_x j_i)u(u-q_i)-j_i u\partial_x q_i .
\]
For Lipschitz $q_i$ the integrated estimate from this identity
follows by mollifying $F$ in space in the auxiliary transport
equation, then taking uniform limits. The derivative bound in
\eqref{eq:standing-material-graphs} for the mollified equation
uses the same $W^{1,\infty}$ bound on $F$ and is uniform.
Using the bounded positive factors $j_i$ gives
\[
 E\le C\eta+CT(Q+E)(E+P)\le C\eta+CT^{10}E^2 .
\]
A continuity argument from zero gives $E\le2C\eta$ with the
constants enlarged, improving the band smallness assumption.
Integrating the widths proves \eqref{eq:standing-material-distance}.
Integration by parts against $j_i$ proves the unweighted variant.

For the last conclusion transport both the initial strip and
the residual by the true smooth flow. The residual has conserved
absolute mass $\mu$, hence its field $R$ has supremum at most
$C\mu$ and $\eta\le CT\mu$. Smooth continuation on finite
intervals follows from bounded acceleration by absolute mass,
the shifted velocity envelope and the screened derivative
identity. Apply the same argument backwards using the two-sided
linear estimate. Adding the residual gives
\eqref{eq:standing-material-kinetic}.
\end{proof}
\end{theorem}

\begin{theorem}[All-time linear control and polynomial kinetic lifetime at fixed amplitude]
\label{thm:standing-edge-reducibility}
Fix sufficiently large $N$. For each sufficiently small fixed
$\alpha>0$ there is a compact subset of the speeds in
Lemma~\ref{lem:standing-speed-family} of probability at least
$1/2$ for its digit measure, on which the following hold uniformly.
For the standing edges with $G=(1-\partial_{xx})^{-1}$,
the evolution of
\[
 q_{\sigma,t}=-\partial_x(v_\sigma q_\sigma+hG(q_+-q_-))
\]
on pairs of zero spatial means satisfies
$\|S(t,b)\|_{L^2\to L^2}\le C_N(1+|t-b|)^2$ for all real times.
The homogeneous middle systems of
Lemma~\ref{lem:standing-edge-coordinates} are uniformly bounded
in both time directions.

Put $\mathcal V[g]=-\partial_xG\int_\mathbb R g\,dw$ on the
normalized $2\pi$ circle and $g_*=h{\bf1}_{v_-<w<v_+}$.
For the smooth signed solution of $g_t+wg_x+\mathcal V[g]g_w=0$
from real Schwartz data at any time $b$, write
$\delta=\|g(b)-g_*(b)\|_1$. For every $T\ge1$ with
$T^{11}\delta\le d_N$,
\begin{equation}\label{eq:standing-fixed-wave}
 \sup_{|t-b|\le T}\left(\|g(t)-g_*(t)\|_1+
 \|\mathcal V[g](t)-\mathcal V[g_*](t)\|_\infty\right)
 \le C_N T^5\delta .
\end{equation}
Also \eqref{eq:standing-material-distance} holds on every
$[0,T]$ under its flow and impulse hypotheses with
$T^{10}\eta\le d_N$, with no amplitude-dependent time cap.
Here $d_N>0$ and $C_N$ are independent of the speed selected,
amplitude, time and data. In particular the kinetic error
is $O_N(\delta^{6/11})$ over a time of order $\delta^{-1/11}$.
\begin{proof}
Use \eqref{eq:standing-edge-matrix} on compact speed subsets
with the corresponding restricted Lipschitz norm. In both
parities start with $\omega_k=\nu_k$. Uniformly for $|k|\ge2$,
$\|\nu_k-ck\|_*\le C_N/(1+|k|)$. For $l>k$ in the index set
the secant slopes in $c$ of $\nu_l-\nu_k$ are at least
$(l-k)/2$. Indeed at $c=1$ the speed derivative is
$k(1-2/(1+k^2))$, with spatial index derivative at least
one on $[2,\infty)$ and ratio to $k$ at least $3/5$.
Both bounds persist with lower bound $1/2$ by uniform
continuity in $1/k$ and oddness for large $N$.
Consequently if $\sup_k(1+|k|)\|\omega_k-\nu_k\|_*$
is sufficiently small, the secant lower bound persists with
$1/4$ and the decay relative to $ck$ persists with enlarged
constant. Only real frequencies will be used.

At step $j\ge0$ keep the closed set where in both systems
\[
 |n+\omega_{k+m}-\omega_k|\ge
 \gamma 2^{-j}|m|^{-\tau},\qquad m\ne0,\quad \tau=20,
\]
for all allowed indices and integers $n$. For each $m$ only
$O_N(|m|)$ choices each of $n,k$ can violate the condition.
Indeed $|n|\le C_N|m|$, and if both indices exceed
$A_N|m|$ in modulus the frequency corrections to $cm$
sum in absolute value to at most $c_N/(2|m|)$ for sufficiently
large $A_N$, using the arithmetic constant of
Lemma~\ref{lem:standing-speed-family}. Take $\gamma<c_N/2$.
For each triple the excluded subset has diameter at most
$8\gamma 2^{-j}|m|^{-\tau-1}$ by the secant estimate, even
on disconnected parameter sets. Its digit probability is
bounded by $C_N$ times this length to power
$\lambda=\log 2/\log 9$. Summing over both systems and all
steps costs at most $C_N\gamma^\lambda$ since
$(\tau+1)\lambda>3$. Fix $\gamma$ making this less than $1/2$.

We verify the induction, using the maximum of the two matrix
norms. The weighted shift norm satisfies
\[
 |AB|_u\le C_u(|A|_u|B|_0+|A|_0|B|_u)
\]
by convolution, putting the input weight on $B$. At order
zero the product constant can be taken one in the simple
product bound. The norm controls the operator on $\ell^2$
uniformly in time. For small $|X|_0$ the inverse of $I+X$
differs from identity by a matrix of norm at most $C_u|X|_u$,
by summing the series with the shift weight placed on one
factor at a cost at most $l^{u+1}$ for a product of length $l$.

Write $H=H_j=H_0^{(3/2)^j}$, let $\Pi_H$ retain
$|n|+|m|\le H$, and set $\Delta_k=P_{kk}(0)$ (time mean).
In the old variable substitute $(I+X)$ times the new one,
where on retained entries except $m=n=0$ put
\[
 X_{k+m,k}(n)=-P_{k+m,k}(n)/(n+\omega_{k+m}-\omega_k),
\]
and set the other entries to zero. For $m=0,n\ne0$ the
denominator is $n$. The speed Lipschitz norm of the reciprocal
is bounded by $C_N\gamma^{-2}4^j H^{2\tau+1}\le H^b$
with $b=2\tau+3$ and $H_0$ large, since the divisor has
Lipschitz constant at most $C_N(1+|m|)$. Thus
$|X|_u\le H^b |P|_u$. All coefficients stay real in Fourier
variables. Direct substitution in $\mathrm i z'=(\omega+P)z$
gives new diagonal $\omega+\Delta$ and perturbation
\[
 P_{\rm new}=(I+X)^{-1}\big((1-\Pi_H)P+PX-X\Delta\big).
\]
These finite-shift conjugations preserve the diagonal domain
since $X$ maps $\ell^2$ into the domain by the input weight
and bounded shifts, and the inverse differs from identity
by $-X(I+X)^{-1}$.

With $a_u=|P|_u$, $p=3b$, $s=2p+4$, the preceding product
bounds give when $H^b a_0$ is small
\[
 a_0^{\rm new}\le C(H^{-s}a_s+H^b a_0^2),\qquad
 a_s^{\rm new}\le C_s a_s .
\]
In the latter estimate the high norm of the inverse correction
is multiplied by a low norm $O(a_0)$. Thus $a_0\le H^{-p}$,
$a_s\le H$ propagate by choosing $H_0$ sufficiently large
and then $\alpha$ sufficiently small by
Lemma~\ref{lem:standing-edge-coordinates}. The diagonal
increments have weighted Lipschitz norms bounded by $a_0$,
so their sum meets the smallness used for exclusion.
On the intersection the products of transformations and
their inverses have uniformly bounded norms since
$\sum_j H_j^{b-p}<\infty$. At each finite step the real
diagonal evolution is unitary and the residual costs at most
$\exp(|t-b_0|a_0)$ from any time $b_0$. Passing to arbitrarily
late steps for each fixed interval gives a uniform bound
independent of the interval. No differentiability of an
infinite product is required.

Integrating the two bounded couplings in the triangular
system gives the quadratic bound. In the proof of
Theorem~\ref{thm:standing-material-stability} the only use
of the time cap was the mean-free linear estimate. The charts,
edge separation and smooth bounds used there hold uniformly
by Lemma~\ref{lem:standing-speed-family}. Applying that same
band argument on the entire requested interval, translating
the initial time for the kinetic statement, gives
\eqref{eq:standing-fixed-wave} and the claimed impulse estimate.
\end{proof}
\end{theorem}
\section{Physical realizations and breathing cells}\label{sec:cells}
\subsection{Direct realization on polynomial time intervals}
One can put a thin approximation to the signed wave directly into a
positive background. This gives a strong field comparison but costs
large velocity derivatives. The admissible speeds used here and below
form the compact set of Theorem~\ref{thm:standing-edge-reducibility}.
It has probability at least $1/2$ under the continued-fraction
digit law of Lemma~\ref{lem:standing-speed-family}.
\begin{main}[A directly prepared layer]\label{direct}
For any sufficiently small fixed amplitude and admissible
speed in Theorem~\ref{thm:standing-edge-reducibility}, let $U_*$ be the corresponding periodic
force. Use $s=at$. For some $\beta>0$ and all sufficiently small $a>0$,
smooth positive probability data for \eqref{physical} satisfy
$\|F(0)-M_1\|_\infty\le Ca$, $\|F(0)-M_1\|_1\le Ca^2$ and
\[
 \|a^{-2}E(s/a)-U_*(s)\|_{L^2([0,S];L^\infty_x)}
 \le CS^{-3},\qquad S=a^{-\beta}.
\]
This direct preparation does not impose \eqref{budget}.
\end{main}

The slow clock starts at physical time zero.
The layer is present initially, so we can dispense with the echo.
The fixed-time screening estimate alone is insufficient since
$S=a^{-\beta}$ diverges. We estimate the time integral of the bulk
force along the perturbed trajectories and use the material estimate
of Section~\ref{sec:edges}.
\begin{lemma}[Polynomial time screening along the actual transported population]
\label{lem:polynomial-polarization}
On the normalized $2\pi$ circle and the velocity line let $M$
be the standard Gaussian, $0<a<1/2$, $P(w)=M(aw)/a$. Use the
scaled equations
\[
 D=\partial_s+w\partial_x+U\partial_w,\quad DF=0,\qquad
 U=\mathcal P\int F\,dw ,
\]
where $\mathcal P$ is the mean-zero spatial primitive after
removing the mean. Assume a smooth positive solution on $[0,S]$,
$S\ge1$, with
\[
 F(0)=P+f_0+\partial_w p_0+q_0,\qquad
 \|\langle w\rangle^4 f_0\|_\infty\le B,\quad
 |\partial_w p_0|+a^{-1}(|p_0|+|q_0|)\le B\langle aw\rangle^{-4}
\]
for $B\ge2$, smooth real profiles with integrable velocity
envelopes for first derivatives at each fixed $a$. Let $Df=0$
from $f_0$, and define
\[
 (1-\partial_{xx})\phi=\int f\,dw,\qquad V=-\phi_x,\qquad y=U-V .
\]
Write $Z_s$ for the phase flow from zero. There is an absolute
$C$ such that if $K\ge2$, $a^{-1}\ge C(BSK)^C$, and
\begin{equation}\label{eq:poly-screen-boot}
 \|\nabla Z\|_\infty\le K,\qquad
 Y_\infty=\|y\|_{L^2_sL^\infty_x}\le a^{1/16},
\end{equation}
then
\begin{equation}\label{eq:poly-screen-result}
 \|y\|_{L^2_{s,x}}\le a^{2/5},\qquad Y_\infty\le a^{1/6},
 \qquad
 \sup_{Z,\ 0\le t\le S}
 \left|\int_0^t y_x(s,X_s)\,ds\right|\le a^{1/200}.
\end{equation}
Here $X_s$ is the position of any actual path. The estimates
also hold on prefixes with the same threshold.
\begin{proof}
Write $H$ for a polynomial $C(BSK)^C$, allowed to increase
finitely often. All norms in time below are on the prefix in
question. Write $F=P+h+f+r+q$, transporting $P+h,r,q$ from
$P,\partial_w p_0,q_0$ respectively. The bounded screened force
kernel gives $\|V\|_\infty\le CB$ by conserved absolute mass.
Thus $\|U\|_{L^2_s L^\infty_x}\le H$, velocity shifts cost $H$,
and the original velocity weights persist up to polynomial
factors. The screened equation and continuity of the density
give $\|\phi,\phi_s,V,V_x\|_\infty\le H$, using the velocity
moment of $|f|$ and boundedness of the first derivative of the
screened potential kernel.

Put $d=h-P'\phi/w$, $Y=\|y\|_{L^2_{s,x}}$, $Z_*=\sup_s\|d(s)\|_2$.
Since $P'/w=-aM(aw)$,
\[
 y=\mathcal P\int(r+q+d)\,dw,\qquad
 Dd=-P'y+e,\qquad e=-(P'/w)\phi_s-U(P'/w)'\phi .
\]
We have $\|d(0)\|_2+\|e\|_{L^2_{s,x,w}}\le H\sqrt a$ and
$\|e\|_{L^1_s L^\infty_{x,w}}+\|d(0)\|_\infty\le Ha$.
In particular $\|d\|_\infty\le H(a+Y_\infty)$.

We use the free averaging and transport estimates in the proof
of Theorem~\ref{thm:maxwellian-filament-release}, recording the
time dependence. The damped trace estimate
\eqref{eq:filament-averaging} has absolute constants by extension
of the sources by zero and integration of the damped kernels
to infinity. Applied to $P'd$, with derivative source $-UP'd$,
ordinary source $UP''d+P'e$ and special source $-(P')^2 y$,
it bounds the projected velocity integral in $L^2_{s,x}$ by
$H(\sqrt a+Z_*+Y)$. Pairing the $d$ equation with $d$ therefore
gives
\[
 Z_*^2\le H(a+\sqrt a Z_*+Y(\sqrt a+Z_*+Y)),\qquad
 Z_*\le H(\sqrt a+Y).
\]
For $R_b=\mathcal P\int(r+q)\,dw$ we similarly have
\[
 \|R_b\|_{L^2_s H^{1/4}_x}\le H\sqrt a,\qquad
 \|R_b\|_{L^2_s L^\infty_x}\le H a^{1/5}.
\]
Indeed push $(0,p_0)$ forward by the flow and its derivative,
obtaining $r=\operatorname{div} B_*$, $D B_{*,1}=B_{*,2}$
and $\sup_s\|B_*\|_2\le H\sqrt a$ by the assumed Jacobian
bound. Apply \eqref{eq:filament-averaging} to $B_{*,1}$ and
$q$ as in \eqref{eq:filament-broad-output}, then interpolate
using $\|\partial_x R_b\|_\infty\le H/a$.

Taking free traces in the $d$ equation gives for $k\ne0$
\[
 (1+K_{a,k}*)y_k=(R_b)_k+R_k,\qquad
 K_{a,k}(u)=a^{-2}u e^{-k^2u^2/(2a^2)}\quad(u\ge0).
\]
The inverse has uniformly bounded time convolution norm, also
on $L^2_s L^\infty_x$, by the summable large-mode resolvents
in Theorem~\ref{thm:maxwellian-filament-release}. The initial
and ordinary $e$ traces in $R$ cost $H\sqrt a$ in $L^2_s H^1_x$
by velocity Plancherel and Minkowski. The remaining term is
$-\mathcal T(Ud)$ where
\[
 (\mathcal T b)_k(t)=\int_0^t(t-s)
       \widehat b_k(s,k(t-s))\,ds,\qquad
 \|\mathcal T b\|_{L^2_s H^{1/2}_x}\le CS\int_0^S\|b(s)\|_2\,ds .
\]
Here the hat transforms velocity with negative sign, and the
output omits mode zero. The estimate follows by fixing $s$
before changing variables from $t$ to $k(t-s)$.
Consequently $yd$ costs $HY_\infty Z_*$, and the part of
$\mathcal T(Vd)$ above $N=\lceil a^{-1/50}\rceil$ costs
$HN^{-1/2}Z_*$ in $L^2_{s,x}$.

For the remaining modes put $R_0=a^{-1/10}$ and
$m(w)=\chi(w/R_0)/w$ with a smooth even cutoff zero up to
one and one beyond two. For $|w|\le2R_0$ transport gives
$|d|\le HaR_0$ since $|P'|\le Ca|w|$ along the preceding
velocities up to the polynomial shift. The near part of
$\mathcal T(Vd)$ thus costs at most $HaR_0^2$ in $L^2_{s,x}$
by integrating in velocity after free translation. For the
far part use the identity
\begin{equation}\label{eq:poly-screen-fast}
 \chi(w/R_0)Vd=\phi_s m d-D(\phi m d)+\phi m Dd+U\phi m'd .
\end{equation}
The first and last terms cost at most $H R_0^{-1/2}Z_*$
by Cauchy--Schwarz in velocity since $\|m\|_2+\|m'\|_2
\le C R_0^{-1/2}$. The same estimate with $Z_*$ replaced
by $\sqrt a$ holds for $\phi m e$. For the other part of
$\phi m Dd$ the multiplier $mP'$ has velocity $L^2$ norm
at most $C\sqrt a$. Thus the trace bound for $\mathcal T$
costs $H\sqrt a Y$.

Integrate the material derivative in \eqref{eq:poly-screen-fast}
by parts against $(t-s)e^{-ik(x+(t-s)w)}$. The boundary at
$t$ is zero, the one at zero costs $H R_0^{-1/2}\sqrt a$,
and differentiating the lag costs $H R_0^{-1/2}Z_*$.
The remaining derivative contributes $-ik(t-s)^2 U$ times
the phase. Projecting to $|k|\le N$ costs at most
$HN R_0^{-1/2}Z_*$ by spatial Parseval after free translation.
All integrations can first be cut off at large velocity by
the envelopes. Combining the estimates yields
\[
 Y\le H\big(\sqrt a+(a^{1/100}+Y_\infty)Z_*+\sqrt a Y\big).
\]
The polynomial threshold absorbs the small coefficients, so
$Y+Z_*\le H\sqrt a$. In particular $R$ now costs $H\sqrt a$
in $L^2_s H^{1/2}_x$ by the original trace bound. Split its
inverted output at $\lceil a^{-4}\rceil$. The low part costs
$H\sqrt{a\log(2/a)}$ in $L^2_sL^\infty_x$ by Fourier
Cauchy--Schwarz. The high part costs $Ha$ since the output
is $y$ minus the inverted $R_b$, both bounded in $L^2_s H^1_x$
by $H/a$ by the velocity envelopes and Poisson. This proves
the first two estimates.

For the last estimate the projected $q$ density needs care
because its absolute velocity integral can be order one.
For each $l=r,q,d$ repeat the primitive calculation of
\eqref{eq:filament-signed-derivative} with
$\eta=a^{1/100}$, $m_\eta(u)=\chi(u/\eta)/u$,
and a periodic primitive $J$ with $J'=\delta_0-1$ in normalized
space. Along a path $(X,z)$ take
\[
 I_l=\iint J(x-X)m_\eta(w-z)l\,dx\,dw .
\]
Its derivative gives the projected far density at $X$, plus
the two integrals with $Jm_\eta'(U-U(X))l$ and $Jm_\eta Dl$.
All near densities and their means cost $H\eta$.
For $q,d$ the boundary and $m_\eta'$ integrals cost
$H\eta^{-2}\sqrt a$ after time integration of the latter,
by their $L^2$ norms. The source for $d$ costs
$H\eta^{-1}(Y_\infty+\sqrt a)$ since
$\sup_z\int |m_\eta(w-z)P'(w)|dw\le C(1+\log(1/(a\eta)))$
by splitting at $1/a$. The source for $q$ is zero.
For $r$ the terms containing $y$ in the $m_\eta'$ integral
cost $H\eta^{-1}Y_\infty$ by absolute integration. Use
$r=\operatorname{div}B_*$ in the boundary and remaining
$m_\eta'$ integrals. The pointwise bound
$|B_*|\le Ha\langle aw\rangle^{-4}$ and the spatial Lipschitz
bound on $V$ give total cost at most
$Ha\eta^{-3}(1+\log(1/(a\eta)))$: the derivative on $J$
has bounded measure norm, and velocity differentiation costs
at most one more inverse cutoff power. These identities also
follow by smooth approximation of $J$. Summing yields the
last bound after increasing the polynomial threshold.
\end{proof}
\end{lemma}

\begin{theorem}[Polynomial standing windows for directly prepared physical data]
\label{thm:standing-direct-physical}
Fix a branch and a sufficiently small positive amplitude and
admissible speed of Theorem~\ref{thm:standing-edge-reducibility}.
Write $U_*=\mathcal V[g_*]$ and $M$ for the standard Gaussian.
There is $\beta>0$ such that for every sufficiently small $a>0$
there are smooth positive probability data on the normalized
circle times the velocity line for
\[
 F_t+vF_x+EF_v=0,\qquad E_x=\int F\,dv-1,\quad \langle E\rangle=0
\]
with $\|F(0)-M\|_\infty\le Ca$, $\|F(0)-M\|_1\le Ca^2$ and
\[
 \|a^{-2}E(s/a,x)-U_*(s,x)\|_{L^2_s L^\infty_x([0,S])}
 \le C S^{-3},\qquad S=a^{-\beta}.
\]
No exact initial spatial average or high Sobolev smallness is
asserted. Physical time is $a^{-1}S$.

More generally, for any smooth positive probability solution
consider the following decomposition at time zero. Let
\[
 a^{-1}F(0,x,aw)=M(aw)/a+f_0(x,w)+q_0(x,w),\quad
 \|\langle w\rangle^4 f_0\|_\infty+
 a^{-1}\|\langle aw\rangle^4 q_0\|_\infty\le B,
\]
with smooth profiles and integrable first derivative envelopes,
$B\ge2$. If $a^{-1}\ge C(BS)^C$, $S\ge1$, then with $f$ the
transport of $f_0$ by the actual scaled field $U=a^{-2}E(s/a)$,
\begin{equation}\label{eq:standing-direct-screening}
 \|U-\mathcal V[f]\|_{L^2_sL^\infty_x([0,S])}\le a^{1/6}.
\end{equation}
For some sufficiently small branch-dependent $d>0$, if additionally
$\|f_0-g_*(0)\|_1\le d S^{-11}$, this implies
the displayed field estimate. Constants may depend on the branch.

For the constructed data there are physical sets of initial
area at least $c a\sqrt\alpha$ in each frame $k=\pm1$ with
$F\ge M(0)/2$ throughout, $|y|<2$, $y=x-ks-\pi$ on lifts,
and $(y,-(v/a-k)/\sqrt\alpha)$ of norm between $c$ and $C$,
with argument advance between $c\sqrt\alpha L-C$ and
$C\sqrt\alpha L+C$ on each slow subinterval of length $L$.

For the reference flow $x'=w$, $w'=U_*(s,x)$ itself, in each
frame there is a compact region $A_k$ at time zero invariant
under its time-$2\pi$ map, of area at least $c\sqrt\alpha$ in
$dx\,dw/(2\pi)$. Its boundary has an $r$-neighborhood of area
$O_\alpha(r)$ as $r\downarrow0$. Throughout positive time its
paths satisfy the preceding confinement, radial and argument
bounds with $w$ replacing $v/a$, with a uniform positive margin
in $|y|<2$ for the fixed wave.
\begin{proof}
In the proof of Lemma~\ref{lem:polynomial-polarization} the
only use of the flow derivative before the first two field
estimates is to push forward the primitive of $\partial_w p_0$.
Here $p_0=0$. More explicitly the broad remainder is just
transported $q$, with $\|q\|_2\le CB\sqrt a$. Its projected
spatial primitive has $L^2_s H^1_x$ bound $C(BS)^C/a$
by the shifted velocity envelope and the same
$L^2_s H^{1/4}_x$ bound $C(BS)^C\sqrt a$ from the averaging
step there. Thus the proof from \eqref{eq:poly-screen-boot}
through the field estimates in \eqref{eq:poly-screen-result}
uses $H=C(BS)^C$ throughout, omitting the $r$ terms.
In particular the fast integration by parts
\eqref{eq:poly-screen-fast} differentiates the transport
operator's test and uses no derivative of the flow.
The prefix bootstrap on $Y_\infty$ alone closes by continuity,
proving \eqref{eq:standing-direct-screening}.

Transport the reference bag under $U$. The other part of $f$
has conserved absolute mass at most $d S^{-11}$, so the
weighted impulses of all errors are at most
$C(d S^{-10}+\sqrt S a^{1/6})$. Choosing $d$ sufficiently
small and increasing the polynomial threshold gives a
screened bag field error $O(S^{-6})$ by
Theorem~\ref{thm:standing-edge-reducibility}. Adding the
remaining fields in $L^2_s L^\infty_x$ gives the assertion.
For existence convolve the initial bag in velocity with a
smooth compact probability kernel of width $a$, obtaining
$f_0$, and set $q_0=-a M(aw)\iint f_0$. This cancels the
mass exactly and preserves positivity of the full datum for
small $a$ by compact support of $f_0$ and its bounded height.
The error is $O(a)$ by velocity variation, with $B$ fixed.
Choose $\beta$ sufficiently small to satisfy both thresholds.

We give the area argument also for later use. For the selected
speed the traveling annuli of Theorem~\ref{thm:layer-standing-trapping}
exist by the same proof: the leading averaged Hamiltonian is
$p^2/2-\cos y/2$ by Lemma~\ref{lem:standing-speed-family},
the remainder is uniformly smooth, and the edge gap $c-1$
is bounded below at fixed $N$. Its long iterate twist argument
therefore gives a period-invariant region $A$ between or formed
by finitely many images of smooth circles, of area at least
$c\sqrt\alpha$, with the stated bounds with room to spare.
At fixed amplitude its boundary has an $r$-neighborhood of
area $O_\alpha(r)$. Over each single period (including partial
periods) all paths from $A$ differ from reference paths from
the same current point by $O_\alpha(S^{-3})$, by the field
estimate and the Lipschitz bound on $U_*$. Thus the area of
points leaving $A$ at a return is $O_\alpha(S^{-3})$ by
reference area preservation. Pull back these losses by the
actual area preserving maps and sum, losing $O_\alpha(S^{-2})$.
On survivors compare on blocks of a fixed integer number of
periods long enough that the reference lower rotation bound
is positive. Closeness over each such fixed block preserves
a positive advance and bounded partial advances by interpolation
away from the origin. Summation gives the stated inequalities.
The launch velocities are bounded in scaled variables, so
the constructed data have the required occupancy there.
\end{proof}
\end{theorem}

This proves Theorem~\ref{direct} with the stated $L^1$ and
supremum bounds. We turn to the data of Theorem~\ref{cells}, which
must satisfy \eqref{budget} before the layer has formed.

\subsection{Radial dynamics and the fourth harmonic}
\begin{main}[A breathing population]\label{cells}
Take $s=a(t-t_*)$ relative to the observation time $t_*$ specified below. There are absolute $P_0,\theta,c>0$ such that for every
prescribed integer $N_{\rm per}\ge1$ and $m\ge5$ integral, some
$\kappa>0$ and data \eqref{budget} at $M_1$ give the following.
For $a=\kappa\varepsilon$, $t_*\asymp\varepsilon^{-2}$,
the modulus of mode four of $a^{-2}E(t_*+s/a)$ exceeds $.05$
and falls below $.015$ on fractions at least $\theta$ each of
every cycle $[jP_0,(j+1)P_0]$, $0\le j<N_{\rm per}$. A population of
normalized physical area at least $ca$ stays in $|x|<1$ on lifts
with $C^{-1}\le |(x,v/a)|\le C$ for an absolute $C$.
\end{main}

Use the oscillator
$r''=\ell^2/r^3-1+r/\pi$, $\ell^2=.48^3(1-.48/\pi)$,
$r(0)=.35$, $r'(0)=0$. Its turning points are $.35$ and a number
in $(.68,.71)$ by the energy calculation in
Theorem~\ref{thm:layer-breathing-cells}. Its period is $P_0$.
Rotate $(Q,B)$ by angle $-\int_0^s\ell/r^2$ to obtain $(q,p)$.
The map $(q,p)\mapsto(rq,r'q+\ell p/r)$ has determinant $\ell$
and bounded inverse. On $1/4\le Q^2+B^2\le3/4$ it gives the
required radial margins. The hot component of
Lemma~\ref{lem:layer-hot-cancellation} offsets screening.
Indeed the subtracted density $R e^{-v^2/(2R^2)}/\sqrt{2\pi}$
produces positive feedback with kernel
$k^2 R^2 t e^{-R^2 k^2 t^2/2}/(1+k^2)$ on $t>0$.
Its mass is $m_k=1/(1+k^2)$ for $k\ne0$. In the hot limit the
fixed-horizon multiplier becomes
$[-ik/(1+k^2)]/(1-m_k)=1/(ik)$, the Poisson multiplier.

Here one needs a single cell on the original circle. Its cold
density is $-{\bf1}_{|x|<r}/r$ with mean $-1/\pi$. Its mean-subtracted
Poisson field is $A_0=x/\pi-\min(x/r,1)$ on $[0,\pi]$ extended
oddly. In the interior the acceleration of $rq$ is
$(r''-\ell^2/r^3)q=A_0(s,rq)$, and Fourier transformation of
$\partial_x A_0$ gives
\[
 (A_0)_4=\frac{i\sin(4r)}{16\pi r}.
\]
This measures mode four at fixed spatial scale. At the turning
radii its modulus is respectively above $.70/(4\pi)$ and below
$.16/(4\pi)$.

\begin{theorem}[Self-consistent breathing cells with common particle phase advance]
\label{thm:layer-breathing-cells}
Consider $g_s+w g_x+U g_w=0$,
$U=-\partial_x(1-\partial_{xx})^{-1}\int g\,dw$ on the normalized
$2\pi$ circle. Put $\ell^2=(.48)^3(1-.48/\pi)$, $\ell>0$, and let
\begin{equation}\label{eq:cell-radius}
 r''=\ell^2/r^3-1+r/\pi,\quad r(0)=.35,\quad r'(0)=0,
 \qquad \beta(t)=\int_0^t\ell/r(u)^2\,du .
\end{equation}
The radius is periodic of period $P$, with maximum in $(.68,.71)$.
For any integer $N_{\rm per}\ge1$, $0<e<1$ and integer
$N\ge C e^{-1/2}\exp(C N_{\rm per}P)$ with absolute $C$, there are smooth
nonpositive compact velocity data of period $2\pi/N$ with the
following properties through $0\le t=Ns\le N_{\rm per}P$.
In each cell put $y=Nx-2\pi m$, $u=w$, $A(t,y)=U(t/N,x)/N$. Then
\begin{equation}\label{eq:cell-field}
 \|A-A_0\|_\infty<e,\qquad
 A_0(t,y)=y/\pi-\min(y/r(t),1)\quad(0\le y\le\pi)
\end{equation}
with odd extension. In normalized Fourier coefficients
$(A_0)_j=i\sin(jr)/(\pi j^2 r)$ for $j\ge1$. The first four
have constant phase and positive minimum modulus, and the fourth
loses more than $75\%$ of its peak modulus each expansion.

For every label $Q^2+B^2\le1$ the actual $(y,u)$ starting
at the following path at zero stays within $e$ of it:
\begin{equation}\label{eq:cell-path}
 q=Q\cos\beta+B\sin\beta,\quad p=-Q\sin\beta+B\cos\beta,
 \qquad y_0=rq,\qquad u_0=r'q+\ell p/r .
\end{equation}
On $1/4\le Q^2+B^2\le3/4$ the initial density has magnitude
$\gtrsim N^2$ and total normalized phase area over all cells
is $\ell/4$. Thus the angle of $(y/r,-(ru-r'y)/\ell)$ advances by
$\beta(t)+O(e)$ for small $e$, uniformly in $N_{\rm per}$. This preserves
phase differences without asserting attraction or integer turns
per period.
\begin{proof}
The energy potential $\ell^2/(2r^2)+r-r^2/(2\pi)$ decreases up to
$.48$ then increases through $.71$ by the sign of
$r^3(1-r/\pi)-\ell^2$ there. Substitution using $3.1415<\pi<3.1416$
brackets the second turning point as stated, with both roots simple.
Differentiate \eqref{eq:cell-field} in space and use monotonicity
of $\sin z/z$ on $(0,\pi)$, with $\sin(1.4)/1.4>.70$ and
$\sin(2.72)/2.72<.16$ by Taylor bounds.

Write $g=N^2 f(t,y,u)$. Then $y'=u$, $u'=A$ and
$A=-\partial_y(N^{-2}-\partial_{yy})^{-1}\int f\,du$.
In the limit invert on nonconstant modes only.
Push forward the signed label measure
\[
 -\frac{dQ\,dB}{2\pi^2\sqrt{1-Q^2-B^2}}\quad(Q^2+B^2<1)
\]
by \eqref{eq:cell-path}, taking density relative to $dy\,du/(2\pi)$.
Rotation preserves the weight and integration along a chord
gives density $-1/r$ on $|y|<r$ and zero elsewhere. Its mean is
$-1/\pi$, so the mean-subtracted Poisson field is \eqref{eq:cell-field}.
Differentiation gives $y_0''=(r''-\ell^2/r^3)q=A_0(t,y_0)$,
including at the edge. Thus the same particles generate the
varying curvature. Their normalized absolute population has
$\mathbb E(y^2)=r^2/3$, $\mathbb E(yu)=rr'/3$ by radial integration.

Mollify the initial measure in both variables with a nonnegative
smooth even probability kernel supported in a ball of radius $d$.
The label Jacobian is $\ell$, giving the stated area and density.
Classical continuation follows from bounded force, compact
propagated velocity support and the elliptic equation controlling
the spatial derivative, followed by differentiated transport.
The screened kernel differs from the limiting one by
$O(N^{-2}\sum_{j\ge1}j^{-3})$ uniformly by Fourier subtraction.
The limiting kernel is piecewise affine with a single jump at zero
since its derivative is the periodic point mass minus the constant.
Couple the initial labels with their mollified displacements and
include also displacement zero. For maximal path discrepancy
$D(t)$ in position and velocity, the field discrepancy at any
fixed point is $O(N^{-2}+D(t))$. The jump costs at most a constant
times the absolute reference mass within distance $D(t)$, bounded
by the uniform spatial density times $2D(t)$. The reference field
is uniformly Lipschitz. Hence $D(t)\le C(d+N^{-2})\exp(Ct)$ by
Gronwall. Choose $d$ small and take the small continuous argument
of the quotient by the nonvanishing reference vector on the annulus.
\end{proof}
\end{theorem}

\begin{lemma}[Cancellation of screening by a hot negative population]
\label{lem:layer-hot-cancellation}
On the normalized circle fix smooth real compact velocity data $f_0$
and $T>0$. For $R\to\infty$ evolve $f-p$ from $f_0-P$ with
$P(v)=R e^{-v^2/(2R^2)}/\sqrt{2\pi}$, transporting each by
$(v,E)$, $E=-\partial_x(1-\partial_{xx})^{-1}\int(f-p)\,dv$.
Then $E$ converges in $L^2([0,T];L^\infty_x)$ to the field $U$
of transport from $f_0$ by $(v,U)$ with
$U_x=\int f_{\rm lim}\,dv-\langle\int f_{\rm lim}\,dv\rangle_x$,
$\langle U\rangle_x=0$. The paths converge uniformly on all
common labels. Bounds may depend on $f_0,T$.
\begin{proof}
Both problems continue classically for fixed parameters by bounded
force kernels, transported velocity envelopes and differentiated
characteristics. Write $h=p-P$, $\rho=\int(f-h)\,dv$ and
$K=(1-\partial_{xx})^{-1}$, and let $\Pi$ remove the spatial mean.
Use normalized integrals and put
\[
 Z=R^2\int(p\log(p/P)-p+P),\qquad
 Y=Z-\tfrac12\langle\Pi\rho,K\Pi\rho\rangle .
\]
Transport conserves $\int p\log p$, hence $Z'=\int Evp$.
By continuity the potential energy derivative is $-\int Ev(f-p)$,
so $Y'=\int Evf$.

On a prefix with $D=\int_0^t\|E\|_\infty\le L$,
$\sup_x\int\max(p,P)\,dv\le R^2+C LR$ by shifting the Gaussian
envelope towards zero by $L$. Convexity gives entropy integrand
at least $h^2/(2\max(p,P))$ before scaling, so
\[
 \left\|\int|h|\,dv\right\|_2^2\le 2(1+CL/R)Z,\qquad
 \|h\|_2^2\le C Z/R .
\]
Since $\|K\Pi\|_{2\to2}=1/2$ and the potential energy of $f$
alone is bounded by $C\|f_0\|_1^2$ by the bounded kernel, Young's
inequality gives $Y\ge Z/4-C_{f_0}$ for $R$ sufficiently large
relative to $L$ (use factor $5/4$ on the $h$ energy).
Thus $\|E\|_\infty\le C_{f_0}(1+\sqrt Z)$ and
$|Y'|\le C_{f_0}(1+\sqrt Z)(1+D)$. Gronwall on
$1+C_{f_0}+Y+D^2$ bounds $Z,D$ independently of $L,R$.
Choose $L$ larger than this bound for $D$ and then $R$ large,
closing the prefix argument. In particular $E$ is uniformly
bounded in spatial $H^1$ by the density bounds and bounded
velocity displacement of $f$.

With velocity transform of negative sign, free transport of
$h_t+vh_x=-E P'-\partial_v(Eh)$ gives, for $k\ne0$,
\[
 E_k=B_k+L_k*E_k+Q_k,\quad
 B_k=\frac{-ik}{1+k^2}\int f_k\,dv,
\]
\[
 L_k(u)=\frac{k^2}{1+k^2}R^2u e^{-R^2 k^2u^2/2},
 \quad Q_k(t)=\frac{k^2}{1+k^2}
 \int_0^t u\widehat{(Eh)}_k(t-u,ku)\,du .
\]
Indeed $E$ contains the negative of the field of $h$, reversing
the usual polarization sign. Minkowski in the source time,
$u\le T$ and velocity Plancherel with $d(ku)=|k|du$ give
$\|Q\|_{L^2_{t,x}}\le C_T\int_0^T\|Eh\|_2\,dt=O_T(R^{-1/2})$.
The positive causal kernels have mass $m_k=1/(1+k^2)\le1/2$
and first moment $O(m_k/R)$. Thus inversion costs at most two
on $L^2$. Compare with $C_k=B_k/(1-m_k)=(ik)^{-1}\int f_k\,dv$.
Continuity and bounded current give $\sum_k\|C_k\|_{H^1(0,T)}^2
\le C_T$ over nonzero modes. Translating its zero extension
by $u$ costs at most $C_T\sqrt u\|C_k\|_{H^1}$ in time $L^2$
by the fundamental theorem and endpoint bounds. Hence
$L_k*C_k-m_k C_k$ costs $O_T(R^{-1/2})$ in summed $L^2$
by the moments. Subtraction gives $\|E-C\|_{L^2_{t,x}}
=O_T(R^{-1/2})$, and spatial interpolation gives convergence
in $L^2_t L^\infty_x$ by uniform spatial $H^1$ of both fields.

Finally $C$ is the unscreened field of the actual transported
$f$. Its difference from $U$ is bounded by a constant times
the maximal position discrepancy, since the kernel is affine
off a jump and the limiting transport of $|f_0|$ has bounded
spatial density. Gronwall against Lipschitz $U$ proves both claims.
\end{proof}
\end{lemma}

\subsection{Writing a velocity shear with incoming waves}
The radial distribution depends on both position and velocity,
whereas the available input has only one spatial harmonic.
We synthesize a shear by choosing the velocity frequencies that
can interact over the full passage of a fast packet. For this
purpose one must integrate the field on displaced trajectories.
\begin{lemma}[Nonzero highest harmonic in every order of the incoming velocity graph]
\label{lem:layer-graph-harmonics}
On the normalized $2\pi$ circle write
$\mathcal B f=-\partial_x(1-\partial_{xx})^{-1}\int f\,dw$.
For every integer $n\ge1$ there are a real even Gevrey $3/2$
function $G$ compactly supported in $1<|w|<2$ and a time $L>0$
with the following property. Put
$f_1=2\operatorname{Re}(e^{i(x-tw)}G(w))$, $E_j=\mathcal B f_j$,
and for $2\le j\le n$ use zero incoming free profiles in
\[
 (\partial_t+w\partial_x)f_j=-\sum_{l=1}^{j-1}E_l\partial_w f_{j-l}.
\]
Define $b_j$ by zero data at $-\infty$ and
\begin{equation}\label{eq:graph-harmonic-burgers}
 \partial_t b_j=E_j-\tfrac12\partial_x
       \sum_{l=1}^{j-1}b_l b_{j-l},\qquad 1\le j\le n .
\end{equation}
Then $b_j$ has zero mean and spatial degree at most $j$, and
the coefficient of $e^{inx}$ in $b_n(L)$ is nonzero.
\begin{proof}
For fixed $G$ the gliding profiles $f_j(t,x+tw,w)$ have bounded
derivatives in $x,w$ of every fixed order and fixed compact velocity
support. Indeed a nonzero spatial mode has rapidly decreasing density
by velocity integration by parts. Thus at each new order the gliding
source decays rapidly even after the time powers from differentiation,
and integrates from the past, with rapid past decay for $j>1$.
Consequently the $b_j$ are smooth and rapidly decreasing at minus
infinity. Mean and degree follow by induction.

Choose $c=3/2$ and take
$\widehat G(t)=A(t/R)\cos(ct)$ with negative Fourier sign,
$A$ even nonnegative Schwartz and $A(0)>0$, the square of the
Fourier transform of a real even nonnegative nonzero compact
Gevrey $3/2$ bump. Such bumps are used, for instance, by taking
$\exp(-(1-y^2)^{-2})$ on $|y|<1$, zero outside (Cauchy estimates
on circles of radius a small multiple of distance to the boundary,
then optimize against the exponential). Inverse transformation
gives the stated support and regularity for large fixed $R$.

Let $P_j(t,\xi)$ be the velocity Fourier transform of the spatial
coefficient $j$ of $f_j$, and $\rho_j(t)=P_j(t,0)$. To reach this
highest mode all leaves have positive spatial sign. Free transport
and the field multiplier give, for $\xi\ge0$,
\begin{align}
 P_1(t,\xi)&=\widehat G(t+\xi),\nonumber\\
 P_j(t,\xi)&=-\sum_{l=1}^{j-1}\frac{l}{1+l^2}
 \int_0^\infty(\xi+jz)\rho_l(t-z)
 P_{j-l}(t-z,\xi+jz)\,dz .
 \label{eq:graph-harmonic-tree}
\end{align}
In particular all products in the iterated integral for $\rho_j$
have the same sign $(-1)^{j-1}$ apart from the cosines.

Here are details of the oscillatory estimates. In each binary
tree use one delay $z\ge0$ per internal vertex. The $j$ arguments
$u_i$ at the leaves are linear forms in $t$ and the $j-1$ delays
at the root input $\xi=0$. This linear map is invertible.
Indeed for any subtree of size $q$ with input $(s,\eta)$ the sum
of leaf arguments is $qs+\eta$, by the recursion. Thus the full
sum recovers $jt$, and given a parent input the left sum recovers
$l(s-z)$, hence its delay and both child inputs. This reconstructs
all delays. Also each $u_i$ has coefficient one on $t$.

Scale $t=Rr$ and all delays by $R$. Each term in $\rho_j(Rr)$
has prefactor $R^{2j-2}$ from measures and linear factors.
The remaining amplitude is a nonnegative polynomial weight on
the integration cone times $\prod_i A(u_i/R)$, rapidly decreasing
with all derivatives in the scaled variables by invertibility.
Expanding the cosines, only equal signs have zero phase gradient
in the delays: the delay columns span the entire sum-zero
hyperplane. Every mixed term therefore gains $R^{-1}$ by one
integration by parts in a scaled delay, including the face at
zero. The bound retains arbitrary polynomial decay in $r$.
At $t=0$ the equal-sign terms add and have strictly positive
integral after removal of the common sign: all delays can be
small and positive, where all linear factors are positive.
Thus for some $C_j>0$
\[
 \rho_j(0)=(-1)^{j-1}R^{2j-2}(C_j+O_j(R^{-1})).
\]
Moreover on $t\le 1$ every primitive from minus infinity of
order one satisfies
\[
 \left|\int_{-\infty}^t\rho_j(s)\,ds\right|
 \le C_{j,N}R^{2j-2}\langle t/R\rangle^{-N}\qquad(N\ge0).
\]
For mixed signs integrate the preceding bound absolutely. For
equal signs integrate by parts in scaled time against
$e^{\pm icjRr}$, canceling the factor $R$ in the time measure.
This includes $j=1$.

Write $\beta_j$ for the top coefficient of $b_j$. The same
primitive bound holds for $\beta_j$ itself by induction in
\eqref{eq:graph-harmonic-burgers}: integrating the products of
lower coefficients costs only $O(R^{2j-3})$ with the same decay.
At zero their unintegrated contribution is $O(R^{2j-4})$
for $j\ge2$, whereas the field coefficient is
$-ij\rho_j(0)/(1+j^2)$. Thus $\beta_n'(0)\ne0$ for large $R$,
also directly for $n=1$. Some $L\in(0,1)$ has $\beta_n(L)\ne0$.
\end{proof}
\end{lemma}

\begin{lemma}[A small signed pulse from the remote past]
\label{lem:layer-packet-scattering}
On the normalized circle let $\mathcal B=-\partial_x(1-\partial_{xx})^{-1}
\int_{\mathbb R}(\cdot)\,dw$. For real even $G$ compactly supported
in $1<|w|<2$ of Gevrey class $3/2$ and sufficiently small
$\lambda>0$ depending on $G$, there is a smooth real solution
$p_t+wp_x+(\mathcal B p)p_w=0$ on the entire time axis, symmetric
under $(x,w)\mapsto(-x,-w)$, with uniformly bounded velocity support.
Set $P=2\operatorname{Re}(e^{i(x-tw)}G(w))$ and let
$(\partial_t+w\partial_x)Q=-(\mathcal B P)P_w$ with zero incoming
profile at minus infinity. For $\nu=5/8$, constants depending only
on $G$ give
\[
 \|p-\lambda P\|_{C^1_{x,w}}\le C\lambda^2 e^{-c|t|^\nu}
 \quad(t\le0),\qquad
 \|\mathcal B(p-\lambda P-\lambda^2 Q)\|_{C^1_x}
 \le C\lambda^3 e^{-c|t|^\nu}\quad(t\in\mathbb R).
\]
The field and its spatial derivatives of each fixed order are
$O(\lambda e^{-c|t|^\nu})$ with order-dependent constants.
Moreover $\|p-\lambda P\|_{C^1_{x,w}}\le C\lambda^2\langle t\rangle$
for all $t$, and the support bound is uniform for small $\lambda$.
\begin{proof}
We specify the adaptations of the scattering and damping estimates
used here, since the equilibrium in this problem has mass zero.
Use time reversal $(t,w)\mapsto(-t,-w)$ in the wave operator
construction of Benedetto et al.~\cite{waveop},
Theorem 1.1 and Sections 2--4 (numbering of the PDF),
with $d=1$, $\beta=1$, $h=0$, exponent $\nu$, for instance
$M=4$, $\sigma=b=16$ in their notation. The prescribed gliding
profile is $\lambda P(0)$, of total mass zero, with all the required
weighted norms $O(\lambda)$ at any fixed radius by compact support
and Fourier decay $e^{-c|\eta|^{2/3}}$, also after multiplication
by any fixed polynomial in $w$.

Here one uses their perturbation equation (1.12) directly with
$\mu=0$, omitting the mass normalization (H3) of the full background.
To detail this specialization, the linear density convolution in
Section 2 is zero and the resolvent correction in Proposition 2.5
is identically zero, so the bound of Lemma 2.6 is just the source
norm. The source estimates of Proposition 2.7 involve only the
terminal profile and the nonlinear transport product. In the
profile energy estimate of Proposition 3.1 delete the entire
term containing $\nabla\mu$; the transport commutator is unchanged.
In the iteration (4.7) the elliptic solve is exactly linear and
the next iterate is passive transport with the previous force.
Thus in their profile and trace norms $N_1,N_2$ the estimates
(4.10)--(4.15) reduce, writing $\phi$ for the input and $\psi$
for the output, to
\[
 N_1[\psi]+N_2[q_\psi]\le C\lambda+
 C N_2[q_\phi]N_1[\psi].
\]
The same estimates on differences at their smaller radius have
zero terminal term and the additional product of the input
difference trace with the second output profile (using the radius
margin for its derivative). This gives the same contraction on
a ball of radius $2C\lambda$. The mean density is zero by
conservation, and the screened inverse in any case has no
zero-mode singularity. These substitutions remove the need for
(H3) throughout the construction. The iteration preserves the
stated reflection. In particular $p(0)$ is $O(\lambda)$ in a
positive-radius weighted Gevrey norm and the gliding profile
is uniformly so for $t\le0$.

For $t\ge0$ apply Bedrossian--Masmoudi--Mouhot,
arXiv:1311.2870, Theorem 1 with background zero, potential
$\widehat W(k)=(1+k^2)^{-1}$ off zero, smoothing parameter one,
$M=2$ and exponent $\nu$. Condition (L) has dielectric function
one, and the initial total mass is zero. A smaller positive
radius absorbs polynomial weights. Their estimate (1.8b) gives
the asserted force decay forward. Backward it follows by taking
the density trace at $(k,kt)$ of the uniform profile bound
(velocity weights give Fourier point evaluation). The profile
$u(t,x,w)=p(t,x+tw,w)$ is consequently bounded by $C_j\lambda$
in every fixed $C^j$ norm on both halves: forward use the
transport equation for $u$, whose coefficient derivatives are
integrable by the field decay. The incoming uniform convergence
and bounded total impulse imply bounded velocity support by
following trajectories to minus infinity.

Finally write $A_t(u,v)=-(\mathcal B[u(x-tw,w)])(x+tw)
(\partial_w-t\partial_x)v$, where the field is evaluated after
integrating with an independent velocity variable. Then
$u' = A_t(u,u)$ and $u(-\infty)=\lambda P(0)$.
For each fixed $j$ the field of any such profile $v$ has
$C^j_x$ norm at most $C_{j,m}\langle t\rangle^{-m}
\|v\|_{C^{j+m+2}}$ by velocity integration by parts in nonzero
modes on the fixed support. The actual field decay first gives
$\|u-\lambda P(0)\|_{C^j}=O_j(\lambda^2)$ uniformly, with
exponential past decay after decreasing $c$. Subtraction of
$\lambda^2 A_t(P(0),P(0))$ from $u'$ and the polynomial estimate
then give an integrated $O_j(\lambda^3)$ remainder.
For exponential decay of its field, use the same argument
in successively smaller positive gliding Gevrey radii.
Indeed the forward profile is uniformly $O(\lambda)$ there
by (1.8a) and its value at zero. Velocity weights if needed
follow from compact support by multiplying by a fixed compact
Gevrey $3/2$ cutoff times $w^j$. For radii $r'<r$ the bilinear
map from radius $r$ to $r'$ costs $C e^{-c|t|^\nu}$:
the field Fourier coefficients at $(k,kt)$ cost
$C e^{-r_1|(k,kt)|^\nu}$ by weighted Fourier evaluation with
$r'<r_1<r$, and multiplication shifts frequency by $(k,kt)$.
Subadditivity, the radius margin for differentiation and summing
over $k\ne0$ absorb the factor $1+|t|$ (use a common Euclidean
frequency norm after decreasing the radii). Integrating twice
with these losses yields the uniform cubic gliding bound and
one last trace gives the claimed exponential field estimate.
\end{proof}
\end{lemma}

\begin{lemma}[Programming the velocity left by a completed pulse]
\label{lem:layer-complete-impulse}
In the signed screened equation on the normalized circle with field
$\mathcal B f=-\partial_x(1-\partial_{xx})^{-1}\int f\,dw$,
fix an integer $n\ge3$, a real mean-zero trigonometric polynomial
$F$ of degree at most $n$ and $1<s<6/5$. For all sufficiently
large $B$ there is a whole-line pulse with incoming free profile
$\lambda(e^{ix}G_B(w)+\mathrm{c.c.})$, $\lambda=C_F B^{-1/n}$
with a fixed positive constant (also depending on $n,s$).
The $G_B$ range in a bounded finite dimensional family of compact
Gevrey functions of order $s_0$ for some $1<s_0<s$, supported in
a fixed compact set off zero. In gliding coordinates $(x-tw,w)$
the map from incoming to outgoing labels is denoted by $(X,W)$.
It is identity plus $O(\lambda)$ in Gevrey order $s$, and
\begin{equation}\label{eq:complete-cold}
 B W(x,0)=F(x)+O(\lambda)
\end{equation}
in the same order. Here a Gevrey bound of size $a$ means bounds
$a C^{j+1}(j!)^s$ on derivatives of total order $j$, uniformly
in $B$. The partial maps up to any time and their inverses have
the same identity estimates. Their differences from the respective
past or future limits, and the corresponding gliding distribution
differences, cost $C\lambda e^{-c|t|^{1/s}}$ in this convention.
The gliding distribution has size $O(\lambda)$ and stays supported
on a fixed compact velocity set off zero.
\begin{proof}
\emph{Scattering estimates used here.}
Use the proof of Lemma \ref{lem:layer-packet-scattering}, with
Gevrey Fourier exponent $\nu$ strictly between $1/s$ and $1/s_0$.
Specifically the wave operator argument of Benedetto et al.,
arXiv:2405.10182, Sections 2--4, as specialized there to
zero background, and Bedrossian--Masmoudi--Mouhot,
arXiv:1311.2870, Theorem 1, both use exponents in $(1/3,1)$.
The zero background substitution is the one in the cited lemma,
not an invocation of the mass-one hypothesis. Its support
restriction $1<|w|<2$ is used only for uniform compactness and
a gap, and evenness and reality of the coefficient only to
obtain reflection symmetry, which we drop. For the reversal
$(t,w)\mapsto(-t,-w)$ prescribe the terminal gliding coefficient
$G_B(-w)$, so the incoming coefficient after reversal is $G_B(w)$.
Reflection preserves the gap and the Gevrey bounds. The distribution is
real. The smallness threshold is uniform on the indicated bounded
family. The resulting uniform gliding Fourier bound with velocity
weights gives for $k\ne0$
$|E_k(t)|\le C\lambda e^{-c(|k|+|kt|)^\nu}$ by the trace estimate
in that proof. Hence the gliding characteristic field
$(-t,1)E(t,x+tw)$ has integrable Gevrey bounds of order $1/\nu$
with a remaining factor $e^{-c'|t|^\nu}$. The gap persists by
the integrated acceleration bound.

We give details about finite expansions used below. Composition
and flows with these bounds preserve Gevrey estimates: in the
chain rule divided by $(j!)^s$ use
$k!\prod j_i!\le j!$ for positive $j_i$ summing to $j$.
The resulting coefficients are bounded by the ordinary analytic
majorant for composition. For the flow displacement that majorant
is given by integrating
$C\lambda e^{-c'|t|^\nu}/(1-C(z+Y))$ with initial $Y=0$
in the time direction of integration (increase $C$ for dimension).
It stays analytic on a fixed small disk and is $O(\lambda)$,
also for reversed intervals. Integration over tails gives the
claimed convergence. For the distribution the gliding equation
in the cited lemma has bilinear right side $A_t$ costing
$C e^{-c'|t|^\nu}$ between any two strictly decreasing positive
Fourier radii by the trace and shift estimate in its proof.
Substitute the integral equation finitely many times with one
radius loss per substitution. This gives the homogeneous
Duhamel expansion through any fixed degree with remainder
$O(\lambda^{n+1})$ at a positive radius, also with time decay
for the force. Substituting in the characteristic integral
equation and Taylor expanding in displacement gives the same
finite expansion for the scattering map. Indeed at each degree
only finitely many field derivatives occur, and the integral
Taylor remainder is bounded by the preceding composition estimate
with the extra fixed derivatives absorbed by increasing $C$.
The propagation of the remainder uses the same integrable
majorant for the linearized flow. All coefficients are polynomials
in the input and its conjugate.

\emph{Which coefficients to prescribe.}
For the image of the incoming zero section, take the velocity
as a function of the outgoing position. This graph has mean
zero by conservation of circulation for the gliding Hamiltonian
flow. The position projection is a diffeomorphism by smallness.
The preceding expansion applies to the graph too by implicit
inversion near identity (the same analytic majorant with small
prefactor). At degree $j$ it has spatial frequencies $|k|\le j$
by translation covariance. Its linear term vanishes by the gap.
The coefficient of mode $k>0$ is therefore divisible by
$\lambda^{d_k}$ where $d_1=3$ and $d_k=k$ for $k\ge2$,
through every fixed expansion order, using parity.

We show the leading coefficients at these respective degrees
have an invertible real differential at a common zero. Choose a
large fixed $R$ and let a leaf at spatial mode $l=\pm1$ and
velocity center $c$ have density
$e^{-ilct}A(t/R)$, with $A$ as in Lemma
\ref{lem:layer-graph-harmonics}, formed using a Gevrey $s_0$ bump.
Take as base a positive spatial leaf at velocity $1$ and its
conjugate. For each $k=2,\ldots,n$ add a complex variable times
a positive leaf at velocity $-(k-1)$ and its conjugate.
For mode one use an independent variable multiplying a negative
leaf at velocity $2$ and include its conjugate.

A monomial in the outgoing velocity as a function of the
\emph{incoming} rest position can contribute only when the leaf
temporal frequency bands sum to a set containing zero.
Indeed translating all signals in time preserves this velocity
since the incident orbit is at rest. The rule follows by
polarization and Fourier localization of the common translation:
averaging against a Schwartz function of integral one whose
transform is supported near zero annihilates the tensor product
if the sum misses zero. The finite Duhamel and orbit coefficients
are continuous multilinear forms on smooth inputs of fixed
compact velocity support by the rapid trace estimates of Lemma
\ref{lem:layer-graph-harmonics} and integrable polynomially
weighted force derivatives. Equivalently one can interchange the
average in each finite integral by these bounds, polynomial in
the translation. The incoming-label rule suffices as follows.
At the base all nonconstant velocity coefficients through $n$
vanish because their temporal center is their spatial index,
with bandwidth $O_n(1/R)$. The constant coefficients then vanish
successively by the zero circulation of the graph. For the
highest positive spatial mode at each degree, the linearized
incoming-label coefficients from a positive perturbing leaf
at $-p$ require exactly $p$ other positive leaves. The negative
leaf at $2$ cannot occur there, and its conjugate has strictly
positive temporal center. For mode one at degree three only
the negative leaf at $2$ with two positive base leaves resonates:
a positive perturbing leaf would need zero temporal center.
Passing back to outgoing labels can mix lower velocity coefficients
through the position change. To avoid this issue we use the
\emph{incoming-label} coefficients for the finite dimensional
inverse throughout. Their sensitivities just identified can
be computed in either label for the individual resonant monomial,
since all strict nonempty submonomials of it have nonzero temporal
center. No assertion of time-translation invariance of the
outgoing-position graph is needed.

\emph{Nonvanishing after passage.}
Write $p$ for the number of positive base leaves, $q=1$ for
the perturbing mode at $-p$, or $(p,q)=(2,-1)$ for the extra
variable. Thus $m=p+q>0$. Denote by $U$ the field from the
pure $p$ positive leaves, and by $V$ that of the single perturbation,
with its variable stripped off. They have temporal centers $p,-p$
in the convention $e^{-i\omega t}$. By the positive tree formula
\eqref{eq:graph-harmonic-tree},
\[
 U=\frac{-ip}{1+p^2}(-1)^{p-1} R^{2p-2} e^{-ipt} A_p(t/R),
 \qquad V=\frac{-iq}{1+q^2}e^{ipt}A(t/R),
\]
where $A_p$ is Schwartz, nonnegative and positive near zero.
Indeed all leaf phases multiply to $e^{-ipt}$ and every scaled
delay weight is positive in the open cone.

Here are quantitative details for the other terms.
At degree $j$ split each distribution term by the velocity
band of its transported leaf, say $c$. In the gliding profile
use $t=Rr$, $w=c+y/R$ and divide by $R^{2j-1}$.
These profiles are uniformly smooth in $y$ on fixed support,
with bounded derivatives there, and are $O(R^{-1})$ in those
norms if both distinct velocities occur. To see this, the
gliding Duhamel integrand for a field of mode $l$ acting on
a transported profile contains a velocity derivative
$R(\partial_y-i k r)$ on mode $k$, and the time measure costs
$R$. The field from a band $c'$ at order $i$ costs $R^{2i-2}$
times a rapidly decreasing envelope in $r$ by integrating in
$y$ against $e^{-ilry}$, times phase $e^{-ilc'Rr}$.
The gliding shift supplies $e^{ilcRr+ilry}$. Thus the bounds
follow by induction. If either child is mixed one already gains
$R^{-1}$; for distinct pure children integrate once in $r$
against $e^{il(c-c')Rr}$, including the upper endpoint.
Pure gliding envelopes have bounded derivatives in $r$ with
polynomial weights on their derivatives of positive order by
the same recursion without oscillation. Zero field modes do
not enter as force factors. This proof also bounds traces with
factor $w^{-2}$, which for a pure band equal $c^{-2}$ times
the density up to $O(R^{2j-3})$ in rapidly decreasing scaled
envelopes. A mixed zero spatial mode need only be bounded
uniformly in scaled time with the same $R^{-1}$ gain relative
to $R^{2j-2}$: it is paired below with a rapidly decreasing
nonzero field mode.

In laboratory coordinates form the velocity graph at each finite
time by formal expansion \eqref{eq:graph-harmonic-burgers}.
For every proper submonomial the temporal spectrum lies in
the sum of its leaf bands: apply the same common translation
argument to its time-dependent field by covariance, then
multiply and integrate in the graph equation. These sums avoid
zero. Thus taking primitives on these terms costs a uniformly
bounded Schwartz convolution (cut off the multiplier $i/\omega$
away from zero). Pure graph coefficients have size $O(R^{2j-2})$
and mixed ones $O(R^{2j-3})$ in rapidly decreasing scaled
envelopes, by the preceding bounds and the graph equation.
In particular the two pure coefficients are $iU/p$ and
$-iV/p$ up to respective errors $O(R^{2p-3})$ and $O(R^{-1})$
by one integration by parts or the smooth multiplier.
Their product is the only leading pair. At the final degree
the integrated graph source gives the outgoing velocity coefficient:
all lower graph terms in this monomial decay rapidly, so composing
with the orbit position, whose fixed-order coefficients grow
at most polynomially, adds no endpoint term.

For the final field integrate the transport equation of mode $m$
after division by $imw$, using decay of weighted traces.
Integration by parts in velocity gives its time integral as
$(1+m^2)^{-1}$ times the sum of products of each lower field
with the complementary $w^{-2}$ trace, integrated in time.
The two pure traces have factors $1$ and $1/p^2$ respectively.
Writing $I=\int UV\,dt$, the field plus the graph convection
therefore gives
\[
 \left[\frac{i[p(1+p^2)+q(1+q^2)]}{p^2(1+m^2)}
            -\frac{im}{p^2}\right]I+O(R^{2p-2})
 =-\frac{3impq}{p^2(1+m^2)}I+O(R^{2p-2}).
\]
The estimate includes $p=1$, with distinct labeled leaves.
Since $|I|\gtrsim R^{2p-1}$, every diagonal entry is nonzero.

\emph{Finite dimensional choice.}
Use the incoming-label velocity polynomial through degree $n$.
Divide its positive coefficients by $\lambda^{d_k}$ and extend
to zero by polynomiality. At zero amplitude and zero variables
the real Jacobian just computed is invertible. Prescribe these
normalized coefficients to be $F_k\lambda^{n-d_k}/C_F^n$.
Choose $C_F$ large enough for the implicit function theorem
and then $B$ large. This gives the desired nonconstant part
up to $O(\lambda^{n+1})$ in Gevrey norm, since no higher modes
occur through degree $n$. Finally $\int W(x,0)X_x(x,0)\,dx=0$
and $X_x=1+O(\lambda)$ give an $O(\lambda^{n+1})$ mean.
This proves \eqref{eq:complete-cold}.
\end{proof}
\end{lemma}

\subsection{The outgoing distribution}
The completed impulse specifies the change of the slow population.
The fast particles are still present, and their subsequent force
must remain small over the time needed for focusing.
\begin{proposition}[Signed postpulse returns on the actual smooth forcing]
\label{prop:layer-postpulse-returns}
Use the exit data $b_B=u_B+(b_B-u_B)$ of
Lemma \ref{lem:layer-exit-flat}. Fix $S>0$ and let $U$ be
the screened field from $p=P_0(x,v-K\sin x)$.
Call a family of mean-zero fields smooth and flat if bounded
in every fixed $C^j([0,S]\times\mathbb T)$ with all jets at zero
$O(B^{-\infty})$. Write $T_V$ for passive transport from zero
by $V$ and $\mathcal B=-\partial_x(1-\partial_{xx})^{-1}\int dv$
for screened field extraction as in Theorem~\ref{thm:cauchy-layer-limit}.
Define $\mathcal F_B(V)=\mathcal B T_V b_B$ and $A_B(V)=\mathcal B T_V(b_B-u_B)$.
Then for smooth flat $V,W$ and fixed $a\ge0$,
\begin{align}
 A_B(V)&=O(B^{-2/3}),\nonumber\\
 A_B(V)-A_B(W)&=O(B^{-2/3-a})
 \quad\text{if }V-W=O(B^{-a}),\label{eq:postpulse-gain}
\end{align}
in every fixed $C^j$ norm, assuming the input rates in every
fixed norm. Outputs have rapidly small initial jets.
In particular $\mathcal F_B(U)-U$ is smooth and flat
and $O(B^{-1/5})$ in all these norms. For any smooth flat $h$
the fast linear response $DA_B(V)h$ is $O(B^{-2/3})$ with
rapidly small jets. Its contribution from the first profile
in \eqref{eq:layer-exit-profile} is $O(B^{-\infty})$.
This applies in particular at $V=U$ to the actual residual
above or its mode-two projection.

Let $V_0=U$. For $n\ge0$ take $V_{n+1}$ to be the self-consistent
field of the slow component $u_B$ with added external field $A_B(V_n)$,
including that external field in $V_{n+1}$. For every fixed $n$
these are smooth and flat, $V_n-U=O_n(B^{-1/5})$, and
\begin{equation}\label{eq:postpulse-arbitrary-defect}
 \mathcal F_B(V_n)-V_n=O_n(B^{-1/5-2n/3})
\end{equation}
in all fixed norms. No uniformity in $n$ is asserted.
\begin{proof}
Compute to an arbitrarily prescribed power using
\eqref{eq:layer-exit-profile}. For a spatial mode $m$ of a
profile use $w=v/B$, $\theta=t+D/B$ and factor out
$B\lambda^j e^{im(x-B\theta w)}$.
The amplitude solves
\[
 (Bw\partial_x+L+B^{-1}V\partial_w)a=0,\qquad
 L=\partial_t-im\theta V.
\]
Start $a_0(w)$ at the corresponding profile coefficient and
expand in $B^{-l}a_l$. Writing brackets for spatial mean,
$a_{-1}=0$, set
\[
 a_{l+1}^\perp=-w^{-1}\partial_x^{-1}
 (L a_l+V\partial_w a_{l-1}),\qquad
 \partial_t\langle a_{l+1}\rangle
 =\langle im\theta V a_{l+1}^\perp-V\partial_w a_l^\perp\rangle
\]
with zero initial mean. Here the primitive has zero mean and
the displayed input has zero mean by the preceding equation.
All coefficients retain the gap and are uniformly smooth at
each fixed order, with initial values rapidly small for $l>0$
by flatness. Each coefficient difference costs $O(B^{-a})$
under the hypothesis of \eqref{eq:postpulse-gain}, by finite
products, derivatives and integrals.

Truncation at order $l_*$ leaves an amplitude defect
$O(B^{-l_*})$ in fixed norms. After restoring the phase and
measure, each fixed number of derivatives and weights costs
at most a fixed polynomial in $B$ independent of $l_*$.
Transport in original variables has bounded spatial and velocity
flow derivatives on the fixed time interval. Time derivatives
follow from the equation with extra velocity weights. Hence
the field error is as small a power as desired, by choosing
$l_*$ and the accuracy of \eqref{eq:layer-exit-profile} large
enough. The difference estimate may use this absolute error
on both sides.

For $m\ne0$ every velocity integral is rapidly small by repeated
integration by parts against $e^{-im(D+Bt)w}$, since $D=B^{1/100}$,
even after any fixed differentiations. For $m=0$, $a_0$ is
spatially constant, $a_1=0$, and
$a_2^\perp=-w^{-1}(\partial_x^{-1}V)a_0'(w)$.
Thus the field starts at order $B^2|\lambda|^j B^{-2}$,
and $j\ge2$ for a mean. This proves \eqref{eq:postpulse-gain}
and the jet statement, including $t=0$.
Differentiate the expansion for $V+\xi h$ at $\xi=0$.
The finite recursions have the same estimates after one such
derivative. For the transported remainder this adds a source
$-h\partial_v$ applied to the undifferentiated remainder, controlled
by asking for one more derivative in its estimate. Thus no
differentiation of a bare big-O bound is needed. In particular
the $m=-1$ carrier in the first return is negligible to every
algebraic order, including across the entrance interval.

For the slow component, all velocity moments of $p$ vanish pointwise
by the shift and one-sidedness, and those of $u_B$ are rapidly
small. The moment equations
$\partial_t M_j=-\partial_x M_{j+1}+j V M_{j-1}$
give the corresponding field jets to every order for bounded
smooth total fields. Passive transport and the self-consistent
slow component evolution with smooth bounded external fields preserve
uniform Schwartz bounds on $[0,S]$. Indeed absolute mass
bounds the self field, bounded displacement gives velocity
envelopes, and the elliptic equation and differentiated flow
then give derivative bounds successively. Dependence on initial
data and external field is Lipschitz in the sense of fixed
norms with finitely many higher input norms: transport the
difference along one flow with source the force difference
times the other velocity derivative, use weighted suprema
and Gronwall first at order zero, then differentiate and use
the same elliptic gain. The equation gives time derivatives.
In particular $U$ has vanishing initial jets by the moment equations
for $p$, so \eqref{eq:postpulse-gain} applies at $U$. Since
$\mathcal B T_U p=U$,
\[
 \mathcal F_B(U)-U=A_B(U)+\mathcal B T_U(u_B-p).
\]
The first term is $O(B^{-2/3})$, the second $O(B^{-1/5})$
by Lemma~\ref{lem:layer-exit-flat} and passive transport.
Both have rapidly small initial jets. This also gives
$V_1-V_0=O(B^{-1/5})$. Applying \eqref{eq:postpulse-gain}
to differences and then the slow component estimate proves
$V_{n+1}-V_n=O_n(B^{-1/5-2n/3})$ inductively.
For $n\ge1$ the full residual is exactly
$A_B(V_n)-A_B(V_{n-1})$, giving
\eqref{eq:postpulse-arbitrary-defect}.
\end{proof}
\end{proposition}

\begin{lemma}[A slow reference field including fast homogeneous polarization]
\label{lem:layer-slow-polarization}
Use the normalized circle and $K=-\partial_x(1-\partial_{xx})^{-1}$.
Fix $S>0$, $s>1$, $0<\kappa<1/(2s)$ and put $H=\sqrt B$,
$N=\lfloor B^\kappa\rfloor$. Let $A(w)$ be real, supported
on a fixed compact velocity set off zero, and bounded in Gevrey
order $s$ by $\mu=o(1)$ (derivatives of order $j$ bounded by
$\mu C^{j+1}j!^s$). Let $f^I(x,v)$ be real, supported on
$|v|\le C H$, uniformly bounded in Gevrey order $s$ with weight
$\langle v\rangle^6$ on all derivatives. All inputs may depend
on $B$. Put $\chi(t)=\chi_0(Ht)$ for a fixed Gevrey $s$ function
zero through $1$ and one from $2$ onwards, $0\le\chi_0\le1$.
For all large $B$ there is a smooth mean-zero field $V$ on
$[0,S]$, zero through $1/H$, such that passive transport
$\mathcal T_V$ from zero by $(v,V)$ satisfies
\begin{equation}\label{eq:polarization-residual}
 \left\|V-\chi K\int \mathcal T_V(f^I+B A(v/B))\,dv\right\|_\infty
 \le e^{-cN}.
\end{equation}
Moreover
\[
 \|\partial_t^j\partial_x^k V\|_\infty
 \le C^{1+j+k}H^j((j+k)!)^s\quad(j+k\le N/2),\qquad
 \int_0^S\|\partial_t V\|_{C^1_x}\,dt\le C .
\]
The homogeneous contribution to the passive field is $O(\mu)$
uniformly. Constants may depend on the fixed bounds, gap, cutoff,
$S,s,\kappa$.
\begin{proof}
Use the perpendicular and mean recursion of Proposition
\ref{prop:layer-postpulse-returns}, now solving for the field
coefficients as well. The following series are finite formal
series through index $N$ in $z=B^{-1}$, with coefficients allowed
to depend on the given data. Write $f=\sum z^r f_r$,
$V=\sum z^r V_r$, and use $B A(w)+B^{-1}b(t,x,w)$,
$w=v/B$, $b=\sum z^r b_r$ for the fast part. Products in brackets
denote coefficient extraction. Negative indices vanish. Put
$L_x=\partial_x^{-1}$ on zero-mean functions and use brackets
$\langle\cdot\rangle$ for spatial mean. The equations are
\begin{align}
 (\partial_t+v\partial_x)f_r&=-[V\partial_v f]_r,
       & f_r(0)&=\mathbf1_{r=0} f^I,\nonumber\\
 V_r&=\chi K\left(\int f_r\,dv+\int b_r\,dw\right),\nonumber\\
 b_r^\perp&=-w^{-1}L_x\left(V_r A'
        +\partial_t b_{r-1}+[V\partial_w b]_{r-2}\right),
 &\partial_t\langle b_r\rangle&=-\langle[V\partial_w b]_{r-1}\rangle .
 \label{eq:polarization-recursion}
\end{align}
Initial means vanish. The primitive input has mean zero by the
preceding index. These equations result from
$w\partial_x b+z\partial_t b+z^2 V\partial_w b=-V A'$.
The mean of $b_r$ drops out of the field. The term with $V_r A'$
in the field has operator norm $O(\mu)$ on every spatial
derivative in supremum, by bounded convolution. It is inverted
at each time. Thus $f_0$ solves the ordinary screened transport
with a small bounded modification of its field multiplier.
It has uniform weighted bounds for each fixed spatial and velocity
derivative on $[0,S]$: conservation of absolute mass bounds the
field, bounded displacement propagates the weighted envelope,
and the derivative of $K$ is a finite measure. The inverse above
commutes with spatial derivatives. Differentiating the flow gives
the bounds successively. At higher indices solve linear transport
with the bounded field feedback on $f_r$ by Duhamel and Gronwall,
then recover $b_r$. All $f_r$ have support in $|v|\le C' H$
by the common transport, and $b_r$ stays on the support of $A$.
All $b_r,V_r$ vanish through $1/H$.

\emph{Uniform bounds through the truncation.}
We give majorant details since a fixed-order expansion does not
suffice. For any one mixed derivative with $j$ time derivatives
and $k$ other derivatives at index $r$, put $m=r+j+k$,
$W_m=(m!)^s/(m+1)^2$ and use majorant
\[
 D_{rjk}= (Q H)^r(L H)^j Z(t)^{\max(m-1,0)} W_m,\qquad
 Z(t)=Z_0 e^{ct}.
\]
The norms below are supremum, weighted by $\langle v\rangle^6$
for $f_r$. For $m\le N$ the bounds are $C_f D_{rjk}$ for
$f_r$, $C_V D_{rjk}$ for $V_r$, and $\mu C_b D_{rjk}$ for $b_r$.
We detail the choices to make explicit the absence of a radius
loss at each index.

Products of two bounded families in this majorant cost an absolute
constant depending on $s$ times the two bounds. For total degree
$m$ and left degree $i$ the sum of Leibniz multiplicities is
at most $\binom mi$: use Vandermonde, inserting the extra
$\binom r{r'}\ge1$ for the left series index $r'$. Hence use
$\sum_i\binom mi W_iW_{m-i}\le C W_m$. With an extra derivative
on the second factor and $i\ge1$, use instead
$\sum_{i=1}^m\binom mi W_iW_{m-i+1}\le C m W_m$ as in
\eqref{eq:layer-gevrey-convolution}; the two powers of $Z$
then total $m-1$. Multiplication by the fixed cutoff, $1/w$
on the gap, and $A'/\mu$ costs fixed constants by taking $Z_0$
large. For $A'/\mu$ one uses the derivative bound with its one
extra factorial absorbed into an exponential. These bounds
hold also for partial sums of products.

For detail on closing the simultaneous estimates, assume the
three bounds up to a given time. In the $b_r$ equation the
perpendicular term with $\partial_t b_{r-1}$ costs $C L/Q$
times the $b$ bound. The product at $r-2$ costs at most
$C C_V/Q^2$ times that bound: the extra derivative merely
brings the total index to $m-1$, so one uses the ordinary
product bound at that degree (the multiplicities for the
undifferentiated product are no larger). In the mean equation
with $j=0$ integrate on $[0,t]$, using monotonicity of $Z$,
at cost $C S C_V/Q$ by the same counting at degree $m$.
For $j>0$ use the right side differentiated $j-1$ times
at cost $C C_V/Q$ or less. Thus the normalized $b$ bound
needed is at most
$C C_V+C(1+S)(L+C_V)C_b/Q$ after dividing by $\mu$.
The field equation needs at most $C(C_f+\mu C_b)$.
For $f_r$ with $j>0$ use its equation once. The streaming term
costs $C/L$ times the $f$ bound by velocity support. A derivative
on $v$ costs at most $k$ times the lower degree bound, absorbed
by $W_{m-1}/W_m\le C/m$. The force product uses the ordinary
product bound at total degree $m$ with one derivative already
on $f$, costing $C C_V C_f/L$.

At $j=0$, $m\ge2$ transport by $V_0$. The weight and streaming
commutators cost $C(1+m)$ times the majorant with the $f$ bound,
and the remaining products cost $C m C_V C_f$ times the
majorant by the extra-derivative estimate, since the first
factor has positive degree. Choosing $c$ large absorbs these
sources by integration along characteristics, using
$Z^{m-1}$ and $m/(m-1)\le2$. The initial bounds have slack
by increasing $Z_0$ and $C_f$. For $m\le1$ the fixed spatial
bounds at index zero were proved above. The only other
$j=0$ slow component bound here is $f_1$. Directly
$\|\partial_t V_0\|_\infty=O(H)$ by differentiating the
inverted field equation, using the continuity equation and
$\|\chi'\|_\infty=O(H)$. Thus $b_0=-w^{-1}A'L_x V_0$
has time derivative $O(\mu H)$, and the linear equation at
index one gives $\|\langle v\rangle^6 f_1\|_\infty\le C_S\mu H$
by Gronwall.

Accordingly fix $C_f$ with slack for the low and initial bounds,
then $C_V,C_b$ successively large, then $L,Q$ successively large
and $\mu$ sufficiently small. Choose $c$ last. The inequalities
strictly improve the assumed bounds (the transport estimates
for $j=0$ use integration of the majorant). Equivalently apply
them at a first contact, with the algebraic and time derivative
bounds at zero following from the equations since the switch
is flat. This proves the claimed estimates.

\emph{Evaluation.}
For $j+k\le N/2$ the sum over $r\le N-j-k$ after multiplication
by $B^{-r}$ costs a geometric series with ratio at most
$C H N^s/B=o(1)$. To avoid uncontrolled top derivatives evaluate
all three series only through $P=\lfloor N/3\rfloor$.
The residual in the equation for the slow component is exponentially small
in weighted supremum: each omitted product has index above $P$
and its two evaluated factors cost a fixed polynomial in $B$
times $(C N^s/H)^{r_1+r_2}$. The same applies to the fast equation
by \eqref{eq:polarization-recursion}, since only the last one
or two derivative terms and omitted products remain. The spatial
field relation is exact for the truncated series. Transport
the errors by $V$, with bounded velocity shifts, polynomial
velocity volume on the fast support and zero initial error.
This gives \eqref{eq:polarization-residual} and the homogeneous
field claim. For time variation, terms $r\ge1$ in $\partial_t V$
and its first spatial derivative sum to $O(1)$ by retaining the
first factor $H/B$ and using $(r+2)!^s$ directly with the
geometric ratio. At index zero the differentiated inverse and
the continuity equation bound the same norms by
$C(1+|\chi'|)$ with bounded time integral.
\end{proof}
\end{lemma}

\begin{proposition}[Nonlinear stability cost after the cubic impulse]
\label{prop:layer-outgoing-stability}
Fix $S>0$. On the normalized circle let $\mathcal B$ denote the
screened field operator of Lemma \ref{lem:layer-packet-kernel}.
Consider the actual exit data $b_B$ of Lemma \ref{lem:layer-exit-flat},
or more generally smooth real Schwartz data
\[
 b_B(x,v)=p_B(x,v)+B^{2/3}A_B(x-Dv/B,v/B),
 \qquad 1\le D\le B.
\]
Here $\langle v\rangle^4 p_B$ and $\langle v\rangle^4\nabla_{x,v}p_B$
are uniformly bounded and $A_B$ is uniformly $C^8$ on a fixed
compact velocity support off zero. Let $V$ be a smooth mean-zero
field uniformly bounded in $C^3$ on $[0,S]$, with no initial
vanishing required. Write $f$ for passive transport of
$b_B$ by $V$, $R=\mathcal B f-V$ and $E$ for the genuine screened
field. For some fixed $L,C$ depending only on the displayed bounds,
support and horizon put
\[
 W(t)=\exp[-L B^{-1/6}(\sqrt{D+Bt}-\sqrt D)].
\]
For all sufficiently large $B$,
\begin{equation}\label{eq:layer-outgoing-cost}
 \|WR\|_{L^2_{t,x}}\le B^{-20}W(S)
 \quad\Longrightarrow\quad
 \|W(E-V)\|_{L^2_{t,x}}\le C\|WR\|_{L^2_{t,x}},
 \qquad \|E-V\|_\infty=o(1).
\end{equation}
A residual $O(\exp(-B^\alpha))$, $\alpha>1/3$, suffices.
The fixed-order approximations of Proposition
\ref{prop:layer-postpulse-returns} satisfy the field hypotheses
but their stated errors do not imply this condition.
For the actual cubic exit one obtains unconditionally, for every
fixed $c>0$ and every $N$,
\begin{equation}\label{eq:layer-outgoing-window}
 \sup_{0\le t\le c B^{-2/3}(\log B)^2}
 \|E(t)\|_\infty=O_{c,N}(B^{-N}).
\end{equation}
\begin{proof}
Write $\mu=B^{-1/3}$. First estimate $Kh=\mathcal B z$ with
$D_V z=-h\partial_v f$ and zero initial value,
$D_V=\partial_t+v\partial_x+V\partial_v$. All estimates hold
on initial subintervals. The slow component term has bounded time
kernel on spatial $L^2$ by transporting the source in $L^2_{x,v}$
with two velocity weights, using bounded displacement and flow
derivatives. This costs $O_L(B^{-1/3})$ after weighting since
$W(t)/W(s)\le\exp(-c_S L B^{1/3}(t-s))$ for $s\le t$.

For the fast part replace \eqref{eq:layer-packet-chord-kernel}
by its free version. At terminal $(t,x,v)$ let $(X_r,V_r)$ be
the backward orbit under $V$ with lifted positions, and put
$\Delta=t-s$, $u=(x-X_s)/\Delta$. At fast velocities
$V_r=V_0+O(B^{-1})$ by the first integration in the proof of
\eqref{eq:layer-packet-fast-flow}: writing acceleration as the
total derivative of its spatial primitive minus the partial time
derivative, divided by velocity, gains one inverse speed even
with a nonzero initial boundary. The same integration on the variation equation
gives $-\partial_v X_s=\Delta(1+O(B^{-1}))$.
Thus the chord Jacobian times $dv$ becomes $\Delta\,du$ on
enlarged positive and negative fast intervals covering the
supports since $u=v+O(B^{-1})$. As $u$ is the average speed,
$|u-V_0|+|X_0-x+tu|\le C_S B^{-1}$. Replacing the initial
arguments of $A_B$ by $(x-(t+D/B)u,u/B)$ costs $O_S(B^{-1})$
in amplitude.
Translation of $h(s,x-\Delta u)$ preserves its spatial norm.
Including velocity length, prefactor and $\Delta$ gives kernel
error $O_S(B^{2/3}\Delta)$ on spatial $L^2$. Its weighted time
operator costs $O_S(L^{-2})$ by integrating against
$\exp(-c_S L B^{1/3}\Delta)$.

For the free kernel fix a spatial carrier $m$ of $A_B$, input
$\ell\ne0$, output $k=\ell+m\ne0$. Put $d=D+Bt$, $r=D+Bs$,
$b=d-r$. The weighted absolute kernel against $dr$ is bounded by
\[
 C\langle m\rangle^{-4}\mu b
 e^{-L\sqrt\mu(\sqrt d-\sqrt r)}
 \langle \ell b+md\rangle^{-4}.
\]
The last argument is the Fourier frequency in $u/B$, and the
outer multiplier is bounded by one. For a row put $(a,n)=(d,\ell)$,
for a column $(a,n)=(r,k)$ using $\ell b+md=kb+mr$.
If $m=0$, integration costs $O(\mu)$. Otherwise suppress the
summable carrier factor. For $b\le a$ the exponential is bounded
by $e^{-cL\sqrt\mu b/\sqrt a}$. On $|nb+ma|\ge |m|a/2$
the integral costs $O(\mu)$. Else $b\asymp |m|a/|n|$ and
integration of the last weight costs $C/|n|$, giving
\[
 C\mu |m|a |n|^{-2}
 e^{-cL\sqrt{\mu a}|m|/|n|}\le C L^{-2}.
\]
For $b>a$ only a column is possible, and
$\mu b e^{-cL\sqrt{\mu b}}\le C L^{-2}$ suffices.
Schur's test and summation in $m$ give
$\|WKh\|_2\le\frac14\|Wh\|_2$ by choosing $L$ large, then $B$ large.

Let $g$ be the true solution, $e=g-f$, $h=E-V$. Bootstrap
$\|Wh\|_2\le 4B^{-20}W(S)$ and $\int\|h\|_\infty\le1$.
The second bound gives bounded displacement, hence
$\|h_x\|_\infty\le C B^{5/3}$ by the elliptic equation and
initial envelope. Spatial interpolation and the first bound give
$\int\|h\|_\infty\le C B^{5/9}B^{-40/3}$.
Transport $D_E e=-h\partial_v f$ to get
$\|\langle v\rangle^2 e\|_\infty\le C B^3\int\|h\|_\infty$
by bounded reference flow derivatives and the given profiles.
Now $D_V e=-h\partial_v f-\partial_v(he)$, so
$h=R+Kh$ plus the chord response with $e$ replacing $f$.
This last weighted norm is bounded by
$C_S\|\langle v\rangle^2e\|_\infty\|Wh\|_2$:
transport $he$ times the bounded chord Jacobian to the observation
in weighted $L^2$, integrate velocity by Cauchy--Schwarz, and
use $W(t)\le W(s)$. This improves both bootstrap bounds by
continuity. The continuity equation gives
$\|E_t\|_\infty\le C B^{8/3}$ by bounding the current and using
$\partial_{xx}(1-\partial_{xx})^{-1}=(1-\partial_{xx})^{-1}-1$.
Thus the integral bound on $h$ gives uniform smallness on the
full slab. For the actual exit use \eqref{eq:layer-exit-profile}
to fixed high accuracy, including the Schwartz error in $p_B$.

For \eqref{eq:layer-outgoing-window} take $V=0$.
The residual $\mathcal B f$ of free transport is smooth and flat
in the sense of Proposition \ref{prop:layer-postpulse-returns}:
this holds for the fast part by \eqref{eq:postpulse-gain} and
its jet assertion, and for the slow component by its uniform Schwartz
bounds and rapidly small moments in Lemma \ref{lem:layer-exit-flat}.
Indeed its time derivatives at zero use spatial derivatives of
precisely those moments. Taylor expansion therefore gives
$O_{c,M}(B^{-M})$ for every $M$ throughout the indicated window.
At its endpoint $s_B$, $W(s_B)^{-1}\le B^{L\sqrt c}$.
Run the bootstrap above only to $s_B$ with that endpoint in
place of $S$ in the smallness threshold, retaining all operator
constants for the original horizon. The result is rapidly small
unweighted $L^2$ error. The polynomial spatial and temporal
derivative bounds then give every inverse power in supremum
norm as well, since the interval length is polynomially bounded
below.
\end{proof}
\end{proposition}

\begin{lemma}[Forward suppression of the oscillatory outgoing population]
\label{lem:layer-forward-suppression}
Fix $n\ge3$, $\theta=(1-1/n)/2$, $1<s<1/(2\theta)$,
$\theta<\kappa<1/(2s)$, $S>0$, $H=\sqrt B$, $t_0=1/H$,
$N=\lfloor B^\kappa\rfloor$, $\mu=B^{-1/n}$.
Consider the normalized signed screened equation with field
$\mathcal B=-\partial_x(1-\partial_{xx})^{-1}\int dv$.
Let $A(x,w)$ be real of Gevrey order $s$ and size $O(\mu)$,
supported in a fixed compact velocity set off zero. Take
$f^I$ as in Lemma \ref{lem:layer-slow-polarization}, and suppose
\[
 \sup_{0\le t\le 2t_0}
 \left\|\int f^I(x-tv,v)\,dv\right\|_\infty\le C e^{-cN}.
\]
At $t_0$ start the true equation from
\[
 f^I(x-t_0v,v)+B A(x-t_0v,v/B)+e_0,\qquad
 \|\langle v\rangle^2 e_0\|_\infty\le C e^{-cN}
\]
with smooth Schwartz data. Then on $[t_0,S]$ the field differs
in $L^1_t L^\infty_x$ by $o(1)$ from the self-consistent field
from $f^I$ at zero. Constants can depend on all fixed bounds
and exponents. The sign of the shift in $A$ matters.
\begin{proof}
Use the reference $V$ in Lemma \ref{lem:layer-slow-polarization}
for the spatial mean $\bar A$ and $f^I$. We write exponentially
small for $C e^{-cN}$ allowing smaller positive $c$. First the
switch can be removed in \eqref{eq:polarization-residual}.
On $[0,2t_0]$ compare the two passive populations with free
transport in $L^1$ by transporting the difference along $V$.
The free velocity derivative costs $C(1+B\mu)$ in $L^1$.
The free field is exponentially small by hypothesis. Thus the
switched equation and Gronwall cost at most
$\exp(C(1+B\mu)/H)$, absorbed because $1/2-1/n<\kappa$.
This proves the assertion there and the switch is one later.
By the $O(\mu)$ mean field bound in that lemma, $V$ differs
uniformly by $o(1)$ from the true field of $f^I$ alone:
the same $L^1$ transport comparison uses the uniform velocity
derivative bound of the slow solution on the fixed interval,
by bounded mass, bounded displacement and the screened equation.

\emph{The nonzero carriers.}
We show their passive field is exponentially small for $t\ge t_0$.
Use $w=v/B$ and
$\mathcal D=\partial_t+Bw\partial_x+B^{-1}V\partial_w$.
The two incoming labels are $x-Btw+\alpha,w+\beta$, where
$\mathcal D\alpha=tV$, $\mathcal D\beta=-B^{-1}V$, both initially
zero. On a slightly enlarged compact gap containing the packet,
each correction equals a function of size $O(B^{-1})$ in the
first $\lfloor N/8\rfloor$ Gevrey $s$ derivatives in $w$ plus
an exponentially small error in supremum. We give the details
to avoid losses growing with carrier number.

For right side $P$ in either equation use
$\sum_{r=1}^{J}B^{-r}a_r$, $J=\lfloor N/8\rfloor$,
$a_0=a_{-1}=0$, and the recursion
\[
 a_r^\perp=w^{-1}\partial_x^{-1}
 (\mathbf1_{r=1}P-\partial_t a_{r-1}-V\partial_w a_{r-2}),
 \qquad \partial_t\langle a_r\rangle
       =-\langle V\partial_w a_{r-1}\rangle .
\]
The mean starts at zero, the primitive input has zero mean,
and all terms vanish before $t_0$. For $r+j+k\le N/2$,
\[
 \|\partial_t^j\partial_w^k a_r\|_\infty
 \le C^r L^{j+k} H^{j+r-1}((j+k+r)!)^s .
\]
Indeed choose $L$ larger than the reference and gap derivative
constants. In a product, derivatives on $V$ or $1/w$ sum
geometrically by the factorial ratio against the binomial
multiplicities. The time derivative in the perpendicular
recursion costs $L/C$ relative to the next bound, and the
velocity derivative in the integrated mean costs at most
$C_S L/C$ (for positive time order use the integrand with one
fewer time derivative). Taking $C$ large closes the induction.
Since $N^s/H=o(1)$ the residual is exponentially small and
the sum has the claimed derivative bounds by separating the
factorials with $\binom{r+k}k\le2^{r+k}$. Integrating along
characteristics proves the approximation on a smaller enlarged
gap, as $w$ moves by $O(1/B)$.

For $A^\perp=A-\bar A$ replace the corrections by these sums,
with exponentially small error even after velocity integration.
The resulting function
$A^\perp(z+\alpha(t,x,w),w+\beta(t,x,w))$ has zero $z$ mean
and uniform Gevrey $s$ bounds in $w$ through $J$ by the chain
rule ($l!\prod j_i!\le j!$ for $l$ positive parts of $j$).
It vanishes near the gap endpoints. Expand in $z$ and evaluate
at $z=x-Btw$. Integrating each nonzero mode $m$ by parts $J$
times costs at most $C^{J+1}(J!)^s/(|m|Bt)^J$.
Since $Bt\ge H$, summation absorbs even the density factor $B^2$.
Thus the passive field defect of the full reference distribution
$f=\mathcal T_V(f^I+B A)$, where the initial fast argument is
$(x,v/B)$, is exponentially small on $[t_0,S]$.

\emph{Nonlinear comparison.}
We record the changes of scale in Proposition
\ref{prop:layer-outgoing-stability}. Use
$W(t)=\exp[-L_1\sqrt\mu(\sqrt{Bt}-\sqrt{Bt_0})]$.
For the response to $-h\partial_v f$ transported by $V$ from
$t_0$, the slow part has bounded spatial $L^2$ time kernel so
costs $O((L_1 B^\theta)^{-1})$. For the fast part use the
chord formula \eqref{eq:layer-packet-chord-kernel} with source
times restricted to $[t_0,t]$. The backward flow for the initial
arguments still goes to zero. Writing $\Delta=t-r$ and
$u=(x-X_r)/\Delta$ on the lifted orbit, one has
\[
 |v-u|+|V_0-u|+|X_0-x+tu|\le C/B,\qquad
 -\partial_v X_r=\Delta(1+O(1/B)),
\]
where $V_0$ is initial velocity. Indeed integrate the spatial
primitive of $V$ along the fast orbit divided by speed. The
integrated time derivative is bounded by the time variation
estimate in Lemma \ref{lem:layer-slow-polarization}. For the
variation use the integral equation with integrand
$(s-r)V_x(s,X_s)\partial_v X_s$ on $[r,t]$. Its amplitude
outside $V_x$ vanishes at the endpoints, with supremum
$O(\Delta^2)$ and derivative $O(\Delta)$ by bounded $V_x$.
The same primitive integration gives the claimed relative error.
Thus the chord change of variables cancels the Jacobian and
replacement by the free packet costs $C B\mu\Delta$ on spatial
$L^2$, from velocity length $O(B)$, amplitude $B\mu$, and
the argument error. Its weighted cost is $O(L_1^{-2})$ since
$B^{2\theta}=B\mu$.

In fast variables $d=Bt$, $a=Br$, $b=d-a$, the remaining
absolute kernel against $da$ from $\ell$ to $k=\ell+m$ is
bounded by
\[
 C\langle m\rangle^{-4}\mu b
 e^{-L_1\sqrt\mu(\sqrt d-\sqrt a)}
 \langle \ell b+md\rangle^{-4}.
\]
This is exactly the Schur calculation of Proposition
\ref{prop:layer-outgoing-stability}: its row and column bounds
after summing carriers are $C(\mu+L_1^{-2})$, independently of
the relation between $\mu$ and $B$. Choose $L_1$ large then $B$
large to make the total response norm below $1/3$.

For $h=E-V$ and the distribution difference $e$, bootstrap
$\|Wh\|_2\le B^{-30}W(S)$ and $\int\|h\|_\infty\le1$.
Then $\|h_x\|_\infty\le C B^2$ by the translated velocity envelope.
Spatial interpolation gives $\int\|h\|_\infty\le C B^{-19}$.
True transport of $e$ with source $-h\partial_v f$ gives
$\|\langle v\rangle^2e\|_\infty\le C e^{-cN}+C B^3 B^{-19}$
by bounded flow derivatives of the reference. In the reference
transport formula the initial error and field defect cost
$C e^{-cN}$ and the nonlinear term $-\partial_v(he)$ costs
$C\|\langle v\rangle^2e\|_\infty\|Wh\|_2$ by the same chord
integration by parts and volume preservation as in that proposition.
This improves the bootstrap since $W(S)^{-1}\le e^{C B^\theta}$
and $\kappa>\theta$. Continuity on initial intervals concludes.
\end{proof}
\end{lemma}

\subsection{Focusing after free flight}
Theorem~\ref{thm:layer-two-lenses} shows how to separate two
second-harmonic impulses by free flight. For the cell we use the
more general single shear of Theorem~\ref{thm:layer-shear-release}
in the sampling construction of Lemma~\ref{lem:layer-separated-sampling}.

\begin{lemma}[Conditional focusing by a weak incoming screened packet]
\label{lem:layer-weak-kick}
Let $\mathbb T=\mathbb R/(2\pi\mathbb Z)$, with normalized spatial
measure, and consider the signed screened equation
\begin{equation}\label{eq:layer-weak-system}
 \partial_t f+w\partial_x f+E\partial_w f=0,\qquad
 E=-\partial_x(1-\partial_{xx})^{-1}\rho,\qquad
 \rho=\int_{\mathbb R}f\,dw .
\end{equation}
No positivity assumption is imposed. Fix a nonzero real even
$G\in C_c^\infty(\mathbb R)$, supported in $1<|w|<2$, of Gevrey
order $3/2$, meaning $\|G^{(n)}\|_\infty\le A B^n(n!)^{3/2}$
for some $A,B$ and every $n\ge0$. Define
\begin{equation}\label{eq:layer-weak-primitives}
 H(t)=\int e^{-itw}G(w)\,dw,\qquad
 F(t)=\int_{-\infty}^tH(s)\,ds,\qquad
 J(t)=\int_{-\infty}^tF(s)\,ds,\qquad S=\int_{\mathbb R}F^2\,dt.
\end{equation}
Suppose that for $0<\lambda\le\lambda_0$ there are real classical
solutions on $\mathbb R\times\mathbb T\times\mathbb R$, invariant
under $(x,w)\mapsto(-x,-w)$, with incoming free state
\begin{equation}\label{eq:layer-weak-incoming}
\begin{gathered}
 f_1(t,x,w)=e^{i(x-tw)}G(w)+\mathrm{c.c.},\\
 \|f_\lambda(t)-\lambda f_1(t)\|_Y\longrightarrow0
 \quad(t\to-\infty),\,
 \|u\|_Y=\int\sup_x|u(x,w)|\,dw .
\end{gathered}
\end{equation}
Assume, with constants independent of $\lambda$,
\begin{align}
 &\|\partial_w f_\lambda(t)\|_Y\le C\lambda\langle t\rangle^2,
 \qquad \lambda^{-1}\partial_w f_\lambda\longrightarrow
 \partial_w f_1\quad\hbox{locally uniformly in time in }Y,
 \label{eq:layer-weak-distribution-control}\\
 &E_\lambda=\lambda H(t)\sin x+\lambda^2E_2+R_\lambda,
 \qquad \int\langle t\rangle^4\|E_2(t)\|_{C^1_x}\,dt<\infty,
 \qquad \int\langle t\rangle^4\|R_\lambda(t)\|_{C^1_x}\,dt
 \le C\lambda^3 .\label{eq:layer-weak-field-control}
\end{align}
Here $E_2$ is continuous in time and independent of $\lambda$,
and $\langle t\rangle=(1+t^2)^{1/2}$.
These are conditional incoming existence and remainder hypotheses;
their validity is not asserted by this lemma.

Then the second field coefficient is explicitly
\begin{equation}\label{eq:layer-weak-quadratic-field}
 E_2(t,x)=\frac45\rho_2(t)\sin(2x),\qquad
 \rho_2(t)=-\int_{-\infty}^t(t-s)H(s)H(2t-s)\,ds,
 \qquad \int\rho_2(t)\,dt=\frac14 S>0 .
\end{equation}
The trajectory $(x,w)=(\pi,0)$ is stationary. Its incoming
position variation $q_\lambda$, defined by
\begin{equation}\label{eq:layer-weak-jacobi}
 q_\lambda''=\partial_xE_\lambda(t,\pi)q_\lambda,\qquad
 q_\lambda(-\infty)=1,\qquad q_\lambda'(-\infty)=0,
\end{equation}
has an outgoing affine asymptote $a_\lambda+b_\lambda t$, where
\begin{equation}\label{eq:layer-weak-outgoing-slope}
 a_\lambda=1+O(\lambda),\qquad
 b_\lambda=-\frac35\lambda^2 S+O(\lambda^3),\qquad
 q_\lambda(t)-a_\lambda-b_\lambda t\longrightarrow0
 \quad(t\to+\infty).
\end{equation}
All implicit constants may depend on $G$ and the constants in
\eqref{eq:layer-weak-distribution-control}--\eqref{eq:layer-weak-field-control}.
For sufficiently small positive $\lambda$, this variation crosses zero
transversely and is strictly negative at the finite time
\begin{equation}\label{eq:layer-weak-terminal-time}
 T_\lambda=\frac{10}{3S\lambda^2},\qquad q_\lambda(T_\lambda)<-\frac12.
\end{equation}
Thus the terminal time is fixed after choosing $\lambda$; no
terminal time uniform as $\lambda\to0$ is claimed.
\begin{proof}
The function $H$ is real, even and Schwartz. Since $G$ vanishes
near zero, Fourier inversion gives $\int t^nH(t)\,dt=0$ for every
$n\ge0$. Consequently $F$ and $J$ are Schwartz, and $S>0$:
otherwise $F=0$, hence $H=0$ and $G=0$.

Integrating \eqref{eq:layer-weak-system} along free characteristics,
using \eqref{eq:layer-weak-incoming}, gives the convergent identity
\begin{equation}\label{eq:layer-weak-duhamel}
 f_\lambda(t,x,w)=\lambda f_1(t,x,w)
 -\int_{-\infty}^t
 E_\lambda(s,x-(t-s)w)
 \partial_w f_\lambda(s,x-(t-s)w,w)\,ds.
\end{equation}
Indeed the product is integrable in $Y$ by
\eqref{eq:layer-weak-distribution-control} and
\eqref{eq:layer-weak-field-control}. Dividing its nonlinear term by
$\lambda^2$ and taking the limit gives, in $Y$ at each fixed time,
\begin{equation}\label{eq:layer-weak-second-distribution}
 f_2(t,x,w)=-\int_{-\infty}^t
 H(s)\sin(x-(t-s)w)
 \partial_w f_1(s,x-(t-s)w,w)\,ds.
\end{equation}
For completeness, replace $E_\lambda/\lambda$ by $H\sin x$ in
the integrand using weighted $L^1_tC^1_x$ convergence and the
uniform $C\langle s\rangle^2$ bound on
$\partial_w f_\lambda/\lambda$. For the remaining limit use local
convergence from \eqref{eq:layer-weak-distribution-control} and
the integrable majorant $C|H(s)|\langle s\rangle^2$.
The same convergence passes to the density and its screened field.
Thus the field of $f_2$ is the pointwise-in-time limit of
$(E_\lambda-\lambda H\sin x)/\lambda^2$. By
\eqref{eq:layer-weak-field-control} this quotient converges to
$E_2$ in weighted $L^1_t C^1_x$. Along a subsequence the limits
agree almost everywhere, hence everywhere by continuity of $E_2$
and of the field in \eqref{eq:layer-weak-second-distribution}
(by dominated convergence on compact time intervals).

Use spatial Fourier coefficients with phase $e^{ikx}$.
The only nonzero spatial modes in \eqref{eq:layer-weak-second-distribution}
are $0,2,-2$, and the positive second coefficient is
\[
 (f_2)_2(t,w)=\frac i2\int_{-\infty}^t
 H(s)e^{-i(2t-s)w}\bigl(G'(w)-isG(w)\bigr)\,ds.
\]
Integration by parts in $w$ gives
$\int e^{-iaw}G'(w)\,dw=iaH(a)$, and hence
\[
 \int(f_2)_2(t,w)\,dw
 =\frac i2\int_{-\infty}^tH(s)
 \bigl(i(2t-s)-is\bigr)H(2t-s)\,ds=\rho_2(t).
\]
The negative second density coefficient is its conjugate and
$\rho_2$ is real. The zero mode produces no field.
The multiplier $-ik/(1+k^2)$ therefore gives exactly the field
in \eqref{eq:layer-weak-quadratic-field}.

All following integrals are absolutely convergent. With $a=s$,
$b=2t-s$, the region $s<t$ becomes $a<b$ and $dt\,ds=da\,db/2$.
Thus
\[
 \int\rho_2=-\frac14\int_{a<b}(b-a)H(a)H(b)\,da\,db
 =-\frac14\int H(b)J(b)\,db
 =\frac14\int F(b)^2\,db.
\]
The last equality follows from $J'=F$, $F'=H$ and vanishing
boundary terms. This proves \eqref{eq:layer-weak-quadratic-field}.

Reflection invariance makes the density even and the field odd
in $x$, so periodicity gives $E_\lambda(t,\pi)=0$. Set
\[
 A_\lambda(t)=\partial_xE_\lambda(t,\pi)
 =-\lambda H(t)+\frac85\lambda^2\rho_2(t)+r_\lambda(t),
 \qquad\int\langle t\rangle^4|r_\lambda(t)|\,dt\le C\lambda^3.
\]
The explicit integral for $\rho_2$ is Schwartz: on $s\le t$,
at least one of $|s|,|2t-s|$ is at least $|t|$, and Schwartz
decay bounds every differentiated integral with any polynomial
time weight. In particular
$\int\langle t\rangle^4|A_\lambda(t)|\,dt\le C\lambda$.

Consider the Volterra operator
\[
 (\mathcal T_Au)(t)=\int_{-\infty}^t(t-s)A(s)u(s)\,ds
 \quad\hbox{on }\quad
 \|u\|_X=\sup_t\frac{|u(t)|}{\langle t\rangle}.
\]
The inequality $|t-s|\le2\langle t\rangle\langle s\rangle$
gives $\|\mathcal T_A\|_{X\to X}\le
2\int\langle s\rangle^2|A(s)|\,ds$. For small $\lambda$,
the convergent Neumann series gives the unique incoming solution
$q_\lambda=1+\mathcal T_{A_\lambda}q_\lambda$ and
\begin{equation}\label{eq:layer-weak-first-variation}
 q_\lambda=1+\lambda q_1+O_X(\lambda^2),\qquad
 q_1(t)=-\int_{-\infty}^t(t-s)H(s)\,ds=-J(t).
\end{equation}
The integral formula also gives the incoming derivative and position
limits in \eqref{eq:layer-weak-jacobi}.

Since $q_\lambda=O(\langle t\rangle)$, define convergent integrals
\[
 b_\lambda=\int A_\lambda q_\lambda\,dt,\qquad
 a_\lambda=1-\int tA_\lambda q_\lambda\,dt.
\]
Using \eqref{eq:layer-weak-first-variation}, the weighted remainder
bound, and $\int H=0$ gives
\[
 b_\lambda=\lambda^2\left(\int HJ\,dt+
 \frac85\int\rho_2\,dt\right)+O(\lambda^3)
 =\lambda^2\left(-1+\frac25\right)S+O(\lambda^3).
\]
Also $a_\lambda=1+O(\lambda)$. Subtraction of the affine part
in the Volterra formula gives, for $t\ge1$,
\[
 |q_\lambda(t)-a_\lambda-b_\lambda t|
 \le\int_t^\infty(s-t)|A_\lambda(s)q_\lambda(s)|\,ds
 \le C\lambda t^{-2}.
\]
This proves \eqref{eq:layer-weak-outgoing-slope}. At the time
\eqref{eq:layer-weak-terminal-time}, its affine part is
$1-2+O(\lambda)$ and the displayed tail is $O(\lambda^5)$.
Therefore \eqref{eq:layer-weak-terminal-time} holds for small
$\lambda$. The incoming limit is positive, so there is a zero
before $T_\lambda$. Every zero is transverse, because simultaneous
vanishing of $q_\lambda,q_\lambda'$ would contradict uniqueness
for the scalar linear equation and its incoming limit.
\end{proof}
\end{lemma}

\begin{theorem}[Two internal second-harmonic kicks separated by free flight]
\label{thm:layer-two-lenses}
On the normalized circle consider $f_t+vf_x+Uf_v=0$,
$U=\mathcal B f=-\partial_x(1-\partial_{xx})^{-1}\int f\,dv$.
Write $D_s(x,v)=(x+sv,v)$ and $S_F(x,v)=(x,v+F(x))$.
For any fixed $s,h>0$ and any two real second harmonics
$F,J$ (arbitrary amplitudes and phases), there are initial data
$2\operatorname{Re}(e^{ix}P(v))$, $\widehat P$ smooth compactly
supported in $(0,\infty)$ with negative Fourier sign, for which
the characteristic maps at times tending to $s+h$ converge locally
uniformly to
\begin{equation}\label{eq:two-lens-map}
 S_J D_h S_F D_s .
\end{equation}
At each fixed $s<t<s+h$ the maps converge to $D_{t-s}S_F D_s$.
The same approximation holds for smooth positive Cauchy-background
solutions in the layer coordinates of Theorem \ref{thm:echo-incoming-layer}
for integer $\sigma\ge5$, taking $\varepsilon\to0$ first per design.

In particular a fourth harmonic shear of any amplitude and phase
is attainable as $s,h\to0$. For order-one displacement with
$F=h^{-1}a\sin(2x)$, $0<|a|<1/2$, no second harmonic $J=J_h$
keeps the terminal velocities of the ideal map uniformly bounded
even on the zero-velocity circle as $h\to0$. These conclusions
do not assert arbitrary iteration or control after the second kick.
\begin{proof}
Fix nonzero real even Gevrey $3/2$ $G$ supported in $1<|w|<2$.
Center a packet at $t_0>0$ with fast variables
$\tau=B(t-t_0),w=v/B$, dividing distribution by $B$ and
field by $B^2$. Use the addition in Proposition
\ref{prop:layer-packet-gluing} with profile $\lambda G$ translated
in space by $\theta$, where $\lambda=b B^{-1/2}$ for fixed $b>0$.
The cutoff can be Gevrey $3/2$ as there. Translations are allowed
by translating the old solution too and translating back.
In fast units the uncut free packet is
$\lambda P_1=2\lambda\operatorname{Re}(e^{i(x-\theta-\tau w)}G(w))$.

\emph{Arrival on a fixed old solution.}
For any fixed old solution satisfying that proposition, at $\tau=-d$
with $d$ sufficiently large and $d<Bt_0$ the new distribution
differs from the old one plus the uncut packet passively transported
by the old field by at most $Ce^{-d^{3/5}/2}$ in supremum norm
weighted by $\langle w\rangle^4$. The new and old trajectories
differ by that order in fast coordinates as well (decreasing the
exponential constant if necessary). We use only the precursor
estimates in the proof of Proposition \ref{prop:layer-packet-gluing},
through its weighted bootstrap and trajectory comparison.
They are uniform for $0\le\lambda\le1$: the passive bounds,
cutoff error and linear packet norm all acquire the factor
$\lambda$, and the remaining mass, tail and old-flow bounds
use only upper bounds. In particular they apply at growing $d$.
Lemma \ref{lem:layer-packet-transport} gives passive error
$O(\lambda/B)$ against $\lambda P_1$ in fast $L^1$ by bounded
fast support. For zero old data this error is zero.

Take first $d=(\log B)^3$. On $[-d,d]$ compare to the full pulse
$p$ of Lemma \ref{lem:layer-packet-scattering} with the same translation.
The initial $L^1$ discrepancy is $O(\lambda/B+B^{-2})$ by the
past estimate and old mass scaling. Transport the difference by
the new field. Since $\|\partial_w p\|_1\le C\lambda(1+d)$
and the screened kernel is bounded, Gronwall costs
$\exp(C\lambda(1+d)^2)$, so the same error bounds the field.
Thus the velocity error even multiplied by $B$ tends to zero:
integrate over $2d$ and absorb $O(\lambda d^2)$ in the position
comparison using the reference field derivative. The incident
speed is $O(B^{-1})$ on compact old labels. Replacing that speed
by zero in the impulse costs $O(\lambda d^2/B)$ by the same
comparison. Position changes by $o(1)$.

For the rest launch the outgoing velocity through quadratic order is
\[
 -\tfrac3{10}\lambda^2 S\sin(2(x-\theta)),\qquad
 S=\int_{\mathbb R}\left(\int_{-\infty}^t\widehat G(r)\,dr\right)^2dt>0 .
\]
Indeed Lemma \ref{lem:layer-weak-kick} gives the integrated second
field $(S/5)\sin(2(x-\theta))$, and the first displacement times
the first field derivative integrates to $-(S/2)\sin(2(x-\theta))$
by parts. The linear integral vanishes by the gap. Truncation at
$\pm d$ costs every inverse power by Gevrey decay, and Taylor's
formula in the twice integrated trajectory equation costs
$O(\lambda^3(1+d)^5)$ in velocity by the field expansion of
Lemma \ref{lem:layer-packet-scattering} and absorption of
$O(\lambda d^2)$. Thus in original velocity this gives an arbitrary
second harmonic by choice of $b,\theta$ (omit a zero kick).
This proves terminal insertion, with the old flow up to $t_0$
by continuity. It remains to justify flight after the first pulse.

\emph{Exponential accuracy across the first pulse.}
Now the old solution is zero. Set $D=B^{9/20}$. At $-D$ the
weighted supremum discrepancy from $p$ is $O(e^{-c B^{27/100}})$
by the precursor and past bounds. On $[-D,D]$ a crude comparison
using the derivative of the distribution would be too expensive.
Instead let $M$ be the supremum of the lifted position differences
of the two flows from identical labels at $-D$. The force difference
at each time is at most
\[
 C e^{-cB^{27/100}}+C\lambda M .
\]
Indeed push the initial discrepancy by the new flow, using its
absolute mass. For the common reference part the periodic screened
kernel is bounded and Lipschitz away from its single jump with
bounded one-sided derivatives (differentiate the periodic Green
function). The jump costs the reference absolute mass within
distance $M$ of the observation point, at most $C\lambda M$
by bounded velocity support and $\|p\|_\infty\le C\lambda$.
The smooth parts cost the same by total mass. The reference force
also has Lipschitz constant $C\lambda$. Consequently the twice
integrated comparison, or Gronwall on $\sqrt\lambda M$ plus the
supremum velocity discrepancy, costs at most a polynomial times
$\exp(C D\sqrt\lambda)=\exp(C B^{1/5})$.
At $D$ the weighted distribution discrepancy still costs
$O(e^{-c' B^{27/100}})$: the transported initial error has bounded
velocity shifts by the mass bound $O(\lambda)$ over length $2D$,
and compare $p(D)$ at the two endpoints with its polynomial
derivative bound on enlarged compact support. In particular the
orbit calculation on the logarithmic window extends to $D$, with
negligible extra impulse by the decay of the reference field.

\emph{Flight on a fixed slow interval.}
From $D$ use as reference $f^0$ the free transport of $p(D)$.
Its field is $O(e^{-c B^{27/100}})$ through $\tau\le C_0 B$
for each fixed $C_0$, by free Duhamel on $p$ with
$\|\partial_w p\|_1\le C\lambda(1+\tau)$ and force decay
$C\lambda e^{-c\tau^{5/8}}$. Write
$f^0=A(x-\tau w,w)$. The gliding profile $A$ on fixed compact
support has each fixed smooth norm $O(\lambda)$ as proved in
Lemma \ref{lem:layer-packet-scattering} (also directly integrate
the gliding transport equation with the decaying field derivatives).

Here are details of the inverse cost, adapting Proposition
\ref{prop:layer-outgoing-stability}. Weight by
$W(\tau)=\exp[-L\sqrt\lambda(\sqrt\tau-\sqrt D)]$.
For the response to $-u\partial_w f^0$ under free transport,
the weighted absolute kernel from spatial mode $\ell\ne0$ at $r$
to $k\ne0$ at $\tau$, $m=k-\ell$, $z=\tau-r$, is bounded by
\[
 C\langle m\rangle^{-4}\lambda z
 e^{-L\sqrt\lambda(\sqrt\tau-\sqrt r)}
 \langle k\tau-\ell r\rangle^{-4}
\]
by velocity integration by parts and the bounded outer multiplier.
For fixed $m$ use $(a,n)=(\tau,\ell)$ in a row and $(r,k)$
in a column, so the last argument is $nz+ma$.
For $m=0$ integration costs $O(\lambda)$. For $z\le a$ and
$m\ne0$ the exponential is bounded by
$e^{-cL\sqrt\lambda z/\sqrt a}$. Where $|nz+ma|\ge |m|a/2$
integration costs $O(\lambda)$; otherwise $z\asymp |m|a/|n|$
and integration costs at most
$C\lambda |m|a |n|^{-2} e^{-cL\sqrt{\lambda a}|m|/|n|}\le C/L^2$.
For $z>a$ use $\lambda z e^{-cL\sqrt{\lambda z}}\le C/L^2$
and integrate the last bracket. Schur's test and summation give
norm at most $1/4$ for fixed large $L$ then large $B$.

Let $e$ be the true distribution minus $f^0$, $u$ the true field.
Bootstrap $\|\langle w\rangle^4 e\|_\infty\le B^{-5}$.
In free Duhamel the remaining nonlinear source $-\partial_w(ue)$
has weighted field norm at most $CB^2 B^{-5}\|Wu\|_2$:
integration by parts gives the factor $\tau-r$, and spatial
translation at fixed velocity preserves $L^2_x$. The free initial
error and reference field therefore give
$\|Wu\|_2\le C e^{-c' B^{27/100}}$ on every initial subinterval.
Removing the weight costs $\exp(O(B^{1/4}))$. Since $u_x$ is
bounded by the density bound under the bootstrap, spatial
interpolation and time H\"older give exponentially small integrated
supremum force. Transporting $e$ by the true flow with source
$-u\partial_w f^0$ now strictly improves the bootstrap by polynomial
derivative bounds and bounded velocity shifts. This proves free
flight to the stated accuracy even after multiplying velocities by
$B$. Before arrival use the precursor bound through $-D$.

Center this first pulse at $s$. For each fixed first design,
Lemma \ref{lem:layer-time-gevrey} applies to its cutoff data
(the transform of $G$ is entire). Insert the second packet at
$s+h$ by the terminal argument, taking its scale to infinity
first. The precursor bound gives convergence to the old flow
uniformly on compact earlier intervals. Diagonal selection on
compact labels and earlier intervals gives \eqref{eq:two-lens-map}.
The physical assertion follows from Theorem \ref{thm:echo-incoming-layer}.

Finally set $F=h^{-1/2}f$, $J=-F$ for a fixed second harmonic $f$.
Taylor expansion gives limiting shear $-f'f$ as $s,h\to0$,
which realizes every fourth harmonic. For the stronger scaling
in the statement, bounded terminal speeds would require
$hJ_h(y)\to-a\sin(2x)$ uniformly for $y=x+a\sin(2x)$.
This is a diffeomorphism and the second harmonic space is closed.
The required function is odd, hence a multiple of $\sin(2y)$,
but its derivatives at $0,\pi/2$ are $-2a/(1+2a),2a/(1-2a)$,
which are not negatives of one another.
\end{proof}
\end{theorem}

\begin{theorem}[One incoming pulse realizes a shear followed by autonomous evolution]
\label{thm:layer-shear-release}
Let $n\ge3$ be fixed, $1<s<\min(6/5,n/(n-1))$,
$F$ a real mean-zero trigonometric polynomial of degree at most $n$,
and $\widehat P$ Gevrey $s$ compactly supported in $(0,\infty)$
(negative Fourier sign). In the normalized signed screened equation
$g_t+vg_x+Eg_v=0$, $E=-\partial_x(1-\partial_{xx})^{-1}\int g\,dv$,
let $U$ be the field from
\[
 f_*(x,v)=2\operatorname{Re}(e^{ix}P(v-F(x))).
\]
For any fixed $S>0$ there are Schwartz first-harmonic data
$2\operatorname{Re}(e^{ix}P_B(v))$ with Fourier support of $P_B$
in $(0,\infty)$ such that the true fields $E_B$ satisfy
\begin{equation}\label{eq:shear-release}
 \int_0^S\|E_B(2/\sqrt B+t)-U(t)\|_\infty\,dt\longrightarrow0 .
\end{equation}
The characteristic maps at $2/\sqrt B$ converge on compact labels
to $(x,v+F(x))$. Only times after the completed pulse are used
in the field limit.
\begin{proof}
Put $H=\sqrt B$, $\theta=(1-1/n)/2$ and choose
$\theta<\kappa<1/(2s)$, $N=\lfloor B^\kappa\rfloor$.
Use slow time $t$ centered at the pulse, with initial time
$-1/H$ and fast variables $\tau=Bt,w=v/B$. Thus the initial
fast time is $-H$. Divide the distribution by $B$ and field
by $B^2$. Denote the gliding maps from minus infinity in Lemma
\ref{lem:layer-complete-impulse} by $(X_\tau,W_\tau)$, and
their limits at plus infinity by $(X,W)$. The fast incoming
positive coefficient at $-H$ is
$\lambda e^{iHw}G_B(w)$, where $\lambda=C_F B^{-1/n}$.
Cut its velocity transform by a smooth cutoff zero below $H/4$
and one above $H/2$, using a fixed scaled transition.
The discarded part in any fixed Schwartz seminorm is
$O(e^{-c H^{1/s}})$ by the uniform Gevrey bounds with the same
bounds on fixed polynomial multiples. Add in original variables
the slow first harmonic with coefficient $e^{iv/H}P(v)$.
Both are one-sided. The latter is the free value at $-1/H$
of $P_0(x,v)=2\operatorname{Re}(e^{ix}P(v))$ at zero.

\emph{Passive slow population.}
Use for comparison the exact isolated fast pulse and the passive
transport in its field of the incoming gliding density
\[
 P_0(y,u)\,\zeta(u/H)
\]
in original units, where $(y,u)$ are incoming intercept and
original velocity and $\zeta$ is a fixed Gevrey $s$ cutoff
one through $|u/H|\le1$, zero beyond two. In fast units its
position and original velocity at $\tau$ are
\[
 x=X_\tau(y,u/B)+\tau W_\tau(y,u/B),\qquad
 v=B W_\tau(y,u/B).
\]
At $-H$ the total initial discrepancy is
$O(e^{-cH^{1/s}})$ in fast weighted supremum with weight
$\langle w\rangle^4$, by the past estimates, polynomial rescaling
and the decay of $P$. Indeed
$|P^{(j)}(u)|\le C^{j+1}e^{-c|u|^{1/s}}$ by Fourier inversion:
in differentiating $\xi^j$ on the compact frequency support
one may use a fixed complex neighborhood and Cauchy estimates
with prefactor $C^{j+1}$. All moments of $P$ vanish.

We claim that the passive density integral is exponentially
small, meaning at most $C e^{-cN}$, throughout $[-H,H]$.
This also holds for the free continuation of the final gliding
map $(X,W)$ at $0\le\tau\le2H$. To see it write $a=u/H$,
$|a|\le2$. In both cases the position formula is
\[
 x=y+(\tau/H)a+O(\lambda+H/B)
\]
in Gevrey $s$ in $(y,a)$ on this fixed strip. For past times
use decay to identity; for future times use decay to the final
map and $W(y,0)=O(B^{-1})$ in Gevrey norm, writing
$W(y,a/H)=W(y,0)+a/H+O(\lambda/H)$ by the integral Taylor
formula. The position map at each $a$ is consequently invertible
with uniform Gevrey inverse and reciprocal Jacobian by the
chain rule majorant in Lemma \ref{lem:layer-complete-impulse}.
After changing position for fixed $u$, each density integral
is an integral of $P(u)$ or its conjugate against a uniformly
Gevrey $s$ multiplier of $u/H$, including the cutoff and
Jacobian. Extend the multiplier by zero using the same argument
on a slightly larger strip. Fourier inversion in $u$ samples the transform of this multiplier
at $H\xi$ for $\xi$ in the fixed frequency support of $P$ or
its conjugate. The gap and Gevrey decay give
$O(H e^{-c H^{1/s}})$, proving the claim.

Let $f^I$ be the passive density in the outgoing intercept and
original velocity coordinates, obtained by pushing the displayed
cutoff density by $(X(y,u/B),B W(y,u/B))$.
It is supported in $|v|\le C H$ and tends in $L^1$ to $f_*$
by \eqref{eq:complete-cold}, local convergence of inverse maps
and the uniform tail bound below. We verify uniform Gevrey $s$
control with weight $\langle v\rangle^6$. At the inverse map
$(Y(x,v/B), B Z(x,v/B))$ one has $Z(x,0)=O(B^{-1})$
in Gevrey norm: solve $W(y,w)=0$ first for $w$ by factoring
$W(y,w)=W(y,0)+w(1+O(\lambda))$, then substitute the inverse
position. Thus $u=B Z(x,v/B)$ differs from $v$ by
$O(1+\lambda |v|)$ and its positive derivatives of order $j$
are bounded by $C^{j+1}j!^s\langle v\rangle$.
In the composition with $P$, an outer derivative of order $l$
therefore costs at most
$C^{l+1}\langle v\rangle^l e^{-c|v|^{1/s}}$, absorbing the
linear factors of all inner derivatives. With the weight this
is bounded by $C_1^{l+1}l!^s$. The ordinary Gevrey composition
bound applies, and the cutoff composed with $u/H$ has uniform
bounds on the support. This verifies the slow hypotheses of
Lemma \ref{lem:layer-forward-suppression}, including the free
density estimate by the final-map version above.

\emph{Comparison through the pulse.}
The combined reference solves transport by the isolated pulse,
with field defect exponentially small by the passive density
estimate. Its absolute spatial density in fast units is
$O(\lambda+B^{-2})$ by the gap profile bounds and the same
position Jacobian for the absolute value of the slow component.
Use the force comparison of Theorem \ref{thm:layer-two-lenses}:
transport the initial discrepancy by the true flow at cost its
absolute mass, and compare the common reference mass on paired
characteristics. The jump of the screened kernel costs the
reference absolute density times twice the maximum position
discrepancy, and the smooth part costs the absolute mass times
that discrepancy. The reference field derivative is $O(\lambda)$.
Thus if $d_x,d_w$ denote the maximum position and fast velocity
differences, their upper derivatives satisfy
\[
 d_x'\le d_w,\qquad d_w'\le C\lambda d_x+C e^{-cN}.
\]
Gronwall on $\sqrt\lambda d_x+d_w$ costs
$\exp(C H\sqrt\lambda)=\exp(O(B^\theta))$, absorbed by the
choice of $\kappa$. The reference distribution at exit has
polynomially bounded derivatives with fast weight
$\langle w\rangle^4$ by the gliding bounds, the cutoff, and
the polynomial changes of variables. Its orbits have bounded
fast velocity shifts by the integrated isolated field, hence
so do the true orbits. Comparing values on the paired endpoints
therefore gives exponentially small weighted supremum error.
Replacing the reference exit by its outgoing free asymptote
costs the same by the future decay in the scattering lemma.
For bounded original incident velocities the incoming intercept
is $x+O(1/H)$ and \eqref{eq:complete-cold} with
$\partial_w W=1+O(\lambda)$ gives the asserted exit map.

\emph{After exit.}
In original variables at $t_0=1/H$ we now have exactly the
form in Lemma \ref{lem:layer-forward-suppression}, with $A$
the outgoing gliding profile of the isolated fast pulse.
Polynomial rescalings preserve exponential accuracy after
decreasing the constant. That lemma on $[t_0,S+1]$ gives
integrated convergence to the evolution from $f^I$. This latter
field converges uniformly to $U$ on the fixed slab by $L^1$
convergence of the data: transport the difference by its own
field using the velocity derivative of the fixed smooth solution
from $f_*$ and the bounded kernel. Finally the shift $t_0$ in
the comparison with $U$ costs $o(1)$ by continuity.
\end{proof}
\end{theorem}

\subsection{Sampling a cell and recovering the electric field}
\begin{lemma}[Raw Fourier error from separated velocity copies]
\label{lem:layer-separated-sampling}
On the normalized circle let $h(x,v)$ be real Schwartz, and $U$
its field for $f_t+vf_x+Ef_v=0$, $E=K\int f\,dv$,
$K=-\partial_x(1-\partial_{xx})^{-1}$. Write
$H(x,\xi)=\int h(x,v)e^{-iv\xi}dv$.
Fix $T,M>0$, $e>0$, and finitely many pairs $(k,I)$ of positive
integer and nondegenerate subinterval of $[0,T]$. There are Schwartz
$G$ with velocity transform supported in $(0,\infty)$ and $d>0$
such that the field $V$ of the same system from
$2\Re(e^{ix}G(v))$, observed starting at $d$, satisfies
\begin{equation}\label{eq:separated-raw}
 \|V_k-U_k\|_{L^2(I)}
 \le e+\frac{k}{1+k^2}
 \left(\int_I\int |H(x,kt)|^2\,\frac{dx}{2\pi}\,dt\right)^{1/2}.
\end{equation}
All paths launched at observation start with $|v|\le M$ differ
from the corresponding target paths by less than $e$ through $T$.
One may also impose on each such $I$ the full $L^2(I\times\mathbb T)$
error bound $e$ plus the square root of twice the sum over $k\ge1$
of the squares of the trace terms in \eqref{eq:separated-raw}.
No uniform bound on $G$ is imposed.
\begin{proof}
Let $b=(1-\chi(\xi/\delta))\chi(\delta\xi)$ for a fixed even
smooth cutoff between zero and one, one through one and zero
beyond two. Put $\widehat p(x,\xi)=\mathbf1_{\xi>0} b(\xi)H(x,\xi)$.
First the solution from $2\Re p$ approximates the target in
$L^2_t L^\infty_x$ field and uniformly on paths as $\delta\to0$.
The initial difference is a Schwartz-small high frequency
tail and minus $b_0=\chi(D_v/\delta)h$ with
$|b_0|\le C_m\delta\langle\delta v\rangle^{-m}$ by Fourier scaling.
Under the fixed target flow the latter has field $o(1)$ in
$L^1_t L^\infty_x$. Indeed under free flow it vanishes for $t>2\delta$
by the Fourier trace. Under the target flow labels with
$|v|\le\delta^{-1/2}$ cost $O(\sqrt\delta)$ in mass. Faster paths
differ from free by $O_T(\sqrt\delta)$ by integrating a periodic
spatial primitive of $U$ along the path divided by velocity
(the primitive and its time derivative are bounded).
The force kernel is bounded with bounded derivative off a single
jump. The free absolute spatial density is bounded by integrating
the envelope, so crossing the jump also costs $O_T(\sqrt\delta)$.

The same jump comparison controls the actual flow.
The target transport of the absolute initial approximant has
uniformly bounded spatial density by bounded velocity displacement
and the envelopes above. For maximal trajectory difference $D_0$
over all labels, field error is at most $C_T D_0$ plus the passive
error just estimated. Gronwall against the Lipschitz target field
proves path convergence and integrated field convergence, hence
also squared norm convergence by uniform mass bounds.
Classical solutions continue by bounded force, transported
Schwartz envelopes and differentiated characteristics.

Fix $\delta$ and divide the circle into $J$ equal intervals with
centers $x_j$. Choose smooth $0\le a_j\le1$ supported inside the
respective intervals, equal to one except on strips of total
length $\le J^{-4}$. Take $c_j=D(2^j-J^{-1}\sum_l2^l)$ and
\[
 P(v)=\sum_l e^{-ix_l}p(x_l,v-c_l).
\]
Use a mean-zero smooth shear $F$ equal to $-c_j$ on the supports
of $a_j$, by mollifying the step function at sufficiently small
scale. Split $2\Re(e^{ix}P(v-F(x)))$ into beams
\[
 f_{jl}(x,v-c_l+c_j),\qquad
 f_{jl}(x,v)=2a_j(x)\Re(e^{i(x-x_l)}p(x_l,v)),
\]
and a remainder of absolute mass $O_\delta(J^{-3})$ by integration
over the strips. Combine the diagonal beams. Their sum converges
in $L^1$ to $2\Re p$ as $J\to\infty$. Every other beam has mass
in absolute value at most $C_\delta/J$ and distinct nonzero drift
$z=c_l-c_j$ by the powers of two.

Transport every piece under the combined field. For fixed $J,\delta$
the force is bounded independently of $D$ by total absolute mass.
Along a trajectory of drift $z$ and bounded initial relative speed,
any other drift $z'$ contributes $o_D(1)$ impulse uniformly on
prefixes. Indeed truncate its initial relative velocities at a
large fixed bound, costing arbitrarily little mass. For each pair
the position difference has derivative $z-z'+O_{J,\delta,T}(1)$
(with constant also depending on truncations) and bounded second
derivative. Integrate the bounded periodic primitive of the
mean-zero force kernel divided by that derivative, then integrate
over the source labels. This is valid across jumps by absolute
continuity and strict monotonicity. Removing the truncation proves
the claim.

Consequently the diagonal field and bounded launches converge to
those for $2\Re p$ as first $D$ then $J$ tend to infinity.
Indeed compare trajectories on any fixed initial velocity compact
containing the launches. For the diagonal force replace initial
weights by $2\Re p$ at $o_J(1)$ cost, discard the tail outside
the compact at its absolute mass cost and use the jump comparison
against the smooth reference density. Gronwall costs depend on
the fixed reference only, so the compact can finally increase.
The strip remainder costs $O_\delta(TJ^{-3})$ in impulse.

For each off-diagonal beam remove the phase $e^{-ikzt}$ from
its density coefficient. The resulting amplitudes are uniformly
bounded and equicontinuous in $D$ for fixed $J,\delta,k,T$ by
the initial absolute first relative moment and force bound.
Each differs from its free amplitude by at most
$C_{\delta,k,T}J^{-2}+o_D(1)$ uniformly: the self impulse is
$O_{\delta,T}(1/J)$, the strips cost $O_{\delta,T}(J^{-3})$,
and all other beams average as above. Integrate the resulting
position error times $k$ against the beam mass, truncating and
then restoring relative velocity tails. The free amplitude for
$t\ge0$ is exactly
\[
 e^{-ix_l} b(kt)H(x_l,kt)
 \int a_j(x)e^{-i(k-1)x}\,\frac{dx}{2\pi}.
\]
The conjugate term vanishes by frequency support. Distinct phases
give vanishing integrated cross terms on $I$ as $D\to\infty$,
by equicontinuity and subdivision. In the square sum the nonlinear
errors therefore cost $O_{\delta,k,T}(1/J)$ in norm. Since each
spatial integral is bounded by $1/J$, the sum of squares of free
amplitudes is at most $J^{-1}\sum_l|H(x_l,kt)|^2$. Riemann sums,
the field multiplier and the preceding diagonal comparison give
\eqref{eq:separated-raw} with room in $e$. For the full field
first sum after taking $D\to\infty$ at fixed $J$ (the total mass
bound times $1/k$ dominates in square sum for fixed $J$).
More explicitly, apply the cross term argument to any truncation,
then let it increase. The resulting sum of individual beam squares
above mode $K_0$ costs at most $C_{\delta,T}/K_0$ uniformly in
$J$, by the $C_\delta/J$ mass bound for each of fewer than $J^2$
beams. Thus the fixed-mode estimates pass to the full norm by
taking $K_0$ large after fixing $\delta$, before choosing $J,D$.
The diagonal and strip errors are already controlled in uniform
spatial norm. Reality accounts for the factor two.

Finally approximate $F$ by a mean-zero trigonometric polynomial of
degree at most $n\ge3$, then $\widehat P$ by compact Gevrey
functions of order $1<s<\min(6/5,n/(n-1))$ inside the positive
half-line by mollification. The data converge in $L^1$, hence
fields uniformly by transporting the difference and using the
fixed smooth solution's integrable velocity derivative.
Apply Theorem \ref{thm:layer-shear-release} with $d=2/\sqrt B$.
Its integrated field convergence gives path convergence by
Gronwall. For the raw coefficients use also the estimate in the
proof of Lemma \ref{lem:layer-forward-suppression} on the extended
interval through $T+1$: the decreasing weight there gives
$\|E-V_{\rm slow}\|_{L^2_{t,x}}\le B^{-30}$ on the postpulse
slab. The reference of Lemma \ref{lem:layer-slow-polarization}
is uniformly bounded, so its integrated convergence to the fixed
sheared field after translation also implies $L^2_{t,x}$
convergence. This proves the simultaneous claims.
\end{proof}
\end{lemma}

Small trajectory impulses from the extra moving copies alone
would not control this Fourier coefficient.
Lemma~\ref{lem:layer-separated-sampling} bounds the squared field
error using the free traces at $(k,kt)$. The velocity sections
of the initial ellipse have an integrable arcsine density.
Their transforms tend to zero by Riemann--Lebesgue, also in
$L^2_x$ by the uniform section mass bound. The hot term is
$-R^2e^{-R^2\xi^2/2}$, uniformly small at large $|\xi|$ for $R\ge1$.
Since $\sum_{k\ge1} k^2/(1+k^2)^2<\infty$, one can wait an
integer number of periods to make the total trace error small
and perform the sampling over this enlarged interval.
\begin{theorem}[Repeated raw modulation at fixed spatial scale after Maxwellian preparation]
\label{thm:maxwellian-breathing-cells}
On $\mathbb T=\mathbb R/(2\pi\mathbb Z)$ with measure $dx/(2\pi)$
and velocity line, take $\ell>0$ with $\ell^2=.48^3(1-.48/\pi)$.
Let $P$ be the period of the solution
\[
 r''=\ell^2/r^3-1+r/\pi,\qquad r(0)=.35,\quad r'(0)=0,
 \qquad \beta(t)=\int_0^t\ell/r(s)^2\,ds .
\]
Define $A_0(t,x)=x/\pi-\min(x/r(t),1)$ for $0\le x\le\pi$,
extended by oddness and periodicity. For $Q^2+B^2\le1$ put
\begin{equation}\label{eq:maxwellian-cell-path}
 \begin{aligned}
 q&=Q\cos\beta+B\sin\beta,& p&=-Q\sin\beta+B\cos\beta,\\
 y_0&=rq,& u_0&=r'q+\ell p/r .
 \end{aligned}
\end{equation}
The annulus below consists of labels $1/4\le Q^2+B^2\le3/4$.
For every $0<e<1$, integer $N_{\rm per}\ge1$ and integer $\sigma\ge5$
the following fields $V$ with characteristics $(x',w')=(w,V)$
can be realized on $[0,N_{\rm per}P]$:
\begin{enumerate}
\item The signed screened field $V=-\partial_x(1-\partial_{xx})^{-1}
\int g\,dw$ for $g_t+wg_x+Vg_w=0$ from a smooth negative
Schwartz population comprising a compact breathing component
and a transported negative Gaussian.
\item The same screened dynamics observed after a delay from
$2\Re(e^{ix}G(w))$ with Schwartz $G$ and
$\operatorname{supp}\widehat G\subset(0,\infty)$.
\item $V(t,x)=a^{-2}E(t_*+t/a,x)$, $w=v/a$, for smooth positive
unforced solutions of $F_t+vF_x+EF_v=0$, $E_x=\int F\,dv-1$,
$\langle E\rangle_x=0$, with
\[
 \langle F(0)\rangle_x=M(v)=e^{-v^2/2}/\sqrt{2\pi},\qquad
 \|\langle v\rangle^2(F(0)-M)\|_{H^\sigma}\le\varepsilon .
\]
Here some $\kappa>0$ depending on $e,N_{\rm per},\sigma$ works with
$a=\kappa\varepsilon$, $t_*\asymp_{e,N_{\rm per},\sigma}\varepsilon^{-2}$
for all sufficiently small $\varepsilon>0$.
\end{enumerate}
For every label in the unit disk the trajectory launched from
$(y_0(0),u_0(0))$ at observation start stays within $e$ of
\eqref{eq:maxwellian-cell-path} in position and velocity, using lifts. On every $I_b=[bP,(b+1)P]$,
$0\le b<N_{\rm per}$ integer, the raw field satisfies
\begin{equation}\label{eq:raw-cell-shadow}
 \left(P^{-1}\int_{I_b}\|V-A_0\|_2^2dt\right)^{1/2}<e .
\end{equation}
In the first realization no delay is needed. On the annulus
the compact component
has initial magnitude bounded below by an absolute constant
and its own screened fourth field coefficient is within $e$
of $(16/17)(A_0)_4$ uniformly in time.

For all sufficiently small absolute $e$ each window has a root
mean square gap at least $c>0$ from every $f(x-\alpha(t))$
with real $L^2$ profile and arbitrary measurable shifts.
The first four coefficients satisfy $|[V_j]|>.5[|V_j|^2]^{1/2}$
and $|[V_j]|>c$ with brackets denoting each window mean.
On two fixed positive fractions of each period the fourth modulus
is respectively above $.05$ and below $.015$. The annulus of
normalized area $\ell/4$ (physical area $a\ell/4$ in the third case)
stays trapped and the continuous argument of
$(x/r,-(rw-r'x)/\ell)$ on the indicated lifts advances by
$\beta(t)+O(e)$ from observation start.
These constants are independent of $N_{\rm per}$. No common initial datum,
uniform preparation cost or attraction of distinct phases is claimed.
\begin{proof}
Start from the negative ellipse measure in the proof of
Theorem \ref{thm:layer-breathing-cells} in cell coordinates,
using the mean-subtracted Poisson equation. Smooth by product
probability mollifiers of sufficiently small radius. The same
jump comparison with screening error set to zero gives arbitrary
uniform accuracy on any prescribed finite interval. Add the
negative Gaussian of Lemma \ref{lem:layer-hot-cancellation} after
smoothing. Taking $R$ large gives the first realization by that
lemma. The fourth coefficient assertion follows by integrating
$e^{-4ix}$ over the compact population along the compared paths,
including the mollifier displacements. The screened to Poisson
multiplier ratio is $16/17$. The density bound follows from the
interior formula.

Allow a preliminary integer number $B_0$ of periods. Initially
the velocity transform of the unsmoothed cold component is,
for $|x|<r(0)$,
\[
 H_0(x,\xi)=-r(0)^{-1}\int_0^\pi
 e^{-i\xi(\ell/r(0))\sqrt{1-(x/r(0))^2}\cos z}\,\frac{dz}{\pi},
\]
and zero outside, by chord integration. This tends to zero in
$L^2_x$ as $|\xi|\to\infty$ by the integrable arcsine density
and dominated convergence. Product mollification can only decrease
that norm. The hot term has transform $-R^2e^{-R^2\xi^2/2}$,
uniformly small at large frequency for $R\ge1$. Thus choose
$B_0$ depending only on $e$ so that the full trace bound in Lemma
\ref{lem:layer-separated-sampling}, divided by $\sqrt P$, is
below $e/10$ on all windows starting at or after $B_0P$, by
summability of $k^2/(1+k^2)^2$.

Construct the first realization on $[0,(B_0+N_{\rm per})P]$ with arbitrarily
small errors, then apply Lemma \ref{lem:layer-separated-sampling}
to its initial datum on this whole interval. On bounded initial
labels the prepared paths are uniformly close to the limiting
Lipschitz Poisson flow of \eqref{eq:cell-field}: mollification
gives uniform field comparison, the hot comparison is integrated
in spatial supremum, and sampling compares paths. To restart at
$B_0P$, take an initial velocity interval sufficiently large that
the limiting images of its boundary circles are above and below
all desired launches by at least one, using bounded acceleration.
This separation persists for the approximants, whose flow maps
are homeomorphisms of the cylinder preserving the two ends.
Thus preimages of the launches lie inside that compact cylinder
and are close to the reference preimages by the Lipschitz inverse
of the limiting flow. Propagating this label error by the limiting
flow proves arbitrary path accuracy. Periodicity of the radius
and additivity of the angle integral restart \eqref{eq:maxwellian-cell-path}
exactly. All path tolerances can be chosen after $B_0,N_{\rm per}$ are fixed.

Freeze the one-sided coefficient and apply Theorem
\ref{thm:maxwellian-echo-layer} at temperature one through both
delays and the last window. Its $L^2_tL^\infty_x$ convergence
passes \eqref{eq:raw-cell-shadow} with room to spare and gives
path convergence from the shifted start by Gronwall against
the fixed smooth screened field. Both delays add a fixed multiple
of $1/a$ to the observation time.

The fourth reference modulus at contraction exceeds $.70/(4\pi)$
and at expansion is below $.16/(4\pi)$. Continuity gives fixed
subintervals with strict margins and Chebyshev retains half of
each for small $e$. A translated profile has constant fourth
modulus, proving the gap by Parseval. For $1\le j\le4$ the
reference modulus ranges between $m_j>0$ and $M_j$ with
$m_j/M_j>.1$ by $.35\le r\le.71$ and
$\sin(2.84)/2.84>.1$. For $m\le z\le M$,
$[z^2]\le(m+M)[z]-mM$ gives $[z]/[z^2]^{1/2}\ge
2\sqrt{mM}/(m+M)$. The fixed phases and small error give the
asserted coherence. The continuous angle comparison follows as
in Theorem \ref{thm:layer-breathing-cells}.
\end{proof}
\end{theorem}

The delays
change the physical observation time by $O(1/a)$ at fixed
tolerances. Theorem~\ref{thm:maxwellian-breathing-cells} gives the fourth
mode contrast and trajectory comparison at any fixed small
tolerance. Choose it within the above margins. The annulus has
normalized area $\ell/4$ before the factor $a$ from velocity,
proving Theorem~\ref{cells}.
\section{Oscillations from many velocity frames}\label{sec:arrays}
A pair with velocities $\nu,\nu+1$ contributes
$h^2 H_k e^{-ik\nu s}(1+e^{-iks})$ when its slow profile is
frozen at $H$. Its squared modulus is
$2h^4|H_k|^2(1+\cos(ks))$. Thus all pairs have the same power
modulation, even when the different $\nu$ cause the complex
amplitudes to average out. We need to justify freezing the profile
and discarding the cross terms uniformly on short subintervals.

For Theorem~\ref{D} there are two different time intervals.
The observation of power takes place on intervals of order one
in $s=a(t-t_b)$, while the dynamics within a single population
uses $\tau=hs-d$. Each frame contributes a field of order $h^2$.
We therefore need order $h^{-4}$ frames to obtain order one power
by orthogonality. Adding their initial norms separately would
already exhaust the available size.

\subsection{Separating the nonlinear evolutions}
The pair of velocities separated by one is responsible for the
interference. Distinct pairs have much larger separation $D_0$.
We first estimate the effect of the other populations on a given
pair and then control the sum of the errors in the field.
\begin{lemma}[Finite arrays of separated incoming populations]
\label{lem:keen-separated-array}
Use normalized measure $dx/(2\pi)$ on $\mathbb T=\mathbb R/(2\pi\mathbb Z)$.
Let $\mathcal R\subset\mathbb Z$ be finite and nonempty, with distinct
elements, and fix complex Schwartz functions $G_r$, $r\in\mathcal R$.
For each $r$ let $g_r,U_r$ solve the real signed screened equation
\begin{equation}\label{eq:keen-array-isolated}
 \partial_tg_r+w\partial_xg_r+U_r\partial_wg_r=0,
 \qquad U_r=-\partial_x(1-\partial_{xx})^{-1}\int g_r\,dw,
 \qquad g_r(0,x,w)=2\Re(e^{ix}G_r(w)).
\end{equation}
For $D>0$ let $g^D,V^D$ solve the same equation from
\begin{equation}\label{eq:keen-array-input}
 g^D(0,x,w)=2\Re\left(e^{ix}\sum_{r\in\mathcal R}G_r(w-Dr)\right).
\end{equation}
For every $D>0$ and $T>0$ both the isolated problems and the
array problem have unique smooth real signed solutions on $[0,T]$
with rapid velocity decay of all derivatives, uniformly on this
slab for fixed data and $D,T$. This includes singleton arrays.
Fix $T,B>0$. There is a universal constant $C\ge1$ with the
following property. If
\begin{equation}\label{eq:keen-array-budget}
 \mathcal B\ge2+T+B+|\mathcal R|
       +\max_{r\in\mathcal R}\|\langle w\rangle^4G_r(w)\|_\infty,
 \qquad D\ge C\mathcal B^C,
\end{equation}
then the smooth solutions on $[0,T]$ satisfy
\begin{equation}\label{eq:keen-array-raw}
 \sup_{0\le t\le T}\left\|V^D(t,x)
       -\sum_{r\in\mathcal R}U_r(t,x-Drt)\right\|_\infty
       \le D^{-1}\exp(C\mathcal B^C).
\end{equation}
The following path comparison also holds uniformly in
$r\in\mathcal R$ and $0\le d\le t\le T$.
Launch the actual lifted path $(X,W)$ at time $d$ from $(x,Dr+w)$,
where $x\in\mathbb R$ and $|w|\le B$. Launch the isolated lifted
path $(Y,Z)$ under $U_r$ at the same time from $(x-Drd,w)$.
Then
\begin{equation}\label{eq:keen-array-path}
 |X(t)-Drt-Y(t)|+|W(t)-Dr-Z(t)|
       \le D^{-1}\exp(C\mathcal B^C).
\end{equation}
The constants need no bound on $\max_r|r|$ or on higher
Schwartz seminorms. No one-sided Fourier support is required;
if all $\widehat G_r$ are supported in $(0,\infty)$, so is the
incoming coefficient in \eqref{eq:keen-array-input}, whose
transform is $\sum_r e^{-iDr\xi}\widehat G_r(\xi)$.
\begin{proof}
Write $K$ for the convolution kernel of
$-\partial_x(1-\partial_{xx})^{-1}$. With the normalized spatial
measure, on $0<x<2\pi$ one can use
\begin{equation}\label{eq:keen-array-kernel}
 K(x)=-\pi\frac{\sinh(x-\pi)}{\sinh\pi},\qquad
 L(x)=-\pi\frac{\cosh(x-\pi)}{\sinh\pi}.
\end{equation}
The periodic $K$ is bounded, has mean zero and bounded derivative
away from its single jump; the periodic $L$ is bounded and
Lipschitz, with $L'=K$ almost everywhere. Below $C\mathcal B^C$
denotes a universal polynomial bound, allowed to increase finitely
often.

Put $h_r(x,w)=2\Re(e^{ix}G_r(w))$ and
$m_r=\iint|h_r|$. Decompose $g^D$ into components transported
by its common field, with initial data $h_r(x,w-Dr)$.
Absolute component masses are $m_r$, so all actual and isolated
accelerations are bounded by
\[
 A=\|K\|_\infty\sum_r m_r\le C\mathcal B^2,
\]
independently of $D$. In each moving frame a velocity changes
by at most $AT$. Transport of the initial envelopes bounds the
absolute spatial density of any component by
\[
 2\mathcal B\int_{\mathbb R}
    \sup_{|e|\le AT}\langle w+e\rangle^{-4}\,dw
       \le C\mathcal B(1+AT)\le C\mathcal B^4.
\]
The summed density is at most $C\mathcal B^5$. No separation
condition was used here.

For existence, transport by a continuous trial force bounded by
$A$ with spatial Lipschitz constant at most $J$. The flow preserves
area, so the output screened force has the same supremum bound.
Writing $\rho$ for the transported density and $\phi$ for its
screened potential, the output derivative is $\rho-\phi$.
The density bound above and $\|\phi\|_\infty\le\|\rho\|_\infty$
therefore preserve the Lipschitz bound for sufficiently large $J$.
On a step of length $l$, backward feet differ by at most
$l e^{(1+J)l}$ times the uniform trial force difference.
Integrate against the velocity envelope of the initial gradient
enlarged by the velocity shift, then convolve with bounded $K$.
This is a contraction for small $l$. The fixed point has continuous
spatial force derivative by dominated convergence. On restarting,
the gradient envelope is bounded by the original shifted envelope
times $e^{(1+J)T}$ by the variational equation, so a common step
works through $T$. This also gives uniqueness since every such
solution satisfies the same transport bounds. Iterating spatial
differentiation of the screened equation and characteristics
propagates all phase derivatives with rapid velocity decay.
The transport equation then recovers time derivatives, with
polynomial velocity losses absorbed by that decay. Higher initial
seminorms affect smoothness bounds, but none of the comparison
estimates below.

For each component retain initial labels with relative velocity
$|w|\le D/8$. The discarded absolute mass satisfies
\begin{equation}\label{eq:keen-array-tail}
 \eta_D:=\sum_r\iint_{|w|>D/8}|h_r(x,w)|
       \le C\mathcal B^2D^{-3}\qquad(D\ge1).
\end{equation}
For two actual retained paths from different components let $z$
be their lifted position difference. Distinct integer drifts give
\[
 |z'|\ge D-D/4-2AT\ge D/2,\qquad |z''|\le2A
\]
under \eqref{eq:keen-array-budget}, with $C$ enlarged.
On every subinterval $[a,b]\subset[0,T]$, absolute continuity gives
\begin{equation}\label{eq:keen-array-cross}
 \int_a^bK(z(s))\,ds
  =\left[\frac{L(z(s))}{z'(s)}\right]_a^b
    +\int_a^b\frac{L(z(s))z''(s)}{z'(s)^2}\,ds,
 \qquad
 \left|\int_a^bK(z(s))\,ds\right|
       \le\frac{C}{D}+\frac{CAT}{D^2}.
\end{equation}
This is valid across kernel jumps because $L$ is Lipschitz and
$z'$ never vanishes. Integrating in source labels with signed
initial weights bounds the impulse from all other retained
components by $C\mathcal B^C/D$. Discarded sources cost
$T\|K\|_\infty\eta_D$. The same argument applies to an extra
actual path launched at time $d$ with relative speed at most
$B$: on $[d,T]$ its speed relative to every other retained
component is at least $D/2$, by the same polynomial threshold.

Compare retained component paths from time zero to their isolated
Galilean translates. Let $P(t),Q(t)$ be the suprema, over these
labels and times through $t$, of lifted position and velocity
discrepancies, respectively. The same-component force error at
a common spatial argument is bounded by
\begin{equation}\label{eq:keen-array-jump}
 C\mathcal B^C P(t)+2\|K\|_\infty\eta_D.
\end{equation}
For $P(t)\le1$, transport the same initial weights under both
flows. Away from distance $P(t)$ of the jump use the bounded
slope of $K$. Near that jump the isolated source absolute density
bound makes the relevant absolute mass at most
$C\mathcal B^4P(t)$. Tails are bounded separately by their mass.
For $P(t)>1$ the trivial force bound proves the same estimate.
Evaluation at corresponding positions also obeys this bound,
by adding the spatial distance times the polynomial Lipschitz
bound of the isolated force.

Integrating acceleration differences and using
\eqref{eq:keen-array-cross} for all other components gives
\begin{equation}\label{eq:keen-array-comparison}
 P(t)\le\int_0^tQ(s)\,ds,\qquad
 Q(t)\le C\mathcal B^C/D
              +C\mathcal B^C\int_0^tP(s)\,ds.
\end{equation}
Gronwall yields $P(T)+Q(T)\le D^{-1}\exp(C\mathcal B^C)$.
Summing \eqref{eq:keen-array-jump} over components at a common
argument proves \eqref{eq:keen-array-raw}, with the exponential
constant enlarged. No time averaging of the resulting field
error is used.

For an extra path launched at $d$, its component $r$ force at a
common argument differs from the isolated one by at most
$D^{-1}\exp(C\mathcal B^C)$, by the component comparison just
proved. The other components have impulse $C\mathcal B^C/D$
on every subinterval, by \eqref{eq:keen-array-cross} and
\eqref{eq:keen-array-tail}. The isolated force is spatially
Lipschitz with polynomial bound. Integrating from $d$ and
applying \eqref{eq:keen-array-comparison} to this extra path
proves \eqref{eq:keen-array-path}, uniformly in $d$, after
another enlargement of the universal exponential constant.
\end{proof}
\end{lemma}

\begin{proposition}[Polynomial time comparison for separated pairs at Maxwellian release]
\label{prop:polynomial-wave-array}
Use the normalized $2\pi$ circle and ordinary velocity measure.
Fix a complex Schwartz function $G$, $T\ge1$ and $P_0\ge1$.
Take $0<h<1$, $D_0=h^{-60}$, a set
$\mathcal A\subset\mathbb Z\cap[0,h^{-4}]$ and arbitrary real
phases $\gamma_r$. Use the scaled physical equation
\[
 (\partial_s+w\partial_x+U\partial_w)F=0,\qquad
 U_x=\int F\,dw-\left\langle\int F\,dw\right\rangle_x,\quad
 \langle U\rangle_x=0.
\]
Assume the smooth data and broad remainder bounds of
Lemma~\ref{lem:polynomial-polarization} with $B\le h^{-P_0}$,
standard Gaussian $M$ and
\[
 F(0)=M(aw)/a+f_0+\partial_w p_0+q_0,\quad
 f_0=2\Re\sum_{r\in\mathcal A}\sum_{j=0,1}
 e^{i(x+\gamma_r)}hG((w-rD_0-j)/h).
\]
For the signed screened equation (transport with force
$-\partial_x(1-\partial_{xx})^{-1}\int g\,dw$), denote by
$V^G(\tau,x)$ the force from $2\Re(e^{ix}G(u))$ in coordinates
$(\tau,x,u)$. Let $W^h(s,x)$ be the screened force of the
single pair from $2\Re(e^{ix}h[G(w/h)+G((w-1)/h)])$.

There exists $L=L(P_0)$ independent of $G,T$ such that for
$0<a\le h^L$ and sufficiently small $h$ depending on $G,T,P_0$,
on $[0,T/h]$ one has
\begin{align}
 \left\|U-\sum_{r\in\mathcal A} W^h(s,x-rD_0s+\gamma_r)
 \right\|_{L^2_sL^\infty_x}&\le h^{30},\label{eq:poly-array-raw}\\
 W^h(s,x)&=h^2[V^G(hs,x)+V^G(hs,x-s)]+O_{G,T}(h^3).
 \label{eq:poly-array-pair}
\end{align}
The second estimate is for one pair only. For $s_0\le s$
in the slab, use the frame
\[
 \tau=hs,\qquad z=x-(rD_0+j)s+\gamma_r,\qquad
 u=(w-rD_0-j)/h .
\]
Actual lifted trajectories launched at $s_0$ with $|u|\le T$
differ in $(z,u)$ by at most $C_{G,T}h$ from those of $V^G$
launched from the same frame coordinates at $\tau_0=hs_0$.
\begin{proof}
Constants below may depend on $G,T$. Use
Lemma~\ref{lem:polynomial-polarization} with $S=T/h$, $K=h^{-3}$,
initially bootstrapping \eqref{eq:poly-screen-boot}.
Take $L$ sufficiently large in terms of $P_0$ to meet its
threshold and ensure on bootstrap intervals
\[
 \int_0^S\|y\|_\infty ds\le h^{56},\qquad
 \sup_{Z,t}\left|\int_0^t y_x(s,X_s)ds\right|\le h^{56}
\]
with integrals restricted to such intervals. Here $f$ is the
actual transport of $f_0$, $V$ its screened force and $y=U-V$.
The bootstrap for $y$ improves strictly. We establish the
Jacobian improvement before comparing instantaneous fields.

Each pair has absolute mass at most $C h^2$, so
$\|V\|_\infty\le C h^{-2}$ and the velocity displacement of
every actual particle is at most $C h^{-3}$. Use the screened
kernel $K_0$ and its Lipschitz primitive from
\eqref{eq:keen-array-kernel}. For each summand retain labels
with $|w(0)-rD_0-j|\le h^{-20}$. The total discarded absolute
mass and its spatial density are $O(h^{61})$ throughout.
Indeed for $v=w-rD_0-j$ each discarded summand is bounded by
$C h^5 |v|^{-4}{\bf1}_{|v|\ge h^{-20}/2}$ by the displacement
bound. The estimate holds also for isolated pairs. Since
$K_0'$ is a bounded function plus a point mass, these tails
cost $O(h^{61})$ in force and slope.

For any actual test path select the unique pair, if present,
with $|w(0)-rD_0|\le D_0/3$. All other retained source paths
have relative speed at least $D_0/5$ throughout. For a lifted
relative position $z$ between such paths, either
$B_0=K_0$ or $B_0=K_0'$ has a bounded periodic primitive.
Integrating this primitive by parts as in
\eqref{eq:keen-array-cross} gives on any subinterval
\[
 \left|\int B_0(z(s))\,ds\right|
 \le C/D_0+C D_0^{-2}\int_0^S 2\|U\|_\infty ds
 \le C/D_0 .
\]
For the derivative use smooth periodic mollification first,
with the same bounds. After integrating over source labels
the full component slopes converge by smoothness, and the
removed tails have the uniform density bound above. Thus the
integral of all other pair forces or slopes is bounded by
$C(h^{-2}/D_0+Sh^{61})\le C h^{58}$. The same reasoning works
for extra launches at intermediate times within $1+hT$ of
a pair speed by the global displacement bound.

In particular every retained label in a pair changes speed by
at most $C h$: its own pair force costs at most $C h^2$ per
unit time and all other impulses were just estimated.
The transported absolute density of this pair is therefore
at most $C h^2$, by integrating the original two height
envelopes enlarged by $Ch$ in velocity and adding the tails.
This also holds in isolation. Its own screened slope costs
$C h^2$. Along any actual path the selected pair thus contributes
at most $C h$ to the integrated slope. In the time $\tau=hs$
the position variation solves
$\ddot\xi=h^{-2}U_x(s,X_s)\xi$. The primitive $A$ of this
coefficient in $\tau$ is bounded by $C$ since
$A=h^{-1}\int_0^s U_x$. The system for
$(\xi,\dot\xi-A\xi)$ has entries $A,1,-A^2,-A$.
Gronwall on $[0,T]$ gives a constant depending only on $G,T$,
hence the unscaled Jacobian is at most $C_{G,T}/h<h^{-3}/2$.
Continuity closes both bootstraps. No uniformity in $T$ is used.

Compare retained labels to their isolated translated pair
from identical initial positions and velocities. Write $p(s)$
for the largest position discrepancy up to $s$, and $q(s)$
for the corresponding velocity discrepancy. At a fixed point
the force difference for one pair is bounded by
$C h^2 p(s)+C h^{61}$ by the argument of
\eqref{eq:keen-array-jump}: the isolated absolute density
within $p(s)$ of the kernel jump costs $C h^2 p(s)$, and
elsewhere the bounded slope suffices. The bound for $p>1$
follows by mass. Evaluating at corresponding positions adds
at most $C h^2 p(s)$. Thus
\[
 p(s)\le\int_0^s q,\qquad
 q(s)\le C h^{56}+C h^2\int_0^s p .
\]
Gronwall for $(p,q/h)$ in time $hs$ gives $p+q/h\le C h^{55}$.
The same bound holds for extra common launches as in the
statement, using the force comparison already proved and
the integrated bound on other pairs. Summing the fixed-point
errors over the pairs and adding $y$ proves
\eqref{eq:poly-array-raw}.

Finally rescale the isolated pair by $\tau=hs$, $u=w/h$,
dividing the distribution by $h$ and the force by $h^2$.
The two input copies now have relative drift $1/h$ and fixed
profile $G$. Apply Lemma~\ref{lem:keen-separated-array} with
two components on the fixed interval $[0,T]$. Its force and
relative path errors are $O_{G,T}(h)$ in these coordinates,
proving \eqref{eq:poly-array-pair} and the asserted path bound.
\end{proof}
\end{proposition}

\subsection{The cost of physical release and the choice of phases}
We need polynomial dependence on the inverse width of each
population. The Fourier phases must keep the incoming norm small
and still give a detectable third harmonic. Cubing the phase in
that harmonic is the reason for the choice of coefficients below.
\begin{lemma}[Maxwellian correction and release at polynomial cost]
\label{lem:polynomial-echo-release}
On the normalized circle let $M$ be the standard Gaussian.
Fix an integer $m\ge5$. There are $C,J\ge 5$ and $c>0$
depending only on $m$, with $J$ integral, as follows.
Take complex Schwartz $G$ with negative-sign velocity transform
supported in $(0,\infty)$, $0<\lambda\le1$,
$\lambda(1+\|\widehat G\|_1)\le c$, and put
\[
 B=2+\lambda^{-1}+\sum_{j=0}^J
 \|\langle w\rangle^J\partial_w^jG\|_\infty .
\]
Let $0<b<1$, $b^{-1}\ge C B^C$, $a=\lambda b$, $L=b^{-2}$,
$\tau=L^{1/10}$ and $t_b=2L-3\tau$. Write $\mathcal E$ for
the mean-zero Poisson primitive of the velocity integral with
constant mode removed. One can choose a modulated grid as in
Proposition~\ref{prop:maxwellian-narrow-grid} with full force
${E^{\rm pr}}$ and transport $F^{E^{\rm pr}}$ from $M(1+2b\cos x)$, a smooth real
correction $H$ compactly supported in velocity with $\langle H\rangle_x=0$, $|H|\le M/4$,
and a real spatially smooth mean-zero force correction $u$
such that for $d=100+m$
\[
 \|\langle v\rangle^4H\|_{C^d}+
 \int_0^{t_b}\|u\|_{C^d_x}\,dt\le L^{-d}.
\]
For $F'$ transported by ${E^{\rm pr}}+u$ from $M(1+2b\cos x)+H$ and
$(F,E)$ the true repulsive solution from the same positive
data ($F_t+vF_x+EF_v=0$, $E=\mathcal E F$), one has
\begin{align*}
 &\int_0^{t_b}\left(\sum_{k\ne0}|({E^{\rm pr}}+u-\mathcal E F')_k|
 +\|E-{E^{\rm pr}}-u\|_\infty\right)dt\le e^{-c\sqrt{L\log L}},
 \\
 &|F(t_b)-F^{E^{\rm pr}}(t_b)|\le C L^{-90}\langle v\rangle^{-4}.
\end{align*}
Thus $\langle F(0)\rangle_x=M$,
$\|\langle v\rangle^2(F(0)-M)\|_{H^m}\le Cb$ and
\begin{equation}\label{eq:polynomial-echo-release}
 a^{-1}F(t_b,x,aw)=M(aw)/a+f_0+\partial_w p_0+q_0,\qquad
 f_0=2\Re(e^{ix}G(w)).
\end{equation}
The smooth real profiles have integrable local velocity envelopes
for first derivatives at fixed parameters and satisfy
\[
 \|\langle w\rangle^4 f_0\|_\infty+
 \|\langle aw\rangle^4(|\partial_w p_0|+
 a^{-1}(|p_0|+|q_0|))\|_\infty\le C B^C.
\]
\begin{proof}
We specify the uniformity in the construction of
Theorem~\ref{thm:maxwellian-echo-layer}. Write $L=b^{-2}$.
Fix its correction order $d$, discrepancy power, spatial radii,
strip smallness and grid truncation degrees first, depending
only on $m$. The narrow grid uses $b$ for its small parameter.
We detail why its estimates at these fixed orders cost at most
$C B^C$ outside the strip smallness condition, for some finite
$J$, whenever $L\ge C B^C$ (enlarging exponents below).

In Proposition~\ref{prop:maxwellian-narrow-grid} the modulated
base symbol has Fourier integral norm
$\lambda\|\widehat G\|_1/M(0)$. Thus its logarithmic powers
have arbitrarily small summed spatial strip norm of absolute
offset integrals by choosing $c$ small, also on the largest
reserved strip. This uses dilation invariance and modulation
translation. Every fixed higher Schwartz seminorm of the base
array costs a polynomial in finitely many input seminorms and
$\lambda^{-1}$ by product differentiation, leaving all but a
fixed number of factors in the small norm (or supremum).
The modulation frequency $3bL^{1/10}$ is bounded. Fourier
transformation in either direction uses only finitely many
additional weights and derivatives by integration by parts,
with label powers absorbed by the spatial margins.

For clarity about long words, in the scaled word estimates
of that proposition mark the selected supremum insertion, variations,
bracket corrections and insertions receiving derivatives or moments.
For fixed output seminorm and truncation orders there are
boundedly many such insertions, with polynomially many choices in
word length. In each remaining ordered base block use the
common envelope obtained by summing the absolute offset profiles
with spatial weights over the labels. Its integral is small
independently of $B$. Thus the factorial summation of unmarked
insertions has constant independent of $B$, since unmarked base
brackets cost only the fixed defect and initial degree bound.
The change to $w$ in the selected insertion cancels the normalization
as in that proof. The cutoff tails use a fixed extra number of
moments for the prescribed power. In the absolute ordered
majorant for length truncation and the complex marked-bracket
estimate, actual variations have small integral since they carry
$b$ times a fixed polynomial cost. Equivalently, for the tail
with at least $r$ variations use an auxiliary multiplier of
radius $(C b B^{C_1})^{-1}$ for their sum, with $C_1$ bounding
the cost of the variations already constructed. This gives
$(C b B^{C_1})^r$ instead of $O(b^r)$ at fixed $r$.
The length and label cutoff uses the original small integral
and is unchanged. Thus all fixed remainder powers may be
reserved with slack before absorbing polynomial prefactors.

In the inverse of Lemma~\ref{lem:echo-grid-inverse} as extended
to the terminal coefficients in the narrow grid, the undifferentiated
contraction uses only the small supremum. With $j$ derivatives,
at most $j$ factors in a Neumann product lose this contraction,
each costing a polynomial by \eqref{eq:echo-grid-marked},
and the remaining geometric series absorbs the polynomial
in its length. Put weights on the right hand side.
Consequently each successive fixed correction costs a polynomial
in finitely many seminorms of previous coefficients after
extracting its indicated power of $b$. This induction starts
with the base array alone. The auxiliary multiplier argument
applies at each step to the previous array, so needs no bound
on a yet unknown coefficient. Taking the union of the finitely
many input requirements gives a finite $J$. Increasing the
discrepancy power by a fixed margin and then requiring
$L\ge C B^C$ absorbs all these losses, including those in the
exit expansion from the offset moments.

After this point the reflected correction and chord comparison
of Theorem~\ref{thm:maxwellian-echo-layer} use only strip
smallness, the fixed separation of the late support from the
early slab and the achieved discrepancy. The early cosine
costs $C b$ and its correction is mean free and smaller.
The preparation estimates in that theorem give the correction
bounds and integrated defect, with compact support by the final
velocity cutoff. Its true release comparison absorbs
$e^{2A\sqrt L}$ by decreasing $c$, and its backward variation
bound $CL$ gives the weighted endpoint error. The initial norm
follows by integrating the fourth weight.
In the true exit calculation the Fourier coefficients of the
phase and one derivative have exponential label summability
with polynomial cost by the same geometric series. Dividing
by the unmatched frequencies costs at most
$C a\lambda^{-2}/(1+|j|)$ for $j\ne2$, and division of the
$O(B^C b^2)$ weighted exit error by $a$ costs $O(B^{C+2}a)$.
This proves the broad bounds with polynomial constants.
Indeed with $\xi_j=a[(2-j)L+3(j-1)\tau]$, put each unmatched
term $D_j(x,w)e^{i\xi_jw}$ into $p_0$ after division by
$i\xi_j$, adding conjugates. The resulting unwanted amplitude
derivatives go with opposite sign into $q_0$. The matched
term uses $\overline{Q(aw)}/\overline{Q(0)}=1+O(a|w|)$,
with tails absorbed by the weighted seminorms of $G$.
At fixed parameters derivatives of the series have integrable
envelopes by geometric summation and Gaussian decay. For the
true distribution the first derivative bound follows by bounded
velocity displacement and the differentiated flow on the finite
interval, hence also for $q_0$ by subtraction.
\end{proof}
\end{lemma}

\begin{lemma}[A cubic phase array with a vanishing incoming Fourier budget]
\label{lem:keen-cubic-array}
There are absolute constants $C,M_0>0$ with the following property.
Let $M=2^n\ge M_0$, and use normalized Lebesgue measure
$d\mu(\theta)=d\theta/(2\pi)$ on $\mathbb R/(2\pi\mathbb Z)$.
Define the Rudin--Shapiro polynomials by
\[
 P_0(z)=Q_0(z)=1,\qquad
 P_{j+1}(z)=P_j(z)+z^{2^j}Q_j(z),\qquad
 Q_{j+1}(z)=P_j(z)-z^{2^j}Q_j(z),
\]
and write $P_n(z)=\sum_{i=0}^{M-1}s_i z^i$, where $s_i\in\{-1,1\}$.
Put $\omega=e^{2\pi\mathrm i/3}$ and, for $0\le i,j,k<M$, set
\begin{equation}\label{eq:keen-cubic-coefficients}
 r=i+Mj+M^2k,\qquad
 c_r=\frac{s_i+\omega s_j+\omega^2s_k}{2},\qquad h=M^{-3/4}.
\end{equation}
Every $c_r$ is zero or has modulus one.  For every integer $p\ge0$
define
\[
 A_p(\theta)=\sum_{\substack{0\le r<M^3\\c_r\ne0}}
 c_r^p e^{-\mathrm i r\theta}.
\]
For $\mathcal A=\{0\le r<M^3:c_r\ne0\}$ one has
\[
 h^4\#\mathcal A=\frac34-\frac{3}{4M^2}
 \left(\sum_{i=0}^{M-1}s_i\right)^2=\frac34+O(M^{-1}).
\]
Then
\begin{equation}\label{eq:keen-cubic-budget}
 \|hA_1\|_{L^1(d\mu)}
 \le C M^{-1/4}(1+\log M)^2=o(1),\qquad
 \frac12\le\|h^2A_p\|_{L^2(d\mu)}^2\le1\quad(p\ge0).
\end{equation}
More precisely, with
\[
 D_M(\theta)=\sum_{i=0}^{M-1}e^{-\mathrm i i\theta},\qquad
 E_M=\bigcup_{a=0}^2
 \{\theta:|D_M(M^a\theta)|>M^{1/4}\},
\]
one has $\mu(E_M)\le C M^{-1/4}$,
\begin{equation}\label{eq:keen-cubic-output}
 h^2|A_3(\theta)|\le4\quad(\theta\notin E_M),\qquad
 \mu\{\theta\notin E_M:h^2|A_3(\theta)|\ge1/4\}\ge1/16.
\end{equation}
All constants and the threshold $M_0$ are independent of $p$.
\begin{proof}
The recursion gives
$|P_n(z)|^2+|Q_n(z)|^2=2M$ for $|z|=1$, and hence, writing
$S(\theta)=P_n(e^{-\mathrm i\theta})$,
\begin{equation}\label{eq:keen-cubic-rs}
 |S(\theta)|\le\sqrt{2M},\qquad
 \sum_{i=0}^{M-1}s_i=S(0),\qquad |S(0)|^2\le2M.
\end{equation}
Since $1+\omega+\omega^2=0$, the coefficient in
\eqref{eq:keen-cubic-coefficients} vanishes exactly when
$s_i=s_j=s_k$; in all other cases it is one of
$\pm1,\pm\omega,\pm\omega^2$.
Writing $\sigma=\sum_i s_i$, the number $N_M$ of nonzero
coefficients is therefore
\[
 N_M=M^3-\left(\frac{M+\sigma}{2}\right)^3
           -\left(\frac{M-\sigma}{2}\right)^3
     =\frac34M^3-\frac34M\sigma^2.
\]
For $M\ge8$, \eqref{eq:keen-cubic-rs} gives
$M^3/2\le N_M\le M^3$.  The digit representation of $r$ is
unique, so Parseval gives
$\|h^2A_p\|_2^2=M^{-3}N_M$ for every $p\ge0$.

We record explicitly the elementary Dirichlet estimate used below:
\begin{equation}\label{eq:keen-cubic-dirichlet}
 \int |D_M(M^a\theta)D_M(M^b\theta)|\,d\mu(\theta)
 \le C(1+\log M)^2\qquad(0\le a<b\le2).
\end{equation}
Indeed $|D_M(u)|\le\min\{M,|\sin(u/2)|^{-1}\}$, giving
$\|D_M\|_1\le C(1+\log M)$.  For every integer $K\ge M$,
equally spaced points on the circle satisfy, uniformly in $v$,
\[
 \frac1K\sum_{\ell=0}^{K-1}
 \left|D_M\left(\frac{v+2\pi\ell}{K}\right)\right|
 \le C(1+\log M).
\]
To see this, order their distances from $2\pi\mathbb Z$.
There are at most two points in each distance bin of length
$2\pi/K$, so the average is bounded by a constant times
$M/K+K^{-1}\sum_{j=1}^K\min\{M,K/j\}$.
Splitting the sum at $K/M$ proves the bound.  After the
measure-preserving substitution $u=M^a\theta$, partition into
the $K=M^{b-a}$ inverse branches of $v=Ku$ and apply this bound
to the slow factor.  This proves \eqref{eq:keen-cubic-dirichlet}.

For brevity write $S_a=S(M^a\theta)$ and
$D_a=D_M(M^a\theta)$.  Summing
\eqref{eq:keen-cubic-coefficients} over the three digits gives
\begin{equation}\label{eq:keen-cubic-first}
 A_1=\tfrac12(S_0D_1D_2+\omega D_0S_1D_2
                         +\omega^2D_0D_1S_2).
\end{equation}
Combining \eqref{eq:keen-cubic-rs},
\eqref{eq:keen-cubic-dirichlet} and $h=M^{-3/4}$ proves the
first bound in \eqref{eq:keen-cubic-budget}.

For signs $u,v,z\in\{-1,1\}$, direct expansion using
$\omega^2+\omega+1=0$ gives
\[
 \left(\frac{u+\omega v+\omega^2z}{2}\right)^3
       =\frac{3uvz-u-v-z}{4}.
\]
This identity includes the zero coefficients.  Consequently
\begin{equation}\label{eq:keen-cubic-third}
 h^2A_3=\tfrac34 X+R,\qquad
 X=M^{-3/2}S_0S_1S_2,\qquad
 R=-\tfrac14M^{-3/2}
       (S_0D_1D_2+D_0S_1D_2+D_0D_1S_2).
\end{equation}
Uniqueness of the three digits and Parseval give $\|X\|_2=1$;
\eqref{eq:keen-cubic-rs} gives $|X|\le2\sqrt2$ everywhere.
Thus
\[
 1\le\tfrac14+8\mu\{|X|\ge1/2\},\qquad
 \mu\{|X|\ge1/2\}\ge3/32.
\]
The pointwise Dirichlet bound implies
$\mu\{|D_M|>L\}\le C/L$ for $L\ge1$.
The three circle maps defining $E_M$ preserve normalized measure,
so $\mu(E_M)\le C M^{-1/4}$.  Off $E_M$, each pair of
Dirichlet factors in \eqref{eq:keen-cubic-third} is at most
$M^{1/2}$, and hence
\[
 |R|\le\tfrac{3\sqrt2}{4}M^{-1/2}.
\]
Choose the absolute threshold $M_0$ large enough that this is
at most $1/8$ and $\mu(E_M)\le1/32$.  Off $E_M$ the upper
bound in \eqref{eq:keen-cubic-output} follows from
$3\sqrt2/2+1/8<4$.  On the set
$\{|X|\ge1/2\}\setminus E_M$, which has measure at least
$1/16$, \eqref{eq:keen-cubic-third} gives
$h^2|A_3|\ge3/8-1/8=1/4$.
\end{proof}
\end{lemma}

\subsection{Uniform construction of the individual samples}
For a fixed number of rotations, the construction of
Section~\ref{sec:cells} gives a qualitative approximation. In the
array, even the number of frequencies used in a shear affects
the physical smallness threshold. We quantify the dependence
first for the pulse and then for the transported sample.
\begin{lemma}[Uniform small signed pulses up to the analytic exponent]
\label{lem:standing-uniform-pulse}
Use the normalized $2\pi$ circle, $w\in\mathbb R$, Fourier sign
$-i(kx+\eta w)$, $\langle d\rangle=(1+|d|^2)^{1/2}$ and
$11/12\le\nu<1$, $0<r\le1$. Write
\[
 A_{L,z}(d)=\langle d\rangle^L e^{z\langle d\rangle^\nu},
 \qquad
 |u|_z=\|A_{16,z}(k,\eta)(\widehat u,\partial_\eta\widehat u)
               \|_{\ell^2_k L^2_\eta}.
\]
There is an absolute $C$ such that for $P=(C/[r(1-\nu)])^C$
and real incoming $u_-$ compactly supported in velocity with
$\epsilon=|u_-|_{8r}\le P^{-1}$,
the signed equation
\[
 f_t+wf_x+E f_w=0,\qquad
 E=-\partial_x(1-\partial_{xx})^{-1}\int f\,dw
\]
has a smooth whole-line solution with gliding profile
$u(t,x,w)=f(t,x+tw,w)$ and outgoing profile $u_+$ satisfying
\begin{align*}
 \sup_t |u(t)|_{2r}
 +\sup_{t,k\ne0} A_{16,2r}(k,kt)|\widehat u(t,k,kt)|
 &\le P\epsilon,\\
 |u(t)-u_\pm|_{2r}&\le P\epsilon^2 e^{-c r\langle t\rangle^\nu}
 \qquad(\pm t\ge0)
\end{align*}
with absolute $c>0$. In particular the velocity displacement is
at most $P\epsilon$, so compact incoming velocity support persists
with at most this enlargement. For each integer $D\ge1$, the
homogeneous gliding Duhamel expansion through degree $D$ about zero
has terms of degree $j$ bounded uniformly in time in $|\cdot|_r$
by $(P D^C\epsilon)^j$ and remainder at most
$(P D^C\epsilon)^{D+1}$.
\begin{proof}
We use the gliding energy and density trace method of
Bedrossian--Masmoudi--Mouhot (arXiv:1311.2870, Theorem~1)
in vacuum, imposing extra decay of the trace at negative times.
This allows one estimate across the whole pulse. Below $C,c$
are absolute, and $Q$ denotes a possibly increasing fixed power
of $C/[r(1-\nu)]$. Choose a decreasing radius $z$ from $6r$
to $4r$ with $-z'(t)=c_0r\langle t\rangle^{-5/4}$, normalizing
$c_0$ by integration. Suppress $z(t)$ in $A_L$. Write $m=16$,
$H_L=\|A_L(\widehat u,\partial_\eta\widehat u)\|_2$ and let
$D_L$ have the additional weight $\langle d\rangle^{\nu/2}$.
Launch the gliding equation at $-T$ from $u_-$. Bootstrap, with
$\delta=C_0 r^{-8}\epsilon$ for an absolute large $C_0$ and
$\omega(t)=\langle\min(t,0)\rangle^{-6}$,
\begin{equation}\label{eq:uniform-pulse-bootstrap}
 H_{m-6}\le\delta,\qquad H_m\le\delta\langle t\rangle^2,\qquad
 A_m(k,kt)|\widehat u(t,k,kt)|\le
 \delta\,\omega(t),\quad k\ne0.
\end{equation}
For the initial trace contribution at any $t$, the unused
radius gives $Cr^{-8}\epsilon\omega(t)$, by one-dimensional Sobolev
evaluation and $A_m/A_{16,8r}\le e^{-2r\langle k,kt\rangle^\nu}$,
where here and below $\langle k,kt\rangle=\langle(k,kt)\rangle$.
The logarithmic $\eta$ derivative of any weight is bounded
absolutely, so evaluation costs $C H_L$ at the current weight.

\emph{Trace estimate.}
At output $d=(k,kt)$ the integrand at $s<t$ has frequencies
$p=(l,ls)$ and $q=d-p$, $l\ne0$. Set $a=\langle t\rangle$,
$b=\langle s\rangle$, $h=t-s$, $K=|k|\ge1$. The absolute
integrand for this $l$ is bounded by
\[
 \frac{Kh}{|l|}|\widehat u(s,p)|\,|\widehat u(s,q)|,
\]
since the gliding derivative is $\partial_w-s\partial_x$.
On weighting the output and dividing by both input exponentials,
one gains the decay
\begin{equation}\label{eq:uniform-pulse-gain}
 \exp\left(-c r(Ka)^\nu\min(h,a)a^{-5/4}
 -c r(1-\nu)\min(\langle p\rangle,\langle q\rangle)^\nu\right).
\end{equation}
Indeed integrate the radius derivative over the last $\min(h,a)$
and use $x^\nu+y^\nu-(x+y)^\nu\ge(1-\nu)\min(x,y)^\nu$.
The polynomial output weight costs at most $C$ times that of
the larger input. The ratio $\omega(s)/\omega(t)$ costs at most one.

For $\langle p\rangle\le\langle q\rangle$ use $H_m(s)$ and
retain $\langle p\rangle^{-20}$ from the second exponential at
cost $Q$. If $h\le a/2$, then $b\asymp a$, and integrating
$Kh$ against the first exponential costs at most
$C r^{-2} K^{1-2\nu}a^{5/2-2\nu}$. This is summable with
$b^2\langle p\rangle^{-20}$ in $l$ uniformly in $t$.
If $h>a/2$, the first exponential pays for $K a$ and
$Kh\le K(a+b)$, giving an integrable bound in $s,l$.

For $\langle p\rangle>\langle q\rangle$ use $H_{m-6}(s)$.
Retain $\langle q\rangle^{-4}$, integrable in $s$ and summable
in $l$ by the factors $\langle k-l\rangle^{-2}$ and
$\langle kt-ls\rangle^{-2}$. We show that the remaining
$Kh/|l|$ is paid by the exponential and spare powers of
$\langle q\rangle$. For $l=k$ this is immediate. In general
$Kh\le C b\langle q\rangle$, so only
$\langle q\rangle<b/4$, $|l|<b$, $l\ne k$ need attention.
Then $Kh\ge |(k-l)s|-|kt-ls|\ge c b$ and $K\le 2b$.
If $h\le a/2$ the first exponent in absolute value is at least
$c r b^{2\nu-5/4}$. Otherwise $b\le C Ka$ by
$|ls|\le Ka+b/4$, and the first exponent is at least
$c r(Ka)^{\nu-1/4}$. Both suffice with cost $Q$.
Thus the nonlinear trace costs $Q\delta^2\omega(t)$.

\emph{Energy estimate.}
Here $d=(k,\eta)$ is arbitrary, $p=(l,lt)$ and $q=d-p$.
Write $a=\langle t\rangle$. The gliding transport is skew
on $L^2$, leaving the commutator factor $A_L(d)-A_L(q)$,
for $L=m,m-6$. The derivative on the transported factor costs
$C a\langle q\rangle$, and the term with $\partial_\eta$
hitting this derivative has factor one with weight $A_L(d)$.
For $\langle p\rangle\le\langle q\rangle/2$ the mean value
theorem bounds the commutator factor by
\[
 C A_L(q)e^{z\langle p\rangle^\nu-c r(1-\nu)\langle p\rangle^\nu}
       \langle p\rangle\langle q\rangle^{\nu-1}.
\]
Indeed along the segment the lengths are comparable to
$\langle q\rangle$ and the maximal exponential is bounded
using the sum of the two lengths as in \eqref{eq:uniform-pulse-gain}.
Split $\langle q\rangle^\nu$ equally between the two energy
factors. Summation with the trace bound, using translation
invariance in $d$ and $\sum_{l\ne0}\langle p\rangle^{1-m}
\le C a^{1-m}$, costs $C\delta a^{-10}D_L^2$ including
the term without derivative.

Otherwise $A_L(d)+A_L(q)\le
C A_L(p)e^{z\langle q\rangle^\nu-c r(1-\nu)\langle q\rangle^\nu}$.
The field factor with weight $A_L(p)$ costs at most
$C\delta\omega(t) a^{L-m}/|l|$. At fixed output $k$ take
$L^2_\eta$ first and sum the translations by $lt$
by the triangle inequality. The remaining profile norms are
summable in the spatial index $k-l$ at cost $C H_{m-6}$,
since $\langle q\rangle^{1-(m-6)}\le\langle k-l\rangle^{-2}$.
Convolving with $1/|l|$ in $\ell^2$ gives
\[
 \tfrac12(H_L^2)' \le
 (z'+C\delta a^{-10})D_L^2
 +C\delta^2\omega(t)a^{1+L-m}H_L .
\]
The first term is nonpositive for $P$ large enough. Integrating
the resulting bound on $H_L'$ from $-T$ costs $C\delta^2$
for the lower norm and $C\delta^2\langle t\rangle^2$ for the
higher one. Together these estimates strictly improve
\eqref{eq:uniform-pulse-bootstrap} for nonzero input by choosing
$C_0$ and then $P$ large enough. Zero input gives the zero solution.

\emph{Limits and expansions.}
For justification let $B_t(u,v)$ denote the gliding right side
$-E[u](t,x+tw)(\partial_w-t\partial_x)v$, with
$E_l[u]=-il\widehat u(t,l,lt)/(1+l^2)$. Regularize by
$J_R B_t(u,J_R u)$ from $u_-$ at $-T$, where $J_R$ is a smooth even real Fourier
cutoff in $d/R$, one through radius one, zero beyond two and
between zero and one. This is locally solvable in the weighted
profile norm by Picard iteration on every bounded time interval
of sufficiently small length, by trace evaluation and bounded
input and output frequencies of the transport operator.
The initial high tail stays fixed. The trace majorant is
unchanged and skew cancellation persists by self-adjointness.
Each derivative on a cutoff costs $C/R$, with
$\langle q\rangle\le C R$ on the transported input, hence
is covered by the same energy estimate with factor $C\langle t\rangle$
in place of $C\langle t\rangle\langle q\rangle$. These bounds
continue the regularized solutions for all $t\ge -T$.

For $0<y<z\le 6r$ put $\gamma=z-y$. The trace evaluation
and translation by $(l,lt)$ give
\begin{equation}\label{eq:uniform-pulse-bilinear}
 |B_t(u,v)|_y\le C(1+\gamma^{-1})^C
 e^{-c\gamma\langle t\rangle^\nu}|u|_z |v|_z .
\end{equation}
Indeed use $A_{m,y}(d)\le C A_{m,y}(p)A_{m,y}(q)$, then
the unused exponentials pay for $a\langle q\rangle$, the
derivative of the multiplier, and summation in $l\ne0$.
The same holds with the cutoffs. The low norm in
\eqref{eq:uniform-pulse-bootstrap} implies $|u|_{3r}\le Q\epsilon$.
Thus the first time derivatives are uniformly bounded in $|\cdot|_{2r}$.
As $R,T\to\infty$, compactness on bounded sets of $(t,k,\eta)$
follows from the $H^1_\eta$ bound and time equicontinuity.
Pass to a subsequence locally uniformly, using weak lower
semicontinuity for the norms. In the integral equation the
translations and trace converge on compact sets, with large $l$
and the remote past controlled by the same exponential bounds
as in \eqref{eq:uniform-pulse-bilinear}. Thus we obtain a solution
from $-\infty$. Integration of \eqref{eq:uniform-pulse-bilinear}
from either end gives the stated limits. Spatial and velocity
smoothness follows by Fourier inversion. The force and all
its spatial derivatives are integrable in time by the trace
bound. The gliding velocity labels therefore have past limits
along characteristics, as do positions by integrability with
one time weight. Uniform convergence to $u_-$ then gives
the support statement. Repeated use of the equation on this
compact velocity support gives smoothness in time.

Finally substitute the integral equation at one unresolved
leaf at a time in fixed order, stopping when all leaves are
incoming data or there are $D+1$ leaves. A split adds one
leaf, so there are at most $2^{2D+2}$ terms, and at degree
$j$ at most $2^{2j}$ completed terms. Each internal vertex
costs at most $(C D/r)^C$ by time integration of
\eqref{eq:uniform-pulse-bilinear}, losing radius $r/D$ per
level from $2r$. Bound each leaf by $Q\epsilon$ and enlarge
$C$ in $P$ to obtain the expansion.
\end{proof}
\end{lemma}

\begin{lemma}[Elementary uniform cost of a completed prescribed impulse]
\label{lem:standing-uniform-impulse}
Put $\mathfrak e_0(q)=q$, $\mathfrak e_{j+1}(q)=\exp(\mathfrak e_j(q))$.
There is an absolute integer $C$ with the following property.
Let $D\ge3$ be an integer, let $F$ be a real mean-zero trigonometric polynomial
of degree at most $D$, and set
\[
 Q=D+\|F\|_\infty+2,\qquad L=\mathfrak e_{200}(Q^C),\qquad
 s=1+\frac1{8D},\quad \nu=1-\frac1{16D}.
\]
For functions on a circle or a circle times the line write
\[
 \|h\|_{s,A}=\sup_{\alpha}
 \frac{\|\partial^\alpha h\|_\infty}
 {A^{|\alpha|}(|\alpha|!)^s}.
\]
There is $1\le C_F\le L$ such that, for every $B\ge L^{2D}$,
there is a real whole-line solution of
\[
 p_t+wp_x+E p_w=0,\qquad
 E=-\partial_x(1-\partial_{xx})^{-1}\int p\,dw
\]
with incoming gliding profile
$\lambda(e^{ix}G_B(w)+\mathrm{c.c.})$, where
$\lambda=C_F B^{-1/D}$. The $G_B$ belong to a single bounded
finite dimensional family of compact Gevrey functions of order
$s_0=1+1/(64D)$, supported in $1/2\le |w|\le D+1$, and
$\|G_B\|_{s,L}\le L$.
Denote the incoming-to-current gliding characteristic maps by
$\Phi_t=(X_t,W_t)$ and their completed limit by $\Phi=(X,W)$.
Then the maps satisfy
\begin{align}
 \sup_t\|\Phi_t-\mathrm{Id}\|_{s,L}
       +\|\Phi-\mathrm{Id}\|_{s,L}&\le L\lambda,
       \label{eq:uniform-impulse-map}\\
 \|\Phi_t-\mathrm{Id}\|_{s,L}
       &\le L\lambda e^{-|t|^\nu/L}\quad(t\le0),
       \label{eq:uniform-impulse-past}\\
 \|\Phi_t-\Phi\|_{s,L}
       &\le L\lambda e^{-|t|^\nu/L}\quad(t\ge0),
       \label{eq:uniform-impulse-future}\\
 \|BW(\cdot,0)-F\|_{s,L}&\le L\lambda.
       \label{eq:uniform-impulse-cold}
\end{align}
The first three bounds hold also for inverse maps, compared
to the respective inverse limits. The cold estimate is for the
forward map only. The gliding distribution has
norm at most $L\lambda$, has the same past and future tail bounds
relative to its incoming and outgoing limits, and is supported in
$1/4\le |w|\le D+2$. Also
$\|\partial_x^jE(t)\|_\infty\le
 L\lambda L^j(j!)^s e^{-|t|^\nu/L}$ for every $j\ge0$.
\begin{proof}
We quantify the dependence on $D$ in the narrow frequency band of
Lemma~\ref{lem:layer-complete-impulse}. A qualitative implicit
function theorem would give no uniform estimate as $D$ increases.
All constants below are absolute and may increase.

\emph{An explicit bump and finite-order constants.}
Set $a=64D$ and
\[
 h(y)=\begin{cases}\exp(1-(1-y^2)^{-a}),& |y|<1,\\0,&|y|\ge1,
 \end{cases}\qquad \phi=h*h,\qquad A=|\widehat h|^2.
\]
The Fourier convention is that of Lemma
\ref{lem:layer-graph-harmonics}, so $\widehat\phi=A$.
Cauchy's estimate on a complex disk of radius
$c(1-|y|)/a$, followed by maximizing
$d^{-j}\exp(-c d^{-a})$, gives
\begin{equation}\label{eq:uniform-impulse-bump}
 \|h^{(j)}\|_\infty
 \le \exp(Ca^2)(Ca)^{Caj}(j!)^{1+1/a}.
\end{equation}
The same bound with changed absolute constants applies to $\phi$.
On $|y|\le c/\sqrt a$ the function $h$ is bounded below by an
absolute positive number. Since $h\ge0$ and is even, for
$|r|\le c$ this implies $A(r)\ge c/a$.
Integration by parts using \eqref{eq:uniform-impulse-bump} gives
all Schwartz seminorms of $A$ of total order at most $100D^2$
bounded by $\exp((CD)^8)$.

For clarity one may use throughout
\[
 K=\exp((CD)^{40}),\qquad R=K^4,
 \qquad \phi_c(w)=R\phi(R(w-c)).
\]
The leaf $\phi_c$ has density $e^{-ict}A(t/R)$.
Use the positive base leaf at $c=1$, positive variable leaves
at $c=-(k-1)$ for $2\le k\le D$, and a negative variable leaf
at $c=2$, always together with their reality conjugates.
Thus the positive incoming coefficient is
\begin{equation}\label{eq:uniform-impulse-family}
 G_z=\phi_1+\sum_{k=2}^D z_k\phi_{-(k-1)}
                       +\overline{z_1}\phi_2,
 \qquad z\in\mathbb C^D,\quad |z|\le1.
\end{equation}
Here $|z|$ denotes the Euclidean norm. Its supports are disjoint
and have distance at least $3/4$ from zero.

We record explicitly the uniform versions of the finite-order
bounds in the completed-pulse proof. For a resonant monomial
with $p$ positive base leaves and one variable leaf, put
$q=1,m=p+1$, or $p=2,q=-1,m=1$. Its diagonal sensitivity is
\begin{equation}\label{eq:uniform-impulse-diagonal}
 a_m R^{2p-1}+\mathcal R_m,
 \quad K^{-1}\le |a_m|\le K,
 \quad |\mathcal R_m|\le K R^{2p-2}.
\end{equation}
Here and below $p\le D-1$, except for the displayed case $p=2$.
Here is a verification of the bounds, including their dependence
on the order. In a pure tree, each screened multiplier is between
$(2D)^{-1}$ and one. The linear leaf-argument transformation has
integer entries of magnitude at most $D^2$, determinant a nonzero
integer, and inverse entries at most $(CD)^{2D}$. Consequently
integration of a polynomial weight of degree at most $2D$ against
the leaf Schwartz envelopes costs at most $\exp((CD)^{10})$.
There are at most $4^D D!$ labeled trees. For a lower bound retain
one tree, take every scaled delay in $[\delta,2\delta]$ and the
scaled root time in $[-\delta,\delta]$, where
$\delta=c/D^3$. All its leaf arguments lie in $[-c,c]$,
all delay factors are at least $\delta$, and every $A$ factor
is at least $c/a$. The integral of its product with the final
$A$ is therefore at least $\exp(-(CD)^4)$.

For the error estimate use the band decomposition in Lemma
\ref{lem:layer-complete-impulse}, with $t=Rr$,
$w=c+y/R$. A term of degree $j$ is divided by $R^{2j-1}$
before taking its gliding velocity seminorms. Pure profiles are
uniformly bounded in $r$, with $y$ derivatives bounded by
$\exp((CD)^{20})$ through order $20D^2$; their positive $r$
derivatives also have polynomial decay. Mixed profiles have the
same uniform bounds on $y$ derivatives with an extra $R^{-1}$.
Nonzero density traces have polynomially weighted $r$ bounds
by integration by parts in $y$. A mixed zero spatial profile
needs only the uniform bound, since its partner force decays.
Indeed the recursion differentiates in $y$ at most once per
vertex, multiplies by a polynomial of degree at most $2D$,
and integrates one scaled time. A mixed child retains its gain.
For two distinct pure children integrate once against
$e^{il(c-c')Rr}$; its divisor has magnitude at least $R$,
and the endpoint and differentiated pure envelope satisfy the
same bounds. No $r$ derivative bound for a mixed envelope is
needed in this induction. Products, sums and the at most $D$
integrations use only the preceding $100D^2$ seminorms, so their
total logarithmic cost is at most $(CD)^{30}$.
Multiplication by $w^{-2}$ has the same cost on these supports.
Every proper submonomial of a resonant monomial has temporal
center a nonzero integer and bandwidth at most $2D/R$.
Its time primitive therefore uses the smooth multiplier
$i/\omega$ on $|\omega|\ge1/2$ and has the same bounds.
These observations give the claimed error $K R^{2p-2}$.

The final field and graph-convection calculation in that lemma
has leading factor
\[
 -\frac{3impq}{p^2(1+m^2)}\int UV\,dt,
 \quad U=\frac{-ip}{1+p^2}(-1)^{p-1}R^{2p-2}
                e^{-ipt}A_p(t/R),\quad
 V=\frac{-iq}{1+q^2}e^{ipt}A(t/R).
\]
The pure tree formula makes $A_p$ nonnegative. The lower bound
just proved and the rational factors, all at least $D^{-C}$
in magnitude, prove \eqref{eq:uniform-impulse-diagonal}.
Since $R=K^4$, its diagonal entries are nonzero with reciprocal
magnitude at most $2K$. Time-translation covariance of the
incoming rest velocity, as proved in Lemma
\ref{lem:layer-complete-impulse}, annihilates every nonresonant
monomial. In particular the normalized leading Jacobian is
diagonal over the complex variables in
\eqref{eq:uniform-impulse-family}; as a real matrix its inverse
has Euclidean operator norm at most $2K$.

\emph{Uniform scattering and the finite polynomial inverse.}
Take $r=\exp(-(CD)^{50})R^{-2}$. Fourier integration of
\eqref{eq:uniform-impulse-bump}, after the change $\eta=R\xi$,
gives, in the norm of Lemma \ref{lem:standing-uniform-pulse},
\[
 \sup_{|z|\le1}|e^{ix}G_z+\mathrm{c.c.}|_{8r}
 \le N:=\exp((CD)^{60}).
\]
To verify the radius margin, optimized integration by parts in
\eqref{eq:uniform-impulse-bump} gives decay
$\exp(-c_a|\xi|^{1/s_0})$ with
$c_a^{-1}\le\exp(Ca^2)$; $8r R^\nu$ is smaller than $c_a/10$,
and $1/s_0>\nu$. The factor $\partial_\eta\widehat G_z$
and the polynomial weight of degree 16 cost only fixed powers
of $R,D$, already included in $N$.

Apply Lemma \ref{lem:standing-uniform-pulse} with
$\epsilon\le\lambda N$. Its trace estimate bounds the gliding
characteristic vector field $(-t,1)E(t,x+tw)$ and its derivatives
of order $j$ by
\[
 \lambda A_0^{j+1}(j!)^{1/\nu}
                e^{-|t|^\nu/A_0},\qquad
 A_0\le\exp((CD)^{80}).
\]
Here use
$\sup_{y\ge0}y^j e^{-r y^\nu}
 \le(C/r)^{j/\nu}(j!)^{1/\nu}$,
and integrate the retained temporal exponential; its moments
are bounded by the same expression with $j$ increased by two.
Since $1/\nu<s$, the Gevrey flow majorant in Lemma
\ref{lem:layer-complete-impulse} applies uniformly. Dividing
derivatives by $(j!)^s$ uses
$k!\prod_i j_i!\le j!$, so the composition majorant is
$\lambda A_1/(1-A_1(z+Y))$ with
$A_1\le\exp((CD)^{90})$ after time integration.
The reversed equation gives the inverse bounds.
The same computation, allocating $r/(10D)$ per Taylor or
Duhamel substitution, bounds the degree-$D$ characteristic
polynomial and its remainder in a norm $\|\cdot\|_{s,A_2}$ by
\[
 A_2\lambda^j\quad(1\le j\le D),\qquad
 A_2\lambda^{D+1}\quad\hbox{(remainder)},\qquad
 A_2\le\exp((CD)^{100}).
\]
The radius losses cost at most $(CD/r)^{CD^2}$, and there are
at most $(CD)^{CD}$ Taylor partitions. All these statements
hold for $\lambda\le A_2^{-2}$ after increasing $A_2$.
They include the tails and the distribution bounds, with the
same enlarged $A_2$. The support gap follows by total impulse.

Let $d_1=3$ and $d_k=k$ for $2\le k\le D$.
In the degree-$D$ incoming-label velocity polynomial, divide
mode $k$ by $\lambda^{d_k}$; call the resulting vector
$H(\lambda,z)$. Translation covariance and parity make it a
polynomial with no negative powers of $\lambda$.
At $(0,0)$ it vanishes and its real $z$ derivative is the
diagonal matrix in \eqref{eq:uniform-impulse-diagonal}.
Its coefficients and its derivatives through order two on
$|\lambda|,|z|\le1/2$ are bounded by a number
$J\le\exp((CD)^{110})$. Polynomial coefficient bounds follow
also directly from the preceding expansions: homogeneous degree
is at most $D$, so real polynomial interpolation at equally
spaced points in an inscribed cube costs at most $(CD)^{CD^2}$
by the Lagrange formula, including two derivatives.

For explicit use of the inverse theorem, put
$\rho=(100JK)^{-1}$ and $\epsilon_0=(100JK)^{-4}$.
The map
$z\mapsto z-H_z(0,0)^{-1}(H(\lambda,z)-y)$
is a contraction on $|z|\le\rho$ whenever
$|\lambda|\le\epsilon_0$ and $|y|\le\rho/(8K)$.
The derivative is at most $2KJ(\rho+\epsilon_0)<1/2$;
the value at zero is at most
$2K(J\epsilon_0+|y|)\le\rho/2$.
Choose $C_F\ge1$ by
\[
 C_F^D=1+1000JK^2(D\|F\|_\infty+1).
\]
Then $y_k=F_k\lambda^{D-d_k}/C_F^D$ satisfies this condition
for $\lambda\le1$. The solution $z=z(\lambda)$ prescribes every
nonconstant coefficient through degree $D$ to $F_k/B$.
No differentiation of the infinite nonlinear scattering map
in the parameters is involved in this inverse.

The exact nonconstant rest velocity is consequently
$F/B+O_{s,A_2}(A_2\lambda^{D+1})$.
Hamiltonian circulation gives
$\int W(x,0)\partial_xX(x,0)\,dx=0$.
Since $\partial_xX=1+O_{s,A_2}(A_2\lambda)$, this also bounds
the constant velocity coefficient by
$A_3\lambda^{D+1}$, with
$A_3\le\exp(Q^{C})$ after increasing the absolute $C$.
Multiplying the full remainder by
$B=C_F^D\lambda^{-D}$ proves
\eqref{eq:uniform-impulse-cold} with constant at most
$C_F^D A_3$.

Finally every constant and reciprocal threshold above, including
$r^{-1},N,A_2,J,K,\epsilon_0^{-1},C_F^D,A_3$, is at most
$\exp(Q^{C})$ for one absolute $C$. Enlarging that $C$ makes
$L=\mathfrak e_{200}(Q^C)$ dominate their products and fixed
powers and makes $\lambda\le L^{-1}$, when $B\ge L^{2D}$,
satisfy all smallness conditions. The bump, profile and flow
bounds then give the stated common radius, norm and tail
constants. This proves all assertions.
\end{proof}
\end{lemma}

We apply these estimates to a single wave before translating
it to the different frames. This separates the cost of sampling
from the number of translates.
\begin{lemma}[An elementary uniform cost for one shear and its release]
\label{lem:standing-uniform-shear}
There is an absolute constant $C\ge1$ with the following property.
Write $\mathcal E_0(q)=q$ and
$\mathcal E_{j+1}(q)=\exp(\mathcal E_j(q))$.
Let $D\ge3$ and $n\ge0$ be integers, put $s=1+1/(8D)$,
and let $F$ be a real mean-zero trigonometric polynomial of degree
at most $D$. Let $M\ge2$, $0<a<b$, and suppose the complex
slow component $P$ has velocity Fourier transform, with negative
Fourier sign, satisfying
\[
 \operatorname{supp}\widehat P\subset[a,b],\qquad
 \|\partial_\eta^j\widehat P\|_\infty
       \le M^{j+1}(j!)^s\quad(j\ge0).
\]
On the normalized circle use the signed screened equation
$f_t+vf_x+Ef_v=0$,
$E=-\partial_x(1-\partial_{xx})^{-1}\int f\,dv$.
Denote by $U$ the field of the solution with initial datum
\[
 f_*(x,v)=2\operatorname{Re}(e^{ix}P(v-F(x))).
\]
For $S>0$, $R\ge1$, and $0<\epsilon<1$, set
\begin{equation}\label{eq:standing-shear-budget}
 Q=10+D+n+M+a^{-1}+b+\|F\|_\infty+S+R+\epsilon^{-1},
 \qquad A=\mathcal E_{500}(Q^C).
\end{equation}
There are $B\ge4$, $d=2/\sqrt B<\epsilon$, and a Schwartz
function $P_{\rm in}$ with
$\operatorname{supp}\widehat P_{\rm in}\subset(0,\infty)$ such that
\begin{equation}\label{eq:standing-shear-input-cost}
 B+d^{-1}+\|\widehat P_{\rm in}\|_1+
 \sum_{j=0}^n\|\langle v\rangle^n
                  \partial_v^jP_{\rm in}\|_\infty\le A.
\end{equation}
The true solution $g$ from $2\operatorname{Re}(e^{ix}P_{\rm in}(v))$
and its field $E$ satisfy
\begin{align}
 \|g(d)-f_*\|_{L^1(\mathbb T\times[-R,R])}&<\epsilon,
       \label{eq:standing-shear-local}\\
 \|E(d+\cdot)-U\|_{L^2([0,S]\times\mathbb T)}
 +\int_0^S\|E(d+t)-U(t)\|_\infty\,dt&<\epsilon.
       \label{eq:standing-shear-raw}
\end{align}
Let $\Phi(t;r,z)$ be the characteristic flow of $E$ and
$\Psi(t;0,z)$ that of $U$, with positions lifted consistently
to the line, and put $S_F(x,v)=(x,v+F(x))$. Then
\begin{align}
 \sup_{\substack{x\in\mathbb R,\ |v|\le R\\0\le t\le S}}
 |\Phi(d+t;0,(x,v))-\Psi(t;0,S_F(x,v))|&<\epsilon,
       \label{eq:standing-shear-launch}\\
 \sup_{\substack{z\in\mathbb R^2\\0\le t\le S}}
 |\Phi(d+t;d,z)-\Psi(t;0,z)|&<\epsilon.
       \label{eq:standing-shear-common}
\end{align}
All constants and the tower height are independent of $D,n$ and
the other input parameters. The norm in
\eqref{eq:standing-shear-raw} is the unweighted field norm.
\begin{proof}
We track the constants in the construction of Theorem
\ref{thm:layer-shear-release}, using Lemma
\ref{lem:standing-uniform-impulse} for its completed pulse.
The large fixed height in \eqref{eq:standing-shear-budget} is
only a convenient common upper bound.

Here are quantitative majorants needed in that construction.
Increasing the absolute exponent $C$, all constants in the next
four paragraphs can be bounded by
\begin{equation}\label{eq:standing-shear-majorant}
 K=\mathcal E_{240}(Q^C).
\end{equation}
This includes inverse radii, inverse decay constants, all fixed
support enlargements, and the constants in normalized factorial
derivative bounds. It does not include powers of $B$ displayed
below. We explain the bound rather than taking uniformity in
the degree from the qualitative release theorem.

First the impulse lemma supplies its family, its inverse maps,
its smallness threshold, and its tail constants with budget
$L_0=\mathcal E_{200}(Q^C)$. In particular its velocity gap
is bounded below, its support above, and its amplitude is
$\lambda=C_F B^{-1/D}$, $1\le C_F\le L_0$.
It controls $BW(y,0)-F(y)$ by $L_0\lambda$, including
normalized Gevrey derivatives. The same bounds hold for the
partial maps, with time tails
$\lambda L_0\exp(-|\tau|^\nu/L_0)$, where $\nu>1/s$.
Use explicit Gevrey $s$ cutoffs throughout: a rescaled
$\exp(-(1-z^2)^{-1/(s-1)})$ inside $|z|<1$, followed by
integration and normalization, gives the required transitions.
Cauchy's estimate on a disk of radius a fixed multiple of
$(1-|z|)/(1+(s-1)^{-1})$ bounds their normalized derivative
constants by $\mathcal E_3(Q^C)$. Thus approaching order one
has an explicit cost.

Second Fourier inversion and integration by parts give
\begin{equation}\label{eq:standing-shear-passenger-tail}
 |P^{(j)}(u)|\le L_1^{j+1}
       \exp(-|u|^{1/s}/L_1),\qquad
 L_1\le\mathcal E_3((L_0+Q)^C).
\end{equation}
For clarity, when integrating by parts $l$ times after a
physical derivative $j$, use Cauchy's estimate for the entire
factor $\eta^j$ on a complex neighborhood of radius one of
$[a,b]$. Its derivatives cost $l!(b+1)^j$, so optimizing $l$
does not put $j$ in the decay constant. Multiplication by
polynomial weights, inverse maps on their fixed strips, and
Gevrey composition cost at most another three exponentials
of a fixed power of $L_1+Q$. For composition divide order $j$
by $(j!)^s$ and use $l!\prod_i j_i!\le j!$ for
$j_1+\cdots+j_l=j$. The remaining series is an ordinary
analytic composition majorant. Its inversion is on a fixed
smaller disk, with the reciprocal radius included in the bound.

Third the slow evolution and the polarization construction
have the same kind of quantitative bound. Indeed initial
absolute mass bounds acceleration, and the initial decaying
velocity envelope enlarged by that acceleration bounds absolute
density. Hence the force and its spatial Lipschitz constant on
$[0,S+1]$ are bounded by a fixed polynomial in the preceding
constants and $S$. The first characteristic derivatives cost
one exponential of that polynomial. Higher derivatives divided
by $(j!)^s/(j+1)^2$ have a single exponentially increasing
radius majorant. The product inequality for this sequence and
its version with one extra derivative have absolute constants
for $1\le s\le2$: cancellation of factorials reduces the sums
to $\sum(j+1)^{-2}$ and at most the total order times that sum.
This is also the majorant used in Lemma
\ref{lem:layer-slow-polarization}. In its displayed recursion
choose $C_f$, then $C_V,C_b$, then $L,Q$, and finally the
growth rate $c$, in that order. Each choice is a fixed
polynomial in earlier bounds and $1+S$, except for the one
Gronwall exponential and the final radius $Z_0e^{c(S+1)}$.
The inverse mean feedback has norm at most two once
$K\lambda<1/4$. Consequently this entire step costs at most
three further exponentials of a fixed power of the preceding
budget. Crucially, the number of choices does not grow with
the expansion index.

Fourth the forward inverse and nonlinear comparison in Lemma
\ref{lem:layer-forward-suppression} use the same budgets.
Its recursion for inverse-speed corrections requires only
multiplication by $1/w$, a spatial primitive, and the preceding
Gevrey product inequalities. The row and column estimates for
its chord operator are $C(\lambda+L^{-2})$; choose its weight
constant $L$ larger than a fixed power of the preceding bounds.
The slow kernel costs $C/(L B^\theta)$.
Interpolation and the paired-characteristic estimate of
Theorem \ref{thm:layer-two-lenses} use only the absolute mass,
absolute density, and the bounded screened kernel and its
single jump. These operations and their fixed Gronwall factors
cost at most three more exponentials. Starting from height
$200$, the stated sequence of fixed operations is bounded by
\eqref{eq:standing-shear-majorant}. This count also covers
the low solution's first time derivative and its flow
Lipschitz constants. No induction on $D$ introduces a new
exponential level.

More explicitly, let $Y\ge 10+Q$ majorize the preceding
slow component and map constants through the second step, enlarging
it to include $C_F$, the cutoff and their derivative bases.
One may take $Y=\mathcal E_{212}(Q^C)$. Write
$Y_{0}=Y$, $Y_{i+1}=\exp(Y_i^{C_2})$ with a sufficiently
large absolute $C_2$. The weighted slow component envelope and the
fast profile divided by $\lambda$ cost $Y_0^{C_2}$, also
for the slow component after the cutoff and inverse map: the
$l$ linear velocity factors at outer order $l$ cost
$(C L_1)^{C(l+1)}l!^s$ against half the decay in
\eqref{eq:standing-shear-passenger-tail}.
Mass, displacement and absolute density at slow order zero
are bounded by a fixed power of $Y_0$ since the envelope
enlargement costs at most a constant times one plus displacement.
For mean feedback the scalar multiplier before applying the
bounded spatial operators costs at most
$\int |A'(w)/w|\,dw\le Y_0^{C_2}\lambda$.
With its inverse bounded by two, $Y_1$ covers first derivatives
of the slow flow and its transported envelope. In the index-one
equation, after extracting $H$, the source and the coefficient
of the linear feedback are bounded by fixed powers of $Y_1$
by the continuity equation and the first derivatives just
bounded. Thus $Y_2$ covers $C_f$, including this Gronwall step.
The algebraic choices through the growth rate in the slow
majorant cost fixed powers of $Y_2$, so $Y_3$ covers its final
derivative base. In particular $Y_4$ covers fast-orbit
variational bounds using the resulting spatial Lipschitz
constant. The primitive and chord errors, the inverse-speed
recursion bases, and the Schur constant use fixed powers
of these bounds: the convolution sums are uniform as above,
and the Schur estimate uses at most eight derivatives of the
fast input. Choose the weight coefficient at most $Y_5$.
The final slow comparison uses the velocity derivative in
$L^1$ bounded by a power of $Y_3$ and one Gronwall exponential.
All these bounds including products are below $K$, with room
to decrease decay rates by fixed factors.

We now make the asymptotic choices quantitative. Set
\[
 H=\sqrt B,\quad \theta=(1-1/D)/2,\quad
 \kappa=\tfrac12\big(\theta+1/(2s)\big),\quad
 N=\lfloor B^\kappa\rfloor.
\]
Direct substitution gives
\begin{equation}\label{eq:standing-shear-exponent-gap}
 \min\{\kappa-\theta,\tfrac12-s\kappa\}
       \ge (10D)^{-1}.
\end{equation}
Indeed the differences from $(10D)^{-1}$ are respectively
$(19D+3)/(20D(8D+1))$ and $(19D+5)/(160D^2)$,
which are positive.
Take, for definiteness,
\begin{equation}\label{eq:standing-shear-scale}
 B=\left\lceil\exp(K^{100D^2})\right\rceil.
\end{equation}
It exceeds the impulse threshold and all the algebraic
smallness thresholds above. In particular all remainders from
the finite inverse-speed expansions are bounded by
$K B^K\exp(-B^\kappa/K)$: their geometric ratios are bounded
by $K N^s/H$, which is small by
\eqref{eq:standing-shear-exponent-gap}.
The through-pulse paired-characteristic comparison costs
$\exp(K B^\theta)$, and the forward inverse costs at most
the same factor. Thus, even after every polynomial rescaling,
the exponentially small comparisons are bounded by
\begin{equation}\label{eq:standing-shear-small-remainder}
 K B^K\exp(K B^\theta-B^\kappa/K)
       \le \exp(-B^\kappa/(2K)).
\end{equation}

Use exactly the incoming slow component $e^{iv/H}P(v)$ and the
one-sided truncation of the fast incoming pulse in Theorem
\ref{thm:layer-shear-release}. In its passive comparison cut
the incoming velocity $u$ by $\zeta(u/H)$. Its outgoing
intercept profile $f^I$ satisfies, quantitatively,
\begin{equation}\label{eq:standing-shear-passenger-error}
 \|f^I-f_*\|_1\le K\lambda+
       K\exp(-H^{1/s}/K).
\end{equation}
Indeed $X(y,u/B)-y=O(K\lambda)$ and
$BW(y,u/B)-u-F(y)=O(K\lambda(1+|u|))$.
The inverse shear has Lipschitz bound controlled by $D$ and
$\|F\|_\infty$. Pull back by the two volume preserving maps
and integrate the first derivatives of $P$, with one velocity
weight, using \eqref{eq:standing-shear-passenger-tail}.
The removed slow component tail has the second bound in
\eqref{eq:standing-shear-passenger-error}.
Its weighted Gevrey constants are covered by $K$ as above.
Its free density through $2/H$ is bounded by
$K\exp(-H^{1/s}/K)$: change position at fixed $u$, and
Fourier transform the resulting Gevrey multiplier of $u/H$.
The frequency sampled is at least $Ha$, whose inverse gap is
included in $Q$.

It is essential here to apply the forward suppression lemma,
including its homogeneous polarization, after the pulse.
Its proof bounds the \emph{weighted spatial--time $L^2$ norm}
of the field error by the exponentially small residual times
a fixed constant. Removing its weight costs
$\exp(KB^\theta)$, already included in
\eqref{eq:standing-shear-small-remainder}; its spatial
interpolation gives the integrated supremum error as well.
The polarization field differs from the field of $f^I$ by
$O(K\lambda)$ uniformly. The $L^1$ transport comparison
against the fixed slow solution transfers
\eqref{eq:standing-shear-passenger-error} to a uniform field
error, with its fixed Gronwall constant included in $K$.
The time displacement $1/H$ costs $K/H$. Consequently the
sum of the two norms in \eqref{eq:standing-shear-raw} is at most
\[
 K B^{-1/(10D)}+\exp(-B^\kappa/(2K)).
\]
The same bound, including the slow flow Lipschitz factor,
holds for \eqref{eq:standing-shear-common}. On the launch
cylinder the completed map differs from $S_F$ by
$K(1+R)(\lambda+H^{-1})$; this proves
\eqref{eq:standing-shear-launch}.
Finally the fast transported support misses $|v|\le R$ for
the chosen $B$. Its one-sided truncation leaves only the
exponentially small error there. The inverse map comparison
and the first derivatives of the slow component therefore give
\eqref{eq:standing-shear-local} with the same upper bound.
Increasing $C$ makes all these bounds smaller than $\epsilon$.

For completeness the input seminorms require no evolution
estimate. Differentiate the explicitly scaled fast coefficient
and its frequency cutoff, and the slow component $e^{iv/H}P(v)$.
Fourier inversion bounds a velocity weight of order $l$ by
the $L^1$ norm of $l$ frequency derivatives. The cutoff has
transition width comparable to $H^{-1}$; the packet is scaled
by $B$, and all unscaled derivatives have the preceding
Gevrey bounds. Leibniz' rule thus gives
\[
 \|\widehat P_{\rm in}\|_1+
 \sum_{j=0}^n\|\langle v\rangle^n
                    \partial_v^jP_{\rm in}\|_\infty
       \le (KB)^{C(n+1)^2}((n+1)!)^{Cs}.
\]
The discarded tails obey the same estimate by integration by
parts. Equations \eqref{eq:standing-shear-majorant} and
\eqref{eq:standing-shear-scale} put this, $B$, and $d^{-1}$
below $\mathcal E_{500}(Q^C)$.
\end{proof}
\end{lemma}

\begin{lemma}[Elementary sampling cost for bounded standing graphs]
\label{lem:standing-elementary-sampling}
Write $\mathcal E_j$ for $j$ compositions of the natural
exponential. On the normalized circle take the signed equation
$g_t+wg_x+Vg_w=0$, $V=-\partial_x(1-\partial_{xx})^{-1}\int g\,dw$.
Let real smooth $h$ vanish for $|w|>C_0$ and satisfy
\[
 \sup_x\left(\|h(x,\cdot)\|_\infty+
 \int (|h_x|+|h_w|)(x,w)\,dw\right)\le C_0.
\]
Denote its evolved force by $U$. For every integer $n$ sufficiently
large depending only on $C_0$, there exist $0<d<1$ and Schwartz
$G$ with negative-sign transform supported in $(0,\infty)$ and
\begin{equation}\label{eq:standing-elementary-budget}
 \|\widehat G\|_1+\sum_{j=0}^n
 \|\langle w\rangle^n G^{(j)}\|_\infty\le \mathcal E_{600}(n).
\end{equation}
For $g$ from $2\Re(e^{ix}G(w))$, at elapsed times after $d$,
all lifted paths from common labels $|w|\le n^5$ agree with
those for $h$ within $2^{-n}$ in position and velocity through
$S=4\pi n$. Also
\begin{align*}
 &\|g(d)-h\|_{L^1(|w|\le n^5)}\le 2^{-n},\\
 &\|V(d+\cdot)-U\|_{L^2(I_j\times\mathbb T)}\le C(C_0)/n
 \quad (I_j=[2\pi j,2\pi(j+1)],\ n\le j<2n).
\end{align*}

The same conclusions hold with $2^{1-n}$ in place of $2^{-n}$
for $h=H_0{\bf1}_{v_-(0,x)<w<v_+(0,x)}$ giving a periodic
standing solution $H_0{\bf1}_{v_-(t,x)<w<v_+(t,x)}$ of the same
equation with smooth separated edges. Here the height, edges and
their first spatial derivatives are bounded by $C_0$ and constants
and the threshold may depend on $C_0$.
\begin{proof}
We quantify the separated copies of
Lemma~\ref{lem:layer-separated-sampling}. Set
$X=\exp(n^6)$, $J=\lceil\exp(X)\rceil$. Below fixed powers of $X$
may depend on $C_0$ and are $J^{o(1)}$. For a fixed smooth even
cutoff $\chi$ between zero and one, one through radius one and
zero beyond two, take
\[
 \widehat p(x,\xi)={\bf1}_{\xi>0}(1-\chi(X\xi))
      \chi(\xi/X)\widehat h(x,\xi).
\]
Then $2\Re p=h_X-h_L$ where the two terms are the cutoffs
at $X$ and $1/X$. The high cutoff changes $h$ by $O(1/X)$
in $L^1$ by translation and velocity variation. Both cutoffs
are dominated by integrable velocity envelopes of bounded mass
and height, with $|h_L|\le C X^{-1}\langle w/X\rangle^{-4}$.
For $h_X$ this follows from compact support and convolution by
a rescaled Schwartz function. The first $x,w$ derivatives and
$p$ itself are bounded by $X^C\langle w\rangle^{-6}$ by six
integrations by parts and the moment bounds.

Under the target flow the passive force of $h_L$ has time
integral in spatial supremum at most $C(1+S)^C X^{-1/2}$.
Indeed its free field vanishes beyond $2/X$. Labels below
$\sqrt X$ in absolute speed cost $O(X^{-1/2})$ in mass.
Faster labels differ from free flight by $O((1+S)^C/\sqrt X)$
by integrating the spatial primitive of $U$ divided by speed,
since the acceleration is bounded by mass and the time
derivative of the primitive by the first absolute moment via
continuity. The bounded screened kernel has a single jump
and bounded derivative elsewhere. Against the bounded free
absolute density, the jump costs at most a constant times the
position error by restricting to its neighborhood.

Use $J$ equal cells with centers $x_j$, $1\le j\le J$,
and subtract the mean from the numbers
$J^{100}(4J j^2+j)$ to obtain $c_j$. All nonzero ordered
differences are distinct with separation at least $J^{100}$
also from zero, since the linear difference is recovered
modulo $4J$, then the quadratic difference gives the sum.
Mollify the step function $-c_j$ at width $J^{-6}$ to get
a smooth mean-free shear $F$. Put
$P(w)=\sum_l e^{-ix_l}p(x_l,w-c_l)$.
On each cell trimmed by $2J^{-6}$ at both ends, the data
$2\Re(e^{ix}P(w-F(x)))$ are sums of beams
\[
 2\Re(e^{i(x-x_l)}p(x_l,w-z)),\qquad z=c_l-c_j,
\]
restricted to the trimmed cell. The skipped strips have
absolute mass at most $J^{-4+o(1)}$. Each beam has mass and
absolute first moment about its drift at most $J^{-1+o(1)}$.
The diagonal sum differs from $2\Re p$ in $L^1$ by
$J^{-1+o(1)}$ by the derivative estimates. Off-diagonal
initial mass inside $|w|\le n^5$ is at most $J^{-10}$
by the velocity tails. Since the low cutoff costs at most
$C n^5/X$ on this cylinder, this gives the desired local
accuracy before approximating the shear and slow component.

Transport all beams by their combined field including the strips.
The acceleration and the velocity shift cost at most $J^2$.
Discarding relative speeds above $J^5$ costs at most $J^{-20}$
in total mass at all times. On any remaining trajectory the
impulse of all different drifts on every prefix costs at most
$J^{-80}$, excluding strips. Indeed each relative position
has speed at least $J^{100}/2$ and second derivative at most
$2J^2$. Integrate the periodic Lipschitz primitive of the
kernel divided by this speed, then integrate in source labels.
The same holds for arbitrary launches of speed at most $J^5$
assigned drift zero.

For launches of drift zero compare with the target. If the
maximum position discrepancy on these labels is $D(t)$,
the diagonal field at common positions differs from the target by
at most
\[
 C(1+S)D(t)+O(X^{-1}+J^{-1+o(1)})
 +\|\text{passive force of }h_L(t)\|_\infty .
\]
Indeed replace the weights by $2\Re p$ and discard the tails
as above. Its absolute density transported by the target is
$O(1+S)$ by the two envelopes enlarged by bounded acceleration,
so the same jump comparison applies. The target field is
$C(1+S)$ Lipschitz. Integrating velocity first, using the
different-drift impulse and the strip mass, Gronwall bounds
the full path error by $C e^{C(1+S)^2}X^{-1/2}$.
The diagonal field error is thus also below $2^{-2n}$ in
$L^2_{t,x}$ for large $n$, using the bounded passive supremum.

For $k>0$ remove $e^{-ikzt}$ from each off-diagonal density
coefficient. The remaining amplitude is bounded by $J^{-1+o(1)}$
with derivative at most $kJ^3$ by the relative moment and
acceleration bounds. In squared field norm on $I_j$, cross
terms through $k\le J^6$ sum to at most $J^{-60}$ by one
integration by parts in time with denominator at least
$kJ^{100}$ and at most $J^4$ pairs per mode. Higher modes
together cost $O(J^{-2})$ in squared norm even by total
mass $J^2$ and the $1/k$ field multiplier. In the sum of
individual squares, modes above $\sqrt J$ cost $J^{-1/2+o(1)}$
by the individual mass bounds.

Through $\sqrt J$ each amplitude differs from its free value
by at most $kJ^{-2+o(1)}$, since self impulse costs
$J^{-1+o(1)}$ and all other impulses and discarded masses
are smaller. This costs $J^{-3/2+o(1)}$ in the sum of
squared errors after the multiplier. The free amplitude has
modulus at most $J^{-1}|\widehat p(x_l,kt)|$ since the
conjugate term vanishes. This is at most $C/(Jkt)$ by
velocity variation. Summation of squares gives the asserted
$O(1/n)$ in norm including the negative modes by reality.

Finally the sheared datum has absolute mass and an integrable
velocity envelope, including its enlargement by the velocity
displacement through $S$, of size at most $J^{200}$ by the
bounds on $p,c_j$. Against this reference the jump argument
above, now using all labels, transfers any $L^1$ initial error
$\eta$ to path and field errors at most $\eta\exp(J^{210})$.
Use $\eta=\exp(-J^{220})$. By two integrations by parts in
space the shear Fourier truncation at
$D=\lceil\eta^{-3}\rceil$ costs $C J^{120}/D$ in supremum,
hence less than $\eta/2$ in data mass by the slow component derivative.
Convolve $\widehat P$ in frequency with a probability bump
of width $\eta^3$, proportional before scaling to
$\exp(-(1-y^2)^{-8D})$ on $|y|<1$, zero outside.
The resulting change in $L^1_w$ is at most
$C\eta^3\int |wP(w)|dw\le C\eta^3 J^{120}$ by Fourier inversion.
Support stays inside $[1/(2X),3X]$.

The normalized bump derivatives of order $j$ cost at most
$(CD)^{C(j+1)}j!^{1+1/(8D)}$: apply Cauchy on a disk of
radius $c(1-y^2)/D$ where the real part of the inverse power
is at least half its central value, optimize the resulting
power times exponential, and normalize using $|y|\le c/D$.
Thus the parameter $M$ in Lemma~\ref{lem:standing-uniform-shear}
can be taken at most $(D J/\eta)^C$. Use that lemma with
$R=n^5$, requested derivative order $n$, and error $2^{-3n}$.
Its common-label conclusion and raw and local bounds give
the claims by addition. Its $Q$ is at most $\mathcal E_{10}(n)$
for large $n$, so \eqref{eq:standing-shear-input-cost}
implies \eqref{eq:standing-elementary-budget}.

For the bag, convolve the initial section in velocity with a
compact smooth probability kernel of width below one. This preserves
the smooth-case bounds with an enlarged constant depending only
on $C_0$: the two derivatives before convolution are pairs of
measures of uniformly bounded total variation in velocity.
On the fixed slab $[0,4\pi n]$ the initial $L^1$ error contributes
at most a constant times that error to the field by the bounded
kernel. For the common initial bag weights, a maximal position
difference $e$ costs $O_{C_0}(e)$ by the kernel slope away from
the jump and the bounded reference absolute density in a $2e$
neighborhood of the jump. The reference force is Lipschitz, so
Gronwall controls the common-label paths and fields. For each
$n$ choose the width so the initial mass, path and field errors
are below $2^{-n}$, then apply the smooth case. Its bounds are
uniform in the width, so addition gives the stated estimates
including \eqref{eq:standing-elementary-budget}.
\end{proof}
\end{lemma}

\subsection{The full array and its initial Sobolev bound}
Choose the smooth periodic screened
force $U$ of Theorem~\ref{thm:layer-standing-waterbag} with
$H(x)=U(0,x)$, $H_3\ne0$ by \eqref{eq:standing-harmonics}.
We distinguish this reference force from the rescaled physical field $\mathcal U$ in \eqref{scales}.
\begin{theorem}[Velocity pairs, field approximation and occupied annuli]\label{thm:array-detail}
Fix an integer $m\ge5$. For $M_1$ there are data satisfying \eqref{budget}, constants
$\kappa,\beta,c,c_E,C>0$ independent of $\varepsilon$, and
$t_b\asymp\varepsilon^{-2}$ with the following properties. Put
$a=\kappa\varepsilon$, $\mathcal U(s)=a^{-2}E(t_b+s/a)$.
On an interval $I$ with $\inf I>0$, $|I|\ge\varepsilon^{-\beta}$
and $a\sup I=o(1)$, every subinterval $J\subset I$ of length $2\pi$ satisfies
\[
 \|\mathcal U\|_{L^2(J\times\mathbb T)}\le C,\quad
 |\{s\in J:|\mathcal U_3|>2c_E\}|\ge c,\quad
 |\{s\in J:|\mathcal U_3|<c_E\}|\ge c .
\]
For this fixed smooth real mean-zero $H$ and each fixed
$k\ne0$, uniformly over subintervals $J'\subset I$ of length at most $2\pi$,
\begin{align*}
 \int_{J'}|\mathcal U_k|^2\,ds&=\tfrac34|H_k|^2
                 \int_{J'}|1+e^{-iks}|^2\,ds+o(1),\\
 \sup_{\nu\in\mathbb R}\left|\int_{J'}\mathcal U_k e^{ik\nu s}\,ds\right|
 &=o(1).
\end{align*}
On every such $J$ the root mean square spatial $L^2$ distance of the
physical field from $f(x-\theta(s))$ is at least $ca^2$ for every
measurable periodic profile $f$ and measurable shift $\theta$. The physical
duration is at least $\kappa^{-1}\varepsilon^{-1-\beta}$.
The solution is smooth on every finite time interval. The same data have the following more precise description.

There is a dyadic integer $M_{\rm arr}=M_{\rm arr}(\varepsilon)$ giving width
$h=M_{\rm arr}^{-3/4}\asymp\varepsilon^{3\beta}$ and spacing
$D_0=h^{-60}$. Let $\mathcal A$ be the indices of the nonzero
coefficients $c_r=e^{i\gamma_r}$ defined by
\eqref{eq:keen-cubic-coefficients} in Lemma~\ref{lem:keen-cubic-array}
with size $M_{\rm arr}$. The pair indexed by $r$ has speeds
$rD_0+p$, $p=0,1$.
There are integers $n=n(\varepsilon)\to\infty$ and delays
$0<d=d(\varepsilon)<1$. For the internal time $\tau=hs-d$
we have $\tau(I)\subset[2\pi n,2\pi n+1/n]$. On every full
$\tau$-period $[2\pi j,2\pi(j+1)]$, $n\le j<2n$, uniformly
in $j$ and with $s=(\tau+d)/h$, we have
\begin{equation}\label{pairs}
 \mathcal U(s,x)=h^2\sum_{r\in\mathcal A}\sum_{p=0,1}
 U(\tau,x-(rD_0+p)s+\gamma_r)+o_{L^2_{\tau,x}}(1).
\end{equation}
On each $J$ this holds with $H$ in place of $U$ and error
$o_{L^2_{s,x}}(1)$. In each frame set
$z=x-(rD_0+p)s+\gamma_r$, $u=(v/a-rD_0-p)/h$.
For $0\le\tau\le4\pi n$ a fixed population of normalized physical
area at least $cah$ has $F\ge M_1(0)/2$, $|z-\pi|<2$ on lifts,
$c\le |(z-\pi,u)|\le C$ and total advance of $\arg(z-\pi-iu)$
at least $cn$. The populations are disjoint. Only the field
oscillation count is asserted to grow at a polynomial rate.

\end{theorem}
\begin{proof}
Write $M=M_{\rm arr}$ for the dyadic array size above. First hold $n$ fixed. Lemma~\ref{lem:standing-elementary-sampling}
supplies a one-sided Schwartz profile $G$ whose screened force
$V^G$ at delay $d$ approximates $U$ to $C/n$ in $L^2_{\tau,x}$
on the indicated periods. Paths starting together at $\tau=0$
on bounded labels agree to $2^{1-n}$ through $4\pi n$.
Use the incoming coefficient
\[
 P_h(w)=h\sum_r c_r\sum_{p=0,1}G((w-rD_0-p)/h).
\]
Its transform is $h^2\widehat G(h\xi)(1+e^{-i\xi})A_1(D_0\xi)$,
where $A_j(\theta)=\sum_r c_r^j e^{-ir\theta}$.
The coding in Lemma~\ref{lem:keen-cubic-array} puts one
Rudin--Shapiro factor and two Dirichlet factors in each summand
of $A_1$. It gives $h\|A_1\|_1=o(1)$ while $h^4\#\mathcal A\to3/4$.
After changing variables and integrating the mean-free part of
$|A_1|$ by a periodic primitive bounded by $C M^3$, we obtain
\[
 \|\widehat P_h\|_1\le 2h\|A_1\|_1\|\widehat G\|_1+
 C h^2M^3D_0^{-1}\|\widehat G'\|_1=o(1).
\]
Every fixed weighted seminorm costs $C_{n,j}h^{-C_j}$ since
$M^3=h^{-4}$. The exponents are independent of $n$.

Take $b$ a small fixed multiple of $\varepsilon$, $a=\lambda b$
with fixed small $\lambda>0$. For the budget $B$ of
Lemma~\ref{lem:polynomial-echo-release}, the two requirements are
$\lambda(1+\|\widehat P_h\|_1)\le c_m$ and $b^{-1}\ge C_mB^{C_m}$.
Bound the release cost by $h^{-P_0}$, increasing the exponent
once to absorb fixed-$n$ constants. Choose $\beta$ small enough
for the second inequality, $a\le h^{L(P_0)}$ in
Proposition~\ref{prop:polynomial-wave-array}, and
$a h^{-\max(65,P_0)}=o(1)$, all with strict power margins.
Dyadic rounding changes only constants.
The initial Gaussian with its cosine perturbation and smooth
velocity-compact correction in Lemma~\ref{lem:polynomial-echo-release}
is rapidly decreasing with all derivatives. Hence
Lemma~\ref{lem:deterministic-classical-flow}
gives smoothness on each finite interval. The release time
$t_b=2b^{-2}-3b^{-1/5}$ gives \eqref{eq:polynomial-echo-release}.
Use \eqref{eq:poly-array-raw} through $hs=4\pi n+2$.

\paragraph{Why the nonlinear comparison is possible.}
The total absolute mass of the signed pairs may be $O_n(h^{-2})$.
Before using orthogonality we need to know that their motion
approximates independent pair motion. Here is the key estimate
of Proposition~\ref{prop:polynomial-wave-array}. On any test path
keep the pair within $D_0/3$ of its initial speed, if present.
For all other pairs truncate at distance $h^{-20}$ from the
respective centers. Total velocity displacement is $O_n(h^{-3})$,
so the relative speed of the retained distant particles is
at least $D_0/5$. Both the screened kernel and its derivative
have bounded periodic primitives, using mollification for the
derivative. Integration along the relative position gives an
impulse or integrated slope per label of order
$D_0^{-1}+O_n(h^{-3}D_0^{-2})$. Even after the mass loss this
is $O_n(h^{58})$ in total, including the discarded Schwartz tails.

The nearby pair changes its own velocities by $O_n(h)$, since its
force is $O_n(h^2)$ for time $O_n(1/h)$. Its absolute density
and hence its force derivative are then $O_n(h^2)$ by integration
of the displaced velocity envelopes. Including the polarization
error in \eqref{eq:poly-screen-result}, with $a$ sufficiently small
as a power of $h$, gives on each prefix
\[
 A=h^{-1}\int_0^s\partial_x\mathcal U(u,X_u)\,du=O_n(1).
\]
In time $hs$ the position variation satisfies $\ddot\xi=\dot A\xi$.
The system for $(\xi,\dot\xi-A\xi)$ has rows $(A,1)$ and
$(-A^2,-A)$. Its bound on the fixed $hs$ interval gives a
Jacobian $O_n(1/h)$ in the original variables, improving the
$h^{-3}$ assumed in the polarization estimate. Comparing a
retained pair with its isolated motion now costs only $O_n(h^2 p)$
in force for position error $p$, apart from tails. Indeed this
is the absolute mass within distance $p$ of the kernel jump,
and away from the jump the bounded derivative gives the same
estimate. Gronwall in $hs$ thus controls the nonlinear error
before the sum in \eqref{eq:poly-array-raw} is taken.

\paragraph{Adding the errors in square mean.}
Write $W^h$ for the isolated pair field. Subtract from it
$h^2[B(hs,x)+B(hs,x-s)]$, where $B$ is $V^G$, $U(\cdot-d)$
or $H$, and call the result $R$. For each $k\ne0$,
$|R_k|\lesssim_n h^2/|k|$ and $|R'_k|\lesssim_n h^2$.
Indeed the isolated pair has absolute mass $O_n(h^2)$ and first
absolute moment of this order since the acceleration is $O_n(h^2)$
for time $O_n(1/h)$. Apply the screened multiplier and charge
continuity. The smooth comparison terms satisfy the same estimates.

In mode $k$ the translated sum has multiplier $A_k(kD_0s)$,
extending the definition to negative integers by the same formula.
The integral of $|A_k|^2$ over the circle is $2\pi\#\mathcal A$
in unnormalized measure. Consequently $|A_k|^2-\#\mathcal A$
has a primitive bounded by $4\pi\#\mathcal A$. Integration against
$|R_k|^2$ over any interval $J_0$ of length $l$ gives error
$O_n(h^4\#\mathcal A(1+l)/(k^2D_0))$. Summation yields
\begin{equation}\label{diagonal}
 \int_{J_0}\Big\|\sum_r R(s,\cdot-rD_0s+\gamma_r)\Big\|_2^2ds
 =\#\mathcal A\int_{J_0}\|R(s)\|_2^2ds+O_n((1+l)/D_0).
\end{equation}
For $B=V^G$ the diagonal per unit time is $O_n(h^2)$
by \eqref{eq:poly-array-pair}. For $B=U(\cdot-d)$ take $l=2\pi/h$
and multiply by $h$. The sample comparison gives a squared error
$O(n^{-2})+O_n(h^2)$ on the diagonal. This proves \eqref{pairs}
in successive limits.

On $[2\pi n,2\pi n+1/n]$ there is a point with spatial sample
error at most $C/\sqrt n$ by averaging. Continuity and smoothness
of $U$ give an interval of positive length depending on $n$ where
$\|V^G(d+\tau)-H\|_2\le C'/\sqrt n$. Its length $\Delta\tau/h$ in $s$ exceeds
$\varepsilon^{-\beta}$ for small $\varepsilon$ at fixed $n$.
Use it as $I$. Now \eqref{diagonal} gives the short comparison
with $H$. Applied to the model itself it gives the uniform norm
bound and \eqref{power}, including subintervals by restriction.
For \eqref{phase} integrate each exponential directly.
Spacing at least one gives a sum bounded by
$C_k h^2\sum_{r,p}(1+|\nu-rD_0-p|)^{-1}
=O_k(h^2\log(2/h))$ uniformly in $\nu$.

The choice of the third harmonic prevents concentration of all
the power on sets of vanishing length. For signs $u,v,z$ and
$\omega=e^{2\pi i/3}$,
\[
 ((u+\omega v+\omega^2z)/2)^3=(3uvz-u-v-z)/4 .
\]
The product term in \eqref{eq:keen-cubic-third} thus contains
three normalized Rudin--Shapiro factors. Their product has unit
$L^2$ norm by uniqueness of the three digits and bounded
supremum by \eqref{eq:keen-cubic-rs}. The other terms are small
away from the exceptional Dirichlet peaks.
The third mode of the model is $H_3(1+e^{-3is})h^2A_3(3D_0s)$.
In every period the pair factor exceeds one and falls below
$10^{-3}$ on intervals of fixed positive lengths. Counting full
fast cycles in each and applying \eqref{eq:keen-cubic-output}
gives respectively $h^2|A_3|\ge1/4$ and $h^2|A_3|\le4$
on subsets of uniformly positive measure. Chebyshev transfers
the inequalities with $c_E=|H_3|/32$. The constant modulus
$|f_3|/a^2$ lies on one side of $3c_E/2$, leaving a gap at least
$c_E/2$ on the opposite set. Parseval proves the distance bound
(and a profile outside $L^2$ gives infinite distance).

Launch the fixed-frame annulus at $\pi$ of
Theorem~\ref{thm:layer-standing-trapping} in each copy at $\tau=0$.
The two path errors $2^{1-n}+O_n(h)$ preserve the radial margins
and change the angle increment by a bounded amount by interpolation
away from zero. Distinct centers are separated by at least one in
$v/a$ and the area factor is $ah$. The displacement estimate of
Proposition~\ref{prop:polynomial-wave-array} puts the release
preimages in $|v|\le C_n a h^{-64}$. The release bound gives
$F=M_1(v)+O(ah^{-P_0})$ there, proving occupancy by transport.
Finally choose decreasing thresholds for $\varepsilon$ at each $n$
so the vanishing fixed-$n$ errors are below $1/n$, all length
conditions hold and $(4\pi n+2)a/h\le1/n$. Increasing $n$ at
these thresholds preserves the fixed $\kappa,\beta$.
\end{proof}

\begin{proof}[Conclusion of Theorem~\ref{D}]
Apply Theorem~\ref{thm:array-detail} with $H=U(0,\cdot)$.
The number of occupied frames is $2\#\mathcal A\to\infty$ since
$h^4\#\mathcal A\to3/4$ by Lemma~\ref{lem:keen-cubic-array}.
The annular bounds hold for the same labels through $2n$ internal
periods, including the observation interval since
$\tau(I)\subset[2\pi n,2\pi n+1/n]$. Their angle advance tends to
infinity with $n$. The two short-interval estimates give
\eqref{power} and \eqref{phase} with this fixed $H$.
\end{proof}
\section{Formation of one prescribed standing wave}\label{sec:single}
Fix the wave of Theorem~\ref{E} before choosing any of the physical
parameters. A phase error that cancels in the power measurement
of Section~\ref{sec:arrays} would spoil the comparison with $U_*$.
We need a field estimate on each of the last $n$ periods and a
trajectory estimate starting at $s=0$. In particular we must bound
the impulse up to every intermediate time. A small impulse over
a complete period could hide a large excursion within that period.

There are three costs. Sampling a jump consumes spatial and velocity
frequencies. Separating the fast particles from the sampled particles
requires a still larger velocity scale $B$. Finally the physical
preparation must suppress the unwanted part of the distribution
even after rescaling by $a$. We choose the sample first, recover
its shear by a quadratic interaction, and use the freedom in the
waiting time or the number of periods to pay for the last error.
\subsection{Writing a velocity shear with quadratic interactions}
A one-sided incoming coefficient by itself has little freedom
in $x$. We will displace its argument by a trigonometric polynomial
$F(x)$, using $F$ locally for the desired shear. Consider an auxiliary
packet $\sum a_p(v)e^{ipx}$ away from zero velocity and put
$D_p=1+p^2$. Its first field has primitive
$b_p(t)=\int a_p(v)e^{-ipvt}/(D_pv)\,dv$ vanishing at both ends.
The first net impulse on a resting particle is therefore zero.
The first position change is the time primitive of $b$.
Integrating its product with $\partial_x\partial_t b$ by parts
shows that the second impulse is
$\int(E_2-\partial_x(b^2)/2)\,dt$.

At $k=p+q\ne0$ the ordered density variation is
$-ik\int_0^\infty z E_{1,p}(t-z)\widehat a_q(qt+pz)\,dz$.
The time integral imposes $pv=-qu=\Omega$. The remaining integral
of $z e^{-ikuz}$ is $-1/(ku)^2$ with Abel regularization, valid
because of the gap. Adding the two orders and the trajectory term
gives the multiplier
\[
 -\frac{\mathrm i}{D_kD_pD_q}
 \left(\frac{pD_q}{u^2}+\frac{qD_p}{v^2}+\frac{kD_k}{vu}\right)
 =\frac{3\mathrm i k p^2q^2}{D_kD_pD_q\Omega^2}.
\]
For $1\le k\le D=\deg F$ use $p=3D$, $q=k-3D$ and put both
factors in a band of width $1/5$ about $\Omega=3D+k$.
Only the intended pair and its conjugate give nonzero output in
this band. Division by the displayed multiplier costs a polynomial
in $D$. Theorem~\ref{thm:cauchy-quadratic-shear} controls the
higher orders. This gives access to all the harmonics of one
shear while keeping the fast packet away from the particles to be
measured.

\begin{lemma}[Single exponential cost for the slow polarization expansion]
\label{lem:cauchy-slow-radius}
Let $R\ge10$ bound the duration $1\le S\le R$ and all initial
constants as follows. Use the normalized circle, $K=-\partial_x
(1-\partial_{xx})^{-1}$, $H=\sqrt B$, $\mu=B^{-1/2}$,
$s=6/5$, $N=\lfloor B^{1/3}\rfloor$. The real slow component
$f^I(x,v)$ is supported in $|v|\le4H$ and its mixed derivatives
of total order $i$ times $\langle v\rangle^6$ are bounded by
$R^{i+1}(i!)^s$. The real homogeneous profile $A(w)$ is supported
on $1/4\le |w|\le4$ with the same derivative bounds times $\mu$.
Use a fixed Gevrey $s$ switch $\chi(t)=\chi_0(Ht)$ zero through
$1/H$ and one from $2/H$.
For $B\ge\exp(R^C)$ with sufficiently large absolute $C$, there
is a smooth mean-free field $V$, zero through $1/H$, such that
with $\mathcal T_V$ denoting passive transport from zero,
\[
 \left\|V-\chi K\int\mathcal T_V(f^I+B A(v/B))\,dv\right\|_\infty
 \le e^{-cN}.
\]
The homogeneous field has supremum at most $\mu\exp(R^{C_1})$,
and for $j+k\le N/2$
\[
 \|\partial_t^j\partial_x^k V\|_\infty
 \le E^{1+j+k}H^j((j+k)!)^s,\qquad
 \int_0^S\|V_t\|_{C^1_x}\,dt\le E,\quad
 \|V\|_{L^\infty_t C^1_x}\le R^{C_1},
 \qquad E=\exp(R^{C_1}),
\]
with fixed $C_1$ independent of the threshold exponent $C$.
\begin{proof}
Use exactly the coefficient equations
\eqref{eq:polarization-recursion} of Lemma~\ref{lem:layer-slow-polarization}.
Write $P$ for a fixed polynomial in $R$ and $E$ for a single
exponential of such a polynomial, allowing increases finitely
often. Take the threshold last. The issue is to avoid putting
an exponential bound for $\partial_v f_0$ into a second
Gronwall exponent.

At index zero the inverted screened multiplier maps absolute
mass to bounded field and bounded density to bounded field
derivative with absolute constants, by its Neumann series.
Conservation of mass in absolute value and the shifted envelope
give $\|V_0\|_{C^1_x}\le P$ uniformly. For spatial and velocity
derivatives of $f_0$ the bound is
$P Z_b(t)^k W_k$ with $W_k=(k!)^s/(k+1)^2$ and
$Z_b(t)=P e^{Pt}$ with sufficiently large polynomials.
Indeed the force derivative of order $i\ge1$ costs the
density derivative of order $i-1$, hence $C P Z_b^{i-1}W_{i-1}$.
Use transport of the differentiated equation with weight
$\langle v\rangle^6$; the streaming commutator costs $k$
and the force products cost at most $C P k$ relative to
the bound by the factorial convolution in that lemma.
The logarithmic derivative of $Z_b^k$ absorbs these for $k\ge1$.
Order zero follows from the shift. This also bounds the
velocity derivative of $f_0$ by $E$.

We need the following linear estimate at any positive index.
Write $D_0=\partial_t+v\partial_x+V_0\partial_v$ and let
\[
 D_0 u=-W\partial_v f_0+g,\quad u(0)=0,\qquad
 W=\chi K\int u\,dv+q.
\]
Then $\|W\|_\infty+\|\langle v\rangle^6u\|_\infty
\le E(\|q\|_\infty+\|\langle v\rangle^6 g\|_\infty)$
also on all prefixes. To see this, the response of $f_0$
is the first variation of its transport under the extra
force $W$. The positional variation from any label is
bounded by $\int_0^t e^{P(t-l)}\|W(l)\|_\infty dl$
by the variational equation. Its density variation is the
negative spatial derivative of the integral of the displaced
mass to first order, i.e. the pushforward of $f^I$ times
this positional variation, by testing against smooth functions.
That pushforward has supremum bounded by $P$ times the
variation bound by the absolute density estimate. Since
$K\partial_x$ is bounded on supremum, the integral inequality
for $W$ has kernel $P e^{P(t-l)}$ and the source $g$ costs
at most $P$ times its weighted norm by transport.
Multiply by $e^{-Pt}$ before Gronwall. Having bounded $W$,
integrate the equation for $u$ once using the $E$ bound
on $\partial_v f_0$. This proves the linear estimate.

Here are details of simultaneous bounds, so that radius
losses are uniform in the series order. Put
\[
 Z=Z_* e^{ct},\qquad
 D_{rjk}=(QH)^r(LH)^j Z^{r+j+k}W_{r+j+k},\qquad
 \delta=B^{-1/8}.
\]
Choose $c$ polynomial, $Z_*,L,Q$ at most single exponential.
Bound $f_r,V_r$ by $P_f D_{rjk},P_V D_{rjk}$ respectively
with an extra factor $\delta$ for $r>0$, and $b_r$ by
$\mu P_b D_{rjk}$ for all $r$. Here $j$ counts time and
$k$ other derivatives, $m=r+j+k\le N$, with the slow component
weight as above. Constants $P_f,P_V,P_b$ are successively
large polynomials. For $j=0,k\ge1$ the field bound improves
to $C(P_f+\mu P_b/\delta)D_{r,0,k-1}$ with the same index
factor, since $K$ gains a derivative. Use the index-zero
spatial bounds already proved, taking $Z_*\gg\sup Z_b$.

At $r>0,j=k=0$ apply the linear estimate on the current prefix
with $q=\chi K\int b_r\,dw$ and
$g=-\sum_{i=1}^{r-1} V_i\partial_v f_{r-i}$.
Under the proposed bounds the sources relative to $D_{r00}$
cost at most $P(\mu+\delta^2 Z)$, using
$\sum_{i=1}^{r-1}W_iW_{r-i+1}\le C W_r$.
This last sum has no binomial multiplicities and follows
by separating $i=1$ and using factorial ratios for $i\ge2$.
Thus the estimate improves both bounds by the choice of $B$.

For $r,k>0,j=0$ differentiate the transport equation along
$D_0$. Streaming and weight terms cost $P(1+k)$ relative to
the bound. Terms with at least one spatial derivative on
the field cost at most $P m$ by the improved field bound:
the two factorial indices now sum to $m$, and one can
also use the extra-derivative convolution of
Lemma~\ref{lem:layer-slow-polarization}. Terms with no
derivative on $V_i$, $0<i<r$, cost at most $P m\delta Z$
by that convolution. The remaining term $V_r\partial_v
\partial^k f_0$ costs at most
$P m Z_b^{k+1}/Z^k$ using the sharper base bound.
Choose $Z_*\ge(\sup Z_b)^2$, then $c$ sufficiently large
polynomial to absorb all these estimates by the logarithmic
derivative $mc$. In particular no exponential coefficient
is used in $c$.

For $j>0$ use the equation for the slow component once. The streaming
term costs $C/L$ by velocity support $|v|\le5H$, with
derivatives on $v$ absorbed by $mW_{m-1}/W_m\le C$.
The force product costs $C P_V/L$ by ordinary convolution
at combined degree $m$, since a time derivative was removed.
The positive index factor is always present in at least one
factor when needed. The field equation costs $C(P_f+
\mu P_b/\delta)$ including the switch by taking $L$ large.
For $b$ the primitive with a time derivative costs $CL/Q$
times the proposed bound, and the products and the time
integral for the mean cost at most $C(1+S)P_V/Q$ times
that bound, by the same degree counting as in
\eqref{eq:polarization-recursion}. The $V_r A'$ term costs
$C P_V$ after dividing by $\mu D_{rjk}$, with the polynomial
size of $A'/\mu$ at low order included in the constant
by increasing $P_b$ and $Z_*$. Thus choose $L$ then $Q$
large. All convolutions here use
$\sum_i\binom mi W_iW_{m-i}\le C W_m$ and
$\sum_{i=1}^m\binom mi W_iW_{m-i+1}\le C m W_m$.
These estimates close by first contact as in the cited
recursion, with the linear estimate using monotonicity of
$D_{r00}$ on prefixes.

Evaluate through $\lfloor N/3\rfloor$. The geometric ratio
in that lemma is now at most $E N^s/H\le B^{-1/20}$.
Consequently the same last-index and omitted-product estimates
give $e^{-cN}$ even after fixed polynomial losses in $B$,
and transport of residuals gives the stated field error.
The evaluated $b$ costs $\mu E$ and positive indices in
$V,V_x$ are $O(E/H)$ by keeping the first ratio explicitly.
For $V_t,\partial_xV_t$ the first ratio cancels the extra
$H$, leaving $E$ by summing the factorials starting at
index one. The zero-index time variation costs $P$ by
continuity of the density of the slow component, the bounded current
and $\int|\chi'|\le C$, as in the cited proof.
\end{proof}
\end{lemma}

\begin{theorem}[All shear harmonics at quadratic order with separated temporal frequencies]
\label{thm:cauchy-quadratic-shear}
Let $F$ be a real mean-zero trigonometric polynomial of degree
at most $D\ge1$ on the normalized circle and put
$Q=2+D+\|F\|_\infty$. In the signed screened equation with
force $-\partial_x(1-\partial_{xx})^{-1}\int f\,dw$ there is a
real incoming gliding profile $\lambda A(x,w)$ supported in
$1/2<w<3$, of spatial degree at most $3D$, with zero spatial
mean, such that for $0<\lambda\le c Q^{-C}$ the gliding
scattering map $(X,W)$ from past to future satisfies
\begin{equation}\label{eq:cauchy-quadratic-shear}
 \sup_x|W(x,0)-\lambda^2 F(x)|\le C Q^C\lambda^3,\qquad
 \|(X,W)-{\rm Id}\|_{C^1}\le C Q^C\lambda .
\end{equation}
Constants are absolute. The profile has norm at most $C Q^C$
in the radius $8r$ norm of Lemma~\ref{lem:standing-uniform-pulse}
for $\nu=11/12$ and $r=c Q^{-C}$, decreasing $c$ and increasing
$C$ if necessary. In original velocity $v=Bw$ one may thus
use $\lambda=B^{-1/2}$ for every harmonic simultaneously.
\begin{proof}
Write $A=\sum_{p\ne0}a_p(w)e^{\mathrm i px}$ with conjugate
symmetry, $D_p=1+p^2$. First compute the quadratic coefficient
for any such finite smooth packet with a velocity gap.
The linear field at mode $p$ is
\[
 E_{1,p}(t)=\frac{-\mathrm i p}{D_p}
 \int a_p(v)e^{-\mathrm i pvt}\,dv .
\]
It and its primitive from the past
$b_p(t)=\int a_p(v)e^{-\mathrm i pvt}/(D_p v)\,dv$
are Schwartz. In particular the completed linear kick is zero.
For a trajectory initially at rest the first position variation
is $\int_{-\infty}^t b(s,x)\,ds$. Integrating its product with
$\partial_x E_1$ by parts in time gives the quadratic kick
\[
 \int_{\mathbb R} (E_2-\tfrac12\partial_x b^2)(t,x)\,dt .
\]
At output $k=p+q\ne0$ the density in $E_2$ from ordered
inputs $p,q$ is
\[
 -\mathrm i k\int_0^\infty z E_{1,p}(t-z)
                  \widehat a_q(qt+pz)\,dz
\]
by free transport and integration by parts in velocity.
Integrating first in $t$ sets $pv+qu=0$ with measure
$2\pi\delta(pv+qu)\,dv\,du$ and leaves $e^{-\mathrm i k u z}$.
The $z$ integral with its factor $z$ then gives $-1/(ku)^2$.
Indeed insert $e^{-\epsilon z}$ first and pass to the limit
using the gap, with absolute convergence of the original time
integral since $(t-z,qt+pz)$ has nonzero determinant.
Thus the ordered field contribution has multiplier
$-\mathrm i p/(D_k D_p u^2)$ against this measure and
$a_p(v)a_q(u)$. Adding both orders for $p\ne q$ and the
trajectory term gives, on $\Omega=pv=-qu$,
\begin{align*}
 -\frac{\mathrm i}{D_k D_p D_q}
 \left(\frac{p D_q}{u^2}+\frac{q D_p}{v^2}
                +\frac{kD_k}{vu}\right)
 &=\frac{3\mathrm i k p^2 q^2}{D_k D_p D_q\Omega^2}.
\end{align*}
The mean vanishes by spatial differentiation. Equal signed
labels cannot resonate on positive velocity support.

For each $1\le k\le D$ use $p=3D$, $q=k-3D$.
Choose a fixed nonzero real smooth Gevrey $25/24$ bump
$\chi$ supported in $(-1/10,1/10)$ and let $R_k=3D+k$.
In mode $p$ add $\chi(pv-R_k)$ and in mode $q$ put
$z_k\chi(-qu-R_k)$, adding conjugates throughout.
All supports lie in the stated gap. Distinct bands in absolute
temporal frequency are disjoint. Within a band the only
nonzero outputs are $k,-k$, since opposite copies of an
identical carrier give zero mode. The coefficient at $k$ is
therefore exactly
\[
 z_k\frac{6\pi\mathrm i k |pq|}{D_k D_p D_q}
       \int\frac{\chi(\Omega-R_k)^2}{\Omega^2}\,d\Omega .
\]
Its multiplier has reciprocal bounded by $C Q^C$,
so choose $z_k$ to produce $F_k$.

For the remainder, the rescaled bumps and their products by
one velocity factor have Fourier decay bounded by
$C Q^C\exp(-c(|\eta|/D)^{24/25})$ by optimized integration
by parts. This proves the asserted norm bound. Apply
Lemma~\ref{lem:standing-uniform-pulse} through degree two,
shrinking the smallness threshold polynomially. Trace
evaluation by one Fourier derivative and the unused exponential
weight gives each field term of degree $j=1,2$, and the
remainder with $j=3$, a bound
$C Q^C\lambda^j e^{-cr|t|^\nu}$ in $C^3_x$.
Indeed at nonzero mode $p$ the trace is taken at $(p,pt)$,
and the exponential pays for the spatial sums. Thus the
gliding vector field $(-t,1)E(t,x+tw)$ and its first two
derivatives have integrable bounds of the corresponding
orders, losing only powers of $r^{-1}$. Picard substitution
twice with Taylor remainder in its integral equation costs
$C Q^C\lambda^3$, since its integrated Lipschitz norm is
small. This justifies the expansion at rest and the global
first derivative estimate in \eqref{eq:cauchy-quadratic-shear}.
\end{proof}
\end{theorem}

\subsection{The outgoing profile and the bulk during the impulse}
The signed calculation determines the desired change of velocity.
In the physical equation the bulk responds while the kick is still
being delivered. We retain that response through the comparison
and estimate the error on trajectories with common starting labels.
\begin{proposition}[Departure estimate at a singly exponential velocity scale]
\label{prop:cauchy-uniform-departure}
Use the normalized circle, the signed screened transport and
$\mathcal B=-\partial_x(1-\partial_{xx})^{-1}\int\,dv$.
Let $R\ge10$ bound the duration $S\ge1$, the degree $D\ge1$
and supremum of a real mean-zero trigonometric shear $F$,
and $a_0^{-1},b_0,M$ where the complex slow component $P$ has
negative-sign transform supported in $[a_0,b_0]\subset(0,\infty)$
with $\|\widehat P^{(j)}\|_\infty\le M^{j+1}(j!)^{6/5}$.
For $B\ge\exp(R^C)$, $C$ sufficiently large absolute,
there is a real Schwartz incoming signal $g_0=
2\Re\sum_{k=1}^{3D}e^{ikx}G_k(v)$ with
$\operatorname{supp}\widehat G_k\subset(0,\infty)$,
\[
 \|\langle v\rangle^4g_0\|_\infty+
 \sum_{k=1}^{3D}\sum_{j=0}^8\|\partial_\eta^j\widehat G_k\|_1
 \le B^{C_0}
\]
with absolute $C_0$.
Put $d=2/\sqrt B$. If $U$ denotes the resulting field
at elapsed time $t$ after $d$, and $f$ is transported by $U$
from $2\Re(e^{ix}P(v-F(x)))$ at $t=0$, then
\begin{equation}\label{eq:cauchy-uniform-departure}
 \|U-\mathcal B f\|_{L^2([0,S];L^\infty_x)}\le B^{-1/4}.
\end{equation}
\begin{proof}
Use $H=\sqrt B$, $\mu=B^{-1/2}$, $s=6/5$, $N=\lfloor B^{1/3}\rfloor$.
Below $P_0$ denotes a polynomial in $R$, $E_0$ a single
exponential of such a polynomial, increasing finitely often.
Take $C$ last, so every such $E_0$ costs less than $B^{1/1000}$.
Call $O(e^{-cN})$ errors negligible, decreasing $c>0$ as needed.

\emph{Incoming signal and exit.}
Use the construction of Theorem~\ref{thm:layer-shear-release}
with the packet $A_*$ of Theorem~\ref{thm:cauchy-quadratic-shear}
at strength $\mu$ in place of the single harmonic.
Thus at centered time $-1/H$ start with
\[
 2\Re(e^{\mathrm i(x+v/H)}P(v))
       +B\mu A_*(x+v/H,v/B)
\]
cutting each already modulated fast positive mode
$e^{\mathrm i k H w}(A_*)_k(w)$ in the variable $w=v/B$
to zero through frequency $H/4$ and identity from $H/2$
by a fixed scaled smooth transition, with reflected conjugates.
The discarded tails are negligible even with any fixed weights
and derivatives by the bump estimate in the quadratic theorem.
The claimed polynomial input cost follows by dilation, modulation,
and Fourier inversion using fixed velocity moments and two
further derivatives for the Fourier integrals.

We specify uniformity of the gliding bounds used in that
construction. By Lemma~\ref{lem:standing-uniform-pulse} the
packet, its outgoing profile $A_+$, and its fields have
Gevrey $s$ bounds with polynomial bases and prefactor $\mu$,
the fields decaying as $\exp(-|\tau|^{11/12}/P_0)$ at fast
time $\tau$. For the gliding field $(-\tau,1)E_{\rm fast}
(\tau,x+\tau w)$ apply the exponential weight to
$\langle k,k\tau\rangle^j$ as a single power, giving
$P_0^{j+1}(j!)^{12/11}$, retaining half the decay.
The partial maps and inverse maps minus identity obey the
same Gevrey $s$ bounds with prefactor $\mu$ and polynomial
bases, with corresponding tails relative to their limits.
Indeed division of derivatives by $(j!)^s$ majorizes composition
by ordinary analytic composition, since
$l!\prod j_i!\le j!$ for $l$ positive parts of $j$.
The integrated nonlinear majorant is bounded coefficientwise
by $\mu P_0/(1-P_0(z+Y))$ in the derivative variable $z$
and map displacement majorant $Y$. Its small fixed point
is bounded by $2\mu P_0$ on a disk of inverse polynomial
radius after enlarging constants. Time reversal gives the
inverse estimate and integration on the tails gives decay.
The same argument gives $W(y,0)=O(\mu^2)$ in Gevrey norm
with polynomial bases for the completed velocity map:
subtract the linear field along the free path, whose integral
vanishes by the velocity gap. The field remainder has size
$\mu^2$ with the same bounds by the degree-one expansion
and trace estimate; the composition difference gains $\mu$
by the first derivative and map displacement. Here and below
one extra derivative is absorbed by enlarging the polynomial
base. The sharper zeroth-order error
$|BW(y,0)-F(y)|\le P_0\mu$ is \eqref{eq:cauchy-quadratic-shear}.

As in the passive calculation of Theorem~\ref{thm:layer-shear-release},
cut the slow component at $|u|\le2H$ in incoming intercept variables
using a fixed Gevrey $s$ cutoff equal to one through $H$.
The discarded tail is negligible since
$|P^{(j)}(u)|\le P_0^{j+1}\exp(-|u|^{1/s}/P_0)$ by
\eqref{eq:standing-shear-passenger-tail} with polynomial
base here: integrate by parts in the compact transform, using
the analytic factor $\eta^j$ on disks of radius one, and
optimize the integration order.
For $a=u/H$ the position map at fixed $a$ through the pulse
is $y+\tau a/H$ plus $O(P_0/H)$ in Gevrey norm with polynomial
bases. For $\tau\ge0$ use $|\tau|\le H$, the completed cold
bound just proved, Taylor expansion at $w=0$, and the decaying
map tail multiplied by $\tau$. For negative times use the past
tail. The same holds for free continuation of the completed
map through $2H$. Inversion at fixed $a$ and the reciprocal
Jacobian have polynomial Gevrey bases by the preceding analytic
majorant with small displacement. Thus the passive density
in both cases is negligible by Fourier inversion in $u$:
the cutoff multiplier in $a$ is tested at frequencies at
least $Ha_0$, giving $P_0 H\exp(-H^{1/s}/P_0)$ after
enlarging $P_0$.

Write $f^I$ for the outgoing intercept slow component obtained by
the full gliding map. It is supported in $|v|\le4H$ and
satisfies the bounds of Lemma~\ref{lem:cauchy-slow-radius}
with polynomial constants. Indeed in the inverse labels
$(Y(x,v/B),B Z(x,v/B))$ the incoming velocity differs from
$v$ by $O(P_0(1+\mu|v|))$, and its derivatives of positive
order $j$ cost $P_0^{j+1}(j!)^s\langle v\rangle$ by the
cold bound and inverse map, as in the shear-release proof.
A product of $l$ such velocity factors against slow component
decay costs $P_0^{l+1}(l!)^s$, also covering weight six.
For derivatives on the cutoff, each derivative contributes
$H^{-1}$, absorbing its associated velocity factor on support.
The composition inequality gives the assertion. Moreover
$f^I$ differs in absolute mass by at most $P_0\mu$ from
the desired shifted slow component: compare the two forward maps
with errors $P_0\mu$ in position and $P_0\mu(1+|u|)$ in
velocity and integrate the shifted slow component derivatives
against this displacement, using the decay just proved and
unit Jacobians.

In fast units, the paired path comparison through $[-H,H]$
in Theorem~\ref{thm:layer-shear-release} now costs at most
$\exp(P_0 H\sqrt\mu)$, since the absolute reference density
is at most $P_0(\mu+B^{-2})$ and the passive force defect
is bounded by $P_0 H\exp(-H^{1/s}/P_0)$.
This factor is absorbed since $H\sqrt\mu=B^{1/4}$.
Thus at centered time $t_0=1/H$ the exact data are
$f^I(x-t_0v,v)+B A_+(x-t_0v,v/B)$ up to negligible error
in supremum weighted by $\langle v\rangle^2$, by the same
endpoint comparison and polynomial derivative bounds there.

\emph{Forward comparison.}
Apply Lemma~\ref{lem:cauchy-slow-radius} through $S+1$
with the spatial mean of $A_+$. We detail the cost changes
in Lemma~\ref{lem:layer-forward-suppression}. The switch
can be removed in the field residual by comparing to free
transport on $[0,2/H]$ as there. The free velocity derivative
in absolute mass costs $P_0(1+B\mu)$, giving a Gronwall factor
at most $\exp(P_0(1+B\mu)/H)\le E_0$.
For nonzero carriers use its inverse-speed recursion through
$J=\lfloor N/8\rfloor$. The constants $L,C$ in the derivative
estimate there can be $E_0$: choose $L$ larger than twice
the derivative base of $V$, then $C$ larger than a fixed
power of $L,E_0,S$ for the time derivative and integrated
mean terms. The residual and carrier integrations by parts
are negligible since $E_0 N^s/H\le B^{-1/20}$, including
composition with the label corrections by the factorial
inequality above. Consequently the passive field defect for
the full reference under $V$ is negligible.

Use the weighted response estimate in the proof of
Lemma~\ref{lem:layer-forward-suppression} with
$\mathcal W(t)=\exp[-L_1\sqrt\mu(\sqrt{Bt}-\sqrt{Bt_0})]$.
Here all flow derivative bounds used in the chord argument
cost at most $E_0$ since $\|V_x\|_\infty\le P_0$.
The fast chord replacement uses additionally the integrated
time variation bounded by $E_0$, so its spatial operator
kernel error is at most $E_0 B\mu(t-r)$ for source time $r$.
The slow kernel costs $E_0$. Integrating the weight ratio
gives bounds $E_0/L_1^2$ and $E_0/(L_1 B^{1/4})$ respectively.
The free fast Schur bound of
Proposition~\ref{prop:layer-outgoing-stability} costs
$P_0(\mu+L_1^{-2})$ by the fixed eight derivatives of
$A_+/\mu$. Choose $L_1$ singly exponential making the total
less than $1/3$. Then $\mathcal W(S+1)^{-1}\le
\exp(E_0 B^{1/4})$, absorbed by the residual.

For precision, bootstrap the weighted $L^2_{t,x}$ field
difference at $B^{-30}\mathcal W(S+1)$ with its unweighted
integrated supremum at most one. Its spatial slope is bounded
by $P_0 B^2$ by shifted envelopes, so interpolation yields
integrated supremum at most $E_0 B^{-19}$.
True transport of the distribution difference then costs
$E_0 B^3 B^{-19}$ in supremum with velocity weight two,
using the reference derivative bounds. The nonlinear chord
term has weighted operator norm at most $E_0$ times this
last bound by the same volume preservation estimate in
Proposition~\ref{prop:layer-outgoing-stability}. Absorption
improves the bootstrap, giving negligible field difference
in $L^2_tL^\infty_x$ by interpolation.
The homogeneous field costs $\mu E_0$ and the nonzero
carrier field is negligible under $V$. The passively transported slow component
under $V$ can be transported instead under the true field
at negligible mass cost by its velocity derivative bound
$E_0$. At $t_0$ its data differ from the shifted slow component
by $P_0(\mu+t_0)$ in mass by free flight. This error remains
constant under the common flow, proving
\eqref{eq:cauchy-uniform-departure} after translating time.
\end{proof}
\end{proposition}

\begin{lemma}[A finite Fourier cutoff for the physical Cauchy kick]
\label{lem:cauchy-projected-pulse}
Let $A$ be the packet of Theorem~\ref{thm:cauchy-quadratic-shear}
for $F$ with design size $R=10+D+\|F\|_\infty$.
Set $H=\sqrt B$, $\mu=B^{-1/2}$, $J=B^{2/5}$,
$\nu=11/12$, $B\ge\exp(R^C)$, and let
$B^{-M}\le b\le B^{-10}$ for fixed $M\ge10$.
Use fast variables $(t,x,w)$, $|t|\le H$, and
$P_b=1/(\pi b(1+b^2w^2))$. There is a smooth in space,
twice continuously time differentiable mean-free force $E$
zero for $t<-3J$, with
\[
 \sum_{k\ne0}\langle k,kt\rangle^i |\partial_t^j E_k(t)|
 \le\mu P^{i+1}(i!)^{12/11} e^{-|t|^\nu/P},
 \qquad 0\le j\le2,
\]
where $P$ denotes a polynomial in $R$ which may increase.
If $f$ transports $P_b+\mu A(x+Hw,w)$ from $-H$ under $E$,
then for the projected mean-zero primitive $\mathcal P$,
\[
 \sup_{|t|\le H}\|E-\mathcal P\int f\,dw\|_\infty
 \le e^{-B^{7/20}}.
\]
The gliding maps on intercept and speed, including inverses,
differ from identity with Gevrey $6/5$ bounds
$\mu P^{i+1}(i!)^{6/5}$ at derivative order $i$ and tails
to their endpoints with the additional exponential above.
For the completed velocity $W$,
$BW(x,0)-F(x)$ has these same bounds of size $\mu$.
Thresholds may depend on $M$.
\begin{proof}
Use the gliding Fourier convention of
Lemma~\ref{lem:standing-uniform-pulse}. Write the perturbation
as $q+h$ with the linear background term
\[
 h_k(t,\xi)=-\mathrm i\int_{-H}^t E_k(s)
       G_b(\xi-ks)\,ds,\qquad G_b(u)=u b^{-2}e^{-|u|/b}.
\]
In particular $h_0=0$. With $\chi_J$ a smooth radial multiplier
one on radius $J$, zero beyond $2J$, solve
\begin{align*}
 q_k(-H,\xi)&=\chi_J(k,\xi)\mu\widehat A_k(\xi),\\
 \partial_t q_k(t,\xi)&=-\mathrm i\chi_J(k,\xi)(\xi-kt)
 \sum_{l\ne0} E_l(t)(q+h)_{k-l}(t,\xi-lt),\\
 E_k&=(1-J_{b,k}*)[q_k(t,kt)/(\mathrm i k)],\quad k\ne0,\qquad
 J_{b,k}(u)=b^{-1}e^{-|k|u/b}\sin(u/b)\quad(u\ge0).
\end{align*}
Here $E_0=0$. The last line is exactly Poisson for $q+h$
by the causal inverse in Theorem~\ref{thm:cauchy-layer-limit}.
In the second line the factor $\xi-kt$ is unchanged under the
translation of both frequencies.

We give contraction details. Use the weights $A_{m,z(t)}$
and $\omega$ in \eqref{eq:uniform-pulse-bootstrap}, with the
same decreasing radius, base $r$ inverse polynomial as in the
quadratic construction and $m=16$. Use weighted Fourier
suprema instead of the energy norms, at orders $m-6,m$
with allowed growth $1,\langle t\rangle^2$ respectively.
Include the trace norm of $q_k(t,kt)$ at order $m$ with
allowed growth $\omega(t)$ for $k\ne0$. Call the sum norm
$X$. Work with histories zero in trace before $-3J$, taking
$q$ constant there. A bound $D_0$ in $X$ implies the trace
bound $C D_0/|k|$ for $E_k$ by convolution. Indeed the
radius decreases, and comparison of the two frequency
weights at times $s,t$ costs
$C\langle k(t-s)\rangle^{16}\exp(6r|k(t-s)|^\nu)$,
absorbed by the kernel. Likewise $h$ has both profile
bounds with constant $C D_0$, since
$\int|G_b(\xi-ks)|\,ds\le2/|k|$ and the same comparison
uses $\xi-ks$.

The Duhamel contribution to the trace costs $P D_0^2$
by precisely the two frequency cases of the trace estimate
\eqref{eq:uniform-pulse-gain}: that estimate uses only
pointwise bounds on the two inputs, not their energy norms.
For the profiles put $p=(l,lt)$, $q_*=(k-l,\xi-lt)$.
Where $\langle p\rangle\le\langle q_*\rangle$, put the
output polynomial weight on $q_*$ and use
$|\xi-kt|\le C J\langle t\rangle$ on the cutoff.
The sum of the remaining field weights is bounded by
$C D_0\langle t\rangle^{-16}$; integration costs
$C J D_0^2$ for either profile. In the other region put the
weight on $p$ and use
$|\xi-kt|\le C\langle t\rangle\langle q_*\rangle$,
summing the spare low profile weights in $l$. At order
$L=m,m-6$ this costs
$C D_0^2\omega(t)\langle t\rangle^{1+L-m}$ before
integration. This proves a bilinear bound $P J D_0^2$.
The free profile costs $P\mu$ by the unused initial radius.
Since $P J\mu=o(1)$ the integral map contracts in a ball
of size $P\mu$.

Time derivatives of the force through order two have the
same bounds after decreasing the radius. Here is a way to
avoid differentiating the narrow kernel. Translate $t$ by
$\theta$ and $\xi$ by $k\theta$ simultaneously, extending
the history constantly in the remote past. The transformed
equations have the same form, with translated initial datum
and cutoff only. The translations preserve $\xi-kt$ and
the convolution variables. For $|\theta|\le1/10$ the
cutoff and its first two parameter derivatives are uniformly
bounded, supported through $3J$, and the initial derivatives
cost $P\mu$ by compact support, the bump estimates and a
smaller initial radius. The same contraction with these
multipliers, differentiated twice in the real parameter,
bounds both derivatives by $P\mu$. One may solve on the
whole time line with the same norm; uniqueness identifies
the shifts by first working at a smaller radius (the shifted
weights are controlled there by the original bounds).
This proves the asserted force estimates.

The discarded initial and source terms are exponentially
small in $L^2_{x,w}$, the latter also after time integration,
by the unused radius at frequencies beyond $J$ and the
polynomial factors $H,J$. More precisely their sum costs
$P B^C e^{-c r J^\nu}$. To pass to the density one can
also use one Fourier derivative in $\xi$. For fixed field,
$\partial_\xi h$ has the same profile estimates times
$C/b$ by the absolute kernel derivative. Differentiate the
$q$ equation in $\xi$ with field held fixed. At profile
order $m-6$ the same two cases give operator norm $P J\mu$
on that derivative, and the terms differentiating the
cutoff or bracket are bounded by the same estimates with
$1+|\xi-kt|$ replacing the bracket. Initial derivatives
are bounded as above. Difference quotients or differentiated
Picard iteration with this fixed field therefore give a
polynomial bound in $B,b^{-1}$ with the reduced radius.
The omitted terms have the stated exponential times such
a polynomial also with one Fourier derivative, hence in
physical $L^1$ by Cauchy--Schwarz. Transport of the discrepancy
from the unprojected passive solution costs only this mass.
The bounded primitive kernel and $J^\nu=B^{11/30}$ give
the claimed accuracy.

We verify that the completed kick has the screened quadratic
coefficient. In a smaller fixed fraction of the radius the
bilinear profile estimate costs $P$ without $J$, by using
the spare exponential for the derivative. The trace estimate
is unchanged. The part containing $h$ gains $b$ in this
estimate. Indeed for $k\ne0$ integrate the mean-zero kernel
$G_b$ by parts in $s$ using a decaying primitive bounded by
$C(1+|u|/b)e^{-|u|/b}$. The boundary term at $s=t$ is
multiplied by $\xi-kt$ and thus gains $b$. The remaining
time integral gains $b$ by its kernel mass and the bound
on $E'_k$. In the nonlinear source this argument applies
at the translated input because its gliding derivative
factor is the same. The resulting weighted profile source
is integrable with cost $P b\mu^2$ by retaining part of the
field decay; the integrated trace bound follows as well
by reserving another fixed radius margin for the output
trace and using decay of the source for negative times.
For $E$ itself the resolvent can be replaced by its mass
in the first two homogeneous terms at cost $P b\mu$:
the translated trace derivative bound and kernel first
moment give this estimate at a smaller radius. Its resulting
multiplier is $-\mathrm i k/(1+k^2)$.
Substitute the integral equation twice, spending fixed
radius fractions. The preceding bilinear estimates give
remainder $P(\mu^3+b\mu)$ in the field trace norm.
Removing the frequency cutoffs in the first two terms
costs $P e^{-c r J^\nu}$ by an additional radius margin.
Thus those terms are exactly the screened free field and
its second Duhamel term up to the stated error (the missing
past before $-H$ has the same negligible cost).

Finally integrate the gliding vector field
$(-t,1)E(t,x+tw)$ as in the proof of
Proposition~\ref{prop:cauchy-uniform-departure}, using the
joint frequency $\langle k,kt\rangle$ for its derivatives.
The integrated analytic majorant after division by $(i!)^{6/5}$
has polynomial bases, and Taylor expansion of the map through
second order has remainder $P^{i+1}(i!)^{6/5}\mu^3$
by the same composition inequality, reserving a fixed
radius for three further derivatives. The gap kills the
linear completed velocity and the quadratic coefficient
is $F$ by Theorem~\ref{thm:cauchy-quadratic-shear}.
This gives the asserted bounds after multiplication by $B$.
\end{proof}
\end{lemma}

\begin{lemma}[Slow physical reference with a broad homogeneous tail]
\label{lem:cauchy-dilated-polarization}
Use the normalized circle and the mean-free primitive $\mathcal P$.
Let $R\ge10$, $1\le S\le R$, $B\ge\exp(R^C)$, $H=\sqrt B$,
$\mu=1/H$, $N=\lfloor B^{1/3}\rfloor$, $s=6/5$,
$0<b\le B^{-10}$. Let $p$ be real smooth supported on
$|v|\le5B$ and suppose the derivatives of order $m$ in
$\theta,x,v$ of $\theta p(x,v/\theta)$ at $\theta=1$
are bounded by $R^{m+1}(m!)^s\langle v\rangle^{-6}$.
Let $A(w)$ be real smooth integrable, constant for $|w|<1/4$,
and suppose
\[
 \left|\int A'(w)/w\,dw+1\right|\le R\mu,\qquad
 |\partial_w^m(A'(w)/w)|\le R^{m+1}(m!)^s
 \left(b\langle bw\rangle^{-4}+\langle w\rangle^{-2}\right).
\]
Use the switch $\chi$ of Lemma~\ref{lem:cauchy-slow-radius}.
There exists a spatially mean-free smooth $V$, zero through
$t_0=1/H$, for which
\[
 \left\|V-\mathcal P\int\mathcal T_V
       (\chi(t)p+B A(v/B))\,dv\right\|_\infty\le e^{-cN}.
\]
Here $\chi$ multiplies the slow component at observation time.
With $E=\exp(R^{C_1})$ and $C$ sufficiently large relative
to absolute $C_1$,
\[
 \|V\|_{L^\infty_t C^1_x}\le R^{C_1},\quad
 \int_0^S\|V_t\|_{C^1_x}\,dt\le E,\quad
 \|\partial_t^j\partial_x^k V\|_\infty\le
 E^{j+k+1} H^j ((j+k)!)^s\quad(j+k\le N/2).
\]
Also $\|V-\chi\mathcal B\mathcal T_V p\|_\infty\le E/H$,
where $\mathcal B=-\partial_x(1-\partial_{xx})^{-1}\int dv$.
\begin{proof}
Use \eqref{eq:polarization-recursion} with slow component $f$,
field $V$ and fast correction $b_i$ at index $i$ (unrelated
to the scalar $b$). Replace the field equation by
\[
 V_i=\mathcal P\left(\chi\int f_i\,dv+\int b_i\,dw\right).
\]
Write $c=-\int A'/w$ and extract
$b_i^\perp=-(A'/w)\mathcal P V_i+d_i$.
The field is now
\[
 V_i=(1-c\mathcal P^2)^{-1}\mathcal P
      \left(\chi\int f_i\,dv+\int d_i\,dw\right).
\]
This multiplier has uniform bounded kernel and gains one
derivative in supremum, since $c$ is near one and the
multiplier is $-\mathrm i k/(k^2+c)$ at $k\ne0$.
The other equations are unchanged, with $d_0=0$.
Solve successively as in the cited recursion. All fast
corrections are zero on the inner gap and controlled in
supremum divided by
$D(w)=b\langle bw\rangle^{-4}+\langle w\rangle^{-2}$,
whose integral is uniformly bounded. The slow component retains
the weight $\langle v\rangle^6$.

Here we give the radius argument because using the full
slow component support for each time derivative would fail.
As in \eqref{eq:layer-gevrey-dilation}, at each index use
\[
 \widetilde f_i=\theta f_i(\theta t,x,v/\theta),\quad
 \widetilde V_i=\theta^2 V_i(\theta t,x),\quad
 \widetilde b_i=\theta^2 b_i(\theta t,x,w).
\]
Take derivatives at $\theta=1$. The equation for the slow components retain
their form, and the field equation uses $\chi(\theta t)$.
In the fast perpendicular recursion replace the time derivative
by $\theta^{-1}\partial_t$, and the quadratic product by
$\theta^{-2}$ times that product. In the integrated mean
equation use $\theta^{-1}$ times the product. For the former
time derivative use the exact identity
\[
 \theta^{-1}\partial_t\widetilde b_i
 =t^{-1}(\partial_\theta-2/\theta)\widetilde b_i.
\]
At $t<t_0$ the fast correction and field jets vanish;
elsewhere $1/t\le H$.
The $\theta$ derivatives of the switch have fixed Gevrey
bounds, independently of $H$.

For clarity we close the modified majorant. Write $P_0$ for
polynomials and $E_0$ for single exponentials in $R$, allowing
fixed increases. For $j$ dilation and $k$ other derivatives set
\[
 M_{ijk}=(QH)^i L^j Z(t)^{i+j+k} W_{i+j+k},
 \quad W_m=(m!)^s/(m+1)^2,\quad Z(t)=Z_* e^{c_*t}.
\]
At $i=j=0$ the base estimates of
Lemma~\ref{lem:cauchy-slow-radius} give for $f_0$ the sharper
bound $P_0 Z_b^k W_k$, $Z_b=P_0 e^{P_0t}$, since the
inverted multiplier has the same kernel bounds.
At $i+j>0$ bound slow component and field by
$P_f\delta M_{ijk},P_V\delta M_{ijk}$ with $\delta$ a
small inverse single exponential specified below.
Bound $b_i$ by $P_b M_{ijk}$ throughout. The constants
$P_f,P_V,P_b$ are successively large polynomials.
For $d_i$ the bound improves to
$P_0(1+S)(1+L)P_b M_{ijk}/Q$: the derivative term
replaces $(i,j)$ by $(i-1,j+1)$ at cost $L/Q$,
and the product has two fewer indices with one added
velocity derivative. In the fast mean the integrated product
costs $P_0 S/Q$ times the fast bound. These estimates use the
ordinary factorial convolution of the cited proof; analytic
factors $\theta^{-1},\theta^{-2}$ cost absolute constants
by taking $L$ large. Multiplication by $1/w$ on the gap and
$A'/w$ in the leading term uses the displayed weight and
$Z_*$ larger than twice the derivative base. The field
therefore gains the same one spatial derivative as in
that proof, with the extra factor $\delta$ when $i+j>0$:
a derivative on the switch costs at most $P_0/L$ relative
to the full bound before the factor $\delta$.

For $i+j>0,k=0$ use the displacement estimate of
Lemma~\ref{lem:cauchy-slow-radius} with the inverted multiplier,
which also bounds spatial derivatives of mass displacements.
In that estimate the source $g$ may be charged by
$E_0\int_0^t\|\langle v\rangle^6g(l)\|_\infty dl$
instead of its supremum, by the same Duhamel proof.
The terms with all indices on a single field or slow component
give precisely this linearized equation. The initial data
for $i=0,j>0$ cost $P_0/L$ relative to the current majorant,
and the other field sources cost
$P_0(1/L+(1+L)/Q)$. The remaining transport products have
both factors of positive index $i+j$, and cost at most
$P_0 m\delta^2 Z M_{ij0}$, $m=i+j$, by the extra-derivative
convolution (the dilation multiplicities are binomial).
Since $\int_0^t m M_{ij0}(l)\,dl\le M_{ij0}(t)/c_*$,
the linear estimate costs at most
\[
 E_0(1/L+(1+L)/Q+\delta^2\sup Z)
\]
relative to the majorant. The $E_0$ here is independent of
$\delta,L,Q$, since the linearized transport is at index zero.

For $k>0$ the spatial commutators have exactly the estimates
in the cited majorant: a derivative on any field gains one
factorial index, and undifferentiated fields with both
index groups positive cost $P_0 m\delta Z$ relative to
the proposed bound, now $m=i+j+k$. The term with all $i,j$
on the field costs $P_0 m Z_b^{k+1}/Z^k$, bounded by $P_0 m$
if $Z_*\ge(\sup Z_b)^2$. Thus take $c_*$ large polynomial,
$Z_*$ singly exponential including this slack, then $\delta$
small enough that $E_0\delta\sup Z$ is small, then $L,Q$
successively large single exponentials. These choices also
pay the initial spatial jets and strictly improve the
simultaneous bounds by the same first-contact argument.
All choices precede the threshold for $B$.

At $\theta=1$, ordinary time derivatives of $V_i,b_i$
follow from the dilation derivatives by differentiating
$\theta^{-2}$ and dividing by $t^j$ on $t\ge t_0$.
Evaluate through $\lfloor N/3\rfloor$ as in
Lemma~\ref{lem:cauchy-slow-radius}, with ratio
$E_0 N^s/H\le B^{-1/20}$. The omitted terms are negligible
in the two weighted suprema. For the fast transport residual,
velocity shifts of size $P_0/B$ preserve comparability of
$D$ and hence the uniform velocity integral. The requested
field residual follows. The first positive index in the
field costs $E_0/H$ at fixed spatial order, and its time
derivative costs $E_0$ by keeping that first ratio.
The base time variation follows by continuity and bounded
current exactly as before. Finally the integrated $d_i$
terms start at index one, and replacing $c$ by one costs
$P_0\mu$, giving the last assertion after transporting
the slow component residual.
\end{proof}
\end{lemma}

The comparison now involves two effects of the same force.
It changes the charge observed at a later time and displaces the
characteristic on which that charge is tested. We estimate the
remainder in the chord coordinates before comparing the fields.
\begin{lemma}[Small differential of the nonlinear Cauchy response, including folded chords]
\label{lem:cauchy-chord-remainder}
On the normalized $2\pi$ circle let $\mathcal P$ be the
mean-free spatial primitive with constant mode removed.
For $0<a<1/2$ write $P_a(v)=1/(\pi a(1+a^2v^2))$ and
$\mathcal R_a(V)=\mathcal P\int \mathcal T_V P_a\,dv$,
where $\mathcal T_V$ is passive transport by $x'=v,v'=V$
from zero. Let $V$ be real smooth mean free on $[0,S]$,
$V(0)=0$, and $M\ge2$ bound $S$, its uniform $C^2_{t,x}$ norm,
and the operator norm of the phase flow derivative between
any two times, uniformly in the phase point.
Then for every smooth mean-free perturbation $h$,
\[
 \| D\mathcal R_a(V)h + K_a*h\|_{L^2_{t,x}}
 \le C M^C a\log(2/a)\|h\|_{L^2_{t,x}},\qquad
 K_{a,k}(u)=a^{-2}u e^{-|k|u/a}\quad (k\ne0,\ u\ge0).
\]
The same holds with both sides weighted by any bounded
positive nonincreasing time weight. Constants are absolute.
No restriction on temporal frequencies of $h$ or global
invertibility of velocity chords is required.
\begin{proof}
Let $X_r,v_r$ be the backward path ending at $x,v$ at time
$t$, and for $s<t$ let $\Delta=t-s$, $u=(x-X_s)/\Delta$
using lifts and $J=-\partial_v X_s$. The variation formula
\eqref{eq:layer-packet-chord-kernel} with the Poisson primitive
in place of the screened operator gives the negative spatial
mean-free projection of
\[
 \int_0^t\int_{\mathbb R} P_a(v_0)J h(s,X_s)\,dv\,ds .
\]
Indeed integration by parts in source velocity differentiates
the terminal test, and the primitive cancels the spatial
derivative. At fixed $a$ the integrable tails and bounded
flow derivatives justify this calculation by cutoff.
Replacing $v_0$ in the profile by $u$ gives exactly $-K_a*h$
after projection and sign, by Fourier transformation. In fact
$J=\Delta\partial_v u$ and $u-v$ is bounded. Integrating an
antiderivative of $P_a(u)h(s,x-\Delta u)$ from $-\infty$
to $+\infty$ therefore gives the free integral even across
turning points of the map $v\mapsto u$.

Put $P=M^{C_1}$ with an absolute exponent chosen large.
On $|v|\le P$ both arguments have size at most $2P$ and
$|P_a'(\xi)|\le C a|\xi|$. Thus the difference of the two
profiles is bounded by $C aP^2$. With $|J|\le M$, integrating
against $h(s,X_s)$ costs at most $CM a P^3\|h(s)\|_2$
in spatial $L^2$: apply Cauchy--Schwarz in $v$, then use
area preservation and $|v_s|\le2P$.

On $|v|>P$, the estimates in the proof of
\eqref{eq:layer-packet-fast-flow} give
\[
 |X_r-X_0-rv_0|\le C M^C/|v|^2,\qquad
 J/\Delta=1+O(M^C/|v|).
\]
For clarity, integrate $(r-l)V(l,X_l)$ from zero to $r$
using the spatial primitive divided by $v_l$. Boundary
terms vanish by $V(0)=0$ and the factor $r-l$ at $r$.
The derivative on the reciprocal already gains $|v|^{-2}$.
Integrate the remaining mean-free primitive and its partial
time derivative once more by the same rule. For the second
estimate integrate $V_x(l,X_l)\partial_v X_l$ once in the
variation equation, using $|\partial_v X_l|+
|\partial_v v_l|\le 2M$, then integrate the resulting
velocity derivative from $s$ to $t$. All costs are polynomial
and independent of the threshold exponent $C_1$.
Thus the chord is increasing on each outer piece with
disjoint images by increasing $C_1$, and
$\Delta|v_0-u|\le C M^C/|v|^2$.
After changing to $u$ the integrand apart from translation
of $h$ is bounded by
\[
 C M^C a |u|^{-1}(1+a^2u^2)^{-2},\qquad |u|>P/2 .
\]
Its integral is at most $C M^C a\log(2/a)$. The spatial
dependence of the image cutoffs is harmless by this absolute
majorant and translation invariance. Integrate the two
operator bounds in time, using the weight ratio at most one.
\end{proof}
\end{lemma}

\begin{lemma}[A physical reference through the kick and its outgoing tail]
\label{lem:cauchy-physical-reference}
Use the design, notation and input construction of
Proposition~\ref{prop:cauchy-uniform-departure} with
$B\ge\exp(R^C)$ and fixed $M$ sufficiently large,
$B^{-M}\le a\le B^{-M/2}$. Put $N=\lfloor B^{1/3}\rfloor$,
$H=\sqrt B$, $t_0=1/H$, $\mu=B^{-1/2}$, $b=aB$.
Use centered times $[-t_0,S+t_0]$. Write
$P_a(v)=1/(\pi a(1+a^2v^2))$, $\mathcal P$ for the projected
Poisson primitive and $g_0$ for the one-sided signal prescribed
at $-t_0$. There exists a field $V$ with
\[
 \left\|V-\mathcal P\int \mathcal T_V(P_a+g_0)\,dv
                 \right\|_{L^2_t L^\infty_x}\le e^{-cN},
\]
where transport starts at $-t_0$. Through $t_0$ it is
$B^2 E(Bt,x)$ for the force of
Lemma~\ref{lem:cauchy-projected-pulse}, with a negligible
smooth cutoff to zero near the right endpoint. After $t_0$
it has the bounds of Lemma~\ref{lem:cauchy-dilated-polarization}
and satisfies
\[
 \|V-\mathcal B\mathcal T_{V,t_0}
    (2\Re(e^{\mathrm i x}P(v-F(x))))\|_{L^2_tL^\infty_x}
 \le B^{-1/3},
\]
where the latter transport starts at $t_0$.
Here $P$ is the slow component and $F$ the shear. The force
$C^2_{t,x}$ norm and all first flow derivatives are bounded
by $B^{C_0}$ with $C_0$ independent of $M$.
\begin{proof}
Write $P_0,E_0$ for polynomial and singly exponential costs
in $R$ as in Proposition~\ref{prop:cauchy-uniform-departure}.
Negligible means $O(e^{-cN})$ even after multiplying by fixed
powers of $B$ depending on $M$. Use the projected pulse with
fast velocity $w=v/B$ and fast time $\tau=Bt$. Multiplying
the fast distribution by $B$ gives precisely $P_a$ for the
background. Cut the pulse off smoothly from $\tau=H/2$ to
$H$; its discarded field and derivatives through order two
are $O(P_0\exp(-H^{11/12}/P_0))$. The gliding derivative
bounds imply polynomial ordinary flow derivatives, also
for intermediate times. Thus this change costs negligible
weighted distribution and field errors by the transport
equation using the old solution's velocity derivative
and polynomially bounded shifted envelopes. It preserves
all gliding estimates, by the same integrated field bounds.
At exit the slow flow estimates follow by Gronwall with
polynomial slope on a polynomial interval. In the pulse,
time derivatives through order two have polynomial spatial
bounds of each fixed order by the projected pulse lemma.
Further, the joint frequency estimates in its proof give
the same Gevrey bounds for $E_\tau(\tau,x+\tau w)$ in
$x,w$ as for $E(\tau,x+\tau w)$, by paying for powers of
$\langle k,k\tau\rangle$ before summation.

Use the passively transported slow component comparison of
Proposition~\ref{prop:cauchy-uniform-departure} in this field.
Its proof uses only the gliding estimates, cold kick and
tails now supplied by Lemma~\ref{lem:cauchy-projected-pulse}.
The density of the slow component throughout passage is negligible, as is
its free outgoing density through $2t_0$. Thus the field
residual through $t_0$ is negligible. At $t_0$ in intercept
coordinates $(x-t_0v,v)$ the passively transported state is,
up to negligible weighted supremum and mass errors,
\[
 f^I(x,v)+B\{P_b(w)+C(x,w)+A_+(x,w)\},\qquad
 C=P_b(Z(x,w))-P_b(w).
\]
Here $Z$ is the velocity component of the inverse gliding map,
$A_+$ is the pushforward of the incoming fast packet $\mu A_*$
by this map and $f^I$ is the outgoing slow component.
$A_+$ has support in $1/3< w<4$ and Gevrey bounds of size
$\mu$ with polynomial bases. The weighted bounds of $f^I$
in that proposition also hold after the dilation
$\theta f^I(x,v/\theta)$, including $\theta$ derivatives at
one. Indeed derivatives of the inverse label $B Z(x,v/(\theta B))$
of positive order cost $P_0^{j+1}(j!)^{6/5}\langle v\rangle$
on support, by factoring the value at zero as in that proof.
The inverse position label costs no velocity weight.
The same slow component decay and cutoff argument absorbs the
products of these factors.

We need the following tail estimate, at each total order $j$:
\[
 |\partial_{x,w}^j C|\le
 \mu P_0^{j+1}(j!)^{6/5} b\langle bw\rangle^{-4}.
\]
For bounded $w$ this follows by Taylor expansion using
$|P_b'|\le C b|w|$. For $|w|\ge5$ the inverse velocity
displacement gains $1/|w|$ even with derivatives. Along the
backward characteristic integrate the mean-free field using
its spatial primitive divided by the current speed. Boundary
terms, the partial time derivative of that primitive and
the reciprocal derivative times the primitive all have the
gain. More precisely the gliding coordinates along the orbit
are compositions of partial maps with the final inverse.
In these coordinates evaluation of the primitive and its
partial time derivative uses the joint frequency bounds above.
The reciprocal of the velocity has Gevrey bounds with a
factor $C/|w|$ by composition since the displacement is small.
Integrate the retained time decay. Finally use
$(Z-w)\int_0^1 P_b'(w+u(Z-w))\,du$ and the derivative
bounds of the rational function, using
$|P_b'|\le C b|w|\langle bw\rangle^{-4}$ and Cauchy
estimates on disks of fixed small radius.

Take a fixed Gevrey $6/5$ cutoff $\zeta$ equal to one
on $|w|\le1/4$ and zero from $1/3$ outwards. Split the
state into the slow component
\[
 p=f^I+B\zeta(w)(P_b(w)-P_b(0)+C(x,w)),
\]
the homogeneous fast part $B A(w)$ with
\[
 A=P_b-\zeta(P_b-P_b(0))+(1-\zeta)\langle C\rangle_x+
                    \langle A_+\rangle_x,
\]
and the nonzero fast part $B D(x,w)$ given by the remaining
nonconstant modes of $(1-\zeta)C+A_+$. The added central
slow component costs at most $P_0^{j+1}(j!)^{6/5} B^7 b$
in the required weighted dilation estimates since $w$ is
bounded there. For the homogeneous part use
$\int P_b'/w=-1$ and the preceding tail estimate:
the cutoff change costs $P_0 b$ and the corrections cost
$P_0\mu$ in that integral. The weighted derivative condition
on $A'/w$ follows by the same bounds. Apply
Lemma~\ref{lem:cauchy-dilated-polarization} with polynomially
enlarged design constants, taking its field from $t_0$
onwards and zero before $t_0$ in the slow comparison.

The nonconstant fast part has negligible passive density
on $[t_0,S+t_0]$ by the label expansion for nonzero carriers
in Lemma~\ref{lem:layer-forward-suppression}. Indeed on
$|w|\ge1/5$ the same primitive recursion applies with
uniform bounds on derivatives of $1/w$ and with the same
ratio $E_0 N^{6/5}/H$ as in
Proposition~\ref{prop:cauchy-uniform-departure}. Velocity
shifts are $O(P_0/B)$ there. The additional envelope
$b\langle bw\rangle^{-4}$ has bounded integral also under
these shifts. Thus the approximation errors integrate with
the same bound, and $J=\lfloor N/8\rfloor$ integrations
by parts in $w$ cost $E_0^{J+1}(J!)^{6/5}/(|m|Bt)^J$
at carrier $m\ne0$ before the density factor $B^2$.
For the central addition to $p$ its free nonconstant density
from $t_0$ to $2t_0$ is likewise negligible by integration
by parts since $Bt\ge H$.

It remains to remove the slow component switch. On $[t_0,2t_0]$
separate the full homogeneous $P_a$ from $B A$. Its field
under $V$ is $-K_a*V$ plus a term bounded in $L^2_{t,x}$
on each prefix by $B^{C_2}a\log(2/a)\|V\|_2$, by integrating
Lemma~\ref{lem:cauchy-chord-remainder} at $\theta V$,
$0\le\theta\le1$, from $t_0$. Here $C_2$ is independent of
$M$ by the slow bounds. The remaining terms in the switched
equation are only $p$ and the homogeneous $BA-P_a$.
The nonzero fast carriers were already estimated separately.
These two remaining terms have negligible
free field and velocity derivative of their free states
bounded in $L^2_x L^1_v$ and in $L^1_v L^\infty_x$ by
$P_0(1+B\mu)$, from the displayed envelopes and the free
slow component bounds. Their passive field differences from free
cost $P_0(1+B\mu)\int_{t_0}^t\|V(l)\|_2dl$ by transporting
the difference in absolute mass. This applies also with
the multiplier $\chi$ at observation time. Use the time
weight $\exp[-L(t-t_0)]$, $L$ a large polynomial multiple
of $1+B\mu$, and invert $1+K_a*$ by the explicit causal
resolvent of Theorem~\ref{thm:cauchy-layer-limit}, of
weighted norm at most two. Absorb the two errors, choosing
$M$ sufficiently large. Removing the weight costs at most
$E_0$, so $V$ is negligible there in $L^2_{t,x}$. This
makes the switched-off slow component field negligible even in
spatial supremum. The claimed residual follows.

Finally $p-f^I$ costs $P_0 B^2 b$ in mass. At $t_0$
the freely translated $f^I$ differs from the desired shifted
slow component by $P_0/H$ in mass as in the signed calculation.
These errors persist under common transport. The screened
comparison of Lemma~\ref{lem:cauchy-dilated-polarization}
and the switch removal therefore give the second claim.
\end{proof}
\end{lemma}

\begin{proposition}[Physical stability across a quadratic pulse]
\label{prop:cauchy-physical-comparison}
Under the hypotheses of Lemma~\ref{lem:cauchy-physical-reference}
increase the lower bound on the fixed $M$ if necessary.
On the normalized circle let $U=\mathcal P\int f\,dv$,
$f_t+vf_x+Uf_v=0$ from $P_a+g_0$ at $-t_0$,
with $\mathcal P$ the mean-free primitive. Then for its
physical reference $V$, $N=\lfloor B^{1/3}\rfloor$,
\[
 \|U-V\|_{L^2([-t_0,S+t_0];L^\infty_x)}
 \le e^{-cN}.
\]
In particular on $[t_0,S+t_0]$ the difference between $U$
and the screened field of the ideal sheared slow component
transported from $t_0$ by $U$ is at most $B^{-1/4}$
in the same norm. Constants may depend on fixed $M$.
\begin{proof}
The initial state is positive since $g_0$ is polynomially
bounded with four velocity weights independently of $M$,
while $P_a\ge c a^{-1}\langle v\rangle^{-2}$. Its mass
is $a^{-2}$. Classical continuation follows by bounded
acceleration, then shifted envelopes as in
Theorem~\ref{thm:cauchy-layer-limit}. Polynomial costs below
may depend on $M$ unless indicated. Use $P_0,E_0$ for
polynomial and singly exponential costs in the design size
$R$ only, absorbed by taking the threshold last as in
Proposition~\ref{prop:cauchy-uniform-departure}.

Write $f^*=\mathcal T_V(P_a+g_0)$, $h=U-V$, $e=f-f^*$.
Work successively through the pulse and after it, with the
field residual of Lemma~\ref{lem:cauchy-physical-reference}.
On an interval starting at $l$, transport under $V$ gives
\[
 h=\mathcal P\int f^*\,dv-V+
 \mathcal P\int\mathcal T_{V,l} e(l)\,dv+
 K^* h+K_e h.
\]
Here $K^*$ is the Poisson primitive response with source
$-h\partial_v f^*$, $K_e$ uses $e$ in place of $f^*$.
Use a nonincreasing positive time weight $\mathcal W$
starting at one. In weighted space-time $L^2$ the $P_a$
part of $K^*$ is $-K_a*$ plus an operator of norm at most
$B^{C_1}a\log(2/a)$ by Lemma~\ref{lem:cauchy-chord-remainder},
extending $h$ by zero before $l$. The reference flow and
$C^2$ bounds there cost fixed powers independent of $M$.
The full $1+K_a*$ has inverse norm at most two by the
causal kernel of Theorem~\ref{thm:cauchy-layer-limit} and
the weight ratio. Hence it suffices to make the signal
part of $K^*$ smaller than $1/8$; choose $M$ large to
make the background error smaller than $1/16$.

Through $t_0$ work in fast units $\tau=Bt$, $w=v/B$.
Field and field variation scale by the same constant and
time measure by a constant, so the response norm is unchanged.
The absolute density of the transported signal costs
$P_0\mu$ in these units: the isolated fast component has
bounded velocity support with height $P_0\mu$, the cut error
is negligible by its envelope, and the slow component has density
$P_0/B^2$ by the fixed-velocity spatial Jacobian estimate
in the passive comparison. For the position derivative with
respect to velocity from fast time $r$ to $\tau$ we have
$|J|\le E_0(\tau-r)$. Indeed the integral equation divided
by $\tau-r$ costs at most $2H$ times the time integral
of the force slope in Gronwall, and $H\mu=1$.
The chord formula \eqref{eq:layer-packet-chord-kernel},
with the outer operator now negative mean-free projection,
therefore has spatial $L^2$ kernel bounded by
$E_0\mu(\tau-r)$. Use Cauchy--Schwarz against the absolute
transported mass at each output point, then phase area
preservation and the source absolute density bound.
Choose $\mathcal W=\exp[-L\sqrt\mu(\tau+H)]$ with $L$
singly exponential so that $E_0/L^2<1/8$.

After $t_0$ use original units and
$\mathcal W=\exp[-L\sqrt\mu(\sqrt{Bt}-\sqrt{Bt_0})]$.
Only the signal part is left to estimate; the outgoing
change of $P_a$ belongs entirely to the background response
already inverted above. At $t_0$ the signal data in the
reference are the free translates of $f^I$ and $B A_+$
up to negligible weighted supremum errors as in
Lemma~\ref{lem:cauchy-physical-reference}. These errors cost
a negligible operator norm by the same absolute-density
bound. The slow kernel costs $E_0$ by the reference flow
derivatives on this interval. For $B A_+$ the chord argument
of Proposition~\ref{prop:cauchy-uniform-departure} applies:
the slope is polynomial in $R$, integrated time variation
at most $E_0$ and the packet has the same gap and eight
derivative bounds. The replacement error costs
$E_0 B\mu(t-r)$ and the free packet costs
$P_0(\mu+L^{-2})$ in weighted norm by the row and column
calculation of Proposition~\ref{prop:layer-outgoing-stability}.
The spatial multiplier in that calculation has merely been
replaced by another of modulus at most one. Since the weight
ratio is at most $\exp(-c L B^{1/4}(t-r)/\sqrt{S+1})$,
the first two costs integrate to $E_0/(LB^{1/4})$ and
$E_0/L^2$. Choose $L$ singly exponential as above.
Both inverse weights are bounded by $\exp(E_0 B^{1/4})$,
which is $\exp(o(N))$.

To justify nonlinear comparison on each interval, assume
$\|\langle v\rangle^2 e(l)\|_\infty\le e^{-c_0N}$,
also taking $c_0$ below the reference error exponent.
Bootstrap $\|\mathcal W h\|_2\le e^{-c_0N/2}$ on prefixes.
The unweighted norm then costs at most $e^{-c_0N/3}$.
All velocity shifts and slopes of the true field are at
most polynomial in $B$ by mass and the shifted envelope
($a^{-1}\le B^M$). Spatial interpolation gives
$\|h\|_{L^2_tL^\infty_x}\le e^{-c_0N/6}$.
The weighted velocity derivative of $f^*$ is polynomial
by the reference flow bounds and the initial fixed-order
derivatives. Transport of $e$ under $U$ with source
$-h\partial_v f^*$ gives
$\|\langle v\rangle^2e\|_\infty\le e^{-c_0N/8}$ after
polynomial losses. The nonlinear chord term then has
weighted norm bounded by a polynomial times this last
quantity times $\|\mathcal W h\|_2$, by phase area
preservation, Cauchy--Schwarz with the integrable inverse
velocity weight and the reference Jacobian bound.
The initial and residual terms cost at most a polynomial
times $e^{-c_0N}$. Inverting and absorbing improves the
bootstrap. At the first start the discrepancy is zero;
decrease $c_0$ once for the second interval. This proves
the field assertion. Finally the slow component transported
under $V$ from $t_0$ has polynomial velocity derivative
in absolute mass by the slow flow bounds. Changing its
transport to $U$ thus has negligible mass cost, giving
the last conclusion.
\end{proof}
\end{proposition}

\subsection{Releasing several spatial harmonics}
The quadratic construction uses several distinct centers. The
Cauchy preparation must realize them at a common release time,
without adding lower order charge at earlier observations.
\begin{lemma}[Simultaneous inversion at distinct echo centers]
\label{lem:cauchy-multiple-grid}
Let $Q_\pm=(1\pm iv)^{-8}$ and $0<r\le1$. Use positive
indices $(k,d)$ with $1\le d\le2k$, and inputs $(k+1,d)$,
including their negative conjugates. Write $\tau=e/\ell$ for
an input $(\ell,e)$. Define $\mathcal P(A)$ by summing
\eqref{eq:echo-grid-product} over nonempty signed input words
and $b=\pm1$ with
\[
 k=b+\sum\ell_i,\quad d=\sum e_i,\quad
 \tau_1\le\cdots\le\tau_s<d/k,\qquad
 H_i=-b\tau_i-\sum_{j<i}\ell_j(\tau_i-\tau_j).
\]
Thus the summand is $Q_b\prod_i(-\mathrm i H_i A_{\ell_i,e_i})$
divided by the product of factorials of time multiplicities.
Use the norm
$\|A\|_r=\sum_{\ell>0,e}e^{r\ell}\|\widehat A_{\ell,e}\|_1/(2\pi)$
with negative Fourier sign, and similarly for indices.
Assume the target coefficients $W$ are supported at $d=2k$, have finite
exponentially weighted Schwartz seminorms at radius $r$,
and $\|W/Q_-\|_r\le c r^4$ for small absolute $c$.
Then $\mathcal P(A)=W$ on all indices has a solution supported
on inputs $\tau\ge1$ with $\|A\|_r\le C\|W/Q_-\|_r$.
It has all weighted Schwartz seminorms at every smaller radius.

For $0<\gamma\le1$, if $c$ is sufficiently small depending on
$\gamma$, the differential at this solution has a right inverse
on indices $d/k\ge\gamma$, extended by zero below that cutoff.
Inputs can be taken at $\tau\ge\gamma/2$, with
$\|U\|_{r'}\le C_\gamma\|G/Q_-\|_{r'}$ for right side $G$ and
$r/2\le r'\le r$, preserving Schwartz regularity with an
arbitrarily small radius loss.
\begin{proof}
For one letter strict ordering forces $b=-1$, giving
$\mathcal D A=-\mathrm i Q_- d A_{k+1,d}/(k+1)$ as in
Lemma~\ref{lem:echo-grid-inverse}. For a word put
$N_-=\sum_{\ell_i<0}|\ell_i|$. The piecewise linear function
\[
 H(t)=-bt-\sum_i\ell_i(t-\tau_i)_+
\]
vanishes at $0,d/k$ and equals $H_i$ at $\tau_i$.
It is bounded above by $2(1+N_-)$, and below by $-2N_-$
by subtracting the convex contributions of the negative labels
and using concavity between endpoints. Thus the brackets
cost at most $[2(1+N_-)]^s$. For output weight at radius
$u\in[r/2,r]$, relative to the product of input weights,
one gains $e^{-2uN_-}$ up to an absolute constant. This pays
for all brackets at cost $s!(C/r)^s$. After this bound the
summand is symmetric apart from time ordering. Summing over
ordered centers with the tie factorials costs $1/s!$ times
the unrestricted sum, since each ordering of a multiset of
centers gives the same unrestricted product sum.
The velocity Fourier integral norm is an algebra, and
$Q_+/Q_-$ has bounded multiplier norm there by expanding
$(-1+2/(1+iv))^8$ into a constant and integrable transforms.

Inverting the diagonal on indices $d/k\ge\gamma$ costs at most
$C/\gamma$ after division by $Q_-$. Consequently the nonlinear
part after inversion has norm bounded by
\[
 (C/\gamma)\sum_{s\ge2}(C\|A\|_u/r)^s
\]
and its difference bound follows by marking one insertion.
With only inputs at $\tau\ge1$ every output has $d>k$,
so inverse inputs have $d/(k+1)\ge1$ by integrality.
The equation $A=\mathcal D^{-1}(W-(\mathcal P-\mathcal D)(A))$
contracts on the stated small ball there. For the differential,
first invert the diagonal and then use the Neumann series.
Every nondiagonal word has at least one base letter so again
outputs only $d>k$ even for an earlier variation. The initially
inverted indices have input times at least $\gamma/2$. This proves
the asserted support and estimates including the zero indices.

For regularity one can iterate the contraction from zero.
Differentiate in $v$ under the product estimates, putting
$v^m$ on a single differentiated factor. At order zero the
weight may always go on the first insertion (on the variation for
the linear equation). At order $j>0$ the terms with all
derivatives on one input have the same marked contraction
constant, with the weight placed there. The rest use lower
derivatives and bounded Fourier measure norms of derivatives
of the rational ratio, by the same expansion. Polynomial
factors in word length for fixed $j$ preserve convergence.
This inductively bounds all weighted differentiated iterates
in the Fourier integral norm. Uniform bounds for one further
derivative and weight give compactness on each label in each
Schwartz seminorm, and the undifferentiated limit identifies
the result. For the linear equation terms differentiating
the base use its established bounds at the working radius
(or first reduce the radius). Polynomial weights from
division by $Q_-$ are harmless on the prescribed Schwartz data.
\end{proof}
\end{lemma}

\begin{theorem}[Independent harmonic preparation over a Cauchy background]
\label{thm:cauchy-multiple-release}
On the normalized $2\pi$ circle let $P=1/(\pi(1+v^2))$,
$\sigma\ge5$ an integer, $K\ge1$ an integer and
\[
 g_0(x,w)=2\Re\sum_{k=1}^K e^{\mathrm i kx}G_k(w),\qquad
 B=1+\sum_{k=1}^K\sum_{j=0}^8\|\partial_\eta^j\widehat G_k\|_1 ,
\]
where $G_k$ are Schwartz and $\widehat G_k(\eta)=
\int e^{-\mathrm i\eta w}G_k(w)\,dw$ vanishes for $\eta\le0$.
There are $c_\sigma>0,C_\sigma<\infty$ such that whenever
$0<\varepsilon<c_\sigma$ and
\[
 0<a\le c_\sigma\varepsilon K^{-C_\sigma}/B ,
\]
there exist smooth positive solutions of
$F_t+vF_x+EF_v=0$, $E_x=\int F\,dv-1$, $\langle E\rangle=0$
with $\langle F(0)\rangle_x=P$,
$\|\langle v\rangle^2(F(0)-P)\|_{H^\sigma}\le\varepsilon$
and release times $2L\to\infty$. For fixed parameters their
released probability measures converge weakly to
\[
 P(v)+a g_0(x,v/a).
\]
On any prescribed finite physical interval after release
the fields converge uniformly to the physical field from
this last datum, and lifted paths from common phase points
converge uniformly. There is no bound on the required waiting
time. For fixed profiles, fixed $S$ and $a\to0$, choosing $L$
sufficiently large gives convergence of
$a^{-2}E(2L+s/a)$ in $L^1([0,S];L^\infty_x)$ to the signed
screened field from $g_0$ with multiplier $-\partial_x
(1-\partial_{xx})^{-1}$ on the velocity integral.
\begin{proof}
Use the initial pump $P+\beta\sum_{b=\pm1}e^{\mathrm i bx}Q_b$
of Theorem~\ref{thm:echo-incoming-layer}, $\beta=c'_\sigma
\varepsilon$ paying half the budget, and $r=1/K$.
Set $W_{k,2k}=aG_k(v/a)/\beta$, zero elsewhere. The norm
of $W/Q_-$ at radius $r$ costs $CaB/\beta$ by dilation
and the polynomial reciprocal. The desired physical release
density is positive for small constants by the same weighted
Fourier bounds. Solve Lemma~\ref{lem:cauchy-multiple-grid}
for the leading array. Write
$A_{\ell,e}=\int f_{\ell,e}(u)e^{\mathrm i\ell uv}\,du$;
the integrated absolute profile norm equals the Fourier
integral norm of $A$. In particular the leading smallness
can be made any prescribed fixed power of $r$, times an
arbitrarily small constant, by choosing $C_\sigma,c_\sigma$.

We detail changes to the grid expansion because leading
centers now vary and can accumulate at release.
Use \eqref{eq:grid-prescribed-field} with $z=L^{-1/2}$,
a polynomial $f(z)$ of fixed degree $N>2(\sigma+5)+2$
and only labels $|\ell|\le L^{1/4}$. Inputs have centers
$\gamma\le e/\ell\le2-1/|\ell|$ with a fixed $\gamma>0$
specified below. Hence the field is compactly supported
inside $(0,2L)$, including its offset cutoffs.
For coefficients of $f$ with all weighted Schwartz seminorms
at a common radius $u$ between $r/2$ and $r$, the density
expansion of Proposition~\ref{prop:echo-grid-prescribed-expansion}
holds through order $N$ with remainder $O(z^{N+1})$ on
$[0,2L]$ in each fixed differentiated profile sum at any
smaller positive radius comparable to $r$. Use the same
tie domains and brackets, with unrestricted defects, pump
prefactor $\beta$ in place of $z$, and retain output indices
$\gamma\le d/k\le2$. Here and below constants in the
remainder may depend on all the fixed profiles and $a$.

Indeed the ordered majorant \eqref{eq:grid-ordered-majorant}
for exact words, its time differentiation by scaling all
times, and holomorphic identification with transport use
only integrated smallness and a lower bound on pulse time.
The exponential margin absorbing $N_-$ costs $(C/r)^s s!$
at word length $s$, and the time simplex cancels the factorial.
For holomorphic transport choose a complex position tube of
radius $c r$ and use one spatial derivative at cost $C/r$.
All positive degree profiles can be made small on a sufficiently
small auxiliary disk in $z$. The exact series can thus be
truncated at total absolute label $M\log L$ to arbitrary
algebraic accuracy by choosing $M$ large, including all
fixed time derivatives. The rational separation and off-center
bounds in that proof now apply verbatim, including the last
tie restriction when $c_s=d/k$.

For the infinite coefficient sums replace the common-center
bound \eqref{eq:grid-base-cancellation} by
$|H_i|\le2(1+N_-)$ from the proof of
Lemma~\ref{lem:cauchy-multiple-grid}, valid also for $b=0$
and last-center equality. This again costs $(C/r)^s s!$
after the negative label margin. Keep the offset integrations
ordered within each tie. After absolute majorization, summing
over the labels and offsets on these domains supplies $1/s!$:
order the pairs (center, offset) lexicographically in the
unrestricted product measure. The last cutoff can be dropped
for this upper bound. At any fixed order only finitely many
insertions require a higher coefficient or a factor $V_i$ from
\eqref{eq:grid-scaled-brackets}. Their powers of $x$ and offsets
are bounded using $|x|\le|w|+\sum|\ell_i u_i|$ and the
exponential initial Fourier tail. Sum over all marked
placements before sorting. Fixed derivatives translate the
offsets by $c_i h/d$ when $x$ changes by $h$, as in that
proof, keeping the Fourier argument and all order restrictions
fixed. Thus only polynomial factors in length, label moments
and finitely many higher profile norms are lost. The same
argument controls Taylor remainders on the truncated words:
for $|x|\le L^{1/2}$ unexpanded $V_i/L=o(1)$ uniformly,
and outside this range the Fourier tail absorbs the crude
logarithmic word bounds. Removing offset cutoffs uses extra
moments, and restoring the infinite label sums uses the
reserved radius. This proves the claimed expansion with no
finite defect hypothesis. At each of finitely many radius
losses take the margin a fixed fraction of $r$ depending
only on $N$. Geometric smallness then needs only a fixed
power of $r$; constants for fixed derivatives and moments
outside the geometric ratio need merely be finite.

The background starts at $z^2$ since $H_1=0$ for $b=0$.
At order zero the leading pump has symbol $\beta W$ by
strict causality and symmetrization of ties. Its density
at $(k,2k)$ is $a^2\widehat G_k(ak(t-2L))$, identically
zero through release. At each subsequent order $j$ the
newest profile enters by $\beta\,d\mathcal P(A)$ since a
last insertion at observation has $H_s=0$. Cancel the known coefficient
of $\rho_k-\mathrm i k E_k$ on all indices using the differential
inverse of Lemma~\ref{lem:cauchy-multiple-grid}. Field
subtraction uses order $j-2$ and the rescaled offset $x/k$,
costing only polynomial label moments. Known profiles at
step $j$ have centers at least $2^{1-j}$ by induction,
since the last center never exceeds the output time.
Thus all inputs have centers at least $2^{-N}$, so one
can use $\gamma=2^{-N}$ throughout for the expansion.
Start with the leading coefficients at a radius just below
$r$ and spend finitely many margins down to $r/2$.
The higher coefficients may be arbitrarily large at fixed
parameters. This is why division by $\beta$ in these steps
does not affect the leading threshold.

Apply Lemma~\ref{lem:echo-chord-control} at $\lambda=r/32$,
$m=\sigma+4$, to the opposite discrepancy. Its smallness
threshold can be taken a fixed power of $r$ times an absolute
constant. In its tree estimates each derivative count $p$
costs $(2/\lambda)^p$ with sum of counts at most the number
of edges, the Jacobian label sum costs $C/\lambda$, and the
two exterior sums after spatial averaging cost at most
$C/\lambda^2$. The chord contraction itself uses just one
spatial derivative. Thus each order $s\ge1$ in the order-zero
error operator is bounded by $(C\lambda^{-6}\eta_0)^s$,
enlarging the absolute constant. The leading array meets this
condition by the chosen power, and higher terms vanish as
$L\to\infty$. All other constants may depend on the fixed
parameters. The correction is $O(L^{m+1}z^{N+1})=o(1)$
with four velocity weights and $\sigma$ derivatives, preserving
positivity, exact average and the allotted norm. Prescribed
transport now gives the true solution to release.

For weak convergence test a fixed spatial mode $k\ge0$
and velocity frequency $\xi$ at $2L$. In the exact words
replace the terminal frequency $2kL$ by $2kL+\xi$.
The ordered bound still holds with $1+|\xi|$ added inside
the bracket bound, by the forward and backward expressions.
For fixed $\xi$ this costs a fixed prefactor by
$x^s\le s!e^x$ after scaling by the radius, so the same
geometric tail applies (for $k=0$ use $\sum|\ell_i|=2N_-$).
For fixed words only $d=2k$ survives, by Fourier decay.
All centers are strictly earlier, so the limits are the
Fourier transforms at $\xi$ of the same leading symbols.
At $k=0$ nonempty words with $d=0$ have $H_s=0$ and only
the free background remains. The correction vanishes in
absolute mass. Tightness follows from the velocity shift
$O(1/L)$ and the initial envelopes. This proves the asserted
weak limit, with negative modes given by reality.

The compactness and uniqueness argument after
\eqref{eq:incoming-coarse}, including time smoothness by
dilation, now applies to this smooth limit with the same
uniform velocity envelopes. Uniform field convergence gives
the path assertion by the limiting Lipschitz bound. Finally
apply Theorem~\ref{thm:cauchy-layer-limit} for fixed profiles,
choosing $L$ after all other parameters.
\end{proof}
\end{theorem}

\subsection{Sampling a discontinuous distribution}
Proposition~\ref{prop:standing-polynomial-sampling} constructs
$f_0=2\Re(e^{ix}P_0(w-F(x)))$ with $\widehat P_0$ supported
in a compact positive interval. The degree, height, inverse
lower frequency and upper frequency cost powers of $n$.
The accuracy $n^{-20}$ in $L^1$ holds only on $|w|\le n^5$.
Indeed the integral of $f_0$ in velocity is zero, whereas that
of the bag has a definite sign. Here is how to encode the spatial variable. Let $p(x,w)$ be the
positive velocity-frequency part of the initial bag after smooth
cutoffs at $1/X$ and $X$, with $X=n^{100}$. Its real part doubled
recovers the bag up to an $O(1/X)$ mass error from the jump
and a broad low frequency term of height $O(1/X)$. Divide the
circle into $J$ cells centered at $x_j$ and set, before smoothing,
\[
 P_0(w)=\sum_l e^{-ix_l}p(x_l,w-c_l),\qquad
 F(x)=-c_j\quad\text{in cell }j .
\]
The $l=j$ term gives $e^{i(x-x_j)}p(x_j,w)$ as desired.
Choose $c_j$ by centering $J^{100}(4Jj^2+j)$. The nonzero
differences $c_l-c_j$ have separation at least $J^{100}$,
since reduction modulo $4J$ first recovers $l-j$ and then the
quadratic part determines $l+j$. The other terms thus have
large relative speed. Integrating a bounded periodic primitive of
the screened kernel along a relative trajectory gains the inverse
speed. For the broad low frequency term separate velocities within
$\sqrt X$ of the test velocity, of mass $O(X^{-1/2})$, and use
the same primitive on the rest. The displaced components outside
the observation region are essential. The proof separates their
velocity centers, estimates their time-integrated force on the
bounded trajectories, and uses material stability for the part
approximating the bag. With an additional force of
$L^2_sL^\infty_x$ norm at most $n^{-40}$, it gives both the
period estimate \eqref{eq:standing-sampled-fields} and the
bound $n^{-15}$ on all prefix impulses \eqref{eq:standing-sampled-impulses}.
The latter is needed even on the first $n$ periods.

\begin{proposition}[Polynomial preparation after a single ideal shear]
\label{prop:standing-polynomial-sampling}
Fix a wave as in Theorem~\ref{thm:standing-edge-reducibility}
and write $U_*=\mathcal V[g_*]$. On the normalized circle, for
each large integer $n$, put $S=4\pi n$. There are a real
mean-free trigonometric polynomial $F$ of degree at most $D\ge3$
and a Schwartz slow component $P$ with negative-sign transform supported
in $[a_0,b_0]\subset(0,\infty)$ such that
\[
 D+\|F\|_\infty+a_0^{-1}+b_0+M_0\le n^C,\qquad
 \|\partial_\xi^j\widehat P\|_\infty
 \le M_0^{j+1}(j!)^{1+1/(8D)}\quad(j\ge0).
\]
The data $f_0=2\Re(e^{ix}P(w-F(x)))$ satisfy
$\|\langle w\rangle^4f_0\|_\infty\le n^C$ and
$\|f_0-g_*(0)\|_{L^1(|w|\le n^5)}\le n^{-20}$.
Let $f$ be their transport by any smooth flow
$x'=w,\ w'=U=\mathcal V[f]+y$ with bounded acceleration on
$[0,S]$ and $\|y\|_{L^2_s L^\infty_x}\le n^{-40}$.
Then with $I_j=[2\pi j,2\pi(j+1)]$,
\begin{equation}\label{eq:standing-sampled-fields}
 \|U-U_*\|_{L^2(I_j\times\mathbb T)}\le C/n
 \quad(n\le j<2n).
\end{equation}
On every path launched with $|w|\le n^5$,
\begin{equation}\label{eq:standing-sampled-impulses}
 \sup_{0\le t\le S}
 \left|\int_0^t(U-U_*)(s,x(s))\,ds\right|\le n^{-15}.
\end{equation}
All constants can depend on the fixed wave.
\begin{proof}
Use the sampling construction of
Lemma~\ref{lem:standing-elementary-sampling} with
$h=g_*(0)$, $X=n^{100}$ and $J=\lceil n^A\rceil$ for a
sufficiently large fixed $A$. We extend the construction to
interval sections here, since the smooth-data conclusion
does not apply directly to a jump. In detail take
$\widehat p={\bf1}_{\xi>0}(1-\chi(X\xi))\chi(\xi/X)\widehat h$
with the same smooth cutoff. The interval sections have bounded
variation and compact support and their spatial derivative is
a pair of measures of bounded variation norm uniformly in $x$.
Thus $2\Re p=h_X-h_L$, with $\|h_X-h\|_1\le C/X$ and
$|h_L|\le CX^{-1}\langle w/X\rangle^{-4}$ as there.
The bounds for $p,p_x,p_w$ by $C X^C\langle w\rangle^{-6}$
follow by the same six integrations by parts, valid for the
measures as well. Choose $A$ so all these fixed polynomial
losses including $n^{100}$ are at most $J^{1/100}$.

Use the $J$ trimmed cells, centered drifts $c_j$ from
$J^{100}(4Jj^2+j)$ and shear equal to $-c_j$ on those cells
as in that proof. With slow component $\sum_l e^{-ix_l}p(x_l,w-c_l)$
the cell beams have drifts $z=c_l-c_j$ and individual absolute
mass and first relative moment at most $J^{-0.98}$. Nonzero
drifts are distinct and separated from one another and zero
by $J^{100}$. The skipped strips cost $O(J^{-3})$ in mass.
The zero-drift sum differs from $2\Re p$ by $O(J^{-0.97})$
in mass by the derivative bounds. Truncate the shear at degree
$D=\lceil J^{600}\rceil$ and convolve the slow component transform
with the normalized bump of that proof at width $J^{-400}$
and order parameter $8D$. The same two integrations by parts
and first moment estimate give total data error $O(J^{-100})$.
The bump derivative estimate there yields the stated power
bound for $M_0$ and one may use $[1/(2X),3X]$ for support.
The weighted height is polynomial by the six-power envelope,
polynomial shifts and bounded physical multiplier of convolution.
This also gives local accuracy by the low envelope and beam
tails.

Transport the following exact decomposition by the same flow:
the reference bag $B$, the negative low part $-h_L$,
the off-diagonal beams, and errors. Discarding beam tails
$|w-z|>J^5$ initially costs at most $J^{-20}$ by the
six-power estimate. Include these tails and all approximation
errors in the last group, of total absolute mass $O(n^{-100})$.
Its field and $y$ together have time integral of the supremum
at most $n^{-38}$. Here and below $h_L$ denotes the positive
sign in the decomposition before subtraction, with no assumption
on its pointwise sign.

We record the impulse estimates for this actual flow.
Total velocity displacement is at most $J^2$ by mass and
the bound on $y$. For every retained beam path and every
drift-zero test path launched with $|w|\le J^5$, the field
of all other retained drifts has prefix impulse at most
$J^{-80}$, taking the zero group to be $B-h_L$ and initially
truncating $h_L$ at $J^5$ (the omitted mass is $O(J^{-10})$,
included in the error group since $A>100$).
Indeed for a pair from distinct drifts the relative speed
has modulus at least $J^{100}/2$ and total variation at most
$2J^2$. Integrate the bounded periodic primitive of the
mean-zero screened force kernel along the relative position,
dividing by relative speed, then integrate in source labels.
The kernel jump causes no problem since the position is
strictly monotone. Consequently on the zero group subtracting
the accumulated impulses of the beams, errors and $y$ from
the velocity gives a corrected velocity differing by at most
$2n^{-38}$, with derivative bounded by $C$ by the mass of
$B-h_L$.

For any drift-zero test as above, sources from $h_L$ within
$\sqrt X$ of its initial velocity have mass $O(X^{-1/2})$.
For the rest the corrected relative speed stays above
$\sqrt X/2$ in modulus. Integrating the same primitive divided
by this corrected speed costs $C(1+S)/\sqrt X$ including
the error from the actual speed in the numerator. This proves
a prefix bound $Cn^{-49}$ for the low field along every such
test. It also proves
\[
 \|\mathcal V[h_L]\|_{L^2([0,S]\times\mathbb T)}^2
 \le C(1+S)/\sqrt X .
\]
Indeed expand the square in two source labels and use the
same argument on the spatial autocorrelation of the kernel,
which is bounded and mean free. The discarded tail costs
less than this bound.

The bag boundaries have bounded speeds while within a fixed
band of their reference edges. On that interval integration
by parts against the chart weights therefore gives total
weighted external impulse at most $Cn^{-37}$ from the preceding
estimates. The material conclusion of
Theorem~\ref{thm:standing-edge-reducibility} gives bag field
and boundary errors $O(n^{-33})$, improving the speed bootstrap
and yielding \eqref{eq:standing-sampled-impulses}.

Finally use the off-diagonal square calculation of
Lemma~\ref{lem:standing-elementary-sampling}. After removing
$e^{-\mathrm i kzt}$ each density amplitude has size
$J^{-0.98}$ and derivative at most $C|k|J^3$ by the velocity
shift. Up to $|k|\le J^6$ the integrated cross terms cost
$O(J^{-60})$ by drift separation, and higher modes cost
$O(J^{-2})$ by total mass and the inverse frequency multiplier.
In individual squares the tail above $\sqrt J$ costs
$O(J^{0.04-1/2})$. For lower modes compare each beam with
free flight. Self-force displaces positions by
$O(S^2 J^{-0.98})$, and the combined error field bound
$n^{-38}$ alone would be too large after summing the beams
if their mass were estimated by a fixed power loss.
In fact each mass is at most $C J^{-1}\log(2X)$:
the positive-frequency cutoff kernel has $L^1$ norm
$O(\log(2X))$ by splitting its integral at $1/X,X$ and
integrating by parts once and twice respectively. Hence
the total position discrepancy is bounded by
$C(S^2J^{-1}\log(2X)+SJ^{-80}+Sn^{-38})\le Cn^{-36}$,
and the phase error in each amplitude is at most
\[
 C J^{-1}\log(2X)\min(2,|k|n^{-36})
\]
by the other-drift impulse and the displacement bounds.
Summing squares with weight $k^{-2}$ costs at most
$C\log^2(2X)n^{-36}$. Restoring discarded free tails costs
$O(J^{-20})$ in norm. For $k>0$ each full free amplitude
is at most $J^{-1}|\widehat p(x_l,kt)|\le C/(Jkt)$ by
one-sidedness and bounded variation. Summing these squares
gives \eqref{eq:standing-sampled-fields}.
\end{proof}
\end{proposition}

\begin{lemma}[Standing field and rotating sets from sampled trajectories]
\label{lem:sampled-wave-transfer}
On the normalized $2\pi$ circle times the line fix a sufficiently
small standing wave of Theorem~\ref{thm:standing-direct-physical}
with force $U_*$, amplitude $\alpha>0$ and invariant traveling
regions $A_k$ for $k=\pm1$. Write $Z^W=(X^W,w^W)$ for the
lifted flow $x'=w$, $w'=W(s,x)$ from time zero.
For an integer $n\ge1$ let $S=4\pi n$, $I_j=[2\pi j,2\pi(j+1)]$.
Suppose smooth forces $V,U$ on $[0,S]$ satisfy for $n\le j<2n$
\[
 \|V-U_*\|_{L^2(I_j\times\mathbb T)}
 +\|U-V\|_{L^2(I_j\times\mathbb T)}\le C_0/n ,
\]
and for every initial label $z\in A_{+1}\cup A_{-1}$ and $0\le s\le S$,
\[
 |Z^U_s(z)-Z^V_s(z)|+
 \left|\int_0^s(V-U_*)(b,X^V_b(z))\,db\right|\le C_0 n^{-15}.
\]
For all sufficiently large $n$, the modulus of the first spatial
Fourier coefficient of $U$ exceeds $\alpha/3$ and falls below
$\alpha/8$ on respective fixed positive fractions of each such
$I_j$. In each frame there is a subset of $A_k$ of area at least
$c\sqrt\alpha$ in $dx\,dw/(2\pi)$ whose $U$-paths have, on lifts,
$|y|<2$ with $y=x-ks-\pi$ throughout $[0,S]$. The vector
$(y,-(w-k)/\sqrt\alpha)$ has length between $c$ and $C$ and
continuous argument advance between $c\sqrt\alpha l-C$ and
$C\sqrt\alpha l+C$ on every subinterval of length $l$.
For the traveling regions constructed there, the fractions and
geometric constants $c,C$ can be fixed at fixed $N$ independently
of amplitude and selected speed. The threshold may depend on
the wave and $C_0$.
\begin{proof}
By Lemma~\ref{lem:standing-speed-family} the reference modulus
is $\alpha|\cos s|/2+O(\alpha^2)$. On $|\cos s|>9/10$ and
$|\cos s|<1/8$ this leaves margins comparable to $\alpha$.
Projection and Chebyshev discard at most $O(C_0^2/(n\alpha)^2)$
time on each period.

Indeed the expansion is uniform at fixed $N$. The traveling
regions in Theorem~\ref{thm:standing-direct-physical} use the
same limiting pendulum and uniformly smooth remainders over
the compact speed family. Fix the same two separated action
intervals and margins there for all small amplitudes, so the
reference scaled radii, area lower bound and angle constants
are uniform. Only the boundary tube cost below may vary with
the wave.

Fix a block length bound $L$ independent of $n$. On any block
$[b,b+l]$ with $l\le L$, subtract the two impulse prefixes at
$b$ and $s\in[b,b+l]$ along the same original $V$-path.
The velocity integral equation and the Lipschitz bound on $U_*$
give, by Gronwall, distance $O_L(n^{-15})$ from the reference
path started at $Z^V_b(z)$. Moving the starting point to
$Z^U_b(z)$ costs the same by fixed-time reference stability.
The common-label estimate at $s$ gives the same comparison
for the actual path. No estimate for a new sampled label is needed.

At each period start retain only paths still in $A_k$ modulo
$2\pi$. Reference invariance and periodicity imply that a first
exit at the next return requires the reference endpoint to lie
within $O_\alpha(n^{-15})$ of the boundary. Both the actual map
to the block start and the reference period map preserve area
by zero phase divergence. The boundary estimate of
Theorem~\ref{thm:standing-direct-physical} thus costs at most
$O_\alpha(n^{-14})$ in total over $2n$ returns.
Single-period comparison keeps survivors inside the stated
margins between returns, choosing the continuous lift near the
moving center at each step.

Choose $L$ by rounding a sufficiently large fixed multiple
of $1/\sqrt\alpha$ up to a multiple of $2\pi$, so that the reference
lower advance on length $L$ is at least $c_1\sqrt\alpha L>0$.
On blocks starting at multiples of $L$, straight interpolation
of the two vectors stays away from zero, so their argument
increments differ by $O_{L,\alpha}(n^{-15})$ on every part of
the block. Summing complete blocks and bounding the two partial
blocks by fixed constants gives both angle inequalities.
Indeed $\sqrt\alpha L$ is uniformly bounded above and below,
and increasing the wave-dependent threshold makes the block
error smaller than half the uniform lower increment and the
total area loss smaller than half the reference area.
\end{proof}
\end{lemma}

\subsection{Arbitrary delay for the Cauchy background}
With the sample fixed we can increase the waiting time until
the physical comparison error is smaller than the accuracy required
on every prefix of the particle trajectories.
\begin{theorem}[A single standing Cauchy echo for a power of the logarithm]
\label{thm:cauchy-log-standing}
On the normalized $2\pi$ circle let $P(v)=1/(\pi(1+v^2))$.
Fix an integer $\sigma\ge5$ and one sufficiently small positive
standing amplitude $\alpha$ and admissible speed as in
Theorem~\ref{thm:standing-edge-reducibility}, with exact
screened field $U_*$. For every fixed $0<\eta<1$ there is
$\beta>0$ such that for every sufficiently small $\varepsilon>0$
put
\[
 \Lambda=\log(1/\varepsilon),\qquad n=\lfloor \Lambda^\beta\rfloor,
 \qquad a=\varepsilon\exp(-\Lambda^\eta).
\]
There are smooth positive data for unforced repulsive
$F_t+vF_x+EF_v=0$, $E_x=\int F\,dv-1$, $\langle E\rangle=0$
satisfying
\[
 \langle F(0)\rangle_x=P,\qquad
 \|\langle v\rangle^2(F(0)-P)\|_{H^\sigma}\le\varepsilon .
\]
For some arbitrarily late $T$, in slow time $s=a(t-T)$,
\begin{equation}\label{eq:cauchy-log-standing}
 \|a^{-2}E(T+s/a,x)-U_*(s,x)\|_{L^2(I_j\times\mathbb T)}
 \le C/n,\qquad I_j=[2\pi j,2\pi(j+1)],\quad n\le j<2n .
\end{equation}
On each such period the first spatial Fourier modulus of the
physical field exceeds $\alpha a^2/3$ and falls below
$\alpha a^2/8$ on respective fixed positive fractions.
For each $k=\pm1$ a set of initial area at least $ca\sqrt\alpha$
has $F\ge P(0)/2$ throughout $0\le s\le4\pi n$.
On lifts $|y|<2$, $y=x-ks-\pi$, and
$(y,-(v/a-k)/\sqrt\alpha)$ has length between $c$ and $C$
and continuous argument advance between $c\sqrt\alpha l-C$
and $C\sqrt\alpha l+C$ on every slow subinterval of length $l$.
At fixed branch index $N$ the amplitude threshold and admissible
speed set at each amplitude can be chosen before regularity
and $\eta$. The fractions and population area, radius and
argument constants are uniform over these waves. Other constants
and the smallness threshold for $\varepsilon$ may depend on the
fixed parameters. For every lower bound $T_0$ the data can be chosen
with $T\ge T_0$ without changing any constants or thresholds.
\begin{proof}
The wave enters through Proposition~\ref{prop:standing-polynomial-sampling}
and Lemma~\ref{lem:sampled-wave-transfer}. Both take the wave
before the physical parameters. The latter gives uniform geometric
bounds once $n$ exceeds its wave-dependent threshold.
We first record the uniformity in the small physical scale
in Proposition~\ref{prop:cauchy-physical-comparison}.
Its proof also works with
\[
 \exp(-B^{1/5})\le a\le B^{-M/2}
\]
for sufficiently large fixed $M$. Here are the details on
removing the polynomial lower bound. In
Lemma~\ref{lem:cauchy-projected-pulse} the undifferentiated
contraction, two joint translations and approximation of
the cold coefficient use the absolute kernel masses, the
positive powers of $b=aB$ from primitive cancellation, and
the upper bound $b\le B^{-10}$. Only the discarded mass
estimate uses inverse powers of $b$, from one ordinary
Fourier derivative. Those factors cost $\exp(O(B^{1/5}))$
against $\exp(-c r B^{11/30})$ and leave the claimed
$\exp(-B^{7/20})$. In
Lemma~\ref{lem:cauchy-physical-reference} the fast envelope
$b\langle bw\rangle^{-4}$ is uniformly integrable and
the leading integral of $P_b'/w$ is fixed. All slow
majorants and flow bounds are independent of inverse
powers of $a$. Fixed powers in tail comparisons and cutoff
errors are absorbed by the same exponential margin.
The linear background error in both comparisons uses only
$a\log(2/a)$, decreasing as $a$ decreases here. The
weighted linear signal estimates contain no inverse $a$.
Finally the crude bounds for the true mass, velocity shifts,
spatial slope, weighted initial derivatives and discrepancy
transport in the nonlinear bootstrap are fixed polynomials
in $B,a^{-1}$. Their logarithms are $O(B^{1/5}+\log B)=o(N)$.
They enter only as multipliers of exponentially small errors,
so the two bootstrap improvements remain valid. This proves
the asserted extension without changing the departure bound.

Choose the design of Proposition~\ref{prop:standing-polynomial-sampling}
with $S=4\pi n$. Its order $1+1/(8D)$ is below $6/5$.
All design bounds are polynomial in $n$. Hence we may take
$B=\exp(n^{C_2})$ for a sufficiently large fixed $C_2$ in
the physical comparison, increasing $C_2$ before fixing
$\beta$ with $0<\beta C_2<\eta$. Now
$B^m=o(\varepsilon/a)$ for each fixed $m$, and
$\log(1/a)=o(B^{1/5})$. The extended comparison applies.
By Proposition~\ref{prop:cauchy-uniform-departure} the
input budget and number of modes cost fixed powers of $B$,
so Theorem~\ref{thm:cauchy-multiple-release} applies with
this $a$.

For fixed $\varepsilon$ choose the grid waiting time $2L$
arbitrarily large so that on the full subsequent interval
of length $(2/\sqrt B+S)/a$ the scaled fields and paths
from grid release differ by less than $B^{-10}$ from
those for the physical release datum $P(v)+a g_0(x,v/a)$.
We may demand this also for common launches at delay
$2/\sqrt B$ in scaled time by further increasing $L$,
using the finite Lipschitz bound of the limiting field
at these fixed parameters. In scaled variables the limiting
physical datum is precisely $P_a+g_0$.
Set $T=2L+2/(a\sqrt B)$. By the physical comparison
the limiting scaled field from this origin satisfies the
sampling hypothesis with external field norm at most
$B^{-1/4}\le n^{-40}$, since the ideal slow component is
transported by that same field. Thus the sampling proposition
gives \eqref{eq:cauchy-log-standing} by addition and
the prefix impulse bound for the limiting paths.

Use Lemma~\ref{lem:sampled-wave-transfer} with the limiting
scaled field as $V$ and the actual scaled field as $U$.
The reference labels have bounded speeds, and the field
and common-launch errors $B^{-10}$ are $o(n^{-15})$.
This gives the fractions and rotations. The area acquires
a factor $a$ and is preserved back to the initial time.
For occupancy, over the kick the limiting scaled velocity
shift is polynomial in $B$ independently of inverse powers
of $a$ by the reference force and its exponentially accurate
comparison. Hence the preimages of bounded launches have
physical velocities $o(1)$ at grid release. The pre-release
impulse is arbitrarily small by increasing $L$ at fixed
parameters, so the initial Sobolev bound supplies the
claimed lower density along these paths.
\end{proof}
\end{theorem}

\subsection{Gaussian release on the inverse square time scale}
At $L=(c_m\varepsilon)^{-2}$ there is no independent delay to
absorb the growth of the sample norms. We first express the error
in terms of those norms. This is where the double logarithm in
Theorem~\ref{E} enters.
\begin{proposition}[Release controlled by absolute density and current]
\label{prop:standing-density-release}
On the normalized circle let $M$ be the standard Gaussian and let
$F_t+vF_x+EF_v=0$, $E_x=\int F\,dv-1$, $\langle E\rangle=0$.
Take smooth positive probability data
\[
 a^{-1}F(0,x,aw)=P(w)+g_0(x,w)+\partial_w p_0+q_0,
 \qquad P=M(aw)/a,
\]
with $g_0$ real Schwartz of arbitrary mass and
$|\partial_w p_0|+a^{-1}(|p_0|+|q_0|)\le R\langle aw\rangle^{-4}$
with the first derivative envelopes of
Theorem~\ref{thm:maxwellian-filament-release}. Let $g$ solve
$g_s+wg_x+Vg_w=0$, $V=-\phi_x$,
$(1-\partial_{xx})\phi=\int g\,dw$ from $g_0$ through $S\ge1$.
Suppose $R\ge2$ bounds
\[
 \|\langle w\rangle^4 g_0\|_\infty+
 \sup_{0\le s\le S}\left(\int\sup_{x,|z-w|\le1}|g(s,x,z)|dw+
 \iint |wg|\,dx\,dw\right).
\]
There is an absolute $C$ such that if $0<a<1$ and
$\log(1/a)\ge C R^C S$, then $U(s)=a^{-2}E(s/a)$ satisfies
\begin{equation}\label{eq:standing-density-release}
 \|U-V\|_{L^2_sL^\infty_x}
 +\sup_{0\le b\le s\le S,x,w}|Z^U_{s,b}(x,w)-Z^V_{s,b}(x,w)|
 \le a^{1/10}.
\end{equation}
Here $Z$ denotes lifted flow with position derivative $w$ and
acceleration the indicated field from common labels at $b$.
For $B=2+\|\langle w\rangle^4g_0\|_\infty$ the screened bounds
alone hold with $R=C B^2(1+S)$.
\begin{proof}
Use the decomposition of Theorem~\ref{thm:maxwellian-filament-release},
writing $f,r,q,P+h$ for actual transports of $g_0,\partial_w p_0,q_0,P$.
All Poisson primitives project off the spatial constant, so the
masses of $f,q$ need only cancel. The screened kernel and its
first potential derivative are bounded. Conservation of absolute
mass bounds velocity shift by $CBS$, giving the last assertion by
the shifted envelope and first moment. Under the stated bounds
$\phi,\phi_s,V,V_x$ cost $CR$ by continuity of mass and screening.

Write $H=CR^C$ for polynomial losses, increasing finitely often.
Bootstrap uniform phase displacement from screened paths from
zero by one, $\|y\|_{L^2_sL^\infty_x}\le (1+S)^{-1}$ for $y=U-V$,
$\|h\|_{L^\infty_s L^2}\le1$, and
$\|\nabla Z^U_{s,0}\|_\infty\le K=2\exp(H_0 S)$, choosing
$H_0$ polynomial below. Require $aK\log(2/a)\le1$.
Velocity shifts cost $H S$, so the broad envelopes persist.
In fact $\|h\|_\infty\le H$ independently of $S$.
For initial speeds $|w_0|\le 2H S$ use $|M'(aw)|\le Ca|w|$
and the displacement bound, costing $C a H^2 S^2$.
Above this range integrate $V=(\phi_s-d\phi/ds)/w$ on
the actual path, using $\int |U(s,X)|ds\le H S$.
This bounds its impulse by $CH S/|w_0|$. The error impulse is
at most one, so the mean value theorem with
$|P'|\le C\min(1,a|w_0|)$ gives the claim.

On every interval of length at most one the signed integral of
$U_x$ on any actual trajectory costs $H$. Indeed repeat
\eqref{eq:filament-signed-derivative} on this interval. The
$h$ boundary uses its bootstrap $L^2$ bound, the $r$ boundary
costs $H a K\log(2/a)$, and the near terms and the $m'$ terms
use the uniform supremum bounds just obtained. The $f$ density
costs $R$ by the phase bootstrap and the enlarged envelope,
and the $q$ density costs $H$.
Reset the integrated coefficient to zero each unit interval in
the variational system of that proof. Each interval costs
$\exp(H)$, improving the Jacobian bootstrap for suitable $H_0$.
By \eqref{eq:filament-averaging} and the pushforward calculation
of \eqref{eq:filament-broad-output}, the projected Poisson fields
of $r,q$ on each such interval cost $H K\sqrt a$ in $L^2_sL^2_x$
and $H K a^{1/5}$ in $L^2_s L^\infty_x$. Here the pushforward
is still from time zero, and $\|U\|_{L^2_sL^\infty_x}\le H$
locally.

Let $D(t)$ be the supremum through $t$ of the phase displacement
norm in $L^2(|g_0|dx\,dw)$ from time zero. The bootstrap and
volume preservation bound the actual absolute $f$ density by
$R$ via the enlarged velocity envelope, as well as that of $g$.
Thus the projected Poisson field of $f-g$ costs $H D(t)$ in
$L^2_x$. Indeed pair the density difference with a periodic
function $u$ of derivative norm one in $L^2$. On paired paths
the difference of its values costs the lifted displacement
times twice the Hardy--Littlewood maximal function of $|u'|$
at the reference position. Apply Cauchy--Schwarz and the periodic
maximal inequality. On $I=[b,b+l]$, $l\le1$, comparison using
the Lipschitz reference and the actual absolute density gives
\[
 D(b+l)\le e^{Hl}(D(b)+H\sqrt l\,Y),\qquad
 Y=\|y\|_{L^2_I L^2_x}.
\]
Set $d=h-P'\phi/w$. On $I$ the energy argument
\eqref{eq:filament-energy} with initial norm $d_b=\|d(b)\|_2$
gives
\[
 Z=\sup_I\|d\|_2\le H(d_b+\sqrt a+Y).
\]
Indeed the ordinary source costs $H\sqrt a$ and the quadratic
inequality gains only $d_b^2+H Y d_b$ from the initial term.
Restart the free trace and causal diagonal inversion there too.
The remainder after moving the linear polarization to the left
costs $H(d_b+\sqrt a+\sqrt l Z)$ in $L^2_I H^{1/2}_x$,
using $\int_I\|U\|_\infty\|d\|_2\le H\sqrt l Z$.
The uniform inverse bounds of the cited proof therefore give
\[
 Y\le H(K\sqrt a+d_b+\sqrt l (Z+D(b+l))).
\]
Choose $l$ an inverse polynomial in $R$ sufficiently small to
absorb the $Y$ terms after substitution, shortening the final
interval as necessary. Each step bounds $Y,Z,D(b+l)$ by
$H(K\sqrt a+d_b+D(b))$. Since $d_0\le H\sqrt a$, iteration
bounds all these and the inverted trace remainder in the
indicated half derivative norm by $e^{HS}\sqrt a$.

On each step the Poisson field of $f-g$ also costs $H$ in
$H^1_x$ by the two densities, hence at most $e^{HS}a^{1/4}$
in spatial supremum by interpolation, also after inversion
in $L^2_I L^\infty_x$. Split the inverted remainder at
$\lceil a^{-4}\rceil$ as in the cited proof. Low modes cost
$e^{HS}\sqrt{a\log(2/a)}$, high modes cost $HSa$ since $y$
and the other sources cost $HS/a$ in $L^2_I H^1_x$ by Poisson,
the broad envelopes and the mean value theorem (the transported $P$
minus $P$ is bounded by $H S\langle aw\rangle^{-4}$).

Summing and comparing paths from arbitrary common times by
Gronwall costs at most $e^{HS}a^{1/5}$ including the broad
fields. Together with $\|h\|_2\le Z+H\sqrt a$ this improves
every bootstrap by the stated logarithmic condition after
increasing $C$, closing by continuity.
\end{proof}
\end{proposition}

\begin{proposition}[Finite seminorm cost of an incoming Maxwellian echo]
\label{prop:standing-echo-budget}
On the normalized circle let $M$ be the standard Gaussian.
Fix an integer $m\ge5$. There are $C,J\ge 5$ and $c>0$
depending only on $m$, with $J$ integral, as follows.
Take complex Schwartz $G$ with negative-sign velocity transform
supported in $(0,\infty)$, $0<\lambda\le1$,
$\lambda(1+\|\widehat G\|_1)\le c$, and put
\[
 B=2+\lambda^{-1}+\sum_{j=0}^J
 \|\langle w\rangle^J\partial_w^jG\|_\infty .
\]
If $S\ge1$, $0<b<1$, $a=\lambda b$ and
$\log(1/b)\ge C(BS)^C$, there are smooth positive data for
$F_t+vF_x+EF_v=0$, $E_x=\int Fdv-1$, $\langle E\rangle=0$
with $\langle F(0)\rangle=M$,
$\|\langle v\rangle^2(F(0)-M)\|_{H^m}\le Cb$.
At $t_b=2b^{-2}-3b^{-1/5}$ their release satisfies
the hypotheses and conclusion of
Proposition~\ref{prop:standing-density-release} with
$g_0=2\Re(e^{ix}G(w))$, $R\le C(BS)^C$, resetting time there.
Moreover for $0\le s\le S$ and all smooth tests $u$ supported
in $|w|\le S$,
\begin{equation}\label{eq:standing-local-release}
 \left|\iint u\left(\frac{F(t_b+s/a,x,aw)-M(aw)}a
 -g(s,x,w)\right)dx\,dw\right|\le a^{1/20}\|u\|_{C^1}.
\end{equation}
\begin{proof}
Apply Lemma~\ref{lem:polynomial-echo-release}, whose polynomial
threshold follows by increasing $C$ in the logarithmic condition.
The last assertion on envelopes in
Proposition~\ref{prop:standing-density-release} now gives the
claimed release by increasing the logarithmic threshold.

Finally couple $f$ and $g$ as in that proposition against $u$,
costing $C B a^{1/10}\|u\|_{C^1}$. On the test support
$h$ costs $C(BS)^C a$ pointwise by the speed displacement and
$M'(0)=0$, and $q$ has the same bound. Integrate the initial
velocity primitive against the pulled back test, using its
$L^2$ size $C B^C\sqrt a$, the test derivative bound $C\sqrt S\|u\|_{C^1}$ in $L^2$,
volume preservation and the Jacobian
bound $2\exp(C(BS)^C)$ in that proof. Enlarging the threshold
absorbs all factors, giving \eqref{eq:standing-local-release}.
\end{proof}
\end{proposition}

\begin{proposition}[Simultaneous narrow harmonics with exact Gaussian mean]
\label{prop:maxwellian-multiple-release}
On the normalized circle let $M(v)=(2\pi)^{-1/2}e^{-v^2/2}$.
For each integer $m\ge5$ there are $C,R,J\ge 5$ and $c>0$
depending only on $m$, $J$ integral, with the following property.
Let $K\ge1$ and
$g_0=2\Re\sum_{k=1}^K e^{ikx}G_k(w)$, where the $G_k$
are Schwartz with $\widehat G_k(\xi)=\int e^{-i\xi w}G_k(w)dw$
supported in $(0,\infty)$. Suppose $0<\lambda,\delta<1$,
$a=\lambda\delta$, $S\ge1$,
\[
 \lambda\sum_k e^{Rk}\|\widehat G_k\|_1\le c,\qquad
 D=2+\lambda^{-1}+\sum_{k=1}^K\sum_{j=0}^J
 e^{Rk}\|\langle w\rangle^J\partial_w^jG_k\|_\infty,\qquad
 \log(1/\delta)\ge C(DS)^C ,
\]
where the sum defining $D$ runs over all $1\le k\le K$ and
$0\le j\le J$. There are smooth positive data for
$F_t+vF_x+EF_v=0$, $E_x=\int Fdv-1$, $\langle E\rangle=0$,
with exact spatial average $M$ initially and
$\|\langle v\rangle^2(F(0)-M)\|_{H^m}\le C\delta$.
Put $L=\delta^{-2}$, $\tau=L^{1/10}$, $T=2L-3\tau$.
The absolute supremum impulse through $T$ is at most $C\delta$.
On $[0,S]$, the field $a^{-2}E(T+s/a)$ differs in
$L^2_s L^\infty_x$ by at most $a^{1/10}$ from the signed
transport field $-\partial_x(1-\partial_{xx})^{-1}\int g\,dw$
from $g_0$ with $x'=w$, $w'$ equal to this field.
The corresponding lifted phase flows from any common scaled
point and any common starting time on this interval differ
by at most $a^{1/10}$ forward in time.
\begin{proof}
Use the preparation proof of Theorem~\ref{thm:maxwellian-echo-layer},
fixing all correction orders, discrepancy power and required
strip widths before choosing $R$. We explain the changes to
Proposition~\ref{prop:maxwellian-narrow-grid} and the uniformity
of the estimates. In the late force use its scaled offsets
$u=\delta(t-eL/\ell)$ and symbols
$A_{\ell,e}(y)=\int f_{\ell,e}(u)e^{i\ell uy}du$.
Use positive inputs $0<e<2\ell$ and conjugates, with no
defect restriction. The leading prescribed coefficients are
\[
 W_{k,2k}(y)=\lambda G_k(y/\lambda)e^{-3ik\tau\delta y},
 \qquad W_{k,d}=0\quad(d\ne2k)
\]
and zero beyond $K$. The leading pump coefficients in the
symbol map are both $M(0)$. The inversion of
Lemma~\ref{lem:cauchy-multiple-grid} applies with this constant
in place of both rational factors. Indeed their ratio is now
one, and at any fixed radius $r\ge1$ the negative label gain
still pays all brackets, the extra output factor costing at
most $e^r$. Thus take the smallness threshold depending on
the largest fixed radius. Dilation and modulation preserve
the Fourier integral norm up to the prefactor $\lambda$.
Use finitely many fixed radius margins, starting below $R$,
ending above the preparation strips. The leading solution
has centers at least one. Its fixed Schwartz seminorms cost
polynomials in $D$ by the differentiated contraction there:
mark the factors receiving derivatives, put the weight on
one insertion, and absorb fixed label powers, including modulation
powers since $\tau\delta\le1$, by a radius margin. The same
bounds hold for the differential inverse on indices bounded
away from time zero. Only finitely many seminorms will be
used, so choose $J$ last.

Here are details justifying the finite order grid correction.
Keep the early Gaussian expansion, normalized density $\delta h(X)$,
$X=\delta(kt-dL)$, and brackets $H_i+\delta V_i$ of
Proposition~\ref{prop:maxwellian-narrow-grid}. For an early
mode $b$ of bounded order, $0<d/k\le2$, the graph
$-bt-\sum\ell_i(t-e_i/\ell_i)_+$ vanishes at both ends
of $[0,d/k]$ on contributing words. Hence
$|H_i|\le2(|b|+N_-)$ with $N_-=\sum_{\ell_i<0}|\ell_i|$
by the same concavity argument as in the simultaneous inverse.
Use this bound also for a last center at observation. At length $p$
the negative label margin pays this product at cost $C^p p!$.
The sum over insertions ordered lexicographically by center and
offset contributes $1/p!$ after symmetric majorization,
as in Theorem~\ref{thm:cauchy-multiple-release}.
For a fixed number of marked insertions first sum their placements.
In estimating a profile supremum by changing one offset
to the early Fourier argument, drop ordering against that
insertion only, losing at most another factor $p$. Derivatives
translate all offsets by $(e_i/\ell_i)X/d$ as in the narrow
grid, so tie domains stay fixed. Moments and finitely many
bracket corrections mark only finitely many additional insertions.
Thus the unmarked geometric ratio uses just the small
integrated strip norm. Other costs are polynomial in finitely
many seminorms as in Proposition~\ref{prop:standing-echo-budget}.

Cut actual inputs at $\ell\le L^{1/4}$ and $|u|\le C L^{1/10}$
with the narrow grid cutoff. Their latest center is at most
$2-L^{-1/4}$ in units of $L$. The exact ordered majorant of
the multiple-release proof uses only integrated smallness
and bounded early degree, so truncates total labels at
$C_P\log L$ to arbitrary fixed accuracy $L^{-P}$.
Distinct retained centers and output times in center units
are separated when unequal by at least $c_P(\log L)^{-2}$.
The domain replacements, boundary at coincidence and off-center
Fourier tails therefore obey the narrow grid estimates.
For the marked bracket truncation on retained words one may
use directly $|\delta V_i|\le\delta^2|w|+
C\delta L^{1/10}\log L$, with $w$ the early Fourier argument.
Sum the marked placements using a complex multiplier of
modulus $L^{1/5}$ on these terms. The bounded part adds
at most one to the bracket majorant, and expansion in the
$|w|$ part costs at most $\exp(C L^{-4/5}|w|)$ after the
ordering factorial, absorbed by early Fourier decay.
This gives arbitrary powers by fixed truncation. Remove
offset cutoffs in the coefficients using extra moments.
As in the narrow grid the homogeneous first bracket is
$\delta^2 w$, and replacing $Q_{\pm}(\delta y)$ by $M(0)$
on a Schwartz product loses $O(\delta)$ in fixed seminorms.

Consequently the leading symbol map is $\delta\mathcal P$
with the above constant pump. Cancel each successive residual
of size $\delta^p$, $p\ge2$, by the differential inverse
applied to its negative divided by $\delta$. The extra terms
cost $O(\delta^{p+1})$ times polynomial seminorm losses
by marking one higher-order or two varied insertions. An observation time
is at least the latest participating center, and diagonal
inversion reduces it by at most a factor two. Thus for $N$
fixed steps all centers are at least $2^{-N}$, choosing
the inverse thresholds in advance. Free early terms on the
late slab are exponentially small. The target trace itself
vanishes through $T$ since $X+3k\tau\delta\le0$ on terminal
indices there. This gives the required integrated discrepancy
with one label weight, reserving extra powers before absorbing
polynomial costs. The late force has arbitrarily small
$L$ times integrated strip norm and starts after $2^{-N-1}L$.
The reflected correction and true-flow comparison in
Theorem~\ref{thm:maxwellian-echo-layer} therefore apply
unchanged, giving the stated initial properties, impulse
and an exit error $O(L^{-90}\langle v\rangle^{-4})$ relative
to prescribed transport.

We compute the exit since distinct centers interact at
leading order. Write $x'=x+3\tau v$, $y=v/\delta$,
$(z,q)=(x'-2Lv,Lv)$ for final gliding angles. At frozen $y$
compose the leading shears backwards, latest first. A center
$c=e/\ell$ acts by
\[
 (z,q)\longmapsto(z+cA_c,q-A_c),\qquad
 A_c=\sum_{e/\ell=c} A_{\ell,e}(y)e^{i(\ell z+e q)}
\]
including conjugates. Write $Z$ for the first component
after composition. Finite truncations converge on a fixed
complex angle strip since $|e|\le2|\ell|$ and the summed
strip norms with one derivative are small. The same holds
for one $y$ derivative with polynomial cost. In exact
gliding variables $z=x_t-tv_t,q=Lv_t$, the late vector
field per offset is $(-t/L,1)f_{\ell,e}(u)$ times
$e^{i(\ell z+e q+\ell u v_t/\delta)}$. Replacing $t/L$ by
$c$ and $v_t/\delta$ by $y$ costs $O(\delta D^{C_1})$
in integrated supremum by the offset moments and velocity
shift $O(\delta^2)$. Higher profiles have this same cost.
Distinct truncated centers through $C_P\log L$ have disjoint
pulses and $z+cq$ is unchanged during each frozen pulse.
Gronwall using the integrated angle derivatives gives the
claimed map to that accuracy. Thus the leading exit after
$M$ is $\delta\,2\Re(Q(v)e^{iZ})$ with error
$O(\delta^2 D^{C_1}\langle v\rangle^{-4})$.

For the constant pump $Q(v)=M(0)$, the Fourier coefficient
of $2\Re(M(0)e^{iZ})$ at $(k,2k)$ is exactly $W_{k,2k}$
for $k>0$. Indeed pull a pump exponential of mode $b$
through the shears in increasing time order. Each added
letter contributes $i[c_i(b+\sum_{j<i}\ell_j)-\sum_{j<i}e_j]
=-iH_i$ times its symbol, with the exponential factorial
at ties. All centers are strictly below two. This is precisely
the inverted word sum. The expansion is justified by scaling
all symbols by a common complex scalar of modulus at most two
on a smaller strip and Taylor expanding. The constant term
vanishes by area preservation on the two angles. Restoring
$Q(v)$ changes these resonant coefficients by
$O(\delta D^{C_1}\langle v\rangle^{-4})$ in sum since the
unchanged pump modes are nonresonant and the difference
of the composed exponential from the free one decays rapidly
in $y$ by the summed Schwartz bounds. The modulation cancels
$3k\tau v$ exactly.

In $F(T,x,aw)/a$ the other modes $(k,d)$ have factors
$e^{i(d-2k)La w}$, with $e^{ik(x+3\tau aw)}$ left in
the amplitude. Amplitudes and one $w$ derivative sum to
at most $D^{C_2}\langle aw\rangle^{-4}$ by the strip bounds
and $\tau a\le1$. Divide by $i(d-2k)La$ to obtain a velocity
primitive, putting its amplitude derivative in the remainder.
Since $(La)^{-1}=a/\lambda^2$, this gives
$M(aw)/a+g_0+\partial_w p_0+q_0$ with
$|\partial_w p_0|+a^{-1}(|p_0|+|q_0|)\le
D^{C_3}\langle aw\rangle^{-4}$. The smooth envelopes at fixed
parameters follow from the smooth data and finite-time flow.
Proposition~\ref{prop:standing-density-release} now applies
by its last envelope bound and the logarithmic hypothesis.
\end{proof}
\end{proposition}

\begin{theorem}[One fixed standing wave after a Gaussian echo on a double logarithmic window]
\label{thm:maxwellian-double-log-standing}
Let $M(v)=(2\pi)^{-1/2}e^{-v^2/2}$. Fix an integer
$m\ge5$, $0<\eta<1$, and one sufficiently small fixed
$\alpha>0$ and admissible speed of
Theorem~\ref{thm:standing-edge-reducibility}, giving a
$2\pi$-periodic screened field $U_*$. There exist $\beta,c_m>0$
such that for all sufficiently small $\varepsilon>0$, writing
\[
 \Lambda=\log\log(1/\varepsilon),\quad n=\lfloor \Lambda^\beta\rfloor,
 \quad a=\varepsilon\exp(-\Lambda^\eta),\quad \delta=c_m\varepsilon,
\]
there are smooth positive data on the normalized $2\pi$ circle
times the line for unforced repulsive Vlasov--Poisson
$F_t+vF_x+EF_v=0$, $E_x=\int Fdv-1$, $\langle E\rangle=0$,
with
\[
 \langle F(0)\rangle_x=M,\qquad
 \|\langle v\rangle^2(F(0)-M)\|_{H^m}\le\varepsilon.
\]
For some $T=2\delta^{-2}+o(\varepsilon^{-2})$ put $s=a(t-T)$.
On every $I_j=[2\pi j,2\pi(j+1)]$, $n\le j<2n$,
\begin{equation}\label{eq:mx-double-standing}
 \|a^{-2}E(T+s/a,x)-U_*(s,x)\|_{L^2(I_j\times\mathbb T)}
 \le C/n .
\end{equation}
On respective fixed positive fractions of each such period
$|E_1|$ exceeds $\alpha a^2/3$ and falls below $\alpha a^2/8$.
For each $k=\pm1$ a set of initial area at least $ca\sqrt\alpha$
has $F\ge M(0)/2$ throughout $0\le s\le4\pi n$. On lifts
$|y|<2$ for $y=x-ks-\pi$, and $(y,-(v/a-k)/\sqrt\alpha)$
has length between $c$ and $C$ with continuous argument
advance between $c\sqrt\alpha l-C$ and $C\sqrt\alpha l+C$
on every slow subinterval of length $l$. At fixed branch index $N$ the amplitude threshold and admissible
speed set at each amplitude can be chosen before regularity
and $\eta$. The fractions and population area, radius and
argument constants are uniform over these waves. Other constants
and the smallness threshold for $\varepsilon$ may depend on the
fixed parameters.
\begin{proof}
The wave enters through Proposition~\ref{prop:standing-polynomial-sampling}
and Lemma~\ref{lem:sampled-wave-transfer}. Both take the wave
before the physical parameters. The latter gives uniform geometric
bounds once $n$ exceeds its wave-dependent threshold.
Use Proposition~\ref{prop:standing-polynomial-sampling} for
$S=4\pi n$ and Proposition~\ref{prop:cauchy-uniform-departure}
in the signed screened equation, which has no physical
background parameter. The sampling order $1+1/(8D)$ for
shear degree $D\ge3$ is below $6/5$. The design size is
polynomial in $n$, so take $B=\exp(n^A)$ for sufficiently
large fixed $A$. Write $d=2/\sqrt B$. The incoming signal
has at most $3D$ harmonics, with $D$ polynomial in $n$.
All fixed weighted Schwartz seminorms of their coefficients
cost fixed powers of $B$. Indeed the slow component estimates
follow by differentiating its compact Fourier support formula
and integrating by parts, using the polynomial bounds on
support and derivative bases. For the pilot the compact
velocity support before scaling and the fixed derivative
bounds of the quadratic packet give the same estimates
after dilation and modulation. The smooth frequency cutoff
preserves polynomial bounds by differentiating the transform
with polynomial weights and inverting. Increase $A$ so that
$e^{3RD}\le B$ for the fixed radius $R$ in
Proposition~\ref{prop:maxwellian-multiple-release}.

Fix $c_m$ small enough to pay that proposition's norm cost.
Take $\beta A<\eta$. Then for each fixed $p$,
$B^p=o(\lambda^{-1})$ with $\lambda=a/\delta$, so the
weighted smallness there holds. Its seminorm budget is
at most $C\exp(C \Lambda^\eta)$, including $\lambda^{-1}$,
and every fixed power of this budget times $1+S$ is
$o(\log(1/\delta))$. Apply that proposition through $S+d$
and set $T=2\delta^{-2}-3\delta^{-1/5}+d/a$.
The physical scaled field and common launches from $d$
differ from the signed ones by at most $a^{1/10}$ in the
stated comparison norms.

After $d$ the signed field transports the sheared slow component
with external field norm at most $B^{-1/4}\le n^{-40}$.
The sampling proposition and the triangle inequality give
\eqref{eq:mx-double-standing}. Apply
Lemma~\ref{lem:sampled-wave-transfer} with the signed field
after $d$ as $V$ and the scaled physical field as $U$.
The sampled impulse estimate \eqref{eq:standing-sampled-impulses}
covers the bounded reference labels and $a^{1/10}=o(n^{-15})$
controls both comparison errors. This gives the fractions and
rotations, with physical area scaled by $a$ and preserved back
to time zero.
Finally the signed velocity shift up to $d$ is polynomial
in $B$ by the incoming absolute mass. The comparison and
preparation impulse put all these particles initially at
$|v|\le aB^{C_1}+C\delta=o(1)$. Sobolev embedding and
transport give the density assertion.
\end{proof}
\end{theorem}

\subsection{A longer Gaussian preparation}
To recover a power of the single logarithm we allow a much longer
wait. The field must then be small well before the final interaction.
We modify the positive preparation to achieve this, and compare
the departing particles in physical variables.
\begin{proposition}[Positive correction with a quiet modulated Gaussian pump]
\label{prop:maxwellian-quiet-correction}
On the normalized circle let $T=2L$, $L\to\infty$,
$M=(2\pi)^{-1/2}e^{-v^2/2}$ and
$G=M(v)(1+2b\cos(x-\kappa v))$ with
$0<b=o(1)$, $0\le\kappa\le \log L$.
For each fixed integer $m\ge100$ there are fixed $D,R$
large and $\theta>0$ small with the following property.
Let ${E^{\rm pr}}$ be real spatially mean-free with
$L\int_0^T\sum e^{R|k|}|{E^{\rm pr}}_k(t)|dt\le\theta$.
If its passive transport $G^{E^{\rm pr}}$ satisfies
\[
 \sum_{k\ne0}|k|e^{|k|}\int_0^T
 \left|\int G^{E^{\rm pr}}_k\,dv-ik{E^{\rm pr}}_k\right|dt\le L^{-D},
\]
then there are smooth positive data $G+h$ with
$\langle h\rangle_x=0$, $\|\langle v\rangle^4h\|_{C^m}\le L^{-m}$
whose unforced repulsive Vlasov--Poisson evolution
($E_x=\int Fdv-1$, $\langle E\rangle=0$) satisfies
\[
 \int_0^T\|E-{E^{\rm pr}}\|_\infty dt+
 \|\langle v\rangle^4(F(T)-G^{E^{\rm pr}}(T))\|_\infty\le L^{-m}.
\]
\begin{proof}
We give the modifications of the positive preparation argument.
There is no early field. In Lemma~\ref{lem:maxwellian-reflected-chord}
use initial coordinates $(z,v)$, extend ${E^{\rm pr}}$ by zero, and
take $I=[-L,T+L]$, $J=[0,T]$. Use its norms and notation
for observation, lift and response (write $\mathcal R$ for
the density response). On $I$ the position displacement
from $z+tv$ is $O(\theta)$, the velocity displacement
$O(\theta/L)$, also in fixed smaller spatial strips and
$|\Im v|\le c/L$. This follows by contraction with Green
factors bounded by $4L$. Likewise $X_{t,z}=1+O(\theta)$,
$\partial_t X_{t,z}=O(\theta/L)$ and
$\partial_t X_{t,v}=1+O(\theta)$. In the chord integration
bound there all insertions are late, so the same estimates
hold in its absolute Fourier majorants for the displacements
and normalized derivatives, using the chord Green kernel
and extension to zero. In particular the endpoint Jacobian
is $1+O(\theta)$ and the initial velocity differs from the
chord speed by $O(\theta/L)$.
For the modulated part of $G$ keep the carrier explicitly:
its translation in velocity Fourier space costs nothing,
and displacement in its phase costs a factor at most
$\exp(C\kappa\theta/L)$. Its velocity derivative costs
$C b(1+\kappa)$ and spatial derivative $Cb$. No fixed
complex velocity strip for the modulated pump is required.

Use the lift of the same lemma with just the direct inputs
$X_{s,z}e^{i\ell X_s}$ at every $s\in I$, multiplying by
the velocity cutoff for the cut lift. This is an initial
spatial derivative divided by $i\ell$, giving exact zero
mean. Uncut observation on $I$ is identity plus $O(\theta)$
by the chord integration bound, since both the Jacobian
and the amplitude differ from one by $O(\theta)$.
Invert before inserting the cutoff. Use $V=C_0\sqrt{\log L}$
and Gaussian smoothing width $1/L$ in $\chi$. In the notation
of \eqref{eq:reflected-R}--\eqref{eq:reflected-H} we obtain
at radii zero and one
\[
 \|\mathcal R\|\le C(1+bL),\qquad
 \|D_{\rm cut}\mathcal R\|=o(1),\qquad
 \|AH-C\|\le C_1\theta/(LV)+O(L^{-10}),
\]
where $D_{\rm cut}$ is restriction minus the time multiplier
$C$. Indeed the variation amplitude
$X_{s,z}G_v-X_{s,v}G_z$ has the first bound. Commuting the
multiplier translates observation by $h/k$, with exponential
error $O(\theta |h|/L)$ for $|h|\le L$ by the velocity
displacement. Its integrated cost is $O(\theta/(LV))$
times the uncut bound. As in that proof the moving causal
boundary costs $O(V^{-2})$ by velocity integration by parts
on the short segment. The necessary physical spatial strip
bound follows by backward displacement $O(\theta/L)$ in
velocity and $O(\theta)$ in gliding position. The kernel
tail beyond $L$ is rapidly small even with
$e^{C\theta |h|/L}$ by Gaussian smoothing. The high velocity
part of the pump derivatives is $O(L^{-10})$ in the chord
estimate by expanding the cutoff through order 30 in the
$O(\theta/L)$ displacement and using Gaussian decay outside
$V/2$, taking $C_0$ large. Fixed powers of $\log L$ from
differentiation are absorbed. These are exactly the direct
terms of the cited estimates. The final compact cutoff
costs $O(e^{-cL^2})$ in mass.

Thus the linear solve of
Proposition~\ref{prop:maxwellian-positive-preparation}
contracts since
$\|D_{\rm cut}\mathcal R\|+\|C-AH\|\|\mathcal R\|=o(1)$,
and its inverse cost is at most $CL$. For the nonlinear
construction take $N=\lfloor L/\log L\rfloor$,
$K_i=L^{50}i^4$. We verify the increased order.
In Lemma~\ref{lem:maxwellian-correction-bands} only direct
phases occur. For the dominant insertion at $s$, its direction
$q=-(X_{s,z}-X_{t,z})/(X_{s,v}-X_{t,v})$ has modulus
$O(\theta/L)$ also for negative $s$, taking zero at equality.
Hence every other insertion including an elementary input has
directional derivative at most two and the common derivative
is at least $3/4$. The same dominant-label argument gives
\eqref{eq:band-gradient} without an error proportional to
$n/\sqrt L$. The normalized gradient is at least $c/L$,
its strip size $O(L)$ and the size of its derivatives
$O(L^2)$. Thus the reciprocal vector on radius $L^{-7}$
still costs $CL^3$. All amplitudes have bounds $L^{Cj}$
at multilinear order $j\le N$ on the original smaller
$c/L$ strips, including the Gaussian smoothing and modulation.
The $L$ integrations by parts with the final Gevrey cutoff
cost $L^{Cj}(L^{18}/|k|)^{\lfloor L\rfloor}$ as there,
below $e^{-L}$ in the omitted band since $j\le L/\log L$.

Now the ordered-tree recurrence in the positive preparation
proof gives coefficients $\le L^{-D_1 i}$ at degree $i$
for any fixed required $D_1$ by taking $D$ large.
Here $K_N\le L^{54}$ still fits the $L^{-55}$ position
strip, $L^{-57}$ contour shift and $L^{60}$ output cutoff
in that proof. The holomorphic bookkeeping disk of radius
$L$ therefore gives integrated Taylor tail
$O(L^{62-N})=O(e^{-cL})$, with the same exponentially
small discarded bands and linear errors. The compact
corrections have initial mean zero, and the Gaussian lower
bound on $|v|\le3V+1$ allows positivity by increasing $D_1$.
This gives a prescribed solution with force and data changes
below $L^{-m-20}$ in the indicated integrated and weighted
$C^{m+5}$ norms and field defect $O(e^{-cL})$.

Finally use Lemma~\ref{lem:maxwellian-chord-stability}
with time weight rate $\alpha=A(b+L^{-1/2})$.
The diagonal convolution is now $-u e^{-k^2u^2/2}$,
inverted by Proposition~\ref{prop:maxwellian-unit-resolvent}.
In its integration by parts for the nondiagonal part the
undifferentiated amplitude $G-M(\dot X_s)$ costs
$C(b+\theta/L)$ by the modulated chord estimate above,
so its weighted cost is $C/A$. The homogeneous replacement
and Jacobian corrections cost $O(\theta/L+\theta/(L\alpha))$.
Take $A$ large. All fixed derivative estimates for transfer
to the corrected field and nonlinear comparison there remain
valid with at most fixed logarithmic losses from the pump,
absorbed by the extra powers in the corrections. The inverse
weight costs $e^{o(L)}$, so the true field difference from
the corrected prescription is exponentially small by that
bootstrap. Variation of constants with the $O(L)$ flow
derivative and the initial weighted first derivatives gives
the asserted exit error.
\end{proof}
\end{proposition}

\begin{proposition}[A quiet Gaussian grid with independently large waiting time]
\label{prop:maxwellian-quiet-grid}
On the normalized circle let $M$ be the standard normal density.
For each fixed integer $m\ge5$ there are fixed $D,R,C$ large
and $c>0$ small as follows. Let $L\to\infty$,
$\kappa=C\sqrt{\log L}$, $0<b=o(1)$, $1/b=L^{o(1)}$.
Let $W(x,v)=2\Re\sum_{k\ge1}e^{ikx}W_k(v)$ be smooth
supported in $|v|\le r_L$ where $r_L(\log L)^j=o(1)$
for each fixed $j$. Suppose every fixed velocity Schwartz
seminorm of the coefficients summed with weight $e^{Rk}$
is $L^{o(1)}$ (upper bounds only), and
\[
 \sum_{k\ge1}e^{Rk}\|\widehat W_k\|_1\le cb,\qquad
 \sum_{k\ge1}e^{Rk}\int_{-\infty}^0|\widehat W_k(\xi)|d\xi
 \le L^{-D},\qquad
 \widehat W_k(\xi)=\int e^{-i\xi v}W_k(v)\,dv .
\]
Then for all sufficiently large $L$ there are smooth positive
data for $F_t+vF_x+EF_v=0$, $E_x=\int Fdv-1$,
$\langle E\rangle=0$, with exact initial spatial mean $M$,
$\|\langle v\rangle^2(F(0)-M)\|_{H^m}\le C_m b(1+\kappa)^m$
and $\int_0^{2L}\|E\|_\infty dt\le C_m/L$.
At release
\[
 F(2L)=M+W+r,\quad r=\partial_v p+q,\qquad
 |r|+L^{1-o(1)}(|p|+|q|)\le L^{o(1)}\langle v\rangle^{-4}.
\]
Here $p,q$ are smooth. Thresholds can depend on the families
in these asymptotic hypotheses.
\begin{proof}
Fix the discrepancy exponent and strips of
Proposition~\ref{prop:maxwellian-quiet-correction} for
$\max(m,100)$, then choose $D$ at least ten larger than
that exponent, and $C$ so $e^{-\kappa^2/2}\le L^{-2D}$.
Take the data of that proposition. The free positive density
mode is $b e^{-(t+\kappa)^2/2}$, negligible on the preparation
interval. Write $Q_\pm=M e^{\mp i\kappa v}$.

Prescribe \eqref{eq:grid-prescribed-field} as in
Theorem~\ref{thm:cauchy-multiple-release}, to fixed degree
$N>4D+20$ in $L^{-1/2}$, with leading map
$b\mathcal P$ using the new $Q_\pm$. Choose $R$ large enough
for all fixed strip margins and $c$ small after that choice.
On $|v|\le1$ division by $Q_-$ costs a fixed Fourier algebra
constant independent of $\kappa$ by extending $1/M$ with
a smooth compact cutoff and translating Fourier variables.
The ratio $Q_+/Q_-$ has Fourier measure norm one.
Consequently Lemma~\ref{lem:cauchy-multiple-grid} applies to
terminal coefficients $W_k/b$ at $d=2k$, using fixed large radii
(the radius-dependent output factor is at most $e^R$).
The iteration is pointwise in velocity and preserves support.
So does its differential inverse on a compactly supported
right side after division. Derivatives of fixed order cost
at most fixed powers of $1+\kappa$ in these multiplier bounds.
The leading solution is therefore small in integrated strip
norm and has all fixed seminorms $L^{o(1)}$ at smaller radii.

We justify compact support for higher corrections, where
division by the Gaussian on the full line would be invalid.
At each degree compute the known density coefficient keeping
only words with total absolute labels at most $C_D\log L$.
Use a fresh fixed strip margin at each step, with $C_D$
large enough for errors $O(L^{-2D})$ in the needed profile
norms. For an index $(k,d)$ write $X=kt-dL$, $c_i=e_i/\ell_i$,
and substitute
\[
 u_i=u_i'+c_i X/d .
\]
The early Fourier argument $X-\sum\ell_i u_i$ and all
tie domains, including the final restriction at coincidence, are now
independent of $X$. The bracket factors are polynomials in
$X$. If the input symbols are supported in $[-r,r]$, the
inverse transform in $X$ of this word is supported in
\[
 |v|\le r\sum_i |e_i|/d\le 2C_D r\log L.
\]
Indeed each translated offset profile has this individual
bandwidth $r|e_i|/d$, and polynomial multiplication does
not enlarge support. One may first truncate the remaining
integration variables to a box and pass in distributions
by the absolute moment estimates. The field subtraction
at $X/k$ preserves support for the corresponding input.
Thus all the finitely many successive supports remain
inside $|v|\le1$ by the hypothesis on $r_L$. Invert the
negative known coefficient divided by $b$ with the differential
inverse. The minimum positive center is at least $2^{-N}$
through this procedure as in the multiple-release proof.
Truncation applies to the known coefficient only, leaving
the linear variation untruncated in the inversion.

For clarity about uniformity, the expansion and truncations
of Theorem~\ref{thm:cauchy-multiple-release} use Gaussian
Fourier factors here with translations $\pm\kappa$.
Their fixed moments cost $L^{o(1)}$ and beyond $L^{1/2}$
their tails absorb all logarithmic word losses. The exact
ordered majorant \eqref{eq:grid-ordered-majorant} has the
sharper last term $|w|/L$ instead of $|w|$: the two endpoint
values of the unscaled piecewise linear bracket are $w$
and zero, and subtracting the affine interpolant gives
the same concavity bound as for $H_i$ in scaled time.
Thus $e^{|w|/L}$ times the shifted Gaussian transform
is uniformly bounded, paying all bracket powers together
with the negative-label margin at the same factorial cost.
The transport series on the complex position tube
has velocity displacement $O(1/L)$, hence carrier factor
$e^{O(\kappa/L)}$. For coefficient sums the negative-label
margin and ordering factorial use just the small leading
integral. Fixed markings use finitely many moments and
derivatives, now $L^{o(1)}$ by induction including $1/b$.
In particular the exponential margin at total label
$C_D\log L$ gives the stated tails. For exact words one
can enlarge that cutoff separately to pay any fixed power.
Distinct retained rational centers have separation at least
a constant times $(\log L)^{-2}$. The offset cutoffs,
off-center errors and Taylor remainder have the same bounds
as in that expansion with fixed seminorm factors $L^{o(1)}$.
Equivalently the auxiliary disk for higher coefficients
can shrink to $L^{-o(1)}$ since their number is fixed.
These estimates justify all corrections, with pointwise
density remainder $O(L^{-D})$ in the required strip after
reserving one label weight. The remaining target trace is
$\widehat W_k(k(t-2L))$ and hence has integrated cost
at most $L^{-D}$ by hypothesis. The prescribed field
therefore meets both conditions of the quiet correction.

At $2L$ freeze the physical velocity $v$ in the symbols.
Use the backward gliding angles $(z,q)=(x-2Lv,Lv)$ and
shears of Proposition~\ref{prop:maxwellian-multiple-release}
with $A_c=\sum_{e/\ell=c} A_{\ell,e}(v)e^{i(\ell z+e q)}$
including conjugates. Now the exact equations in
$(x_t-tv_t,Lv_t)$ per offset $u=t-cL$ have vector
$(-t/L,1)f_{\ell,e}(u)e^{i(\ell z+e q+\ell u v_t)}$.
The freezing error in angles is $L^{-1+o(1)}$ by the
velocity displacement, offset moments and integrated
Lipschitz bound. Indeed odd correction degrees vanish
since all explicit powers come from $1/L$ and field
subtraction $1/L$, so the higher profiles cost
$L^{-1+o(1)}$. Retain labels through $C_D\log L$ for
disjoint distinct pulses and restore the tails as before.
If $Z$ is the first component of the backward composition,
the exit up to weighted $L^{-1+o(1)}$ error is therefore
\[
 M(v)+2b\Re(Q_+(v)e^{iZ(x-2Lv,Lv;v)}).
\]
This includes the true correction by the preceding proposition.
The two-angle Fourier calculation in the simultaneous narrow
grid proof works pointwise with $Q_\pm(v)$ unchanged.
The $(k,2k)$ modes give exactly $W_k$, the constant vanishes,
and all other modes have factors $e^{i(d-2k)Lv}$.
The coefficients and their first velocity derivatives sum
absolutely with weight $\langle v\rangle^4$ at cost $L^{o(1)}$
by the angle strip contraction and differentiated symbol
bounds. Divide each unmatched mode by $i(d-2k)L$ to form
$p$ and include the amplitude derivative errors in $q$.
This proves the assertion.
\end{proof}
\end{proposition}

We now pass from the prepared data to the physical flow.
The comparison must hold through the departure of the fast packet
before the approximation of the standing wave can start.
\begin{proposition}[Gaussian departure with an exponentially fine release error]
\label{prop:maxwellian-physical-departure}
Use the design of Proposition~\ref{prop:cauchy-uniform-departure},
with $B\to\infty$, $B\ge\exp(R^C)$ for sufficiently large
absolute $C$, $H=\sqrt B$, $t_0=1/H$, $N=\lfloor B^{1/3}\rfloor$.
Write $M$ for the standard Gaussian, $M_a(v)=M(av)/a$,
$0<a<1$ with $\log B=o(\log(1/a))$ and
$\log(1/a)=o(B^{1/5})$. Use the incoming signal
\[
 g_0=2\Re(e^{i(x+v/H)}P(v)\zeta(v/H))
       +\sqrt B\, A_*(x+v/H,v/B)
\]
where $P$ is the slow component, $A_*$ the quadratic packet there,
and $\zeta$ a fixed Gevrey $6/5$ cutoff equal to one on
$[-1,1]$ and zero outside $[-2,2]$. At $-t_0$ let smooth
nonnegative scaled data on the normalized circle be
$M_a+g_0+r$, of mass $a^{-2}$, with smooth
$r=\partial_v p+q$ satisfying
\[
 \|\langle v\rangle^4 r\|_\infty\le e^{o(N)},\qquad
 \|\langle v\rangle^4(|p|+|q|)\|_\infty\le e^{-N}.
\]
Use unforced $f_t+vf_x+Uf_v=0$,
$U=\mathcal P\int f\,dv$ with $\mathcal P$ the spatial
primitive discarding the constant. On $[t_0,t_0+S]$,
\[
 \left\|U-\mathcal B\mathcal T_{U,t_0}
   (2\Re(e^{ix}P(v-F(x))))\right\|_{L^2_tL^\infty_x}
 \le B^{-1/4},
\]
where $\mathcal T$ denotes passive transport from $t_0$,
$F$ is the prescribed shear, and
$\mathcal B=-\partial_x(1-\partial_{xx})^{-1}\int dv$.
The integrated supremum of $U$ through the kick is bounded
by a fixed power of $B$.
\begin{proof}
First construct the field $V$ of
Lemma~\ref{lem:cauchy-physical-reference} for the smooth
part $M_a+g_0$. We specify every change to the kernels.
The compact incoming convention already agrees with its
pulse construction up to $O(e^{-cN})$ with fixed derivatives
and weights by the tail bounds of
Proposition~\ref{prop:cauchy-uniform-departure}.
For scale $b=aB$ in Lemma~\ref{lem:cauchy-projected-pulse}
replace $P_b$ by $M_b$, $G_b(u)$ by
$u b^{-2}e^{-u^2/(2b^2)}$, and $1-J_{b,k}*$ by
$1+b^{-1}\mathcal R_k(\cdot/b)*$ from
Proposition~\ref{prop:maxwellian-unit-resolvent}.
Indeed the new free background kernel is
$b^{-2}u e^{-k^2 u^2/(2b^2)}$ for $u\ge0$.
The inverse has bounded absolute exponential moments at
rate $c|k|/b$, first absolute moment $O(b/|k|)$ for its
regular part, and unchanged total mass $k^2/(1+k^2)$.
The odd gliding kernel has absolute integral two,
derivative integral $O(1/b)$ and primitive
$-e^{-u^2/(2b^2)}$ of absolute integral $O(b)$.
Thus the same weighted trace and translated derivative
contraction applies, including the primitive cancellation
and the same quadratic coefficient. Polynomial losses in
$b^{-1}$ in the discarded terms are absorbed as in
Theorem~\ref{thm:cauchy-log-standing}.

The outgoing split in Lemma~\ref{lem:cauchy-physical-reference}
uses only $\int M_b'/w=-1$ and
$|M_b'(w)|\le C b|w|\langle bw\rangle^{-4}$ on the real
line with the corresponding analytic estimates on fixed
small disks (replace $|w|$ by $1+|w|$ on disks).
These follow directly from $M'=-wM$. Hence the same
homogeneous and separated parts meet the hypotheses of
Lemma~\ref{lem:cauchy-dilated-polarization} and the tail
integrations. In Lemma~\ref{lem:cauchy-chord-remainder}
substitute $M_a$ in the oriented chord change of variables.
Its derivative satisfies the same two bounds near and far,
so the differential error remains $O(B^{C_1}a\log(2/a))$
and the free kernel is the Gaussian kernel above at scale
$a$. Its inverse is uniformly bounded also with decreasing
weights by the absolute moments and spatial Plancherel
(apply time Young mode by mode). Thus the switch argument
works with a larger fixed absorption constant. This gives
the same reference residual $e^{-cN}$, slow component comparison
$B^{-1/3}$ and polynomial $B$ bounds on the field through
two derivatives and first phase derivatives between any
two times. All polynomial prefactors involving $a^{-1}$
are $e^{o(N)}$ and $a$ beats every fixed inverse power of $B$.

We now justify the nonlinear comparison without differentiating
the oscillatory error. Write $Z$ for the true flow from
$-t_0$, $f_s=\mathcal T_U(M_a+g_0)$, $f_r=\mathcal T_U r$
and $f^*=\mathcal T_V(M_a+g_0)$ from that same time.
On the full interval the true field, all velocity shifts,
the slope $\|U_x\|_\infty$ and the shifted weight-four
envelopes of both transported pieces cost $e^{o(N)}$:
use positivity and mass first, then the initial envelopes.
Bootstrap $\|\nabla Z\|_\infty\le e^{N/10}$ on prefixes.
By volume preservation
\[
 f_r=\operatorname{div}_{x,v}[(\nabla Z)(0,p)^{\rm tr}
                       \circ Z^{-1}]+q\circ Z^{-1},
\]
where the whole vector product is evaluated at the inverse.
Its vector envelope costs at most $e^{-4N/5}$ with weight
four. Therefore $\|\mathcal P\int f_r\,dv\|_\infty\le e^{-3N/4}$
by integrating the divergence.

We also need small slope integrals along every true path
$(Y,z)$. Let $J$ be the bounded periodic primitive of
unit point mass minus one and $m(u)=\chi(u/\rho)/u$
where $\chi$ vanishes through modulus one and equals one
from two, $\rho=e^{-N/10}$. As in
\eqref{eq:filament-signed-derivative}, differentiate
$\iint J(x-Y)m(v-z) f_r\,dx\,dv$ along time.
The position term is the projected far density at $Y$.
The near density and its mean cost $e^{o(N)}\rho$.
For the endpoints and the other integral with multiplier
$Jm'(U-U(Y))$, use the divergence representation above
and integrate by parts once. The derivative of $J$ is a
finite measure, the derivative on $U$ costs $e^{o(N)}$,
and $m,m',m''$ cost at most $C\rho^{-3}$. Thus these terms
cost at most $e^{-4N/5+o(N)}\rho^{-3}$ also after time
integration. Mollification of $J$ gives the same bounds.
It follows that along all paths the primitive in time of
the projected $f_r$ density is at most $e^{-N/12}$.

Apply the two weighted comparisons of
Proposition~\ref{prop:cauchy-physical-comparison} to
$h=U-V$ and $e=f_s-f^*$. The field equation there gains
only the additive primitive field of $f_r$, already bounded
on the entire prefix. The source of $e$ under true transport
remains $-h\partial_v f^*$, with derivative cost $e^{o(N)}$.
The Gaussian background inverse has a fixed norm, so choose
the two weight constants large enough to make the signal
operator norm smaller than half its reciprocal. The signal
estimates are unchanged since the compact packet and
slow component have the same support and map bounds.
The inverse weights still cost $\exp(o(N))$. More explicitly,
if the starting weighted supremum error with velocity
weight two and the residual are below $e^{-c_0 N}$,
$c_0<1/4$, bootstrap the weighted field norm at
$e^{-c_0N/2}$. Removing the weight and spatial interpolation
using the crude slopes gives integrated supremum error
$\le e^{-c_0N/6}$. Thus the smooth distribution difference
costs $\le e^{-c_0N/8}$ in weight two, making the nonlinear
chord term absorbable by the same absolute-density estimate.
This improves the field bootstrap. Start with zero error
and reduce $c_0$ once at the join.

To close the flow bootstrap, variation of constants with
the reference flow derivative gives exponentially small
path errors. Along true paths the slope of the smooth part
differs from $V_x$ evaluated on reference paths by an
exponentially small term in integrated norm, with the
following qualification. The reference residual is only
bounded in field norm. Its spatial second derivative is
$e^{o(N)}$ in supremum by the weight-two bounds on first
derivatives of $f^*$ and the field bounds on $V$.
Spatial interpolation therefore makes its first derivative
exponentially small in integrated supremum as well.
For the rough slope use its primitive $D$ along the path
estimated above. In a variation $(\xi,\zeta)$ replace
$\zeta$ by $\zeta-D\xi$. The new system differs from the
reference variational system in integrated matrix norm by
$e^{-c' N}$ for some $c'>0$, by direct substitution.
The reference propagators cost fixed powers of $B$,
so Duhamel and Gronwall improve the derivative bootstrap
strictly. All estimates hold on prefixes and thus continue
across both intervals. Transferring the slow component by the
smooth reference derivative bound as in the physical
comparison proves the assertion.
\end{proof}
\end{proposition}

\begin{theorem}[One fixed standing Maxwellian echo for a power of the logarithm]
\label{thm:maxwellian-log-standing}
Let $M(v)=(2\pi)^{-1/2}e^{-v^2/2}$. Fix an integer $m\ge5$,
$0<\eta<1$ and a sufficiently small fixed amplitude $\alpha>0$
and admissible speed of Theorem~\ref{thm:standing-edge-reducibility}
with exact $2\pi$-periodic screened field $U_*$. There are
$\beta>0$ and $A>0$, $\beta A<\eta$, such that for every
sufficiently small $\varepsilon>0$ put
\[
 \Lambda=\log(1/\varepsilon),\quad n=\lfloor \Lambda^\beta\rfloor,
 \quad a=\varepsilon e^{-\Lambda^\eta},\quad B=e^{n^A},
 \quad L=\exp(B^{9/25}),\quad T=2L+2/(a\sqrt B).
\]
On the normalized $2\pi$ circle times the velocity line there
are smooth positive data for unforced repulsive Vlasov--Poisson
$F_t+vF_x+EF_v=0$, $E_x=\int Fdv-1$, $\langle E\rangle=0$
satisfying
\[
 \langle F(0)\rangle_x=M,\qquad
 \|\langle v\rangle^2(F(0)-M)\|_{H^m}\le\varepsilon.
\]
For $s=a(t-T)$ and $I_j=[2\pi j,2\pi(j+1)]$,
\begin{equation}\label{eq:mx-log-standing}
 \|a^{-2}E(T+s/a,x)-U_*(s,x)\|_{L^2(I_j\times\mathbb T)}
 \le C/n,\qquad n\le j<2n .
\end{equation}
In each period the physical first Fourier modulus exceeds
$\alpha a^2/3$ and falls below $\alpha a^2/8$ on respective
fixed positive fractions. For each $k=\pm1$ a set of
particles of initial area at least $ca\sqrt\alpha$ has
$F\ge M(0)/2$ throughout $0\le s\le4\pi n$. On lifts
$|y|<2$, $y=x-ks-\pi$, and $(y,-(v/a-k)/\sqrt\alpha)$
has length between $c$ and $C$ and continuous argument
advance between $c\sqrt\alpha l-C$ and $C\sqrt\alpha l+C$
on every slow subinterval of length $l$. At fixed branch index $N$ the amplitude threshold and admissible
speed set at each amplitude can be chosen before regularity
and $\eta$. The fractions and population area, radius and
argument constants are uniform over these waves. Other constants
and the smallness threshold for $\varepsilon$ may depend on the
fixed parameters.
\begin{proof}
The wave enters through Proposition~\ref{prop:standing-polynomial-sampling}
and Lemma~\ref{lem:sampled-wave-transfer}. Both take the wave
before the physical parameters. The latter gives uniform geometric
bounds once $n$ exceeds its wave-dependent threshold.
Use Proposition~\ref{prop:standing-polynomial-sampling}
for $S=4\pi n$. Its slow component order is below $6/5$ and
all design sizes are fixed powers of $n$. Choose $A$ large
enough for Proposition~\ref{prop:maxwellian-physical-departure},
increasing it below before fixing $\beta$. In particular
$e^{3RD}\le B$ for shear degree $D$ and the fixed strip
$R$ of Proposition~\ref{prop:maxwellian-quiet-grid}. With
$0<\beta A<\eta$, every fixed power of $B$ is
$o(\varepsilon/a)$, while $\Lambda=o(B^u)$ for every fixed
$u>0$. Hence the physical scale conditions hold.

Use precisely the compact $g_0$ of the physical departure
and prescribe $W(x,v)=a g_0(x,v/a)$. Its velocity support
has radius at most $4aB$, which beats every inverse power
of $\log L$. All fixed seminorms with the spatial weight
cost fixed powers of $B,a^{-1}$ by the bounds in
Theorem~\ref{thm:maxwellian-double-log-standing} and the
fixed cutoff, hence are $L^{o(1)}$. The weighted sum of
Fourier integral norms costs $aB^{C_1}$ by dilation
invariance. With $\kappa=C\sqrt{\log L}$ from the quiet
grid take $b=c_m\varepsilon(1+\kappa)^{-m}$ for sufficiently
small fixed $c_m$. Then $1/b=L^{o(1)}$ and $aB^{C_1}=o(b)$.

We verify the negative trace condition despite compact
velocity support. Write $H=\sqrt B$. The slow component before
cutoff has transform supported above $a_0+1/H$ in the
scaled variable, with $a_0^{-1}$ polynomial in $n$.
Convolving with the transform of $\zeta(\cdot/H)$ leaks
at most $C B^{C_2}\exp(-(Ha_0)^{5/6}/P_0)$ in Fourier
integral below zero by Gevrey integration by parts, with
$P_0$ polynomial in $n$. The pilot in $w=v/(aB)$ is
modulated by $e^{ikHw}$ in positive mode $k$. Its leakage
is bounded by $B^{C_2}\exp(-H^{11/12}/P_0)$ by
Theorem~\ref{thm:cauchy-quadratic-shear} and the packet
tail bounds in Proposition~\ref{prop:cauchy-uniform-departure}.
Both estimates include spatial weights by increasing $C_2$.
Since $5/12>9/25$, these beat every fixed inverse power of
$L$. Thus the quiet grid gives the asserted initial data.

Reset at $2L$ with scaled distribution
$a^{-1}F(2L,x,av)$ and scaled time starting at $-1/H$.
This gives background $M_a$, signal $g_0$ and the quiet
grid remainder. Under this scaling its primitive becomes
$a^{-2}p(x,av)$ and the ordinary error $a^{-1}q(x,av)$.
The weight-four loss costs at most $a^{-4}$. More precisely
the height bound on the remainder here is polynomial in
$B,a^{-1}$: the original data have uniformly bounded
weighted height by Sobolev embedding with weight two
and, for weight four, directly by the Gaussian and
the compact correction of
Proposition~\ref{prop:maxwellian-quiet-correction};
the pre-release impulse is $O(1/L)$. Thus its scaled
weighted height is $e^{o(N)}$ for $N=\lfloor B^{1/3}\rfloor$.
Both small terms cost $L^{-1+o(1)}\le e^{-N}$ since
$9/25>1/3$. The mass is $a^{-2}$ and positivity holds.

Proposition~\ref{prop:maxwellian-physical-departure}
therefore applies. Its conclusion is exactly the external
field hypothesis of the sampling proposition after resetting
at $T$, since $B^{-1/4}\le n^{-40}$. This proves
\eqref{eq:mx-log-standing}. Apply Lemma~\ref{lem:sampled-wave-transfer}
with both forces equal to the scaled physical field.
The prefix bound \eqref{eq:standing-sampled-impulses} holds
on the bounded reference labels. This proves the fractions and
rotations, with physical area multiplied by $a$ and preserved
back to the initial time.
The preparation impulse and the polynomial scaled kick
bound put all bounded traveling launches at initial physical
velocities $O(1/L)+a B^{C_3}=o(1)$, proving occupancy.
\end{proof}
\end{theorem}

\subsection{Field contrast and occupation in the three regimes}
Choose a sufficiently large integer $N$, then a sufficiently
small amplitude $\alpha>0$. We call $u$ admissible if it lies
in the compact set of Theorem~\ref{thm:standing-edge-reducibility}
in $[1+1/(N+1),1+1/N]$. This set has probability at least $1/2$
under the continued-fraction digit law of
Lemma~\ref{lem:standing-speed-family}. Fix such a $u$. Lemma~\ref{lem:standing-speed-family}
gives a $2\pi$-periodic signed solution
$g_*=h{\bf1}_{v_-<w<v_+}$ of \eqref{screen}, with constant height
$h<0$, boundary graphs $v_\pm$, potential $\phi$ and smooth force
$U_*=-\phi_x$. The parameter $u$ controls the boundary speeds,
whereas the wells move at speeds $\pm1$. With $\alpha$ normalized as the coefficient of $\cos x\cos s$ in $\phi$, we have in every fixed smooth norm, with $i=\pm1$ a sign,
\[
 h=(1-u^2)/u+O_N(\alpha^2),\quad
 \phi-\bar\phi=\alpha\cos x\cos s+O_N(\alpha^2),
\]
\[
 v_i=iu-\alpha\frac{iu\cos x\cos s+\sin x\sin s}{u^2-1}
 +O_N(\alpha^2).
\]

\begin{theorem}[Release times and winding for a fixed standing wave]\label{thm:standing-detail}
Fix this wave, an integer $m\ge5$ and $0<\eta<1$. In each regime
there exists $\beta>0$ such that the following holds. Write
$\Lambda$ for the indicated logarithmic scale,
$n=\lfloor\Lambda^\beta\rfloor$ for the number of observed periods
and $a=\varepsilon e^{-\Lambda^\eta}$ for the velocity width.
In the long Gaussian construction use the packet scale
$B=\exp(n^A)$ with $A>0$ fixed and $\beta A<\eta$.
Let $c_m>0$ be the fixed preparation constant for the shorter wait.
There are data satisfying \eqref{budget} at the indicated $M$
and a release time $T=t_b$ in \eqref{scales} as follows.
\[
\begin{array}{c|c|l}
 M&{\Lambda}&T\\ \hline
 P&\log(1/\varepsilon)&\text{arbitrarily late}\\
 M_1&\log(1/\varepsilon)&2\exp(B^{9/25})+2/(a\sqrt B)\\
 M_1&\log\log(1/\varepsilon)&2(c_m\varepsilon)^{-2}
                                     +o(\varepsilon^{-2})
\end{array}
\]

For $P$ any lower bound on $T$ can be prescribed independently
of the constants and smallness threshold. Define the slow periods
$I_j=[2\pi j,2\pi(j+1)]$ for integers $j$. Then
\[
 \|a^{-2}E(T+s/a,x)-U_*(s,x)\|_{L^2(I_j\times\mathbb T)}
 \le C_*/n,\qquad n\le j<2n.
\]
On fixed positive fractions of each such period $|E_1|$ exceeds
$\alpha a^2/3$ and falls below $\alpha a^2/8$, respectively.
For each $k=\pm1$ a population of initial area at least
$ca\sqrt\alpha$ has $F\ge M(0)/2$ and remains throughout
$0\le s\le4\pi n$ in $|y|<2$, $y=x-ks-\pi$ on lifts.
The vector $(y,-(v/a-k)/\sqrt\alpha)$ has radius in $[c,C]$
and argument advance in $[c\sqrt\alpha l-C,C\sqrt\alpha l+C]$
on every slow interval of length $l$. The fractions and geometric
constants are uniform at fixed $N$. Other constants and thresholds
may depend on the fixed wave, parameters and background.
\end{theorem}
\begin{proof}
Choose the sampling parameters before choosing a physical release.
Taking $A$ large enough and then $\beta A<\eta$ gives
$B^p=o(\varepsilon/a)$ for every fixed $p>0$.
This pays for the packet, including the spatial weights of its
finitely many harmonics.

For $P$, Theorem~\ref{thm:cauchy-multiple-release} permits
increasing the waiting parameter $L$ at fixed design.
Theorem~\ref{thm:cauchy-log-standing} uses the physical comparison
of Proposition~\ref{prop:cauchy-physical-comparison} with the
bulk retained throughout the impulse. Its proof extends the polynomial lower bound in
Proposition~\ref{prop:cauchy-physical-comparison} to
$\exp(-B^{1/5})\le a\le B^{-M/2}$ for sufficiently large fixed $M$.
Indeed the inverse powers of $a$ in discarded tails cost at most
$\exp(O(B^{1/5}))$, absorbed by decay with exponent $11/30$
and by the exponentially small comparison errors there.
Here $\log(1/a)={\Lambda}+{\Lambda}^\eta=o(B^{1/5})$ and
$\log B=o({\Lambda})$, so both bounds hold. At $T=2L+2/(a\sqrt B)$
the external force for the limiting sample costs at most
$B^{-1/4}$, and the additional field and common-launch path
errors can be made at most $B^{-10}$ by increasing $L$.
This also accommodates any lower bound on $T$.

For the long Gaussian preparation put $L=\exp(B^{9/25})$.
The spatial modulation costs powers of $\sqrt{\log L}$, so the
initial pump is reduced by $(1+C\sqrt{\log L})^{-m}$.
The Fourier leakage of the cut-off slow component has exponential
power $5/12$ in $B$ up to polynomial factors in $n$, whereas
the release precision needs power $9/25$. After dilation the
velocity primitive costs $a^{-2}$, still $L^{o(1)}$.
Thus the errors $L^{-1+o(1)}$ are below $e^{-\lfloor B^{1/3}\rfloor}$.
Propositions~\ref{prop:maxwellian-quiet-grid}
and \ref{prop:maxwellian-physical-departure} then give the
sampling hypothesis directly for the physical field as proved in
Theorem~\ref{thm:maxwellian-log-standing}.

At the shorter Gaussian waiting time put $\delta=c_m\varepsilon$.
The comparison of Proposition~\ref{prop:maxwellian-multiple-release}
requires fixed powers of the seminorm budget times $1+4\pi n$
to be small compared with $\log(1/\delta)$. With
${\Lambda}=\log\log(1/\varepsilon)$ these costs are at most
$(1+4\pi n)e^{C {\Lambda}^\eta}=o(e^{\Lambda})$ for each fixed $C$.
Theorem~\ref{thm:maxwellian-double-log-standing} gives the
comparison after the delay at cost $a^{1/10}=o(n^{-15})$.
This explains why the change of logarithm enters both $a$ and $n$.

Finally $B^{-1/4}\le n^{-40}$ for large $n$. Projection of the
period estimate onto mode one compares its modulus with
$\alpha|\cos s|/2+O_N(\alpha^2)$. On $|\cos s|>9/10$ and
$|\cos s|<1/8$ discard at most $O((n\alpha)^{-2})$ time by
Chebyshev. To follow particles, subtract two prefix impulses
on the same path. On a fixed block this gives path error
$O_{\alpha}(n^{-15})$ by the Lipschitz bound for $U_*$.
At period returns only labels near the boundary of the reference
region need be discarded. Area preservation and the boundary
estimate in Lemma~\ref{lem:sampled-wave-transfer} give total
loss $O_\alpha(n^{-14})$. On blocks of length a sufficiently
large fixed multiple of $\alpha^{-1/2}$ rounded to a period,
the reference angle has a positive lower increment. Interpolation
away from zero transfers this increment, and two incomplete blocks
cost a bounded error. The physical area factor is $a$. In each
construction the preimages of these bounded launches have
initial velocities $o(1)$ by the impulse estimates of the three
cited preparation theorems. Equation \eqref{budget} and transport
therefore give $F\ge M(0)/2$ throughout.
\end{proof}

\begin{proof}[Conclusion of Theorem~\ref{E}]
Take the fixed wave and the data of Theorem~\ref{thm:standing-detail}.
The short Gaussian delay is comparable to $\varepsilon^{-2}$.
For the long delay, $n=\lfloor\Lambda^\beta\rfloor$ and
$B=\exp(n^A)$ imply $B^{9/25}/\Lambda\to\infty$.
Thus $\log T/\log(1/\varepsilon)\to\infty$ in that case.
Substituting \eqref{scales} gives the stated field estimate,
and the two angle estimates use exactly the coordinates of
Theorem~\ref{E} with $\sigma=k$.
\end{proof}

The two populations are selected at release and followed through
the full interval. The number of periods diverges along the constructed
family of data. This finite comparison gives no assertion of convergence
to a periodic state for any one solution of \eqref{physical}.

\subsection{Spatial Sobolev growth during trapping}\label{sec:spatial-growth}
\begin{proof}[Proof of Corollary~\ref{cor:spatial-growth}]
Let $R$ be the time when the echo preparation ends, before the
additional shear used for the standing wave. We first give the
geometric argument, then check what remains of the initial
oscillation at $R$ in each construction.

\paragraph{Velocity excursions.}
Write $J$ for the full tracking interval in physical time and
$d$ for the physical velocity width of a moving well. Use $N$
disjoint populations of area at least $cd$ each. For a frame of
physical speed $c_i$ and phase offset $x_i$ write
\[
 y=x-c_i t-x_i,\qquad p=(v-c_i)/d .
\]
In the array take $d=ah$ and $N=2\#\mathcal A\asymp h^{-4}$
by Lemma~\ref{lem:keen-cubic-array}. For one standing wave take
$d=a\sqrt\alpha$ and just one of the two populations, so $N=1$.
Theorems~\ref{thm:array-detail} and~\ref{thm:standing-detail}
give $d|J|\to\infty$, $c\le |(y,p)|\le C$ on lifts and a net
advance of $\arg(y-ip)$ at least $cd|J|$ for small $\varepsilon$.
Here and below constants may depend on the fixed wave.

Each complete turn takes $y$ across opposite rays at distance
at least $c$ from the origin. Since $\dot y=d\,p$, we have
\[
 \int_J |p|\,dt\gtrsim |J|,\qquad
 \left|\int_J p\,dt\right|\le 2C/d .
\]
Thus $p$ takes both signs with magnitude bounded below for fixed
positive fractions of $J$. For each label choose the sign opposite
to its velocity relative to $c_i$ at time $R$ (either sign at zero).
Write $(X_R,V_R)$ for the lifted position and velocity at $R$ of
the trajectory through $(x,v)$ at $t$. By Fubini and area preservation
there is a common time $t\in J$ at which
$|V_R-v|\ge c_1d$ on a subset of the populations of area
$\gtrsim Nd$, for some $0<c_1<1$. Its projection onto the velocity
axis has measure $\gtrsim Nd$.

\paragraph{Horizontal sections.}
Fix such a velocity $v$. The backward image at $R$ of the horizontal
circle at $v$ must meet that circle. Indeed the integral of $u\,dX$
around the transported curve in position and velocity $(X,u)$
is constant. Its derivative is the integral of
$E\,dX+d(u^2/2)$, which vanishes by the zero spatial mean of $E$.
Two disjoint simple circles of degree one would bound a region
of positive area, contradicting Stokes' theorem. Between an
intersection and a displaced point we can therefore choose a
subinterval of $0\le x\le2\pi$ on which $V_R$ runs from $v$ to
$v\pm c_1d$ and stays between the two values, reversing orientation
if necessary.

We will verify that on $|u-c_i|\le(C+1)d$ the distribution at $R$
has the form
\begin{equation}\label{eq:spatial-pump}
 F(R,X,u)=A_i+B_i\cos(X-Ku+\psi_i(X,u))+o(b),
 \qquad B_i\ge cb,\quad K\asymp R,
\end{equation}
where $A_i,B_i$ are constants, $b$ is the initial pump amplitude
and $\psi_i$ is continuous. Uniformly on the relevant tubes,
\begin{equation}\label{eq:spatial-lift}
 Rd\to\infty,\qquad
 \|\psi_i\|_\infty+\operatorname{osc}_{0\le x\le2\pi}X_R(t,x,v)
 =o(Rd).
\end{equation}
The phase in \eqref{eq:spatial-pump} then changes by at least
$c_1Kd/2$ in absolute value along the subinterval. Successive
hits of multiples of $\pi$ give $\gtrsim Rd$ ordered values of
$F(t,x,v)$ alternating above $A_i+cb/2$ and below $A_i-cb/2$.

For a fixed integer $j\ge1$, group these points into disjoint
successive groups of $j+1$. At least half the groups span intervals
of length $\ell\lesssim_j(Rd)^{-1}$. On each, the Taylor polynomial
of degree $j-1$ at the left endpoint has uniform error at least
$cb/2$, since otherwise subtracting $A_i$ would give a polynomial
with $j$ sign changes. The integral remainder bounds this error
by $C_j\ell^{j-1/2}\|\partial_x^jF\|_{L^2_x}$ on that interval.
Summing squares and integrating in the selected velocities yields
\begin{equation}\label{eq:spatial-lower}
 \|\partial_x^j(F(t)-\bar F(t))\|_2\gtrsim_j b\sqrt{Nd}\,(Rd)^j .
\end{equation}

\paragraph{The inverse square preparations.}
Here $b\asymp\varepsilon$, $L=b^{-2}$ and $R=2L-3L^{1/10}$.
Lemma~\ref{lem:polynomial-echo-release} and the proof of
Proposition~\ref{prop:maxwellian-multiple-release} give the
transport of $M_1(1+2b\cos x)$ by the prescribed field up to a
pointwise error $O(L^{-90})$. The early impulse through $L^{1/10}$
is $O(b)$ and the later impulse is $O(1/L)$. The initial position
is therefore $X-Ru+O(1)$ by the time-weighted impulse estimate,
and the initial velocity is $u+O(b)$. In the array $|u|\lesssim
ah^{-64}$, and for one wave $|u|\lesssim a$. Choose $\beta$
in the array small enough that $a^2h^{-128}=o(b)$, as permitted
in Theorem~\ref{thm:array-detail}. Since $M_1'(0)=0$, this proves
\eqref{eq:spatial-pump} with $A_i=M_1(0)$, $B_i=2bM_1(0)$ and $K=R$.

To bound the oscillation of the lift, subtract the common free
drift at fixed final velocity. For the array, over scaled time
$O_n(h^{-1})$ the scaled velocity displacement is $O_n(h^{-3})$
by the proof of Proposition~\ref{prop:polynomial-wave-array}.
The lifted oscillation is thus $O_n(1+h^{-4})=o(Rah)$ by decreasing
the thresholds at each fixed $n$ before increasing $n$.
For the short Gaussian wait the scaled duration including the
kick is $S=2/\sqrt B+4\pi n$. Proposition~\ref{prop:maxwellian-multiple-release}
bounds the integrated supremum error in the force by
$\sqrt S\,a^{1/10}=o(1)$. The absolute mass of the signed input
is polynomial in $B$ by Proposition~\ref{prop:cauchy-uniform-departure}.
The same bound holds for its force by transport and boundedness
of the differentiated screened kernel. The lifted oscillation
is therefore at most a fixed power of $B$, hence
$\varepsilon^{-o(1)}=o(Ra)$. This proves \eqref{eq:spatial-lift}.
Taking $j=2$ in \eqref{eq:spatial-lower} gives respectively
$\varepsilon^{-1/2}h^{1/2}$ and $\varepsilon^{-3}a^{5/2}$.

\paragraph{The longer preparations.}
Here $R=2L\sim T$. For the Gaussian the pump in
Propositions~\ref{prop:maxwellian-quiet-grid} and
\ref{prop:maxwellian-quiet-correction} is
$M_1(1+2b\cos(x-\kappa v))$ with $\kappa=O(\sqrt{\log R})$
and $b\asymp\varepsilon(\log R)^{-m/2}$. The correction is $o(b)$
and the impulse $O(1/R)$, so take $K=R+\kappa$ in
\eqref{eq:spatial-pump}. For $P$ the proof of
Theorem~\ref{thm:cauchy-multiple-release} uses a first harmonic
of amplitude $b\asymp\varepsilon$ with $Q_+(0)=1$.
At fixed design the prescribed pulses have integrated absolute
size $O(1/R)$ and the initial correction tends to zero.
Increase $R$ until the correction is $o(b)$ and the time-weighted
impulse is $o(Ra)$. In both cases $a^2=o(b)$, so the variation
of the even equilibrium on these tubes costs $o(b)$.
The physical time after the grid is $O((1+n)/a)$. Positivity
and total mass bound the physical force by a constant, giving
lifted oscillation $O(1+(1+n)^2/a^2)=o(Ra)$ for the long Gaussian
wait and for sufficiently large $R$ in the Lorentzian construction.
Now \eqref{eq:spatial-lower} with $j=1$ gives the remaining claims.
\end{proof}
\begingroup
\small\raggedright

\endgroup

\section{AI Acknowledgement}
The mathematical results were obtained using Codex Astra 6.3. 
AI was heavily used in the writing of this version of the manuscript.  
The auto-formalization was completed mostly by Claude Code Sonnet 5.5 and 5.6, with assists from Codex Luna 6 and Codex Sol 6.2, and DeepSeek-Flash provided by the SAIR Foundation through OpenMathOS API.  

\end{document}